\documentclass[10pt]{article}
\extrafloats{100}%

\usepackage[letterpaper, top=24mm, bottom=24mm, left=20mm, right=28mm, includefoot]{geometry}

\newcommand{\Acal}{\mathcal{A}}

\newcommand{\Ccal}{\mathcal{C}}
\newcommand{\Dcal}{\mathcal{D}}
\newcommand{\Ecal}{\mathcal{E}}
\newcommand{\Fcal}{\mathcal{F}}
\newcommand{\Gcal}{\mathcal{G}}
\newcommand{\Hcal}{\mathcal{H}}

\newcommand{\Lcal}{\mathcal{L}}
\newcommand{\Mcal}{\mathcal{M}}
\newcommand{\Ncal}{\mathcal{N}}
\newcommand{\Ocal}{\mathcal{O}}

\newcommand{\Qcal}{\mathcal{Q}}
\newcommand{\Rcal}{\mathcal{R}}

\newcommand{\Tcal}{\mathcal{T}}
\newcommand{\Ucal}{\mathcal{U}}

\newcommand{\Wcal}{\mathcal{W}}
\newcommand{\Xcal}{\mathcal{X}}
\newcommand{\Ycal}{\mathcal{Y}}
\newcommand{\Zcal}{\mathcal{Z}}

\newcommand{\Cbbb}{\mathbb{C}}

\newcommand{\Lbbb}{\mathbb{L}}

\newcommand{\Nbbb}{\mathbb{N}}
\newcommand{\Obbb}{\mathbb{O}}

\newcommand{\Qbbb}{\mathbb{Q}}

\usepackage{latexsym,
amsthm,
color,
amssymb,
url,
bm,
cite,
microtype,
amsmath,
amsfonts,
mathtools}
\usepackage{verbatim}
\usepackage{xspace}
\usepackage{booktabs}
\usepackage{todonotes}
\usepackage{tikz}
\usetikzlibrary{calc}
\usetikzlibrary{decorations.pathmorphing}
\usetikzlibrary{decorations.markings, calligraphy}
\usetikzlibrary{bbox}
\usetikzlibrary{math}
\usetikzlibrary{arrows.meta}
\tikzstyle{uStyle}=[shape = circle, minimum size = 2pt, inner sep =2.5pt, outer sep = 0pt, draw, fill=white]
\tikzstyle{sStyle}=[shape = circle, minimum size = 2pt, inner sep =1.6pt, outer sep = 0pt, draw, fill=white]
\tikzstyle{cStyle}=[shape = circle, minimum size = 2pt, inner sep =2.5pt, outer sep = 0pt, draw, fill=myred]

\tikzstyle{csStyle}=[shape = circle, minimum size = 2pt, inner sep =1.6pt, outer sep = 0pt, draw, fill=myred]

\usepackage{xcolor}
\definecolor{mypurple}{RGB}{208,134,255}
\definecolor{myblue}{RGB}{10,120,253}
\definecolor{myredred}{RGB}{163,0,0}
\colorlet{myred}{myredred!70}
\definecolor{mygreen}{RGB}{126,198,52}
\definecolor{myorange}{RGB}{0,153,0}
\definecolor{myorange}{RGB}{244,154,33}
\definecolor{myyellow}{RGB}{225,225,2}
\definecolor{mydarkgreen}{RGB}{51,102,0}
\definecolor{mydarkpurple}{RGB}{127,0,225}

\usetikzlibrary{arrows.meta}
\definecolor{figCell}{RGB}{110,223,247}%
\definecolor{figCellLight}{RGB}{168,232,249}%
\definecolor{figBack}{RGB}{229,251,255}%
\definecolor{figMagenta}{RGB}{228,14,242}%
\definecolor{figGold}{RGB}{238,172,20}%
\definecolor{figBlue}{RGB}{0,3,255}
\definecolor{figTeal}{RGB}{28,229,194}
\definecolor{figPink}{RGB}{255,142,198}
\definecolor{figGreen}{RGB}{91,220,176}
\definecolor{figYellow}{RGB}{253,236,125}
\definecolor{figOrange}{RGB}{247,148,29}
\definecolor{figGray}{RGB}{150,150,150}
\tikzset{
  gv/.style={circle,fill=black,draw=black,inner sep=0pt,minimum size=4.2pt},
  gv ann/.style={circle,fill=figMagenta,draw=black,line width=0.5pt,inner sep=0pt,minimum size=5.8pt},
  gv set/.style={rectangle,fill=white,draw=black,line width=0.9pt,inner sep=0pt,minimum size=5.6pt},
  gv white/.style={circle,fill=white,draw=black,line width=0.7pt,inner sep=0pt,minimum size=4.8pt},
  gv gray/.style={circle,fill=figGray,draw=figGray,inner sep=0pt,minimum size=3.6pt},
  gv pole/.style={circle,fill=white,draw=black,line width=1.1pt,inner sep=0pt,minimum size=6.4pt},
  gv sel/.style={circle,fill=figOrange,draw=black,line width=0.5pt,inner sep=0pt,minimum size=6.5pt},
  gv bs/.style={circle,fill=#1,draw=black,line width=0.6pt,inner sep=0pt,minimum size=7.5pt},
  ge/.style={line width=0.8pt},
  ge gray/.style={line width=0.6pt,figGray},
  ge virtual/.style={line width=0.9pt,figMagenta,dash pattern=on 2.6pt off 1.8pt},
  ge opt/.style={line width=0.7pt,dash pattern=on 3pt off 2pt},
  ge hl/.style={line width=0.9pt,preaction={draw,line width=5.5pt,figGold,opacity=0.6,line cap=round,line join=round}},
  ge hlp/.style={line width=0.9pt,preaction={draw,line width=5.5pt,figPink,opacity=0.7,line cap=round,line join=round}},
  ge mark/.style={line width=5.5pt,figGold,opacity=0.6,line cap=round,line join=round},
  greg/.style={draw=black,line width=0.6pt,fill=figCell},
  greg light/.style={draw=black,line width=0.6pt,fill=figCellLight},
  greg white/.style={draw=black,line width=0.6pt,fill=white},
  greg dashed/.style={draw=black,line width=0.6pt,dash pattern=on 2.5pt off 1.5pt,fill=white},
  greg set/.style={draw=black!55,line width=0.5pt,fill=black!8},%
  greg out/.style={draw=black,line width=0.6pt,dash pattern=on 2.5pt off 1.5pt},%
  bset/.style={draw=#1,line width=9pt,opacity=0.85,line cap=round,line join=round},
  bdot/.style={circle,fill=#1,inner sep=0pt,minimum size=9pt,opacity=0.85},
  tcyc/.style={circle,draw=black,line width=0.7pt,fill=figBack,minimum size=5.2mm,inner sep=0pt},
  tadh/.style={rectangle,draw=black,line width=0.6pt,fill=figMagenta,minimum size=3.2mm,inner sep=0pt},
  tnd/.style={circle,draw=black,line width=0.6pt,fill=figBack,inner sep=0pt,minimum size=9pt},
  tbridge/.style={rectangle,rounded corners=1pt,draw=black,line width=0.5pt,fill=black!30,inner sep=0pt,minimum width=3.4mm,minimum height=1.5mm},
  ttrace/.style={rounded corners=5pt,draw=black,line width=0.5pt,fill=figCellLight,inner sep=4pt},
  gbox/.style={draw=black,line width=0.6pt,rounded corners=3pt,fill=figBack,align=flush center,font=\small,inner sep=4pt},
  garrow/.style={-{Latex[length=2.2mm]},line width=0.8pt},
  dpt/.style={circle,inner sep=0pt,minimum size=2.9pt},%
  dpt acc/.style={circle,fill=white,draw=figMagenta,line width=0.9pt,inner sep=0pt,minimum size=4.1pt},%
  dpt open/.style={circle,fill=white,draw=black!60,line width=0.35pt,inner sep=0pt,minimum size=2.5pt},%
  dpt not/.style={circle,fill=figGray,inner sep=0pt,minimum size=1.3pt},%
  flabel/.style={font=\footnotesize,inner sep=1.5pt},
  fsmall/.style={font=\scriptsize,inner sep=1pt},
  fpanel/.style={font=\small},%
}

\usepackage{caption}
\usepackage{setspace}
\usepackage{subcaption}

 \usepackage[plainpages = false, pdfpagelabels,
                 bookmarks = true,
                 bookmarksopen = true,
                 bookmarksnumbered = true,
                 breaklinks = true,
                 linktocpage,
                 pagebackref,
                 colorlinks = true,
                 linkcolor = blue,
                 urlcolor  = blue,
                 citecolor = red,
                 anchorcolor = green,
                 hyperindex = true,
                 hyperfigures
                 ]{hyperref}

\usepackage[inline]{enumitem}
\usepackage[mathscr]{euscript}
\usepackage{nicefrac}
\usepackage{dsfont}
\graphicspath{{./figures/}}

\RequirePackage[T1]{fontenc}
\RequirePackage[utf8]{inputenc}
\DeclareUnicodeCharacter{2264}{\ensuremath{\leq}}
\DeclareUnicodeCharacter{2265}{\ensuremath{\geq}}
\usepackage[english]{babel}
\usepackage{textalpha}

\usepackage{aliascnt}

\definecolor{MidnightBlue}{rgb}{0.1,0.1,0.43}
\definecolor{Black}{rgb}{0,0, 0}
\definecolor{Blue}{rgb}{0, 0 ,1}
\definecolor{Red}{rgb}{1, 0 ,0}
\definecolor{grey}{rgb}{.6, .6, .6}
\definecolor{Mygreen}{rgb}{.0, .7, .0}

\newcommand{\cref}[1]{\autoref{#1}}

\RequirePackage{stmaryrd}
\usepackage{textcomp}

\makeatletter
\renewcommand{\@cite}[2]{\leavevmode \cite@adjust
  \textup{\citeleft{#1\if@tempswa\@safe@activesfalse\citemid{#2}\fi
  \spacefactor\@m
  }\citeright}%
 \@restore@auxhandle}
\makeatother

\newif\iftocheadlink
\tocheadlinktrue
\iftocheadlink
\usepackage{fancyhdr}
\newsavebox{\headfitbox}
\newsavebox{\headlinebox}
\newlength{\headfitdots}
\newcommand{\headslotwidth}{\headwidth}
\newcommand{\headfit}[2]{%
	\begingroup
	\HeadPlainRefs
	\sbox\headfitbox{#2}%
	\ifdim\wd\headfitbox>#1\relax \footnotesize\sbox\headfitbox{#2}\fi
	\ifdim\wd\headfitbox>#1\relax \scriptsize\sbox\headfitbox{#2}\fi
	\ifdim\wd\headfitbox>#1\relax
		\settowidth{\headfitdots}{\textellipsis}%
		\setbox\headfitbox\vbox{\hsize\dimexpr#1-\headfitdots\relax
			\hyphenpenalty10000 \exhyphenpenalty10000
			\clubpenalty0 \widowpenalty0 \interlinepenalty0 \brokenpenalty0
			\clubpenalties 1 0 \widowpenalties 1 0 \interlinepenalties 1 0
			\rightskip 0pt plus 1fil\relax
			\noindent\strut#2\par}%
		\vfuzz=\maxdimen
		\setbox\headlinebox\vsplit\headfitbox to 0pt
		\setbox\headlinebox\vbox{\unvbox\headlinebox
			\global\setbox\headfitbox\lastbox}%
		\hbox{\unhbox\headfitbox\unskip\textellipsis}%
	\else
		\usebox\headfitbox
	\fi
	\endgroup}
\newcommand{\HeadPlainRefs}{\renewcommand{\cref}[1]{\autoref*{##1}}}
\newcounter{headsec}
\newcounter{headsubsec}
\makeatletter
\newcommand{\headsecmark}{\expandafter\@leftmark\firstmark\@empty\@empty}
\newcommand{\headsubsecmark}{\rightmark}
\newcommand{\headseclink}[1]{%
	\@ifundefined{headsec@href@#1}{}%
		{\hyperlink{\csname headsec@href@#1\endcsname}%
			{\headfit{\headslotwidth}{\csname headsec@num@#1\endcsname\enspace
				\csname headsec@title@#1\endcsname}}}}
\newcommand{\headsubseclink}[1]{%
	\@ifundefined{headsubsec@href@#1}{}%
		{\hyperlink{\csname headsubsec@href@#1\endcsname}%
			{\headfit{\headslotwidth}{\csname headsubsec@num@#1\endcsname\enspace
				\csname headsubsec@title@#1\endcsname}}}}
\renewcommand{\sectionmark}[1]{%
	\stepcounter{headsec}%
	\expandafter\gdef\csname headsec@title@\the\c@headsec\endcsname{#1}%
	\expandafter\xdef\csname headsec@num@\the\c@headsec\endcsname{\thesection}%
	\expandafter\xdef\csname headsec@href@\the\c@headsec\endcsname{\@currentHref}%
	\markboth{\protect\headseclink{\the\c@headsec}}{}}
\renewcommand{\subsectionmark}[1]{%
	\stepcounter{headsubsec}%
	\expandafter\gdef\csname headsubsec@title@\the\c@headsubsec\endcsname{#1}%
	\expandafter\xdef\csname headsubsec@num@\the\c@headsubsec\endcsname{\thesubsection}%
	\expandafter\xdef\csname headsubsec@href@\the\c@headsubsec\endcsname{\@currentHref}%
	\markright{\protect\headsubseclink{\the\c@headsubsec}}}
\renewcommand*{\@mkboth}[2]{\markboth{#1}{}}
\makeatother
\fi

\newtheorem{theorem}{Theorem}[section]

\newaliascnt{lemma}{theorem}
\newtheorem{lemma}[lemma]{Lemma}
\aliascntresetthe{lemma}

\newaliascnt{claim}{theorem}
\newtheorem{claim}[claim]{Claim}
\aliascntresetthe{claim}

\newaliascnt{proposition}{theorem}
\newtheorem{proposition}[proposition]{Proposition}
\aliascntresetthe{proposition}

\newaliascnt{observation}{theorem}
\newtheorem{observation}[observation]{Observation}
\aliascntresetthe{observation}

\newaliascnt{corollary}{theorem}
\newtheorem{corollary}[corollary]{Corollary}
\aliascntresetthe{corollary}

\newaliascnt{definition}{theorem}
\newtheorem{definition}[definition]{Definition}
\aliascntresetthe{definition}

\newaliascnt{conjecture}{theorem}

\aliascntresetthe{conjecture}

\theoremstyle{definition}
\newaliascnt{remark}{theorem}
\newtheorem{remark}[remark]{Remark}
\aliascntresetthe{remark}

\newaliascnt{example}{theorem}
\newtheorem{example}[example]{Example}
\aliascntresetthe{example}
\theoremstyle{plain}

\newcommand{\restatedtitle}{}
\newtheorem*{restatedbody}{\restatedtitle}
\newenvironment{restated}[1]{%
 \renewcommand{\restatedtitle}{\cref{#1} (restated)}\begin{restatedbody}%
}{%
 \end{restatedbody}%
}

\newcommand{\obs}{\mathsf{obs}}
\newcommand{\excl}{\mathsf{excl}}

\newcommand{\ex}{\mathsf{ex}}
\newcommand{\cobs}{\mathsf{cobs}}

\newcommand{\lin}[1]{\langle #1\rangle}%
\newcommand{\poly}{\mathsf{poly}\xspace}%
\newcommand{\Aut}{\mathsf{Aut}}

\newcommand{\Cle}[1]{\Cbbb_{\leq #1}}          %
\newcommand{\Clt}[1]{\Cbbb_{< #1}}             %
\newcommand{\Fge}[1]{\Fcal^{\geq}_{#1}}        %
\newcommand{\Fgt}[1]{\Fcal^{>}_{#1}}           %
\newcommand{\Pge}[1]{\mathbb{P}^{\geq}_{#1}} %
\newcommand{\Pgt}[1]{\mathbb{P}^{>}_{#1}}
\newcommand{\Fan}{\Fcal_{\mathsf{fan}}}        %
\newcommand{\ap}{^{\mathsf{a}}}                %
\newcommand{\down}{\!\downarrow}
\newcommand{\exc}{\mathsf{exc}}               %
\newcommand{\loss}{\mathsf{loss}}             %

\newenvironment{claimproof}[1][\proofname]{%
 \begin{proof}[#1]%
}{%
 \end{proof}%
}

\hypersetup{pdftitle={Obstructions for Minor-Closed Classes of Limiting Densities Below Two}}
\begin{document}
\title{Obstructions for Minor-Closed Classes of\\Limiting Densities Below Two\thanks{Emails of authors:
\texttt{akominato@gmail.com}, \texttt{rm7230@nyu.edu}, and \texttt{sedthilk@thilikos.info}.}}
\author{Antonios Kominatos\thanks{Department of Mathematics, National and Kapodistrian University of Athens, Athens, Greece.}~$^{,}$\thanks{Inter-Institutional Graduate Program ``Algorithms, Logic, and Discrete Mathematics'' (ALMA), Athens, Greece.}
\and Reem Mahmoud\thanks{NYUAD, CS-program, Abu Dhabi, UAE.}
\and Dimitrios M. Thilikos\thanks{LIRMM, Univ Montpellier, CNRS, Montpellier, France.}~$^{,}$\thanks{Supported by the ANR project GODASse (ANR-24-CE48-4377) and by the France 2030 grant reference number \href{https://doi.org/10.67599/ANR-24-RRII-0002}{ANR-24-RRII-0002} operated by the Inria Quadrant Program.}}
\date{28 December 2026}
\maketitle

\begin{abstract}
\noindent
The limiting density of an infinite minor-closed graph class $\Gcal$ that does not contain all graphs is the number
$\delta(\Gcal)=\lim_{n\to\infty}\ex(\Gcal,n)/n$, where $\ex(\Gcal,n)$ is the maximum number of edges of an $n$-vertex graph
in $\Gcal$. For a real number $r$, the class obstructions of the property $\delta(\Gcal)\leq r$ are the inclusion-minimal
minor-closed graph classes that do not have this property. The class obstructions of the property $\delta(\Gcal)<r$ are
defined in the same way. We prove that, for every real number $r<2$, each of these two properties has finitely many class
obstructions, and we determine all of them. We also determine the class obstructions of the property $\delta(\Gcal)<2$. Each
class obstruction is the class of all minors of the members of one sequence of graphs, and there are five types of sequences:
disjoint copies of a graph, copies of a graph with one common vertex, copies of a graph that form a chain, triangles with
one common edge, and fans.
These results have algorithmic consequences. Let $\Zcal$ be a finite set of graphs, let $n\geq2$ be the sum of the numbers of
vertices of the graphs in $\Zcal$, and let $\excl(\Zcal)$ be the class of all graphs that contain no graph of $\Zcal$ as a
minor. For every fixed real number $r<2$, we can decide in linear time whether $\delta(\excl(\Zcal))\leq r$ and whether
$\delta(\excl(\Zcal))<r$. If $r\geq1$, then the running time is $2^{\poly(1/(a-r))}\cdot n$, where $\poly$ is a polynomial function and
$a$ is the smallest number larger than $r$ that has the form $2-\frac1j$ for a positive integer $j$.
There is also an algorithm that either outputs $\delta(\excl(\Zcal))$ or correctly reports that
$\delta(\excl(\Zcal))\geq2$. Its running time is $2^{\,2^{\Ocal(n\log n)}}$.
\end{abstract}
\noindent\textbf{Keywords:} Graph minors, limiting density, class obstructions,
excluded minors, $2$-trees, algorithms.

\clearpage
\phantomsection\label{sec:table_of_contents}
{\small\linespread{0.9}\selectfont\tableofcontents}
\clearpage

\section{Introduction}
\label{sec:intro}

All graphs in this paper are finite, and they have no loops and no multiple edges. We do not distinguish between isomorphic
graphs. We write $V(G)$ and $E(G)$ for the vertex set and the edge set of a graph $G$. A graph $H$ is a \emph{minor} of a
graph $G$ if $H$ is obtained from a subgraph of $G$ by contracting edges. A graph class is \emph{minor-closed} if it contains
all minors of its members, and it is \emph{proper} if it does not contain all graphs. A minor-closed class \emph{excludes} a
graph $H$ if $H$ does not belong to the class. In this case, $H$ is not a minor of any graph in the class.

\subsection{Limiting densities}

\paragraph{The maximum number of edges.}
Let $\Gcal$ be an infinite minor-closed class. For every positive integer $n$, the class $\Gcal$ contains a graph with exactly
$n$ vertices, because it contains a graph with at least $n$ vertices, and we can delete vertices from this graph. We define
\[
 \ex(\Gcal,n)=\max\{|E(G)|:G\in\Gcal,\ |V(G)|=n\}.
\]
Mader \cite{Mader67} proved that, for every infinite proper minor-closed class $\Gcal$, there is a constant $c$ such that
$\ex(\Gcal,n)\leq c\cdot n$ for every $n$. Eppstein \cite[Lemma~17]{Eppstein10Densities} proved that the quotient
$\ex(\Gcal,n)/n$ converges; see also \cite{Norin15New,McDiarmidP19On}. The \emph{limiting density} of $\Gcal$ is the number
\[
 \delta(\Gcal)=\lim_{n\to\infty}\frac{\ex(\Gcal,n)}n.
\]
We set $\delta(\Gcal)=-\infty$ if $\Gcal$ is a finite class. The class of all graphs has limiting density $+\infty$.

\paragraph{Examples.}
A forest with $n$ vertices has at most $n-1$ edges, and a tree with $n$ vertices has exactly $n-1$ edges. So, the class of all
forests has limiting density one. A graph with $n\geq2$ vertices that does not contain the complete graph $K_4$ as a minor has
at most $2n-3$ edges, and this bound is attained for every $n\geq2$. So, the class of these graphs has limiting density two. A
planar graph with $n\geq3$ vertices has at most $3n-6$ edges, and this bound is attained for every $n\geq3$. So, the class of
all planar graphs has limiting density three. The class of the graphs that do not contain the complete graph $K_t$ as a minor
has a limiting density of order $t\sqrt{\log t}$ \cite{DBLP:journals/combinatorica/Kostochka84,Thomason01thee}.

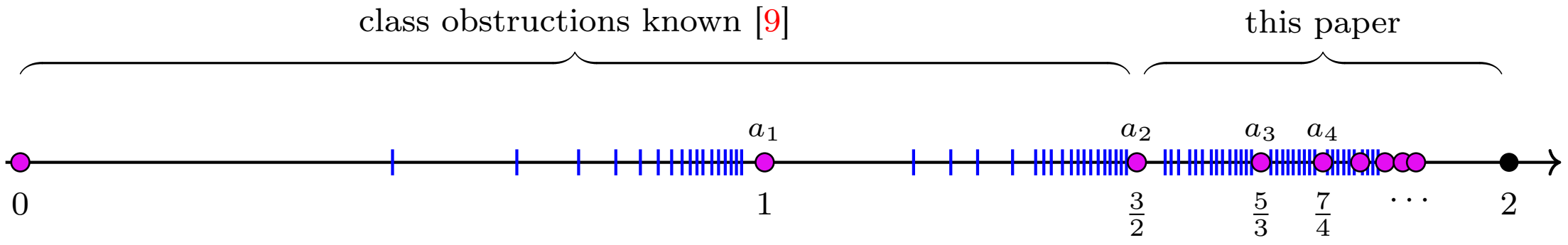
\begin{figure}[!htb]
\centering
\newcommand{\figLLscale}{1.1}%
\begin{tikzpicture}[x=6.3cm, y=1cm, scale=\figLLscale, every node/.style={scale=\figLLscale}]
\draw[ge,->] (-0.02,0) -- (2.07,0);
\foreach \t in {0.500,0.667,0.750,0.800,0.833,0.857,0.875,0.889,0.900,0.909,0.917,0.929,0.938,0.947,0.955,0.962,0.969,1.200,1.250,1.286,1.333,1.364,1.375,1.385,1.400,1.412,1.421,1.429,1.438,1.448,1.457,1.464,1.472,1.479,1.486,1.538,1.546,1.556,1.571,1.579,1.588,1.600,1.607,1.615,1.625,1.633,1.640,1.647,1.654,1.680,1.688,1.696,1.703,1.710,1.718,1.725,1.732,1.739,1.756,1.763,1.770,1.778,1.785,1.792,1.803,1.810,1.817,1.824}
\draw[figBlue,line width=0.8pt] (\t,-0.11) -- (\t,0.11);
\foreach \a in {0,1,1.5,1.66667,1.75,1.8,1.83333,1.85714,1.875} \node[gv ann,minimum size=4.4pt] at (\a,0) {};
\node[gv] at (2,0) {};
\foreach \a/\l in {0/0,1/1,1.5/\frac{3}{2},1.66667/\frac{5}{3},1.75/\frac{7}{4}} \node[flabel,below] at (\a,-0.2) {$\l$};
\node[flabel,below] at (1.87,-0.2) {$\cdots$};
\node[flabel,below] at (2,-0.2) {$2$};
\foreach \a/\l in {1/1,1.5/2,1.66667/3,1.75/4} \node[fsmall,above] at (\a,0.14) {$a_{\l}$};
\draw[line width=0.6pt,decorate,decoration={calligraphic brace,amplitude=2mm}] (0,0.75) -- (1.49,0.75) node[midway,above=2.5mm,flabel] {class obstructions known \cite{KominatosMT26Obstructions}};
\draw[line width=0.6pt,decorate,decoration={calligraphic brace,amplitude=2mm}] (1.51,0.75) -- (1.99,0.75) node[midway,above=2.5mm,flabel] {this paper};
\end{tikzpicture}
\caption{The set $\Lbbb\cap[0,2)$. The figure shows only a part of this set. The magenta disks are the number $0$ and the accumulation points $a_j=2-\frac{1}{j}$. The blue ticks are other elements of $\Lbbb$, computed from \eqref{eq_MP} and from $\Lbbb\cap[0,1)=\{\frac{t-1}{t}\mid t\in\Nbbb_{\geq 1}\}$. The number $2$ (black disk) is the smallest accumulation point of the set of the accumulation points.}
\label{fig_LL}
\end{figure}

\paragraph{The set of all limiting densities.}
Let $\Lbbb$ be the set of the limiting densities of all infinite proper minor-closed classes. Eppstein
\cite{Eppstein10Densities} initiated the study of $\Lbbb$ and determined $\Lbbb\cap[0,\nicefrac32)$. McDiarmid and Przykucki
\cite{McDiarmidP19On} proved that $\Lbbb$ is closed and well-ordered, and they determined $\Lbbb\cap[0,2]$. We now describe the
elements of $\Lbbb$ that are smaller than two. Below one, we have
\[
 \Lbbb\cap[0,1)=\left\{\frac{t-1}{t}:t\in\Nbbb_{\geq1}\right\},
\]
where $\Nbbb_{\geq1}$ is the set of the positive integers. The number $\frac{t-1}{t}$ is the limiting density of the class of
the forests in which every connected component has at most $t$ vertices. Let $a_0=0$, and let $a_j=2-\frac1j$ for every integer $j\geq1$.
For every integer $k\geq2$, we have
\begin{equation}\label{eq_MP}
 \Lbbb\cap[a_{k-1},a_k)
 =\{a_{k-1}\}\cup
 \left\{a_k-\frac{2k-t-1}{kn}:(n,t)\in I_k\right\},
\end{equation}
where $I_k$ is the set of the pairs $(n,t)$ of integers that satisfy
\[
 n=mk+1+t\quad\text{for some integer }m\geq1,\qquad
 0\leq t\leq k-1,\qquad\text{and}\qquad n>(2k-t-1)(k-1).
\]
For example, the six smallest elements of $\Lbbb\cap[a_1,a_2)=\Lbbb\cap[1,\nicefrac32)$ are $1$, $\frac65$, $\frac54$, $\frac97$,
$\frac43$, and $\frac{15}{11}$. The accumulation points of $\Lbbb$ below two are exactly the numbers
\[
 a_1=1<a_2=\frac32<a_3=\frac53<a_4=\frac74<\cdots,
\]
and the number two is the smallest accumulation point of the set of the accumulation points
\cite[Theorem~5]{McDiarmidP19On}; see \cref{fig_LL}. Kapadia and Norin \cite{KapadiaN20Densities} proved that every element
of $\Lbbb$ is rational. They also proved that every infinite proper minor-closed class contains a minor-closed subclass of
bounded pathwidth with the same limiting density.

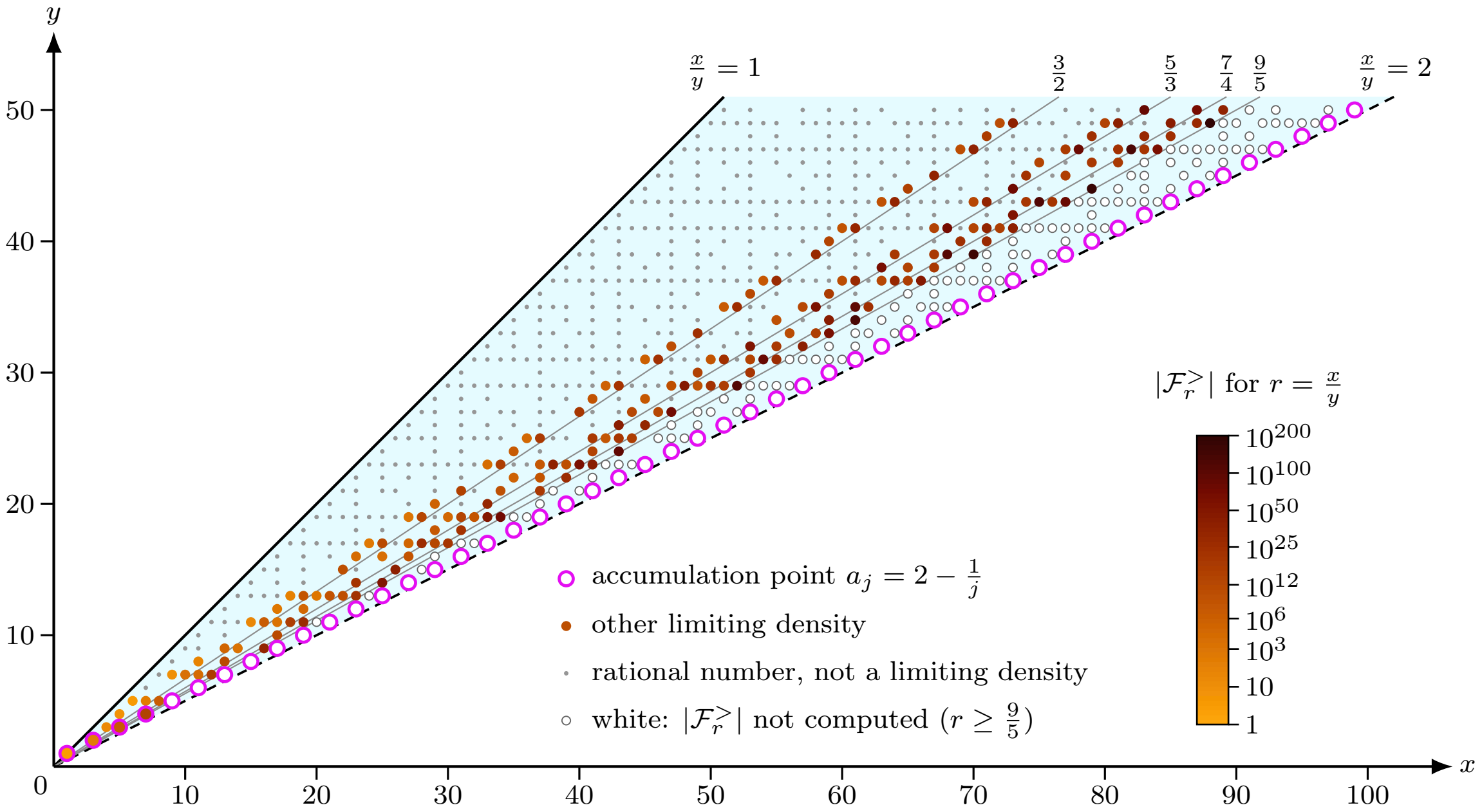
\begin{figure}[!htb]
\centering
\begin{tikzpicture}[x=0.135cm,y=0.135cm]
\fill[figBack] (0,0) -- (51,51) -- (102,51) -- cycle;
\draw[ge] (0,0) -- (51,51) node[flabel,above] {$\frac{x}{y}=1$};
\draw[ge opt] (0,0) -- (102,51) node[flabel,above] {$\frac{x}{y}=2$};
\foreach \p/\q in {3/2,5/3,7/4,9/5} \draw[line width=0.4pt,black!45] (0,0) -- (51*\p/\q,51) node[flabel,above,black] {$\frac{\p}{\q}$};
\draw[garrow] (0,0) -- (106.5,0) node[flabel,right] {$x$};
\draw[garrow] (0,0) -- (0,56) node[flabel,above] {$y$};
\foreach \i in {10,20,...,100} \draw[line width=0.6pt] (\i,0) -- (\i,-1) node[flabel,below] {$\i$};
\foreach \i in {10,20,...,50} \draw[line width=0.6pt] (0,\i) -- (-1,\i) node[flabel,left] {$\i$};
\node[flabel,below left] at (0,-0.3) {$0$};
\foreach \x/\y in {%
  7/6,8/7,9/8,10/9,11/9,11/10,13/10,12/11,13/11,14/11,13/12,14/13,15/13,16/13,17/13,15/14,17/14,19/14,16/15,17/15,%
  19/15,23/15,17/16,19/16,21/16,18/17,19/17,20/17,21/17,22/17,23/17,26/17,19/18,23/18,25/18,20/19,21/19,22/19,23/19,%
  24/19,25/19,26/19,29/19,21/20,23/20,27/20,31/20,22/21,23/21,25/21,26/21,29/21,32/21,23/22,25/22,27/22,29/22,31/22,%
  24/23,25/23,26/23,27/23,28/23,29/23,30/23,31/23,32/23,35/23,36/23,25/24,29/24,31/24,37/24,26/25,27/25,28/25,29/25,%
  31/25,32/25,33/25,34/25,38/25,39/25,27/26,29/26,31/26,33/26,35/26,37/26,41/26,28/27,29/27,31/27,32/27,34/27,35/27,%
  37/27,38/27,41/27,43/27,29/28,31/28,33/28,37/28,39/28,43/28,47/28,30/29,31/29,32/29,33/29,34/29,35/29,36/29,37/29,%
  38/29,39/29,40/29,41/29,44/29,45/29,46/29,31/30,37/30,41/30,43/30,47/30,32/31,33/31,34/31,35/31,36/31,37/31,38/31,%
  39/31,40/31,41/31,42/31,43/31,44/31,47/31,48/31,49/31,52/31,33/32,35/32,37/32,39/32,41/32,43/32,45/32,49/32,51/32,%
  34/33,35/33,37/33,38/33,40/33,41/33,43/33,46/33,47/33,50/33,52/33,53/33,35/34,37/34,39/34,41/34,43/34,45/34,47/34,%
  49/34,53/34,57/34,36/35,37/35,38/35,39/35,41/35,43/35,44/35,46/35,47/35,48/35,53/35,54/35,59/35,37/36,41/36,43/36,%
  47/36,49/36,55/36,61/36,38/37,39/37,40/37,41/37,42/37,43/37,44/37,45/37,46/37,47/37,48/37,49/37,50/37,51/37,52/37,%
  53/37,56/37,57/37,58/37,59/37,62/37,39/38,41/38,43/38,45/38,47/38,49/38,51/38,53/38,55/38,59/38,61/38,40/39,41/39,%
  43/39,44/39,46/39,47/39,49/39,50/39,53/39,55/39,56/39,59/39,61/39,62/39,41/40,43/40,47/40,49/40,51/40,53/40,57/40,%
  61/40,63/40,67/40,42/41,43/41,44/41,45/41,46/41,47/41,48/41,49/41,50/41,51/41,52/41,53/41,54/41,55/41,56/41,57/41,%
  58/41,59/41,62/41,63/41,64/41,65/41,66/41,69/41,43/42,47/42,53/42,55/42,59/42,61/42,65/42,67/42,71/42,44/43,45/43,%
  46/43,47/43,48/43,49/43,50/43,51/43,52/43,53/43,54/43,55/43,56/43,57/43,58/43,59/43,60/43,61/43,62/43,65/43,66/43,%
  67/43,68/43,69/43,72/43,73/43,45/44,47/44,49/44,51/44,53/44,57/44,59/44,61/44,63/44,67/44,69/44,71/44,75/44,46/45,%
  47/45,49/45,52/45,53/45,56/45,58/45,59/45,61/45,62/45,64/45,68/45,71/45,73/45,76/45,79/45,47/46,49/46,51/46,53/46,%
  55/46,57/46,59/46,61/46,63/46,65/46,67/46,71/46,73/46,77/46,48/47,49/47,50/47,51/47,52/47,53/47,54/47,55/47,56/47,%
  57/47,58/47,59/47,60/47,61/47,62/47,63/47,64/47,65/47,66/47,67/47,68/47,71/47,72/47,73/47,74/47,75/47,76/47,79/47,%
  80/47,49/48,53/48,55/48,59/48,61/48,65/48,67/48,73/48,77/48,50/49,51/49,52/49,53/49,54/49,55/49,57/49,58/49,59/49,%
  60/49,61/49,62/49,64/49,65/49,66/49,67/49,68/49,69/49,71/49,74/49,75/49,76/49,78/49,79/49,82/49,83/49,86/49,51/50,%
  53/50,57/50,59/50,61/50,63/50,67/50,69/50,71/50,73/50,77/50,79/50,81/50} \node[dpt not] at (\x,\y) {};
\foreach \x/\y in {%
  20/11,24/13,28/15,29/16,31/17,32/17,35/19,36/19,37/20,38/21,40/21,41/22,42/23,43/23,44/23,46/25,47/25,48/25,47/26,%
  49/26,49/27,50/27,52/27,51/28,53/28,53/29,54/29,55/29,56/29,56/31,57/31,58/31,59/31,60/31,59/32,61/32,61/33,62/33,%
  64/33,63/34,65/34,64/35,66/35,67/35,68/35,65/36,67/36,67/37,68/37,69/37,70/37,71/37,72/37,69/38,71/38,73/38,71/39,%
  73/39,74/39,76/39,73/40,77/40,74/41,75/41,76/41,77/41,78/41,79/41,80/41,79/42,78/43,79/43,80/43,81/43,82/43,83/43,%
  84/43,81/44,83/44,85/44,82/45,83/45,86/45,88/45,83/46,85/46,87/46,89/46,85/47,86/47,87/47,88/47,89/47,90/47,91/47,%
  92/47,89/48,91/48,89/49,90/49,92/49,93/49,94/49,95/49,96/49,91/50,93/50,97/50} \node[dpt open] at (\x,\y) {};
\foreach \x/\y/\c in {%
  4/3/EB8906,5/4/F19205,6/5/F79A04,7/5/E27C00,8/5/C95C05,9/7/EF9008,10/7/D87006,11/7/D56B01,12/7/AC3C01,11/8/E88401,%
  13/8/B94A01,13/9/D06501,14/9/DA7202,16/9/932502,17/10/B94A00,15/11/E98707,16/11/C85C05,17/11/DB7304,18/11/AD3E03,%
  19/11/9A2B02,17/12/DE7701,19/12/D26703,18/13/E68101,19/13/C35500,20/13/DE7600,21/13/C25301,22/13/BE4F01,23/13/A23202,%
  23/14/A43300,25/14/801501,22/15/BD4F01,26/15/8D2001,23/16/D56B01,25/16/D76E04,27/16/C35400,24/17/DF7803,25/17/B94A01,%
  27/17/D06500,28/17/9C2C01,29/17/B54600,30/17/A63602,29/18/C55803,31/18/A43300,27/19/DB7404,28/19/B54501,30/19/D26803,%
  31/19/B34402,32/19/C35400,33/19/831700,34/19/710A01,29/20/CD6204,33/20/952601,31/21/B14100,34/21/BE5105,37/21/A93903,%
  35/22/CD6204,37/22/C35400,39/22/9C2C01,33/23/D56C01,34/23/AD3E03,37/23/C55803,38/23/8F2100,39/23/BD4F01,40/23/7A0F00,%
  41/23/891D00,35/24/C75A03,41/24/B24303,43/24/600903,36/25/D26804,37/25/AA3A02,41/25/A93903,42/25/C35605,43/25/A73602,%
  44/25/AD3E03,43/26/891D01,45/26/942601,40/27/A73701,44/27/B64704,46/27/B54704,47/27/710A01,41/28/C15302,45/28/C55802,%
  42/29/CD6204,43/29/A53300,47/29/BE5000,48/29/841901,49/29/BE5105,50/29/A23102,51/29/AD3E03,52/29/530804,49/30/B14204,%
  53/30/A63502,45/31/CB5F01,46/31/A23102,50/31/C25401,51/31/A13000,53/31/B24303,54/31/670902,55/31/9C2C01,47/32/BC4D03,%
  53/32/801501,55/32/A93903,57/32/8B1F01,49/33/9F2F01,56/33/B94C04,58/33/AD3E03,59/33/790F00,55/34/BE5105,59/34/881C01,%
  61/34/480704,51/35/C75A03,52/35/9D2C00,57/35/B64704,58/35/7C1201,61/35/5F0903,62/35/9F2F01,53/36/B74802,59/36/AB3B01,%
  54/37/C55703,55/37/9A2B02,60/37/BB4D03,61/37/992900,63/37/B64704,64/37/962700,65/37/AD3E03,66/37/851901,63/38/780E01,%
  65/38/B14303,67/38/A93903,58/39/982901,64/39/A83701,67/39/A93903,68/39/570804,70/39/3F0604,59/40/B34402,69/40/9F2F01,%
  71/40/992901,60/41/C15302,61/41/962600,67/41/B14204,68/41/750B00,70/41/B24303,71/41/922400,72/41/AD3E03,73/41/8E2000,%
  73/42/7F1300,63/43/BF5104,64/43/932502,70/43/B64704,71/43/922400,74/43/A73602,75/43/510704,76/43/A53502,77/43/690A02,%
  65/44/AF4001,73/44/6F0A01,79/44/370504,67/45/912300,74/45/A33201,77/45/AF3F02,75/46/B34402,79/46/A93903,81/46/A93A03,%
  69/47/BC4D03,70/47/8F2202,77/47/AB3B01,78/47/6B0A02,81/47/A23102,82/47/4B0704,83/47/A63502,84/47/7B0F00,71/48/AC3C00,%
  79/48/9F2F01,83/48/982901,85/48/9F2F01,72/49/BA4C04,73/49/8D2000,80/49/B14204,81/49/8C2001,85/49/8A1D00,87/49/992901,%
  88/49/310503,83/50/660902,87/50/770B00,89/50/902301}
 {\definecolor{figNumber}{HTML}{\c}\node[dpt,fill=figNumber] at (\x,\y) {};}
\foreach \x/\y in {%
  9/5,11/6,13/7,15/8,17/9,19/10,21/11,23/12,25/13,27/14,29/15,31/16,33/17,35/18,37/19,39/20,41/21,43/22,45/23,47/24,%
  49/25,51/26,53/27,55/28,57/29,59/30,61/31,63/32,65/33,67/34,69/35,71/36,73/37,75/38,77/39,79/40,81/41,83/42,85/43,%
  87/44,89/45,91/46,93/47,95/48,97/49,99/50} \node[dpt acc] at (\x,\y) {};
\foreach \x/\y/\c in {%
  1/1/FA9E00,3/2/E17C08,5/3/C85B04,7/4/B14303}
 {\definecolor{figNumber}{HTML}{\c}\node[dpt acc,fill=figNumber] at (\x,\y) {};}
\begin{scope}[shift={(87,3.2)}]
\foreach \i/\c in {%
  0/FEA70E,1/FCA40A,2/FBA007,3/F99D05,4/F79A03,5/F49601,6/F2930B,7/F09009,8/ED8D08,9/EB8907,10/E98606,11/E78306,%
  12/E48007,13/E27C01,14/DF7904,15/DC7607,16/DA7202,17/D76F05,18/D56B00,19/D26804,20/D06400,21/CC6103,22/CA5D00,%
  23/C75A03,24/C45704,25/C15301,26/BE5105,27/BB4D03,28/B94A01,29/B54704,30/B24402,31/B04001,32/AD3C00,33/A93A03,%
  34/A73601,35/A43301,36/A12F00,37/9D2C00,38/992900,39/952600,40/922300,41/8E2000,42/8A1D00,43/861A00,44/831700,%
  45/7F1300,46/7B1000,47/770E01,48/720A01,49/6C0A02,50/660902,51/600903,52/5A0803,53/540804,54/4E0704,55/480704,%
  56/420604,57/3D0604,58/370504,59/320503}
 {\definecolor{figNumber}{HTML}{\c}\fill[figNumber] (0,0.36667*\i) rectangle (2.4,0.36667*\i+0.39667);}
\draw[line width=0.5pt] (0,0) rectangle (2.4,22);
\foreach \h/\n in {0.000/1,2.875/10,5.751/10^{3},8.072/10^{6},10.640/10^{12},13.516/10^{25},16.311/10^{50},19.145/10^{100},22.000/10^{200}}
 \draw[line width=0.5pt] (2.4,\h) -- (3.2,\h) node[flabel,right] {$\n$};
\node[flabel] at (4,25.6) {$|\Fgt r|$ for $r=\frac xy$};
\end{scope}
\begin{scope}[shift={(39,14.3)}]
\node[dpt acc] at (0,0) {}; \node[flabel,right] at (1.5,0) {accumulation point $a_j=2-\frac1j$};
\definecolor{figNumber}{HTML}{BD4F01}\node[dpt,fill=figNumber] at (0,-3.6) {}; \node[flabel,right] at (1.5,-3.6) {other limiting density};
\node[dpt not] at (0,-7.2) {}; \node[flabel,right] at (1.5,-7.2) {rational number, not a limiting density};
\node[dpt open] at (0,-10.8) {}; \node[flabel,right] at (1.5,-10.8) {white: $|\Fgt r|$ not computed ($r\geq\frac95$)};
\end{scope}
\end{tikzpicture}
\caption{The limiting densities $\frac xy$ with $1\leq\frac xy<2$ and $y\leq50$, in lowest terms, as the points $(x,y)$. The disks with a thick magenta outline are the accumulation points $a_j=2-\frac1j$, the other disks are the other limiting densities, and the small gray dots are the rational numbers that are not limiting densities. The color of a disk expresses the number of the graphs in $\Fgt r$ for $r=\frac xy$, from light orange (few graphs) to dark brown (many graphs). The height of a number $n$ on the color bar is proportional to $\log(1+\log_{10}n)$. The disks for $r\geq\frac95$ are white, because we did not compute this number for them. The points with $\frac xy=1$ are on the solid black line, the points with $\frac xy=2$ are on the dashed line, and the points with $\frac xy\in\{\frac32,\frac53,\frac74,\frac95\}$ are on the gray lines. The set of the limiting densities is computed from \eqref{eq_MP}.}
\label{fig_xy}
\end{figure}

\paragraph{The limiting densities as points of the plane.}
\cref{fig_xy} shows every limiting density $\frac xy$ with $1\leq\frac xy<2$ and $y\leq50$, where $\frac xy$ is in lowest terms, as the
point $(x,y)$ of the plane. So, each of these limiting densities has exactly one point. The accumulation point $a_j=\frac{2j-1}{j}$ is
the point $(2j-1,j)$, so all accumulation points are on the line $x=2y-1$.

The color of a point expresses a number of graphs. The density of a graph is the number of its edges divided by the number of its
vertices. For a real number $r\geq0$, let $\Fgt r$ be the set of the graphs $F$ such that $F$ has density greater than $r$ and every
proper minor of $F$ with at least one vertex has density at most $r$. This set is finite; we define it again in \cref{sec:cobs-intro}. By
\cref{thmA}, each graph in $\Fgt r$ defines one of the obstructions that describe the minor-closed classes of limiting density at
most $r$. The color of the point $(x,y)$ expresses the number $|\Fgt r|$ for $r=\frac xy$. For $r<\frac95=a_5$, we computed this number with
a computer program. The program uses \cref{thm:block-criterion}, and we determined the blocks that can occur partly by a computer search. We did
not compute the number for $r\geq\frac95$. Among the points of the figure, the
number $|\Fgt r|$ increases with $r$ in each interval $[a_{j-1},a_j)$ with $2\leq j\leq5$, and for $j\leq4$ it is much smaller again at the accumulation
point $a_j$. For example, $|\Fgt{\nicefrac{73}{49}}|>4\cdot10^{38}$, and $|\Fgt{\nicefrac32}|=227$ (\cref{tab:threehalves}). No proof in this paper
uses the numbers in \cref{fig_xy}.

The programs that we used for \cref{fig_xy}, for the enumeration of the $227$ graphs in $\Fgt{\nicefrac32}$ (\cref{subsec:clssification}), and
for the computer check in the proof of \cref{thm:fan-obstructions} are available, together with their documentation, at
\url{https://thilikos.github.io/programs/1to2/}.

\subsection{Class obstructions}
\label{sec:cobs-intro}

\paragraph{Class properties.}
A \emph{class property} is a set $\Cbbb$ of minor-closed classes such that every minor-closed subclass of a member of $\Cbbb$
also belongs to $\Cbbb$. For a real number $r$, we consider the two class properties
\begin{align*}
 \Cle r&=\{\Gcal:\Gcal\text{ is a minor-closed class and }\delta(\Gcal)\leq r\}\quad\text{and}\\
 \Clt r&=\{\Gcal:\Gcal\text{ is a minor-closed class and }\delta(\Gcal)<r\}.
\end{align*}
These two sets are class properties, because $\Gcal'\subseteq\Gcal$ implies $\delta(\Gcal')\leq\delta(\Gcal)$. We call $r$ the
\emph{non-strict threshold} of $\Cle r$ and the \emph{strict threshold} of $\Clt r$.

The \emph{class obstruction set} $\cobs(\Cbbb)$ of a class property $\Cbbb$ is the set of the inclusion-minimal minor-closed
classes that do not belong to $\Cbbb$. The members of $\cobs(\Cbbb)$ are the \emph{class obstructions} of $\Cbbb$. We show that
the class obstructions describe the property completely:
\begin{equation}\label{eq:cobs}
 \Gcal\in\Cbbb
 \quad\Longleftrightarrow\quad
 \Gcal\text{ contains no class in }\cobs(\Cbbb),
\end{equation}
for every minor-closed class $\Gcal$. The implication from left to right holds because all minor-closed subclasses of a member of
$\Cbbb$ belong to $\Cbbb$. For the other implication, we have to show that every minor-closed class outside $\Cbbb$ contains an
inclusion-minimal minor-closed class outside $\Cbbb$. This holds because there is no infinite sequence
$\Gcal_1\supsetneq\Gcal_2\supsetneq\cdots$ of minor-closed classes. To see this, suppose that there is such a sequence, and choose a graph
$G_i\in\Gcal_i\setminus\Gcal_{i+1}$ for every $i\geq1$. If $i<j$, then $G_j\in\Gcal_{i+1}$ and $G_i\notin\Gcal_{i+1}$, so $G_i$ is not a
minor of $G_j$. But the Graph Minor Theorem of Robertson and Seymour \cite{RobertsonS04XX} says that every infinite sequence
$G_1,G_2,\dots$ of graphs contains two graphs $G_i$ and $G_j$ with $i<j$ such that $G_i$ is a minor of $G_j$.

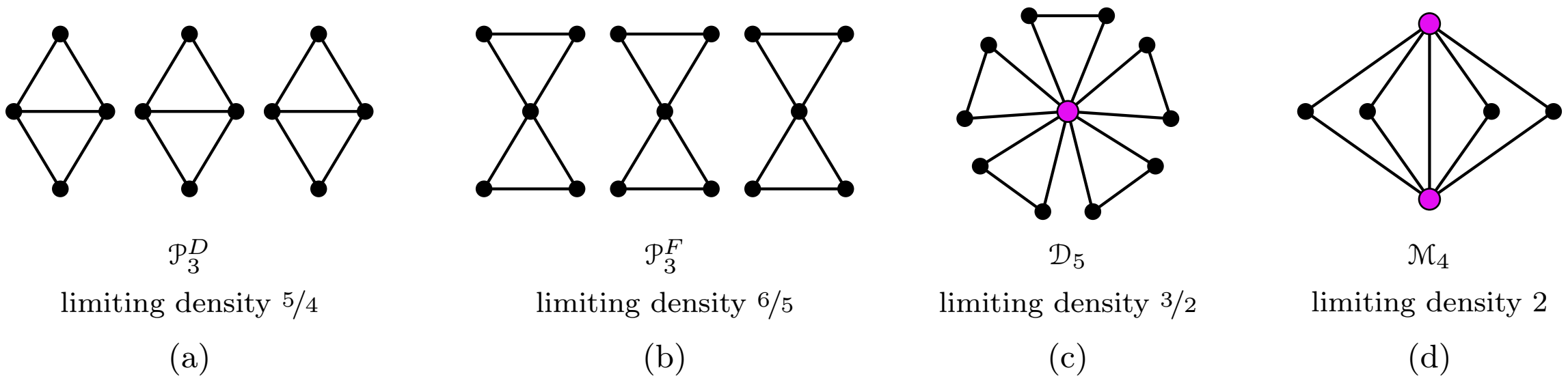
\begin{figure}[!htb]
\centering
\begin{tikzpicture}
\begin{scope}
 \foreach \i in {0,1,2} { \begin{scope}[xshift=1.25*\i cm]
   \draw[ge] (0,0) -- (0.45,0.75) -- (0.9,0) -- (0.45,-0.75) -- cycle (0,0) -- (0.9,0);
   \foreach \p in {(0,0),(0.45,0.75),(0.9,0),(0.45,-0.75)} \node[gv] at \p {}; \end{scope} }
 \node[flabel] at (1.7,-1.4) {$\mathscr{P}^D_3$};
 \node[flabel] at (1.7,-1.87) {limiting density $\nicefrac{5}{4}$};
 \node[fpanel] at (1.7,-2.4) {(a)};
\end{scope}
\begin{scope}[xshift=4.55cm]
 \foreach \i in {0,1,2} { \begin{scope}[xshift=1.3*\i cm]
   \draw[ge] (0.45,0) -- (0,0.75) -- (0.9,0.75) -- cycle (0.45,0) -- (0,-0.75) -- (0.9,-0.75) -- cycle;
   \foreach \p in {(0.45,0),(0,0.75),(0.9,0.75),(0,-0.75),(0.9,-0.75)} \node[gv] at \p {}; \end{scope} }
 \node[flabel] at (1.75,-1.4) {$\mathscr{P}^F_3$};
 \node[flabel] at (1.75,-1.87) {limiting density $\nicefrac{6}{5}$};
 \node[fpanel] at (1.75,-2.4) {(b)};
\end{scope}
\begin{scope}[xshift=10.2cm]
 \foreach \t in {90,162,...,378} { \draw[ge] (0,0) -- (\t-22:1) -- (\t+22:1) -- cycle; \node[gv] at (\t-22:1) {}; \node[gv] at (\t+22:1) {}; }
 \node[gv ann] at (0,0) {};
 \node[flabel] at (0,-1.4) {$\mathscr{D}_5$};
 \node[flabel] at (0,-1.87) {limiting density $\nicefrac{3}{2}$};
 \node[fpanel] at (0,-2.4) {(c)};
\end{scope}
\begin{scope}[xshift=13.7cm]
 \foreach \x in {-1.2,-0.6,0.6,1.2} { \draw[ge] (0,0.85) -- (\x,0) -- (0,-0.85); \node[gv] at (\x,0) {}; }
 \draw[ge] (0,0.85) -- (0,-0.85);
 \node[gv ann] at (0,0.85) {}; \node[gv ann] at (0,-0.85) {};
 \node[flabel] at (0,-1.4) {$\mathscr{M}_4$};
 \node[flabel] at (0,-1.87) {limiting density $2$};
 \node[fpanel] at (0,-2.4) {(d)};
\end{scope}
\end{tikzpicture}
\caption{The four class obstructions of $\Cle1$. For each class obstruction, the figure shows one member of the sequence of graphs that defines it, and the limiting density of the class obstruction: (a) the $3$-packing of the diamond $D$, (b) the $3$-packing of the bow tie $F$, which consists of two triangles with exactly one common vertex, (c) the $5$-daisy, which consists of five triangles with one common vertex (magenta), (d) the $4$-diamond, which has four vertices that are adjacent to both endpoints of an edge (endpoints in magenta).}
\label{fig_cobsone}
\end{figure}

\paragraph{An example.}
The class property $\Cle1$ has exactly four class obstructions \cite[Theorem~3.19]{KominatosMT26Obstructions}; see
\cref{fig_cobsone}. Each of them is the class of all minors of the members of one of the following four sequences of graphs, where
$k$ is a positive integer:
\begin{itemize}
\item the \emph{$k$-packing} $\mathscr P^D_k=k\cdot D$ of the \emph{diamond} $D$, that is, the disjoint union of $k$ copies of $D$, where $D$ is the graph obtained from $K_4$ by deleting one edge;
\item the $k$-packing $\mathscr P^F_k=k\cdot F$ of the \emph{bow tie} $F$, that is, the disjoint union of $k$ copies of $F$, where $F$ is the graph that consists of two triangles with exactly one common vertex;
\item the \emph{$k$-daisy} $\mathscr{D}_k$, which consists of $k$ triangles with exactly one common vertex;
\item the \emph{$k$-diamond} $\mathscr M_k$, which consists of an edge and of $k$ further vertices that are adjacent to both endpoints of this edge.
\end{itemize}
These graphs have the same names in \cite{KominatosMT26Obstructions}; only the letter of the bow tie is different there, namely $B$ instead of $F$. The $2$-diamond $\mathscr M_2$ is the diamond $D$.
So, by \eqref{eq:cobs}, a minor-closed class $\Gcal$ satisfies $\delta(\Gcal)\leq1$ if and only if each of the four sequences has a
member that does not belong to $\Gcal$.

\paragraph{Strict and non-strict thresholds.} %
For most numbers $r$, we can replace the strict threshold $r$ by a non-strict threshold. Let $0<r<2$, and suppose that $r$ is not an accumulation
point of $\Lbbb$. Then the set $\Lbbb\cap[0,r)$ has a largest element $r''$. The limiting density of every infinite proper
minor-closed class belongs to $\Lbbb$, so the inequality $\delta(\Gcal)<r$ is equivalent to $\delta(\Gcal)\leq r''$. For example,
$\delta(\Gcal)<\frac54$ is equivalent to $\delta(\Gcal)\leq\frac65$. This is not possible if $r$ is an accumulation point $a_j$ with $j\geq1$,
because $\Lbbb$ contains elements that are smaller than $a_j$ and arbitrarily close to $a_j$. Therefore, among the strict thresholds
$r$ with $0<r\leq2$, only the numbers $a_1,a_2,\dots$ and the number two need a separate treatment.

\paragraph{The question of this paper.}
The Graph Minor Theorem implies that, for every minor-closed class, the set of the minor-minimal graphs outside the class is finite. It
does not imply that the class obstruction set of a class property is finite. Kominatos, Mahmoud, and Thilikos
\cite{KominatosMT26Obstructions} determined the sets $\cobs(\Cle r)$ for every $r$ with $0\leq r<\frac32$, and the sets $\cobs(\Clt1)$ and
$\cobs(\Clt{\nicefrac32})$. All these sets are finite; the last one has $33$ members. They conjectured that $\cobs(\Cle r)$ and
$\cobs(\Clt r)$ are finite for every rational number $r$ \cite[Conjecture~6.1]{KominatosMT26Obstructions}, and they proposed the interval
$[\nicefrac32,2)$ as the next case. This leads to the following question.
\begin{equation}\label{eq:question}
\begin{minipage}{0.82\textwidth}\itshape
Let $r$ be a real number. Are the class obstruction sets $\cobs(\Cle r)$ and $\cobs(\Clt r)$ finite, and which graph classes do they contain?
\end{minipage}
\end{equation}
The following theorem answers the first part of question \eqref{eq:question} for every $r<2$ and for the strict threshold two.

\begin{theorem}\label{thm:finite}
For every real number $r<2$, the class obstruction sets $\cobs(\Cle r)$ and $\cobs(\Clt r)$ are finite. If $r$ is rational, then both sets
can be computed from $r$. The class obstruction set $\cobs(\Clt2)$ is finite.
\end{theorem}

As in the example above, every class obstruction in \cref{thm:finite} is the class of all minors of the members of one sequence of graphs. To compute a class obstruction set
means to compute, for each class in the set, a finite description of the sequence that defines it. The next subsection answers the second part of question~\eqref{eq:question}: it determines
the class obstruction sets explicitly, and it derives \cref{thm:finite} from this result.

\subsection{The class obstructions below two}
\label{sec:results}

\begin{figure}[!htb]
\centering
\begin{tikzpicture}[scale=0.82]
\begin{scope}
 \foreach \i in {0,1,2} { \begin{scope}[xshift=1.35*\i cm]
   \draw[ge] (0,0) -- (0.5,0.6) -- (1,0) -- (0.5,-0.6) -- cycle (0.5,0.6) -- (0.5,-0.6);
   \foreach \p in {(0,0),(0.5,0.6),(1,0),(0.5,-0.6)} \node[gv] at \p {}; \end{scope} }
 \node[flabel] at (1.85,-1.45) {$\mathscr{P}^D_3$};
 \node[fpanel] at (1.85,-2.0) {(a)};
\end{scope}
\begin{scope}[xshift=6.3cm]
 \foreach \t in {90,210,330} {
  \draw[ge] (0,0) -- (\t-24:1) -- (\t:1.75) -- (\t+24:1) -- cycle (\t-24:1) -- (\t+24:1);
  \node[gv] at (\t-24:1) {}; \node[gv] at (\t+24:1) {}; \node[gv] at (\t:1.75) {}; }
 \node[gv ann] at (0,0) {};
 \node[flabel] at (0,-1.45) {$\mathscr{D}_3(D,x)$};
 \node[fpanel] at (0,-2.0) {(b)};
\end{scope}
\begin{scope}[xshift=8.7cm]
 \foreach \i in {0,1,2} { \begin{scope}[xshift=1.5*\i cm]
   \draw[ge] (0,0) -- (0.75,0.6) -- (1.5,0) -- (0.75,-0.6) -- cycle (0.75,0.6) -- (0.75,-0.6);
   \node[gv] at (0.75,0.6) {}; \node[gv] at (0.75,-0.6) {}; \end{scope} }
 \foreach \i in {0,1,2,3} \node[gv ann] at (1.5*\i,0) {};
 \node[flabel] at (2.25,-1.45) {$\mathscr{C}_3(D;x,y)$};
 \node[fpanel] at (2.25,-2.0) {(c)};
\end{scope}
\begin{scope}[xshift=15.8cm]
 \foreach \x in {-1.2,-0.5,0.5,1.2} { \draw[ge] (0,0.95) -- (\x,0) -- (0,-0.95); \node[gv] at (\x,0) {}; }
 \draw[ge] (0,0.95) -- (0,-0.95);
 \node[gv ann] at (0,0.95) {}; \node[gv ann] at (0,-0.95) {};
 \node[flabel] at (0,-1.45) {$\mathscr{M}_4$};
 \node[fpanel] at (0,-2.0) {(d)};
\end{scope}
\begin{scope}[yshift=-3.7cm]
 \foreach \i in {0,1,2} { \begin{scope}[xshift=(0.25+1.6*\i)*1cm]
   \draw[ge] (90:0.72) -- (210:0.72) -- (330:0.72) -- cycle (0,0) -- (90:0.72) (0,0) -- (210:0.72) (0,0) -- (330:0.72);
   \foreach \p in {(0,0),(90:0.72),(210:0.72),(330:0.72)} \node[gv] at \p {}; \end{scope} }
 \node[flabel] at (1.85,-1.68) {$\mathscr{P}^{K_4}_3$};
 \node[fpanel] at (1.85,-2.22) {(e)};
\end{scope}
\begin{scope}[xshift=6.3cm,yshift=-3.7cm]
 \foreach \t in {90,210,330} {
  \draw[ge] (0,0) -- (\t-30:1.35) -- (\t+30:1.35) -- cycle (0,0) -- (\t:0.8) (\t-30:1.35) -- (\t:0.8) -- (\t+30:1.35);
  \node[gv] at (\t-30:1.35) {}; \node[gv] at (\t+30:1.35) {}; \node[gv] at (\t:0.8) {}; }
 \node[gv ann] at (0,0) {};
 \node[flabel] at (0,-1.68) {$\mathscr{D}_3(K_4)$};
 \node[fpanel] at (0,-2.22) {(f)};
\end{scope}
\begin{scope}[xshift=8.7cm,yshift=-3.7cm]
 \foreach \i in {0,1,2} { \begin{scope}[xshift=1.5*\i cm]
   \draw[ge] (0,0) -- (0.75,0.75) -- (1.5,0) -- (0.75,-0.75) -- cycle (0.75,0.75) -- (0.75,-0.75) (0,0) -- (1.5,0);
   \node[gv] at (0.75,0.75) {}; \node[gv] at (0.75,-0.75) {}; \end{scope} }
 \foreach \i in {0,1,2,3} \node[gv ann] at (1.5*\i,0) {};
 \node[flabel] at (2.25,-1.68) {$\mathscr{C}_3(K_4)$};
 \node[fpanel] at (2.25,-2.22) {(g)};
\end{scope}
\begin{scope}[xshift=15.8cm,yshift=-3.7cm]
 \foreach \i in {-2,...,2} \draw[ge] (0,0.85) -- (0.7*\i,-0.6);
 \draw[ge] (-1.4,-0.6) -- (1.4,-0.6);
 \foreach \i in {-2,...,2} \node[gv] at (0.7*\i,-0.6) {};
 \node[gv ann] at (0,0.85) {};
 \node[flabel] at (0,-1.68) {$\mathscr{F}_5=P_5\ap$};
 \node[fpanel] at (0,-2.22) {(h)};
\end{scope}
\end{tikzpicture}
\caption{Members of the sequences of graphs that define the class obstructions. Top row: (a) a packing, (b) a daisy, and (c) a chain of the diamond $D$, and (d) the $4$-diamond $\mathscr M_4$. Bottom row: (e) a packing, (f) a daisy, and (g) a chain of $K_4$, and (h) the fan $\mathscr F_5$. The magenta vertices are the common vertex of the copies in a daisy, the copies of $x$ and $y$ in a chain, the two vertices of the $4$-diamond that are adjacent to all other vertices, and the apex of a fan.}
\label{fig_families}
\end{figure}
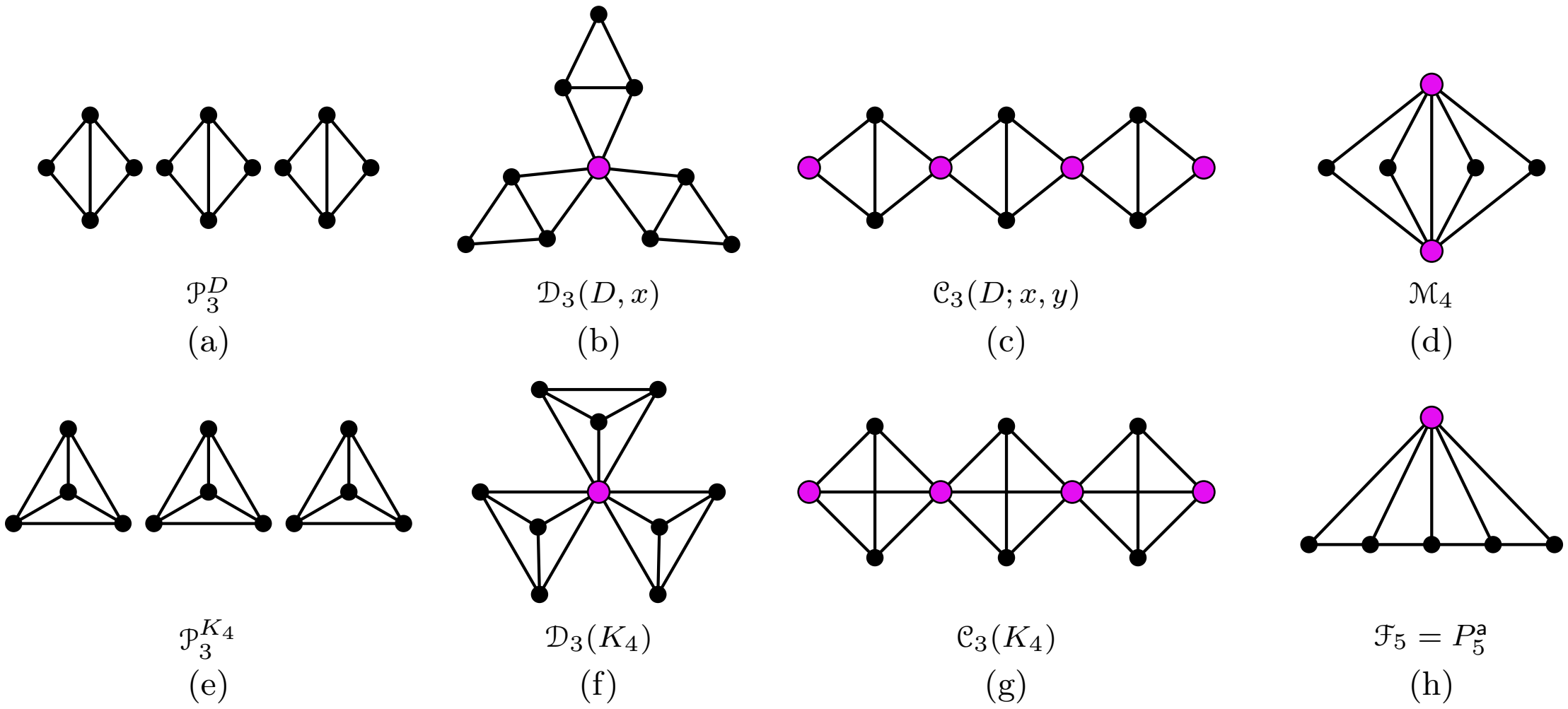

\paragraph{Five types of sequences.}
The sequences of graphs that define the class obstructions have five types; see \cref{fig_families}. Let $k$ be a positive integer.
\begin{itemize}
\item \emph{Packings.} Let $F$ be a connected graph. The \emph{$k$-packing} of $F$ is the graph $\mathscr P^F_k=k\cdot F$, that is, the disjoint union of $k$ copies of $F$. The
\emph{packing class} $\Gcal^F$ is the class of all minors of the graphs $\mathscr P^F_k$ with $k\geq1$.
\item \emph{Daisies.} Let $B$ be a connected graph, and let $x\in V(B)$. The \emph{daisy} $\mathscr D_k(B,x)$ is obtained from
$k\cdot B$ by identifying the $k$ copies of $x$ into one vertex. The \emph{daisy class} $\Dcal(B,x)$ is the class of all minors of
the daisies $\mathscr D_k(B,x)$ with $k\geq1$.
\item \emph{Chains.} Let $B$ be a connected graph, and let $x$ and $y$ be two distinct vertices of $B$. The \emph{chain} $\mathscr
C_k(B;x,y)$ is obtained from $k\cdot B$ by identifying the vertex $y$ of copy $i$ with the vertex $x$ of copy $i+1$, for
$1\leq i<k$. The \emph{chain class} $\Ccal(B;x,y)$ is the class of all minors of the chains $\mathscr C_k(B;x,y)$ with $k\geq1$.
\item \emph{$k$-diamonds.} We defined the $k$-diamond $\mathscr M_k$ in \cref{sec:cobs-intro}. The class $\Mcal$ is the class of all minors of the $k$-diamonds with $k\geq1$.
\item \emph{Fans.} The \emph{fan} $\mathscr F_k$ consists of a path with $k$ vertices and of one further vertex, called the
\emph{apex}, that is adjacent to every vertex of the path. The class $\Fan$ is the class of all minors of fans.
\end{itemize}
For some graphs $B$, the daisies and the chains have shorter names. The names for $B=K_3$ and $B=K_2$ are the names of \cite{KominatosMT26Obstructions}.
\begin{itemize}
\item Let $B=K_3$. The graphs $\mathscr D_k(K_3,x)$ and $\mathscr C_k(K_3;x,y)$ do not depend on the choice of the vertices $x$ and $y$, because of the symmetry of $K_3$.
We call them the \emph{$k$-daisy} $\mathscr D_k$ and the \emph{$k$-chain} $\mathscr C_k$, and we write $\Dcal$ and $\Ccal$ for the classes $\Dcal(K_3,x)$ and $\Ccal(K_3;x,y)$.
\item Let $B=K_2$. Then the daisies are the stars, and the chains are the paths. We write $\Gcal^2$ for the class $\Dcal(K_2,x)$ of the minors of stars, and
$\Gcal^3$ for the class $\Ccal(K_2;x,y)$ of the minors of paths. We also write $\Gcal^1$ for the packing class $\Gcal^{K_3}$ of the triangle. In these three names, the superscript is a number and not a graph.
\item Let $B=K_4$. The classes do not depend on the choice of the vertices $x$ and $y$, because of the symmetry of $K_4$, and we write $\Dcal(K_4)$ and $\Ccal(K_4)$ for them.
\end{itemize}

\paragraph{$2$-trees.}
A \emph{$2$-tree} is a graph that is obtained from $K_2$ by repeatedly adding a new vertex that is adjacent to exactly the two endpoints
of an existing edge. Let $\Tcal^2_b$ be the set of the $2$-trees with $b$ vertices. So, $\Tcal^2_2=\{K_2\}$, $\Tcal^2_3=\{K_3\}$,
$\Tcal^2_4=\{D\}$, where $D$ is the diamond, and $\Tcal^2_5$ has two members. The $2$-trees explain the numbers $a_j=2-\frac1j$: a $2$-tree $T$
with $j+1$ vertices has $2j-1$ edges, so the daisy $\mathscr D_k(T,x)$ and the chain $\mathscr C_k(T;x,y)$ have $jk+1$ vertices and
$(2j-1)k$ edges. If $k$ tends to infinity, then the quotient of these two numbers tends to $\frac{2j-1}{j}=a_j$. In fact, the classes $\Dcal(T,x)$
and $\Ccal(T;x,y)$ have limiting density $a_j$ (\ref{dens_2tree}).

\paragraph{Graphs of large density.}
The \emph{density} of a graph $G$ with at least one vertex is the number $d(G)=|E(G)|/|V(G)|$. For a real number $r\geq0$, let $\Fgt r$ be the
set of the graphs $F$ such that $d(F)>r$ and every proper minor of $F$ with at least one vertex has density at most $r$. In the same
way, let $\Fge r$ be the set of the graphs $F$ such that $d(F)\geq r$ and every proper minor of $F$ with at least one vertex has
density smaller than $r$. In other words, $\Fgt r$ and $\Fge r$ contain the minor-minimal graphs of density greater than $r$ and of density
at least $r$, respectively. The two sets are finite by the Graph Minor Theorem, and all their members are connected (\cref{lem:thresholdbasics}). For example,
$\Fge1=\{K_3\}$, and $\Fgt1$ consists of the diamond and of the bow tie, that is, the graph that consists of two triangles with exactly one common vertex. The
packing class $\Gcal^F$ of a graph $F$ in $\Fgt r$ or in $\Fge r$ has limiting density $d(F)$ (\ref{dens_pack}).

\paragraph{Sets of classes.}
We can now define the sets of classes that occur in the main theorem. For a real number $r\geq0$ and an integer $j\geq1$, let
\begin{align*}
 \Pgt r&=\{\Gcal^F\mid F\in\Fgt r\}, &
 \mathbb{D}_j&=\{\Dcal(T,x)\mid T\in\Tcal^2_{j+1},\ x\in V(T)\},\\
 \Pge r&=\{\Gcal^F\mid F\in\Fge r\}, &
 \mathbb{C}_j&=\{\Ccal(T;x,y)\mid T\in\Tcal^2_{j+1},\ x,y\in V(T),\ x\neq y\}.
\end{align*}%
For example, $\mathbb{D}_2$ has one member, which is defined by the triangle, and $\mathbb{D}_3$ has two members, because the diamond has two vertices of degree two and two vertices of
degree three, and a symmetry of the diamond exchanges the two vertices of the same degree. In addition, let
\[
 \mathbb{K}_j=\begin{cases}\emptyset&\text{if $j\leq3$,}\\ \{\Dcal(K_4)\}&\text{if $j\geq4$,}\end{cases}
 \qquad\text{and}\qquad
 \mathbb{M}_j=\begin{cases}\emptyset&\text{if $j=1$,}\\ \{\Mcal\}&\text{if $j\geq2$.}\end{cases}
\]
In the whole paper, script letters denote the members of sequences of graphs, such as $\mathscr D_k(B,x)$, calligraphic letters denote graph classes and sets
of graphs, and blackboard bold letters denote sets of graph classes and sets of numbers.

\paragraph{The main theorem.}
The following theorem determines the class obstruction sets for the thresholds below two and for the strict threshold two.

\begin{theorem}\label{thmA}\label{thm:classification}
Let $j\in\Nbbb_{\geq 1}$.
\begin{enumerate}[label=\textit{\roman*.}]
\item If $r$ is a rational number with $a_{j-1}\leq r<a_j$, then
\[
 \cobs(\Cle r)=\Pgt r\cup\mathbb{D}_j\cup\mathbb{K}_j\cup\mathbb{M}_j.
\]
\item For the strict threshold $a_j$, we have
\[
 \cobs(\Clt{a_j})=\Pge{a_j}\cup\mathbb{D}_j\cup\mathbb{C}_j
                  \cup\mathbb{K}_j\cup\mathbb{M}_j.
\]
\item For the strict threshold two, we have
\[
 \cobs(\Clt2)=\Pge2\cup\{\Dcal(K_4),\Ccal(K_4),\Mcal,\Fan\}.
\]
\end{enumerate}
All these class obstruction sets are finite. The set $\cobs(\Cle r)$ in~\textit{i} can be computed from $r$, and the set $\cobs(\Clt{a_j})$ in~\textit{ii} can be computed from $j$.
\end{theorem}

By \eqref{eq:cobs}, a minor-closed class does not have the property in \textit{i}, \textit{ii}, or \textit{iii} if and only if it contains one of the
classes in the corresponding set. Part~\textit{iii} is about the property $\delta(\Gcal)<2$; it does not determine $\cobs(\Cle2)$.
\cref{tab:firstcases} describes the class obstruction sets for the smallest thresholds and for the strict threshold two. %
No class in one of these sets contains another class of the same set (\cref{lem:antichain}).

\begin{table}[!htb]
\centering\small
\begin{tabular}{@{}lclr@{}}
\toprule
Property & Packing classes & Other class obstructions & Total\\
\midrule
$\delta(\Gcal)\leq0$ & $1$ & the class $\Gcal^2$ of the minors of stars & $2$\\
$\delta(\Gcal)<1$ & $1$ & $\Gcal^2$, and the class $\Gcal^3$ of the minors of paths & $3$\\
$\delta(\Gcal)\leq1$ & $2$ & $\Dcal$ and $\Mcal$ & $4$\\
$\delta(\Gcal)<\nicefrac32$ & $30$ & $\Dcal$, $\Ccal$, and $\Mcal$ & $33$\\
$\delta(\Gcal)\leq\nicefrac32$ & $227$ & the two daisy classes of the diamond $D$, and $\Mcal$ & $230$\\
$\delta(\Gcal)<2$ & $20$ & $\Dcal(K_4)$, $\Ccal(K_4)$, $\Mcal$, and $\Fan$ & $24$\\
\bottomrule
\end{tabular}
\caption{Some class obstruction sets of \cref{thmA}. The second column contains the number of packing classes, which is $|\Fgt r|$ for the property $\delta(\Gcal)\leq r$ and $|\Fge r|$ for the property $\delta(\Gcal)<r$. The numbers in the first four rows follow from \cite{KominatosMT26Obstructions}. For the last two rows, see \cref{subsec:clssification} and \cref{densitytwo:thm:Fge2}.}
\label{tab:firstcases}
\end{table}

\paragraph{Why these classes occur.}
Every class in \cref{thmA} violates the corresponding property, for one of two reasons. %
A packing class $\Gcal^F$ violates the property because the graph $F$ itself has large density: $d(F)>r$ in part~\textit{i}, $d(F)\geq a_j$ in
part~\textit{ii}, and $d(F)\geq2$ in part~\textit{iii}. In the other classes, the density grows with the index $k$. Consider a daisy
class $\Dcal(T,x)\in\mathbb{D}_j$. The density of the daisy $\mathscr D_k(T,x)$ is smaller than $a_j$ for every $k$, and it tends to $a_j$ if $k$
tends to infinity. So, if $r<a_j$, then the daisies with large index $k$ have density greater than $r$, and the class $\Dcal(T,x)$
violates the property $\delta(\Gcal)\leq r$. No daisy has density at least $a_j$, but the limiting density of $\Dcal(T,x)$ is equal to $a_j$, so the class
also violates the property $\delta(\Gcal)<a_j$. The same holds for chains. The $k$-diamonds, the fans, the $K_4$-daisies, and the $K_4$-chains have density smaller than two,
and their classes have limiting density two.

\begin{figure}[!htb]
\centering
\begin{tikzpicture}
\begin{scope}
 \foreach \i in {0,3,6} \draw[greg light,rounded corners=6pt] (1.0*\i-0.22,-0.28) rectangle (1.0*\i+2.22,1.08);
 \foreach \i in {0,...,7} { \draw[ge] (\i,0) -- (\i+1,0) -- (\i+0.5,0.8) -- cycle; \node[gv] at (\i+0.5,0.8) {}; }
 \foreach \i in {0,...,8} \node[gv] at (\i,0) {};
 \foreach \i/\j in {0/1,3/2,6/3} \node[flabel] at (\i+1.0,1.32) {copy \j\ of $F$};
 \node[fpanel] at (4,-0.75) {(a)};
\end{scope}
\begin{scope}[xshift=11.2cm,yshift=0.35cm]
 \foreach \t in {0,60,...,300} { \draw[ge] (0,0) -- (\t-20:1.1) -- (\t+20:1.1) -- cycle; \node[gv] at (\t-20:1.1) {}; \node[gv] at (\t+20:1.1) {}; }
 \node[gv ann] at (0,0) {};
 \node[fpanel] at (0,-1.45) {(b)};
\end{scope}
\end{tikzpicture}
\caption{The difference between chains and daisies for the property $\delta(\Gcal)\leq1$. The graph $F$ is the bow tie, which consists of two triangles with exactly one common vertex, and $F\in\Fgt1$. (a) A chain of eight triangles contains three disjoint copies of $F$ (light blue). So, the class $\Ccal$ of the minors of the chains of triangles contains the packing class $\Gcal^F$. (b) In a daisy of triangles, every copy of $F$ contains the common vertex of the triangles (magenta). So, a daisy does not contain two disjoint copies of $F$.}
\label{fig_packable}
\end{figure}
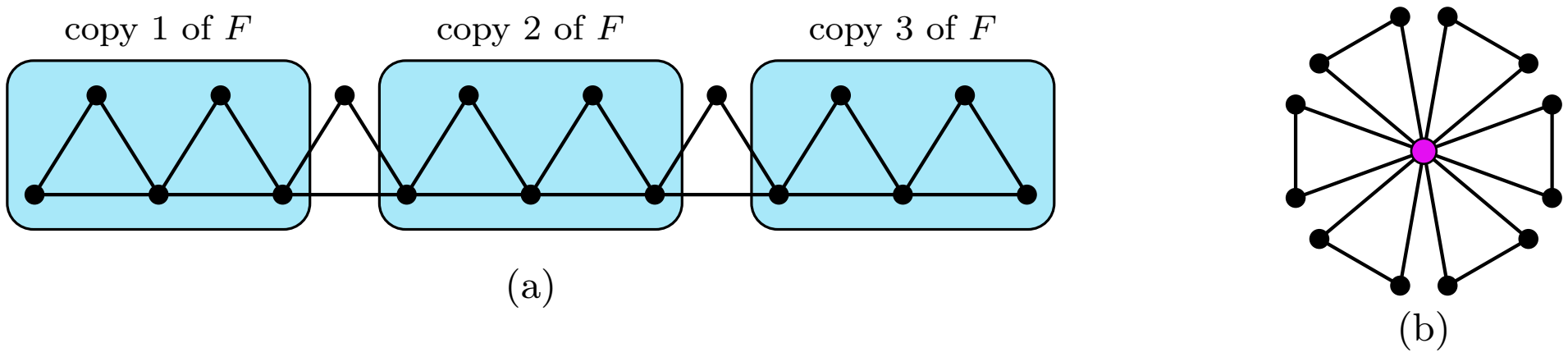

\paragraph{Why chain classes occur only for strict thresholds.}
Let $a_{j-1}\leq r<a_j$ and $T\in\Tcal^2_{j+1}$. The chain class $\Ccal(T;x,y)$ violates the property $\delta(\Gcal)\leq r$, but it is not a class obstruction of
$\Cle r$, because it is not inclusion-minimal. To see this, we choose $k$ such that the chain $\mathscr C_k(T;x,y)$ has density greater than
$r$. This chain contains a graph $F\in\Fgt r$ as a minor. A long chain contains many disjoint copies of $\mathscr C_k(T;x,y)$, so the class $\Ccal(T;x,y)$ contains the packing class $\Gcal^F$.
\cref{fig_packable}(a) shows an example for $r=1$ and $T=K_3$. In a daisy, all copies of $T$ have a common vertex, and this argument is not
possible; see \cref{fig_packable}(b). At the strict threshold $a_j$, the argument is not possible for chains either: all graphs in $\Ccal(T;x,y)$
have density smaller than $a_j$, so no chain contains a graph of $\Fge{a_j}$ as a minor. This is why the set $\mathbb{C}_j$ occurs in part~\textit{ii}, but not in part~\textit{i}. \cref{rem:packable} contains the details.

\paragraph{Relation to the first paper.}
\cref{thmA} contains the classifications of \cite{KominatosMT26Obstructions} as the cases $j=1$ and $j=2$: see \cite[Theorems~3.16 and~3.19]{KominatosMT26Obstructions}
for part~\textit{i}, and \cite[Theorems~3.3 and~3.14]{KominatosMT26Obstructions} for part~\textit{ii}. The parametric graphs and the graph classes of \cite{KominatosMT26Obstructions}
have the same names in this paper. The packings of trees and of $2$-trees that occur in the theorems of \cite{KominatosMT26Obstructions} are packing classes of $\Pgt r$ and $\Pge r$. The sets of
graphs that define them in \cite{KominatosMT26Obstructions} are related to the sets $\Fgt r$ and $\Fge r$ as follows.
\begin{itemize}
\item For $b\geq1$, let $\Tcal_b$ be the set of the trees with $b$ vertices. If $0\leq r<1$, then $\Fgt r$ is the set of the minor-minimal graphs in $\{K_3\}\cup\Tcal_{b}$ with $b=\lfloor\frac{r}{1-r}\rfloor+2$.
For example, $\Fgt{\nicefrac34}$ consists of $K_3$ and of the three trees with five vertices.
\item The set $\Acal$ of \cite{KominatosMT26Obstructions}, which has $30$ members, is the set $\Fge{\nicefrac32}$, and the set $\mathbb A$ of their packing classes is the set $\Pge{\nicefrac32}$. So,
$\cobs(\Clt{\nicefrac32})=\mathbb A\cup\{\Dcal,\Ccal,\Mcal\}$.
\item If $r$ is a limiting density with $1\leq r<\frac32$, then $\Fgt r$ is the set of the minor-minimal graphs in $\Acal\cup\Ecal_r$, where $\Ecal_r$ is the set of graphs that is defined in \cite[Section~3.4]{KominatosMT26Obstructions}.
\end{itemize}

\paragraph{All real thresholds.}
\cref{thmA} covers the rational numbers $r$ with $0\leq r<2$ and the strict thresholds $a_1,a_2,\dots$ and two. We explain how it implies \cref{thm:finite}. Let $0\leq r<2$ be a real number. The set $\Lbbb\cap[0,r]$ has a
largest element $r'$, because $\Lbbb$ is closed, and $r'$ is rational. The inequality $\delta(\Gcal)\leq r$ is equivalent to
$\delta(\Gcal)\leq r'$. So, $\Cle r=\Cle{r'}$, and part~\textit{i} of \cref{thmA} determines $\cobs(\Cle r)$. For the strict thresholds that are not
accumulation points, we use the replacement of \cref{sec:cobs-intro}. If $r<0$, then a minor-closed class $\Gcal$ satisfies $\delta(\Gcal)\leq r$ if and only if it is finite, and the
only class obstruction is the class of all graphs without edges. \cref{thm:allthresholds} contains the complete statement and its proof.

\paragraph{The number of class obstructions.}
\cref{tab:small} contains the numbers of the class obstructions in parts~\textit{i} and~\textit{ii} of \cref{thmA} that are not packing classes, and upper bounds for these numbers. The number of
packing classes is $|\Fgt r|$ in part~\textit{i} and $|\Fge{a_j}|$ in part~\textit{ii}. \cref{thm:bounds} bounds the numbers of vertices of the
graphs in these two sets.

\begin{table}[ht]
\centering
\begin{tabular}{@{}cccccccc@{}}
\toprule
$j$ & $a_j$ & $|\Tcal^2_{j+1}|$ & $|\mathbb{D}_j|$ & $|\mathbb{C}_j|$ &
$|\mathbb{K}_j|$ & \textit{i.} & \textit{ii.}\\
\midrule
1 & $1$ & 1 & 1 & 1 & 0 & 1 & 2\\
2 & $\nicefrac{3}{2}$ & 1 & 1 & 1 & 0 & 2 & 3\\
3 & $\nicefrac{5}{3}$ & 1 & 2 & 3 & 0 & 3 & 6\\
4 & $\nicefrac{7}{4}$ & 2 & 5 & 9 & 1 & 7 & 16\\
5 & $\nicefrac{9}{5}$ & 5 & 16 & 36 & 1 & 18 & 54\\
6 & $\nicefrac{11}{6}$ & 12 & 57 & 154 & 1 & 59 & 213\\
7 & $\nicefrac{13}{7}$ & 39 & 232 & 736 & 1 & 234 & 970\\
8 & $\nicefrac{15}{8}$ & 136 & 994 & 3628 & 1 & 996 & 4624\\
9 & $\nicefrac{17}{9}$ & 529 & 4494 & 18515 & 1 & 4496 & 23011\\
10 & $\nicefrac{19}{10}$ & 2171 & 20916 & 95940 & 1 & 20918 & 116858\\
11 & $\nicefrac{21}{11}$ & 9368 & 99736 & 503888 & 1 & 99738 & 603626\\
12 & $\nicefrac{23}{12}$ & 41534 & 483885 & 2669163 & 1 & 483887 & 3153050\\
\midrule
$j$ & $2-\frac{1}{j}$ & $\leq\frac{1}{2j-1}\tbinom{3j-3}{j-1}$ & $\leq(j+1)|\Tcal^2_{j+1}|$ & $\leq\tbinom{j+1}{2}|\Tcal^2_{j+1}|$ & $\leq 1$ & $\leq(\nicefrac{27}{4})^{j}$ & $\leq 8^{j}$\\
\bottomrule
\end{tabular}
\caption{The numbers of the class obstructions of \cref{thmA} that are not packing classes. The columns \textit{i} and \textit{ii} contain these numbers
for part~\textit{i} and for part~\textit{ii} of \cref{thmA}: they are $|\mathbb{D}_j|+|\mathbb{K}_j|+|\mathbb{M}_j|$ and $|\mathbb{D}_j|+|\mathbb{C}_j|+|\mathbb{K}_j|+|\mathbb{M}_j|$.
The last row contains upper bounds for every $j\geq 1$. They follow from the bound
$|\Tcal^2_{m+2}|\leq\frac{1}{2m+1}\binom{3m}{m}\leq(\nicefrac{27}{4})^{m}$ of
\cite[Section~7]{FowlerGesselLabelleLeroux02}, which compares $2$-trees with ternary trees; see the
proof of \cref{prop:rt-estimates} in Appendix~\ref{sec:estimates}.}\label{tab:small}
\end{table}

\paragraph{The graphs that define the packing classes.}
The daisy classes and the chain classes in \cref{thmA} are defined by explicit graphs, namely by the $2$-trees with $j+1$ vertices. The packing classes are defined by the graphs in $\Fgt r$ and in $\Fge{a_j}$, and \cref{thmA} says only that these
graphs are minor-minimal graphs of a given density. Appendix~\ref{sec:blocks} describes these graphs by their \emph{blocks}, that is, by their maximal connected subgraphs that have no cut vertex. It contains three results. We state them here for the thresholds $a_j$ with $j\geq1$.
\begin{itemize}
\item \emph{The blocks determine whether a graph belongs to $\Fgt{a_j}$.} If two connected graphs $F$ and $F'$ have the same blocks, with the same multiplicities, then $F\in\Fgt{a_j}$ if and only if $F'\in\Fgt{a_j}$. So, it does not matter at which vertices the
blocks are joined. \cref{thm:block-criterion} is a criterion for the blocks, for every real threshold $r\geq0$.
\item \emph{The maximum size.} The largest graphs in $\Fgt{a_j}$ have exactly $2j^2+2j+1$ vertices (\cref{cor:exact-aj}). They are the connected graphs with exactly $2j$ blocks, all of which are $2$-trees with $j+2$ vertices. \cref{thm:exact-size} determines the maximum number of vertices of a graph in $\Fgt r$ and in $\Fge r$ for every real number $r$ with $1\leq r<2$.
\item \emph{The graphs that do not contain $K_4$ as a minor.} Let $F$ be a connected graph that does not contain $K_4$ as a minor, and let $b_1,\dots,b_t$ be the numbers of vertices of its blocks. Then $F\in\Fgt{a_j}$ if and only if every block of $F$ is a $2$-tree with at least $j+2$ vertices and
\[
 (b_1-j-1)+(b_2-j-1)+\dots+(b_t-j-1)=2j;
\]
see \cref{cor:partitions}. So, the possible numbers of vertices of the blocks correspond to the ways to write the integer $2j$ as a sum of positive integers.
\end{itemize}
For example, let $j=1$, so that $a_j=1$. We can write the integer $2$ as $2$ and as $1+1$. The number $2$ corresponds to one block with four vertices, which is the diamond. The sum $1+1$ corresponds to two blocks with three vertices, which form the bow tie. These are the two graphs in $\Fgt1$.
The same three results hold for $\Fge{a_j}$, with $2j^2+j$ in the place of $2j^2+2j+1$, with $2j-1$ blocks in the place of $2j$ blocks, and with the integer $2j-1$ in the place of $2j$ in the equation.

\subsection{Consequences}
\label{sec:consequences}

\paragraph{The extremal function.}
By definition, $\ex(\Gcal,n)=\delta(\Gcal)\cdot n+o(n)$ for every infinite proper minor-closed class $\Gcal$. If $\delta(\Gcal)<2$, then our results give the
stronger statement
\[
 \ex(\Gcal,n)=\delta(\Gcal)\cdot n+\Ocal(1);
\]
see \cref{cor:ex}. In addition, every infinite minor-closed class $\Gcal$ with $\delta(\Gcal)<2$ contains a class with the same limiting density that is a packing class, a daisy
class, or a chain class (\cref{cor:attain}). These three types of classes have bounded pathwidth: if the class is defined by a graph with $b$ vertices, then all graphs in the class have pathwidth smaller than $b$. So, \cref{cor:attain} is an explicit version, for limiting
densities below two, of the theorem of Kapadia and Norin \cite[Theorem~1.2]{KapadiaN20Densities} on subclasses of bounded pathwidth.

\paragraph{Graph obstructions.}
The \emph{graph obstructions} of a minor-closed class are the minor-minimal graphs outside the class. Appendix~\ref{app:daisy-chain-bounds} bounds the
numbers of vertices of the graph obstructions of the classes in \cref{thmA}. For example, if $r$ is a rational number with $1\leq r<2$, then every graph obstruction of every class in $\cobs(\Cle r)$ has at most $v_>(r)+1$ vertices, where $v_>(r)$ is the
upper bound of \cref{thm:bounds} for the numbers of vertices of the graphs in $\Fgt r$. Every graph obstruction of every class in $\cobs(\Clt2)$ has at most twelve vertices (\cref{cor:uniform-bound}).

\paragraph{Algorithms.}
We consider minor-closed classes that are given by a finite set of excluded graphs. The next theorem says that we can compare their limiting densities with a number $r<2$, and that we can
compute their limiting densities if they are smaller than two. We write $\poly(x)$ for a polynomial function of $x$, and we write $\Ocal_r(n)$ for a function that is at most $c_r\cdot n$, where the number $c_r$ depends only on $r$.

\begin{theorem}\label{thm:algorithms}
For a finite set $\Zcal$ of graphs, let $\excl(\Zcal)$ be the class of all graphs that contain no graph of $\Zcal$ as a minor, and let $n=\sum_{Z\in\Zcal}|V(Z)|$.
\begin{enumerate}[label=\textit{\roman*.}]
\item For every real number $r<2$, there are two algorithms that, given a finite set $\Zcal$ of graphs, decide whether
$\delta(\excl(\Zcal))\leq r$ and whether $\delta(\excl(\Zcal))<r$, respectively. Their running time is $\Ocal_r(n)$.
\item For every integer $j\geq2$, there is an algorithm that, given a finite set $\Zcal$ of graphs, either outputs $\delta(\excl(\Zcal))$ or
correctly reports that $\delta(\excl(\Zcal))\geq a_j$. Its running time is $2^{\poly(2^{\Ocal(j)}\cdot n)}$.
\item There is an algorithm that, given a finite set $\Zcal$ of graphs, either outputs $\delta(\excl(\Zcal))$ or correctly reports that
$\delta(\excl(\Zcal))\geq2$. Its running time is $2^{\,2^{\Ocal(n\log n)}}$ for $n\geq2$.
\end{enumerate}
\end{theorem}

The three parts of \cref{thm:algorithms} are \cref{thm:decide}, \cref{thm:compute}, and \cref{twoalg:thm:compute}. For every fixed $j$, the running time in
part~\textit{ii} is $2^{\poly(n)}$. The algorithm of part~\textit{iii} is slower, because it has to find the index $j$ with $a_{j-1}\leq\delta(\excl(\Zcal))<a_j$, and this
index can be exponential in $n$ (\cref{ex:expindex}).

\subsection{Overview of the proof and structure of the paper}
\label{sec:overview}

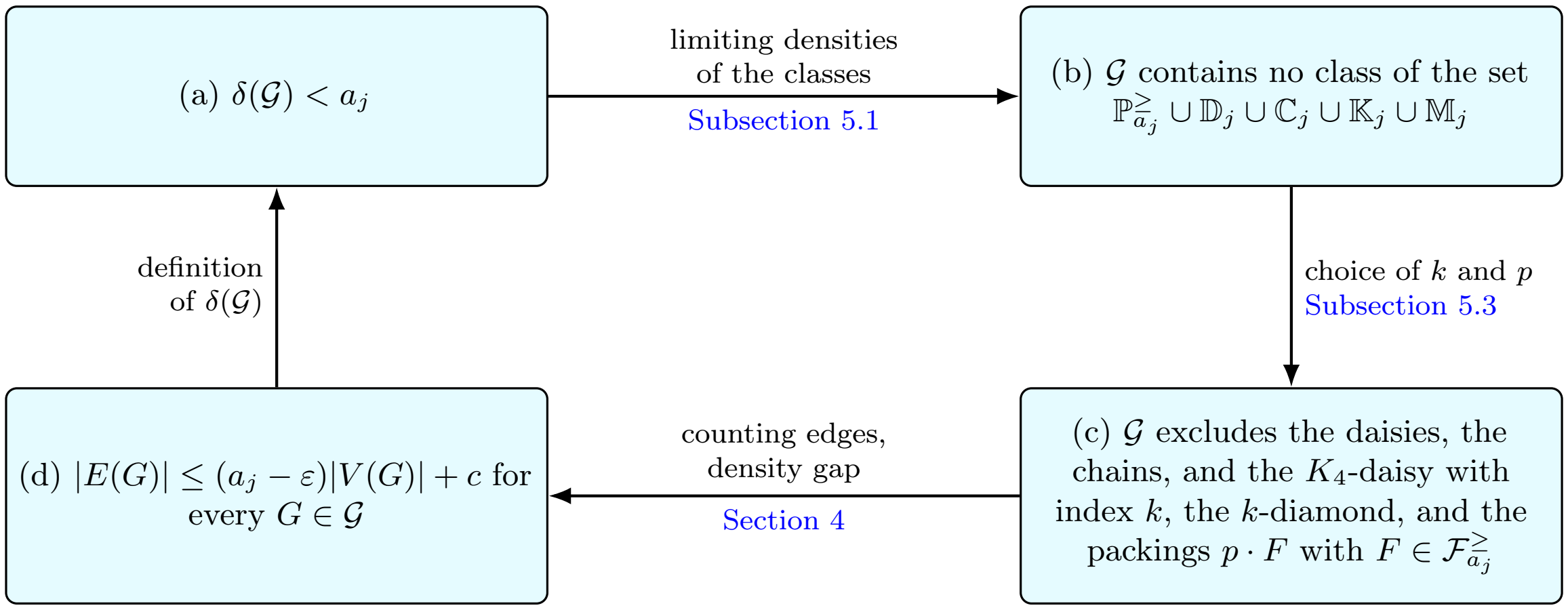
\begin{figure}[!htb]
\centering
\begin{tikzpicture}[every node/.append style={font=\small}]
\node[gbox,text width=5.0cm,minimum height=1.75cm] (a) at (0,0) {(a) $\delta(\Gcal)<a_j$};
\node[gbox,text width=5.0cm,minimum height=1.75cm] (b) at (9.9,0) {(b) $\Gcal$ contains no class of the set $\Pge{a_j}\cup\mathbb{D}_j\cup\mathbb{C}_j\cup\mathbb{K}_j\cup\mathbb{M}_j$};
\node[gbox,text width=5.0cm,minimum height=2.1cm] (c) at (9.9,-3.9) {(c) $\Gcal$ excludes the daisies, the chains, and the $K_4$-daisy with index~$k$, the $k$-diamond, and the packings $p\cdot F$ with $F\in\Fge{a_j}$};
\node[gbox,text width=5.0cm,minimum height=2.1cm] (d) at (0,-3.9) {(d) $|E(G)|\leq(a_j-\varepsilon)|V(G)|+c$ for every $G\in\Gcal$};
\draw[garrow] (a) -- node[above,align=center,font=\footnotesize] {limiting densities\\ of the classes} node[below,font=\footnotesize] {\cref{sec:densities-of-classes}} (b);
\draw[garrow] (b) -- node[right,align=left,font=\footnotesize] {choice of $k$ and $p$\\ \cref{subsec:clssification}} (c);
\draw[garrow] (c) -- node[above,align=center,font=\footnotesize] {counting edges,\\ density gap} node[below,font=\footnotesize] {\cref{sec:gap}} (d);
\draw[garrow] (d) -- node[left,align=right,font=\footnotesize] {definition\\ of $\delta(\Gcal)$} (a);
\end{tikzpicture}
\caption{The proof of \cref{thmA}.\textit{ii} for a minor-closed class $\Gcal$ and an integer $j\geq2$. Every arrow is an implication. The text at an arrow says how the implication is proved, and in which part of the paper.}
\label{fig_overview}
\end{figure}

\paragraph{The main equivalence.}
We explain the proof of part~\textit{ii} of \cref{thmA} for a fixed integer $j\geq2$. The proofs of the parts~\textit{i} and~\textit{iii} have the same structure. For every minor-closed class $\Gcal$, we prove
that the following four statements are equivalent; see \cref{fig_overview}. %
\begin{enumerate}[label=(\alph*)]
\item $\delta(\Gcal)<a_j$.
\item $\Gcal$ contains no class of the set $\Pge{a_j}\cup\mathbb{D}_j\cup\mathbb{C}_j\cup\mathbb{K}_j\cup\mathbb{M}_j$.
\item There are positive integers $k$ and $p$ such that $\Gcal$ excludes the daisies $\mathscr D_k(T,x)$ and the chains $\mathscr C_k(T;x,y)$ of all
$2$-trees $T\in\Tcal^2_{j+1}$, the daisy $\mathscr D_k(K_4,x)$, the $k$-diamond $\mathscr M_k$, and the graphs $p\cdot F$ with $F\in\Fge{a_j}$.
\item There are numbers $\varepsilon>0$ and $c$ such that $|E(G)|\leq(a_j-\varepsilon)|V(G)|+c$ for every graph $G\in\Gcal$.
\end{enumerate}

We describe the four implications.
\begin{itemize}
\item \emph{From \textnormal{(a)} to \textnormal{(b)}.} Every class of the set in (b) has limiting density at least $a_j$ (\cref{lem:densities}).
\item \emph{From \textnormal{(b)} to \textnormal{(c)}.} If $\Gcal$ does not contain the class of all minors of the members of a sequence, then some member of the sequence does not belong to $\Gcal$. The sets in (b) are finite, so we can choose the same number $k$ for all daisies and chains and for the $k$-diamond, and the same number $p$ for all graphs in $\Fge{a_j}$ (\cref{lem:generators}).
\item \emph{From \textnormal{(c)} to \textnormal{(d)}.} This is the main part of the proof, and it is the subject of \cref{sec:gap}. The result is \cref{thm:acc}. We give a sketch below.
\item \emph{From \textnormal{(d)} to \textnormal{(a)}.} We divide the inequality in (d) by $|V(G)|$, and we obtain $\delta(\Gcal)\leq a_j-\varepsilon$.
\end{itemize}
By (a) and (b), a minor-closed class violates the property $\delta(\Gcal)<a_j$ if and only if it contains a class of the set in (b). No class of this set contains another one (\cref{lem:antichain}), so the set is equal to $\cobs(\Clt{a_j})$. For part~\textit{i} of \cref{thmA}, we use $\Fgt r$ in the place of $\Fge{a_j}$, we do not exclude chains, and we replace $a_j-\varepsilon$ by $r$ (\cref{thm:nonstrict}).

\paragraph{From excluded graphs to a bound on the number of edges.}
We sketch the proof that (c) implies (d). Let $G$ be a graph in $\Gcal$.
\begin{enumerate}[label=\arabic*.]
\item \emph{We delete a small set of vertices.} The class $\Gcal$ excludes the graphs $p\cdot F$ with $F\in\Fge{a_j}$. By the Erd\H{o}s--P\'osa property of planar graphs (\cref{prop:EP}), there is a set $S\subseteq V(G)$ such that $G-S$
contains no graph of $\Fge{a_j}$ as a minor, and the size of $S$ is bounded by a number that does not depend on $G$.
\item \emph{We count the edges that have an endpoint in $S$.} If a component $Z$ of $G-S$ has only one neighbor $x$ in $S$, and if the graph induced by $V(Z)\cup\{x\}$ contains neither $K_4$ nor a $2$-tree of $\Tcal^2_{j+1}$ as a minor,
then the edges of $Z$ and the edges between $x$ and $Z$ are together at most $a_{j-1}|V(Z)|$. The number of the other components that have a neighbor in $S$ is bounded, because $\Gcal$ excludes daisies and a $k$-diamond, and each of them is joined to $S$ by a bounded number of edges (\cref{lem:attach}).
\item \emph{We bound the densities of the components of $G-S$.} A component of $G-S$ has density smaller than $a_j$. This is not enough for (d), because these densities could be arbitrarily close to $a_j$; the chains are an example. Here we use that $\Gcal$ excludes daisies and chains with large index. Let $H$ be a minor of a component that has the maximum density and, under this condition, the
minimum number of vertices and edges. The graph $H$ consists of a bounded number of pieces, because the pieces form a tree-like structure in which every branching gives a daisy and every long path gives a chain. So, the number of vertices of $H$ is at most a number $n_j(k)$ that depends only on $j$ and $k$. The density of $H$ is smaller than $a_j=\frac{2j-1}{j}$, and it is a fraction with denominator $|V(H)|\leq n_j(k)$. So, it is
at most $a_j-\frac1{j\cdot n_j(k)}$. This is the \emph{density gap} of \cref{lem:gap}.
\end{enumerate}

\paragraph{The sizes of the graphs in $\Fgt r$ and $\Fge r$.} %
The sets $\Fgt r$ and $\Fge r$ are finite by the Graph Minor Theorem, but this theorem gives no bound on the numbers of vertices of their members. We need such a bound to compute these sets. \cref{sec:plants-threshold} proves an explicit bound for $1\leq r<2$ (\cref{thm:bounds}). The proof uses the \emph{$2$-plants} of
McDiarmid and Przykucki \cite{McDiarmidP19On}. A $2$-plant is a graph that is obtained from $K_2$ by adding vertices one after the other, such that every new vertex is adjacent to at least two earlier vertices. For example, every $2$-tree is a $2$-plant. Let $a_{j-1}\leq r<a_j$, and let $F$ be a graph in $\Fgt r$ or in $\Fge r$. We show that every edge of $F$ lies in a $2$-plant with $j+1$ vertices or in a $2$-plant that has more edges than a $2$-tree with
the same number of vertices. This gives a lower bound on the number of edges of $F$. But $F$ is minor-minimal, so its number of edges is at most $r|V(F)|+1$. The two bounds together give an upper bound on $|V(F)|$. This upper bound is sufficient for the main theorems, but in general it is not attained. The exact maximum of $|V(F)|$ is determined in Appendix~\ref{sec:blocks} (\cref{thm:exact-size}). By definition, no proper minor of $F$ has density greater than $r$ if $F\in\Fgt r$, and no proper minor of $F$ has density at least $r$ if $F\in\Fge r$. The proof of \cref{thm:bounds} applies this property only to the deletion of one edge. The proof of \cref{thm:exact-size} covers the vertices of $F$ step by step with $2$-plants, and it applies this property also to the deletion of all vertices that are added in the last step.

\paragraph{The strict threshold two.} %
For part~\textit{iii} of \cref{thmA}, the numbers $a_j$ and the $2$-trees with $j+1$ vertices are replaced as follows. If $\Gcal$ excludes a $K_4$-daisy and a $K_4$-chain, then the number of disjoint minors $K_4$ in a connected graph of $\Gcal$ is bounded (\cref{two:lem:connect}). So, after the deletion of a set of bounded size, no $K_4$-minor remains. If
$\Gcal$ also excludes a $k$-diamond and a fan, then the $2$-trees in $\Gcal$ have bounded size, and the graphs without a $K_4$-minor in $\Gcal$ have density at most $2-\varepsilon$ for some $\varepsilon>0$ (\cref{two:lem:2tree}). The edges are then counted as in step~2 above (\cref{twoalg:lem:cutoff}).

\paragraph{The algorithms.}
Let $\Gcal=\excl(\Zcal)$. A minor-closed class $\Lcal$ is contained in $\Gcal$ if and only if no graph of $\Zcal$ belongs to $\Lcal$. So, we can decide whether $\delta(\Gcal)\leq r$ as follows: for every class $\Lcal\in\cobs(\Cle r)$, we test whether some graph of $\Zcal$ belongs to $\Lcal$. We compute $\delta(\Gcal)$ in the case $1\leq\delta(\Gcal)<2$ as follows. First, we find the index $j$ with
$a_{j-1}\leq\delta(\Gcal)<a_j$. By (c) and (d), the limiting density of $\Gcal$ is at most $a_j-\varepsilon$ for a number $\varepsilon>0$ that we can compute from $\Zcal$. The interval $[a_{j-1},a_j-\varepsilon]$ contains only finitely many elements of $\Lbbb$, and we find $\delta(\Gcal)$ among them by a binary search.

\paragraph{Structure of the paper.}
\cref{sec:prelim} contains the definitions, the known facts, and a criterion for class obstruction sets; \cref{tab:notation} contains the notation. \cref{sec:plants-threshold} bounds the sizes of the graphs in $\Fgt r$ and $\Fge r$. \cref{sec:gap} proves that (c) implies (d) in all three cases. \cref{sec:main} proves
\cref{thmA}, and it contains the smallest cases, all real thresholds, and the extremal function. \cref{sec:algo} contains the algorithms and proves the three parts of \cref{thm:algorithms}. \cref{sec:conclusion} contains concluding remarks.

There are five appendices. Appendix~\ref{app:daisy-chain-bounds} bounds the numbers of vertices of the graph obstructions of the classes in \cref{thmA}, and it determines the graph obstructions of
the $K_4$-chain class, of the class $\Mcal$, and of the class $\Fan$. Appendix~\ref{sec:density-two} determines the twenty graphs in $\Fge2$. Appendix~\ref{sec:estimates} bounds the numbers of rooted $2$-trees and the constants of the density gap. Appendix~\ref{sec:blocks} describes the graphs in $\Fgt r$ and $\Fge r$ by their blocks, and it determines their maximum size. Appendix~\ref{sec:identities} contains bounds for the graphs in $\Fgt r$ and $\Fge{a_j}$ that depend on the density of the graph. The proofs of the main theorems do not need the last two appendices.

\section{Definitions and preliminary results}
\label{sec:prelim}

This section fixes the notation, defines the parametric graphs of the paper, and
recalls the known facts on limiting densities. It also proves three facts that all later
sections use: a criterion for class obstruction sets (\cref{lem:template}), the fact that every
$2$-connected minor of a graph is a minor of one of its blocks (\cref{cor:localize}), and the
fact that every minor model in a connected graph extends to a minor model that uses all vertices
(\cref{obs:spanning}). \cref{tab:notation}, at the end of this section, contains the main notation of the paper, and its last column
shows where each symbol is defined or first used.
All graphs are non-empty unless stated otherwise. A deletion may produce
the empty graph, but the density of the empty graph is never used.

\subsection{Basic concepts on graphs}

We write $\Nbbb$ for the set of non-negative integers and
$\Nbbb_{\geq n}=\{x\in \Nbbb\mid x\geq n\}$. For
$p\in\Nbbb_{\geq 1}$, we write $[p]=\{1, \dots, p\}$.
For concepts on graphs that are not defined here, we
adopt the notation of \cite{diestel}.

For a graph $G$, we write $V(G)$ and $E(G)$ for the sets of its vertices and edges, and we set
$n(G)=|V(G)|$ and $m(G)=|E(G)|$. A graph $G$ is
\emph{non-empty} if $n(G)\geq 1$. The \emph{density} of a non-empty graph $G$ is
$d(G)=m(G)/n(G)$. We write $K_t$, $P_t$,
and $C_t$ for the complete graph, the path, and the cycle on $t$ vertices,
respectively, and $K_{p,q}$ for the complete bipartite graph whose two parts have $p$ and $q$
vertices. The \emph{diamond} is the graph obtained from $K_4$ by deleting one edge. The \emph{bow tie} is the graph that consists of two triangles with exactly one common vertex.
For a graph $G$, we write $k\cdot G$ for the disjoint union of $k$ copies of
$G$. The \emph{apex extension} $G\ap$ of $G$ is the graph obtained from $G$ by adding
a new vertex that is adjacent to every vertex of $G$.

\paragraph{Minors.}
We say that a graph $G$ \emph{contains} a graph $H$ as a \emph{minor}
if there exists a collection $\Xcal=\{X_v\mid v\in V(H)\}$ of pairwise disjoint, non-empty, connected vertex sets of $G$, called \emph{branch sets}, such that for every edge $vu\in E(H)$ the set $X_{v}\cup X_{u}$ is connected in $G$.
We call $\Xcal$ a \emph{minor model of $H$} in $G$, and we write $H\leq G$
if $H$ is a minor of $G$. The minor $H$ is \emph{proper} if
$H\not\cong G$. In this case, $n(H)+m(H)<n(G)+m(G)$.

A graph $G$ \emph{excludes} $H$ if $H\not\leq G$, and a graph class \emph{excludes} $H$ if every graph in the class excludes $H$. So, a minor-closed class excludes $H$ if and only if $H$ does not belong to the class. Given a set of graphs $\Hcal$, we denote by $\excl(\Hcal)$ the class
of all graphs that exclude every graph in $\Hcal$.

Given $X \subseteq V(G)$, we call a minor model of $H$ in $G$ an \emph{$X$-minor model} if every branch set contains at least one vertex of $X$, and we say that $H$ is an \emph{$X$-minor} of $G$ if such a minor model exists. If $\{X_v\mid v\in V(H)\}$ is a minor model of $H$ in $G$ and $g\in X_h$, we say that $g$ is
\emph{represented at} $h$. For rooted graphs $(H,h)$ and $(G,g)$, a \emph{rooted minor model} of
$(H,h)$ in $(G,g)$ is a minor model of $H$ in $G$ in which $g$ is represented at $h$. If $G$ has two
distinct specified vertices $g_1$ and $g_2$, called its \emph{terminals}, and $h_1,h_2\in V(H)$, a minor
model of $H$ in $G$ \emph{with $g_1$ represented at $h_1$ and $g_2$ represented at $h_2$} is a minor model with
$g_1\in X_{h_1}$ and $g_2\in X_{h_2}$. The case $h_1=h_2$ is allowed; in this case, the set $X_{h_1}$ contains both
terminals.

A minor model $\{X_v\mid v\in V(H)\}$ of $H$ in $G$ is \emph{spanning} if every vertex of $G$ belongs to a branch set, that is, if the branch sets form a partition of $V(G)$.

\begin{observation}\label{obs:spanning}
If $G$ is a connected graph and $\{X_v\mid v\in V(H)\}$ is a minor model of a graph $H$ in $G$, then
there is a spanning minor model $\{Y_v\mid v\in V(H)\}$ of $H$ in $G$ with $X_v\subseteq Y_v$ for
every $v\in V(H)$.
\end{observation}

\begin{proof}
Suppose that some vertex of $G$ belongs to no branch set. As $G$ is connected and $H$ is non-empty,
there is an edge $wx$ of $G$ such that $w$ belongs to no branch set and $x$ belongs to the
branch set $X_v$ of some $v\in V(H)$. We replace $X_v$ by $X_v\cup\{w\}$. The new set is connected, the branch sets
are still pairwise disjoint, and the union of any two sets that belong to adjacent vertices of $H$
is still connected. So, we obtain a minor model of $H$ in $G$ whose
branch sets contain one more vertex. We repeat this step until every vertex of $G$ belongs to a branch set.
\end{proof}

\paragraph{Blocks.}
A graph is \emph{$2$-connected} if it is connected, has at least three vertices, and has no
cut vertex. A \emph{block} of a graph $G$ is a maximal connected subgraph with no cut vertex of its own. Thus, every block is either $2$-connected, or a bridge together with its endpoints, or an isolated vertex. The \emph{block-cut tree} of a connected
graph $G$ has one node for each block and one node for each cut vertex.
A block node is adjacent to a cut-vertex node if and only if the cut vertex
belongs to the block. A block is a \emph{leaf block} if it is a leaf of the block-cut tree.
We write $\mathsf{cc}(G)$ for the number of connected
components of $G$. A \emph{linear forest} is a disjoint union of paths,
where a path may consist of one vertex. A \emph{vertex cover} of $G$ is a set of vertices
that contains an endpoint of every edge of $G$.

\paragraph{Tree decompositions.}
A \emph{tree decomposition} of a graph $G$ is a pair $(T,\mathcal{B})$, where $T$ is a tree and $\mathcal{B}=\{B_t\mid t\in V(T)\}$ is a family of vertex subsets of $G$, called \emph{bags}, such that:
(i)~$\bigcup_{t\in V(T)} B_t = V(G)$;
(ii)~for every edge $uv\in E(G)$, there exists $t\in V(T)$ with $\{u,v\}\subseteq B_t$; and
(iii)~for every vertex $v\in V(G)$, the set $\{t\in V(T)\mid v\in B_t\}$ induces a connected subtree of $T$.
The \emph{width} of a tree decomposition $(T,\mathcal{B})$ is $\max_{t\in V(T)} |B_t|-1$, and the \emph{treewidth} of $G$ is the minimum width of a tree decomposition of $G$. If $T$ is a path, then $(T,\mathcal{B})$ is a \emph{path decomposition}, and the minimum width of a path decomposition of $G$ is the \emph{pathwidth} of $G$.
We use the following two standard facts \cite{diestel}:
\begin{enumerate}[label=(F\arabic*)]
\item\label{F1} every $K_4$-minor-free graph with $t\geq 2$ vertices has at most
$2t-3$ edges, and
\item\label{F2} every graph of treewidth at most three with $t\geq 3$ vertices
has at most $3t-6$ edges.
\end{enumerate}

\subsection{Obstructions and parametric graphs}

For a minor-closed graph class $\Lcal$, we write $\obs(\Lcal)$ for the set of the graphs outside
$\Lcal$ all of whose proper minors belong to $\Lcal$, and we call the members of $\obs(\Lcal)$ the
\emph{graph obstructions} of $\Lcal$.
The Graph Minor Theorem \cite{RobertsonS04XX} implies that the
set $\obs(\Lcal)$ is finite and that $\Lcal=\excl(\obs(\Lcal))$.
The members of $\obs(\Lcal)$ are graphs, while the members of the class obstruction set
$\cobs(\Cbbb)$ of a class property $\Cbbb$, defined in \cref{sec:cobs-intro}, are graph classes.

A \emph{parametric graph} is a sequence
$\mathscr{G}=\lin{\mathscr{G}_{k}}_{k\in\Nbbb_{\geq 1}}$ of graphs that is
\emph{minor-monotone}, that is, $\mathscr{G}_{k}\leq \mathscr{G}_{k+1}$ for every
$k\in\Nbbb_{\geq 1}$. We write $\mathscr{G}\down$ for the class of
all minors of the graphs $\mathscr{G}_{k}$, and we call $\mathscr{G}\down$ the \emph{minor-closure} of $\mathscr{G}$. For more on parametric graphs
and their relation to class properties, see \cite{paul2023graph}.

\begin{observation}\label{obs:param}
Let $\mathscr{G}=\lin{\mathscr{G}_k}_{k\in\Nbbb_{\geq 1}}$ be a parametric graph and let
$\Gcal$ be a minor-closed class. We have $\mathscr{G}\down\subseteq\Gcal$
if and only if $\mathscr{G}_k\in\Gcal$ for every $k\in\Nbbb_{\geq 1}$. If $\mathscr{G}\down\not\subseteq\Gcal$, then there is some $k_0\in\Nbbb_{\geq 1}$
such that $\Gcal$ excludes $\mathscr{G}_k$ for every $k\geq k_0$.
\end{observation}

\begin{proof}
The first statement holds because $\Gcal$ is minor-closed. For the second statement, let $k_0$ be
an integer with $\mathscr{G}_{k_0}\notin\Gcal$. If $k\geq k_0$, then $\mathscr{G}_{k_0}\leq\mathscr{G}_k$,
and therefore $\mathscr{G}_k\notin\Gcal$.
\end{proof}

The parametric graphs and the graph classes of this paper are the following; see \cref{fig_families}.
\begin{itemize}
\item \emph{Packings.} For a connected graph $F$, the \emph{$k$-packing} of $F$ is the graph $\mathscr{P}^F_k=k\cdot F$. We set
$\mathscr{P}^F=\lin{\mathscr{P}^F_k}_{k\in\Nbbb_{\geq 1}}$ and $\Gcal^F=\mathscr{P}^F\down$.
\item \emph{Daisies.} For a connected graph $B$ and a vertex $x\in V(B)$, the graph $\mathscr{D}_k(B,x)$ is
obtained from $k\cdot B$ by identifying the $k$ copies of $x$ into one
vertex, called the \emph{center}; the copies of $B$ are the \emph{petals}. We set
$\mathscr{D}(B,x)=\lin{\mathscr{D}_k(B,x)}_{k\in\Nbbb_{\geq 1}}$ and
$\Dcal(B,x)=\mathscr{D}(B,x)\down$.
\item \emph{Chains.} For a connected graph $B$ and two distinct vertices $x,y\in V(B)$, the graph
$\mathscr{C}_k(B;x,y)$ is obtained from $k\cdot B$ by identifying, for every $i\in[k-1]$,
the copy of $y$ in the $i$-th copy of $B$ with the copy of $x$ in the $(i+1)$-th
copy of $B$. The $k+1$ vertices that are copies of $x$ or $y$ are the \emph{terminals}. We set $\mathscr{C}(B;x,y)=\lin{\mathscr{C}_k(B;x,y)}_{k\in\Nbbb_{\geq 1}}$ and
$\Ccal(B;x,y)=\mathscr{C}(B;x,y)\down$.
\item \emph{$k$-diamonds.} The \emph{$k$-diamond} is the graph $\mathscr{M}_k=((\mathscr{P}^{K_1}_k)\ap)\ap$. It consists of an
edge, called the \emph{spine}, and of $k$ further
vertices, each of which is adjacent to both endpoints of the spine. For example, $\mathscr{M}_1$ is the triangle, and $\mathscr{M}_2$ is the diamond. The graph $\mathscr{M}_k$ contains $K_{2,k}$ as a spanning subgraph
and is a minor of $K_{2,k+1}$. We set $\Mcal=\lin{\mathscr{M}_k}_{k\in\Nbbb_{\geq 1}}\down$.
\item \emph{Fans.} The \emph{fan} on $k+1$ vertices is the graph $\mathscr{F}_k=P_k\ap$, and we set
$\Fan=\lin{\mathscr{F}_k}_{k\in\Nbbb_{\geq 1}}\down$.
\item \emph{$K_4$-daisies and $K_4$-chains.} We set $\Dcal(K_4)=\Dcal(K_4,x)$ and
$\Ccal(K_4)=\Ccal(K_4;x,y)$. As the automorphism group of $K_4$ is transitive
on ordered pairs of distinct vertices, these two classes do not depend on
the choice of $x$ and $y$. We write $\mathscr{D}_k(K_4)$ and $\mathscr{C}_k(K_4)$ for the graphs
in these daisy and chain sequences.
\end{itemize}
For example, if $B=K_2$, then $\mathscr{D}_k(K_2,x)$ is the star $K_{1,k}$, and
$\mathscr{C}_k(K_2;x,y)$ is the path $P_{k+1}$. We set $\mathscr{S}=\lin{K_{1,k}}_{k\in\Nbbb_{\geq 1}}$ and $\mathscr{P}=\lin{P_k}_{k\in\Nbbb_{\geq 1}}$. So,
$\Gcal^2=\Dcal(K_2,x)=\mathscr{S}\down$ and $\Gcal^3=\Ccal(K_2;x,y)=\mathscr{P}\down$. If $B=K_3$, then the ordered pairs of distinct vertices of $B$ are equivalent
under the automorphisms of $B$, and we have one daisy class $\Dcal=\Dcal(K_3,x)$ and one chain class $\Ccal=\Ccal(K_3;x,y)$. The
$k$-daisy $\mathscr{D}_k=\mathscr{D}_k(K_3,x)$ and the $k$-chain $\mathscr{C}_k=\mathscr{C}_k(K_3;x,y)$ consist of $k$ triangles, and $\mathscr{D}_k=(\mathscr{P}^{K_2}_k)\ap$.

If two rooted graphs $(B,x)$ and $(B',x')$ are isomorphic, then $\Dcal(B,x)=\Dcal(B',x')$.
A chain can be read from its last copy to its first copy, so $\Ccal(B;x,y)=\Ccal(B;y,x)$. If an automorphism of $B$
maps $\{x,y\}$ to $\{x',y'\}$, then $\Ccal(B;x,y)=\Ccal(B;x',y')$.

\subsection{Densities and limiting densities}

A non-empty graph $G$ is \emph{strictly minor-balanced} if every non-empty
proper minor of $G$ has density strictly smaller than $d(G)$. Every strictly minor-balanced graph $G$ is connected: otherwise, a connected component of $G$ of maximum density would be a non-empty proper minor of $G$ with density at least $d(G)$.
The following proposition collects the known facts on limiting densities that we use.

\begin{proposition}\label{prop:facts}
The following hold.
\begin{enumerate}[label=\textit{\roman*.}, ref=Proposition~\theproposition.\roman*]
\item\label{fact_exists} For every infinite proper minor-closed class $\Gcal$, the limit defining
$\delta(\Gcal)$ exists \cite[Lemma~17]{Eppstein10Densities}, and it is rational \cite{KapadiaN20Densities}.
\item\label{fact_closed} $\Lbbb$ is closed and well-ordered \cite[Theorem~1]{McDiarmidP19On}.
\item\label{fact_acc} The accumulation points of $\Lbbb$ in $[0,2)$ are exactly the numbers
$a_j=2-\frac{1}{j}$, $j\in\Nbbb_{\geq 1}$ \cite[Theorem~5]{McDiarmidP19On}.
\item\label{fact_values} $\Lbbb\cap[0,1)=\{\frac{t-1}{t}\mid t\in\Nbbb_{\geq 1}\}$, and for every $k\in\Nbbb_{\geq 2}$,
$\Lbbb\cap[a_{k-1},a_k)$ is given by \eqref{eq_MP} \cite[Theorems~3 and~4]{McDiarmidP19On}. In particular,
$\Lbbb\cap[0,2)\subseteq\Qbbb$.
\item\label{fact_small} If $\liminf_{n\to\infty}\ex(\Gcal,n)/n<1$ for an infinite minor-closed class
$\Gcal$, then $\ex(\Gcal,n)=\frac{t-1}{t}\cdot n+\Ocal(1)$ for some
$t\in\Nbbb_{\geq 1}$ \cite[Proposition~8]{McDiarmidP19On}.
\end{enumerate}
\end{proposition}

\subsection{A criterion for class obstruction sets}

We determine every class obstruction set of this paper by checking the three conditions of the
following lemma.

\begin{lemma}\label{lem:template}
If $\Cbbb$ is a class property and $\Obbb$ is a set of
minor-closed classes such that
\begin{enumerate}[label=\textit{\roman*.}]
\item no member of $\Obbb$ belongs to $\Cbbb$,
\item every minor-closed class that does not belong to $\Cbbb$ contains a member of
$\Obbb$, and
\item the members of $\Obbb$ are pairwise $\subseteq$-incomparable,
\end{enumerate}
then $\cobs(\Cbbb)=\Obbb$.
\end{lemma}

\begin{proof}
Let $\Lcal\in\Obbb$. By condition~\textit{i}, we have $\Lcal\notin\Cbbb$. We show that
$\Lcal$ is inclusion-minimal with this property. Suppose, for a contradiction, that some
minor-closed class $\Gcal'\subsetneq\Lcal$ satisfies
$\Gcal'\notin\Cbbb$. By condition~\textit{ii}, there is some $\Lcal'\in\Obbb$ with $\Lcal'\subseteq\Gcal'$. So,
$\Lcal'\subseteq\Gcal'\subsetneq\Lcal$. Therefore, $\Lcal'$ and $\Lcal$ are two different members of $\Obbb$
with $\Lcal'\subseteq\Lcal$, which contradicts condition~\textit{iii}. Hence,
$\Lcal\in\cobs(\Cbbb)$.

Conversely, let $\Gcal'\in\cobs(\Cbbb)$. By condition~\textit{ii}, the class $\Gcal'$ contains some $\Lcal\in\Obbb$. As $\Lcal\notin\Cbbb$, the minimality of $\Gcal'$
implies that $\Gcal'=\Lcal$.
\end{proof}

\subsection{2-connected minors lie in blocks}

\begin{figure}[!htb]
\centering
\begin{tikzpicture}
\newcommand{\locgraph}{%
  \coordinate (c) at (0,0); \coordinate (p1) at (0.95,0.75); \coordinate (p2) at (2.05,0.75);
  \coordinate (p3) at (2.05,-0.75); \coordinate (p4) at (0.95,-0.75);
  \coordinate (o1) at (-0.95,0.6); \coordinate (o2) at (-0.95,-0.6); \coordinate (o3) at (-1.9,0.6);
  \coordinate (r1) at (3.0,1.05);
  \draw[greg light] (1.15,0) ellipse (1.6cm and 1.25cm);}
\newcommand{\locedges}{%
  \draw[ge] (c) -- (p1) -- (p2) -- (p3) -- (p4) -- (c) (p1) -- (p4);
  \draw[ge] (c) -- (o1) -- (o2) -- (c) (o1) -- (o3) (p2) -- (r1);
  \foreach \p in {p1,p2,p3,p4,o1,o2,o3,r1} \node[gv] at (\p) {};
  \node[gv ann] at (c) {};}
\begin{scope}
  \locgraph
  \draw[bset=figOrange] (c) -- (o1) -- (o2) -- cycle;
  \draw[bset=figYellow] (p1) -- (p2) -- (r1);
  \draw[bset=figPink] (p4) -- (p3);
  \locedges
  \node[flabel] at (-1.25,-0.95) {$X_z$}; \node[flabel] at (3.05,0.62) {$X_v$}; \node[flabel] at (1.5,-0.42) {$X_w$};
  \node[flabel] at (0.05,0.3) {$c$}; \node[flabel] at (2.35,-1.2) {$Q$};
  \node[fpanel] at (0.5,-1.8) {(a)};
\end{scope}
\begin{scope}[xshift=6.6cm]
  \locgraph
  \node[bdot=figOrange] at (c) {};
  \draw[bset=figYellow] (p1) -- (p2);
  \draw[bset=figPink] (p4) -- (p3);
  \locedges
  \node[flabel] at (0.0,-0.42) {$X_z'$}; \node[flabel] at (1.5,0.4) {$X_v'$}; \node[flabel] at (1.5,-0.42) {$X_w'$};
  \node[flabel] at (0.05,0.3) {$c$}; \node[flabel] at (2.35,-1.2) {$Q$};
  \node[fpanel] at (0.5,-1.8) {(b)};
\end{scope}
\end{tikzpicture}
\caption{\cref{lem:localize} for $H=K_3$. (a) A minor model of $K_3$ in a graph with four blocks. The branch
set $X_z$ (orange) contains the cut vertex $c$ (magenta) and two vertices outside the block $Q$ (light blue region). The
branch set $X_v$ (yellow) contains one vertex outside $Q$, and the branch set $X_w$ (pink) is contained in $V(Q)$. (b) The sets
$X'_z=X_z\cap V(Q)$, $X'_v=X_v\cap V(Q)$, and $X'_w=X_w\cap V(Q)$ form a minor model of $K_3$ in $Q$.}
\label{fig_localize}
\end{figure}
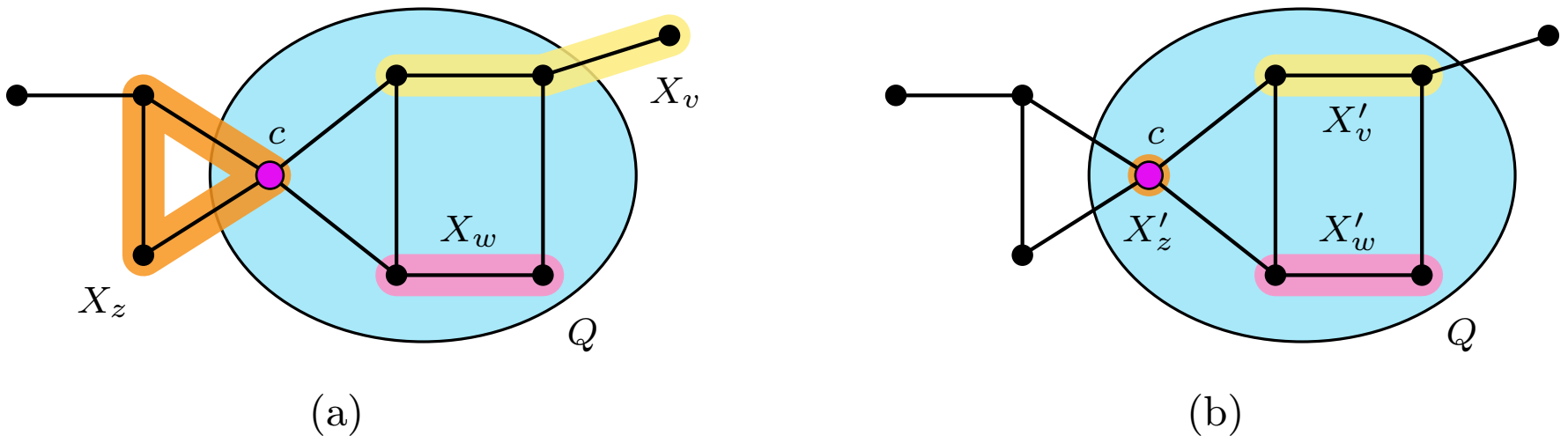

A minor model of a $2$-connected graph can use vertices of several blocks of $G$. The next
observation says that $G$ has a block $Q$ with the following property: if we keep only the vertices of $Q$, then we still have a minor
model; see \cref{fig_localize}.

\begin{observation}\label{lem:localize}
If $H$ is a $2$-connected graph and $\{X_v\mid v\in V(H)\}$ is a minor model of $H$
in a graph $G$, then there is a block $Q$ of $G$ such that
$\{X_v\cap V(Q)\mid v\in V(H)\}$ is a minor model of $H$ in $Q$.
\end{observation}

\begin{proof}
We use induction on $n(G)$. Since $H$ is connected, the union of the branch sets is connected in $G$. So, all branch sets are contained in one connected component of $G$. If $G$ is not connected, the statement follows from the induction hypothesis for this component, because the blocks of a component of $G$ are blocks of $G$. So, we may assume that
$G$ is connected. If $G$ has no cut vertex, then $G$ is its only block, and the statement holds for $Q=G$. So, we may assume that $G$ has a cut vertex $c$.

\emph{All branch sets, except possibly one, are contained in the same component $C$ of $G-c$.}
If $c$ belongs to no branch set, then the union of the branch sets is a connected set of $G-c$, and it is therefore contained in one component $C$ of $G-c$. Suppose that $c\in X_z$ for some $z\in V(H)$. As $H$ is $2$-connected, the graph $H-z$ is connected, so the union of the branch sets other than $X_z$ is a connected set of $G-c$, and it is contained in one component
$C$ of $G-c$.

\emph{Restriction to $G_1=G[V(C)\cup\{c\}]$.} We claim that the sets $X_v\cap V(G_1)$, for $v\in V(H)$, form a minor model of $H$ in $G_1$. If $c$ belongs to no branch set, then all branch sets are contained in $V(C)$, and the claim holds. Suppose that $c\in X_z$. Only the set $X_z$ can contain vertices outside $G_1$. The set
$X_z\cap V(G_1)$ is connected: it contains $c$, and a path of $G[X_z]$ between two vertices of $G_1$ that leaves
$G_1$ would have to contain $c$ twice, because the vertices outside $G_1$ belong to other components of $G-c$. The other branch sets are contained in $V(C)$, so every edge of $G$ between $X_z$ and another branch set has both endpoints in $G_1$. This proves the claim.

As $c$ is a cut vertex, $n(G_1)<n(G)$. By the induction hypothesis for $G_1$, there is a
block $Q$ of $G_1$ such that the sets $X_v\cap V(Q)$ form a minor model of $H$ in $Q$. It remains to show that $Q$ is a block of $G$. The graph $Q$ has at least $n(H)\geq 3$ vertices, so $Q$ is $2$-connected. A $2$-connected subgraph of $G$ that contains $Q$ cannot contain a vertex outside
$G_1$, because every path of $G$ from such a vertex to a vertex of $C$ contains $c$. Hence, $Q$ is a block of $G$. %
\end{proof}

\begin{corollary}\label{cor:localize}
Every $2$-connected minor of a graph $G$ is a minor of some block of $G$. In
particular, if all blocks of $G$ have at most $h$ vertices and $H$ is a minor of $G$, then every
block of $H$ with at least three vertices has at most $h$
vertices. %
\end{corollary}

\begin{proof}
The first statement follows from \cref{lem:localize}. For the second statement, let $B$ be a block of $H$ with at least three
vertices. The graph $B$ is $2$-connected, and it is a minor of $G$, because $B$ is a subgraph of $H$. By the first statement, $B$ is a
minor of a block $Q$ of $G$. Hence, $n(B)\leq n(Q)\leq h$. The graph $H$ itself is not
required to be a minor of one block of $G$; only its blocks are.
\end{proof}

\subsection{Two results from other papers}

The proofs of \cref{sec:gap} use two results from other papers. The first result finds a path or a star
as an $X$-minor if the set $X$ is large. The second result is the Erd\H{o}s--P\'osa property for planar minors.

\begin{proposition}[{\hspace{1sp}\cite[Lemma~2.3]{KominatosMT26Obstructions}}]\label{lem:pathstar}
Let $G$ be a connected graph, $X\subseteq V(G)$, and $h\in\Nbbb_{\geq 1}$. If
$|X|>h^2$, then $G$ contains $P_h$ or $K_{1,h}$ as an $X$-minor.
\end{proposition}

\noindent The statement in \cite{KominatosMT26Obstructions} does not say that $G$ is
connected. Its proof uses a spanning tree of $G$, and the edgeless graph $G$ with more than $h^2$ vertices and
$X=V(G)$ shows that this hypothesis is needed if $h\geq 2$.

\begin{proposition}[{\hspace{1sp}\cite{RobertsonS86GMV}}]\label{prop:EP}
Let $\Rcal$ be a finite set of connected graphs that contains a planar
graph. There is a function $f_{\Rcal}\colon\Nbbb_{\geq 1}\to\Nbbb$ such that, for every $t\in\Nbbb_{\geq 1}$, every graph
$G$ either contains $t$ pairwise vertex-disjoint connected subgraphs, each of which
contains a graph of $\Rcal$ as a minor, or contains a set $S$ of at most $f_{\Rcal}(t)$ vertices
such that $G-S$ excludes every graph in $\Rcal$.
\end{proposition}

\noindent \cref{prop:EP} is formulated here as in
\cite[Proposition~2.4]{KominatosMT26Obstructions}; see \cite{CamesVBat2019TightEP} for
optimal bounds. For the strict threshold $a_j$ and for the non-strict thresholds, we use only the
existence of $f_{\Rcal}$. For the algorithm at the strict threshold two, we need a computable bound for the
planar graph $K_4$, which is given in
\cref{sec:endpoint-constants}.

\begin{table}[p]
\centering\footnotesize
\begin{tabular}{@{}p{3.95cm}p{8.35cm}p{2.4cm}@{}}
\toprule
Notation & Meaning & See\\
\midrule
\multicolumn{3}{@{}l}{\emph{Graphs and graph classes}}\\
$n(G)$, $m(G)$, $d(G)$ & Number of vertices, number of edges, and density of $G$ & \cref{sec:prelim}\\
$k\cdot G$, $G\ap$ & Disjoint union of $k$ copies of $G$; apex extension of $G$ & \cref{sec:prelim}\\
$\obs(\Lcal)$, $\excl(\Zcal)$ & Set of the graph obstructions of $\Lcal$; class of the graphs that exclude every graph in $\Zcal$ & \cref{sec:prelim}\\
$\mathscr P^F_k$, $\Gcal^F$ & The $k$-packing $k\cdot F$ of $F$; packing class & \cref{sec:results}\\
$\mathscr D_k(B,x)$, $\Dcal(B,x)$ & Daisy with $k$ petals; daisy class & \cref{sec:results}\\
$\mathscr C_k(B;x,y)$, $\Ccal(B;x,y)$ & Chain of $k$ copies of $B$; chain class & \cref{sec:results}\\
$\mathscr D_k$, $\Dcal$, $\mathscr C_k$, $\Ccal$ & Daisy and chain of $k$ triangles, with their classes: the case $B=K_3$ & \cref{sec:results}\\
$\Gcal^1$, $\Gcal^2$, $\Gcal^3$ & Packing class of $K_3$; class of the minors of stars; class of the minors of paths & \cref{sec:results}\\
$\mathscr M_k$, $\Mcal$ & The $k$-diamond; class of the minors of the $k$-diamonds & \cref{sec:results}\\
$\mathscr F_k$, $\Fan$ & Fan with $k+1$ vertices; class of the minors of fans & \cref{sec:results}\\
$\Tcal_b$, $\Tcal^2_b$ & Set of the trees and set of the $2$-trees with $b$ vertices, up to isomorphism & \cref{sec:results}\\
$\Acal$, $\mathbb A$ & The set $\Fge{\nicefrac32}$, which has $30$ members, and the set $\Pge{\nicefrac32}$ & \cref{sec:results}\\
$2^=$-plant, $2^+$-plant & A $2$-plant on $t$ vertices with $2t-3$ edges, or with at least $2t-2$ edges & \cref{sec:plants}\\
\midrule
\multicolumn{3}{@{}l}{\emph{Densities and class properties}}\\
$\ex(\Gcal,n)$, $\delta(\Gcal)$ & Maximum number of edges of a graph in $\Gcal$ with $n$ vertices; limiting density of $\Gcal$ & \cref{sec:intro}\\
$\Lbbb$ & Set of the limiting densities of all infinite proper minor-closed classes & \cref{sec:intro}\\
$a_j$ & The number $2-\frac1j$ for $j\geq1$, and $a_0=0$; the numbers $a_1,a_2,\dots$ are the accumulation points of $\Lbbb$ below two & \cref{sec:intro}\\
$\Cle r$, $\Clt r$, $\cobs(\Cbbb)$ & Properties $\delta(\Gcal)\leq r$ and $\delta(\Gcal)<r$; class obstruction set & \cref{sec:cobs-intro}\\
$\Fge r$, $\Fgt r$ & Sets of the minor-minimal graphs of density $\geq r$, and $>r$ & \cref{sec:threshold}\\
$\Pge r$, $\Pgt r$ & Sets of the packing classes of the graphs in $\Fge r$ and in $\Fgt r$ & \cref{sec:results}\\
$\mathbb{D}_j$, $\mathbb{C}_j$, $\mathbb{K}_j$, $\mathbb{M}_j$ & Sets of the class obstructions that are not packing classes: daisy classes and chain classes of $2$-trees, $\Dcal(K_4)$, and $\Mcal$ & \cref{sec:results}\\
$k(r)$, $v(r)$, $v_{\geq}(r)$, $v_>(r)$ & The integer $k$ with $a_{k-1}\leq r<a_k$, and the numbers that bound the sizes of the graphs in $\Fge r$ and $\Fgt r$ & \cref{sec:threshold}\\
$\exc_r(G)$, $\loss_r(B)$ & The $r$-excess and the $r$-loss of a connected graph & \cref{sec:block-criterion}\\
$w(r)$, $b_{\geq}(r)$, $b_>(r)$ & Numbers in the formulas for the maximum sizes of these graphs & \cref{sec:exact-size}\\
\midrule
\multicolumn{3}{@{}l}{\emph{Constants of the density gaps}}\\
$r_j$, $t_j$ & Numbers of the $2$-trees with $j+1$ vertices and with one specified vertex, or with an ordered pair of specified vertices & \cref{sec:gap}\\
$\ell_j$ & The number $\lceil(2j-1)/3\rceil-1$ of copies of $K_4$ & \cref{obs:K4blocks}\\
$\Dcal_{j,k}$, $\Ccal_{j,k}$, $\Ycal_{j,k}$ & Sets of the $k$-daisies and of the $k$-chains of the $2$-trees in $\Tcal^2_{j+1}$; the set $\Dcal_{j,k}\cup\{\mathscr D_k(K_4),\mathscr M_k\}$ & \cref{sec:gap}\\
$b_j(k)$, $n_j(k)$, $g_j(k)$ & Bound on the number of blocks, and the numbers that define the density gap $a_j-g_j(k)=\frac{1}{j\cdot n_j(k)}$ & \cref{lem:planttree},\newline \cref{lem:gap}\\
$c_j(s,k)$, $e_j(s,k)$ & Bounds on the number of rich components, and on the number of edges between $S$ and one component & \cref{lem:attach}\\
$f_{\Rcal}$ & Function of the Erd\H{o}s--P\'osa property for the set $\Rcal$ & \cref{prop:EP}\\
$\Ucal_k$, $\Wcal_k$ & Set of the four graphs $\mathscr D_k(K_4)$, $\mathscr C_k(K_4)$, $\mathscr M_k$, and $\mathscr F_k$; set of the graphs in $\Fge2$ with at most $v_k$ vertices & \cref{sec:structural-two},\newline \cref{twoalg:lem:cutoff}\\
$q_k$, $j_k$, $\beta_k$ & Bounds on the number of disjoint copies of $K_4$ and on the size of a $2$-tree, and density bound $2-\frac{1}{j_k-1}$ & \cref{two:lem:connect},\newline \cref{two:lem:2tree}\\
$c_*$, $s_k$, $c_k$, $v_k$, $e_k$ & Computable constants for the strict threshold two; the density gap below two is $\frac{1}{e_k}$ & \cref{sec:endpoint-constants}\\
\midrule
\multicolumn{3}{@{}l}{\emph{Algorithms}}\\
$\Delta_i(u)$ & Set of the candidates for the value of $\delta(\Gcal)$ in $[a_{i-1},a_i)$ & \cref{lem:candidates}\\
$t(n)$ & Bound on the number of descriptions of minor models & \cref{lem:input-models}\\
$u_j$, $p_j$, $b_j^*(n)$, $n_j^*(n)$ & Bounds on the numbers of blocks that depend on the input, and the number that defines the density gap $\frac{1}{j\cdot n_j^*(n)}$ & \cref{lem:input-planttree},\newline \cref{lem:input-gap}\\
\bottomrule
\end{tabular}
\caption{The main notation.}
\label{tab:notation}
\end{table}

\clearpage
\section{Plants and strictly minor-balanced graphs}
\label{sec:plants-threshold}

This section proves explicit upper bounds on the numbers of vertices of the graphs in $\Fge r$ and
$\Fgt r$, for every real number $r$ with $1\leq r<2$ (\cref{thm:bounds}). These bounds follow from a lower bound on the
number of edges of a connected graph in which every edge lies in a large plant (\cref{cor:plantcount}).

\subsection{Plants}
\label{sec:plants}

McDiarmid and Przykucki \cite{McDiarmidP19On} introduced the following graphs, which generalize $2$-trees.

\begin{definition}[{\hspace{1sp}\cite{McDiarmidP19On}}]\label{def:plant}
A graph $G$ with $t\geq 2$ vertices is a \emph{$2$-plant} if its
vertices admit an ordering $v_1,\dots,v_t$ with $v_1v_2\in E(G)$ such that
every $v_i$ with $i\geq 3$ has at least two neighbors among
$v_1,\dots,v_{i-1}$. We call such an ordering a \emph{defining ordering} of $G$, and we call the neighbors of $v_i$ among
$v_1,\dots,v_{i-1}$ the \emph{earlier neighbors} of $v_i$. A $2$-plant $G$ is a \emph{$2^=$-plant} if it has a defining
ordering in which every $v_i$ with $i\geq 3$ has
exactly two earlier neighbors. A $2$-plant that is not a $2^=$-plant is a \emph{$2^+$-plant}.

We say that an edge of a graph $G$ \emph{lies in} a plant if it is an edge of a
subgraph of $G$ that is a plant; this subgraph need not be
induced.
\end{definition}

The $2^=$-plants explain the values $a_j=2-\frac{1}{j}$ of the accumulation points. A $2^=$-plant with $j+1$ vertices has
$2(j+1)-3=2j-1$ edges (\ref{pb_edges}). If we identify one vertex of this plant with one vertex of a graph, then the
graph gets $j$ new vertices and $2j-1$ new edges, that is, exactly $a_j$ new edges for each new vertex. For
example, a triangle adds three edges and two vertices, and $a_2=\frac{3}{2}$. A diamond adds five edges and three vertices,
and $a_3=\frac{5}{3}$.

\begin{figure}[!h]
\centering
\begin{tikzpicture}[scale=0.95]
\begin{scope}
 \draw[ge] (0,0) -- (1,0) -- (0.5,0.85) -- cycle (0,0) -- (0.5,-0.85) -- (1,0);
 \foreach \p in {(0,0),(1,0),(0.5,0.85),(0.5,-0.85)} \node[gv] at \p {};
 \node[fpanel] at (0.5,-1.75) {(a)};
\end{scope}
\begin{scope}[xshift=2.9cm]
 \draw[ge] (0,0) -- (1,0) -- (0.5,0.85) -- cycle (0,0) -- (0.5,-0.85) -- (1,0) (0.5,0.85) -- (1.5,0.85) -- (1,0);
 \foreach \p in {(0,0),(1,0),(0.5,0.85),(0.5,-0.85),(1.5,0.85)} \node[gv] at \p {};
 \begin{scope}[xshift=2.5cm]
  \draw[ge] (0,0) -- (1,0) (0,0) -- (0,0.85) -- (1,0) (0,0) -- (1,0.85) -- (1,0) (0,0) -- (0.5,-0.85) -- (1,0);
  \foreach \p in {(0,0),(1,0),(0,0.85),(0.5,-0.85),(1,0.85)} \node[gv] at \p {};
 \end{scope}
 \node[fpanel] at (1.75,-1.75) {(b)};
\end{scope}
\begin{scope}[xshift=8.6cm]
 \coordinate (c) at (0,0); \coordinate (d) at (1.8,0); \coordinate (a) at (0.9,1.05); \coordinate (b) at (0.9,-1.05); \coordinate (s) at (2.7,0.85);
 \draw[ge hl] (a) -- (s); \draw[ge hl] (s) to[out=-65,in=5] (b);
 \draw[ge] (c) -- (d) (a) -- (c) -- (b) (a) -- (d) -- (b);
 \foreach \p in {a,b,c,d,s} \node[gv] at (\p) {};
 \node[flabel,left=3pt] at (c) {$v_1$}; \node[flabel,right=3pt] at (d) {$v_2$}; \node[flabel,above=3pt] at (a) {$v_3$};
 \node[flabel,left=4pt] at (b) {$v_4$}; \node[flabel,right=3pt] at (s) {$v_5$};
 \node[fpanel] at (1.2,-1.75) {(c)};
\end{scope}
\end{tikzpicture}
\caption{(a) The diamond, which is the only graph in $\Tcal^2_4$. (b) The two graphs in $\Tcal^2_5$. (c) A $2^=$-plant with a defining ordering $v_1,\dots,v_5$. This plant is obtained from $K_4$ by subdividing one edge (gold), and it is not a $2$-tree.}
\label{fig_plants}
\end{figure}
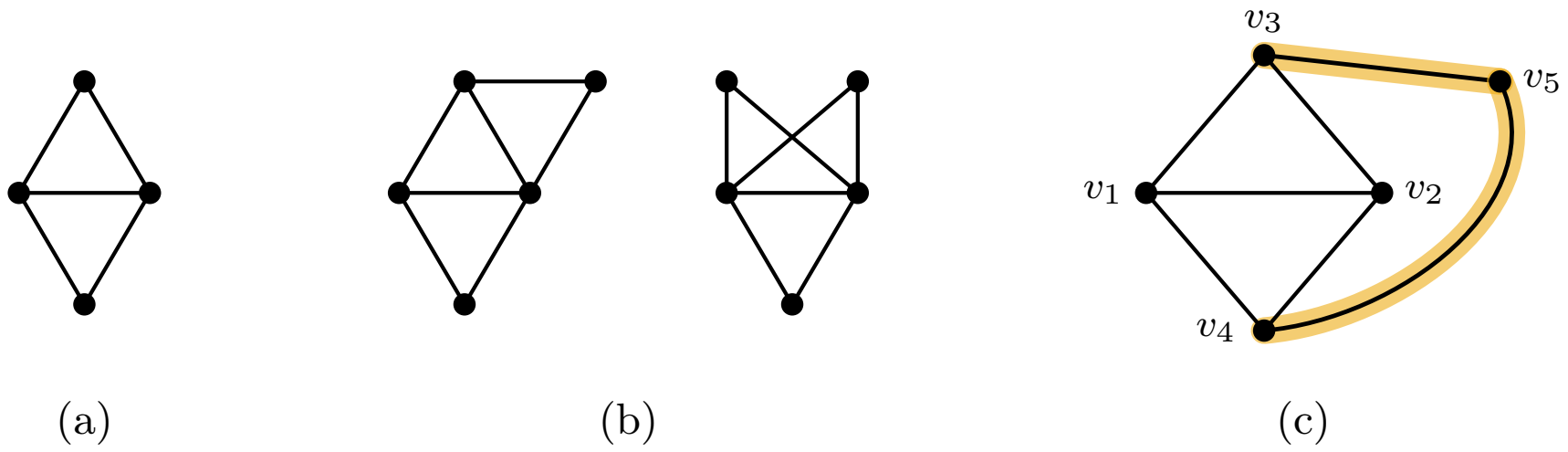

Every $2$-tree is a $2^=$-plant. The converse is not true: the graph obtained from $K_4$
by subdividing one edge is a $2^=$-plant, and it is not a $2$-tree \cite{McDiarmidP19On}; see \cref{fig_plants}.

\begin{lemma}\label{lem:plantbasics}
Let $G$ be a $2$-plant with $t$ vertices.
\begin{enumerate}[label=\textit{\roman*.}, ref=Lemma~\thelemma.\roman*]
\item\label{pb_conn} If $t\geq 3$, then $G$ is $2$-connected.
\item\label{pb_edges} If $G$ is a $2^=$-plant, then $m(G)=2t-3$, and if $G$ is a
$2^+$-plant, then $m(G)\geq 2t-2$. If $G$ is a $2^=$-plant, then in every defining ordering of $G$ each vertex $v_i$ with
$i\geq 3$ has exactly two earlier neighbors, and for every $s\in\{2,\dots,t\}$ the first $s$
vertices of the ordering induce a $2^=$-plant. %
\item\label{pb_K4} If $G$ is a $2^=$-plant and $t\geq 3$, then $G$ is $K_4$-minor-free if
and only if it is a $2$-tree. Every $2^+$-plant, and every $2^=$-plant
that is not a $2$-tree, contains $K_4$ as a minor.
\end{enumerate}
\end{lemma}

\begin{proof}
\textit{i.} If we add to a $2$-connected graph, or to an edge, a vertex with at least two neighbors in it, then we obtain
a $2$-connected graph. So, statement~\textit{i} follows by induction on $t$.

\textit{ii.} Let $v_1,\dots,v_t$ be a defining ordering of $G$. We assign every edge $v_av_b$ with
$a<b$ to the vertex $v_b$. The edge $v_1v_2$ is assigned to $v_2$, and every $v_i$ with $i\geq 3$ is assigned as many edges
as it has earlier neighbors. Therefore,
\[
 m(G)=1+\sum_{i=3}^{t}|N_G(v_i)\cap\{v_1,\dots,v_{i-1}\}|\geq 1+2(t-2)=2t-3,
\]
with equality if and only if every $v_i$ with $i\geq 3$ has exactly two earlier neighbors. If $G$ is a $2^=$-plant, then
equality holds for one defining ordering. So, $m(G)=2t-3$, and equality holds for every defining ordering. If $G$ is a
$2^+$-plant, then equality holds for no defining ordering, and $m(G)\geq 2t-2$. The last statement of~\textit{ii} holds because
every vertex has the same earlier neighbors in $G$ and in the subgraph of $G$ that is induced by the first $s$ vertices of the ordering.

\textit{iii.} By statement~\textit{ii}, every $2^+$-plant has at least $2t-2$ edges, so it contains $K_4$ as a minor by \ref{F1}.
Every $2$-tree has treewidth at most two, and is therefore $K_4$-minor-free. Conversely, let $G$ be a $K_4$-minor-free
$2^=$-plant. We prove by induction on $t$ that $G$ is a $2$-tree. If $t=3$, then $G$ is the triangle. Let $t\geq 4$, and let $G'$
be the subgraph of $G$ induced by the first $t-1$ vertices of a defining ordering. By statement~\textit{ii}, the graph $G'$ is a $2^=$-plant, and by the
induction hypothesis it is a $2$-tree. Suppose that the two earlier neighbors $x$ and $y$ of $v_t$ are not adjacent. If we
contract the edge $v_tx$, we obtain the graph $G'+xy$. This graph is $K_4$-minor-free, and it has $t-1$
vertices and $2(t-1)-3+1=2(t-1)-2$ edges, which contradicts \ref{F1}. Therefore, $x$ and $y$
are adjacent, and $G$ is a $2$-tree. This proves the first sentence of~\textit{iii}. In particular, a $2^=$-plant that is not a $2$-tree contains $K_4$ as a minor.
\end{proof}

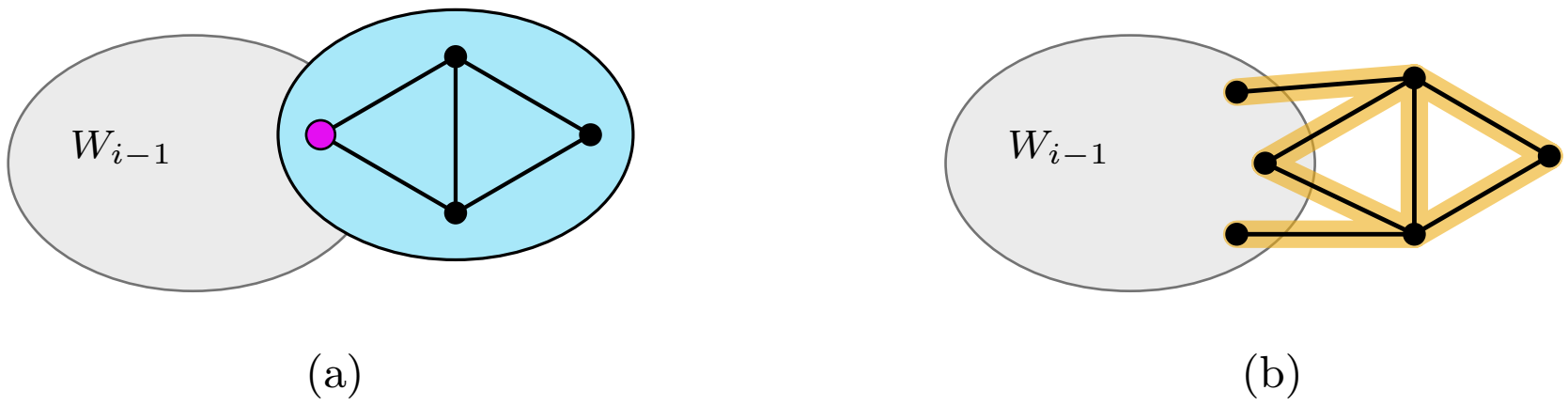
\begin{figure}[!h]
\centering
\begin{tikzpicture}
\begin{scope}
 \draw[greg set] (0,0) ellipse (1.3cm and 0.9cm); \node[flabel] at (-0.5,0.1) {$W_{i-1}$};
 \draw[greg light] (1.85,0.2) ellipse (1.25cm and 0.88cm);
 \coordinate (a) at (0.9,0.2); \coordinate (p) at (1.85,0.75); \coordinate (q) at (1.85,-0.35); \coordinate (r) at (2.8,0.2);
 \draw[ge] (a) -- (p) -- (r) -- (q) -- (a) (p) -- (q);
 \foreach \x in {p,q,r} \node[gv] at (\x) {};
 \node[gv ann] at (a) {};
 \node[fpanel] at (1.0,-1.5) {(a)};
\end{scope}
\begin{scope}[xshift=6.6cm]
 \draw[greg set] (0,0) ellipse (1.3cm and 0.9cm); \node[flabel] at (-0.5,0.1) {$W_{i-1}$};
 \coordinate (a1) at (0.75,0.5); \coordinate (a2) at (0.95,0); \coordinate (a3) at (0.75,-0.5);
 \coordinate (b1) at (2.0,0.6); \coordinate (b2) at (2.0,-0.5); \coordinate (b3) at (2.95,0.05);
 \draw[ge hl] (a1) -- (b1) (b1) -- (a2) (a3) -- (b2) (b2) -- (a2) (b1) -- (b3) (b3) -- (b2) (b1) -- (b2);
 \foreach \x in {a1,a2,a3,b1,b2,b3} \node[gv] at (\x) {};
 \node[fpanel] at (1.0,-1.5) {(b)};
\end{scope}
\end{tikzpicture}
\caption{The two types of steps in the proof of \cref{lem:exploration}, for $j=3$. The set $W_{i-1}$ (gray region) contains the vertices that were added in the first $i-1$ steps. Type (a): a $(j+1)$-vertex $2^=$-plant (light blue region; here it is a diamond) is attached at a single vertex of $W_{i-1}$ (magenta); this adds $j$ new vertices and $2j-1$ new edges. Type (b): the number of the new edges (gold) is at least twice the number of the new vertices; here, there are three new vertices and seven new edges.}
\label{fig_exploration}
\end{figure}

The next lemma builds a connected graph by adding one plant after the other. It is the exploration argument from the proof of
\cite[Lemma~9]{McDiarmidP19On}. We include the proof because \cref{lem:structure}
uses the subgraph $R$ that the argument constructs, and \cite{McDiarmidP19On} does not state its properties. Every step of the construction is of one of two types; see \cref{fig_exploration}. In a step of
type~(a), a $2^=$-plant with $j+1$ vertices is attached at one old vertex. This step adds $j$ new vertices and exactly $2j-1$ new edges. In a
step of type~(b), the number of new edges is at least twice the number of new vertices. The integer $u$ of the lemma is the number of steps of
type~(a), and the integer $q$ is the number of vertices that are added in steps of type~(b).

\begin{lemma}\label{lem:exploration}
Let $j\in\Nbbb_{\geq 2}$. If $G$ is a connected graph in which every edge lies in a
$(j+1)$-vertex $2^=$-plant or in a $2^+$-plant, then there are integers
$u,q,z\geq 0$ and a spanning subgraph $R$ of $G$ such that
\[
 n(G)=1+ju+q,\qquad m(G)=(2j-1)u+2q+z,\qquad m(G)-m(R)=2q+z,
\]
$R$ has exactly $q+1$ connected components, and $R$ has exactly $u$ blocks with more
than one vertex, each of which is a $(j+1)$-vertex $2^=$-plant.
\end{lemma}

\begin{proof}
Let $W_0=\{v\}$ for some vertex $v$ of $G$. While $W_{i-1}\neq V(G)$, we choose an edge
$ab$ with $a\in W_{i-1}$ and $b\notin W_{i-1}$, which exists because $G$ is connected. We also choose a plant $P\subseteq G$
that contains the edge $ab$ and that is a $(j+1)$-vertex $2^=$-plant or a $2^+$-plant. We set $W_i=W_{i-1}\cup V(P)$ and
$N_i=W_i\setminus W_{i-1}$. So, $N_i$ is the set of the new vertices of step $i$, and $b\in N_i$. Let $G_i=G[W_i]$. An edge of $G_i$ is \emph{new}
if it is not an edge of $G_{i-1}$, that is, if it has an endpoint in $N_i$.

\begin{claim}\label{cl_explore}
One of the following holds:
\begin{enumerate}[label=(\alph*)]
\item\label{expl_a} $|V(P)\cap W_{i-1}|=1$, $P$ is a $(j+1)$-vertex $2^=$-plant, and
$G_i=G_{i-1}\cup P$; therefore $|N_i|=j$ and $m(G_i)-m(G_{i-1})=2j-1$;
\item\label{expl_b} $m(G_i)-m(G_{i-1})\geq 2|N_i|$.
\end{enumerate}
\end{claim}

\begin{claimproof}
Suppose first that $|V(P)\cap W_{i-1}|=1$. All edges of $P$ are new, and $P$ has $|N_i|+1$ vertices. If $P$ is a $2^+$-plant, then $P$ has at least
$2(|N_i|+1)-2=2|N_i|$ edges by \ref{pb_edges}, and \ref{expl_b} holds. If $P$ is a $(j+1)$-vertex
$2^=$-plant, then $|N_i|=j$ and $P$ has $2j-1=2|N_i|-1$ edges. In this case, either every new edge is an edge of $P$ and \ref{expl_a} holds, or
there is a new edge outside $P$ and \ref{expl_b} holds.

Suppose now that $|V(P)\cap W_{i-1}|\geq 2$. Let
$v_1,\dots,v_t$ be a defining ordering of $P$, and let $s_1<s_2$ be the two
smallest indices with $v_{s_1},v_{s_2}\in W_{i-1}$. We say that $v_a$
\emph{contributes} the edges $v_bv_a\in E(P)$ with $b<a$ that have an
endpoint in $N_i$. No edge is contributed by two vertices, and every contributed edge is new. Every
$v_a\in N_i$ with $a\geq 3$ contributes at least two edges.
\begin{itemize}
\item If $(s_1,s_2)=(1,2)$, then every vertex of $N_i$ has index at least three, so at least $2|N_i|$ edges are contributed.
\item If $s_1=1$ and $s_2>2$, then $v_2\in N_i$ contributes $v_1v_2$, and
$v_{s_2}$ contributes at least one edge, because among its earlier
neighbors only $v_1$ can belong to $W_{i-1}$.
\item If $s_1=2$, then $v_1\in N_i$ contributes nothing, $v_2$
contributes $v_1v_2$, and $v_{s_2}$ contributes at least one edge, because among its earlier neighbors only $v_2$ can belong to $W_{i-1}$.
\item If $s_1>2$, then $v_1$ and $v_2$ belong to $N_i$ and contribute one edge together,
$v_{s_1}$ contributes at least two edges, and $v_{s_2}$ contributes at least one edge.
\end{itemize}
In the last three cases, the vertices of $N_i\cap\{v_1,v_2\}$ contribute fewer than two edges each, and the vertices $v_2$, $v_{s_1}$, and $v_{s_2}$ that belong to
$W_{i-1}$ contribute the missing edges. So, in every case there are at least $2|N_i|$ new edges, and \ref{expl_b} holds.
\end{claimproof}

The process
ends with a set $W_s=V(G)$, and then $G_s=G$. Let $u$ be the number of steps of type \ref{expl_a}, and let $q$ be the number of vertices
added in steps of type \ref{expl_b}. As $W_0$ has one vertex, $n(G)=1+ju+q$. By \cref{cl_explore}, the integer $z=m(G)-(2j-1)u-2q$ is not negative. Let $R$ be the
spanning subgraph of $G$ whose edges are the edges of the plants added in steps of
type \ref{expl_a}. These plants are pairwise edge-disjoint, because every edge of the plant added at step $i$ has an endpoint in $N_i$. Hence, $m(R)=(2j-1)u$ and $m(G)-m(R)=2q+z$.

It remains to describe the connected components and the blocks of $R$. We consider the graphs $R[W_0],R[W_1],\dots,R[W_s]$. The graph $R[W_0]$ consists of the vertex $v$. So, it has one connected component and no block with more than one vertex. A step of type \ref{expl_a} attaches a $2$-connected graph
(\ref{pb_conn}) at one old vertex. This step increases the number of blocks with more than one vertex by one, and it does not change the number of connected components. This also holds if the first step is of type \ref{expl_a}: the graph $R[W_1]$ is then a $(j+1)$-vertex $2^=$-plant, and its number of blocks with more than one vertex is one. A step of type \ref{expl_b} adds $|N_i|$ new isolated
vertices, so it increases the number of connected components by $|N_i|$. Every later plant is attached at one old vertex, so connected components are never merged. Therefore, $R=R[W_s]$ has $q+1$ connected components and exactly $u$ blocks with more than one vertex, and each of these $u$ blocks is a $(j+1)$-vertex $2^=$-plant.
\end{proof}

\begin{figure}[!htb]
\centering
\begin{tikzpicture}
\newcommand{\expcoord}{%
  \coordinate (v) at (0,0); \coordinate (a1) at (0.75,0.55); \coordinate (a2) at (0.75,-0.55); \coordinate (b) at (1.5,0);
  \coordinate (c1) at (2.25,0.55); \coordinate (c2) at (2.25,-0.55); \coordinate (d) at (3.0,0);
  \coordinate (p) at (4.0,1.35); \coordinate (q) at (3.05,0.66);}
\begin{scope}
  \expcoord
  \draw[greg light] (0.75,0) ellipse (0.98cm and 0.8cm);
  \draw[greg light] (2.25,0) ellipse (0.98cm and 0.8cm);
  \draw[ge] (v) -- (a1) -- (b) -- (a2) -- (v) (a1) -- (a2) (b) -- (c1) -- (d) -- (c2) -- (b) (c1) -- (c2);
  \draw[ge hl] (c1) -- (q) (d) -- (q) (p) -- (q) (c1) -- (p) (d) -- (p);
  \foreach \x in {a1,a2,b,c1,c2,d,p,q} \node[gv] at (\x) {};
  \node[gv ann] at (v) {};
  \node[flabel] at (-0.4,0) {$v$}; \node[flabel] at (0.75,-1.02) {$P_1$}; \node[flabel] at (2.25,-1.02) {$P_2$};
  \node[flabel, right=2pt] at (p) {$x$}; \node[flabel, right=3pt] at (q) {$y$};
  \node[fpanel] at (1.9,-1.55) {(a)};
\end{scope}
\begin{scope}[xshift=6.2cm]
  \expcoord
  \draw[greg light] (0.75,0) ellipse (0.98cm and 0.8cm);
  \draw[greg light] (2.25,0) ellipse (0.98cm and 0.8cm);
  \draw[ge] (v) -- (a1) -- (b) -- (a2) -- (v) (a1) -- (a2) (b) -- (c1) -- (d) -- (c2) -- (b) (c1) -- (c2);
  \foreach \x in {a1,a2,b,c1,c2,d,p,q} \node[gv] at (\x) {};
  \node[gv ann] at (v) {};
  \node[flabel] at (-0.4,0) {$v$}; \node[flabel] at (0.75,-1.02) {$P_1$}; \node[flabel] at (2.25,-1.02) {$P_2$};
  \node[flabel, right=2pt] at (p) {$x$}; \node[flabel, right=3pt] at (q) {$y$};
  \node[fpanel] at (1.9,-1.55) {(b)};
\end{scope}
\end{tikzpicture}
\caption{An example of \cref{lem:exploration} for $j=3$. (a) A graph $G$ with $n(G)=9$ and $m(G)=15$. The construction starts with the vertex $v$ (magenta). Two steps of type~\ref{expl_a}
add the diamonds $P_1$ and $P_2$ (light blue regions). One step of type~\ref{expl_b} adds the vertices $x$ and $y$ and five edges (gold); the plant of this step is a $K_4$, which is a $2^+$-plant. So, $u=2$, $q=2$, and $z=1$, and
$n(G)=1+3\cdot 2+2$ and $m(G)=5\cdot 2+2\cdot 2+1$. (b) The spanning subgraph $R$. It has $q+1=3$ connected components, and its blocks with more than one vertex are the $u=2$ diamonds.}
\label{fig_explor-example}
\end{figure}
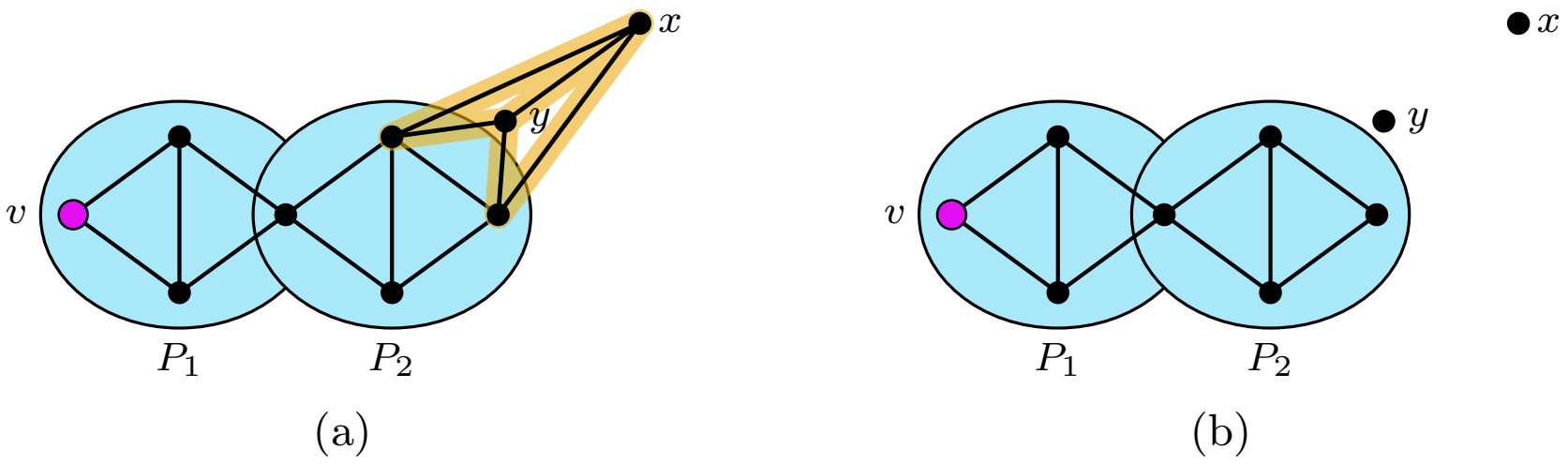

\cref{fig_explor-example} shows the integers $u$, $q$, and $z$ and the subgraph $R$ for a graph with nine vertices.

\begin{corollary}[{\hspace{1sp}\cite[Lemma~9]{McDiarmidP19On}}]\label{cor:plantcount}
Let $j\in\Nbbb_{\geq 2}$. If $G$ is a connected graph such that every edge of $G$ lies in a $(j+1)$-vertex $2^=$-plant or in a
$2^+$-plant (this is the hypothesis of \cref{lem:exploration}), then
\[
 m(G)\geq 2n(G)-2-\left\lfloor\frac{n(G)-1}{j}\right\rfloor.
\]
\end{corollary}

\begin{proof}
Let $u$, $q$, and $z$ be the integers of \cref{lem:exploration}. We have $m(G)\geq (2j-1)u+2q=2(ju+q)-u=2(n(G)-1)-u$. As $ju\leq n(G)-1$ and $u$ is an integer, $u\leq \lfloor\frac{n(G)-1}{j}\rfloor$.
\end{proof}

All explicit size bounds of the paper come from \cref{cor:plantcount} and from the integers $u$, $q$, and $z$ of \cref{lem:exploration}: these are the bounds of \cref{thm:bounds}, of
\cref{lem:gap}, and of \cref{prop:identities} in Appendix~\ref{sec:identities}.

\begin{figure}[!htb]
\centering
\begin{tikzpicture}
\begin{scope}
  \coordinate (t1) at (0,0.6); \coordinate (t2) at (0,-0.6); \coordinate (t3) at (-0.8,0); \coordinate (t4) at (0.8,0);
  \coordinate (o1) at (-2.0,0.6); \coordinate (o2) at (-2.0,-0.6); \coordinate (o3) at (2.0,0.75); \coordinate (o4) at (2.0,-0.75); \coordinate (o5) at (0.6,1.5);
  \draw[greg light] (0,0) ellipse (1.15cm and 0.95cm);
  \draw[ge] (t1) -- (t3) -- (t2) -- (t4) -- (t1);
  \draw[ge hl] (t1) -- (t2);
  \draw[ge] (t3) -- (o1) -- (o2) -- (t3) (t4) -- (o3) -- (o5) -- (t1) (t2) -- (o4) -- (o3);
  \foreach \x in {t1,t2,t3,t4,o1,o2,o3,o4,o5} \node[gv] at (\x) {};
  \node[flabel] at (-0.2,0.02) {$e$}; \node[flabel] at (-0.95,-0.85) {$T$};
  \node[fpanel] at (0,-1.6) {(a)};
\end{scope}
\begin{scope}[xshift=6.2cm]
  \coordinate (x) at (0,0);
  \coordinate (o1) at (-2.0,0.6); \coordinate (o2) at (-2.0,-0.6); \coordinate (o3) at (2.0,0.75); \coordinate (o4) at (2.0,-0.75); \coordinate (o5) at (0.6,1.5);
  \draw[ge] (x) -- (o1) -- (o2) -- (x) (x) -- (o3) -- (o5) -- (x) (x) -- (o4) -- (o3);
  \foreach \x in {o1,o2,o3,o4,o5} \node[gv] at (\x) {};
  \node[gv ann] at (x) {};
  \node[flabel] at (0,-0.32) {$x_T$};
  \node[fpanel] at (0,-1.6) {(b)};
\end{scope}
\end{tikzpicture}
\caption{The contraction in the proofs of \cref{lem:coverage} and \cref{lem:extremal}, for $j\geq 4$. (a) The edge $e$ (gold) lies in a $2^=$-plant $T$ with $t=4$ vertices (light blue region), and every vertex outside $T$ has at most one neighbor in $T$. (b) The contraction of $T$ to the vertex $x_T$ (magenta) removes $t-1=3$ vertices and $2t-3=5$ edges, and it creates no pair of parallel edges.}
\label{fig_contract}
\end{figure}
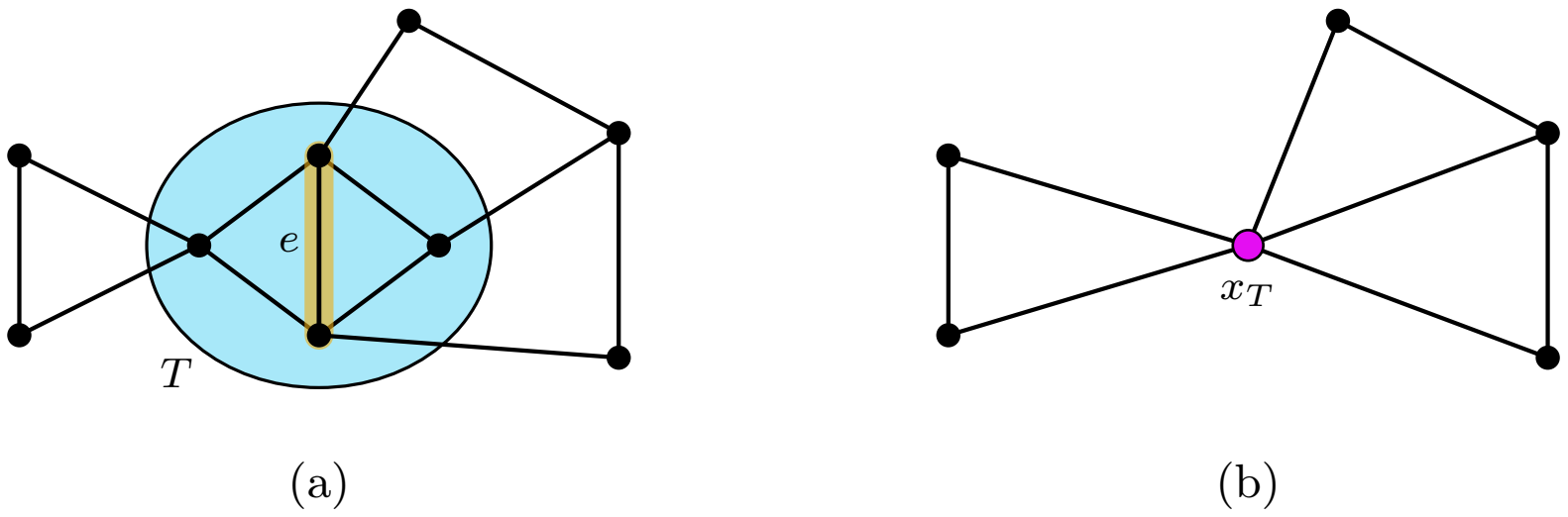

The next lemma says that the hypothesis of \cref{lem:exploration} holds for every strictly minor-balanced graph $H$ with $d(H)\geq a_{j-1}$. The reason is the following. If an edge $e$ of $H$ lies in no plant of the two kinds, then $e$ lies in
a $2^=$-plant $T$ with at most $j$ vertices such that every vertex outside $T$ has at most one neighbor in $T$. The contraction of $T$ to one vertex does not decrease the density, and this is not possible in a strictly minor-balanced graph; see \cref{fig_contract}.

\begin{lemma}\label{lem:coverage}
Let $j\in\Nbbb_{\geq 2}$. If $H$ is a strictly minor-balanced graph with $d(H)\geq a_{j-1}$, then every edge of $H$ lies in a subgraph of $H$ that is a $(j+1)$-vertex $2^=$-plant or a
$2^+$-plant.
\end{lemma}

\begin{proof}
Suppose that some edge $e\in E(H)$ does not lie in a subgraph of one of these two kinds. We start with the set of the two endpoints of $e$. As long as some vertex of $H$ outside the current set has at least two neighbors in the current set, we add such a vertex to the current set. The current set, with the vertices in the order in which they are added, always induces a $2$-plant of $H$ that contains $e$. If an added vertex had at least three neighbors in the current set, then we would obtain a $2^+$-plant that contains $e$. If the current set had $j+1$
vertices, then it would induce a $(j+1)$-vertex $2^=$-plant that contains $e$. Hence, the construction stops with a set of $t\leq j$ vertices that induces a $2^=$-plant $T$
of $H$, and every vertex outside $T$ has at most one
neighbor in $T$.

By \ref{pb_edges}, $m(T)=2t-3$. Therefore, $d(T)=2-\frac{3}{t}<2-\frac{1}{j-1}=a_{j-1}\leq d(H)$, because $t\leq j<3(j-1)$. So, $T\neq H$.
We contract $T$ to a single vertex. This contraction removes $t-1$ vertices and exactly $2t-3$
edges. As $\frac{2t-3}{t-1}=2-\frac{1}{t-1}\leq a_{j-1}\leq d(H)$, the resulting graph has density at least $d(H)$. This graph is a non-empty proper
minor of $H$, which contradicts the hypothesis that $H$ is strictly minor-balanced.
\end{proof}

The next lemma uses the same contraction for connected graphs that exclude $K_4$ and all $2$-trees with $j+1$ vertices.

\begin{lemma}\label{lem:extremal}
Let $j\in\Nbbb_{\geq 2}$. If a connected graph $G$ excludes $K_4$
and every graph of $\Tcal^2_{j+1}$, then $m(G)\leq a_{j-1}\cdot(n(G)-1)$.
\end{lemma}

\begin{proof}
We use induction on $n(G)$. If $n(G)=1$, then both sides of the inequality are zero. Let $n(G)\geq 2$.

Let $U$ be a largest vertex set such that $G[U]$ is a $2$-plant, and let $t=|U|$.
As $G$ has an edge, $t\geq 2$. Since $G$ is $K_4$-minor-free, the graph $G[U]$ is a $2^=$-plant and a $2$-tree by \ref{pb_K4},
so it has exactly $2t-3$ edges by \ref{pb_edges}. If $t\geq j+1$, then, by \ref{pb_edges}, the first $j+1$
vertices of a defining ordering of $G[U]$ induce a $2^=$-plant on $j+1$ vertices. This $2^=$-plant is $K_4$-minor-free, so it is a $2$-tree by \ref{pb_K4}
and belongs to $\Tcal^2_{j+1}$, contrary to the hypothesis. Hence, $t\leq j$, and therefore
\begin{equation}\label{eq_smallplant}
 \frac{2t-3}{t-1}=2-\frac{1}{t-1}\leq 2-\frac{1}{j-1}=a_{j-1}.
\end{equation}

By the maximality of $U$, every vertex outside $U$ has at most one neighbor in $U$.
If $U=V(G)$, then $m(G)=2t-3$ and $n(G)-1=t-1$, and the statement is \eqref{eq_smallplant}.

Suppose that $U\neq V(G)$. We contract $G[U]$ to a single vertex and obtain a connected graph $G'$
with $n(G')=n(G)-t+1$ vertices and $m(G')=m(G)-(2t-3)$ edges; see \cref{fig_contract}. The graph $G'$ excludes $K_4$ and every graph of $\Tcal^2_{j+1}$, because $G'$ is a minor of $G$. So, the
induction hypothesis applies to $G'$ and gives
\[
 m(G)-(2t-3)\leq a_{j-1}(n(G)-t).
\]
By \eqref{eq_smallplant}, $2t-3\leq a_{j-1}(t-1)$. The sum of these two inequalities is
$m(G)\leq a_{j-1}(n(G)-1)$.
\end{proof}

We use \cref{lem:extremal} in the following form, for the connected components that remain after the deletion of a vertex set $S$.

\begin{corollary}\label{cor:poor}
Let $j\in\Nbbb_{\geq 2}$, let $G$ be a graph, let $S\subseteq V(G)$, and let $Z$ be a connected component of $G-S$
with $N_G(V(Z))\cap S=\{x\}$. If $G[V(Z)\cup\{x\}]$ excludes $K_4$ and every graph of $\Tcal^2_{j+1}$,
then
\[
 m(Z)+|E_G(S,V(Z))|\leq a_{j-1}\cdot n(Z).
\]
\end{corollary}
\begin{proof}
Let $H=G[V(Z)\cup\{x\}]$. Since $Z$ is connected and $x$ has a neighbor in $V(Z)$, the graph $H$ is connected. The graph $H$ has $n(Z)+1$ vertices, and $E(H)$ is the disjoint union of $E(Z)$ and the set $E_G(S,V(Z))$ of the edges
between $V(Z)$ and $S$. By \cref{lem:extremal},
\[
 m(Z)+|E_G(S,V(Z))|=m(H)\leq a_{j-1}(n(H)-1)=a_{j-1}\cdot n(Z). \qedhere
\]
\end{proof}

In \cref{lem:attach}, we call such a component $Z$ \emph{poor}, and \cref{cor:poor} is the bound for the poor components: the edges of $Z$ and the edges between $Z$ and $S$ are together at most $a_{j-1}$ edges for each vertex of $Z$.

\subsection{Strictly minor-balanced graphs}
\label{sec:threshold}

The packing classes in our class obstruction sets are defined by the graphs in the following two sets.

\begin{definition}\label{def:threshold}
Let $r\geq 0$ be a real number. We denote by $\Fge{r}$ (resp. $\Fgt{r}$) the set of
non-empty graphs $F$, up to isomorphism, with $d(F)\geq r$ (resp. $d(F)>r$) such that every
non-empty proper minor of $F$ has density less than $r$ (resp. at most $r$).
\end{definition}

\begin{figure}[!htb]
\centering
\begin{tikzpicture}[scale=0.79]
\newcommand{\tsnode}[1]{\foreach \p in {#1} \node[gv] at \p {};}
\newcommand{\tstri}[1]{\draw[ge] (0,0) -- (#1-27:0.95) -- (#1+27:0.95) -- cycle; \node[gv] at (#1-27:0.95) {}; \node[gv] at (#1+27:0.95) {}; \node[gv] at (0,0) {};}
\newcommand{\tsdiam}[1]{\draw[ge] (0,0) -- (#1-30:0.8) -- (#1:1.4) -- (#1+30:0.8) -- cycle (#1-30:0.8) -- (#1+30:0.8); \foreach \a/\r in {#1-30/0.8,#1/1.4,#1+30/0.8} \node[gv] at (\a:\r) {}; \node[gv] at (0,0) {};}
\newcommand{\tslab}[2]{\node[flabel] at (#1) {$#2$};}
\node[flabel] at (-1.6,0) {$\Fge{1}$};
\begin{scope}[shift={(0,-0.45)}] \draw[ge] (0,0) -- (0.95,0) -- (0.475,0.82) -- cycle; \tsnode{(0,0),(0.95,0),(0.475,0.82)} \tslab{0.475,-0.6}{1} \end{scope}
\begin{scope}[shift={(5.6,0)}]
\node[flabel] at (-1.6,0) {$\Fgt{1}$};
\begin{scope}[shift={(-0.2,0)}] \tsdiam{0} \tslab{0.7,-1.05}{\nicefrac{5}{4}} \end{scope}
\begin{scope}[shift={(3.1,0)}] \tstri{0} \tstri{180} \tslab{0,-1.05}{\nicefrac{6}{5}} \end{scope}
\end{scope}
\begin{scope}[shift={(0,-2.6)}]
\node[flabel] at (-1.6,0) {$\Fgt{\nicefrac{6}{5}}$};
\begin{scope}[shift={(-0.2,0)}] \tsdiam{0} \tslab{0.7,-1.25}{\nicefrac{5}{4}} \end{scope}
\begin{scope}[shift={(3.0,-0.1)}] \tstri{90} \tstri{210} \tstri{330} \tslab{0,-1.15}{\nicefrac{9}{7}} \end{scope}
\begin{scope}[shift={(5.6,0)}] \draw[ge] (0,0) -- (0.95,0) -- (0.475,0.82) -- cycle; \tsnode{(0.475,0.82)} \tstri{180} \begin{scope}[shift={(0.95,0)}] \tstri{0} \end{scope} \tslab{0.475,-1.25}{\nicefrac{9}{7}} \end{scope}
\end{scope}
\begin{scope}[shift={(0,-5.4)}]
\node[flabel] at (-1.6,0) {$\Fgt{\nicefrac{5}{4}}$};
\begin{scope}[shift={(0.3,-0.05)}] \draw[ge] (90:0.75) -- (210:0.75) -- (330:0.75) -- cycle (0,0) -- (90:0.75) (0,0) -- (210:0.75) (0,0) -- (330:0.75); \tsnode{(0,0),(90:0.75),(210:0.75),(330:0.75)} \tslab{0,-1.2}{\nicefrac{3}{2}} \end{scope}
\begin{scope}[shift={(1.8,-0.35)}] \draw[ge] (0,0) -- (0.95,0) -- (0.475,0.8) -- cycle (0.95,0) -- (1.425,0.8) -- (0.475,0.8) (0,0) -- (-0.475,0.8) -- (0.475,0.8); \tsnode{(0,0),(0.95,0),(0.475,0.8),(1.425,0.8),(-0.475,0.8)} \tslab{0.475,-0.9}{\nicefrac{7}{5}} \end{scope}
\begin{scope}[shift={(4.4,0)}] \draw[ge] (0,-0.6) -- (0,0.6) (0,-0.6) -- (0.45,0) -- (0,0.6) (0,-0.6) -- (0.95,0) -- (0,0.6) (0,-0.6) -- (-0.55,0) -- (0,0.6); \tsnode{(0,-0.6),(0,0.6),(0.45,0),(0.95,0),(-0.55,0)} \tslab{0.2,-1.25}{\nicefrac{7}{5}} \end{scope}
\begin{scope}[shift={(7.3,0)}] \tsdiam{0} \tstri{180} \tslab{0.3,-1.25}{\nicefrac{4}{3}} \end{scope}
\begin{scope}[shift={(10.6,0)}] \draw[ge] (0,0) -- (0.6,0.55) -- (1.2,0) -- (0.6,-0.55) -- cycle (0,0) -- (1.2,0); \tsnode{(0.6,0.55),(1.2,0),(0.6,-0.55)} \tstri{180} \tslab{0.2,-1.25}{\nicefrac{4}{3}} \end{scope}
\begin{scope}[shift={(13.2,-0.1)}] \tstri{90} \tstri{210} \tstri{330} \tslab{0,-1.15}{\nicefrac{9}{7}} \end{scope}
\begin{scope}[shift={(15.6,0)}] \draw[ge] (0,0) -- (0.95,0) -- (0.475,0.82) -- cycle; \tsnode{(0.475,0.82)} \tstri{180} \begin{scope}[shift={(0.95,0)}] \tstri{0} \end{scope} \tslab{0.475,-1.25}{\nicefrac{9}{7}} \end{scope}
\end{scope}
\end{tikzpicture}
\caption{The sets $\Fge{1}$, $\Fgt{1}$, $\Fgt{\nicefrac{6}{5}}$, and $\Fgt{\nicefrac{5}{4}}$. The number below each graph is its density. The diamond belongs to $\Fgt{1}$ and to $\Fgt{\nicefrac{6}{5}}$. It does not belong to $\Fgt{\nicefrac{5}{4}}$,
because its density is exactly $\frac{5}{4}$. The graph with density $\frac{6}{5}$ in $\Fgt{1}$ is not in $\Fgt{\nicefrac{6}{5}}$ for the same reason, and it is replaced by the two graphs that consist of three triangles.}
\label{fig_thresholdsets}
\end{figure}
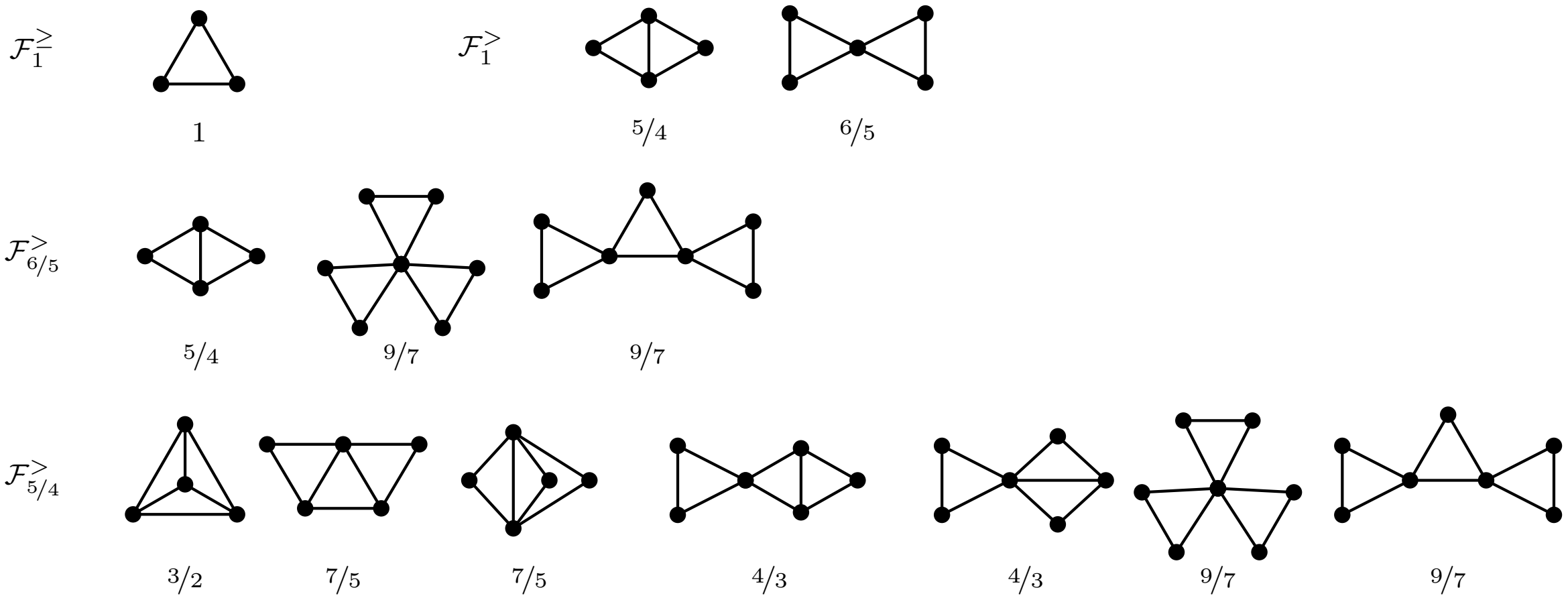

For example, $\Fgt{0}=\{K_2\}$, $\Fge{1}=\{K_3\}$, and $\Fgt{1}$ consists of the diamond, which has density $\frac{5}{4}$, and of the bow tie, which has
density $\frac{6}{5}$. \cref{fig_thresholdsets} shows these sets for $r=1$, $r=\frac{6}{5}$, and $r=\frac{5}{4}$.

\begin{lemma}\label{lem:thresholdbasics}
Let $r>0$ and let $F\in\Fge{r}$ (resp. $F\in\Fgt{r}$), where $n=n(F)$ and $m=m(F)$. The graph $F$
is connected and strictly minor-balanced, and
\[
 m=\lceil rn\rceil \quad \text{(resp. } m=\lfloor rn\rfloor+1\text{)}.
\]
Each of $\Fge{r}$ and $\Fgt{r}$ is a minor antichain, and it is therefore finite by the Graph Minor Theorem
\cite{RobertsonS04XX}.
\end{lemma}

\begin{proof}
If $F$ were disconnected, some connected component of $F$ would have density at least
(resp. greater than) $r$ and would be a non-empty proper minor of $F$, a contradiction. Hence, $F$ is connected.
Every non-empty proper minor of $F$ has density less than $r\leq d(F)$ (resp. at most $r<d(F)$). So, $F$ is strictly minor-balanced.

As $d(F)\geq r>0$, the graph $F$ has an edge. The deletion of one edge gives a proper minor of $F$ with $n$ vertices and $m-1$ edges. Therefore,
\[
 \frac{m-1}{n}<r\leq \frac{m}{n}
\qquad\text{(resp. }\frac{m-1}{n}\leq r<\frac{m}{n}\text{)}.
\]
Equivalently,
\[
 m-1<rn\leq m \qquad\text{(resp. }m-1\leq rn<m\text{)},
\]
that is, $m=\lceil rn\rceil$ (resp. $m=\lfloor rn\rfloor+1$).

Finally, if $F\leq F'$ for two different graphs $F$ and $F'$ of the same set, then $F$ is a proper minor of $F'$ whose
density is at least (resp. greater than) $r$, which contradicts the definition of the set. Thus, each set is
an antichain.
\end{proof}

A graph $F$ with $d(F)\geq r$ that is strictly minor-balanced does not always belong to $\Fge{r}$. For example, $K_3$ is strictly minor-balanced and has density $1\geq\frac{1}{2}$, but $K_3\notin\Fge{\nicefrac{1}{2}}$, because
the proper minor $K_2$ of $K_3$ has density $\frac{1}{2}$. In fact, $\Fge{\nicefrac{1}{2}}=\{K_2\}$.

The Graph Minor Theorem gives no explicit bound on the sizes of the graphs in $\Fge{r}$ and $\Fgt{r}$. If $r<2$, \cref{cor:plantcount} gives an
explicit bound. For $1\leq r<2$, we set
\[
 k(r)=\left\lfloor\frac{1}{2-r}\right\rfloor+1\qquad\text{and}\qquad
 v(r)=\frac{3k(r)-1}{k(r)(2-r)-1},
\]
and we define
\[
 v_{\geq}(r)=\lceil v(r)\rceil-1\qquad\text{and}\qquad v_>(r)=\lfloor v(r)\rfloor.
\]
The integer $k(r)$ is the integer $k\geq 2$ with $a_{k-1}\leq r<a_{k}$, so $k(r)(2-r)>1$ and the denominator of $v(r)$ is positive.

\begin{theorem}\label{thm:bounds}
Let $1\leq r<2$. Every graph in $\Fge{r}$ has at most $v_{\geq}(r)$ vertices, and every graph in
$\Fgt{r}$ has at most $v_>(r)$ vertices. If $r$ is rational, then both sets can be computed by enumerating all graphs up to
this size and testing all their non-empty proper minors.
\end{theorem}

\begin{proof}
Let $k=k(r)$, let $F$ be a graph in one of the two sets, and let $n=n(F)$ and $m=m(F)$. The graph $F$ is connected and strictly minor-balanced, by
\cref{lem:thresholdbasics}. Since $d(F)\geq r\geq a_{k-1}$, \cref{lem:coverage} with $j=k$ shows that $F$ satisfies the hypothesis of
\cref{cor:plantcount} with $j=k$. So,
\[
 m\geq 2n-2-\left\lfloor\frac{n-1}{k}\right\rfloor\geq \left(2-\frac{1}{k}\right)n-2+\frac{1}{k}.
\]
By \cref{lem:thresholdbasics}, $m<rn+1$ if $F\in\Fge{r}$, and $m\leq rn+1$ if $F\in\Fgt{r}$. We combine the lower and the upper bound on $m$ and multiply by $k$. This gives
\[
 (k(2-r)-1)\cdot n<3k-1 \quad\text{if }F\in\Fge{r},\qquad\text{and}\qquad (k(2-r)-1)\cdot n\leq 3k-1\quad\text{if }F\in\Fgt{r}.
\]
Hence, $n<v(r)$ in the first case and $n\leq v(r)$ in the second case. As $n$ is an integer, $n\leq v_{\geq}(r)$ in the first case and $n\leq v_>(r)$ in the second case.
The last statement of the theorem follows from \cref{def:threshold}.
\end{proof}

To decide whether a graph $F$ with $d(F)>r$ belongs to $\Fgt{r}$, it is not enough to test the graphs that are obtained from $F$ by one deletion or by one contraction. The reason is that a proper minor can have larger density than all these graphs. For example, let $r=\frac{17}{10}$, and let $F$ be the disjoint union of $K_5$ and $K_4$. The density of $F$ is
$\frac{16}{9}>r$, and every graph that is obtained from $F$ by the deletion of a vertex, the deletion of an edge, or the contraction of an edge has density at most $\frac{15}{9}<r$. But the
proper minor $K_5$ of $F$ has density $2$, so $F\notin\Fgt{r}$. %

\begin{example}\label{ex:bounds}
For $r=1$ we have $k(1)=2$ and $v(1)=5$. So, every graph in $\Fgt{1}$ has at most five vertices, and the bow tie, which consists of two triangles with one common vertex, attains this bound. For $r=\frac{3}{2}$ we
have $k(\frac{3}{2})=3$ and $v(\frac{3}{2})=16$. So, every graph in $\Fge{\nicefrac{3}{2}}$ has at most $15$ vertices. This bound is not attained: the largest graphs in $\Fge{\nicefrac{3}{2}}$ have ten vertices (\cref{ex:j2}). Appendix~\ref{sec:identities} contains
bounds that depend on the density of the graph and are better in some cases.
\end{example}

The exact maximum is known for every real number $r$ with $1\leq r<2$. Let $k=k(r)$, let $w(r)=k(2-r)-1$ be the denominator of $v(r)$, let $b_>(r)=\left\lfloor\frac r{w(r)}\right\rfloor+1$, and let $b_\geq(r)=\left\lceil\frac r{w(r)}\right\rceil$. In Appendix~\ref{sec:blocks}, we prove the following (\cref{thm:exact-size}). The largest graphs in $\Fgt r$ have exactly $k\cdot b_>(r)+1$ vertices, and they are the connected graphs with exactly $b_>(r)$ blocks, all of which are $2$-trees with $k+1$ vertices.
The same statement holds for $\Fge r$ with $b_\geq(r)$ in the place of $b_>(r)$. For $r=\frac32$, we have $k=3$, $b_>(r)=4$, and $b_\geq(r)=3$, so the maximum numbers of vertices are $13$ and $10$.
The proofs of the main theorems use only \cref{thm:bounds}, because they need only some explicit upper bound.

\cref{thm:bounds} does not cover the value $r=2$. The graphs in $\Fge2$ are treated in
Appendix~\ref{sec:density-two}, which shows that $\Fge2$ has exactly twenty members and that each of them has at most eleven vertices (\cref{densitytwo:thm:Fge2}).

\section{Density gaps and edge bounds}
\label{sec:gap}

This section proves upper bounds on the limiting densities of minor-closed classes that exclude large members of the parametric graphs of \cref{sec:prelim}. The first main result is \cref{thm:acc}, for the strict threshold $a_j$: if a minor-closed class excludes the $k$-daisies and the $k$-chains of the $2$-trees with $j+1$ vertices, and also certain packings, a $K_4$-daisy, and a $k$-diamond, then its limiting density is at most a number $g_j(k)$ that is smaller than $a_j$. The proof of \cref{thm:acc} has three steps.
\begin{enumerate}[label=\arabic*.]
\item We consider connected graphs in which every block is a plant with $j+1$ vertices, and we bound the number of their blocks (\cref{lem:planttree}).
\item We prove that every graph that excludes the daisies, the chains, and the graphs in $\Fge{a_j}$ has density at most $g_j(k)$ (\cref{lem:gap}).
\item We delete a vertex set $S$ of bounded size from a graph $G$ of the class. The components of $G-S$ satisfy the bound of the second step, and we count the edges that have an endpoint in $S$ (\cref{lem:edge-counting}).
\end{enumerate}
These steps correspond to the arguments for triangles in \cite[Section~3.2]{KominatosMT26Obstructions}. The second main result is \cref{thm:nonstrict}, for the non-strict thresholds $r$ with $a_{j-1}\leq r<a_j$; its proof uses only the third step. The third main result is \cref{twoalg:lem:cutoff}, for the strict threshold two. Its proof uses the third step together with a bound on the densities of $K_4$-minor-free graphs that exclude a $k$-diamond and a fan (\cref{two:lem:2tree}).

\subsection{Below an accumulation point}

Let $j\in\Nbbb_{\geq 2}$. We denote by $r_j$ the number of pairs $(T,O)$ such that $T\in\Tcal^2_{j+1}$ and $O$ is an orbit of the automorphism group $\Aut(T)$ on $V(T)$. So, $r_j$ is the number of rooted $2$-trees $(T,x)$ with $j+1$ vertices, up to isomorphism. Similarly, $t_j$ is the number of pairs $(T,O)$ such that $T\in\Tcal^2_{j+1}$ and $O$ is an orbit of $\Aut(T)$ on the ordered pairs of distinct vertices of $T$. We also set
\[
 \ell_j=\left\lceil\frac{2j-1}{3}\right\rceil-1,
\]
and, for every $k\in\Nbbb_{\geq 2}$,
\begin{align*}
 \Dcal_{j,k}&=\{\mathscr{D}_k(T,x)\mid T\in\Tcal^2_{j+1},\ x\in V(T)\}\quad\text{and}\\
 \Ccal_{j,k}&=\{\mathscr{C}_k(T;x,y)\mid T\in\Tcal^2_{j+1},\ x,y\in V(T),\ x\neq y\}.
\end{align*}%
So, $\Dcal_{j,k}$ and $\Ccal_{j,k}$ are finite sets of graphs: they contain the $k$-daisies and the $k$-chains of all $2$-trees with $j+1$ vertices.

Up to isomorphism, $\Dcal_{j,k}$ has $r_j$ members and $\Ccal_{j,k}$ has at most $t_j$ members.
We define $t_j$ with ordered pairs because we use $t_j$ in the proof of \cref{lem:planttree}, where the blocks on a path of a block-cut tree have a first and a second terminal. The pairs $(x,y)$ and $(y,x)$ define isomorphic chains, so the number of members of $\Ccal_{j,k}$ can be smaller than $t_j$, but it can also be equal to $t_j$. For example, if $j=2$, then $\Tcal^2_3=\{K_3\}$, $r_2=t_2=1$, and each of $\Dcal_{2,k}$ and $\Ccal_{2,k}$ has one member. If $j=3$, then $\Tcal^2_4$ contains only the diamond. The diamond has two vertices of degree two and two vertices of degree three, and the vertices of the same degree are equivalent. So, $r_3=2$ and $t_3=4$, while $\Ccal_{3,k}$ has three members, with terminals of degrees $\{2,2\}$, $\{2,3\}$, and $\{3,3\}$ in the diamond.
By \cref{prop:rt-estimates} in Appendix~\ref{sec:estimates}, we have $r_j\leq2^{3j}$ and
$t_j\leq2^{4j}$. Both $r_j$ and $t_j$ are equal to $\lambda^{\,j+\Ocal(\log j)}$, where
$\lambda\approx5.6465$ is the exponential growth rate of the number of $2$-trees.

\begin{observation}\label{obs:K4blocks}
A connected graph whose blocks are $s\geq 1$ copies of $K_4$ has $3s+1$
vertices and $6s$ edges. Its density, $\frac{6s}{3s+1}$, is at least $a_j$ if
and only if $s>\ell_j$.
\end{observation}

\begin{proof}
The first copy of $K_4$ has four vertices, and each of the other $s-1$ copies adds three vertices, so the graph has $3s+1$ vertices. The inequality $\frac{6s}{3s+1}\geq \frac{2j-1}{j}$ is equivalent to $3s\geq 2j-1$, that is, to $s\geq\lceil\frac{2j-1}{3}\rceil=\ell_j+1$.
\end{proof}

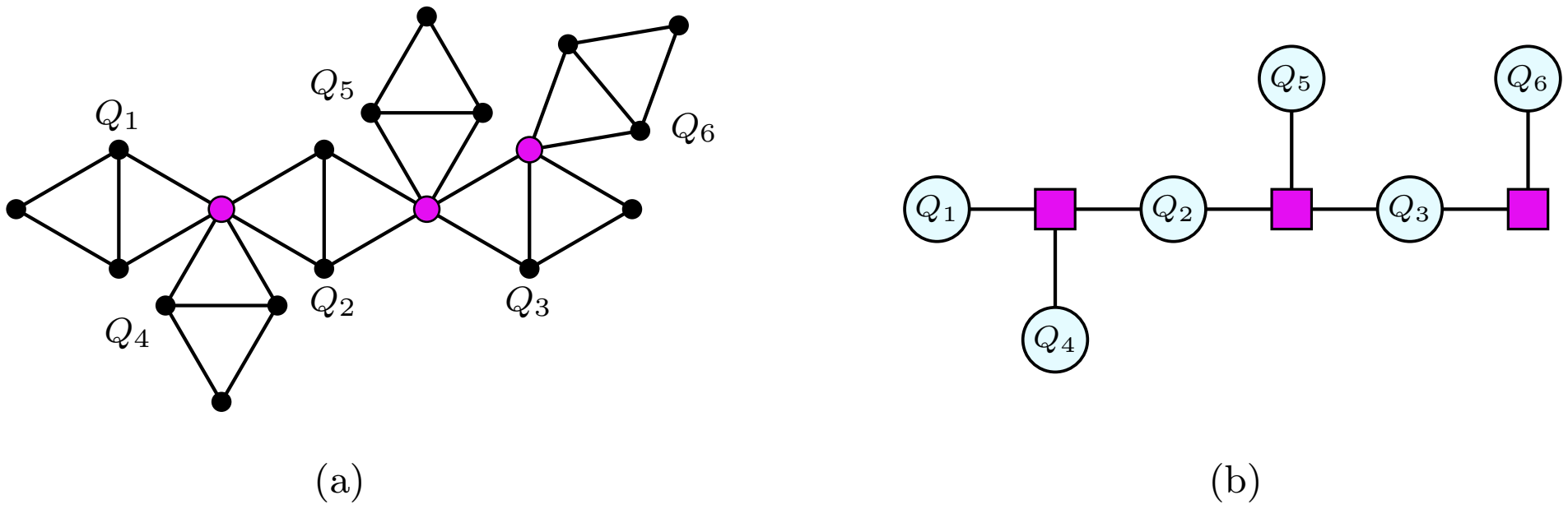
\begin{figure}[!h]
\centering
\begin{tikzpicture}
\newcommand{\pdiam}[2]{%
 \coordinate (dm) at ($(#1)!0.5!(#2)$); \coordinate (dp) at ($(dm)!0.58!90:(#2)$); \coordinate (dq) at ($(dm)!0.58!-90:(#2)$);
 \draw[ge] (#1) -- (dp) -- (#2) -- (dq) -- (#1) (dp) -- (dq); \node[gv] at (dp) {}; \node[gv] at (dq) {};}
\begin{scope}
 \coordinate (c0) at (0,0); \coordinate (c1) at (1.65,0); \coordinate (c2) at (3.3,0); \coordinate (c3) at (4.95,0);
 \coordinate (l4) at (1.65,-1.55); \coordinate (l5) at (3.3,1.55);
 \pdiam{c0}{c1} \pdiam{c1}{c2} \pdiam{c2}{c3}
 \coordinate (x3) at ($(c2)!0.5!(c3)!0.58!90:(c3)$);
 \coordinate (l6) at ($(x3)+(1.2,1.0)$);
 \pdiam{c1}{l4} \pdiam{c2}{l5} \pdiam{x3}{l6}
 \foreach \p in {c0,c3,l4,l5,l6} \node[gv] at (\p) {};
 \foreach \p in {c1,c2,x3} \node[gv ann] at (\p) {};
 \node[flabel] at (0.82,0.75) {$Q_1$}; \node[flabel] at (2.55,-0.75) {$Q_2$}; \node[flabel] at (4.12,-0.75) {$Q_3$};
 \node[flabel] at (0.9,-1.0) {$Q_4$}; \node[flabel] at (2.55,1.0) {$Q_5$}; \node[flabel] at (5.45,0.65) {$Q_6$};
 \node[fpanel] at (2.6,-2.2) {(a)};
\end{scope}
\begin{scope}[xshift=7.4cm]
 \coordinate (B1) at (0,0); \coordinate (C1) at (0.95,0); \coordinate (B4) at (0.95,-1.05); \coordinate (B2) at (1.9,0);
 \coordinate (C2) at (2.85,0); \coordinate (B5) at (2.85,1.05); \coordinate (B3) at (3.8,0); \coordinate (C3) at (4.75,0); \coordinate (B6) at (4.75,1.05);
 \draw[ge] (B1) -- (C1) -- (B2) -- (C2) -- (B3) -- (C3) -- (B6) (C1) -- (B4) (C2) -- (B5);
 \foreach \i in {1,...,6} \node[tcyc] at (B\i) {\scriptsize $Q_{\i}$};
 \foreach \i in {1,2,3} \node[tadh] at (C\i) {};
 \node[fpanel] at (2.4,-2.2) {(b)};
\end{scope}
\end{tikzpicture}
\caption{(a) A graph whose blocks are $(j+1)$-vertex $2$-trees, for $j=3$ (all blocks are diamonds). Its cut vertices are magenta. (b) The block-cut tree of this graph. The disks are the blocks, and the magenta squares are the cut vertices. In the proof of \cref{lem:planttree}, the exclusion of daisies bounds the number of leaves of this tree (here $Q_1,Q_4,Q_5,Q_6$), and the exclusion of chains bounds the number of blocks on each of its paths.}
\label{fig_planttree}
\end{figure}

\begin{figure}[!htb]
\centering
\begin{tikzpicture}[scale=0.98]
\newcommand{\pdiam}[2]{%
 \coordinate (dm) at ($(#1)!0.5!(#2)$); \coordinate (dp) at ($(dm)!0.6!90:(#2)$); \coordinate (dq) at ($(dm)!0.6!-90:(#2)$);
 \draw[ge] (#1) -- (dp) -- (#2) -- (dq) -- (#1) (dp) -- (dq); \node[gv] at (dp) {}; \node[gv] at (dq) {};}
\begin{scope}
 \coordinate (c1) at (-0.85,0); \coordinate (c2) at (0.85,0); \coordinate (c3) at (0,-0.6);
 \coordinate (e1) at (-2.05,0); \coordinate (e2) at (2.05,0); \coordinate (e3) at (0,-1.8);
 \fill[figYellow,opacity=0.85] (0,0.1) ellipse (1.05cm and 0.85cm); \draw[line width=0.6pt] (0,0.1) ellipse (1.05cm and 0.85cm);
 \coordinate (g1) at (-0.3,0.45); \coordinate (g2) at (0.35,0.5);
 \draw[ge gray] (c1) -- (g1) -- (g2) -- (c2) (g1) -- (c3) -- (g2) (c1) -- (c3) -- (c2);
 \node[gv gray] at (g1) {}; \node[gv gray] at (g2) {};
 \pdiam{c1}{e1} \pdiam{c2}{e2} \pdiam{c3}{e3}
 \foreach \p in {e1,e2,e3} \node[gv] at (\p) {}; \foreach \p in {c1,c2,c3} \node[gv ann] at (\p) {};
 \node[flabel] at (0.05,0.12) {$G_{\Qcal}$};
 \draw[garrow] (2.45,-0.4) -- (3.05,-0.4);
 \begin{scope}[xshift=4.6cm]
  \coordinate (o) at (0,0); \coordinate (e1) at (-1.2,0); \coordinate (e2) at (1.2,0); \coordinate (e3) at (0,-1.2);
  \pdiam{o}{e1} \pdiam{o}{e2} \pdiam{o}{e3} \foreach \p in {e1,e2,e3} \node[gv] at (\p) {}; \node[gv ann] at (o) {};
  \node[flabel] at (0,0.95) {$\mathscr{D}_3(Q,x)$};
 \end{scope}
 \node[fpanel] at (1.85,-2.25) {(a)};
\end{scope}
\begin{scope}[xshift=8.7cm,yshift=-0.35cm]
 \coordinate (v1) at (-0.95,0); \coordinate (v2) at (0.55,0); \coordinate (v3) at (-0.2,1.0); \coordinate (v4) at (-0.2,-1.0); \coordinate (v5) at (1.25,0.55);
 \node[bdot=figCell] at (v1) {}; \node[bdot=figPink] at (v2) {}; \draw[bset=figOrange] (v3) -- (v5); \node[bdot=figYellow] at (v4) {};
 \draw[ge] (v1) -- (v2) (v3) -- (v1) -- (v4) (v3) -- (v2) -- (v4) (v3) -- (v5) (v5) to[out=-75,in=10] (v4);
 \foreach \p in {v1,v2,v3,v4,v5} \node[gv] at (\p) {};
 \draw[garrow] (1.75,0) -- (2.35,0);
 \begin{scope}[xshift=3.6cm]
  \coordinate (v1) at (-0.8,0); \coordinate (v2) at (0.8,0); \coordinate (v3) at (0,1.0); \coordinate (v4) at (0,-1.0);
  \draw[ge] (v1) -- (v2) (v3) -- (v1) -- (v4) (v3) -- (v2) -- (v4) (v3) to[out=-15,in=90] (1.25,0) to[out=-90,in=15] (v4);
  \node[gv bs=figCell] at (v1) {}; \node[gv bs=figPink] at (v2) {}; \node[gv bs=figOrange] at (v3) {}; \node[gv bs=figYellow] at (v4) {};
 \end{scope}
 \node[fpanel] at (1.6,-1.9) {(b)};
\end{scope}
\begin{scope}[xshift=-1.6cm,yshift=-4.0cm]
 \foreach \i in {0,...,5} \coordinate (c\i) at (1.35*\i,0);
 \draw[bset=figYellow] (c1) -- ($(c1)!0.5!(c2)+(0,0.36)$) -- (c2) -- ($(c1)!0.5!(c2)+(0,-0.36)$) -- cycle; \fill[figYellow,opacity=0.85] (c1) -- ($(c1)!0.5!(c2)+(0,0.36)$) -- (c2) -- ($(c1)!0.5!(c2)+(0,-0.36)$) -- cycle;
 \draw[bset=figYellow] (c3) -- ($(c3)!0.5!(c4)+(0,0.36)$) -- (c4) -- ($(c3)!0.5!(c4)+(0,-0.36)$) -- cycle; \fill[figYellow,opacity=0.85] (c3) -- ($(c3)!0.5!(c4)+(0,0.36)$) -- (c4) -- ($(c3)!0.5!(c4)+(0,-0.36)$) -- cycle;
 \pdiam{c0}{c1} \pdiam{c1}{c2} \pdiam{c2}{c3} \pdiam{c3}{c4} \pdiam{c4}{c5}
 \foreach \i in {0,5} \node[gv] at (c\i) {}; \foreach \i in {1,2,3,4} \node[gv ann] at (c\i) {};
 \foreach \i in {1,...,5} \node[flabel] at (1.35*\i-0.675,-0.72) {$Q_{\i}$};
 \draw[garrow] (7.2,0) -- (7.8,0);
 \begin{scope}[xshift=8.3cm]
  \foreach \i in {0,...,3} \coordinate (c\i) at (1.35*\i,0);
  \pdiam{c0}{c1} \pdiam{c1}{c2} \pdiam{c2}{c3} \foreach \i in {0,...,3} \node[gv ann] at (c\i) {};
  \node[flabel] at (2.0,-0.75) {$\mathscr{C}_3(Q;x,y)$};
 \end{scope}
 \node[fpanel] at (6.2,-1.25) {(c)};
\end{scope}
\end{tikzpicture}
\caption{The three constructions in the proof of \cref{lem:planttree}, for $j=3$. (a) Three leaf blocks of the same rooted type and their remainder $G_{\Qcal}$ (yellow). The contraction of the remainder to one vertex gives a $3$-daisy. (b) A $2^=$-plant that is not a $2$-tree, with a spanning minor model of $K_4$ (four colors). The contraction of the four branch sets gives $K_4$. (c) Five blocks on a path of the block-cut tree. The blocks $Q_1$, $Q_3$, and $Q_5$ have the same ordered type. The contraction of the blocks $Q_2$ and $Q_4$ (yellow) gives a $3$-chain. Cut vertices are magenta.}
\label{fig_planttree2}
\end{figure}
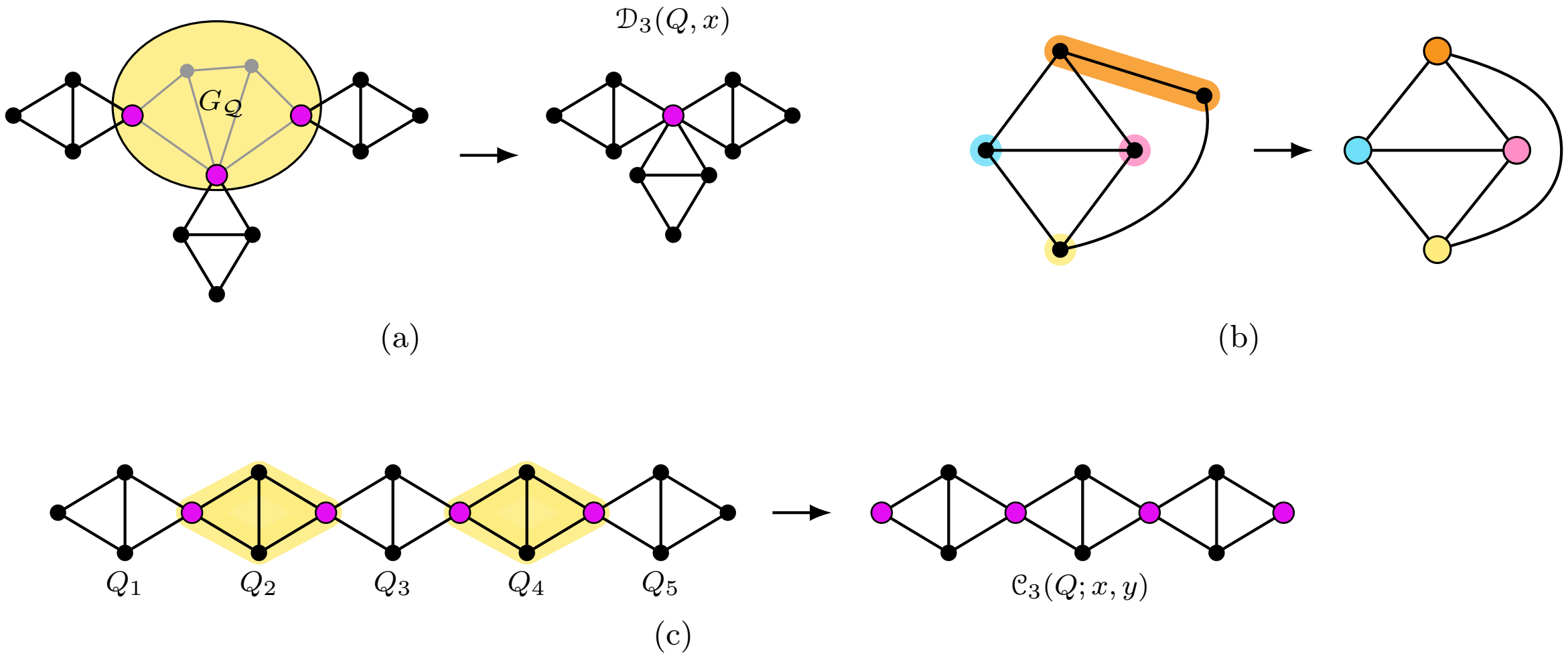

The next lemma extends \cite[Lemma~3.7]{KominatosMT26Obstructions}, in which all blocks are triangles. Here, every block is a $2^=$-plant with $j+1$ vertices, and this plant need not be a $2$-tree. A block that is not a $2$-tree contains $K_4$ as a minor. If there are many such blocks, then the graph has a minor whose blocks are many copies of $K_4$, and by \cref{obs:K4blocks} the density of this minor is at least $a_j$. This is why the lemma also excludes the graphs in $\Fge{a_j}$. The three constructions of the proof are shown in \cref{fig_planttree2}.

\begin{lemma}\label{lem:planttree}
Let $j,k\in\Nbbb_{\geq 2}$ and let $G$ be a connected graph such that every block of $G$
with more than one vertex is a $(j+1)$-vertex $2^=$-plant. If $G$ excludes every graph in
$\Fge{a_j}\cup\Dcal_{j,k}\cup\Ccal_{j,k}$,
then $G$ has at most
\[
 b_j(k)=1+\bigl(r_j(k-1)+\ell_j\bigr)\cdot\bigl(t_j(k-1)+\ell_j-1\bigr)
\]
blocks with more than one vertex.
\end{lemma}

\begin{proof}
As $t_j\geq 1$ and $k\geq 2$, we have $b_j(k)\geq 1$. So, we may assume that $G$ has at least two blocks. As $G$ is connected, every block of $G$ is a $(j+1)$-vertex $2^=$-plant (see \cref{fig_planttree}).

A block $Q$ that is not a $2$-tree contains $K_4$ as a minor, by \ref{pb_K4}. As $Q$ is connected, \cref{obs:spanning} gives a spanning minor model of $K_4$ in $Q$. We fix such a model and call the partition of $V(Q)$ into its four branch sets the \emph{$K_4$-partition} of $Q$. If we contract each of the four sets to one vertex, then the block $Q$ becomes a copy of $K_4$.

\medskip\noindent\emph{Leaves.} We prove that the block-cut tree of $G$ has at most $u=r_j(k-1)+\ell_j$ leaves. Let $\Qcal$ be a set of leaf blocks, and let $G_\Qcal$ be the graph obtained from $G$ by deleting those vertices of the blocks in $\Qcal$ that are not cut vertices. The graph $G_\Qcal$ is connected and contains the cut vertex of every block in $\Qcal$. We call $G_\Qcal$ the \emph{remainder} of $\Qcal$. If we contract the remainder of $\Qcal$ to a single vertex, then we obtain a graph whose blocks are the blocks in $\Qcal$, and all these blocks have one common vertex.

First, let $\Qcal$ be the set of the leaf blocks that are $2$-trees. If $Q\in\Qcal$ has the cut vertex $x$, then $(Q,x)$ has one of the $r_j$ rooted isomorphism types. If $|\Qcal|>r_j(k-1)$, then $k$ of the blocks in $\Qcal$ have the same rooted type $(Q,x)$, and the contraction of the remainder of these $k$ blocks gives $\mathscr{D}_k(Q,x)\in\Dcal_{j,k}$ as a minor of $G$, a contradiction. So, at most $r_j(k-1)$ leaf blocks are $2$-trees.

Second, let $\Qcal$ be the set of the leaf blocks that are not $2$-trees, and let $s=|\Qcal|$. If $s\geq 1$, we contract the remainder of $\Qcal$ to a single vertex, and then we contract every block in $\Qcal$ along its $K_4$-partition. The result is $\mathscr{D}_s(K_4)$. If $s>\ell_j$, then the density of $\mathscr{D}_s(K_4)$ is at least $a_j$ by \cref{obs:K4blocks}, so $\mathscr{D}_s(K_4)$ contains a graph in $\Fge{a_j}$ as a minor, a contradiction. So, $s\leq\ell_j$.

\medskip\noindent\emph{Paths.} We prove that every path of the block-cut tree of $G$ contains at most $p=t_j(k-1)+\ell_j$ blocks. Let $Q_1c_1Q_2\cdots c_{\ell-1}Q_\ell$ be a path of the block-cut tree, where $Q_1,\dots,Q_\ell$ are blocks and $c_1,\dots,c_{\ell-1}$ are cut vertices. We delete all vertices of $G$ outside $Q_1\cup\dots\cup Q_\ell$.

First, let $s$ be the number of the blocks $Q_i$ that are not $2$-trees. If $s\geq 1$, we contract every $Q_i$ that is a $2$-tree to one vertex, and every other $Q_i$ along its $K_4$-partition. The resulting graph is connected, and its blocks are $s$ copies of $K_4$. Here it is possible that the two cut vertices $c_{i-1}$ and $c_i$ of a block $Q_i$ belong to the same part of the $K_4$-partition of $Q_i$. But after the contraction, two consecutive copies of $K_4$ still have exactly one common vertex, so this causes no problem. %
By \cref{obs:K4blocks}, $s\leq\ell_j$, as in the proof for the leaves.

Second, we consider the blocks $Q_i$ that are $2$-trees. If $1<i<\ell$, we assign to $Q_i$ the ordered pair $(c_{i-1},c_i)$. We assign to $Q_1$ an ordered pair $(y,c_1)$ and to $Q_\ell$ an ordered pair $(c_{\ell-1},y')$, where $y\in V(Q_1)\setminus\{c_1\}$ and $y'\in V(Q_\ell)\setminus\{c_{\ell-1}\}$ are arbitrary vertices. If more than $t_j(k-1)$ of the blocks $Q_i$ are $2$-trees, then $k$ of them have the same type $(Q;x,y)$, that is, for each two of them there is an isomorphism that maps the ordered pair of the one to the ordered pair of the other. We delete the vertices that lie before the first and after the last of these $k$ blocks on the path, and we contract to one vertex the union of all blocks between two consecutive ones. The result is $\mathscr{C}_k(Q;x,y)\in\Ccal_{j,k}$, a contradiction. So, at most $t_j(k-1)$ of the blocks $Q_i$ are $2$-trees.

\medskip\noindent\emph{Counting.} All leaves of the block-cut tree are blocks. A path of the block-cut tree with $p$ blocks has $2p-1$ nodes. So, the diameter of the block-cut tree is at most $2p-2$, and some node of the tree has distance at most $p-1$ from every other node. The paths from this node to the at most $u$ leaves contain all nodes of the tree. Therefore, the tree has at most $1+u(p-1)=b_j(k)$ nodes, and $G$ has at most $b_j(k)$ blocks.
\end{proof}

For example, let $j=2$. Then $r_2=t_2=1$, $\ell_2=0$, and every block is a triangle. \cref{lem:planttree} says that a connected graph whose blocks are triangles has at most $b_2(k)=1+(k-1)(k-2)$ blocks if it excludes the $k$-daisy and the $k$-chain of $K_3$ and all graphs of $\Fge{\nicefrac{3}{2}}$.

We now apply \cref{lem:planttree} to the subgraph $R$ of \cref{lem:exploration}. The next corollary says that this subgraph is almost the whole graph if the density is between $a_{j-1}$ and $a_j$.

\begin{corollary}\label{lem:structure}
Let $j\in\Nbbb_{\geq 2}$ and let $H$ be a strictly minor-balanced graph with $a_{j-1}\leq d(H)<a_j$. By \cref{lem:coverage},
every edge of $H$ lies in a $(j+1)$-vertex $2^=$-plant or in a $2^+$-plant, so \cref{lem:exploration} applies to $H$. Let $u,q,z$ and
$R$ be as in \cref{lem:exploration}. Then $q+jz\leq 2j-2$. In particular, $R$ is obtained from $H$ by
deleting at most $4j-4$ edges, $R$ has at most $2j-1$ connected components, and every block of $R$
with more than one vertex is a $(j+1)$-vertex $2^=$-plant. %
\end{corollary}

\begin{proof}
By \cref{lem:exploration}, $n(H)=1+ju+q$ and $m(H)=(2j-1)u+2q+z$. Therefore,
\[
 jm(H)-(2j-1)n(H)=q+jz-(2j-1).
\]
We have $d(H)=m(H)/n(H)<a_j=(2j-1)/j$, that is, $jm(H)<(2j-1)n(H)$. So, $q+jz<2j-1$, and, as $q+jz$ is an integer, $q+jz\leq 2j-2$.

The number of connected components of $R$ is $q+1\leq q+jz+1\leq 2j-1$. The number of deleted edges is $m(H)-m(R)=2q+z$. As $z\leq 2jz$, we have $2q+z\leq 2q+2jz=2(q+jz)\leq 4j-4$. The statement on the blocks of $R$ is part of \cref{lem:exploration}. %
\end{proof}

\begin{lemma}\label{lem:gap}
Let $j,k\in\Nbbb_{\geq 2}$ and let
\[
 n_j(k)=(2j-1)\cdot\bigl(j\cdot b_j(k)+1\bigr)\qquad\text{and}\qquad
 g_j(k)=a_j-\frac{1}{j\cdot n_j(k)}.
\]
Every non-empty graph $G$ that excludes every graph in
$\Fge{a_j}\cup\Dcal_{j,k}\cup\Ccal_{j,k}$ satisfies
$d(G)\leq g_j(k)$, and we have $a_{j-1}<g_j(k)<a_j$.
\end{lemma}

\begin{proof}
The definition of $g_j(k)$ gives $g_j(k)<a_j$. As $a_j-a_{j-1}=\frac{1}{j(j-1)}$ and $n_j(k)>j-1$, we also have $g_j(k)>a_{j-1}$.

If some minor of $G$ had density at least $a_j$, then a minor-minimal graph among these minors would belong to $\Fge{a_j}$, a contradiction. Hence, every minor of $G$ has density less than $a_j$. Among the minors of $G$ of maximum density, let $H$ be one that minimizes $n(H)+m(H)$. By this choice, every non-empty proper minor of $H$ has density smaller than $d(H)$. So, $H$ is strictly minor-balanced, and $d(G)\leq d(H)<a_j$. If $d(H)<a_{j-1}$, then $d(G)<a_{j-1}<g_j(k)$, and the lemma holds.

Suppose that $d(H)\geq a_{j-1}$, and let $u$, $q$, $z$, and $R$ be as in \cref{lem:structure}. The graph $R$ has $q+1\leq 2j-1$ connected components. Each connected component of $R$ is a connected subgraph of $H$, and $H\leq G$, so it excludes every graph in $\Fge{a_j}\cup\Dcal_{j,k}\cup\Ccal_{j,k}$. By \cref{lem:planttree}, each connected component of $R$ has at most $b_j(k)$ blocks with more than one vertex. As $R$ has $u$ such blocks, $u\leq (q+1)\cdot b_j(k)$. Therefore,
\[
 n(H)=1+ju+q\leq (q+1)(j\cdot b_j(k)+1)\leq n_j(k).
\]
Since $d(H)=m(H)/n(H)<a_j=(2j-1)/j$, the integer $(2j-1)n(H)-jm(H)$ is positive, so it is at least one. We divide the inequality $(2j-1)n(H)-jm(H)\geq1$ by $jn(H)$ and obtain
\[
 a_j-d(H)\geq \frac{1}{j\cdot n(H)}\geq \frac{1}{j\cdot n_j(k)}.
\]
Hence, $d(G)\leq d(H)\leq g_j(k)$.
\end{proof}

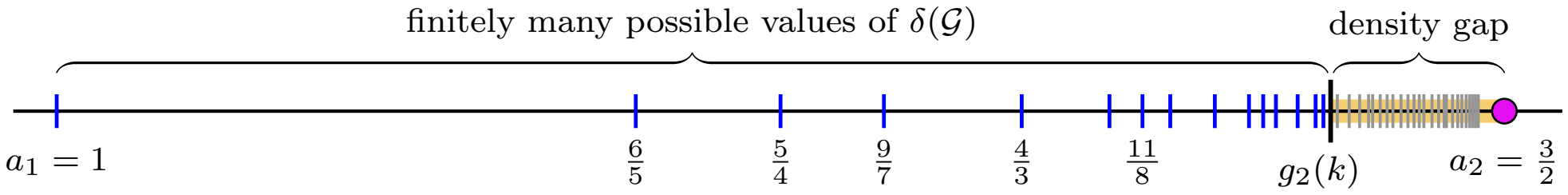
\begin{figure}[!htb]
\centering
\begin{tikzpicture}[x=24cm,y=1cm]
\draw[ge mark,line cap=butt] (1.44,0) -- (1.5,0);
\draw[ge] (0.985,0) -- (1.52,0);
\foreach \t in {1.2,1.25,1.2857,1.3333,1.3636,1.375,1.3846,1.4,1.4118,1.4167,1.4211,1.4286,1.4348,1.4375}
  \draw[figBlue,line width=0.9pt] (\t,-0.14) -- (\t,0.14);
\foreach \t in {1.4423,1.4464,1.45,1.4531,1.4545,1.4571,1.4595,1.4615,1.4643,1.4667,1.4688,1.4706,1.4722,1.475,1.4773,1.4792,1.48,1.4821,1.4839,1.4853,1.4868,1.488,1.489,1.49,1.491}
  \draw[figGray,line width=0.7pt] (\t,-0.14) -- (\t,0.14);
\draw[figBlue,line width=0.9pt] (1,-0.14) -- (1,0.14);
\draw[line width=1.1pt] (1.44,-0.26) -- (1.44,0.26);
\node[gv ann] at (1.5,0) {};
\node[flabel] at (1,-0.42) {$a_1=1$}; \node[flabel] at (1.5,-0.42) {$a_2=\frac32$}; \node[flabel] at (1.436,-0.5) {$g_2(k)$};
\node[flabel] at (1.2,-0.42) {$\frac65$}; \node[flabel] at (1.25,-0.42) {$\frac54$}; \node[flabel] at (1.2857,-0.42) {$\frac97$}; \node[flabel] at (1.3333,-0.42) {$\frac43$}; \node[flabel] at (1.375,-0.42) {$\frac{11}{8}$};
\draw[line width=0.6pt,decorate,decoration={calligraphic brace,amplitude=1.6mm}] (1.0,0.32) -- (1.439,0.32) node[midway,above=2mm,flabel] {finitely many possible values of $\delta(\Gcal)$};
\draw[line width=0.6pt,decorate,decoration={calligraphic brace,amplitude=1.6mm}] (1.441,0.32) -- (1.5,0.32) node[midway,above=2mm,flabel] {density gap};
\end{tikzpicture}
\caption{The density gap below $a_2$ (the position of $g_2(k)$ is not to scale). The ticks are elements of $\Lbbb\cap[a_1,a_2)$. This set is infinite, and $a_2$ (magenta) is its only accumulation point. If a class $\Gcal$ satisfies the hypotheses of \cref{thm:acc} for $j=2$, then $\delta(\Gcal)$ does not belong to the interval between $g_2(k)$ and $a_2$ (gold), although this interval contains infinitely many elements of $\Lbbb$ (gray ticks). So, if $\delta(\Gcal)\geq a_1$, then $\delta(\Gcal)$ is one of finitely many numbers (blue ticks).}
\label{fig_gapline}
\end{figure}

Let $c$ be a real number and let $\varepsilon>0$. We say that a class $\Gcal$ has
\emph{density gap} $\varepsilon$ below $c$ if $\delta(\Gcal)\leq c-\varepsilon$. The next subsection proves, with \cref{lem:gap}, that every class satisfying the hypotheses of
\cref{thm:acc} has the density gap
\[
 a_j-g_j(k)=\frac{1}{j\cdot n_j(k)}
\]
below $a_j$; see \cref{fig_gapline}. We use this fact twice. First, the density gap is positive, so $\delta(\Gcal)<a_j$, and we need this strict inequality for the classification at the strict threshold $a_j$ in \cref{thmA}.\textit{ii}. Second, the size of the density gap $\frac{1}{j\cdot n_j(k)}$ %
bounds the running time of the algorithm in \cref{thm:compute}, which computes $\delta(\Gcal)$: only finitely many elements of $\Lbbb\cap[a_{j-1},a_j)$ are at most $g_j(k)$, and the algorithm tests these numbers one after the other. In \cref{lem:candidates}, the set of these candidates for the value $\delta(\Gcal)$ is denoted by $\Delta_i(u)$, where $i$ is the integer with $a_{i-1}\leq\delta(\Gcal)<a_i$ and $u$ is a number that depends on the density gap.

There are two further density
gaps in this paper: the density gap $\frac{1}{e_k}$ below $2$ in \cref{twoalg:lem:cutoff}, and
the density gap $\frac{1}{j\,n_j^*(n)}$ below $a_j$ in \cref{lem:input-gap}. The constants
$b_j(k)$ and $n_j(k)$ depend on $r_j$ and $t_j$. By \cref{cor:gap-constants} in
Appendix~\ref{sec:estimates}, both $b_j(k)$ and $n_j(k)$ are $2^{\Ocal(j)}k^2$, so the density gap below $a_j$ satisfies $a_j-g_j(k)\geq2^{-\Ocal(j)}k^{-2}$.

\subsection{Attachments and Erd\H{o}s--P\'osa edge counting}
\label{sec:edge-counting}

In this subsection, we delete a vertex set $S$ of bounded size from a graph $G$, and we count the edges of $G$ in three groups. The method follows \cite[Lemma~3.11]{KominatosMT26Obstructions}.

\begin{figure}[htbp]
\centering
\begin{tikzpicture}
\draw[greg set] (0,0) ellipse (0.6cm and 1.95cm); \node[flabel] at (0,2.2) {$S$};
\coordinate (s1) at (0,1.2); \coordinate (s2) at (0,0); \coordinate (s3) at (0,-1.2);
\draw[greg light] (3.2,1.75) circle (0.68cm); \draw[greg light] (3.2,0.1) circle (0.62cm);
\draw[greg light] (3.2,-1.65) circle (0.75cm); \draw[greg light] (6.6,0.1) circle (0.7cm);
\coordinate (p1) at (2.85,1.95); \coordinate (p2) at (3.55,1.95); \coordinate (p3) at (3.2,1.42);
\draw[ge hlp] (s1) -- (p1) (p1) -- (p3) -- (p2);
\coordinate (q1) at (2.9,0.1); \coordinate (q2) at (3.5,0.1);
\draw[ge hl] (s1) -- (q1) (s3) -- (q1) (s1) -- (s2); \draw[ge] (q1) -- (q2);
\coordinate (r1) at (2.87,-1.35); \coordinate (r2) at (3.53,-1.35); \coordinate (r3) at (2.87,-1.95); \coordinate (r4) at (3.53,-1.95);
\draw[ge hl] (s2) -- (r1); \draw[ge] (r1) -- (r2) -- (r4) -- (r3) -- (r1) -- (r4) (r2) -- (r3);
\coordinate (f1) at (6.3,-0.12); \coordinate (f2) at (6.9,-0.12); \coordinate (f3) at (6.6,0.42);
\draw[ge] (f1) -- (f2) -- (f3) -- cycle;
\foreach \p in {p1,p2,p3,q1,q2,r1,r2,r3,r4,f1,f2,f3} \node[gv] at (\p) {};
\foreach \p in {s1,s2,s3} \node[gv set] at (\p) {};
\node[flabel,right] at (4.05,1.75) {poor}; \node[flabel,right] at (4.05,0.1) {rich};
\node[flabel,right] at (4.05,-1.65) {rich}; \node[flabel,right] at (7.45,0.1) {free};
\node[flabel] at (1.45,1.95) {$E^p$}; \node[flabel] at (1.75,-0.2) {$E^s$}; \node[flabel] at (1.5,-1.0) {$E^s$};
\node[flabel] at (3.2,-2.2) {$E^r$}; \node[flabel] at (3.2,-0.28) {$E^r$}; \node[flabel] at (6.6,-0.38) {$E^r$};
\end{tikzpicture}
\caption{The three groups of edges in the proof of \cref{lem:edge-counting}. The set $S$ is the gray region with the white squares, and
the components of $G-S$ are the light blue regions. The edges on a pink band form $E^p$:
the edges inside poor components and the edges between poor components and $S$. The edges without a band
form $E^r$: the edges inside rich and free components. The edges on a gold band
form $E^s$: the edges inside $S$ and the edges between $S$ and rich components. The upper
rich component has two neighbors in $S$. The lower rich component has one neighbor in $S$, and it contains $K_4$.
The number of the edges in $E^s$ is at most a constant that does not depend on $G$.}
\label{fig_edge_counting}
\end{figure}
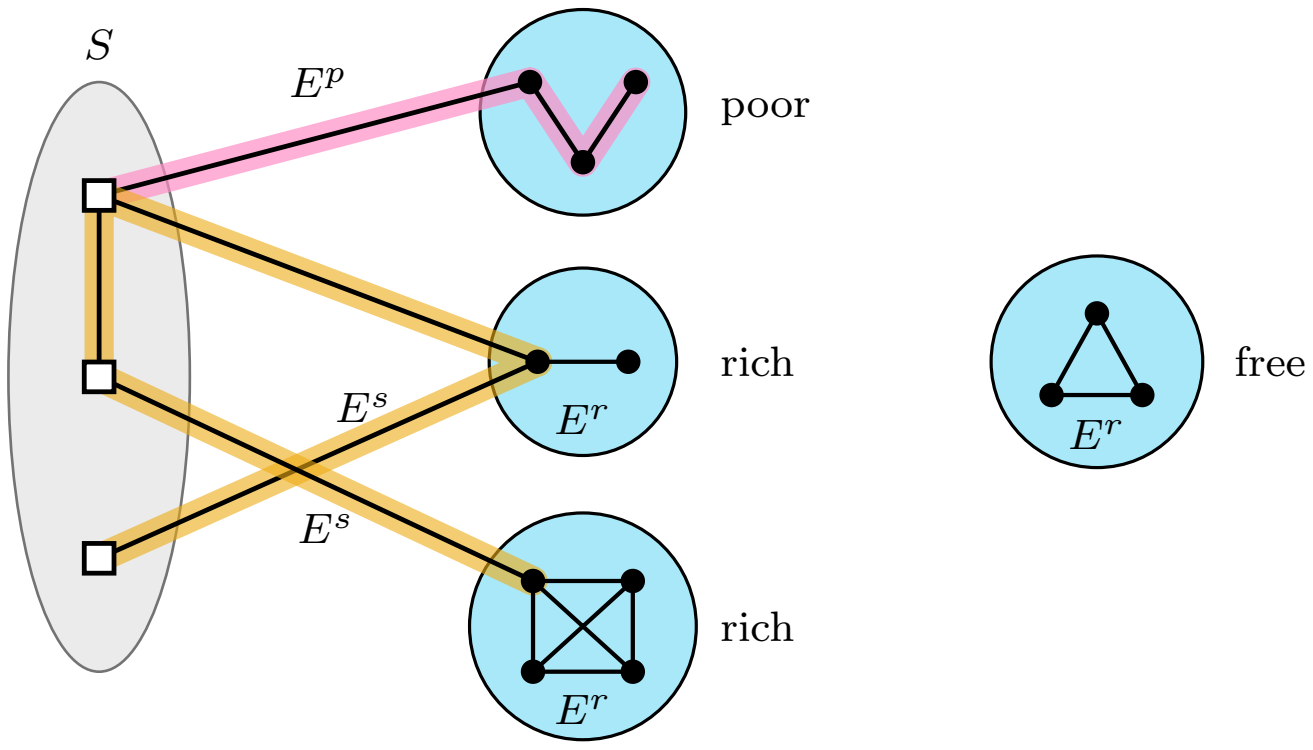

For $j,k\in\Nbbb_{\geq2}$, let
\[
 \Ycal_{j,k}=\Dcal_{j,k}\cup\{\mathscr D_k(K_4),\mathscr M_k\}.
\]
Let $S\subseteq V(G)$. We distinguish three kinds of connected components $Z$ of $G-S$ (see \cref{fig_edge_counting}):
\begin{itemize}
\item $Z$ is \emph{poor} if it has exactly one neighbor $x$ in $S$, and
$G[V(Z)\cup\{x\}]$ excludes $K_4$ and every $2$-tree with $j+1$ vertices.
\item $Z$ is \emph{free} if it has no neighbor in $S$.
\item $Z$ is \emph{rich} if it is neither poor nor free. So, a rich component either has at least two neighbors in $S$, or it has
exactly one neighbor $x$ in $S$ and $G[V(Z)\cup\{x\}]$ contains $K_4$ or a $2$-tree with $j+1$ vertices as a minor.
\end{itemize}
For a poor component $Z$, we count the edges of $Z$ together with the edges between $Z$ and $S$, and \cref{cor:poor} bounds their number.
If $j=2$, then $\Tcal^2_{j+1}=\{K_3\}$, so a poor component is a tree that is joined to $S$ by one edge,
as in the proof of \cite[Lemma~3.11]{KominatosMT26Obstructions}. If $j\geq 3$, then a poor component can contain cycles, and it can be joined to $S$ by several edges.

The next lemma bounds the number of rich components and the number of edges between $S$ and one component.

\begin{lemma}\label{lem:attach}
Let $j,k\in\Nbbb_{\geq 2}$, let $G$ be a graph that excludes every graph in $\Ycal_{j,k}$, and let
$S\subseteq V(G)$ with $|S|=s$. The following hold:
\begin{enumerate}[label=\textit{\roman*.}]
\item Every poor component $Z$ of $G-S$ satisfies
$m(Z)+|E_G(S,V(Z))|\leq a_{j-1}n(Z)$.
\item The number of rich components of $G-S$ is at most
$c_j(s,k)=(r_j+1)(k-1)s+k\binom{s}{2}$.
\item For every component $Z$ of $G-S$, at most
$e_j(s,k)=s(jk)^2$ edges join $S$ to $V(Z)$.
\end{enumerate}
\end{lemma}

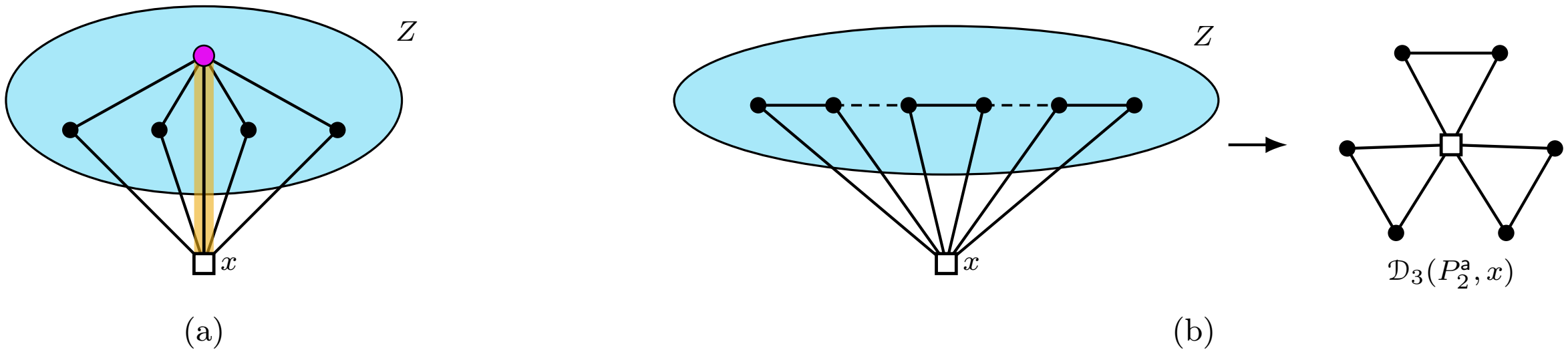
\begin{figure}[!htb]
\centering
\begin{tikzpicture}[scale=0.98]
\begin{scope}
 \coordinate (x) at (0,-1.2); \coordinate (c) at (0,0.9);
 \draw[greg light] (0,0.45) ellipse (2.0cm and 0.95cm); \node[flabel] at (2.05,1.15) {$Z$};
 \foreach \i/\p in {1/-1.35,2/-0.45,3/0.45,4/1.35} { \coordinate (l\i) at (\p,0.15); \draw[ge] (c) -- (l\i); \draw[ge] (x) -- (l\i); }
 \draw[ge hl] (x) -- (c);
 \foreach \i in {1,...,4} \node[gv] at (l\i) {}; \node[gv ann] at (c) {}; \node[gv set] at (x) {};
 \node[flabel, right=3pt] at (x) {$x$};
 \node[fpanel] at (0,-1.9) {(a)};
\end{scope}
\begin{scope}[xshift=5.6cm]
 \coordinate (x) at (1.9,-1.2);
 \draw[greg light] (1.9,0.45) ellipse (2.75cm and 0.75cm); \node[flabel] at (4.5,1.1) {$Z$};
 \foreach \i in {1,...,6} \coordinate (v\i) at (0.76*\i-0.76,0.4);
 \draw[ge] (v1) -- (v2) (v3) -- (v4) (v5) -- (v6); \draw[ge opt] (v2) -- (v3) (v4) -- (v5);
 \foreach \i in {1,...,6} \draw[ge] (x) -- (v\i);
 \foreach \i in {1,...,6} \node[gv] at (v\i) {}; \node[gv set] at (x) {};
 \node[flabel, right=3pt] at (x) {$x$};
 \draw[garrow] (4.75,0) -- (5.35,0);
 \begin{scope}[xshift=7.0cm,yshift=0cm]
  \coordinate (o) at (0,0);
  \foreach \t in {90,210,330} { \draw[ge] (o) -- (\t-28:1.05) -- (\t+28:1.05) -- cycle; \node[gv] at (\t-28:1.05) {}; \node[gv] at (\t+28:1.05) {}; }
  \node[gv set] at (o) {}; \node[flabel] at (0,-1.3) {$\mathscr{D}_3(P_2\ap,x)$};
 \end{scope}
 \node[fpanel] at (4.4,-1.9) {(b)};
\end{scope}
\end{tikzpicture}
\caption{The proof of \cref{lem:attach}.\textit{iii}. Every branch set of the minor in $Z$ (light blue region) contains a neighbor of the vertex $x\in S$ (white square), so $x$ is adjacent to all vertices of the minor. (a) If the minor is a star, then $x$ and the center of the star (magenta) are the endpoints of the spine (gold) of the graph $\mathscr M_{jk}$. (b) If the minor is a path with $jk$ vertices, we delete $k-1$ edges of the path (dashed) and obtain a $k$-daisy of the $2$-tree $P_j\ap$ with center $x$; here, $j=2$ and $k=3$.}
\label{fig_attach}
\end{figure}

\begin{proof}
\emph{i.} %
This is \cref{cor:poor}.

\emph{ii. Rich components.}
Let $x\in S$. We first consider the rich components whose only neighbor in $S$ is $x$.
For each such component $Z$, the graph $G[V(Z)\cup\{x\}]$ is connected and has a minor $A$ that is either
$K_4$ or a member of $\Tcal^2_{j+1}$. By \cref{obs:spanning}, there is a spanning minor model of $A$ in $G[V(Z)\cup\{x\}]$. Let $v$ be the vertex of $A$ whose branch set contains $x$. We assign to $Z$ the rooted graph $(A,v)$. Up to isomorphism, there are at most $r_j+1$ such rooted graphs: $r_j$ of them come from $\Tcal^2_{j+1}$ and one comes from $K_4$.

If there are more than $(r_j+1)(k-1)$ such components, then $k$ of them have the same rooted
graph $(A,v)$. Their minor models have only the vertex $x$ in common, and $x$ is represented at $v$ in each of them. So, the union of the $k$ models is a minor model of the daisy
$\mathscr D_k(A,v)$, which belongs to $\Ycal_{j,k}$, a contradiction. Therefore, there are at most $(r_j+1)(k-1)$ such components for each $x\in S$, and at
most $(r_j+1)(k-1)s$ such components for all $x\in S$ together.

Now we consider the rich components that have at least two neighbors in $S$. We assign to each such
component one pair $\{x,y\}$ of its neighbors in $S$. Suppose that the same pair $\{x,y\}$ is assigned to $p\ge k+1$ components.
The contraction of each of these components to a single vertex gives $K_{2,p}$, and the contraction of one edge of $K_{2,p}$ gives the $(p-1)$-diamond $\mathscr M_{p-1}$. The graph $\mathscr M_{p-1}$ contains $\mathscr M_k$ as a subgraph, a contradiction. Hence, each pair $\{x,y\}$ is assigned to at most $k$ components, and there are at most $k\binom{s}{2}$ rich components with at least two neighbors in $S$. The sum of the two bounds is $c_j(s,k)$.

\emph{iii. Edges from $S$ to one component.}
Let $x\in S$, let $Z$ be a component of $G-S$, and let $X=N_G(x)\cap V(Z)$. We show that $|X|\leq(jk)^2$. Suppose that $|X|>(jk)^2$. By \cref{lem:pathstar}, the connected graph $Z$ contains $K_{1,jk}$ or $P_{jk}$ as an $X$-minor. As every branch set contains a vertex of $X$, the vertex $x$ is adjacent to every vertex of this minor; see \cref{fig_attach}.

If the minor is the star $K_{1,jk}$, then the star and $x$ form the $jk$-diamond $\mathscr M_{jk}$, whose spine joins $x$ and the center of the star. The graph $\mathscr M_{jk}$ contains $\mathscr M_k$ as a subgraph, a contradiction.

If the minor is the path $P_{jk}$, let $v_1,\dots,v_{jk}$ be its vertices in the order of the path. We divide the path into $k$ subpaths with $j$ consecutive vertices each, and we delete the $k-1$ edges between consecutive subpaths. All vertices of the subpaths
are adjacent to $x$. So, we obtain $k$ copies of the fan $P_j\ap$ that have only their apex $x$ in common, that is, the daisy
$\mathscr D_k(P_j\ap,x)$. Since $P_j\ap$ is a $2$-tree with $j+1$ vertices, this daisy
belongs to $\Dcal_{j,k}$, a contradiction.

Hence, at most $(jk)^2$ edges join $x$ to $V(Z)$. The sum over the $s$ vertices of $S$ gives $|E_G(S,V(Z))|\leq s(jk)^2$.
\end{proof}

By \cref{cor:gap-constants} in Appendix~\ref{sec:estimates}, the bound in part~\textit{ii} of
\cref{lem:attach} satisfies $c_j(s,k)\leq(2^{3j}+1)ks+k\binom{s}{2}$.

The next lemma is the counting argument for all thresholds below two. The number $b$ of the lemma is an upper bound on the density of the connected graphs that remain after the deletion of $S$. The lemma says that the same number bounds the density of all graphs of the class, up to an additive constant for the number of edges.

\begin{lemma}\label{lem:edge-counting}
Let $j,k\in\Nbbb_{\geq2}$, $p\in\Nbbb_{\geq1}$, and $b\geq a_{j-1}$.
Let $\Rcal$ be a finite set of connected graphs that contains a planar graph,
and let $\Gcal$ be a graph class that excludes every graph in
$\Ycal_{j,k}$ and the graph $p\cdot F$ for every $F\in\Rcal$. Suppose that $m(X)\leq b\cdot n(X)$ for every connected graph $X$ that excludes every graph in $\Rcal$ and is a subgraph of a graph in $\Gcal$.
Then there is a constant $c$ such that
\[
 m(G)\leq b\cdot n(G)+c\qquad\text{for every }G\in\Gcal.%
\]
In particular, if $\Gcal$ is minor-closed, then $\delta(\Gcal)\leq b$.
\end{lemma}

\begin{proof}
Let $G\in\Gcal$ and let $t=|\Rcal|(p-1)+1$. Suppose that $G$
contains $t$ pairwise vertex-disjoint connected subgraphs, each of which
contains a graph of $\Rcal$ as a minor. By the choice of $t$, there is a graph $F\in\Rcal$ that is a minor of at least $p$ of these subgraphs. So, $p\cdot F$ is a minor of $G$, a contradiction. Hence, $G$ does not contain $t$ such subgraphs.

By \cref{prop:EP}, there is a set $S\subseteq V(G)$ such that
$G-S$ excludes every graph in $\Rcal$ and $|S|\leq s_*$, where $s_*=f_{\Rcal}(t)$.
The number $s_*$ does not depend on $G$.

We partition the edges of $G$ into three sets (see \cref{fig_edge_counting}):
\begin{itemize}
\item $E^p$ contains the edges inside poor components of $G-S$ and the edges between these components and $S$;
\item $E^r$ contains the edges inside rich components and the edges inside free components of $G-S$;
\item $E^s$ contains the edges inside $S$ and the edges between $S$ and the rich components of $G-S$.
\end{itemize}
Every edge of $G$ belongs to exactly one of these sets, because there are no edges between different components of $G-S$ and no edges between $S$ and the free components.
Let $m^p=|E^p|$, $m^r=|E^r|$, and $m^s=|E^s|$. Let $n^p$ be the
number of vertices in poor components, let $n^r$ be the number of vertices in rich and free components,
and let $n^s=|S|$. So,
\[
 m(G)=m^p+m^r+m^s\qquad\text{and}\qquad n(G)=n^p+n^r+n^s.
\]

\emph{The set $E^p$.}
By part~\textit{i} of \cref{lem:attach}, $m(Z)+|E_G(S,V(Z))|\leq a_{j-1}n(Z)$ for every poor component $Z$. The sum over all poor components gives
$m^p\leq a_{j-1}n^p$.

\emph{The set $E^r$.}
Every rich or free component $Z$ is a connected subgraph of $G-S$, so it excludes every graph in $\Rcal$. By the hypothesis of the lemma, $m(Z)\leq b\cdot n(Z)$. The sum over all rich and free components gives
$m^r\leq b\,n^r$.

\emph{The set $E^s$.}
There are at most $\binom{|S|}{2}$ edges inside $S$. By parts~\textit{ii} and~\textit{iii} of \cref{lem:attach}, there are at most
$c_j(|S|,k)$ rich components, and at most $e_j(|S|,k)$ edges join $S$ to each of them.
The functions $c_j$ and $e_j$ are non-decreasing in the first argument, and $|S|\leq s_*$. Hence,
\[
 m^s\leq\binom{s_*}{2}+c_j(s_*,k)\,e_j(s_*,k)=:c.
\]
The number $c$ does not depend on $G$.

As $a_{j-1}\leq b$ and $b\,n^s\geq 0$, the three bounds give
\[
 m(G)=m^p+m^r+m^s\leq a_{j-1}n^p+b\,n^r+c\leq b(n^p+n^r+n^s)+c=b\,n(G)+c.
\]
This proves the first statement. For every $G\in\Gcal$, the density of $G$ is therefore at most $b+c/n(G)$. So, if $\Gcal$ is infinite and minor-closed, then $\delta(\Gcal)\leq b$. If $\Gcal$ is finite, then $\delta(\Gcal)=-\infty$.
\end{proof}

We now apply \cref{lem:edge-counting} twice: with $b=g_j(k)$ for the strict threshold $a_j$, and with $b=r$ for a non-strict threshold $r$.

\begin{theorem}\label{thm:acc}
Let $j,k\in\Nbbb_{\geq 2}$ and $p\in\Nbbb_{\geq 1}$. If $\Gcal$ is a minor-closed class
that excludes every graph in
\[
 \{p\cdot F\mid F\in\Fge{a_j}\}\cup\Dcal_{j,k}\cup\Ccal_{j,k}
 \cup\{\mathscr{D}_k(K_4),\mathscr{M}_k\},
\]
then there is a constant $c$ such that $m(G)\leq g_j(k)\cdot n(G)+c$ for every
$G\in\Gcal$. In particular, $\delta(\Gcal)\leq g_j(k)<a_j$.
\end{theorem}

\begin{proof}
We apply \cref{lem:edge-counting} with $\Rcal=\Fge{a_j}$ and $b=g_j(k)$, and we verify its hypotheses.
The set $\Fge{a_j}$ is finite and consists of connected graphs (\cref{lem:thresholdbasics}).
It contains a planar graph: as $d(\mathscr M_\ell)=\frac{2\ell+1}{\ell+2}$ tends to two, there is some $\ell$ with $d(\mathscr M_\ell)>a_j$, and a minor-minimal graph among the minors of
$\mathscr M_\ell$ of density at least $a_j$ is planar and belongs to $\Fge{a_j}$. By \cref{lem:gap}, $g_j(k)>a_{j-1}$. The class $\Gcal$ excludes every graph in $\Ycal_{j,k}=\Dcal_{j,k}\cup\{\mathscr D_k(K_4),\mathscr M_k\}$ and every graph $p\cdot F$ with $F\in\Fge{a_j}$.

Finally, let $X$ be a connected graph that excludes every graph in $\Fge{a_j}$ and is a subgraph of a graph in $\Gcal$. As $\Gcal$ is minor-closed, $X$ also excludes every graph in
$\Dcal_{j,k}\cup\Ccal_{j,k}$. By \cref{lem:gap}, $d(X)\leq g_j(k)$, that is, $m(X)\leq g_j(k)\cdot n(X)$.
\end{proof}

\begin{theorem}\label{thm:nonstrict}
Let $j,k\in\Nbbb_{\geq 2}$, $p\in\Nbbb_{\geq 1}$, and $a_{j-1}\leq r<a_j$. If $\Gcal$ is a
minor-closed class that excludes every graph in
$\{p\cdot F\mid F\in\Fgt{r}\}\cup\Ycal_{j,k}$, then there is a constant $c$ such that
$m(G)\leq r\cdot n(G)+c$ for every $G\in\Gcal$. In particular,
$\delta(\Gcal)\leq r$.
\end{theorem}

\begin{proof}
We apply \cref{lem:edge-counting} with $\Rcal=\Fgt{r}$ and $b=r\geq a_{j-1}$. The set $\Fgt{r}$ is finite and consists of connected graphs (\cref{lem:thresholdbasics}). It contains a planar graph: since $r<2$, some $\ell$-diamond $\mathscr M_\ell$ has density greater than $r$, and a minor-minimal graph among the minors of $\mathscr M_\ell$ of density greater than $r$ is planar and belongs to $\Fgt{r}$.

Let $X$ be a connected graph that excludes every graph in $\Fgt{r}$. If $d(X)>r$, then a minor-minimal graph among the minors of $X$ of density greater than $r$ would belong to $\Fgt{r}$, a contradiction. Hence, $d(X)\leq r$, that is, $m(X)\leq r\cdot n(X)$.
\end{proof}

The hypothesis of \cref{thm:nonstrict} does not mention chains. For a non-strict threshold $r$, the packings of the graphs in $\Fgt r$ already give the bound $d(X)\leq r$ for the graphs $X$ in the proof. For the strict threshold $a_j$, the packings of the graphs in $\Fge{a_j}$ give only $d(X)<a_j$, and this is not enough: the densities of the chains $\mathscr C_k(T;x,y)$ with $T\in\Tcal^2_{j+1}$ are smaller than $a_j$ and tend to $a_j$. This is why \cref{thm:acc} also excludes chains.

\subsection{Two structural facts for the strict threshold two}
\label{sec:structural-two}

For $k\in\Nbbb_{\geq 4}$, let
\[
 \Ucal_k=\{\mathscr D_k(K_4),\ \mathscr C_k(K_4),\ \mathscr M_k,\ \mathscr F_k\}.
\]
The four graphs in $\Ucal_k$ are the $K_4$-daisy with index $k$, the $K_4$-chain with index $k$, the $k$-diamond, and the fan with index $k$. The minor-closures of the corresponding parametric graphs are the classes
$\Dcal(K_4)$, $\Ccal(K_4)$, $\Mcal$, and $\Fan$.

In this subsection and in the next one, we consider a minor-closed class $\Gcal$ that excludes every graph in $\Ucal_k$ and contains no packing class of a graph in a certain finite set $\Wcal_k\subseteq\Fge{2}$. We prove that $\delta(\Gcal)$ is at most a number that depends only on $k$ and is smaller than two (\cref{twoalg:lem:cutoff}). The proof has four steps. %
\begin{enumerate}[label=\arabic*.]
\item If a connected graph excludes $\mathscr D_k(K_4)$ and $\mathscr C_k(K_4)$, then it does not contain $q_k$ disjoint minor models of $K_4$, for a number $q_k$ (\cref{two:lem:connect}). By the Erd\H{o}s--P\'osa property, the deletion of a vertex set $S$ of bounded size leaves a $K_4$-minor-free graph.
\item If a connected $K_4$-minor-free graph $Z$ excludes $\mathscr M_k$ and $\mathscr F_k$, then $m(Z)\leq\beta_k(n(Z)-1)$ for a number $\beta_k<2$ (\cref{two:lem:2tree}).
\item We count the edges in the three groups $E^p$, $E^r$, and $E^s$ of \cref{lem:edge-counting}. This gives the bound $m(X)\leq\beta_k n(X)+c_k$ for every connected graph $X\in\Gcal$.
\item As $\Gcal$ contains no packing class $\Gcal^F$ with $F\in\Wcal_k$, the number of connected components of density at least two of a graph in $\Gcal$ is bounded. We sum the bounds over all connected components.
\end{enumerate}
This subsection contains the first two steps, and \cref{sec:cutoff} contains the last two steps. In \cref{sec:endpoint-constants}, we compute an explicit value of $c_k$ for the algorithm.

\begin{lemma}\label{two:lem:connect}
For $k\geq4$, let $q_k=(k-1)(2k-1)$.
Every connected graph that contains $q_k\cdot K_4$ as a minor contains $\mathscr D_k(K_4)$ or $\mathscr C_k(K_4)$ as a minor.
\end{lemma}

\begin{figure}[!htb]
\centering
\begin{tikzpicture}
\newcommand{\kfour}[3]{\begin{scope}[rotate=#1] \draw[#3] (0,0) -- (-0.34,0.85) -- (0.34,0.85) -- cycle (0,0.58) -- (0,0) (0,0.58) -- (-0.34,0.85) (0,0.58) -- (0.34,0.85); \foreach \p in {(0,0),(-0.34,0.85),(0.34,0.85),(0,0.58)} \node[#2] at \p {}; \end{scope}}
\newcommand{\kfourch}[2]{\draw[#2] (0,0) -- (0.22,0.62) -- (0.78,0.62) -- (1,0) -- cycle (0,0) -- (0.78,0.62) (1,0) -- (0.22,0.62); \foreach \p in {(0,0),(1,0),(0.22,0.62),(0.78,0.62)} \node[#1] at \p {};}
\newcommand{\kfoursq}[2]{\draw[#2] (0,0) rectangle (0.62,0.62) (0,0) -- (0.62,0.62) (0.62,0) -- (0,0.62); \foreach \p in {(0,0),(0.62,0),(0,0.62),(0.62,0.62)} \node[#1] at \p {};}
\begin{scope}
 \fill[figYellow,opacity=0.85] (0,0) ellipse (1.45cm and 0.95cm); \draw[line width=0.6pt] (0,0) ellipse (1.45cm and 0.95cm);
 \begin{scope}[shift={(-0.95,-0.3)}] \kfoursq{gv gray}{ge gray} \end{scope}
 \begin{scope}[shift={(0.33,-0.3)}] \kfoursq{gv gray}{ge gray} \end{scope}
 \draw[ge gray] (-0.33,0.0-0.3) -- (0.33,-0.3);
 \begin{scope}[shift={(-1.35,1.05)}] \kfour{45}{gv}{ge} \end{scope} \draw[ge] (-1.35,1.05) -- (-0.95,0.32);
 \begin{scope}[shift={(1.35,1.05)}] \kfour{-45}{gv}{ge} \end{scope} \draw[ge] (1.35,1.05) -- (0.95,0.32);
 \begin{scope}[shift={(-1.35,-1.05)}] \kfour{135}{gv}{ge} \end{scope} \draw[ge] (-1.35,-1.05) -- (-0.95,-0.3);
 \begin{scope}[shift={(1.35,-1.05)}] \kfour{-135}{gv}{ge} \end{scope} \draw[ge] (1.35,-1.05) -- (0.95,-0.3);
 \draw[garrow] (2.45,0) -- (3.15,0);
 \begin{scope}[xshift=4.6cm] \foreach \t in {45,135,225,315} {\kfour{\t}{gv}{ge}} \node[gv ann] at (0,0) {}; \node[flabel] at (0,-1.35) {$\mathscr{D}_4(K_4)$}; \end{scope}
 \node[fpanel] at (2.0,-2.4) {(a)};
\end{scope}
\begin{scope}[xshift=-1.7cm,yshift=-4.6cm]
 \begin{scope}[shift={(0,0)}] \kfour{0}{gv}{ge} \end{scope}
 \begin{scope}[shift={(1.35,0)}] \kfour{0}{gv}{ge} \end{scope}
 \begin{scope}[shift={(2.35,0)}] \kfoursq{gv}{ge} \end{scope}
 \begin{scope}[shift={(4.3,0)}] \kfour{0}{gv}{ge} \end{scope}
 \begin{scope}[shift={(5.3,0)}] \kfoursq{gv}{ge} \end{scope}
 \begin{scope}[shift={(6.9,0)}] \kfoursq{gv}{ge} \end{scope}
 \begin{scope}[shift={(8.85,0)}] \kfour{0}{gv}{ge} \end{scope}
 \draw[ge hl] (0,0) -- (1.35,0) (1.35,0) -- (2.35,0) (2.97,0) -- (4.3,0) (4.3,0) -- (5.3,0) (5.92,0) -- (6.9,0) (7.52,0) -- (8.85,0);
 \foreach \x in {0,1.35,2.35,2.97,4.3,5.3,5.92,6.9,7.52,8.85} \node[gv ann] at (\x,0) {};
 \foreach \x/\i in {0/1,1.35/2,2.66/3,4.3/4,5.61/5,7.21/6,8.85/7} \node[flabel] at (\x,-0.4) {$A_{\i}$};
 \node[fpanel] at (4.4,-0.95) {(b)};
\end{scope}
\begin{scope}[xshift=-1.0cm,yshift=-7.1cm]
 \begin{scope}[shift={(0,0)}] \kfour{90}{gv}{ge} \end{scope}
 \begin{scope}[shift={(0,0)}] \kfourch{gv}{ge} \end{scope}
 \begin{scope}[shift={(1,0)}] \kfourch{gv}{ge} \end{scope}
 \begin{scope}[shift={(2,0)}] \kfourch{gv}{ge} \end{scope}
 \begin{scope}[shift={(3,0)}] \kfour{-90}{gv}{ge} \end{scope}
 \foreach \x in {0,1,2,3} \node[gv ann] at (\x,0) {};
 \node[flabel] at (-0.6,0.62) {$A_1$}; \node[flabel] at (0.5,0.92) {$A_3$}; \node[flabel] at (1.5,0.92) {$A_5$}; \node[flabel] at (2.5,0.92) {$A_6$}; \node[flabel] at (3.6,0.62) {$A_7$};
 \node[fpanel] at (1.5,-0.95) {(c)};
\end{scope}
\begin{scope}[xshift=5.4cm,yshift=-7.1cm]
 \foreach \t/\i in {90/1,30/2,-30/4,-90/7} { \kfour{\t}{gv}{ge} \node[flabel] at (\t+90:1.2) {$A_{\i}$}; }
 \node[gv ann] at (0,0) {}; \node[fpanel] at (0,-1.0) {(d)};
\end{scope}
\end{tikzpicture}
\caption{The proof of \cref{two:lem:connect}. (a) If the tree $T$ has at least $k$ leaves, then we contract the copies of $K_4$ that are not chosen leaves (yellow region, gray copies) to one vertex and obtain $\mathscr D_k(K_4)$; here, $k=4$. (b) A path of $T$ with the copies $A_1,\dots,A_7$. The edges between consecutive copies are gold, and their endpoints are magenta. The copies $A_3$, $A_5$, and $A_6$ are \emph{through} copies: the path enters and leaves them at different vertices. The copies $A_2$ and $A_4$ are \emph{pendant} copies: the path enters and leaves them at the same vertex. (c) The contraction of the gold edges and of the pendant copies gives a chain. (d) The contraction of the gold edges and of the through copies gives a daisy.}
\label{fig_k4tree}
\end{figure}
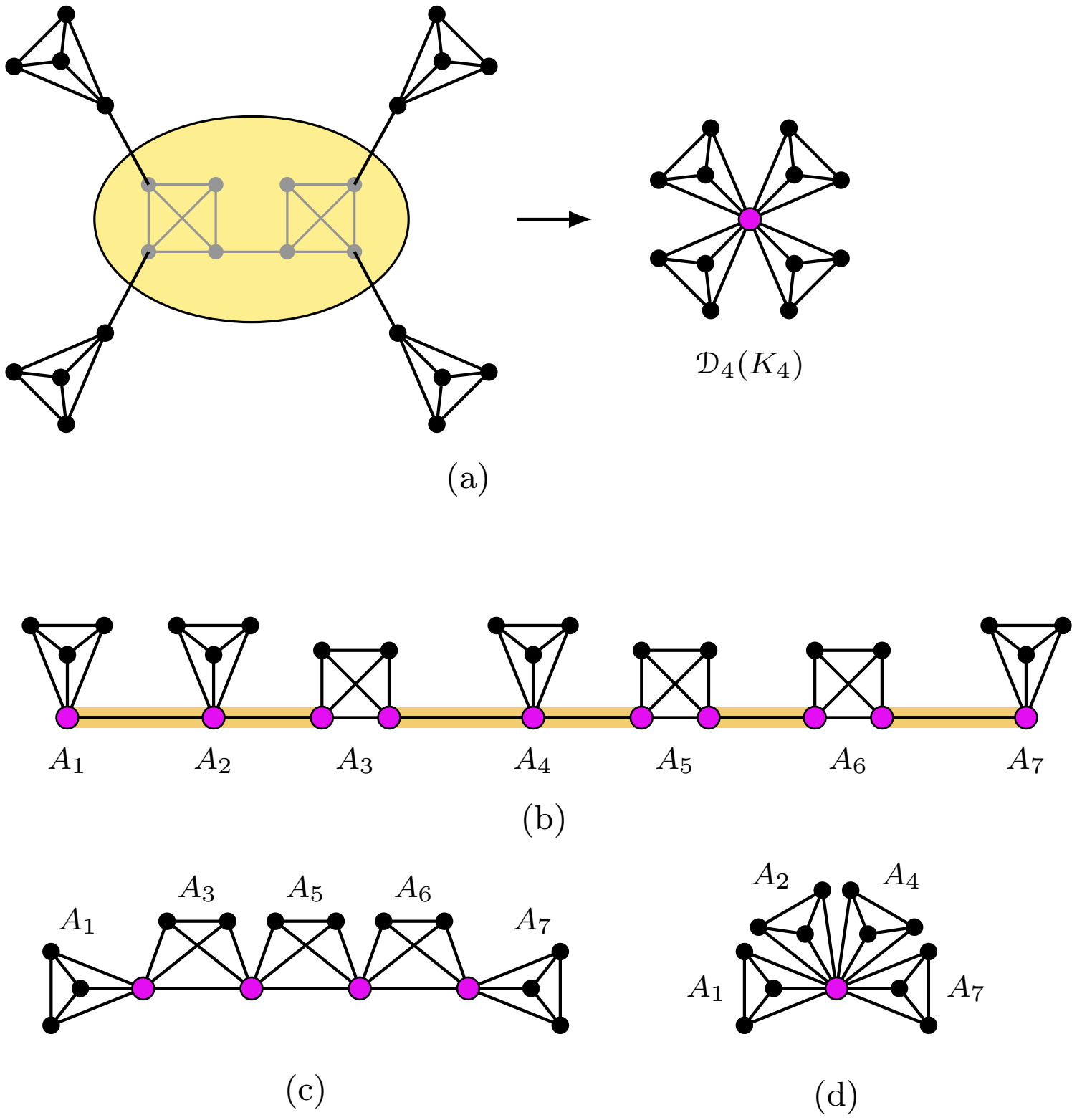

\begin{proof}
Let $G$ be a connected graph that contains $q_k\cdot K_4$ as a minor. By \cref{obs:spanning}, $G$ has a spanning minor model of $q_k\cdot K_4$. We contract every branch set of this model to one vertex. The result is a connected minor $G'$ of $G$, and $V(G')$ has a partition into $q_k$ sets such that each of them induces a copy of $K_4$. If we contract each of these copies to one vertex, we obtain a connected graph with $q_k$ vertices. Let $T$ be a spanning tree of this graph. So, the nodes of $T$ are the copies of $K_4$, and for every edge of $T$ we fix one edge of $G'$ between the two copies.

\emph{Case 1: $T$ has at least $k$ leaves.} We choose $k$ leaves of $T$. The other nodes of $T$ form a subtree of $T$, so we can contract all vertices of the corresponding copies to one vertex $w$; see \cref{fig_k4tree}(a). Each of the $k$ chosen copies is joined to $w$ by an edge. We contract these $k$ edges. The result contains $k$ copies of $K_4$ that have only one vertex in common, that is, $\mathscr D_k(K_4)$.

\emph{Case 2: $T$ has at most $k-1$ leaves.} We root $T$ at one of its leaves. The tree $T$ has at most $k-2$ other leaves, and the paths from the root to these leaves contain all $q_k$ nodes of $T$. So, one of these paths contains at least $q_k/(k-2)\geq 2k-1$ nodes. Let $A_1,\dots,A_s$ be the copies of $K_4$ on this path, in the order of the path, where $s\geq 2k-1$. For $1\leq i<s$, we have fixed an edge of $G'$ between $A_i$ and $A_{i+1}$; see \cref{fig_k4tree}(b).

Let $1<i<s$. The path enters $A_i$ with the edge from $A_{i-1}$, and it leaves $A_i$ with the edge to $A_{i+1}$. If the endpoints of these two edges in $A_i$ are different, we call $A_i$ a \emph{through copy}. If the two endpoints are the same vertex, we call $A_i$ a \emph{pendant copy}. In a pendant copy, the path does not use any other vertex of the copy. As there are $s-2\geq 2k-3$ copies $A_i$ with $1<i<s$, at least $k-1$ of them are through copies or at least $k-1$ of them are pendant copies.

If there are $k-1$ through copies, we choose them together with the copy $A_1$. We contract each of the other copies $A_i$ to one vertex, and then we contract the edges between consecutive copies. After these contractions, two consecutive chosen copies have exactly one vertex in common, and the two terminals of each chosen copy $A_i$ with $i\neq 1$ are different, because $A_i$ is a through copy; see \cref{fig_k4tree}(c). As the automorphism group of $K_4$ is transitive on ordered pairs of distinct vertices, the result contains $\mathscr C_k(K_4)$.

If there are $k-1$ pendant copies, we choose them together with the copy $A_1$, and we again contract each of the other copies to one vertex and the edges between consecutive copies. Now each chosen copy is joined to the rest of the path by only one of its vertices, and all these vertices are contracted to the same vertex; see \cref{fig_k4tree}(d). So, the result contains $\mathscr D_k(K_4)$. %
\end{proof}

A path of $T$ with many copies of $K_4$ does not always give a long chain. If all copies on the path are pendant copies, then every copy meets the rest of the path in only one vertex, and the contractions give a daisy. This is why \cref{two:lem:connect} has two possible conclusions. The proof works for every $k\geq 3$. We assume $k\geq 4$ because the next lemma needs it.

\begin{lemma}\label{two:lem:2tree}
For $k\geq4$, let
\[
 j_k=3+(k-1)\sum_{i=0}^{2k-5}(k-2)^i
 \qquad\text{and}\qquad \beta_k=2-\frac1{j_k-1}=a_{j_k-1}.
\]
Every $2$-tree that excludes $\mathscr F_k$ and $\mathscr M_k$ has at most $j_k$ vertices.
Every connected graph $X$ that excludes $K_4$, $\mathscr F_k$, and $\mathscr M_k$ satisfies
$m(X)\leq \beta_k(n(X)-1)$.
\end{lemma}

For example, if $k=4$, then $q_4=21$, $j_4=3+3\cdot(1+2+4+8)=48$, and $\beta_4=a_{47}=2-\frac{1}{47}$.

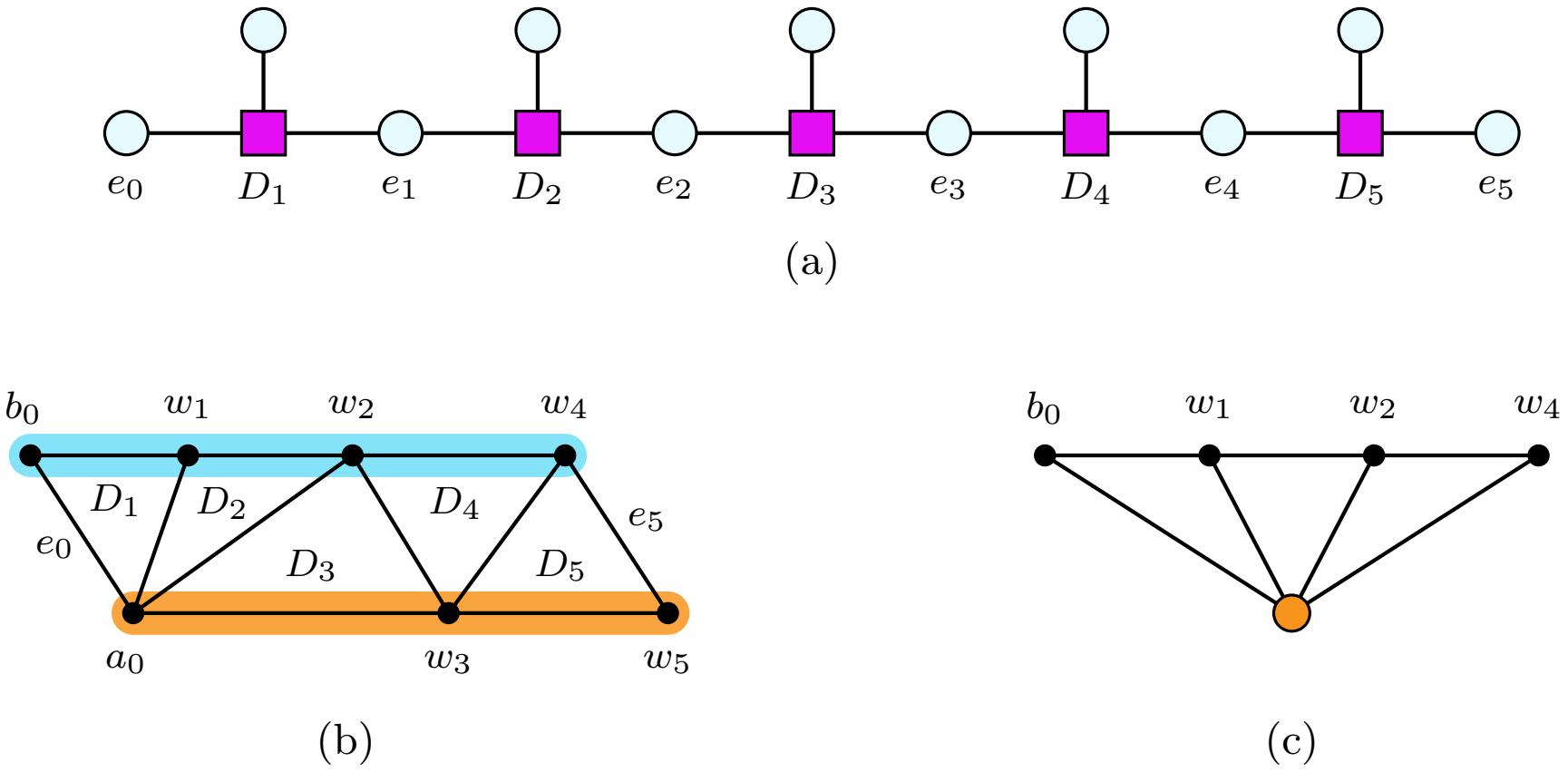
\begin{figure}[!htb]
\centering
\begin{tikzpicture}
\begin{scope}[yshift=3.5cm,xshift=0.7cm]
 \foreach \i in {0,...,5} \coordinate (e\i) at (2*\i,0);
 \foreach \i in {1,...,5} { \coordinate (t\i) at (2*\i-1,0); \coordinate (f\i) at (2*\i-1,0.75); }
 \draw[ge] (e0) -- (e5); \foreach \i in {1,...,5} \draw[ge] (t\i) -- (f\i);
 \foreach \i in {0,...,5} { \node[tnd] at (e\i) {}; \node[flabel] at (2*\i,-0.4) {$e_{\i}$}; }
 \foreach \i in {1,...,5} { \node[tadh] at (t\i) {}; \node[tnd] at (f\i) {}; \node[flabel] at (2*\i-1,-0.4) {$D_{\i}$}; }
 \node[fpanel] at (5,-0.95) {(a)};
\end{scope}
\begin{scope}
 \coordinate (q0) at (0,1.15); \coordinate (w1) at (1.15,1.15); \coordinate (w2) at (2.35,1.15); \coordinate (w4) at (3.9,1.15);
 \coordinate (p0) at (0.75,0); \coordinate (w3) at (3.05,0); \coordinate (w5) at (4.65,0);
 \draw[bset=figOrange] (p0) -- (w3) -- (w5);
 \draw[bset=figCell] (q0) -- (w1) -- (w2) -- (w4);
 \draw[ge] (q0) -- (w1) -- (w2) -- (w4) (p0) -- (w3) -- (w5) (q0) -- (p0) -- (w1) (p0) -- (w2) -- (w3) -- (w4) -- (w5);
 \foreach \x in {q0,p0,w1,w2,w3,w4,w5} \node[gv] at (\x) {};
 \node[flabel] at (-0.05,1.5) {$b_0$}; \node[flabel] at (0.7,-0.36) {$a_0$};
 \node[flabel] at (1.15,1.5) {$w_1$}; \node[flabel] at (2.35,1.5) {$w_2$}; \node[flabel] at (3.05,-0.36) {$w_3$}; \node[flabel] at (3.9,1.5) {$w_4$}; \node[flabel] at (4.65,-0.36) {$w_5$};
 \node[flabel] at (0.62,0.82) {$D_1$}; \node[flabel] at (1.4,0.8) {$D_2$}; \node[flabel] at (2.05,0.35) {$D_3$}; \node[flabel] at (3.1,0.8) {$D_4$}; \node[flabel] at (3.87,0.35) {$D_5$};
 \node[flabel] at (0.18,0.48) {$e_0$}; \node[flabel] at (4.5,0.68) {$e_5$};
 \node[fpanel] at (2.3,-0.95) {(b)};
\end{scope}
\begin{scope}[xshift=7.4cm]
 \coordinate (z) at (1.8,0); \foreach \i/\x in {0/0,1/1.2,2/2.4,3/3.6} \coordinate (u\i) at (\x,1.15);
 \draw[ge] (u0) -- (u1) -- (u2) -- (u3); \foreach \i in {0,...,3} \draw[ge] (z) -- (u\i);
 \foreach \i in {0,...,3} \node[gv] at (u\i) {}; \node[gv bs=figOrange] at (z) {};
 \node[flabel] at (0,1.5) {$b_0$}; \node[flabel] at (1.2,1.5) {$w_1$}; \node[flabel] at (2.4,1.5) {$w_2$}; \node[flabel] at (3.6,1.5) {$w_4$};
 \node[fpanel] at (1.8,-0.95) {(c)};
\end{scope}
\end{tikzpicture}
\caption{The proof of \cref{two:lem:2tree}. (a) A path of the incidence tree $I_B$ with $p=5$ triangle nodes (magenta squares). The disks are edge nodes. Every triangle node $D_i$ has one more neighbor outside the path. (b) The triangles $D_1,\dots,D_5$ form a $2$-tree with $p+2=7$ vertices. Its vertices are divided into the paths $A$ (orange band) and $B'$ (blue band), and every edge $e_i$ joins the two paths. (c) The contraction of $A$ to one vertex (orange) gives the fan $\mathscr F_4$.}
\label{fig_strip}
\end{figure}

\begin{proof}
Let $B$ be a $2$-tree that excludes $\mathscr F_k$ and $\mathscr M_k$. If $B=K_2$, then $n(B)=2\leq j_k$. So, we may assume that $B$ has a triangle.

\emph{The incidence tree.} Let $I_B$ be the bipartite graph whose nodes are the edges and the triangles of $B$, where an edge $e$ and a triangle $D$ of $B$ are adjacent in $I_B$ if and only if $e$ is an edge of $D$. We call the nodes of $I_B$ \emph{edge nodes} and \emph{triangle nodes}. The $2$-tree $B$ is constructed from one edge by adding vertices one by one, and each new vertex is adjacent exactly to the two endpoints of an existing edge $e$. So, each new vertex creates one new triangle and two new edges. In $I_B$, this step adds one triangle node, which is adjacent to $e$, and two edge nodes, which are adjacent only to the new triangle node. By induction on $n(B)$, the graph $I_B$ is a tree, all its leaves are edge nodes, every triangle node has degree three, and $B$ has exactly $n(B)-2$ triangles. The same induction shows that, for every vertex $v$ of $B$, the edges and the triangles that contain $v$ induce a connected subgraph of $I_B$.

\emph{Every path of $I_B$ contains at most $2k-4$ triangle nodes.} Let $p\geq 1$ and suppose that some path of $I_B$ contains $p$ triangle nodes. As every triangle node has degree three, we may assume that the path starts and ends with edge nodes. Let
\[
 e_0,D_1,e_1,D_2,e_2,\dots,D_p,e_p
\]
be the nodes of the path, where $D_1,\dots,D_p$ are triangles and $e_0,\dots,e_p$ are edges of $B$; see \cref{fig_strip}(a). For $i\in[p]$, let $w_i$ be the vertex of $D_i$ that is not an endpoint of $e_{i-1}$. As $e_i\neq e_{i-1}$, the edge $e_i$ joins $w_i$ to one endpoint of $e_{i-1}$.

We claim that the vertices $w_1,\dots,w_p$ are pairwise different and are not endpoints of $e_0$. The nodes of $I_B$ that contain a fixed vertex $v$ induce a connected subgraph of the tree $I_B$. So, if two nodes of the path contain $v$, then every node of the path between them contains $v$. Suppose that $w_i$ is an endpoint of $e_0$ or that $w_i=w_h$ for some $h<i$. In both cases, a node of the path before $e_{i-1}$, or $e_{i-1}$ itself, contains $w_i$, and $D_i$ contains $w_i$. Therefore, $e_{i-1}$ contains $w_i$, which contradicts the choice of $w_i$. This proves the claim. Hence, the triangles $D_1,\dots,D_p$ together have exactly $p+2$ vertices: the two endpoints of $e_0$ and the vertices $w_1,\dots,w_p$.

We now divide these $p+2$ vertices into two paths $A$ and $B'$ of $B$; see \cref{fig_strip}(b). Let $e_0=a_0b_0$. We start with the path $A$ that consists of $a_0$ and the path $B'$ that consists of $b_0$. In step $i$, for $i=1,\dots,p$, we append $w_i$ to one of the two paths. We denote by $a_i$ and $b_i$ the last vertices of $A$ and $B'$ after step $i$, and we choose the path such that $e_i=a_ib_i$ holds after every step. Suppose that $e_{i-1}=a_{i-1}b_{i-1}$. The vertex $w_i$ is adjacent to both $a_{i-1}$ and $b_{i-1}$, because these three vertices form the triangle $D_i$. The edge $e_i$ is either $a_{i-1}w_i$ or $b_{i-1}w_i$.
\begin{itemize}
\item If $e_i=a_{i-1}w_i$, we append $w_i$ to $B'$ after $b_{i-1}$. So, $a_i=a_{i-1}$ and $b_i=w_i$.
\item If $e_i=b_{i-1}w_i$, we append $w_i$ to $A$ after $a_{i-1}$. So, $a_i=w_i$ and $b_i=b_{i-1}$.
\end{itemize}
In both cases, $e_i=a_ib_i$, and $w_i$ has a neighbor on the other path: in the first case, $w_i$ is adjacent to the vertex $a_{i-1}$ of $A$, and in the second case, $w_i$ is adjacent to the vertex $b_{i-1}$ of $B'$. The vertices $a_0$ and $b_0$ are adjacent. So, after step $p$, every vertex of each of the two paths has a neighbor on the other path.

The two paths have $p+2$ vertices together, so one of them has at least $\lceil\frac{p+2}{2}\rceil$ vertices. We contract the other path to one vertex. This vertex is adjacent to every vertex of the longer path; see \cref{fig_strip}(c). So, $B$ contains the fan $\mathscr F_\ell$ with $\ell=\lceil\frac{p+2}{2}\rceil$ as a minor. As $B$ excludes $\mathscr F_k$, we have $\lceil\frac{p+2}{2}\rceil\leq k-1$, and therefore $p\leq 2k-4$. %

\emph{The number of nodes of $I_B$.} A longest path of $I_B$ starts and ends with leaves, which are edge nodes. It contains at most $2k-4$ triangle nodes, so its length is at most $2(2k-4)$. Hence, there is a node of $I_B$ that has distance at most $2k-4$ from every other node of $I_B$. We root $I_B$ at such a node.

If an edge node $e$ has degree $h$ in $I_B$, then $e$ and the $h$ triangles that contain $e$ form the $h$-diamond $\mathscr M_h$ with spine $e$. As $B$ excludes $\mathscr M_k$, every edge node has degree at most $k-1$. Every triangle node has degree $3\leq k-1$; here we use that $k\geq 4$. So, the root has at most $k-1$ children, every other node has at most $k-2$ children, and
\[
 |V(I_B)|\leq
 1+(k-1)\sum_{i=0}^{2k-5}(k-2)^i=j_k-2.
\]
Every triangle of $B$ is a node of $I_B$, and $B$ has $n(B)-2$ triangles. Therefore, $n(B)-2\leq j_k-2$, that is, $n(B)\leq j_k$.

\emph{The bound for connected graphs.} Let $X$ be a connected graph that excludes $K_4$, $\mathscr F_k$, and $\mathscr M_k$. We have proved that every $2$-tree with $j_k+1$ vertices contains $\mathscr F_k$ or $\mathscr M_k$ as a minor. So, $X$ excludes every graph in $\Tcal^2_{j_k+1}$. By \cref{lem:extremal} with $j=j_k$, $m(X)\leq a_{j_k-1}(n(X)-1)=\beta_k(n(X)-1)$. %
\end{proof}

\subsection{From connected graphs to a density gap below two}
\label{sec:cutoff}

The next lemma is the counterpart of \cref{thm:acc} for the strict threshold two. Its hypothesis on packing classes concerns only the graphs in a set $\Wcal_k\subseteq\Fge 2$ that contains no graph with more than $v_k$ vertices. So, $\Wcal_k$ is finite by definition. In fact, the whole set $\Fge2$ is finite: it has twenty members, with at most eleven vertices each (\cref{densitytwo:thm:Fge2}), so $\Wcal_k=\Fge2$ if $v_k\geq 11$. We do not need this fact in the proof of the lemma. We use it in \cref{sec:alg-until-two}, where the algorithm tests the packing classes of the twenty graphs.

\begin{lemma}\label{twoalg:lem:cutoff}
For every $k\geq4$, there is a computable integer $c_k\geq1$ such that
every connected graph $X$ that excludes every graph in $\Ucal_k$ satisfies
\begin{equation}\label{two:eq:conn}
 m(X)\leq \beta_kn(X)+c_k.
\end{equation}
For any such choice of $c_k$, let
\[
 v_k=c_k(j_k-1),\qquad e_k=2(c_k+1)(j_k-1),\qquad\text{and}\qquad
 \Wcal_k=\{F\in\Fge2:n(F)\leq v_k\}.
\]
If a minor-closed class $\Gcal$ excludes every graph in $\Ucal_k$ and contains
no packing class $\Gcal^F$ with $F\in\Wcal_k$, then there is a constant $c$ such that
\[
 m(G)\leq a_{e_k}n(G)+c\quad\text{for every }G\in\Gcal.
\]
In particular, $\delta(\Gcal)\leq a_{e_k}=2-\frac1{e_k}<2$.
\end{lemma}
\begin{proof}
\emph{Step 1: the bound \eqref{two:eq:conn} for connected graphs.}
Let $\Hcal$ be the class of the connected graphs that exclude every graph in $\Ucal_k$.
We apply \cref{lem:edge-counting} to $\Hcal$ with $\Rcal=\{K_4\}$, $p=q_k$, $j=j_k$, and $b=\beta_k$, and we verify its hypotheses. The graph $K_4$ is connected
and planar. The number $b=\beta_k$ is equal to $a_{j_k-1}$.
\begin{itemize}
\item \emph{Every graph in $\Hcal$ excludes every graph in $\Ycal_{j_k,k}=\Dcal_{j_k,k}\cup\{\mathscr D_k(K_4),\mathscr M_k\}$.} The graphs $\mathscr D_k(K_4)$ and $\mathscr M_k$ belong to $\Ucal_k$. A graph in $\Dcal_{j_k,k}$ is a daisy $\mathscr D_k(T,x)$ with $T\in\Tcal^2_{j_k+1}$. By \cref{two:lem:2tree}, the $2$-tree $T$ has too many vertices to exclude both $\mathscr F_k$ and $\mathscr M_k$. So, one petal of the daisy already contains a graph of $\Ucal_k$ as a minor. %
\item \emph{Every graph in $\Hcal$ excludes $q_k\cdot K_4$.} This is \cref{two:lem:connect}.
\item \emph{If a connected graph $X$ excludes $K_4$ and is a subgraph of a graph in $\Hcal$, then $m(X)\leq\beta_kn(X)$.} The graph $X$ excludes $\mathscr F_k$ and $\mathscr M_k$, so this is \cref{two:lem:2tree}.
\end{itemize}
By \cref{lem:edge-counting}, there is a constant $c_k$ such that $m(X)\leq \beta_kn(X)+c_k$ for every
$X\in\Hcal$. We may replace $c_k$ by a larger integer, so we may assume that $c_k$ is an integer and $c_k\geq 1$.
\cref{lem:endpoint-constants} below computes an explicit choice of $c_k$ with the same three groups of edges as in \cref{lem:edge-counting}.

For the other steps, let $G\in\Gcal$, and let
\[
 h=j_k-1\qquad\text{and}\qquad e=e_k=2(c_k+1)h.
\]
So, $\beta_k=2-\frac{1}{h}$ and $a_e=2-\frac{1}{e}$.

\emph{Step 2: every connected component $X$ of $G$ with $d(X)<2$ satisfies $d(X)\leq a_e$.}
Suppose first that $n(X)\leq e$. As $m(X)<2n(X)$ and $m(X)$ is an integer, $m(X)\leq2n(X)-1$. Therefore,
\[
 d(X)\leq2-\frac1{n(X)}\leq2-\frac1e=a_e.
\]
Suppose now that $n(X)>e$. By \eqref{two:eq:conn} and by $\frac{1}{h}=\frac{2(c_k+1)}{e}$,
\[
 d(X)\leq \beta_k+\frac{c_k}{n(X)}
       <2-\frac1h+\frac{c_k}e
       =2-\frac{2(c_k+1)}e+\frac{c_k}e
       =2-\frac{c_k+2}e
     <2-\frac1e=a_e.
\]

\emph{Step 3: the number of connected components $X$ of $G$ with $d(X)\geq 2$ is bounded by a number that does not depend on $G$.}
For such a component $X$, \eqref{two:eq:conn} gives
\[
 2n(X)\leq m(X)\leq\left(2-\frac1h\right)n(X)+c_k,
\]
so $n(X)\leq c_kh=v_k$.
Among the minors of $X$ of density at least two, we choose a minor-minimal graph $F$.
Then $F\in\Fge2$ and $n(F)\leq n(X)\leq v_k$, so $F\in\Wcal_k$. We assign $F$ to $X$.
For each $F\in\Wcal_k$, the class $\Gcal$ does not contain the packing class $\Gcal^F$, so, by \cref{obs:param}, there is an integer $p_F\geq1$ with
$p_F\cdot F\notin\Gcal$. If the same graph $F$ were assigned to $p_F$ connected components of $G$, then $p_F\cdot F$ would be a minor of $G$, a contradiction. So, $F$ is assigned to at most $p_F-1$ components, and $G$ has at most
\[
 t=\sum_{F\in\Wcal_k}(p_F-1)
\]
connected components of density at least two. The number $t$ does not depend on $G$.

\emph{Step 4: the sum over all connected components.}
Let $n_0$ be the number of vertices of $G$ in connected components
of density less than two, and let $n_1$ be the number of vertices of $G$ in the other
connected components. So, $n(G)=n_0+n_1$.
By Step 2, the first components have at most $a_en_0$ edges together. By Step 3 and \eqref{two:eq:conn}, the other components have at most $\beta_kn_1+tc_k$ edges together.
As $e\geq h$, we have $\beta_k=2-\frac1h\leq2-\frac1e=a_e$. Therefore,
\[
m(G)\leq a_en_0+\beta_kn_1+tc_k\leq a_e(n_0+n_1)+tc_k=a_en(G)+tc_k.
\]
So, the lemma holds for the constant $c=tc_k$, which does not depend on $G$. We divide by $n(G)$, let $n(G)$ tend to infinity, and obtain $\delta(\Gcal)\leq a_e=2-\frac{1}{e}<2$.
\end{proof}

\subsection{Explicit constants for the algorithm at the strict threshold two}
\label{sec:endpoint-constants}

The algorithm of \cref{sec:alg-until-two} needs a computable value of the constant $c_k$ in \cref{twoalg:lem:cutoff}. In this subsection we compute such a value.

We fix a computable integer $c_*\geq1$ with the following property: for every $q\in\Nbbb_{\geq 1}$, every graph that excludes
$q\cdot K_4$ has a set of at most
$c_*q\log_2(q+1)$ vertices whose deletion leaves a $K_4$-minor-free graph. Such an integer exists by
\cite{CamesVBat2019TightEP}. Let $q_k$, $j_k$, and $\beta_k$ be the numbers of
\cref{two:lem:connect} and \cref{two:lem:2tree}, and let
\begin{align}
 s_k&=\lceil c_*q_k\log_2(q_k+1)\rceil,\nonumber\\
 c_k&=\binom{s_k}{2}
       +\left((k-1)s_k+k\binom{s_k}{2}\right)s_k(k^2-1),
       \label{twoalg:eq:constants}\\
 v_k&=c_k(j_k-1),\qquad e_k=2(c_k+1)(j_k-1),\nonumber\\
 \Wcal_k&=\{F\in\Fge2:n(F)\leq v_k\}.\nonumber
\end{align}

\begin{lemma}\label{lem:endpoint-constants}
For every $k\geq4$, the number $c_k$ in \eqref{twoalg:eq:constants}
satisfies \eqref{two:eq:conn} for every connected graph $X$ that excludes every graph in $\Ucal_k$. So, the numbers
$v_k$ and $e_k$ and the set $\Wcal_k$ in \eqref{twoalg:eq:constants} can be used in \cref{twoalg:lem:cutoff}. The numbers
$v_k$ and $e_k$ are at most $2^{\Ocal(k\log k)}$.
\end{lemma}
\begin{proof}
Let $X$ be a connected graph that excludes every graph in $\Ucal_k$.
By \cref{two:lem:connect}, $X$ excludes $q_k\cdot K_4$.
By the choice of $c_*$, there is a set
$S\subseteq V(X)$ with $s=|S|\leq s_k$ such that $X-S$ is
$K_4$-minor-free.

\emph{Edges between one vertex and one component.}
We claim that, for every vertex $x\in V(X)$ and every connected subgraph $Z$ of $X-x$,
\begin{equation}\label{two:eq:attachments}
 |N_X(x)\cap V(Z)|\leq k^2-1.
\end{equation}
Suppose that $Z$ contains a set $Y$ of $k^2$ neighbors of $x$. Let $T$ be a tree in $Z$ that contains all vertices of $Y$ and has the minimum number of vertices. Every leaf of $T$ belongs to $Y$, because otherwise we could delete this leaf from $T$.

If $T$ has at least $k+1$ leaves, we keep $k+1$ of them and contract the subtree of $T$ that consists of the vertices that are not leaves to one vertex. This vertex and $x$ are both adjacent to the $k+1$ leaves, so $X$ contains $K_{2,k+1}$ and therefore the $k$-diamond $\mathscr M_k$ as a minor, a contradiction.

If $T$ has at most $k$ leaves, we root $T$ at one of its leaves. At most $k-1$ paths from the root to the other leaves contain all $k^2$ vertices of $Y$, so one of these paths contains at least $k$ vertices of $Y$. %
We choose $k$ vertices of $Y$ on this path and contract edges of the path until these $k$ vertices form a path $P_k$. As $x$ is adjacent to all of them, $X$ contains the fan $\mathscr F_k$ as a minor, a contradiction. This proves
\eqref{two:eq:attachments}.

\emph{The number of rich components.}
We use the terms \emph{poor}, \emph{rich}, and \emph{free} of \cref{sec:edge-counting} for the components of $X-S$, with $j=j_k$. By \cref{two:lem:2tree}, the graph $X$ excludes every $2$-tree with $j_k+1$ vertices. So, a component $Z$ of $X-S$ is poor if and only if it has exactly one neighbor $x$ in $S$ and $X[V(Z)\cup\{x\}]$ is $K_4$-minor-free.

Let $x\in S$, and let $Z$ be a rich component whose only neighbor in $S$ is $x$. The connected graph $X[V(Z)\cup\{x\}]$ contains $K_4$ as a minor. By \cref{obs:spanning}, it has a spanning minor model of $K_4$, and $x$ belongs to one of the four branch sets. As all vertices of $K_4$ are equivalent under the automorphisms of $K_4$, $k$ such components together would give the daisy $\mathscr D_k(K_4)$. So, there are at most $k-1$ such components for each $x\in S$. As in the proof of \cref{lem:attach}.\textit{ii}, there are at most $k\binom{s}{2}$ rich components with at least two neighbors in $S$. Thus, the number of rich components
is at most
\[
 (k-1)s+k\binom{s}{2}.
\]

\emph{The number of edges.}
Let $E^p$, $E^r$, and $E^s$ be the three groups of edges of \cref{lem:edge-counting}, for the graph $X$ and the set $S$, and let $n^p$ and $n^r$ be the numbers of vertices in poor components and in the other
components.

If $Z$ is a poor component and $x$
is its only neighbor in $S$, then the graph $H=X[V(Z)\cup\{x\}]$ is connected and
excludes $K_4$, $\mathscr F_k$, and $\mathscr M_k$. By \cref{two:lem:2tree},
\[
 m(Z)+|E_X(S,V(Z))|=m(H)
 \leq \beta_k(n(H)-1)=\beta_kn(Z).
\]
The sum over all poor components gives $|E^p|\leq \beta_kn^p$.
Every other component $Z$ is connected and excludes $K_4$, $\mathscr F_k$, and $\mathscr M_k$. By \cref{two:lem:2tree}, $m(Z)\leq\beta_k(n(Z)-1)\leq \beta_kn(Z)$. The sum over these components gives $|E^r|\leq \beta_kn^r$.

The set $E^s$ contains at most $\binom{s}{2}$ edges inside $S$. By \eqref{two:eq:attachments}, at most $s(k^2-1)$ edges join $S$ to each rich component. As $s\leq s_k$, we have
\[
 |E^s|\leq\binom{s}{2}
       +\left((k-1)s+k\binom{s}{2}\right)s(k^2-1)\leq c_k.
\]
The sum of the three bounds is
\[
 m(X)\leq \beta_k(n^p+n^r)+c_k=\beta_k(n(X)-s)+c_k\leq \beta_kn(X)+c_k,
\]
which is \eqref{two:eq:conn}.

\emph{The size of the constants.} We have $q_k=\Ocal(k^2)$ and
$s_k=\Ocal(k^2\log k)$, and $c_k$ is a polynomial in $k$ and
$s_k$. The definition of $j_k$ gives $j_k=2^{\Ocal(k\log k)}$. Therefore, $v_k=c_k(j_k-1)$ and $e_k=2(c_k+1)(j_k-1)$ are at most $2^{\Ocal(k\log k)}$.
\end{proof}

\section{Class obstructions and their consequences}\label{sec:main}
\label{sec:candidates}

This section proves \cref{thmA}, which determines the class obstruction sets $\cobs(\Cle r)$ and $\cobs(\Clt{a_j})$ below two and the class obstruction set $\cobs(\Clt 2)$. We verify the three conditions of \cref{lem:template}. \cref{sec:densities-of-classes} shows that the classes of \cref{thmA} do not have the corresponding density property. \cref{sec:incomparable} shows that no class of \cref{thmA} contains another class for the same property. \cref{subsec:clssification} uses the results of \cref{sec:gap} to show that every minor-closed class that violates the property contains one of the classes. The last two subsections contain consequences: the class obstruction sets for all real thresholds below two (\cref{thm:allthresholds}), and the extremal function of every class of limiting density below two (\cref{cor:ex}).

\subsection{The classes and their limiting densities}
\label{sec:densities-of-classes}

We recall the sets of classes that occur in \cref{thmA}. For $j\in\Nbbb_{\geq 1}$ and a real number $r$, we have
\begin{align*}
 \Pgt{r}&=\{\Gcal^F\mid F\in\Fgt{r}\}, &
 \mathbb{D}_j&=\{\Dcal(T,x)\mid T\in\Tcal^2_{j+1},\ x\in V(T)\},\\
 \Pge{r}&=\{\Gcal^F\mid F\in\Fge{r}\}, &
 \mathbb{C}_j&=\{\Ccal(T;x,y)\mid T\in\Tcal^2_{j+1},\ x,y\in V(T),\ x\neq y\}.
\end{align*}
We also recall that $\mathbb{K}_j=\emptyset$ if $j\leq3$ and
$\mathbb{K}_j=\{\Dcal(K_4)\}$ if $j\geq4$, while $\mathbb{M}_1=\emptyset$
and $\mathbb{M}_j=\{\Mcal\}$ if $j\geq2$.

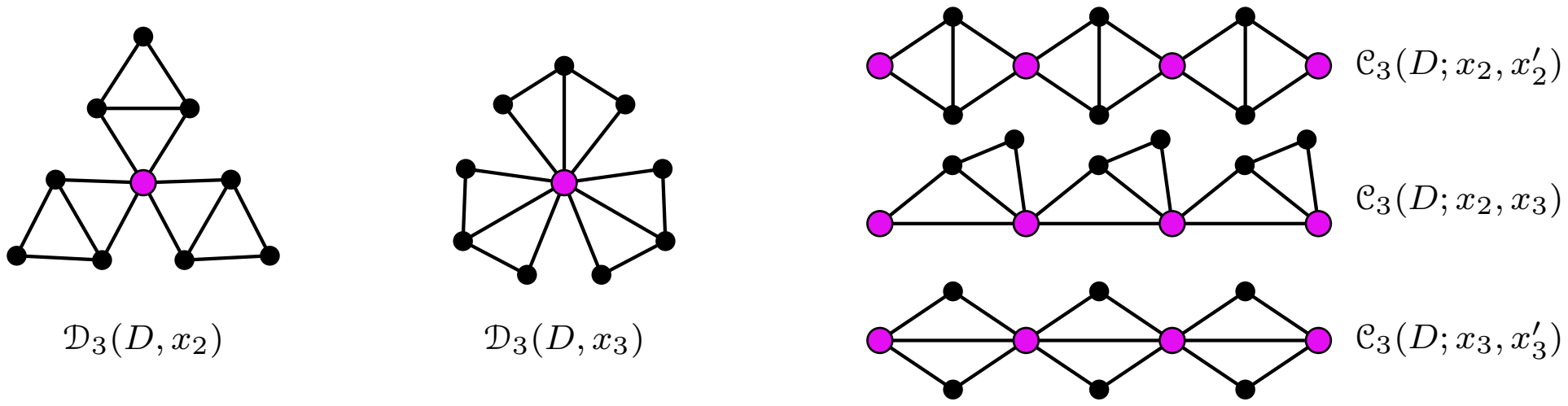
\begin{figure}[!htb]
\centering
\begin{tikzpicture}[scale=0.95]
\newcommand{\dcv}[1]{\foreach \p in {#1} \node[gv] at \p {};}
\begin{scope}
 \foreach \t in {90,210,330} { \draw[ge] (0,0) -- (\t-32:0.75) -- (\t:1.25) -- (\t+32:0.75) -- cycle (\t-32:0.75) -- (\t+32:0.75); \node[gv] at (\t-32:0.75) {}; \node[gv] at (\t+32:0.75) {}; \node[gv] at (\t:1.25) {}; }
 \node[gv ann] at (0,0) {}; \node[flabel] at (0,-1.35) {$\mathscr{D}_3(D,x_2)$};
\end{scope}
\begin{scope}[xshift=3.6cm]
 \foreach \t in {90,210,330} { \draw[ge] (0,0) -- (\t-38:0.85) -- (\t:1.0) -- (\t+38:0.85) -- cycle (0,0) -- (\t:1.0); \node[gv] at (\t-38:0.85) {}; \node[gv] at (\t+38:0.85) {}; \node[gv] at (\t:1.0) {}; }
 \node[gv ann] at (0,0) {}; \node[flabel] at (0,-1.35) {$\mathscr{D}_3(D,x_3)$};
\end{scope}
\begin{scope}[xshift=6.3cm,yshift=1.0cm]
 \foreach \i in {0,1,2} { \begin{scope}[xshift=1.25*\i cm] \draw[ge] (0,0) -- (0.625,0.42) -- (1.25,0) -- (0.625,-0.42) -- cycle (0.625,0.42) -- (0.625,-0.42); \dcv{(0.625,0.42),(0.625,-0.42)} \end{scope} }
 \foreach \i in {0,...,3} \node[gv ann] at (1.25*\i,0) {};
 \node[flabel, right] at (4.0,0) {$\mathscr{C}_3(D;x_2,x_2')$};
\end{scope}
\begin{scope}[xshift=6.3cm,yshift=-0.35cm]
 \foreach \i in {0,1,2} { \begin{scope}[xshift=1.25*\i cm] \draw[ge] (0,0) -- (1.25,0) -- (0.62,0.5) -- cycle (0.62,0.5) -- (1.15,0.72) -- (1.25,0); \dcv{(0.62,0.5),(1.15,0.72)} \end{scope} }
 \foreach \i in {0,...,3} \node[gv ann] at (1.25*\i,0) {};
 \node[flabel, right] at (4.0,0.2) {$\mathscr{C}_3(D;x_2,x_3)$};
\end{scope}
\begin{scope}[xshift=6.3cm,yshift=-1.35cm]
 \foreach \i in {0,1,2} { \begin{scope}[xshift=1.25*\i cm] \draw[ge] (0,0) -- (0.625,0.42) -- (1.25,0) -- (0.625,-0.42) -- cycle (0,0) -- (1.25,0); \dcv{(0.625,0.42),(0.625,-0.42)} \end{scope} }
 \foreach \i in {0,...,3} \node[gv ann] at (1.25*\i,0) {};
 \node[flabel, right] at (4.0,0) {$\mathscr{C}_3(D;x_3,x_3')$};
\end{scope}
\end{tikzpicture}
\caption{The sets $\mathbb{D}_3$ and $\mathbb{C}_3$. The only $2$-tree with four vertices is the diamond $D$. Let $x_2$ and $x_2'$ be its vertices of degree two, and let $x_3$ and $x_3'$ be its vertices of degree three. For each class of $\mathbb{D}_3$ (left) and of $\mathbb{C}_3$ (right), the figure shows the member with index $3$ of the parametric graph. The centers and the terminals are magenta. So, $|\mathbb{D}_3|=2$ and $|\mathbb{C}_3|=3$.}
\label{fig_diamondclasses}
\end{figure}

If $j=1$, then $\Tcal^2_2=\{K_2\}$, the set $\mathbb{D}_1$ contains only the class $\Gcal^2$ of the minors of stars, and $\mathbb{C}_1$ contains only the class $\Gcal^3$ of the minors of paths. Let $j\geq2$. By \cref{lem:rigidity} below, two rooted $2$-trees with $j+1$ vertices define the same daisy class if and only if they are isomorphic, so $\mathbb{D}_j$ has exactly $r_j$ members. In the same way,
$\mathbb{C}_j$ has exactly one member for each pair $(T,O)$ where $T\in\Tcal^2_{j+1}$ and $O$ is an orbit of
$\Aut(T)$ on the unordered pairs of distinct vertices of $T$.
Every orbit of $\Aut(T)$ on unordered pairs comes from at least one orbit on ordered pairs, so
$|\mathbb{C}_j|\leq t_j$. Hence, by \cref{prop:rt-estimates} in Appendix~\ref{sec:estimates}, we have
$|\mathbb{D}_j|\leq2^{3j}$ and $|\mathbb{C}_j|\leq2^{4j}$ for $j\geq2$. \cref{fig_diamondclasses} shows the classes for $j=3$.

\begin{lemma}\label{lem:densities}
The following hold.
\begin{enumerate}[label=\textit{\roman*.}, ref=Lemma~\thelemma.\roman*]
\item\label{dens_2tree} Let $j\in\Nbbb_{\geq 1}$ and $T\in\Tcal^2_{j+1}$. Every non-empty graph $G$ in $\Dcal(T,x)$ or in
$\Ccal(T;x,y)$ satisfies $m(G)\leq a_j\cdot(n(G)-\mathsf{cc}(G))$, where $\mathsf{cc}(G)$ is the
number of connected components of $G$. In particular, $d(G)<a_j$. Both classes have
limiting density $a_j$.
\item\label{dens_K4} Every non-empty graph $G$ in $\Dcal(K_4)$ or in $\Ccal(K_4)$ satisfies
$m(G)\leq 2(n(G)-\mathsf{cc}(G))<2n(G)$, and $\delta(\Dcal(K_4))=\delta(\Ccal(K_4))=2$.
\item\label{dens_book} Every graph in $\Mcal$ or in $\Fan$ with $n\geq 2$ vertices has at most
$2n-3$ edges, and $\delta(\Mcal)=\delta(\Fan)=2$.
\item\label{dens_pack} If $F$ is connected and strictly minor-balanced, then every non-empty graph
in $\Gcal^F$ has density at most $d(F)$, and $\delta(\Gcal^F)=d(F)$.
\end{enumerate}
\end{lemma}

\begin{proof}
\textit{i.} Let $Q$ be a block of $G$ and let $h=n(Q)$. We first show that $m(Q)\leq a_j(h-1)$. If $h\leq 2$, then $m(Q)=h-1$, and the inequality holds because $a_j\geq 1$. Suppose that $h\geq 3$. The graph $G$ is a minor of a daisy or of a chain whose blocks are copies of $T$. By \cref{cor:localize}, $Q$ is a minor of $T$. So, $h\leq j+1$, and $Q$ is $K_4$-minor-free. By \ref{F1},
\[
 m(Q)\leq 2h-3=2(h-1)-1\leq 2(h-1)-\frac{h-1}{j}=a_j(h-1).
\]
The sum of $n(Q)-1$ over all blocks $Q$ of $G$ is $n(G)-\mathsf{cc}(G)$. Therefore, the sum of the inequalities over all blocks gives $m(G)\leq a_j(n(G)-\mathsf{cc}(G))<a_jn(G)$. So, both classes have limiting density at most $a_j$.
The graphs $\mathscr D_k(T,x)$ and $\mathscr C_k(T;x,y)$ have $jk+1$ vertices and $(2j-1)k$ edges, so their density is $\frac{(2j-1)k}{jk+1}$, which tends to $a_j$ as $k$ tends to infinity. Hence, both classes have limiting density $a_j$.

\textit{ii.} We use the same argument with the inequality $m(Q)\leq2(n(Q)-1)$. This inequality holds for every block $Q$ of $G$, because $Q$ has at most two vertices or is a minor of $K_4$. The graphs $\mathscr D_k(K_4)$ and $\mathscr C_k(K_4)$ have
density $\frac{6k}{3k+1}$, which tends to two.

\textit{iii.} The $k$-diamonds and the fans are $K_4$-minor-free, so the bound is \ref{F1}.
The densities of $\mathscr M_k$ and $\mathscr F_k$ are $\frac{2k+1}{k+2}$
and $\frac{2k-1}{k+1}$, and they tend to two.

\textit{iv.} Every connected component of a graph in $\Gcal^F$ is a minor of $F$, so its density is at most $d(F)$. Hence, every non-empty graph in $\Gcal^F$ has density at most $d(F)$. The graph $k\cdot F$ belongs to $\Gcal^F$ and has density $d(F)$.
\end{proof}

\subsection{The classes are pairwise incomparable}
\label{sec:incomparable}

To compare two daisy classes, or two chain classes, we need to know how a copy of a $2$-connected graph $A$ can be a minor of a graph whose blocks are copies of a graph $B$ with the same numbers of vertices and edges. The next lemma says that the copy of $A$ must then be a block, and that its root or its terminals cannot change.

\begin{lemma}\label{lem:rigidity}
Let $A$ and $B$ be $2$-connected graphs with $n(A)=n(B)$ and $m(A)=m(B)$, let $x$ and $x'$ be two distinct vertices of $A$, and let $y$ and $y'$ be two distinct vertices of $B$.
\begin{enumerate}[label=\textit{\roman*.}, ref=Lemma~\thelemma.\roman*]
\item\label{rig_iso} Let $G$ be a graph all of whose blocks are copies of $B$. For every minor model $\{X_v\mid v\in V(A)\}$ of $A$ in $G$ there is a block $Q$ of $G$ such that
every branch set meets $V(Q)$ in exactly one vertex, and the map that sends every $v\in V(A)$ to the vertex of $X_v\cap
V(Q)$ is an isomorphism from $A$ to $Q$.
\item\label{rig_incl} $\Dcal(A,x)\subseteq\Dcal(B,y)$ if and only if $(A,x)\cong(B,y)$. In the same way,
$\Ccal(A;x,x')\subseteq\Ccal(B;y,y')$ if and only if
$(A,\{x,x'\})\cong(B,\{y,y'\})$. %
\item\label{rig_dc} The daisy $\mathscr{D}_3(A,x)$ is not a minor of any chain $\mathscr{C}_{\ell}(B;y,y')$ with $\ell\in\Nbbb_{\geq 1}$.
\end{enumerate}
\end{lemma}

We use \cref{lem:rigidity} in the proof of \cref{lem:antichain}, where we compare the daisy classes and the chain classes of $2$-trees with $j+1$ vertices and the classes $\Dcal(K_4)$ and $\Ccal(K_4)$. We have also used \ref{rig_incl} to determine the numbers of members of $\mathbb{D}_j$ and $\mathbb{C}_j$.

\begin{figure}[!htb]
\centering
\begin{tikzpicture}[scale=0.89]
\newcommand{\rgblk}[2]{\draw[greg light] (#1,0) ellipse (0.8cm and 0.55cm);}
\begin{scope}
 \foreach \t in {90,210,330} \draw[greg light,rotate=\t] (0.95,0) ellipse (0.95cm and 0.5cm);
 \draw[bset=figOrange] (0,0) -- (-0.55,-0.32) -- (-1.1,-0.75);
 \node[gv] at (-0.55,-0.32) {}; \node[gv] at (-1.1,-0.75) {}; \draw[ge] (0,0) -- (-0.55,-0.32) -- (-1.1,-0.75);
 \node[gv ann] at (0,0) {};
 \node[flabel] at (0.8,1.3) {$Q_1$}; \node[flabel] at (1.65,-0.15) {$Q_2$}; \node[flabel] at (0.95,0.32) {$c$}; \draw[line width=0.4pt] (0.8,0.27) -- (0.12,0.04); \node[flabel] at (-1.95,-0.2) {$X$}; \draw[line width=0.4pt] (-1.75,-0.27) -- (-1.05,-0.52);
 \node[fpanel] at (0,-1.75) {(a)};
\end{scope}
\begin{scope}[xshift=3.6cm]
 \foreach \i in {0,...,3} {\rgblk{1.6*\i}{}}
 \draw[bset=figOrange] (0.2,0.15) -- (0.8,0) -- (1.6,0.1) -- (2.4,0); \draw[ge] (0.2,0.15) -- (0.8,0) -- (1.6,0.1) -- (2.4,0);
 \draw[bset=figYellow] (4.0,0) -- (4.6,-0.15); \draw[ge] (4.0,0) -- (4.6,-0.15);
 \foreach \p in {(0.2,0.15),(1.6,0.1),(4.6,-0.15)} \node[gv] at \p {};
 \foreach \x in {0.8,2.4,4.0} \node[gv ann] at (\x,0) {};
 \node[flabel] at (0,-0.8) {$Q_1$}; \node[flabel] at (3.2,-0.8) {$Q_2$}; \node[flabel] at (4.8,-0.8) {$Q_3$};
 \node[flabel] at (1.6,0.85) {$X_v$}; \draw[line width=0.4pt] (1.6,0.68) -- (1.6,0.3); \node[flabel] at (4.4,0.85) {$X_{v'}$}; \draw[line width=0.4pt] (4.35,0.68) -- (4.25,0.1);
 \node[fpanel] at (2.4,-1.75) {(b)};
\end{scope}
\begin{scope}[xshift=11.2cm]
 \foreach \i in {0,...,2} {\rgblk{1.6*\i}{}}
 \draw[bset=figOrange] (0.2,0.15) -- (0.8,0) -- (1.6,0.1) -- (2.4,0) -- (3.0,0.1); \draw[ge] (0.2,0.15) -- (0.8,0) -- (1.6,0.1) -- (2.4,0) -- (3.0,0.1);
 \foreach \p in {(0.2,0.15),(1.6,0.1),(3.0,0.1)} \node[gv] at \p {};
 \foreach \x in {0.8,2.4} \node[gv ann] at (\x,0) {};
 \node[flabel] at (0,-0.8) {$Q_1$}; \node[flabel] at (1.6,-0.8) {$Q_2$}; \node[flabel] at (3.2,-0.8) {$Q_3$};
 \node[flabel] at (1.6,0.85) {$X$}; \draw[line width=0.4pt] (1.6,0.7) -- (1.6,0.3);
 \node[fpanel] at (1.6,-1.75) {(c)};
\end{scope}
\end{tikzpicture}
\caption{The proof of \cref{lem:rigidity}. The light blue regions are blocks, and the blocks $Q_1$, $Q_2$, and $Q_3$ are host blocks of copies of $A$. The cut vertices are magenta. (a) The branch set $X$ (orange) of the center of an $A$-daisy meets the two host blocks $Q_1$ and $Q_2$, so it contains the center $c$ of the $B$-daisy. (b) The branch sets $X_v$ (orange) and $X_{v'}$ (yellow) of the two terminals of the second copy of $A$ contain the two terminals of the host block $Q_2$. (c) If the branch set $X$ of the center of an $A$-daisy meets three host blocks of a $B$-chain, then $X$ contains two vertices of $Q_2$, which is not possible.}
\label{fig_rigidity}
\end{figure}
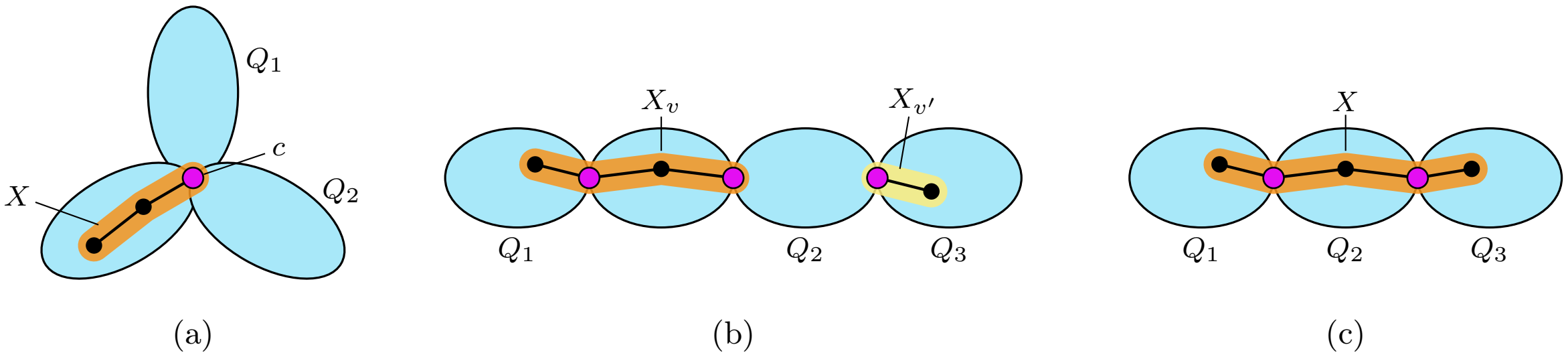

\begin{proof}
\textit{i.} By \cref{lem:localize}, there is a block $Q$ of $G$ such that the sets $X_v\cap V(Q)$, for $v\in V(A)$, form a minor model of $A$ in $Q$. These $n(A)$ sets are non-empty and pairwise disjoint, and $n(Q)=n(B)=n(A)$. So, each of these sets consists of exactly one vertex, and $A$ is isomorphic to a spanning subgraph of $Q$ by the map of the statement. As $m(A)=m(B)=m(Q)$, this map is an isomorphism from $A$ to $Q$.

For the proofs of \textit{ii} and \textit{iii}, let $G$ be a $B$-daisy or a $B$-chain, let $H$ be an $A$-daisy or an $A$-chain, and let $\{X_v\mid v\in V(H)\}$ be a minor model of $H$ in $G$. Let $A_1,\dots,A_s$ be the copies of $A$ in $H$. The branch sets $X_v$ with $v\in V(A_i)$ form a minor model of $A_i$ in $G$. By~\textit{i}, there is a block $Q_i$ of $G$ such that each of these branch sets meets $V(Q_i)$ in exactly one vertex. We call $Q_i$ the \emph{host block} of $A_i$. If $i\neq h$, then $Q_i\neq Q_h$: otherwise, all branch sets $X_v$ with $v\in V(A_i)\cup V(A_h)$ would meet $V(Q_i)$, and two copies of $A$ in $H$ have at most one common vertex, so $Q_i$ would have at least $2n(A)-1>n(A)=n(B)$ vertices, a contradiction.

\textit{ii.} \emph{Daisies.} Suppose that $\Dcal(A,x)\subseteq\Dcal(B,y)$. The graph $H=\mathscr{D}_2(A,x)$ is a minor of a daisy $G=\mathscr{D}_{\ell}(B,y)$ for some $\ell$. Let $X$ be the branch set of the center of $H$. Both petals $A_1$ and $A_2$ of $H$ contain the center of $H$, so $X$ meets both host blocks $Q_1$ and $Q_2$. As $X$ is connected and $Q_1\neq Q_2$, the set $X$ contains the center $c$ of $G$; see \cref{fig_rigidity}(a). By~\textit{i}, $X$ meets $V(Q_1)$ in exactly one vertex, so $X\cap V(Q_1)=\{c\}$. Hence, the isomorphism from $A_1$ to $Q_1$ in~\textit{i} maps the root $x$ to the center $c$, that is, $(A,x)\cong(B,y)$.

\emph{Chains.} Suppose that $\Ccal(A;x,x')\subseteq\Ccal(B;y,y')$. The graph $H=\mathscr{C}_3(A;x,x')$ is a minor of a chain $G=\mathscr{C}_{\ell}(B;y,y')$ for some $\ell$. Let $A_1$, $A_2$, and $A_3$ be the copies of $A$ in $H$, in the order of the chain, let $v$ be the common vertex of $A_1$ and $A_2$, and let $v'$ be the common vertex of $A_2$ and $A_3$. So, $v$ and $v'$ are the two terminals of $A_2$. The branch set $X_v$ is connected and meets the two different host blocks $Q_1$ and $Q_2$, so it contains a cut vertex of $G$ that belongs to $Q_2$, that is, a terminal of $Q_2$. In the same way, $X_{v'}$ contains a terminal of $Q_2$. The sets $X_v$ and $X_{v'}$ are disjoint, so these two terminals are different; see \cref{fig_rigidity}(b). By~\textit{i}, $X_v$ and $X_{v'}$ contain no other vertex of $Q_2$. Hence, the isomorphism from $A_2$ to $Q_2$ in~\textit{i} maps the two terminals of $A_2$ to the two terminals of $Q_2$, that is, $(A,\{x,x'\})\cong(B,\{y,y'\})$.

\emph{The converse.} If $(A,x)\cong(B,y)$, then the two daisy classes are equal. If $(A,\{x,x'\})\cong(B,\{y,y'\})$, then the graphs $\mathscr{C}_{\ell}(A;x,x')$ and $\mathscr{C}_{\ell}(B;y,y')$ are isomorphic, possibly after we reverse the order of the copies in one of them, and the two chain classes are equal.

\textit{iii.} Suppose that $H=\mathscr{D}_3(A,x)$ is a minor of a chain $G=\mathscr{C}_{\ell}(B;y,y')$. The three petals of $H$ have three different host blocks. We choose the indices so that $Q_2$ lies between $Q_1$ and $Q_3$ in the chain. The branch set $X$ of the center of $H$ is connected and meets $Q_1$ and $Q_3$, so it contains both terminals of $Q_2$; see \cref{fig_rigidity}(c). This contradicts~\textit{i}, which says that $X$ meets $V(Q_2)$ in exactly one vertex.
\end{proof}

\begin{lemma}\label{lem:antichain}
Let $j\in\Nbbb_{\geq 2}$ and $a_{j-1}\leq r<a_j$. The members of
$\Obbb_1=\Pgt{r}\cup\mathbb{D}_j\cup\mathbb{K}_j\cup\{\Mcal\}$ are
pairwise $\subseteq$-incomparable, and so are the members of
$\Obbb_2=\Pge{a_j}\cup\mathbb{D}_j\cup\mathbb{C}_j\cup\mathbb{K}_j\cup\{\Mcal\}$.
The members of
\[
 \Obbb_3=\Pge2\cup\{\Dcal(K_4),\Ccal(K_4),\Mcal,\Fan\}
\]
are also pairwise $\subseteq$-incomparable.
\end{lemma}

\begin{proof}
\emph{Two packing classes.} Let $F$ and $F'$ be connected graphs. If $\Gcal^F\subseteq\Gcal^{F'}$, then the connected graph $F$ is a minor of $\ell\cdot F'$ for some $\ell$, and therefore $F\leq F'$. So,
$\Gcal^F\subseteq\Gcal^{F'}$ if and only if $F\leq F'$.
Each of the sets $\Fgt r$, $\Fge{a_j}$, and $\Fge 2$ is a minor antichain, by \cref{lem:thresholdbasics}. %
So, two different packing classes in the same set $\Obbb_i$ are incomparable.

\emph{A packing class does not contain another class.} The connected graphs in $\Gcal^F$ are minors of $F$, so they have at most $n(F)$ vertices. Every class in $\Obbb_1\cup\Obbb_2\cup\Obbb_3$ that is not a packing class contains connected graphs with arbitrarily many vertices.

\emph{A packing class in $\Obbb_1$ or $\Obbb_2$ is not contained in another class.} Let $\Gcal^F$ be a packing class in $\Obbb_1$ or $\Obbb_2$. If $\Gcal^F\in\Obbb_1$, then $d(F)>r\geq a_{j-1}$. If $\Gcal^F\in\Obbb_2$, then $d(F)\geq a_j>a_{j-1}$. So, $d(F)>a_{j-1}\geq 1$ in both cases, and therefore $n(F)\geq 3$.
\begin{itemize}
\item Suppose that $\Gcal^F\subseteq\Dcal(T,x)$ for some $T\in\Tcal^2_{j+1}$ and $x\in V(T)$. Then $2\cdot F$ is a minor
of a daisy $\mathscr D_{\ell}(T,x)$. The branch sets of the two copies of $F$ form two disjoint connected vertex sets, and at most one of them contains the
center. So, the other one is contained in one petal without its center, and
$F$ is a minor of $T-x$. The graph $T-x$ is $K_4$-minor-free and has $j$ vertices. By \ref{F1},
\[
 d(F)\leq2-\frac{3}{n(F)}\leq2-\frac{3}{j}<2-\frac{1}{j-1}=a_{j-1},
\]
a contradiction.
\item If $\Gcal^F\subseteq\Dcal(K_4)$, then the same argument shows that $F$ is a minor of $K_4-x=K_3$. So, $d(F)\leq 1$, a contradiction.
\item The classes in $\mathbb{C}_j$ belong only to $\Obbb_2$. By \ref{dens_2tree}, they contain no graph of
density at least $a_j$. But $d(F)\geq a_j$ if $\Gcal^F\in\Obbb_2$.
\item Every graph in $\Mcal$ has a vertex cover with at most two vertices, so it does not contain three pairwise disjoint edges. The graph $3\cdot F$ contains three pairwise disjoint edges. So, $\Gcal^F\not\subseteq\Mcal$.
\end{itemize}

\emph{A packing class in $\Obbb_3$ is not contained in another class.} If $F\in\Fge2$, then $d(F)\geq 2$. Every graph
in the four classes $\Dcal(K_4)$, $\Ccal(K_4)$, $\Mcal$, and $\Fan$ has density less than two, by \ref{dens_K4} and \ref{dens_book}.

\emph{The other classes in $\Obbb_1$ and $\Obbb_2$.} We compare the classes in $\mathbb{D}_j$, $\mathbb{C}_j$, $\mathbb{K}_j$, and $\{\Mcal\}$.
\begin{itemize}
\item \emph{Two classes in $\mathbb{D}_j$, or two classes in $\mathbb{C}_j$.} All graphs in $\Tcal^2_{j+1}$ are $2$-connected and have $j+1$ vertices and $2j-1$ edges. So, two different classes in $\mathbb{D}_j$ are incomparable, and two different classes in $\mathbb{C}_j$ are incomparable, by \ref{rig_incl}.
\item \emph{A class in $\mathbb{D}_j$ and a class in $\mathbb{C}_j$.} The daisy class is not contained in the chain class by \ref{rig_dc}. The chain class contains paths with arbitrarily many vertices. If a path $P_h$ is a minor of a daisy $\mathscr D_\ell(T,x)$, then the daisy contains a path with at least $h$ vertices as a subgraph. This path contains the center at most once, so it has vertices in at most two petals, and $h\leq 2j+1$. So, the chain class is not contained in the daisy class.
\item \emph{The class $\Dcal(K_4)$ and a class in $\mathbb{D}_j\cup\mathbb{C}_j$, for $j\geq 4$.} The class $\Dcal(K_4)$ contains $K_4$. The graphs in $\Tcal^2_{j+1}$ are $K_4$-minor-free, so, by \cref{cor:localize}, no class in $\mathbb{D}_j\cup\mathbb{C}_j$ contains $K_4$. In the other direction, every class in $\mathbb{D}_j\cup\mathbb{C}_j$ contains a $2$-tree with $j+1\geq 5$ vertices. This $2$-tree is $2$-connected and is not a minor of $K_4$, so it does not belong to $\Dcal(K_4)$, by \cref{cor:localize}.
\item \emph{The class $\Mcal$ and a class $\Lcal$ in $\mathbb{D}_j\cup\mathbb{C}_j\cup\mathbb{K}_j$.} The daisies and the chains in $\Lcal$ contain arbitrarily many pairwise disjoint edges, and the graphs in $\Mcal$ do not contain three pairwise disjoint edges. So, $\Lcal\not\subseteq\Mcal$. In the other direction, the $k$-diamonds are $2$-connected and have arbitrarily many vertices, but the $2$-connected graphs in $\Lcal$ have a bounded number of vertices, by \cref{cor:localize}. So, $\Mcal\not\subseteq\Lcal$.
\end{itemize}

\emph{The four other classes in $\Obbb_3$.}
\begin{itemize}
\item \emph{$\Dcal(K_4)$ and $\Ccal(K_4)$.} As in the comparison of a class in $\mathbb{D}_j$ and a class in $\mathbb{C}_j$, the class $\Dcal(K_4)$ is not contained in $\Ccal(K_4)$ by \ref{rig_dc}, and $\Ccal(K_4)$ is not contained in $\Dcal(K_4)$ because only $\Ccal(K_4)$ contains arbitrarily long paths.
\item \emph{One of $\Dcal(K_4)$ and $\Ccal(K_4)$, and one of $\Mcal$ and $\Fan$.} The first two classes contain $K_4$, and the graphs in $\Mcal$ and $\Fan$ are $K_4$-minor-free. In the other direction, $\mathscr M_3\in\Mcal$ and $\mathscr F_4\in\Fan$ are
$2$-connected graphs with five vertices. So, they are not minors of $K_4$, and by \cref{cor:localize} they do not belong to $\Dcal(K_4)$ or $\Ccal(K_4)$.
\item \emph{$\Mcal\not\subseteq\Fan$.} We show that $\mathscr M_3\notin\Fan$. Suppose that a fan contains a minor model of $\mathscr M_3$. If the apex of the fan belongs to the branch set of a vertex $v$ of $\mathscr M_3$, then the branch sets of the other vertices form a minor model of $\mathscr M_3-v$ in a path. If the apex belongs to no branch set, then $\mathscr M_3$ itself is a minor of a path. In both cases, there is a vertex $v$ of $\mathscr M_3$ such that $\mathscr M_3-v$ is a linear forest. But if $v$ is an endpoint of the spine, then $\mathscr M_3-v=K_{1,3}$ has a vertex of degree three, and if $v$ is not an endpoint of the spine, then $\mathscr M_3-v$ is the diamond, which contains a cycle. This is a contradiction.
\item \emph{$\Fan\not\subseteq\Mcal$.} Every graph in $\Mcal$ has a vertex cover with at most two vertices. The fan $\mathscr F_6$ contains the path $P_6$, which has three pairwise disjoint edges, so $\mathscr F_6$ has no such vertex cover. \qedhere
\end{itemize}
\end{proof}

\begin{remark}\label{rem:packable}
This remark explains why the chain classes occur in $\cobs(\Clt{a_j})$, but not in $\cobs(\Cle r)$ for $a_{j-1}\leq r<a_j$. Let $T\in\Tcal^2_{j+1}$. By \ref{dens_2tree}, the densities of the chains $\mathscr C_k(T;x,y)$ are smaller than $a_j$ and tend to $a_j$.

Let $a_{j-1}\leq r<a_j$. If $k$ is large, then $\mathscr C_k(T;x,y)$ has density greater than $r$, so it contains some $F\in\Fgt r$ as a minor. A chain with $\ell(k+1)$ copies of $T$ contains $\ell$ disjoint chains with $k$ copies of $T$, so it contains $\ell\cdot F$ as a minor. Therefore, the
class $\Ccal(T;x,y)$ contains the
packing class $\Gcal^F$, and $\Ccal(T;x,y)$ is not inclusion-minimal outside $\Cle r$; see \cref{fig_packable}(a). For a daisy class, this argument is not possible: the proof of \cref{lem:antichain} shows that every graph $F\in\Fgt r$, as a minor of a daisy of a $2$-tree with $j+1$ vertices, uses the center, so the daisy does not contain $2\cdot F$.

At the strict threshold $a_j$, the graphs in $\Fge{a_j}$ have density at least $a_j$, so no chain $\mathscr C_k(T;x,y)$ contains a graph in $\Fge{a_j}$. Therefore, the chain classes contain no packing class of $\Pge{a_j}$, and they belong to $\cobs(\Clt{a_j})$.
\end{remark}

\subsection{The classification}
\label{subsec:clssification}

This subsection proves \cref{thmA} and works out the smallest cases. The next lemma connects the classes of \cref{thmA} with the hypotheses of \cref{thm:nonstrict} and \cref{thm:acc}: if a minor-closed class $\Gcal$ does not contain the classes, then $\Gcal$ excludes certain graphs.

\begin{lemma}\label{lem:generators}
Let $j\in\Nbbb_{\geq 2}$ and let $\Gcal$ be a minor-closed class.
\begin{enumerate}[label=\textit{\roman*.}]
\item If $\Gcal$ contains no class in
$\mathbb{D}_j\cup\mathbb{K}_j\cup\{\Mcal\}$, then there is an integer $k\in\Nbbb_{\geq 2}$ %
such
that $\Gcal$ excludes every graph in $\Ycal_{j,k}$.
\item If, in addition, $\Gcal$ contains no class in $\mathbb{C}_j$, then
$k$ can be chosen so that $\Gcal$ also excludes every graph in
$\Ccal_{j,k}$.
\item If $\Hcal$ is a finite set of connected graphs and $\Gcal$
contains no packing class $\Gcal^F$ with $F\in\Hcal$, then there is an integer $p\in\Nbbb_{\geq 1}$ such that
$\Gcal$ excludes $p\cdot F$ for every $F\in\Hcal$.
\end{enumerate}
\end{lemma}

\noindent We require $k\geq 2$ because \cref{thm:acc} and \cref{thm:nonstrict} require it. This is not a restriction: a class that excludes the graphs with index $1$ also excludes the graphs with index $2$.

\begin{proof}
\textit{i.} By the definition of $\Ycal_{j,k}$, we have to consider the parametric graphs $\mathscr D(T,x)$ with $T\in\Tcal^2_{j+1}$ and $x\in V(T)$, the parametric graph of the $K_4$-daisies, and the parametric graph of the $k$-diamonds. An isomorphism between two rooted graphs $(T,x)$ and $(T',x')$ gives an isomorphism between $\mathscr D_k(T,x)$ and $\mathscr D_k(T',x')$ for every $k$. So, we have to consider only one parametric graph for each of the $r_j$ rooted $2$-trees $(T,x)$ with $j+1$ vertices, and we have finitely many parametric graphs in total.

We show that $\Gcal$ does not contain the minor-closure of any of these parametric graphs. For the classes $\Dcal(T,x)\in\mathbb{D}_j$ and for the class $\Mcal$, this is the hypothesis. If $j\geq 4$, then $\Dcal(K_4)\in\mathbb{K}_j$, and this is again the hypothesis. If $j\in\{2,3\}$, then $\mathbb{K}_j=\emptyset$, but the class $\Dcal(K_4)$ contains a class in $\mathbb{D}_j$. To see this, let $x$ be a vertex of $K_4$.
\begin{itemize}
\item If $j=2$, we delete a vertex of $K_4$ other than $x$. This gives the rooted triangle $(K_3,x)$. So, $\Dcal\subseteq\Dcal(K_4)$, and $\Dcal\in\mathbb{D}_2$.
\item If $j=3$, we delete an edge of $K_4$ that is not incident with $x$. This gives the diamond, rooted at the vertex $x$ of degree three. So, $\Dcal(D,x)\subseteq\Dcal(K_4)$, where $D$ is the diamond, and $\Dcal(D,x)\in\mathbb{D}_3$.
\end{itemize}
As $\Gcal$ contains no class in $\mathbb{D}_j$, it does not contain $\Dcal(K_4)$ in these two cases either.

By \cref{obs:param}, for each of the finitely many parametric graphs there is an index such that $\Gcal$ excludes every member of the parametric graph with this index or a larger index. We choose $k$ as the maximum of these indices and of the number $2$.

\textit{ii.} We consider, in addition, the parametric graphs $\mathscr C(T;x,y)$ with $T\in\Tcal^2_{j+1}$ and two distinct vertices $x,y\in V(T)$. Up to isomorphism, there are at most $t_j$ of them. The chains for $(T;x,y)$ and $(T;y,x)$ are isomorphic, because a chain can be read from its last copy of $T$ to its first copy of $T$. The hypothesis says that $\Gcal$ contains none of the classes $\Ccal(T;x,y)$. So, the last step of the proof of~\textit{i} applies to the larger set of parametric graphs.

\textit{iii.} We apply \cref{obs:param} to the parametric graph $\lin{k\cdot F}_{k\in\Nbbb_{\geq1}}$ of every $F\in\Hcal$. As $\Hcal$ is finite, we can choose $p$ as the maximum of the indices that we obtain.
\end{proof}

We now repeat the main theorem and prove it.

\begin{restated}{thmA}
Let $j\in\Nbbb_{\geq 1}$.
\begin{enumerate}[label=\textit{\roman*.}]
\item If $r$ is a rational number with $a_{j-1}\leq r<a_j$, then
\[
 \cobs(\Cle r)=\Pgt r\cup\mathbb{D}_j\cup\mathbb{K}_j\cup\mathbb{M}_j.
\]
\item For the strict threshold $a_j$, we have
\[
 \cobs(\Clt{a_j})=\Pge{a_j}\cup\mathbb{D}_j\cup\mathbb{C}_j
                  \cup\mathbb{K}_j\cup\mathbb{M}_j.
\]
\item For the strict threshold two, we have
\[
 \cobs(\Clt2)=\Pge2\cup\{\Dcal(K_4),\Ccal(K_4),\Mcal,\Fan\}.
\]
\end{enumerate}
All these class obstruction sets are finite. The set $\cobs(\Cle r)$ in~\textit{i} can be computed from $r$, and the set $\cobs(\Clt{a_j})$ in~\textit{ii} can be computed from $j$.
\end{restated}

\noindent For $j=1$, parts~\textit{i} and~\textit{ii} are \cite[Theorem~3.16]{KominatosMT26Obstructions}
and \cite[Theorem~3.3]{KominatosMT26Obstructions}, respectively. For $j=2$, they are \cite[Theorem~3.19]{KominatosMT26Obstructions} and \cite[Theorem~3.14]{KominatosMT26Obstructions}, respectively. The proof below covers all $j\geq 2$.

\begin{proof}[Proof of \cref{thmA}]
\emph{The case $j=1$ of parts~i and~ii.} We only have to show that the statements in \cite{KominatosMT26Obstructions} have the form above.

Let $0\leq r<1$, and let $h$ be the minimum integer with $\frac{h-1}{h}>r$. By \cite[Theorem~3.16]{KominatosMT26Obstructions}, the members of $\cobs(\Cle r)$ are the class $\Gcal^2$ of the minors of stars, the packing classes of the trees with $h$ vertices, and, if $r\geq\frac23$, the packing class $\Gcal^1$ of $K_3$. The class $\Gcal^2$ is the only member of $\mathbb{D}_1$, and $\mathbb{K}_1=\mathbb{M}_1=\emptyset$. It remains to determine $\Fgt r$. Let $F\in\Fgt r$. If $F$ contains a cycle, then $K_3$ is a minor of $F$. As $d(K_3)=1>r$, we have $F=K_3$, and the proper minor $P_3$ of $K_3$ has density $\frac23\leq r$. If $F$ contains no cycle, then $F$ is a tree. Every tree with $h$ or more vertices contains a tree with exactly $h$ vertices, so $n(F)=h$. Conversely, the trees with $h$ vertices, and $K_3$ if $r\geq\frac23$, belong to $\Fgt r$. So, $\cobs(\Cle r)=\Pgt r\cup\mathbb{D}_1$.

For the strict threshold $a_1=1$, \cite[Theorem~3.3]{KominatosMT26Obstructions} says that the members of $\cobs(\Clt1)$ are the packing class $\Gcal^1$ of $K_3$, the class $\Gcal^2$ of the minors of stars, and the class $\Gcal^3$ of the minors of paths. As $\Fge1=\{K_3\}$, this set is $\Pge1\cup\mathbb{D}_1\cup\mathbb{C}_1$.

\emph{The other cases.} Let $j\geq2$ in parts~\textit{i} and~\textit{ii}. In each of the three parts, let $\Cbbb$ be the class property and let $\Obbb$ be the set of classes on the right side of the equality. We verify the three conditions of \cref{lem:template}.

\emph{Condition~i of \cref{lem:template}: no member of $\Obbb$ belongs to $\Cbbb$.} This follows from the limiting densities in \cref{lem:densities}. The packing class $\Gcal^F$ of a graph $F$ has limiting density $d(F)$, and $d(F)$ is greater than $r$ if $F\in\Fgt r$, at least $a_j$ if $F\in\Fge{a_j}$, and at least two if $F\in\Fge2$. The classes in $\mathbb{D}_j\cup\mathbb{C}_j$ have limiting density $a_j>r$, and $\Dcal(K_4)$, $\Ccal(K_4)$, $\Mcal$, and $\Fan$ have limiting density two.

\emph{Condition~iii of \cref{lem:template}: the members of $\Obbb$ are pairwise incomparable.} This is \cref{lem:antichain}.

\emph{Condition~ii of \cref{lem:template}: every minor-closed class that does not belong to $\Cbbb$ contains a member of $\Obbb$.} Let $\Gcal$ be a minor-closed class that contains no member of $\Obbb$. We show that $\Gcal\in\Cbbb$.
\begin{itemize}
\item \emph{Part~i.} The set $\Fgt r$ is finite and consists of connected graphs, by \cref{lem:thresholdbasics}. By \cref{lem:generators}.\textit{i} and by \cref{lem:generators}.\textit{iii} with $\Hcal=\Fgt r$, there are integers $k\geq 2$ and $p\geq 1$ such that $\Gcal$ excludes every graph in $\{p\cdot F\mid F\in\Fgt r\}\cup\Ycal_{j,k}$. So, \cref{thm:nonstrict} gives $\delta(\Gcal)\leq r$.
\item \emph{Part~ii.} The set $\Fge{a_j}$ is finite and consists of connected graphs, by \cref{lem:thresholdbasics}. By \cref{lem:generators}.\textit{ii} and by \cref{lem:generators}.\textit{iii} with $\Hcal=\Fge{a_j}$, there are integers $k\geq 2$ and $p\geq 1$ such that $\Gcal$ excludes every graph in $\{p\cdot F\mid F\in\Fge{a_j}\}\cup\Ycal_{j,k}\cup\Ccal_{j,k}$. So, \cref{thm:acc} gives $\delta(\Gcal)\leq g_j(k)<a_j$.
\item \emph{Part~iii.} The class $\Gcal$ contains none of the classes $\Dcal(K_4)$, $\Ccal(K_4)$, $\Mcal$, and $\Fan$. By \cref{obs:param}, there is an integer $k\geq4$ such that $\Gcal$ excludes the four graphs in $\Ucal_k$. The set $\Wcal_k$ of \cref{twoalg:lem:cutoff} is a subset of $\Fge2$, so $\Gcal$ contains no packing class of a graph in $\Wcal_k$. So, \cref{twoalg:lem:cutoff} gives $\delta(\Gcal)<2$.
\end{itemize}

\emph{Finiteness and computability.} The sets $\Fgt r$, $\Fge{a_j}$, and $\Fge2$ are finite by \cref{lem:thresholdbasics}, and the set $\Tcal^2_{j+1}$ is finite. So, all class obstruction sets in the theorem are finite. If $r$ is rational, then $\Fgt r$ and $\Fge{a_j}$ can be computed: for $j\geq 2$, this is \cref{thm:bounds}, and for $j=1$, we have determined these sets above. The graphs in $\Tcal^2_{j+1}$, their vertices, and the pairs of their vertices can be enumerated.
\end{proof}

\paragraph{The first interval.}
Let $1\leq r<\frac32$. So, $j=2$. The only $2$-tree with three vertices is $K_3$. Therefore, $\mathbb{D}_2=\{\Dcal\}$, $\mathbb{K}_2=\emptyset$, and $\mathbb{M}_2=\{\Mcal\}$, and \cref{thmA}.\textit{i} gives
\[
 \cobs(\Cle r)=\Pgt r\cup\{\Dcal,\Mcal\}.
\]
So, the class $\Dcal$ of the minors of the $k$-daisies and the class $\Mcal$ of the minors of the $k$-diamonds belong to $\cobs(\Cle r)$ for every $r$ in this interval, and only the set $\Pgt r$ of packing classes depends on $r$. For example, $\Fgt1$ has two members, namely the diamond and the bow tie, which consists of two triangles with one common vertex, so $|\cobs(\Cle1)|=2+2=4$; see \cref{fig_cobsone}. If $r=\frac65$, then $\Fgt r$ has three members, namely the diamond and the two connected graphs whose blocks are three triangles (\cref{fig_thresholdsets}), so $|\cobs(\Cle{\nicefrac65})|=3+2=5$. \cref{tab:small-thresholds} contains the first six elements of $\Lbbb\cap[1,\frac32)$.

\begin{table}[!htb]
\centering\small
\begin{tabular}{@{}lcccccc@{}}
\toprule
Non-strict threshold $r$ & $1$ & $\nicefrac65$ & $\nicefrac54$ & $\nicefrac97$ & $\nicefrac43$ & $\nicefrac{15}{11}$\\
\midrule
all blocks are triangles & $1$ & $2$ & $2$ & $4$ & $8$ & $19$\\
\quad (number of triangles) & $(2)$ & $(3)$ & $(3)$ & $(4)$ & $(5)$ & $(6)$\\
the diamond & $1$ & $1$ & -- & -- & -- & --\\
one diamond and one triangle & -- & -- & $2$ & $2$ & -- & --\\
one diamond and two triangles & -- & -- & -- & -- & $7$ & $7$\\
two diamonds & -- & -- & -- & -- & $3$ & $3$\\
one $2$-tree with five vertices & -- & -- & $2$ & $2$ & $2$ & $2$\\
$K_4$ & -- & -- & $1$ & $1$ & $1$ & $1$\\
\midrule
packing classes, $|\Pgt r|=|\Fgt r|$ & $2$ & $3$ & $7$ & $9$ & $21$ & $32$\\
class obstructions, $|\cobs(\Cle r)|$ & $4$ & $5$ & $9$ & $11$ & $23$ & $34$\\
\bottomrule
\end{tabular}
\caption{The numbers of packing classes and of class obstructions for the first six elements $r$ of $\Lbbb\cap[1,\frac32)$. The rows between the first two horizontal lines divide the graphs in $\Fgt r$ according to their blocks. The other two members of $\cobs(\Cle r)$ are $\Dcal$ and $\Mcal$.}
\label{tab:small-thresholds}
\end{table}

\paragraph{The next two intervals.}

Let $\frac32\leq r<\frac53$. So, $j=3$. The only $2$-tree with four vertices is the diamond $D$. Let $x_2$ be a vertex of degree two in $D$, and let $x_3$ be a vertex of degree three in $D$. We have $\mathbb{D}_3=\{\Dcal(D,x_2),\Dcal(D,x_3)\}$ and $\mathbb{K}_3=\emptyset$, and \cref{thmA}.\textit{i} gives
\[
 \cobs(\Cle r)=\Pgt r\cup\{\Dcal(D,x_2),\Dcal(D,x_3),\Mcal\}.
\]
For the strict threshold $a_3=\frac53$, \cref{thmA}.\textit{ii} gives
\[
 \cobs(\Clt{\nicefrac53})=\Pge{\nicefrac53}\cup\{\Dcal(D,x_2),\Dcal(D,x_3)\}\cup\mathbb{C}_3\cup\{\Mcal\},
\]
where $\mathbb{C}_3$ consists of three chain classes of the diamond, with terminals of degrees $(2,2)$, $(2,3)$, and $(3,3)$ in $D$; see \cref{fig_diamondclasses}. \cref{rem:packable} explains why the chain classes occur only for the strict threshold.

Let $\frac53\leq r<\frac74$. So, $j=4$. This is the first interval in which $\Dcal(K_4)$ is a class obstruction. There are two $2$-trees with five vertices, namely the $3$-diamond $\mathscr M_3$ and the fan $\mathscr F_4$. The automorphism group of $\mathscr M_3$ has two orbits on $V(\mathscr M_3)$, and the automorphism group of $\mathscr F_4$ has three orbits on $V(\mathscr F_4)$. So, $|\mathbb{D}_4|=5$ and $|\cobs(\Cle r)|=|\Pgt r|+7$.

\paragraph[The non-strict threshold 3/2]{The non-strict threshold $\frac32$.}
We determine the number of members of $\cobs(\Cle{\nicefrac32})$. By the formula above, we need the number of graphs in $\Fgt{\nicefrac32}$. By \cref{thm:bounds}, each graph in $\Fgt{\nicefrac32}$ has at most $16$
vertices, and by \cref{lem:thresholdbasics} it has
$\left\lfloor \frac32 n\right\rfloor+1$ edges, where $n$ is the number of its vertices. The next lemma shows that only five values of $n$ are possible.

\begin{lemma}\label{lem:threehalves}
Every graph in $\Fgt{\nicefrac32}$ has $5$, $7$, $9$, $11$, or $13$ vertices.
\end{lemma}

\begin{proof}
Let $F\in\Fgt{\nicefrac32}$, let $n=n(F)$, and let $m=m(F)$. We have $n\geq 5$, because a graph with at most four vertices has density at most $d(K_4)=\frac32$. By \cref{thm:bounds}, $n\leq 16$, and by \cref{lem:thresholdbasics}, $m=\lfloor\frac32n\rfloor+1$. We show that $n$ is not even and that $n\neq 15$.

\emph{$n$ is not even.} Suppose that $n$ is even. Then $n\geq 6$ and $m=\frac32n+1$. We first prove three facts.
\begin{enumerate}[label=(\alph*)]
\item \emph{Every vertex of $F$ has degree at least three.} The deletion of a vertex $v$ gives a proper minor of $F$ with $n-1$ vertices and $m-d_F(v)$ edges. The density of this minor is at most $\frac32$. So, $m-d_F(v)\leq\frac32(n-1)$, that is, $d_F(v)\geq\frac52$.
\item \emph{The endpoints of every edge of $F$ have at least two common neighbors.} If the endpoints of an edge have $c$ common neighbors, then the contraction of this edge gives a proper minor of $F$ with $n-1$ vertices and $m-1-c$ edges. So, $m-1-c\leq\frac32(n-1)$, that is, $c\geq\frac32$.
\item \emph{$F$ contains a set $Q$ of four pairwise adjacent vertices.} The sum of the degrees of $F$ is $2m=3n+2$. As $4n>3n+2$, some vertex $v$ has degree at most three, and by~(a) its degree is exactly three. By~(b), each edge between $v$ and one of its three neighbors has at least two common neighbors of its endpoints, and these are the other two neighbors of $v$. So, the three neighbors of $v$ are pairwise adjacent, and we choose $Q=N_F(v)\cup\{v\}$.
\end{enumerate}
A vertex outside $Q$ has at most one neighbor in $Q$: otherwise, this vertex and $Q$ induce a subgraph of $F$ with five vertices and at least eight edges, and this proper minor of $F$ has density at least $\frac85>\frac32$, a contradiction. As $F$ is connected and $n\geq 6$, there is an edge $ax$ of $F$ with $a\in Q$ and $x\notin Q$. By~(b), $a$ and $x$ have at least two common neighbors. These common neighbors are not in $Q$, because $a$ is the only neighbor of $x$ in $Q$. So, $a$ has at least three neighbors outside $Q$, namely $x$ and the two common neighbors, and it has three neighbors in $Q$. Hence, $d_F(a)\geq 6$. By~(a), the sum of the degrees of $F$ is at least $3(n-1)+6=3n+3$. This contradicts $2m=3n+2$.

\emph{$n\neq15$.} Suppose that $n=15$. Then $m=23$, and $d(F)=\frac{23}{15}<\frac53=a_3$. By \cref{prop:identities}.\textit{i} with $j=3$, there are integers
$u,q,z\geq 0$ with
\[
 15=1+3u+q,\qquad 23=5u+2q+z,\qquad\text{and}\qquad q+3z\leq 4.
\]
The first equation gives $q=14-3u$. The second equation then gives $23=28-u+z$, that is, $u=z+5$. So, $q=14-3(z+5)=-1-3z<0$, a contradiction.
\end{proof}

For each of the five remaining values of $n$, we have generated with a computer all connected graphs with $n$ vertices and $\lfloor\frac32n\rfloor+1$ edges, up to isomorphism, and we have selected those graphs for which every non-empty proper minor has density at most $\frac32$. The result is that $\Fgt{\nicefrac32}$ has $227$ members. \cref{tab:threehalves} divides them according to their blocks. Therefore,
\[
 |\cobs(\Cle{\nicefrac32})|=|\Pgt{\nicefrac32}|+3=227+3=230.
\]

\begin{table}[!htb]
\centering\small
\begin{tabular}{@{}clrr@{}}
\toprule
$n(F)$ & Blocks of $F$ & Number of graphs & Sum for $n(F)$\\
\midrule
$5$ & one block with five vertices and eight edges & $2$ & $2$\\
\midrule
$7$ & one $2$-tree with seven vertices & $12$ & \\
    & $K_4$ and one diamond & $2$ & $14$\\
\midrule
$9$ & two $2$-trees, with six and four vertices & $32$ & \\
    & two $2$-trees with five vertices each & $15$ & $47$\\
\midrule
$11$ & three $2$-trees, with five, four, and four vertices & $87$ & $87$\\
\midrule
$13$ & four diamonds & $77$ & $77$\\
\midrule
     & total & & $227$\\
\bottomrule
\end{tabular}
\caption{The $227$ graphs in $\Fgt{\nicefrac32}$, divided according to their blocks. The four graphs that contain $K_4$ as a minor are shown in \cref{fig:non-partial-2-trees}.}
\label{tab:threehalves}
\end{table}

\begin{figure}[htbp]
\centering
\begin{tikzpicture}
\begin{scope}
 \coordinate (v0) at (-1.25,0); \coordinate (v2) at (-0.5,0); \coordinate (v3) at (0,0.9); \coordinate (v4) at (0,-0.9); \coordinate (v1) at (0.8,0);
 \draw[ge] (v0)--(v2) (v0)--(v3) (v1)--(v3) (v2)--(v3) (v0)--(v4) (v1)--(v4) (v2)--(v4) (v3)--(v4);
 \foreach \v in {v0,v1,v2,v3,v4} \node[gv] at (\v) {};
 \node[fpanel] at (-0.2,-1.55) {(a)};
\end{scope}
\begin{scope}[xshift=3.3cm]
 \coordinate (v0) at (-0.9,0.9); \coordinate (v2) at (0.9,0.9); \coordinate (v1) at (0.9,-0.9); \coordinate (v3) at (-0.9,-0.9); \coordinate (v4) at (0,0);
 \draw[ge] (v0)--(v2) (v1)--(v2) (v0)--(v3) (v1)--(v3) (v0)--(v4) (v1)--(v4) (v2)--(v4) (v3)--(v4);
 \foreach \v in {v0,v1,v2,v3,v4} \node[gv] at (\v) {};
 \node[fpanel] at (0,-1.55) {(b)};
\end{scope}
\begin{scope}[xshift=7.1cm]
 \coordinate (v6) at (0,0); \coordinate (v0) at (-1.3,0.8); \coordinate (v3) at (-1.3,-0.8); \coordinate (v4) at (-0.85,0);
 \coordinate (v5) at (1.3,0); \coordinate (v1) at (0.65,0.8); \coordinate (v2) at (0.65,-0.8);
 \draw[ge] (v0)--(v3) (v0)--(v4) (v3)--(v4) (v1)--(v5) (v2)--(v5) (v0)--(v6) (v1)--(v6) (v2)--(v6) (v3)--(v6) (v4)--(v6) (v5)--(v6);
 \foreach \v in {v0,v1,v2,v3,v4,v5} \node[gv] at (\v) {}; \node[gv ann] at (v6) {};
 \node[fpanel] at (0,-1.55) {(c)};
\end{scope}
\begin{scope}[xshift=11.4cm]
 \coordinate (v6) at (0,0); \coordinate (v0) at (-1.3,0.8); \coordinate (v2) at (-1.3,-0.8); \coordinate (v4) at (-0.85,0);
 \coordinate (v1) at (0.65,0.8); \coordinate (v3) at (0.65,-0.8); \coordinate (v5) at (1.3,0);
 \draw[ge] (v0)--(v2) (v1)--(v3) (v0)--(v4) (v2)--(v4) (v1)--(v5) (v3)--(v5) (v0)--(v6) (v1)--(v6) (v2)--(v6) (v3)--(v6) (v4)--(v6);
 \foreach \v in {v0,v1,v2,v3,v4,v5} \node[gv] at (\v) {}; \node[gv ann] at (v6) {};
 \node[fpanel] at (0,-1.55) {(d)};
\end{scope}
\end{tikzpicture}
\caption{The four graphs in $\Fgt{\nicefrac32}$ that contain $K_4$ as a minor. The graphs in (a) and (b) are the two graphs with five vertices and eight edges. Each of the graphs in (c) and (d) consists of $K_4$ and a diamond with one common vertex (magenta), which has degree three (c) or degree two (d) in the diamond.}
\label{fig:non-partial-2-trees}
\end{figure}
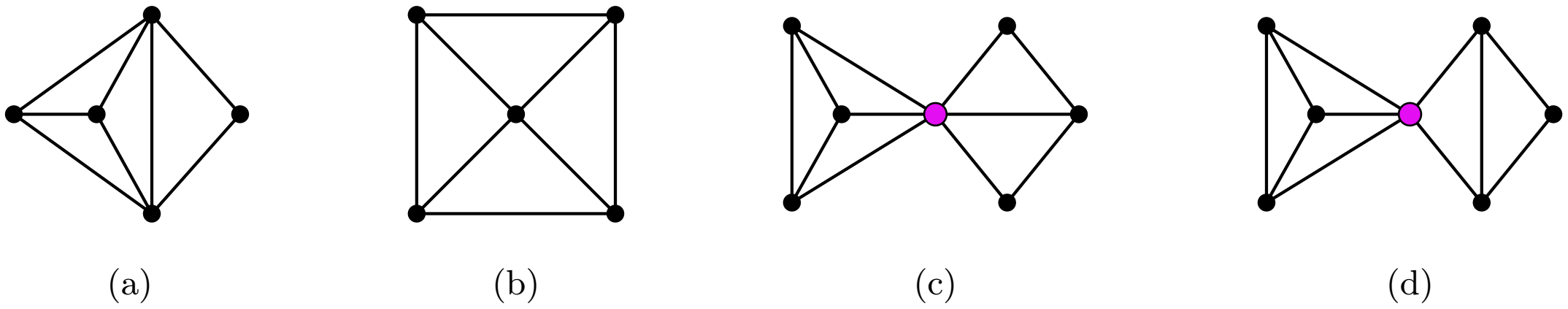

Exactly four of the $227$ graphs contain $K_4$ as a minor; see \cref{fig:non-partial-2-trees}. The enumeration shows that in each of the other $223$ graphs every block is a $2$-tree. The numbers of vertices of these blocks satisfy an equation: if the blocks of $F$ are $2$-trees with $b_1,\ldots,b_t$ vertices, then
\[
n(F)=1+\sum_{i=1}^t(b_i-1)\qquad\text{and}\qquad
m(F)=\sum_{i=1}^t(2b_i-3),
\]
and $m(F)=\frac{3n(F)+1}{2}$ gives $\sum_{i=1}^t(b_i-3)=4$. No block is a triangle: the contraction of a triangle block to one vertex removes two vertices and three edges, so the resulting proper minor would have $n(F)-2$ vertices and $\frac{3(n(F)-2)+1}{2}$ edges, and its density would be greater than $\frac32$. So, $b_i\geq 4$ for every $i$, and $(b_1-3,\ldots,b_t-3)$ is a partition of the integer $4$. The five partitions $4$, $3+1$, $2+2$, $2+1+1$, and $1+1+1+1$ correspond to the five rows of \cref{tab:threehalves} in which all blocks are $2$-trees. \cref{cor:partitions} in Appendix~\ref{sec:blocks} proves this correspondence without a computer, and it proves the same statement for every threshold $a_j$: the $K_4$-minor-free graphs in $\Fgt{a_j}$ correspond to the partitions of the integer $2j$. In addition, \cref{thm:block-criterion} explains why the blocks are sufficient to describe the graphs in \cref{tab:threehalves}: every connected graph whose blocks are described by a row of the table belongs to $\Fgt{\nicefrac32}$. For example, the row for $n(F)=13$ contains all connected graphs with exactly four blocks, all of which are diamonds.

\subsection{All strict and non-strict thresholds below two}
\label{sec:all-thresholds}

\cref{thmA} determines $\cobs(\Cle r)$ for rational numbers $r<2$ and $\cobs(\Clt r)$ for the accumulation points $r=a_j$. This subsection extends \cref{thmA} to all real numbers $r<2$. The reason why this is possible is that a limiting density is always an element of $\Lbbb$: the inequality $\delta(\Gcal)\leq r$ does not change if we replace $r$ by the largest element of $\Lbbb$ that is at most $r$.

\begin{theorem}\label{thmB}\label{thm:allthresholds}
Let $r<2$ be a real number.
\begin{enumerate}[label=\textit{\roman*.}]
\item If $r<0$, then $\Cle{r}=\Clt{r}$ consists of the finite minor-closed classes, and its only class obstruction is $\Gcal^{K_1}$.
\item If $r\geq 0$ and $r'=\max(\Lbbb\cap[0,r])$, then
$\Cle{r}=\Cle{r'}$, and $\cobs(\Cle{r})$ is given by
\cref{thmA}.\textit{i} for the threshold $r'$.
\item If $r=a_j$ for some $j\in\Nbbb_{\geq 1}$, then $\cobs(\Clt{r})$ is given
by \cref{thmA}.\textit{ii}. If $r=0$, then
$\cobs(\Clt{0})=\{\Gcal^{K_1}\}$ \cite[Observation~2.1 and Section~3]{KominatosMT26Obstructions}.
If $r>0$ and $r\notin\{a_j\mid j\geq1\}$, then let
$r''=\max(\Lbbb\cap[0,r))$. In this case, $\Clt{r}=\Cle{r''}$, and $\cobs(\Clt{r})$ is given by \cref{thmA}.\textit{i} for the threshold $r''$.
\end{enumerate}
In particular, $\cobs(\Cle{r})$ and $\cobs(\Clt{r})$ are finite for every real $r<2$, and they can be computed from $r$ if $r$ is rational. In all cases, a minor-closed class
violates the property if and only if it contains one of its class
obstructions.
\end{theorem}

\noindent For example, let $r=\frac{13}{10}$. The largest element of $\Lbbb$ that is at most $\frac{13}{10}$ is $\frac97$, and $\frac{13}{10}\notin\Lbbb$. So, $\Cle{\nicefrac{13}{10}}=\Clt{\nicefrac{13}{10}}=\Cle{\nicefrac97}$, and this property has $11$ class obstructions (\cref{tab:small-thresholds}). For $r=\frac97\in\Lbbb$, we have $\Clt{\nicefrac97}=\Cle{\nicefrac54}$, and this property has $9$ class obstructions.

\begin{proof}[Proof of \cref{thmB}]
\textit{i.} An infinite minor-closed class contains graphs with arbitrarily many vertices, so it contains all edgeless graphs. Hence, an infinite minor-closed class has limiting density at least zero, and it contains the class $\Gcal^{K_1}$ of the edgeless graphs. A finite class has limiting density $-\infty$. So, if $r<0$, then a minor-closed class belongs to $\Cle r=\Clt r$ if and only if it is finite, and this holds if and only if it does not contain $\Gcal^{K_1}$. The class $\Gcal^{K_1}$ is inclusion-minimal, because each of its proper minor-closed subclasses is finite.

\textit{ii.} The set $\Lbbb$ is closed (\ref{fact_closed}) and contains $0$. So, $\Lbbb\cap[0,r]$ is non-empty, closed, and bounded, and it has a maximum element $r'$. The limiting density of an infinite minor-closed class $\Gcal$ with $\delta(\Gcal)<2$ belongs to $\Lbbb$. So, $\delta(\Gcal)\leq r$ if and only if $\delta(\Gcal)\leq r'$. By \ref{fact_values}, $r'$ is rational, and \cref{thmA}.\textit{i} applies to $r'$.

\textit{iii.} For $r=a_j$ and for $r=0$ there is nothing to prove. Let $r>0$ and $r\notin\{a_j\mid j\geq 1\}$. By \ref{fact_acc}, $r$ is not an accumulation point of $\Lbbb$. The set $\Lbbb\cap[0,r)$ contains $0$, and its supremum $s$ belongs to $\Lbbb$, because $\Lbbb$ is closed. If $s=r$, then $r$ would be an accumulation point of $\Lbbb$, a contradiction. So, $s<r$, and $s$ is the maximum $r''$ of $\Lbbb\cap[0,r)$. As in~\textit{ii}, $\delta(\Gcal)<r$ if and only if $\delta(\Gcal)\leq r''$, and \cref{thmA}.\textit{i} applies to the rational number $r''$.

\emph{Finiteness and computability.} The class obstruction sets are finite by \cref{thmA}. Let $r\geq0$ be rational. By \ref{fact_values}, the elements of $\Lbbb\cap[0,2)$ are given by explicit formulas, and only finitely many of them are at most $r$ and at least the largest accumulation point that is at most $r$: if $a_{k-1}\leq r<a_k$ with $k\geq 2$, then $a_k-\frac{2k-t-1}{kn}\leq r$ gives an upper bound on $n$ in \eqref{eq_MP}, and if $r<1$, then $\frac{t-1}{t}\leq r$ gives an upper bound on $t$. So, $r'$ and $r''$ can be computed, and the class obstruction sets for the thresholds $r'$, $r''$, and $a_j$ can be computed by \cref{thmA}. The last sentence of the theorem holds for every class property, by \cref{sec:cobs-intro}.
\end{proof}

\subsection{Attainment and the extremal function}
\label{sec:attainment}

This subsection contains two consequences of \cref{thmA}. The first consequence says that every limiting density below two is attained by a class that is generated by packings, daisies, or chains. The second consequence determines $\ex(\Gcal,n)$ up to an additive constant.

\begin{corollary}\label{corC}\label{cor:attain}
Every infinite minor-closed class $\Gcal$ with
$\delta(\Gcal)<2$ contains a minor-closed class
$\Lcal$ with $\delta(\Lcal)=\delta(\Gcal)$ such that $\Lcal$ is
\begin{itemize}
\item the packing class $\Gcal^F$ of a connected strictly
minor-balanced graph $F$, or
\item a daisy class $\Dcal(T,x)$ or a chain class $\Ccal(T;x,y)$ of a
$2$-tree $T$.
\end{itemize}
If $\delta(\Gcal)$ is not an accumulation point of
$\Lbbb$, then $\Lcal$ can be chosen to be a packing class.
\end{corollary}

\noindent If $T=K_2$, then the daisy class is the class $\Gcal^2$ of the minors of stars, and the chain class is the class $\Gcal^3$ of the minors of paths.

\begin{proof}[Proof of \cref{corC}]
Let $r=\delta(\Gcal)$. We consider three cases.

\emph{Case 1: $r=0$.} As $\Gcal$ is infinite, it contains the class $\Gcal^{K_1}$ of the edgeless graphs, which has limiting density zero. The graph $K_1$ is connected and strictly minor-balanced.

\emph{Case 2: $r=a_j$ for some $j\geq 1$.} The class $\Gcal$ does not belong to $\Clt{a_j}$, so it contains a class $\Lcal\in\cobs(\Clt{a_j})$. We have $\delta(\Lcal)\geq a_j$, because $\Lcal\notin\Clt{a_j}$, and $\delta(\Lcal)\leq\delta(\Gcal)=a_j$, because $\Lcal\subseteq\Gcal$. So, $\delta(\Lcal)=a_j$. By \cref{thmA}.\textit{ii}, $\Lcal$ belongs to $\Pge{a_j}\cup\mathbb{D}_j\cup\mathbb{C}_j\cup\mathbb{K}_j\cup\mathbb{M}_j$. The classes $\Dcal(K_4)$ and $\Mcal$ have limiting density two, so $\Lcal\in\Pge{a_j}\cup\mathbb{D}_j\cup\mathbb{C}_j$. The graphs in $\Fge{a_j}$ are connected and strictly minor-balanced (\cref{lem:thresholdbasics}).

\emph{Case 3: $r>0$ and $r\notin\{a_j\mid j\geq 1\}$.} By \ref{fact_acc}, $r$ is not an accumulation point of $\Lbbb$. Let $r''=\max(\Lbbb\cap[0,r))$, as in \cref{thmB}.\textit{iii}. The class $\Gcal$ does not belong to $\Cle{r''}$, so it contains a class $\Lcal\in\cobs(\Cle{r''})$. We have $r''<\delta(\Lcal)\leq r$, and $\Lbbb$ has no element strictly between $r''$ and $r$. So, $\delta(\Lcal)=r$. Let $j$ be the integer with $a_{j-1}\leq r''<a_j$. By \cref{thmA}.\textit{i}, $\Lcal$ belongs to $\Pgt{r''}\cup\mathbb{D}_j\cup\mathbb{K}_j\cup\mathbb{M}_j$. The classes in $\mathbb{D}_j$ have limiting density $a_j\neq r$, and the classes in $\mathbb{K}_j\cup\mathbb{M}_j$ have limiting density two. So, $\Lcal\in\Pgt{r''}$.

In the first and in the third case, $\Lcal$ is a packing class. This proves the last statement, because the accumulation points of $\Lbbb$ below two are the numbers $a_j$.
\end{proof}

\begin{corollary}\label{cor:ex}
Every infinite minor-closed class $\Gcal$ with $\delta(\Gcal)<2$
satisfies $\ex(\Gcal,n)=\delta(\Gcal)\cdot n+\Ocal(1)$.
\end{corollary}

\begin{proof}
Let $r=\delta(\Gcal)$. If $r<1$, the statement is
\ref{fact_small}. Suppose that $1\leq r<2$, and let $j\geq 2$ be the integer with
$a_{j-1}\leq r<a_j$. By \ref{fact_values}, $r$ is rational.

\emph{Upper bound.} The class $\Gcal$ belongs to $\Cle{r}$, so it contains no class in $\cobs(\Cle{r})=\Pgt r\cup\mathbb{D}_j\cup\mathbb{K}_j\cup\{\Mcal\}$ (\cref{thmA}.\textit{i}).
By \cref{lem:generators}.\textit{i} and by \cref{lem:generators}.\textit{iii} with $\Hcal=\Fgt r$, there are integers $k\geq2$ and $p\geq1$ such that $\Gcal$ satisfies the hypothesis of \cref{thm:nonstrict}. So, there is a constant $c$ with $m(G)\leq r\cdot n(G)+c$ for every $G\in\Gcal$, that is,
$\ex(\Gcal,n)\leq r n+c$ for every $n\geq 1$.

\emph{Lower bound.} Let $\Lcal\subseteq\Gcal$ be a class with $\delta(\Lcal)=r$ as
in \cref{cor:attain}. For every $n\geq 1$, we give a graph in $\Lcal$ with $n$ vertices and at least $rn-c'$ edges, where $c'$ does not depend on $n$.
\begin{itemize}
\item Suppose that $\Lcal=\Gcal^F$. By \ref{dens_pack}, $r=d(F)$. We take
$\left\lfloor \frac{n}{n(F)}\right\rfloor$ disjoint copies of $F$, and we add isolated
vertices until the graph has $n$ vertices. This graph belongs to $\Gcal^F$, and its number of edges is
\[
 \left\lfloor \frac{n}{n(F)}\right\rfloor m(F)\geq\left(\frac{n}{n(F)}-1\right)m(F)=rn-m(F).
\]
\item Suppose that $\Lcal$ is a daisy class $\Dcal(T,x)$ or a chain class $\Ccal(T;x,y)$, where $T$ is a
$2$-tree with $i+1$ vertices. By \ref{dens_2tree}, $r=\delta(\Lcal)=a_i$. As $a_{j-1}\leq r<a_j$, we have $i=j-1$. So, $r=a_{j-1}$, and $T$ has $j$ vertices and $2j-3$ edges. %
Let $k=\left\lfloor\frac{n-1}{j-1}\right\rfloor$. If $k\geq 1$, we take the daisy $\mathscr{D}_k(T,x)$ or the chain $\mathscr{C}_k(T;x,y)$, which has $(j-1)k+1\leq n$ vertices, and we add isolated vertices until the graph has $n$ vertices. If $k=0$, we take $n$ isolated vertices. In both cases, the graph belongs to $\Lcal$, and its number of edges is
\[
 (2j-3)k\geq(2j-3)\left(\frac{n-1}{j-1}-1\right)=a_{j-1}(n-1)-(2j-3)\geq rn-(2j-1),
\]
because $\frac{2j-3}{j-1}=a_{j-1}=r\leq 2$.
\end{itemize}
These bounds hold for all $n\geq 1$. So, $\ex(\Gcal,n)\geq\ex(\Lcal,n)\geq rn-c'$, where $c'=m(F)$ in the first case and $c'=2j-1$ in the second case. %
\end{proof}

\section{Algorithms}
\label{sec:algo}

This section contains algorithms for the limiting densities of minor-closed classes that are given by excluded minors. The input is a finite set $\Zcal$ of graphs, given by adjacency lists. We call the graphs in $\Zcal$ the \emph{input graphs}, and we write
\[
 \Gcal=\excl(\Zcal)\qquad\text{and}\qquad n=\sum_{Z\in\Zcal}n(Z).
\]
We solve three problems.
\begin{enumerate}[label=\arabic*.]
\item \emph{Thresholds.} Given a threshold $r<2$, decide whether $\delta(\Gcal)\leq r$, and decide whether $\delta(\Gcal)<r$.
\item \emph{Values below a fixed accumulation point.} For a fixed integer $j\geq2$, compute $\delta(\Gcal)$, or report that $\delta(\Gcal)\geq a_j$.
\item \emph{Values below two.} Compute $\delta(\Gcal)$, or report that $\delta(\Gcal)\geq2$.
\end{enumerate}
\cref{tab:algorithms} contains the running times. We write $\poly(x)$ for a polynomial function of $x$; different occurrences of $\poly$ can denote different polynomials.

\begin{table}[!htb]
\centering\small
\begin{tabular}{@{}p{8.2cm}p{2.9cm}p{3.5cm}@{}}
\toprule
Problem & Running time & Result\\
\midrule
Decide whether $\delta(\Gcal)\leq r$, where $r\geq 1$ is rational & $2^{\poly(v(r))}\cdot n$ & \cref{thm:decide:nonstrict}\\
Decide whether $\delta(\Gcal)<a_j$, where $j\geq2$ & $2^{\poly(j)}\cdot n$ & \cref{thm:decide:strict}\\
Decide whether $\delta(\Gcal)\leq r$ and whether $\delta(\Gcal)<r$, for a fixed real $r$ & $\Ocal_r(n)$ & \cref{thm:decide}\\
Compute $\delta(\Gcal)$, or report $\delta(\Gcal)\geq a_j$, where $j\geq2$ & $2^{\poly(2^{\Ocal(j)}n)}$ & \cref{thm:compute}\\
Compute $\delta(\Gcal)$, or report $\delta(\Gcal)\geq2$ & $2^{\,2^{\Ocal(n\log n)}}$ & \cref{twoalg:thm:compute}\\
\bottomrule
\end{tabular}
\caption{The algorithms of \cref{sec:algo}, for thresholds $r<2$. The number $v(r)$ is defined before \cref{thm:bounds}. If $j$ is fixed, then the running time $2^{\poly(2^{\Ocal(j)}n)}$ is $2^{\poly(n)}$.}
\label{tab:algorithms}
\end{table}

\paragraph{From class obstructions to tests.}
As in \cite[Section~5]{KominatosMT26Obstructions}, all algorithms use the following fact, which holds for every minor-closed class $\Lcal$:
\begin{equation}\label{eq:smyth}
\begin{aligned}
 \Lcal\subseteq\Gcal
 &\quad\Longleftrightarrow\quad
 \text{no graph $Z\in\Zcal$ belongs to $\Lcal$}\\
 &\quad\Longleftrightarrow\quad
 \text{every graph $Z\in\Zcal$ contains a graph of $\obs(\Lcal)$ as a minor}.
\end{aligned}
\end{equation}
We prove \eqref{eq:smyth}. If a graph $Z\in\Zcal$ belongs to $\Lcal$, then $\Lcal\not\subseteq\Gcal$, because $Z\notin\excl(\Zcal)$. Conversely, if $\Lcal\not\subseteq\Gcal$, then some graph in $\Lcal$ contains a graph $Z\in\Zcal$ as a minor, and $Z\in\Lcal$ because $\Lcal$ is minor-closed. The second equivalence holds because $\Lcal=\excl(\obs(\Lcal))$.

Let $\Cbbb$ be one of the class properties $\Cle r$ and $\Clt r$ with $r<2$, or the class property $\Clt2$. The class $\Gcal$ belongs to $\Cbbb$ if and only if $\Gcal$ contains no class of $\cobs(\Cbbb)$. By \eqref{eq:smyth}, this gives the test that all algorithms of this section use:
\begin{equation}\label{eq:decision}
 \Gcal\in\Cbbb
 \quad\Longleftrightarrow\quad
 \text{every class $\Lcal\in\cobs(\Cbbb)$ contains at least one graph $Z\in\Zcal$.}
\end{equation}
So, to decide whether $\Gcal\in\Cbbb$, we compute the finite set $\cobs(\Cbbb)$ with \cref{thmA}, and we test for every class $\Lcal\in\cobs(\Cbbb)$ and every input graph $Z\in\Zcal$ whether $Z\in\Lcal$.

The input graphs that belong to the class obstructions are also useful if the answer is positive. Suppose, for example, that an input graph $Z$ with $h$ vertices belongs to the class $\Mcal$ of the minors of the $k$-diamonds. Then $Z$ is a minor of the $h$-diamond $\mathscr M_h$ (\cref{lem:membership}), so $\Gcal$ excludes $\mathscr M_h$. In this way, the input graphs give explicit integers $k$ and $p$ for which $\Gcal$ satisfies the hypotheses of \cref{thm:acc}. Then \cref{thm:acc} gives a density gap, and only finitely many values of $\delta(\Gcal)$ remain possible.

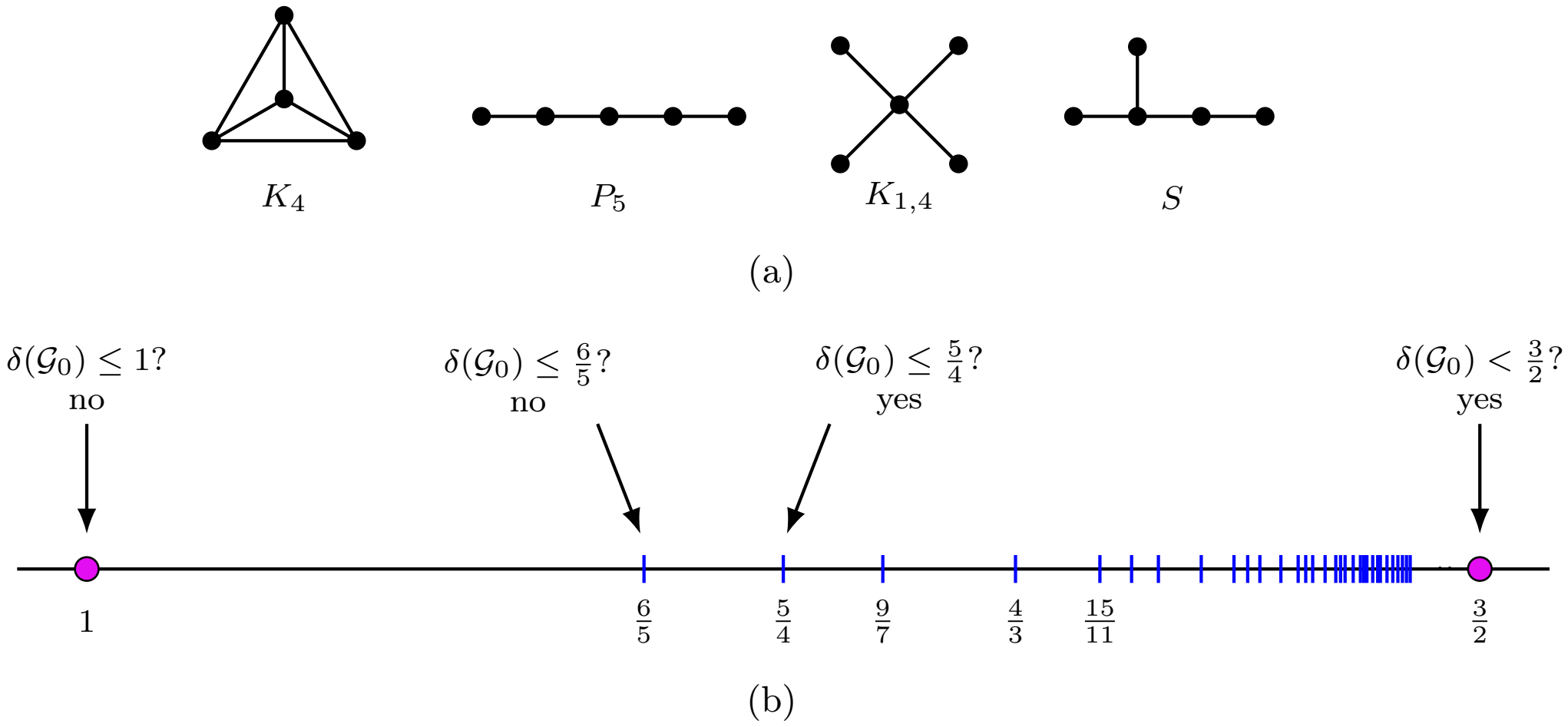
\begin{figure}[!htb]
\centering
\begin{tikzpicture}
\begin{scope}
 \begin{scope}[xshift=0cm,yshift=0.15cm] \draw[ge] (90:0.72) -- (210:0.72) -- (330:0.72) -- cycle (0,0) -- (90:0.72) (0,0) -- (210:0.72) (0,0) -- (330:0.72); \foreach \p in {(0,0),(90:0.72),(210:0.72),(330:0.72)} \node[gv] at \p {}; \node[flabel] at (0,-0.85) {$K_4$}; \end{scope}
 \begin{scope}[xshift=1.7cm] \draw[ge] (0,0) -- (2.2,0); \foreach \x in {0,0.55,1.1,1.65,2.2} \node[gv] at (\x,0) {}; \node[flabel] at (1.1,-0.7) {$P_5$}; \end{scope}
 \begin{scope}[xshift=5.3cm,yshift=0.1cm] \foreach \t in {45,135,225,315} { \draw[ge] (0,0) -- (\t:0.72); \node[gv] at (\t:0.72) {}; } \node[gv] at (0,0) {}; \node[flabel] at (0,-0.8) {$K_{1,4}$}; \end{scope}
 \begin{scope}[xshift=6.8cm,yshift=0cm] \draw[ge] (0,0) -- (1.65,0) (0.55,0) -- (0.55,0.6); \foreach \p in {(0,0),(0.55,0),(1.1,0),(1.65,0),(0.55,0.6)} \node[gv] at \p {}; \node[flabel] at (0.85,-0.7) {$S$}; \end{scope}
 \node[fpanel] at (4.2,-1.35) {(a)};
\end{scope}
\begin{scope}[xshift=-1.7cm,yshift=-3.9cm]
 \draw[ge] (-0.6,0) -- (12.6,0);
 \foreach \x in {4.8,6,6.857,8,8.727,9,9.231,9.6,9.882,10,10.105,10.286,10.435,10.5,10.56,10.667,10.759,10.8,10.839,10.909,10.971,11,11.027,11.077,11.12,11.143,11.2,11.25,11.294,11.333,11.368,11.4} \draw[figBlue,line width=0.8pt] (\x,-0.12) -- (\x,0.12);
 \node[gv ann] at (0,0) {}; \node[gv ann] at (12,0) {}; \node[flabel] at (11.7,0) {$\cdot\cdot$};
 \node[flabel] at (0,-0.45) {$1$}; \node[flabel] at (4.8,-0.45) {$\frac65$}; \node[flabel] at (6,-0.45) {$\frac54$}; \node[flabel] at (6.857,-0.45) {$\frac97$}; \node[flabel] at (8,-0.45) {$\frac43$}; \node[flabel] at (8.727,-0.45) {$\frac{15}{11}$}; \node[flabel] at (12,-0.45) {$\frac32$};
 \draw[garrow] (0,1.25) -- (0,0.3); \node[flabel,align=center] at (0,1.65) {$\delta(\Gcal_0)\leq1$?\\no};
 \draw[garrow] (4.4,1.25) -- (4.77,0.3); \node[flabel,align=center] at (3.8,1.65) {$\delta(\Gcal_0)\leq\frac65$?\\no};
 \draw[garrow] (6.4,1.25) -- (6.03,0.3); \node[flabel,align=center] at (7.0,1.65) {$\delta(\Gcal_0)\leq\frac54$?\\yes};
 \draw[garrow] (12,1.25) -- (12,0.3); \node[flabel,align=center] at (12,1.65) {$\delta(\Gcal_0)<\frac32$?\\yes};
 \node[fpanel] at (5.9,-1.15) {(b)};
\end{scope}
\end{tikzpicture}
\caption{The running example. (a) The four graphs of $\Zcal_0$. (b) The tests for $\Gcal_0=\excl(\Zcal_0)$ on the interval from $1$ to $\frac32$. The accumulation points $1$ and $\frac32$ are magenta, and the other elements of $\Lbbb$ are blue ticks. The tests give $\frac65<\delta(\Gcal_0)\leq\frac54$, so $\delta(\Gcal_0)=\frac54$.}
\label{fig_runex}
\end{figure}

\paragraph{A running example.}
Let $\Zcal_0=\{K_4,P_5,K_{1,4},S\}$, where $S$ is the tree that is obtained from the path $P_4$ by adding a new vertex that is adjacent to one of the two vertices of degree two; see \cref{fig_runex}(a). So, $n=4+5+5+5=19$. Let $\Gcal_0=\excl(\Zcal_0)$. The graphs $P_5$, $K_{1,4}$, and $S$ are the trees with five vertices. Every connected graph with at least five vertices contains a tree with exactly five vertices. So, the connected components of the graphs in $\Gcal_0$ have at most four vertices, and none of them is $K_4$. Conversely, $\Gcal_0$ contains every graph with these two properties. The diamond $D$ has the maximum density among the connected graphs with at most four vertices other than $K_4$. Therefore, $\delta(\Gcal_0)=d(D)=\frac54$.

The algorithms find this value with the following tests; see \cref{fig_runex}(b).
\begin{itemize}
\item \emph{Is $\delta(\Gcal_0)<1$?} No. The packing class $\Gcal^{K_3}$ belongs to $\cobs(\Clt1)$. The connected graphs in $\Gcal^{K_3}$ have at most three vertices, so $\Gcal^{K_3}$ contains no graph of $\Zcal_0$.
\item \emph{Is $\delta(\Gcal_0)<\frac32$?} Yes. By \cref{thmA}.\textit{ii}, $\cobs(\Clt{\nicefrac32})=\Pge{\nicefrac32}\cup\{\Dcal,\Ccal,\Mcal\}$. The members of $\Fge{\nicefrac32}$ are $K_4$ and connected graphs with more than four vertices, so every packing class in $\Pge{\nicefrac32}$ contains $K_4$ or a tree with five vertices. The classes $\Dcal$ and $\Ccal$ contain $P_5$, and $\Mcal$ contains $K_{1,4}$.
\item \emph{Which value in $\Lbbb\cap[1,\frac32)$ is $\delta(\Gcal_0)$?} The first three elements of $\Lbbb\cap[1,\frac32)$ are $1$, $\frac65$, and $\frac54$. For $r\in\{1,\frac65\}$, the packing class $\Gcal^D$ belongs to $\cobs(\Cle r)$, and it contains no graph of $\Zcal_0$. So, $\delta(\Gcal_0)>\frac65$. The set $\Fgt{\nicefrac54}$ consists of $K_4$ and of six connected graphs with at least five vertices (\cref{fig_thresholdsets}). So, every class in $\cobs(\Cle{\nicefrac54})=\Pgt{\nicefrac54}\cup\{\Dcal,\Mcal\}$ contains a graph of $\Zcal_0$, and $\delta(\Gcal_0)\leq\frac54$. As $\frac65$ and $\frac54$ are consecutive elements of $\Lbbb$, we obtain $\delta(\Gcal_0)=\frac54$.
\end{itemize}

\paragraph{The size of the input.}
Every class $\Lcal$ that occurs in this section is a class of \cref{thmA}. Every graph $Y\in\Lcal$ satisfies $m(Y)\leq2n(Y)$: if $\Lcal$ is a packing class $\Gcal^F$, then $m(F)\leq2n(F)$ by \cref{lem:thresholdbasics}, and we use \ref{dens_pack}; if $\Lcal$ is another class, we use the other parts of \cref{lem:densities}. So, an input graph $Z$ with more than $2n(Z)$ edges belongs to none of these classes. While we read the adjacency lists of $Z$, we can stop after $2n(Z)+1$ edges. For this reason, the running times depend on $n$, and not on the numbers of edges of the input graphs. We count an arithmetic operation or a comparison of rational numbers as one step.

\subsection{Testing whether a graph belongs to a class obstruction}
\label{sec:alg-until-two-tests}

By \eqref{eq:decision}, we need algorithms that decide whether a graph $Z$ belongs to a class obstruction $\Lcal$. The definition of $\Lcal$ mentions infinitely many graphs. For example, $Z\in\Dcal(B,x)$ if $Z$ is a minor of \emph{some} daisy $\mathscr D_k(B,x)$. The next lemma says that it is enough to consider one value of $k$, which depends only on the number of vertices of $Z$.

\begin{lemma}\label{lem:membership}
\label{twoalg:lem:tests}
Let $Z$ be a graph with $h\geq1$ vertices, let $F$ and $B$ be connected graphs, and let $x$ and $y$ be two distinct
vertices of $B$. The following hold.
\begin{enumerate}[label=\textit{\roman*.},ref=Lemma~\thelemma.\roman*]
\item\label{memb_pack} $Z\in\Gcal^F$ if and only if every connected component of $Z$ is a
minor of $F$. If $Z\in\Gcal^F$, then $Z\leq h\cdot F$.
\item\label{memb_daisy} $Z\in\Dcal(B,x)$ if and only if
$Z\leq\mathscr D_h(B,x)$.
\item\label{memb_chain} $Z\in\Ccal(B;x,y)$ if and only if
$Z\leq\mathscr C_{2h}(B;x,y)$.
\item\label{memb_book} $Z\in\Mcal$ if and only if $Z$ has a vertex cover
with at most two vertices. If $Z\in\Mcal$, then $Z\leq\mathscr M_h$.
\item\label{memb_fan} $Z\in\Fan$ if and only if $Z\leq\mathscr F_h$.
\end{enumerate}
\end{lemma}

\begin{figure}[!htb]
\centering
\begin{tikzpicture}
\begin{scope}[xshift=3.6cm]
 \foreach \t in {18,162,234} \draw[greg set,rotate=\t] (0.95,0) ellipse (0.95cm and 0.42cm);
 \foreach \t in {90,306} \draw[greg light,rotate=\t] (0.95,0) ellipse (0.95cm and 0.42cm);
 \draw[bset=figOrange] (90:0.6) -- (0,0) -- (306:0.65) (0,0) -- (162:1.15) (0,0) -- (234:0.75);
 \draw[ge] (90:0.6) -- (0,0) -- (306:0.65) (0,0) -- (162:1.15) (0,0) -- (234:0.75);
 \draw[bset=figYellow] (90:1.15) -- (84:1.55); \draw[ge] (90:0.6) -- (90:1.15) -- (84:1.55);
 \draw[bset=figPink] (306:1.2) -- (302:1.6); \draw[ge] (306:0.65) -- (306:1.2) -- (302:1.6);
 \foreach \p in {(90:0.6),(306:0.65),(162:0.6),(162:1.15),(234:0.75),(90:1.15),(84:1.55),(306:1.2),(302:1.6)} \node[gv] at \p {};
 \node[gv ann] at (0,0) {};
 \node[flabel] at (0.75,1.5) {$X_u$}; \node[flabel] at (1.55,-1.0) {$X_v$}; \node[flabel] at (-1.35,1.0) {$X_w$};
 \draw[garrow] (2.1,0) -- (2.8,0);
\end{scope}
\begin{scope}[xshift=8.0cm]
 \foreach \t in {90,306} \draw[greg light,rotate=\t] (0.95,0) ellipse (0.95cm and 0.42cm);
 \draw[bset=figOrange] (90:0.6) -- (0,0) -- (306:0.65); \draw[ge] (90:0.6) -- (0,0) -- (306:0.65);
 \draw[bset=figYellow] (90:1.15) -- (84:1.55); \draw[ge] (90:0.6) -- (90:1.15) -- (84:1.55);
 \draw[bset=figPink] (306:1.2) -- (302:1.6); \draw[ge] (306:0.65) -- (306:1.2) -- (302:1.6);
 \foreach \p in {(90:0.6),(306:0.65),(90:1.15),(84:1.55),(306:1.2),(302:1.6)} \node[gv] at \p {};
 \node[gv ann] at (0,0) {};
\end{scope}
\node[fpanel] at (5.6,-2.0) {(a)};
\begin{scope}[xshift=-1.6cm,yshift=-3.6cm]
 \foreach \i in {2,5,7} \draw[greg light] (1.3*\i-0.65,0) ellipse (0.65cm and 0.42cm);
 \foreach \i in {1,3,4,6} \draw[greg set] (1.3*\i-0.65,0) ellipse (0.65cm and 0.42cm);
 \draw[bset=figYellow] (1.75,0.05) -- (2.6,0) -- (3.25,0.05) -- (3.9,0) -- (4.55,-0.05) -- (5.2,0) -- (5.6,0.05);
 \draw[ge] (1.75,0.05) -- (2.6,0) -- (3.25,0.05) -- (3.9,0) -- (4.55,-0.05) -- (5.2,0) -- (5.6,0.05) -- (6.05,0) -- (6.5,0) -- (7.15,0.05) -- (7.8,0) -- (8.45,0.05);
 \draw[bset=figPink] (6.05,0) -- (6.5,0) -- (7.15,0.05) -- (7.8,0) -- (8.45,0.05);
 \draw[ge] (5.6,0.05) -- (6.05,0) -- (6.5,0) -- (7.15,0.05) -- (7.8,0) -- (8.45,0.05) (1.75,0.05) -- (2.6,0) -- (3.25,0.05) -- (3.9,0) -- (4.55,-0.05) -- (5.2,0) -- (5.6,0.05);
 \foreach \p in {(1.75,0.05),(3.25,0.05),(4.55,-0.05),(5.6,0.05),(6.05,0),(7.15,0.05),(8.45,0.05)} \node[gv] at \p {};
 \foreach \i in {0,...,7} \node[gv ann] at (1.3*\i,0) {};
 \foreach \i in {1,...,7} \node[flabel] at (1.3*\i-0.65,0.68) {$B_{\i}$};
 \draw[line width=3pt,figYellow] (1.4,-0.75) -- (6.4,-0.75); \draw[line width=3pt,figPink] (5.3,-0.98) -- (9.0,-0.98);
 \node[flabel] at (0.65,-0.72) {$I_u=[2,5]$}; \node[flabel] at (4.5,-1.02) {$I_v=[5,7]$};
 \draw[garrow] (9.45,0) -- (10.15,0);
 \begin{scope}[xshift=10.5cm]
  \foreach \i in {1,2,3} \draw[greg light] (1.3*\i-0.65,0) ellipse (0.65cm and 0.42cm);
  \draw[bset=figYellow] (0.45,0.05) -- (1.3,0) -- (1.7,0.05); \draw[bset=figPink] (2.15,0) -- (2.6,0) -- (3.25,0.05);
  \draw[ge] (0.45,0.05) -- (1.3,0) -- (1.7,0.05) -- (2.15,0) -- (2.6,0) -- (3.25,0.05);
  \foreach \p in {(0.45,0.05),(1.7,0.05),(2.15,0),(3.25,0.05)} \node[gv] at \p {};
  \foreach \i in {0,...,3} \node[gv ann] at (1.3*\i,0) {};
  \foreach \i/\l in {1/2,2/5,3/7} \node[flabel] at (1.3*\i-0.65,0.68) {$B_{\l}$};
 \end{scope}
 \node[fpanel] at (7.2,-1.6) {(b)};
\end{scope}
\end{tikzpicture}
\caption{The proof of \cref{lem:membership}. (a) A minor model in a daisy. The branch set $X_w$ (orange) contains the center. The other branch sets $X_u$ (yellow) and $X_v$ (pink) are contained in two petals (light blue). The other petals (gray) are not used, and we delete them. (b) A minor model in a chain. The branch set $X_u$ (yellow) meets the copies $B_2,\dots,B_5$, and $X_v$ (pink) meets $B_5$, $B_6$, and $B_7$. The copies $B_1$, $B_3$, $B_4$, and $B_6$ (gray) are neither the first nor the last copy that a branch set meets. Each of them meets at most one branch set, and we contract it to one vertex.}
\label{fig_membership}
\end{figure}
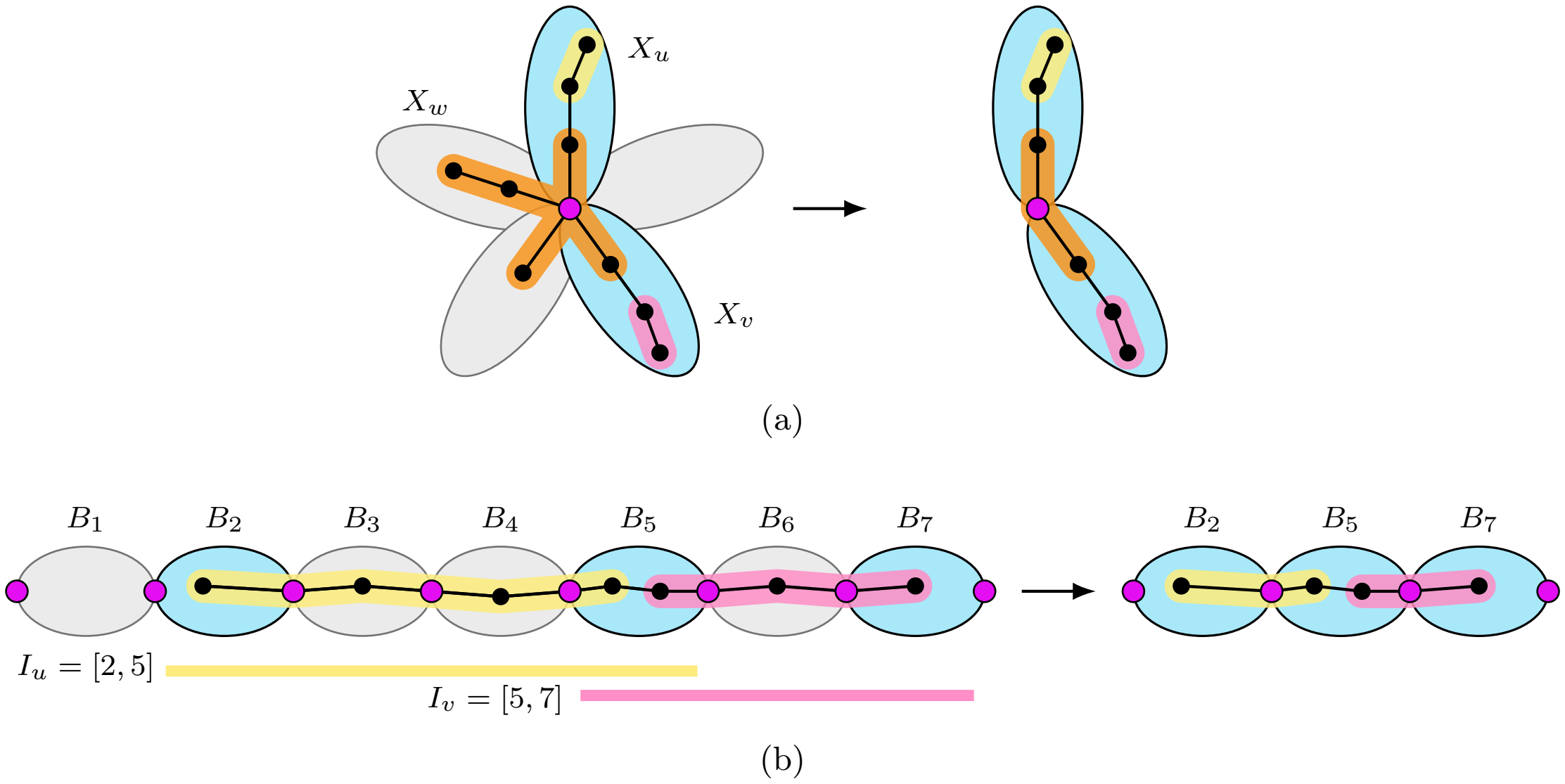

\begin{proof}
\textit{i.} Suppose that $Z\leq k\cdot F$ for some $k$, and fix a minor model of $Z$ in $k\cdot F$. For every connected component $C$ of $Z$, the union of the branch sets of the vertices of $C$ is connected, so it is contained in one copy of $F$. Hence, $C$ is a minor of $F$. Conversely, suppose that every connected component of $Z$ is a minor of $F$. The graph $Z$ has at most $h$ connected components, and we choose a separate copy of $F$ for each of them. So, $Z\leq h\cdot F$ and $Z\in\Gcal^F$.

\textit{ii.} If $Z\leq\mathscr D_h(B,x)$, then $Z\in\Dcal(B,x)$ by definition. Conversely, let $\{X_v\mid v\in V(Z)\}$ be a minor model of $Z$ in a daisy $\mathscr D_k(B,x)$, and let $c$ be the center of this daisy. A branch set that does not contain $c$ is a connected set of vertices of $\mathscr D_k(B,x)-c$, so it is contained in one petal. We call a petal \emph{used} if it contains a branch set that does not contain $c$; see \cref{fig_membership}(a).

If $c$ belongs to no branch set, then there are at most $h$ used petals, and they contain the whole minor model. So, $Z\leq\mathscr D_h(B,x)$.

Suppose now that $c$ belongs to the branch set $X_w$ of a vertex $w\in V(Z)$. There are at most $h-1$ used petals. Let $U$ be the set that contains $c$ and all vertices of the used petals. We claim that we obtain a minor model of $Z$ in the subgraph induced by $U$ if we replace $X_w$ by $X_w\cap U$.
\begin{itemize}
\item The set $X_w\cap U$ is connected: a path of $X_w$ from a vertex of a used petal to $c$ does not leave this petal, because $c$ is the only common vertex of two petals.
\item If $wv\in E(Z)$, then an edge between $X_w$ and $X_v$ has an endpoint in $X_v$. This endpoint is different from $c$, so all its neighbors belong to the same used petal. So, the other endpoint of the edge belongs to $X_w\cap U$.
\end{itemize}
This proves the claim. Therefore, $Z$ is a minor of a daisy with at most $\max\{1,h-1\}\leq h$ petals.

\textit{iii.} If $Z\leq\mathscr C_{2h}(B;x,y)$, then $Z\in\Ccal(B;x,y)$ by definition. Conversely, let $Z\in\Ccal(B;x,y)$, and let $\ell$ be the minimum integer with $Z\leq\mathscr C_\ell(B;x,y)$. We show that $\ell\leq2h$. Suppose, for a contradiction, that $\ell>2h$.

Let $B_1,\dots,B_\ell$ be the copies of $B$ in $\mathscr C_\ell(B;x,y)$ in the order of the chain, and let $c_0,c_1,\dots,c_\ell$ be the terminals, so that $c_{i-1}$ and $c_i$ are the terminals that belong to $B_i$. Let $\{X_v\mid v\in V(Z)\}$ be a minor model of $Z$ in $\mathscr C_\ell(B;x,y)$. For every $v\in V(Z)$, let
\[
 I_v=\{i\in[\ell]\mid X_v\cap V(B_i)\neq\emptyset\}.
\]
Let $i,i'\in I_v$ with $i<i'$. Every path of the chain from a vertex of $B_i$ to a vertex of $B_{i'}$ contains the terminals $c_i,c_{i+1},\dots,c_{i'-1}$. As $X_v$ is connected, these terminals belong to $X_v$. So, $I_v$ contains all integers between $i$ and $i'$. Hence, $I_v$ is an interval, and we write $I_v=[l_v,r_v]$; see \cref{fig_membership}(b).

There are at most $2h$ integers of the form $l_v$ or $r_v$ with $v\in V(Z)$. As $\ell>2h$, there is an integer $i\in[\ell]$ that is not of this form. If a branch set $X_v$ meets $B_i$, then $l_v<i<r_v$, so $X_v$ meets $B_{i-1}$ and $B_{i+1}$, and it contains both terminals $c_{i-1}$ and $c_i$ of $B_i$. As the branch sets are pairwise disjoint, at most one branch set meets $B_i$. We contract $B_i$ to one vertex. The result is the chain $\mathscr C_{\ell-1}(B;x,y)$. If a branch set $X_v$ meets $B_i$, we replace the vertices of $X_v\cap V(B_i)$ by the new vertex. No other branch set contains a vertex of $B_i$, so we obtain a minor model of $Z$ in $\mathscr C_{\ell-1}(B;x,y)$. This contradicts the choice of $\ell$.

\textit{iv.} The two endpoints of the spine form a vertex cover of a $k$-diamond. We show that a minor of a graph with a vertex cover of two vertices has a vertex cover with at most two vertices. Let $A$ be a vertex cover of a graph $H$, let $\{X_v\mid v\in V(Z)\}$ be a minor model of $Z$ in $H$, and let $A'$ be the set of the vertices $v\in V(Z)$ with $X_v\cap A\neq\emptyset$. We have $|A'|\leq|A|$. If $uv\in E(Z)$, then $H$ has an edge between $X_u$ and $X_v$, and one endpoint of this edge belongs to $A$. So, $u\in A'$ or $v\in A'$, and $A'$ is a vertex cover of $Z$.

Conversely, suppose that $Z$ has a vertex cover with at most two vertices. If $h=1$, then $Z\leq\mathscr M_1$. If $h\geq2$, then $Z$ has a vertex cover $A$ with exactly two vertices. The vertices outside $A$ are pairwise non-adjacent. We map $A$ to the endpoints of the spine of $\mathscr M_h$, and we map the other $h-2$ vertices of $Z$ to vertices of $\mathscr M_h$ that are not endpoints of the spine. So, $Z$ is a subgraph of $\mathscr M_h$.

\textit{v.} If $Z\leq\mathscr F_h$, then $Z\in\Fan$ by definition. Conversely, let $Z\in\Fan$. By \cref{lem:fan-deletion}, there is a vertex $w$ of $Z$ such that $Z-w$ is empty or a linear forest. A linear forest with $h-1$ vertices is a spanning subgraph of the path $P_{h-1}$: we place its connected components one after the other. So, $Z$ is a subgraph of $\mathscr F_{h-1}$ if $h\geq2$, where $w$ is the apex, and $Z=K_1$ if $h=1$. In both cases, $Z\leq\mathscr F_h$.
\end{proof}

\paragraph{A finite minor test.}
Let $Z$ and $Q$ be graphs. We can decide whether $Z\leq Q$ in the following way. We enumerate all maps $\mu\colon V(Q)\to V(Z)\cup\{*\}$. The map $\mu$ describes the sets $X_v=\mu^{-1}(v)$ for $v\in V(Z)$, and $\mu^{-1}(*)$ is the set of the vertices of $Q$ that belong to no branch set. For each map we check whether the sets $X_v$ are non-empty and connected, and whether $Q$ has an edge between $X_u$ and $X_v$ for every edge $uv$ of $Z$. There are
\begin{equation}\label{eq:finitetest}
 (n(Z)+1)^{n(Q)}
\end{equation}
maps, and the check for one map takes polynomial time. If the test is successful, it also gives a minor model of $Z$ in $Q$.

\medskip
The finite minor test is too slow for the input graphs, because its running time is exponential in $n(Q)$. We use it only to compute the obstruction sets $\obs(\Lcal)$, whose graphs have bounded size. For the input graphs, we use the obstruction sets and an algorithm of \cite{KominatosMT26Obstructions} whose running time is linear in $n(Z)$. This is the content of the next lemma.

\begin{lemma}
\label{compact:lem:obstests}
Let $s\geq3$ be an integer, and let $\Lcal$ be one of the following classes:
\begin{enumerate}[label=(\alph*)]
\item the packing class $\Gcal^F$ of a connected graph $F$ with at most $s$ vertices;
\item the daisy class $\Dcal(B,x)$ of a connected graph $B$ with at least three and at most $s$ vertices, where $x\in V(B)$;
\item the chain class $\Ccal(T;x,y)$ of a $2$-tree $T$ with at least three and at most $s$ vertices, where $x$ and $y$ are two distinct vertices of $T$;
\item one of the classes $\Mcal$, $\Ccal(K_4)$, and $\Fan$.
\end{enumerate}
The set $\obs(\Lcal)$ contains a planar graph, and it can be computed in $2^{\poly(s)}$ time from the graph and the vertices that define $\Lcal$. Given a graph $Z$, one can decide in $2^{\poly(s)}\cdot n(Z)$ time whether $Z\in\Lcal$.
\end{lemma}

\noindent In case~(d), the class $\Lcal$ does not depend on $s$, and $\obs(\Lcal)$ is a fixed finite set of graphs. So, in this case we do not need a bound for the time in which $\obs(\Lcal)$ can be computed: the algorithm contains the set $\obs(\Lcal)$.

\begin{proof}
\emph{The sizes of the obstructions.} Every graph in $\obs(\Lcal)$ has at most $4s$ vertices in the cases (a), (b), and (c). The bounds are $s+1$ in case~(a) (\cref{prop:secondknown}), $3s-3$ in case~(b) (\cref{lem:daisymember}), and $4s$ in case~(c) (\cref{lem:chainmember}). In case~(d), the set $\obs(\Lcal)$ is given in \cref{prop:secondknown}, \cref{thm:k4-chain-obstructions}, and \cref{thm:fan-obstructions}.

\emph{The computation of $\obs(\Lcal)$ in the cases (a), (b), and (c).} A \emph{one-step minor} of a graph $Y$ is a graph that is obtained from $Y$ by the deletion of one vertex, the deletion of one edge, or the contraction of one edge. As $\Lcal$ is minor-closed, a graph $Y$ belongs to $\obs(\Lcal)$ if and only if $Y\notin\Lcal$ and every one-step minor of $Y$ belongs to $\Lcal$. So, we compute $\obs(\Lcal)$ as follows.
\begin{enumerate}[label=\arabic*.]
\item We enumerate all graphs $Y$ with at most $4s$ vertices. There are $2^{\Ocal(s^2)}$ such graphs.
\item For each graph $Y$, we test whether $Y$ and its one-step minors belong to $\Lcal$. A graph $Y$ with at most $4s$ vertices has $\Ocal(s^2)$ one-step minors.
\item To test whether a graph $Y'$ belongs to $\Lcal$, we apply \cref{lem:membership}. Let $h=n(Y')\leq4s$. The graph $Y'$ belongs to $\Lcal$ if and only if $Y'\leq Q$, where $Q$ is the graph $h\cdot F$ in case~(a), $\mathscr D_h(B,x)$ in case~(b), and $\mathscr C_{2h}(T;x,y)$ in case~(c). The graph $Q$ has at most $2hs=\Ocal(s^2)$ vertices. By \eqref{eq:finitetest}, the finite minor test enumerates at most $(4s+1)^{\Ocal(s^2)}=2^{\Ocal(s^2\log s)}$ maps.
\end{enumerate}
The total running time is the product
\[
 \underbrace{2^{\Ocal(s^2)}}_{\text{graphs }Y}\cdot\underbrace{\Ocal(s^2)}_{\text{one-step minors}}\cdot\underbrace{2^{\Ocal(s^2\log s)}}_{\text{one minor test}}=2^{\poly(s)}.
\]

\emph{A planar graph in $\obs(\Lcal)$.} It is enough to find a planar graph $Y\notin\Lcal$. Among the minors of $Y$ that do not belong to $\Lcal$, a minor-minimal one is planar and belongs to $\obs(\Lcal)$.
\begin{itemize}
\item In case~(a), we take the path $P_{s+1}$. It is connected and has more vertices than $F$, so it is not a minor of $F$. By \ref{memb_pack}, $P_{s+1}\notin\Gcal^F$.
\item In the cases (b) and (c), we take the cycle $C_{s+1}$. All blocks of the daisies (of the chains, respectively) have at most $s$ vertices, and $C_{s+1}$ is $2$-connected. By \cref{cor:localize}, $C_{s+1}\notin\Lcal$.
\item For $\Mcal$ and $\Ccal(K_4)$, we take the cycle $C_5$. It has no vertex cover with two vertices, so $C_5\notin\Mcal$ by \ref{memb_book}. The blocks of the $K_4$-chains have four vertices, so $C_5\notin\Ccal(K_4)$ by \cref{cor:localize}.
\item For $\Fan$, we take the graph $2\cdot K_{1,3}$. After the deletion of any vertex, one copy of $K_{1,3}$ is unchanged, so the remaining graph is not a linear forest. By \cref{lem:fan-deletion}, $2\cdot K_{1,3}\notin\Fan$.
\end{itemize}

\emph{The test for $Z$.} We have $Z\in\Lcal$ if and only if $Z$ contains no graph of $\obs(\Lcal)$ as a minor. By \cite[Lemma~5.2]{KominatosMT26Obstructions}, there is an algorithm with the following properties. Its input is a graph $Z$ and a finite set of graphs of size at most $s'$ that contains a planar graph. It decides in $2^{\poly(s')}\cdot n(Z)$ time whether some graph of the set is a minor of $Z$. The graphs in $\obs(\Lcal)$ have at most $4s$ vertices; in case~(d), they have at most ten vertices, and $4s\geq12$. So, their size is $s'=\Ocal(s^2)$, and the running time is $2^{\poly(s)}\cdot n(Z)$.
\end{proof}

\subsection{Deciding strict and non-strict thresholds}
\label{sec:deciding}

We now combine \cref{thmA}, the test \eqref{eq:decision}, and \cref{compact:lem:obstests}.

\begin{theorem}\label{thm:decide:nonstrict}
There is an algorithm that, given a rational number $r$ with $1\leq r<2$ and a finite set $\Zcal$ of graphs, decides whether the class $\Gcal=\excl(\Zcal)$ satisfies $\delta(\Gcal)\leq r$. Its running time is $2^{\poly(v(r))}\cdot n$, where $n=\sum_{Z\in\Zcal}n(Z)$, $v(r)=\frac{3j-1}{j(2-r)-1}$, and $j\geq2$ is the integer with $a_{j-1}\leq r<a_j$.
\end{theorem}
\begin{proof}
By \eqref{eq:decision} and \cref{thmA}.\textit{i}, $\delta(\Gcal)\leq r$ if and only if every class in
\[
 \cobs(\Cle r)=\Pgt r\cup\mathbb{D}_j\cup\mathbb{K}_j\cup\{\Mcal\}
\]
contains a graph of $\Zcal$. Let $s=\lfloor v(r)\rfloor=v_>(r)$. As $r\geq a_{j-1}=2-\frac{1}{j-1}$, we have $j(2-r)-1\leq\frac{1}{j-1}$, so $v(r)\geq(3j-1)(j-1)$. Hence, $s\geq5$ and $s\geq j+1$. The algorithm has three steps.

\emph{Step 1: we compute $\Fgt r$.} By \cref{thm:bounds}, every graph in $\Fgt r$ has at most $s$ vertices, and by \cref{lem:thresholdbasics} it has at most $2s$ edges. We enumerate the at most $2^{\Ocal(s^2)}$ graphs with these properties. For each such graph $F$, we test whether $d(F)>r$ and whether every non-empty proper minor of $F$ has density at most $r$. A minor of $F$ is determined by the set of the deleted vertices, the set of the deleted edges, and the set of the contracted edges, so $F$ has at most $2^{s}\cdot3^{2s}=2^{\Ocal(s)}$ minors. So, Step~1 takes $2^{\poly(s)}$ time.

\emph{Step 2: we compute the other classes.} We enumerate the $2$-trees with $j+1\leq s$ vertices and their vertices. This gives the at most $r_j\leq2^{3j}$ rooted $2$-trees $(T,x)$ that define the classes in $\mathbb{D}_j$ (\cref{prop:rt-estimates}). The set $\mathbb{K}_j\cup\{\Mcal\}$ has at most two members. So, $\cobs(\Cle r)$ has at most $2^{\poly(s)}$ members. Each class is defined by a graph with at most $s$ vertices: a graph $F\in\Fgt r$, a $2$-tree $T\in\Tcal^2_{j+1}$, or $K_4$.

\emph{Step 3: we test the input graphs.} %
For every class $\Lcal\in\cobs(\Cle r)$ and every graph $Z\in\Zcal$, we decide with \cref{compact:lem:obstests} whether $Z\in\Lcal$. The answer is $\delta(\Gcal)\leq r$ if, for every class $\Lcal$, at least one graph $Z\in\Zcal$ belongs to $\Lcal$, and $\delta(\Gcal)>r$ otherwise. For one class $\Lcal$, the tests for all input graphs take
\[
 \sum_{Z\in\Zcal}2^{\poly(s)}\cdot n(Z)=2^{\poly(s)}\cdot n
\]
time. For all classes together, they take $2^{\poly(s)}\cdot2^{\poly(s)}\cdot n=2^{\poly(s)}\cdot n$ time. %
\end{proof}

\begin{remark}\label{rem:dependence}
We explain how the running time of \cref{thm:decide:nonstrict} depends on $r$. Let $1\leq r<2$, and let $j\geq2$ be the integer with $a_{j-1}\leq r<a_j$. So, $a_j$ is the smallest accumulation point of $\Lbbb$ that is larger than $r$. As $a_j=2-\frac1j$, we have $j(2-r)-1=j(a_j-r)$, and therefore
\[
 v(r)=\frac{3j-1}{j(a_j-r)}=\frac{3-\frac1j}{a_j-r}<\frac{3}{a_j-r}.
\]
So, the running time is $2^{\poly(1/(a_j-r))}\cdot n$. This bound depends on the distance between $r$ and the next accumulation point $a_j$, and not only on the distance between $r$ and two. For example, $v(\frac{149}{100})=250$ and $v(\frac32)=16$, because $a_j=\frac32$ for $r=\frac{149}{100}$ and $a_j=\frac53$ for $r=\frac32$.

If $r=\frac pq$ for positive integers $p$ and $q$, then the running time is $2^{\poly(q)}\cdot n$. We prove this with two inequalities. As $2-r\geq\frac1q$, we have $j-1\leq\frac{1}{2-r}\leq q$. As $a_j-r$ is a positive integer multiple of $\frac{1}{jq}$, we have $v(r)\leq(3j-1)q$. So, $v(r)\leq(3q+2)q$.

The bound $2^{\poly(1/(a_j-r))}\cdot n$ also holds for irrational numbers $r$ and for the question whether $\delta(\Gcal)<r$. In the proof of \cref{thm:decide}, the threshold $r$ is replaced by a rational non-strict threshold $r'$ with $a_{j-1}\leq r'\leq r$, and $v(r')\leq v(r)$. The only exception is the question whether $\delta(\Gcal)<r$ for $r=a_{j-1}$. For $j\geq3$, the running time is then $2^{\poly(j)}\cdot n$ by \cref{thm:decide:strict}, and $\frac{1}{a_j-a_{j-1}}=j(j-1)\geq j$. For $j=2$, we have $r=1$, and the factor of $n$ is a constant.
\end{remark}

\begin{theorem}\label{thm:decide:strict}
There is an algorithm that, given an integer $j\geq2$ and a finite set $\Zcal$ of graphs, decides whether the class $\Gcal=\excl(\Zcal)$ satisfies $\delta(\Gcal)<a_j$. Its running time is
$2^{\poly(j)}\cdot n$, where $n=\sum_{Z\in\Zcal}n(Z)$.
\end{theorem}
\begin{proof}
By \eqref{eq:decision} and \cref{thmA}.\textit{ii}, $\delta(\Gcal)<a_j$ if and only if every class in
\[
 \cobs(\Clt{a_j})=\Pge{a_j}\cup\mathbb{D}_j\cup\mathbb{C}_j\cup\mathbb{K}_j\cup\{\Mcal\}
\]
contains a graph of $\Zcal$. We use the three steps of the proof of \cref{thm:decide:nonstrict}, with two changes.
\begin{itemize}
\item In Step~1, we compute $\Fge{a_j}$ instead of $\Fgt r$. We first compute the bound of \cref{thm:bounds} for $r=a_j$. We have $2-a_j=\frac1j$, so
\[
 k(a_j)=\left\lfloor\frac{1}{2-a_j}\right\rfloor+1=j+1\qquad\text{and}\qquad
 v(a_j)=\frac{3(j+1)-1}{(j+1)\cdot\frac1j-1}=(3j+2)j=3j^2+2j.
\]
Therefore, every graph in $\Fge{a_j}$ has at most $v_{\geq}(a_j)=\lceil v(a_j)\rceil-1=3j^2+2j-1$ vertices. We choose $s=3j^2+2j-1$.
\item In Step~2, we also enumerate the pairs of distinct vertices of the $2$-trees with $j+1$ vertices. This gives the at most $t_j\leq2^{4j}$ chain classes in $\mathbb{C}_j$ (\cref{prop:rt-estimates}).
\end{itemize}
All other arguments are the same. The running time is $2^{\poly(s)}\cdot n=2^{\poly(j)}\cdot n$.
\end{proof}

For a real number $r$ and a function $f\colon\Nbbb\to\Nbbb$, we write $f(n)=\Ocal_r(n)$ if there is a number $c_r$ that depends only on $r$ such that $f(n)\leq c_r\cdot n$ for every $n\geq1$.

\begin{corollary}\label{thm:decide}
For every fixed real number $r<2$, there are two algorithms that, given a finite set $\Zcal$ of graphs, decide whether the class $\Gcal=\excl(\Zcal)$ satisfies $\delta(\Gcal)\leq r$ and whether it satisfies
$\delta(\Gcal)<r$, respectively. Their running time is $\Ocal_r(n)$, where $n=\sum_{Z\in\Zcal}n(Z)$.
\end{corollary}
\begin{proof}
\emph{Case 1: $r<0$.} By \cref{thmB}.\textit{i}, each of the inequalities $\delta(\Gcal)\leq r$ and $\delta(\Gcal)<r$ holds if and only if $\Gcal$ is finite. By \cite[Observation~2.1]{KominatosMT26Obstructions}, this holds if and only if some graph in $\Zcal$ has no edge. The same is true for the inequality $\delta(\Gcal)<0$.

\emph{Case 2: $r\geq0$.} By \cref{thmB}, the inequality $\delta(\Gcal)\leq r$ is equivalent to $\delta(\Gcal)\leq r'$ for a rational number $r'\leq r$. If $r>0$, then the inequality $\delta(\Gcal)<r$ is equivalent to $\delta(\Gcal)\leq r''$ for a rational number $r''<r$, or $r=a_j$ for some $j\geq1$. The numbers $r'$ and $r''$ depend only on $r$, so the algorithms can contain them as constants. For non-strict thresholds that are at least one, we apply \cref{thm:decide:nonstrict}, and for the strict thresholds $a_j$ with $j\geq2$, we apply \cref{thm:decide:strict}. For non-strict thresholds below one we apply \cite[Theorem~5.7]{KominatosMT26Obstructions}, and for the strict threshold one we apply \cite[Theorem~5.5]{KominatosMT26Obstructions}. (In \cite{KominatosMT26Obstructions}, $\Zcal$ is an anti-chain for the minor relation. This hypothesis is not needed, because the equivalences \eqref{eq:smyth} hold for every finite set $\Zcal$.) As $r$ is fixed, all factors of the running times other than $n$ are constants that depend only on $r$.
\end{proof}

\subsection{Computing a value below a fixed accumulation point}
\label{sec:alg-fixed}

In this subsection, $j\geq2$ is a fixed integer, and we want to compute $\delta(\Gcal)$ if $\delta(\Gcal)<a_j$. The algorithm first finds the integer $i\leq j$ with $a_{i-1}\leq\delta(\Gcal)<a_i$. The interval $[a_{i-1},a_i)$ contains infinitely many elements of $\Lbbb$, so we cannot test all of them. The next two lemmas show that only finitely many elements are possible for a given set $\Zcal$, and that they are not too many. The first lemma turns the input graphs into excluded graphs for \cref{thm:acc}.

\begin{lemma}\label{lem:input-exclusion}
Let $\Zcal$ be a finite set of graphs, let $\Gcal=\excl(\Zcal)$, let $n=\sum_{Z\in\Zcal}n(Z)$, and let $i\geq2$. If $\delta(\Gcal)<a_i$, then $\Gcal$ excludes every graph in
\[
 \{n\cdot F\mid F\in\Fge{a_i}\}\cup\Ycal_{i,2n}\cup\Ccal_{i,2n}.
\]
\end{lemma}

\noindent By the definition of $\Ycal_{i,2n}$ and $\Ccal_{i,2n}$, this means that $\Gcal$ excludes $n$ disjoint copies of every graph in $\Fge{a_i}$, the daisies and the chains of the $2$-trees with $i+1$ vertices with index $2n$, the $K_4$-daisy with index $2n$, and the $2n$-diamond.

\begin{proof}
By \cref{lem:densities}, each of the following classes has limiting density at least $a_i$:
\begin{itemize}
\item the packing classes $\Gcal^F$ with $F\in\Fge{a_i}$,
\item the daisy classes $\Dcal(T,x)$ and the chain classes $\Ccal(T;x,y)$ with $T\in\Tcal^2_{i+1}$, and
\item the classes $\Dcal(K_4)$ and $\Mcal$.
\end{itemize}
As $\delta(\Gcal)<a_i$, none of these classes is contained in $\Gcal$. By \eqref{eq:smyth}, each of these classes contains a graph $Z\in\Zcal$. Let $h=n(Z)\leq n$. By \cref{lem:membership}, we have, respectively,
\begin{align*}
 Z&\leq h\cdot F\leq n\cdot F, &
 Z&\leq\mathscr D_h(T,x)\leq\mathscr D_{2n}(T,x), &
 Z&\leq\mathscr C_{2h}(T;x,y)\leq\mathscr C_{2n}(T;x,y),\\
 Z&\leq\mathscr D_h(K_4)\leq\mathscr D_{2n}(K_4), &
 Z&\leq\mathscr M_h\leq\mathscr M_{2n}.
\end{align*}
As $\Gcal$ excludes $Z$, it also excludes the last graph of each of these chains of inequalities.
\end{proof}

The index $2n$ is needed only for the chains; for the daisies and for the graph $\mathscr M_{2n}$, the index $n$ would be enough. We use the index $2n$ everywhere, because \cref{thm:acc} uses the same index $k$ for all these graphs.

The second lemma describes the elements of $\Lbbb$ in $[a_{i-1},a_i)$ that are possible if there is a density gap below $a_i$.

\begin{lemma}\label{lem:candidates}
Let $i\geq2$ and $u\geq i-1$ be integers, and let
\begin{align}
 \Delta_i(u)=\{a_{i-1}\}\cup\Bigl\{&a_i-\frac{2i-t-1}{iq}\;\Bigm|\;
 0\leq t\leq i-1,\ q=mi+1+t\text{ for some }m\geq1,\nonumber\\
 &\text{and }(2i-t-1)(i-1)<q\leq(2i-t-1)u\Bigr\}.
 \label{twoalg:eq:candidates}
\end{align}
The following hold.
\begin{enumerate}[label=\textit{\roman*.}]
\item $\Delta_i(u)=\Lbbb\cap\left[a_{i-1},\,a_i-\frac{1}{iu}\right]$.
\item The set $\Delta_i(u)$ has at most $2iu+1$ elements.
\item Every $x\in\Delta_i(u)$ satisfies $v(x)\leq(3i-1)u$, where $v(x)$ is the number defined before \cref{thm:bounds}.
\end{enumerate}
\end{lemma}

\begin{proof}
\textit{i.} By \eqref{eq_MP}, the elements of $\Lbbb\cap[a_{i-1},a_i)$ are $a_{i-1}$ and the numbers $x=a_i-\frac{2i-t-1}{iq}$, where $0\leq t\leq i-1$, $q=mi+1+t$ for some $m\geq1$, and $q>(2i-t-1)(i-1)$. The last inequality is equivalent to $x>a_{i-1}$. In the same way, the inequality $x\leq a_i-\frac{1}{iu}$ is equivalent to $\frac{2i-t-1}{q}\geq\frac1u$, that is, to $q\leq(2i-t-1)u$. Finally, $a_{i-1}\leq a_i-\frac{1}{iu}$, because $a_i-a_{i-1}=\frac{1}{i(i-1)}$ and $u\geq i-1$.

\textit{ii.} There are $i$ possible values of $t$. For each of them, $mi<q\leq(2i-t-1)u<2iu$, so $m<2u$, and there are at most $2u$ possible values of $m$. So, there are at most $2iu$ pairs $(t,q)$. Together with $a_{i-1}$, this gives at most $2iu+1$ elements.

\textit{iii.} If $a_{i-1}\leq x<a_i$, then $k(x)=i$ and $v(x)=\frac{3i-1}{i(2-x)-1}$. Let $x=a_i-\frac{2i-t-1}{iq}$. We have $i(2-a_i)=i\cdot\frac1i=1$, so
\[
 i(2-x)-1=i(2-a_i)+\frac{2i-t-1}{q}-1=\frac{2i-t-1}{q}
 \qquad\text{and}\qquad v(x)=\frac{(3i-1)q}{2i-t-1}\leq(3i-1)u.
\]
If $x=a_{i-1}$, then $i(2-x)-1=\frac{i}{i-1}-1=\frac{1}{i-1}$, so $v(x)=(3i-1)(i-1)\leq(3i-1)u$.
\end{proof}

\begin{theorem}\label{thm:compute}
For every $j\geq2$, there is an algorithm that, given a finite set $\Zcal$ of graphs, either outputs the limiting density $\delta(\Gcal)$ of the class $\Gcal=\excl(\Zcal)$ or
correctly reports that $\delta(\Gcal)\geq a_j$.
Its running time is $2^{\poly(c_j^{\mathrm{run}}\cdot n)}$, where $n=\sum_{Z\in\Zcal}n(Z)$ and
$c_j^{\mathrm{run}}=2^{\Ocal(j)}$. So, for every fixed $j$, the running time is $2^{\poly(n)}$.
\end{theorem}

\noindent For $j=2$, this is \cite[Theorem~5.8]{KominatosMT26Obstructions}.

\begin{proof}
We describe the algorithm, prove that its answer is correct, and then bound its running time.

\medskip\noindent\emph{Preparation.} If $\Zcal=\emptyset$, then $\Gcal$ is the class of all graphs, and we report that $\delta(\Gcal)\geq a_j$. If some graph in $\Zcal$ has no edge, then $\Gcal$ is finite, and we output $\delta(\Gcal)=-\infty$. In the other cases, every graph in $\Zcal$ has at least one edge. So, $n\geq2$, the class $\Gcal$ contains all edgeless graphs, and $\delta(\Gcal)\geq0$.

\medskip\noindent\emph{Step 1: we find the interval.} For $i=1,2,\dots,j$ we test whether $\delta(\Gcal)<a_i$. For $i=1$ we use \cite[Theorem~5.5]{KominatosMT26Obstructions}, and for $i\geq2$ we use \cref{thm:decide:strict}. If all answers are negative, we report that $\delta(\Gcal)\geq a_j$. Otherwise, let $i$ be the smallest integer with a positive answer. As $a_0=0$, we have
\[
 a_{i-1}\leq\delta(\Gcal)<a_i.
\]

\medskip\noindent\emph{Step 2: we find the value.}

\emph{Case 1: $i=1$.} So, $0\leq\delta(\Gcal)<1$. The class obstructions of $\Clt1$ are the packing class $\Gcal^1$ of $K_3$, the class $\Gcal^2$ of the minors of stars, and the class $\Gcal^3$ of the minors of paths. By \eqref{eq:decision}, each of these classes contains a graph of $\Zcal$. An input graph in the first class is a minor of $n\cdot K_3$, by \ref{memb_pack}. An input graph in the second class consists of a star and isolated vertices, and it is a subgraph of $K_{1,n}$. An input graph in the third class is a linear forest with at most $n$ vertices, and it is a subgraph of $P_n$. So, $\Gcal$ excludes the graphs $n\cdot K_3$, $K_{1,n}$, and $P_n$. By
\cite[Lemma~3.2]{KominatosMT26Obstructions}, this implies
\[
 \delta(\Gcal)\leq1-\frac{1}{n^2}.
\]
By \ref{fact_values}, $\delta(\Gcal)$ is one of the $n^2$ numbers $\frac{t-1}{t}$ with $1\leq t\leq n^2$. We test whether $\delta(\Gcal)\leq\frac{t-1}{t}$ for $t=1,2,\dots,n^2$, and we output $\frac{t-1}{t}$ for the first $t$ with a positive answer. For these tests we use the sets $\cobs(\Cle{\nicefrac{(t-1)}{t}})$, which are given by \cite[Theorem~3.16]{KominatosMT26Obstructions}: they consist of the packing classes of the trees with $t+1$ vertices, the class of the minors of stars, and, if $t\geq3$, the packing class of $K_3$.

\emph{Case 2: $i\geq2$.} By \cref{lem:input-exclusion}, the class $\Gcal$ satisfies the hypothesis of \cref{thm:acc} with $i$ in the place of $j$, with $k=2n$, and with $p=n$. Let $u=n_i(2n)$ be the number of \cref{lem:gap}. By \cref{thm:acc},
\[
 \delta(\Gcal)\leq g_i(2n)=a_i-\frac{1}{i\cdot n_i(2n)}=a_i-\frac{1}{iu}.
\]
By the definition of $n_i(2n)$, we have $u\geq i-1$. So, \cref{lem:candidates}.\textit{i} gives $\delta(\Gcal)\in\Delta_i(u)$. We compute the finite set $\Delta_i(u)$ and test whether $\delta(\Gcal)\leq x$ for the elements $x$ of $\Delta_i(u)$ in increasing order, with \cref{thm:decide:nonstrict}. We output the first $x$ with a positive answer. This $x$ is equal to $\delta(\Gcal)$: as $\delta(\Gcal)$ belongs to $\Delta_i(u)$, the smallest $x\in\Delta_i(u)$ with $\delta(\Gcal)\leq x$ is $\delta(\Gcal)$ itself.

\medskip\noindent\emph{The running time.} We bound the running time of each step.
\begin{itemize}
\item \emph{Step~1.} For each of the at most $j$ values of $i$, the test takes $2^{\poly(j)}\cdot n$ time by \cref{thm:decide:strict}.
\item \emph{Case~1 of Step~2.} We have at most $n^2$ tests. For each value of $t\leq n^2$, there are $2^{\poly(n)}$ trees with $t+1$ vertices, and \cref{compact:lem:obstests} with $s=\max\{3,t+1\}$ decides for each of the packing classes and each input graph whether the input graph belongs to the class. (An input graph belongs to the class of the minors of stars if and only if all its edges have a common endpoint.) So, one test takes $2^{\poly(n)}$ time, and all $n^2$ tests together also take $2^{\poly(n)}$ time. %
\item \emph{Case~2 of Step~2.} By \cref{cor:gap-constants} in Appendix~\ref{sec:estimates}, $u=n_i(2n)\leq2^{\Ocal(i)}n^2$. As $i\leq j$, \cref{lem:candidates} says that $\Delta_i(u)$ has at most $2iu+1\leq2^{\Ocal(j)}n^2$ elements, and that $v(x)\leq(3i-1)u\leq2^{\Ocal(j)}n^2$ for each of them. By \cref{thm:decide:nonstrict}, the test for one element $x$ takes
\[
 2^{\poly(v(x))}\cdot n\leq2^{\poly(2^{\Ocal(j)}n^2)}\cdot n=2^{\poly(2^{\Ocal(j)}n)}
\]
time. In the last step, we use that a polynomial in $2^{\Ocal(j)}n^2$ is at most a polynomial in $2^{\Ocal(j)}n$, and that the factor $n$ is at most $2^n$. The number of tests is at most $2^{\Ocal(j)}n^2$, so all tests together satisfy the same bound.
\end{itemize}
So, the running time is $2^{\poly(c_j^{\mathrm{run}}\cdot n)}$ with $c_j^{\mathrm{run}}=2^{\Ocal(j)}$.
\end{proof}

\subsection{Computing every limiting density below two}
\label{sec:alg-until-two}\label{sec:alg-until-two-cutoff}

The algorithm of \cref{thm:compute} reports $\delta(\Gcal)\geq a_j$ for a number $j$ that is fixed in advance. In this subsection, we compute $\delta(\Gcal)$ for every input with $\delta(\Gcal)<2$. The algorithm has the same steps: we decide whether $\delta(\Gcal)<2$, we find the interval $[a_{j-1},a_j)$ that contains $\delta(\Gcal)$, and we search for $\delta(\Gcal)$ in a finite set $\Delta_j(u)$; see \cref{compact:fig:algorithm}. The difference is that now $j$ depends on the input.

\paragraph{Why we need a larger density gap.}
Suppose that $\delta(\Gcal)<2$. We will see that \cref{twoalg:lem:cutoff}, with $k=2n$, gives $\delta(\Gcal)\leq2-\frac{1}{e_{2n}}$, where $e_{2n}=2^{\Ocal(n\log n)}$. So, $\delta(\Gcal)$ belongs to an interval $[a_{j-1},a_j)$ with $j\leq e_{2n}+1$, but $j$ can be as large as $2^{\Ocal(n\log n)}$. For such a large $j$, the density gap of \cref{thm:acc} is too small for our purpose. The density gap is $\frac{1}{j\cdot n_j(2n)}$, and our bound for $n_j(2n)$ is exponential in $j$. The reason is the proof of \cref{lem:planttree}: there, we look for $k$ blocks of the same isomorphism type, and the number $r_j$ of rooted $2$-trees with $j+1$ vertices is exponential in $j$ (\cref{prop:rt-estimates}). With this density gap, the numbers $v(x)$ of \cref{lem:candidates} would be bounded only by $2^{2^{\Ocal(n\log n)}}$, and the running time by $2^{2^{2^{\Ocal(n\log n)}}}$.

The solution is to replace the isomorphism type of a block by information whose size depends only on $n$. If $\delta(\Gcal)<a_j$, then for every rooted $2$-tree $(T,x)$ with $j+1$ vertices, the daisy class $\Dcal(T,x)$ contains an input graph $Z$. So, $Z$ has a minor model in a daisy of copies of $T$. Suppose that a graph $G$ contains many blocks that are $2$-trees with $j+1$ vertices and have a common vertex. To find $Z$ as a minor of $G$, we do not need that these blocks are isomorphic. It is enough that all these blocks can be used in the same way in minor models of the same graph $Z$. The next two definitions make this precise.

\paragraph{Descriptions of minor models.}
We first extend the definitions of daisies and chains to copies that are not isomorphic. Let $\ell\in\Nbbb_{\geq1}$.
\begin{itemize}
\item For $i\in[\ell]$, let $B_i$ be a connected graph and let $x_i$ and $y_i$ be two distinct vertices of $B_i$. The \emph{chain} of $(B_1;x_1,y_1),\dots,(B_\ell;x_\ell,y_\ell)$ is the graph that is obtained from the disjoint union of $B_1,\dots,B_\ell$ by identifying $y_i$ with $x_{i+1}$ for every $i\in[\ell-1]$. Its \emph{terminals} are $c_0=x_1$, $c_i=y_i=x_{i+1}$ for $i\in[\ell-1]$, and $c_\ell=y_\ell$.
\item For $i\in[\ell]$, let $B_i$ be a connected graph and let $x_i\in V(B_i)$. The \emph{daisy} of $(B_1,x_1),\dots,(B_\ell,x_\ell)$ is the graph that is obtained from the disjoint union of $B_1,\dots,B_\ell$ by identifying $x_1,\dots,x_\ell$ into one vertex $c$, the \emph{center}.
\end{itemize}
If all graphs $(B_i;x_i,y_i)$ are isomorphic to $(B;x,y)$, then the chain is $\mathscr C_\ell(B;x,y)$, and similarly for the daisy.

\begin{definition}\label{def:description}
Let $\{X_v\mid v\in V(Z)\}$ be a minor model of a graph $Z$ in a chain or in a daisy of $\ell$ graphs $B_1,\dots,B_\ell$ as above. The \emph{description} of this minor model consists of the following data:
\begin{enumerate}[label=(D\arabic*),ref=(D\arabic*)]
\item\label{D1} the word ``chain'' or the word ``daisy'', the graph $Z$, and the number $\ell$;
\item\label{D2} for every terminal of the chain (for the center of the daisy, respectively), its \emph{label}: the label is $v$ if the terminal (the center) belongs to the branch set $X_v$, and it is $*$ if the terminal (the center) belongs to no branch set;
\item\label{D3} for every $v\in V(Z)$, the set $I_v=\{i\in[\ell]\mid X_v\cap V(B_i)\neq\emptyset\}$;
\item\label{D4} for every edge $uv$ of $Z$, the smallest integer $i\in[\ell]$ such that $B_i$ contains an edge between $X_u$ and $X_v$.
\end{enumerate}
\end{definition}

Informally, a description says which branch sets are present in each copy $B_i$, which of them continue in the neighboring copies, and which copy contains an edge for each edge of $Z$. It contains no information on the graphs $B_i$ themselves.

\begin{definition}\label{def:admits}
Let $\mathbf{d}$ be the description of a minor model of $Z$ in a chain of $\ell$ graphs, and let $i\in[\ell]$. Let $B$ be a connected graph with two distinct vertices $x$ and $y$. We say that $(B;x,y)$ \emph{admits part $i$ of $\mathbf{d}$} if there are pairwise disjoint sets $Y_v\subseteq V(B)$, for $v\in V(Z)$, such that the following hold:
\begin{enumerate}[label=(A\arabic*),ref=(A\arabic*)]
\item\label{A1} for every $v\in V(Z)$, the set $Y_v$ is a non-empty connected set of $B$ if $i\in I_v$, and $Y_v=\emptyset$ if $i\notin I_v$;
\item\label{A2} for every $v\in V(Z)$, we have $x\in Y_v$ if and only if $v$ is the label of $c_{i-1}$, and $y\in Y_v$ if and only if $v$ is the label of $c_i$;
\item\label{A3} for every edge $uv$ of $Z$ to which $\mathbf{d}$ assigns the integer $i$ in \ref{D4}, the graph $B$ has an edge between $Y_u$ and $Y_v$.
\end{enumerate}
If $\mathbf{d}$ is the description of a minor model of $Z$ in a daisy, $B$ is a connected graph, and $x\in V(B)$, then $(B,x)$ \emph{admits part $i$ of $\mathbf{d}$} if the same conditions hold, where \ref{A2} is replaced by the condition that, for every $v\in V(Z)$, $x\in Y_v$ if and only if $v$ is the label of the center $c$.
\end{definition}

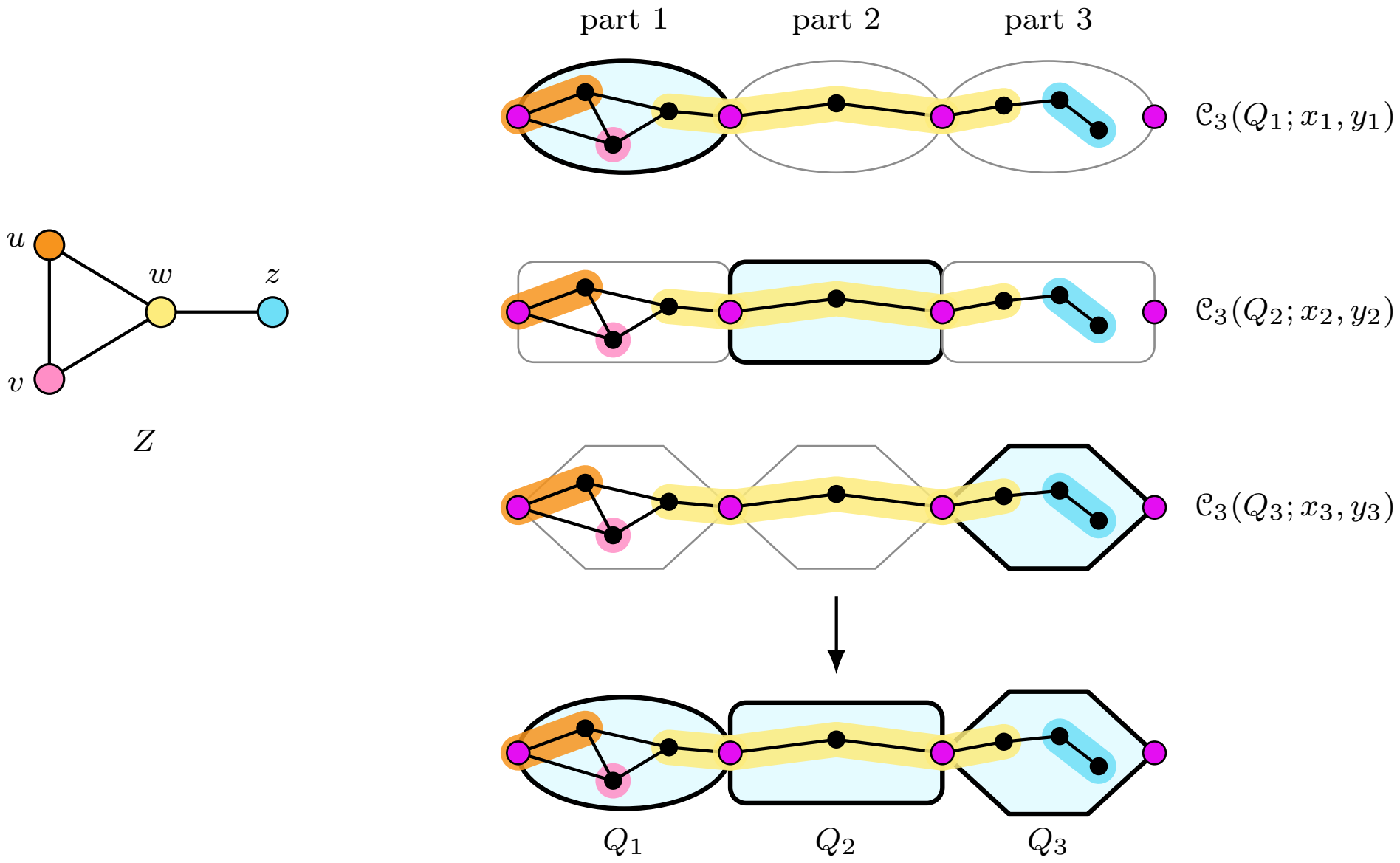
\begin{figure}[!htb]
\centering
\begin{tikzpicture}
\newcommand{\trell}[2]{\draw[#2] (#1+0.95,0) ellipse (0.95cm and 0.5cm);}
\newcommand{\trrec}[2]{\draw[#2,rounded corners=4pt] (#1,-0.45) rectangle (#1+1.9,0.45);}
\newcommand{\trrho}[2]{\draw[#2] (#1,0) -- (#1+0.6,0.55) -- (#1+1.3,0.55) -- (#1+1.9,0) -- (#1+1.3,-0.55) -- (#1+0.6,-0.55) -- cycle;}
\newcommand{\trA}{\draw[bset=figOrange] (0,0) -- (0.6,0.22); \node[bdot=figPink] at (0.85,-0.25) {}; \draw[bset=figYellow] (1.35,0.05) -- (1.9,0);
 \draw[ge] (0,0) -- (0.6,0.22) -- (0.85,-0.25) -- (0,0) (0.6,0.22) -- (1.35,0.05) -- (0.85,-0.25) (1.35,0.05) -- (1.9,0); \foreach \p in {(0.6,0.22),(0.85,-0.25),(1.35,0.05)} \node[gv] at \p {};}
\newcommand{\trB}{\draw[bset=figYellow] (1.9,0) -- (2.85,0.12) -- (3.8,0); \draw[ge] (1.9,0) -- (2.85,0.12) -- (3.8,0); \node[gv] at (2.85,0.12) {};}
\newcommand{\trC}{\draw[bset=figYellow] (3.8,0) -- (4.35,0.1); \draw[bset=figCell] (4.85,0.15) -- (5.2,-0.12); \draw[ge] (3.8,0) -- (4.35,0.1) -- (4.85,0.15) -- (5.2,-0.12); \foreach \p in {(4.35,0.1),(4.85,0.15),(5.2,-0.12)} \node[gv] at \p {};}
\newcommand{\trT}{\foreach \x in {0,1.9,3.8,5.7} \node[gv ann] at (\x,0) {};}
\tikzset{troff/.style={draw=black!45,line width=0.5pt,fill=white}, tron/.style={draw=black,line width=1.2pt,fill=figBack}}
\begin{scope}[xshift=-4.2cm,yshift=-1.75cm]
 \draw[ge] (0,0.6) -- (0,-0.6) -- (1.0,0) -- cycle (1.0,0) -- (2.0,0);
 \node[gv bs=figOrange] at (0,0.6) {}; \node[gv bs=figPink] at (0,-0.6) {}; \node[gv bs=figYellow] at (1.0,0) {}; \node[gv bs=figCell] at (2.0,0) {};
 \node[flabel] at (-0.3,0.65) {$u$}; \node[flabel] at (-0.3,-0.65) {$v$}; \node[flabel] at (1.0,0.32) {$w$}; \node[flabel] at (2.0,0.32) {$z$};
 \node[flabel] at (0.85,-1.15) {$Z$};
\end{scope}
\begin{scope}
 \trell{0}{tron} \trell{1.9}{troff} \trell{3.8}{troff} \trA \trB \trC \trT \node[flabel, right] at (6.0,0) {$\mathscr{C}_3(Q_1;x_1,y_1)$};
\end{scope}
\begin{scope}[yshift=-1.75cm]
 \trrec{0}{troff} \trrec{1.9}{tron} \trrec{3.8}{troff} \trA \trB \trC \trT \node[flabel, right] at (6.0,0) {$\mathscr{C}_3(Q_2;x_2,y_2)$};
\end{scope}
\begin{scope}[yshift=-3.5cm]
 \trrho{0}{troff} \trrho{1.9}{troff} \trrho{3.8}{tron} \trA \trB \trC \trT \node[flabel, right] at (6.0,0) {$\mathscr{C}_3(Q_3;x_3,y_3)$};
\end{scope}
\foreach \x/\l in {0.95/1,2.85/2,4.75/3} \node[flabel] at (\x,0.85) {part $\l$};
\draw[garrow] (2.85,-4.3) -- (2.85,-5.0);
\begin{scope}[yshift=-5.7cm]
 \trell{0}{tron} \trrec{1.9}{tron} \trrho{3.8}{tron} \trA \trB \trC \trT
 \foreach \x/\l in {0.95/1,2.85/2,4.75/3} \node[flabel] at (\x,-0.8) {$Q_{\l}$};
\end{scope}
\end{tikzpicture}
\caption{\cref{lem:input-models} for a graph $Z$ with four vertices and for chains with $\ell=3$. The three upper rows show minor models of $Z$ in the chains $\mathscr C_3(Q_i;x_i,y_i)$ of three different graphs $Q_1$, $Q_2$, and $Q_3$. The branch sets have the colors of the vertices of $Z$, and the terminals are magenta. The three minor models have the same description: the labels of the terminals $c_0,c_1,c_2,c_3$ are $u,w,w,*$, the sets of \ref{D3} are $I_u=I_v=\{1\}$, $I_w=\{1,2,3\}$, and $I_z=\{3\}$, and \ref{D4} assigns $1$ to the edges $uv$, $uw$, and $vw$, and $3$ to the edge $wz$. For each $i$, we take part $i$ of the $i$-th minor model (thick outline). The last row shows that these parts together form a minor model of $Z$ in the chain of $Q_1$, $Q_2$, and $Q_3$.}
\label{fig_transfer}
\end{figure}

\begin{figure}[!htb]
\centering
\begin{tikzpicture}
 \node[gbox,fill=white,text width=11.6cm] (s0) at (0,0) {\textbf{Preparation.} If $\Zcal=\emptyset$, then $\delta(\Gcal)=+\infty$. If a graph of $\Zcal$ is edgeless, then $\delta(\Gcal)=-\infty$. In the other cases, $n\geq2$ and $\delta(\Gcal)\geq0$.};
 \node[gbox,text width=11.6cm] (s1) at (0,-1.55) {\textbf{Step 1.} Is one of the classes of $\cobs(\Clt2)$ contained in $\Gcal$?};
 \node[gbox,text width=11.6cm] (s2) at (0,-3.1) {\textbf{Step 2.} Find the smallest $j\geq1$ with $\delta(\Gcal)<a_j$. By \cref{twoalg:lem:cutoff}, $j\leq e_{2n}+1$, so a binary search with the tests of \cref{thm:decide:strict} finds $j$.};
 \node[gbox,text width=11.6cm] (s3) at (0,-5.0) {\textbf{Step 3.} Now $a_{j-1}\leq\delta(\Gcal)<a_j$. By \cref{lem:input-gap}, $\delta(\Gcal)$ belongs to a finite set $\Delta_j(u)$ of candidates. A binary search with the tests of \cref{thm:decide:nonstrict} finds the smallest $x\in\Delta_j(u)$ with $\delta(\Gcal)\leq x$.};
 \node[gbox,fill=figYellow!60] (o1) at (8.2,-1.55) {Report\\ $\delta(\Gcal)\geq2$};
 \node[gbox,fill=figYellow!60] (o3) at (8.2,-5.0) {Output\\ $\delta(\Gcal)=x$};
 \draw[garrow] (s0) -- (s1);
 \draw[garrow] (s1) -- node[flabel,right] {no} (s2);
 \draw[garrow] (s2) -- (s3);
 \draw[garrow] (s1) -- node[flabel,above] {yes} (o1);
 \draw[garrow] (s3) -- (o3);
\end{tikzpicture}
\caption{The algorithm of \cref{twoalg:thm:compute} for the class $\Gcal=\excl(\Zcal)$. In Step~3, $u=n_j^*(n)$. If the answer in Step~2 is $j=1$, then Step~3 is replaced by Case~1 in the proof of \cref{thm:compute}.}
\label{compact:fig:algorithm}
\end{figure}
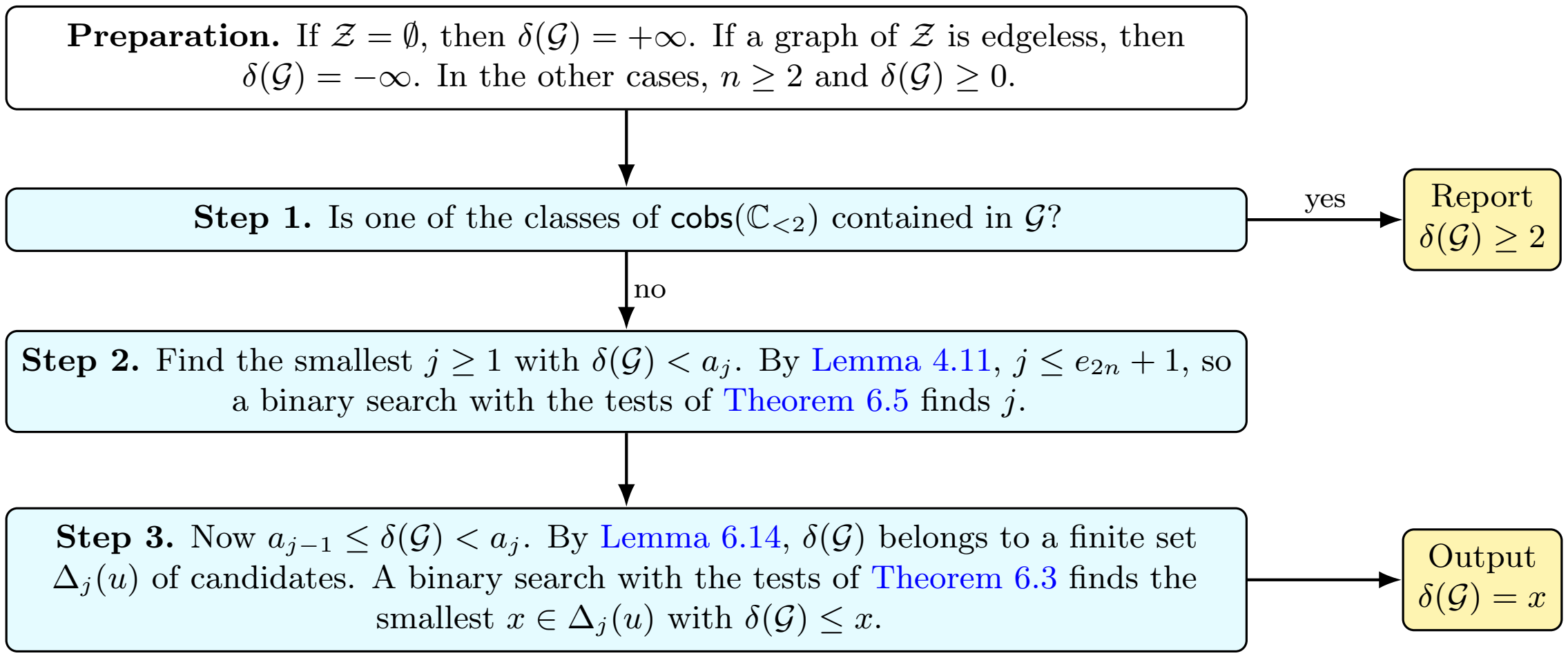

The next lemma contains the three facts that we need. The first fact says that a minor model can be divided into its parts. The second fact says that parts from different minor models with the same description can be combined; see \cref{fig_transfer}. The third fact says that the number of descriptions does not depend on $j$.

\begin{lemma}\label{lem:input-models}
The following hold.
\begin{enumerate}[label=\textit{\roman*.}]
\item If $\mathbf{d}$ is the description of a minor model of a graph $Z$ in the chain of $(B_1;x_1,y_1),\dots,(B_\ell;x_\ell,y_\ell)$, then $(B_i;x_i,y_i)$ admits part $i$ of $\mathbf{d}$ for every $i\in[\ell]$.
\item Let $\mathbf{d}$ be the description of a minor model of a graph $Z$ in some chain of $\ell$ graphs. If $(B'_i;x'_i,y'_i)$ admits part $i$ of $\mathbf{d}$ for every $i\in[\ell]$, then $Z$ is a minor of the chain of $(B'_1;x'_1,y'_1),\dots,(B'_\ell;x'_\ell,y'_\ell)$.
\item Let $\Zcal$ be a finite set of graphs, let $n=\sum_{Z\in\Zcal}n(Z)$, and let $t(n)=(2n+2)^{12n}$. There are at most $t(n)$ different descriptions of minor models of graphs $Z\in\Zcal$ in daisies $\mathscr D_\ell(T,x)$ with $\ell\leq n$ and in chains $\mathscr C_\ell(T;x,y)$ with $\ell\leq2n$, where $T$ is any $2$-tree. The bound $t(n)$ does not depend on the number of vertices of $T$.
\end{enumerate}
Statements~\textit{i} and~\textit{ii} also hold for daisies in the place of chains.
\end{lemma}

\begin{proof}
We first prove a fact on connected sets. Let $X$ be a connected set of vertices of the chain or of the daisy of $B_1,\dots,B_\ell$, and let $i\in[\ell]$ with $X\cap V(B_i)\neq\emptyset$. \emph{Then $X\cap V(B_i)$ is a connected set of $B_i$.} To see this, consider two vertices of $X\cap V(B_i)$ and a path between them whose vertices belong to $X$. If this path left $B_i$, then it would leave $B_i$ and return to $B_i$ through the same vertex, namely through a terminal or through the center. This is not possible for a path. So, the path is contained in $B_i$. \emph{If $X$ meets two consecutive graphs $B_i$ and $B_{i+1}$ of a chain, then $c_i\in X$}, because every path between $B_i$ and $B_{i+1}$ contains $c_i$. In the same way, if $X$ meets two graphs $B_i$ and $B_{i'}$ of a daisy with $i\neq i'$, then $X$ contains the center.

\textit{i.} Let $\{X_v\mid v\in V(Z)\}$ be the minor model, and let $Y_v=X_v\cap V(B_i)$ for every $v\in V(Z)$. The sets $Y_v$ are pairwise disjoint. Condition~\ref{A1} follows from \ref{D3} and from the fact on connected sets. The conditions~\ref{A2} and~\ref{A3} follow from \ref{D2} and \ref{D4}. The same proof holds for daisies.

\textit{ii.} For every $i\in[\ell]$, let $Y_v^i$, for $v\in V(Z)$, be the sets of \cref{def:admits} for $(B'_i;x'_i,y'_i)$. For every $v\in V(Z)$, let $X'_v=\bigcup_{i\in[\ell]}Y_v^i$. We show that the sets $X'_v$ form a minor model of $Z$ in the chain of the graphs $(B'_i;x'_i,y'_i)$. Let $c'_0,\dots,c'_\ell$ be the terminals of this chain.
\begin{itemize}
\item \emph{The sets $X'_v$ are pairwise disjoint.} Suppose that a vertex $z$ of the chain belongs to $X'_u$ and to $X'_v$. If $z$ belongs to only one of the graphs $B'_i$, then $z\in Y_u^i\cap Y_v^i$, so $u=v$. Otherwise, $z=c'_i$ for some $i\in[\ell-1]$, and \ref{A2} for the two graphs $B'_i$ and $B'_{i+1}$ says that $u$ and $v$ are both equal to the label of the terminal $c_i$. So, $u=v$.
\item \emph{Every set $X'_v$ is non-empty and connected.} The set $I_v$ of \ref{D3} is non-empty. By the fact on connected sets, applied to the original minor model, $I_v$ is an interval, and if $i$ and $i+1$ belong to $I_v$, then the terminal $c_i$ has the label $v$. By \ref{A2}, the sets $Y_v^i$ and $Y_v^{i+1}$ then both contain $c'_i$. By \ref{A1}, the sets $Y_v^i$ with $i\in I_v$ are connected, and the other sets $Y_v^i$ are empty. So, $X'_v$ is a union of connected sets such that every two consecutive sets have a common vertex, and $X'_v$ is connected.
\item \emph{If $uv\in E(Z)$, then there is an edge between $X'_u$ and $X'_v$.} This follows from \ref{A3} for the integer $i$ that $\mathbf{d}$ assigns to $uv$.
\end{itemize}
For daisies, the proof is the same with the center in the place of the terminals: if the label of the center is $v$, then all sets $Y_v^i$ contain the center, and otherwise $I_v$ has exactly one element.

\textit{iii.} We bound the number of possibilities for each part of a description. Every graph in $\Zcal$ has at least one vertex, so $\Zcal$ has at most $n$ members, and each of them has at most $n$ vertices.
\begin{itemize}
\item For \ref{D1}, there are two words, at most $n$ graphs $Z$, and at most $2n$ integers $\ell$. This gives at most $4n^2$ possibilities.
\item For \ref{D2}, there are at most $2n+1$ terminals, and each terminal has one of at most $n+1$ labels. As $2n+1\leq4n$, this gives at most $(n+1)^{4n}$ possibilities.
\item For \ref{D3}, the set $I_v$ of a chain is an interval of $[\ell]$, and it is determined by its first and its last element. The set $I_v$ of a daisy is $[\ell]$ if $X_v$ contains the center, and it has one element otherwise. In both cases, there are at most $(2n)^2$ possibilities for $I_v$. For all at most $n$ vertices $v$ together, there are at most $(2n)^{2n}$ possibilities.
\item For \ref{D4}, we need a bound on the number of edges of $Z$. The blocks of the daisies and of the chains of a $2$-tree $T$ are copies of $T$. So, by \cref{cor:localize}, these daisies and chains are $K_4$-minor-free, and their minor $Z$ is also $K_4$-minor-free. By \ref{F1}, $Z$ has at most $2n$ edges. For each edge there are at most $2n$ possible integers $i$. This gives at most $(2n)^{2n}$ possibilities.
\end{itemize}
Therefore, the number of descriptions is at most
\[
 4n^2\cdot(n+1)^{4n}\cdot(2n)^{2n}\cdot(2n)^{2n}\leq(2n+2)^{2+4n+2n+2n}\leq(2n+2)^{12n}=t(n).\qedhere
\]
\end{proof}

\paragraph{The larger density gap.}
With \cref{lem:input-models}, we can repeat the proof of \cref{lem:planttree} with descriptions in the place of isomorphism types.

\begin{lemma}\label{lem:input-planttree}
Let $\Zcal$ be a finite set of graphs, let $\Gcal=\excl(\Zcal)$, let $n=\sum_{Z\in\Zcal}n(Z)$, and let $t(n)=(2n+2)^{12n}$. Let $j\geq2$, suppose that $\delta(\Gcal)<a_j$, let $\ell_j=\left\lceil\frac{2j-1}{3}\right\rceil-1$ as in
\cref{sec:gap}, and let
\[
 u_j=n\cdot t(n)+\ell_j,\qquad
 p_j=2n\cdot t(n)+\ell_j,\qquad\text{and}\qquad
 b_j^*(n)=1+u_j(p_j-1).
\]
Let $G\in\Gcal$ be a connected graph that excludes every graph in $\Fge{a_j}$ such that every block of $G$ with more than one vertex is a
$(j+1)$-vertex $2^=$-plant. Then $G$ has at most $b_j^*(n)$ blocks with more than one vertex.
\end{lemma}
\begin{proof}
As $b_j^*(n)\geq1$, we may assume that $G$ has at least two blocks. So, every block of $G$ is a $(j+1)$-vertex $2^=$-plant. As in the proof of \cref{lem:planttree}, we bound the number of leaves of the block-cut tree of $G$ and the number of blocks on each path of the block-cut tree.

\medskip\noindent\emph{The choice of descriptions.} Let $(T,x)$ be a rooted $2$-tree with $j+1$ vertices. By \ref{dens_2tree}, the class $\Dcal(T,x)$ has limiting density $a_j>\delta(\Gcal)$, so it is not contained in $\Gcal$. By \eqref{eq:smyth}, some input graph $Z\in\Zcal$ belongs to $\Dcal(T,x)$, and by \ref{memb_daisy}, $Z$ has a minor model in $\mathscr D_\ell(T,x)$ for $\ell=n(Z)\leq n$. We fix one such minor model for every rooted $2$-tree $(T,x)$ with $j+1$ vertices, and we write $\mathbf{d}(T,x)$ for its description. In the same way, for every $2$-tree $T$ with $j+1$ vertices and every ordered pair $(x,y)$ of distinct vertices of $T$, some graph $Z\in\Zcal$ has a minor model in $\mathscr C_\ell(T;x,y)$ for $\ell=2n(Z)\leq2n$, by \ref{memb_chain}. We fix one such minor model, and we write $\mathbf{d}(T;x,y)$ for its description. By \cref{lem:input-models}.\textit{iii}, there are at most $t(n)$ different descriptions.

\medskip\noindent\emph{Leaf blocks that are $2$-trees.} We claim that at most $n\cdot t(n)$ leaf blocks of $G$ are $2$-trees. Suppose that there are more. For every such leaf block $Q$ with cut vertex $x_Q$, we consider the description $\mathbf{d}(Q,x_Q)$. As there are at most $t(n)$ descriptions, more than $n$ of these leaf blocks have the same description $\mathbf{d}$. (More than $(n-1)\cdot t(n)$ leaf blocks would be enough here; we use the larger number to have a shorter formula.) Let $Z$ be the input graph of $\mathbf{d}$, and let $\ell\leq n$ be the number of copies of $\mathbf{d}$. We choose $\ell$ of the leaf blocks with the description $\mathbf{d}$, and we denote them by $Q_1,\dots,Q_\ell$ and their cut vertices by $x_1,\dots,x_\ell$. Let $G'$ be the graph that is obtained from $G$ by deleting those vertices of $Q_1,\dots,Q_\ell$ that are not cut vertices. As $Q_1,\dots,Q_\ell$ are leaf blocks, $G'$ is connected, and it contains $x_1,\dots,x_\ell$. In $G$, we contract the connected set $V(G')$ to one vertex. The result is the daisy of $(Q_1,x_1),\dots,(Q_\ell,x_\ell)$. So, this daisy is a minor of $G$.

By \cref{lem:input-models}.\textit{i}, applied to the fixed minor model in $\mathscr D_\ell(Q_i,x_i)$, the rooted graph $(Q_i,x_i)$ admits part $i$ of $\mathbf{d}$ for every $i\in[\ell]$. By \cref{lem:input-models}.\textit{ii}, $Z$ is a minor of the daisy of $(Q_1,x_1),\dots,(Q_\ell,x_\ell)$, so $Z\leq G$. This contradicts $G\in\Gcal=\excl(\Zcal)$.

\medskip\noindent\emph{Blocks on a path that are $2$-trees.} Let $Q_1c_1Q_2\cdots c_{m-1}Q_m$ be a path of the block-cut tree, where $Q_1,\dots,Q_m$ are blocks and $c_1,\dots,c_{m-1}$ are cut vertices. We claim that at most $2n\cdot t(n)$ of the blocks $Q_1,\dots,Q_m$ are $2$-trees. Suppose that there are more. We assign to every $Q_i$ an ordered pair $(x_i,y_i)$ of distinct vertices: $x_i=c_{i-1}$ if $i>1$, and $y_i=c_i$ if $i<m$, while $x_1$ is an arbitrary vertex of $Q_1$ other than $y_1$, and $y_m$ is an arbitrary vertex of $Q_m$ other than $x_m$. More than $2n$ of the blocks that are $2$-trees have the same description $\mathbf{d}=\mathbf{d}(Q_i;x_i,y_i)$. Let $Z$ be the input graph of $\mathbf{d}$, and let $\ell\leq2n$ be the number of copies of $\mathbf{d}$. We choose $\ell$ of the blocks with the description $\mathbf{d}$, in the order of the path. We delete all vertices of $G$ that belong neither to a chosen block nor to a block between two chosen blocks on the path. Then, for every two consecutive chosen blocks, we contract the union of the blocks between them to one vertex. If there is no block between them, they already have a common vertex. The result is the chain of the $\ell$ chosen blocks with their ordered pairs. As for the leaf blocks, \cref{lem:input-models} shows that $Z$ is a minor of this chain, so $Z\leq G$, a contradiction.

\medskip\noindent\emph{Blocks that are not $2$-trees.} As in the proof of \cref{lem:planttree}, let $s$ be the number of the leaf blocks (or of the blocks on a path of the block-cut tree) that are not $2$-trees. If $s\geq1$, then contractions of $G$ give a connected graph whose blocks are $s$ copies of $K_4$. If $s>\ell_j$, then the density of this graph is at least $a_j$ by \cref{obs:K4blocks}, so $G$ contains a graph of $\Fge{a_j}$ as a minor. This contradicts the hypothesis on $G$. So, $s\leq\ell_j$. We need the hypothesis that $G$ excludes every graph in $\Fge{a_j}$, because a class of limiting density less than $a_j$ can contain graphs of density at least $a_j$.

\medskip\noindent\emph{Conclusion.} The block-cut tree of $G$ has at most $u_j$ leaves, and each of its paths contains at most $p_j$ blocks. As in the last step of the proof of \cref{lem:planttree}, the block-cut tree has at most $1+u_j(p_j-1)=b_j^*(n)$ nodes.
\end{proof}

\begin{lemma}\label{lem:input-gap}
Let $\Zcal$ be a finite set of graphs, let $\Gcal=\excl(\Zcal)$, and let $n=\sum_{Z\in\Zcal}n(Z)$. Let $j\geq2$, let $b_j^*(n)$ be the number of \cref{lem:input-planttree}, and let
\[
 n_j^*(n)=(2j-1)\cdot\bigl(j\cdot b_j^*(n)+1\bigr).
\]
If $\delta(\Gcal)<a_j$, then $\Gcal$ has density gap $\frac1{j\cdot n_j^*(n)}$ below $a_j$, that is,
\[
 \delta(\Gcal)\leq a_j-\frac1{j\cdot n_j^*(n)}.
\]
We have $n_j^*(n)=\Ocal\!\left(j^2(n\cdot t(n)+j)^2\right)$. In particular, $n_j^*(n)\leq
2^{\Ocal(n\log n)}\cdot j^{\Ocal(1)}$ if $n\geq2$.
\end{lemma}

\noindent In \cref{thm:acc}, the number $n_j(2n)\leq2^{\Ocal(j)}n^2$ is exponential in $j$ and polynomial in $n$. In \cref{lem:input-gap}, the number $n_j^*(n)$ is polynomial in $j$ and exponential in $n\log n$. This is better if $j$ is large.

\begin{proof}
Let $b=a_j-\frac{1}{j\cdot n_j^*(n)}$. As $n_j^*(n)>j-1$ and $a_j-a_{j-1}=\frac{1}{j(j-1)}$, we have $b>a_{j-1}$.

\emph{Step 1. Every connected graph $X\in\Gcal$ that excludes every graph in $\Fge{a_j}$ satisfies $d(X)\leq b$.} %
This is the analog of \cref{lem:gap}, and the proof is similar. Let $X$ be such a graph. Every minor of $X$ has density less than $a_j$, because otherwise $X$ would contain a graph of $\Fge{a_j}$ as a minor. Among the minors of $X$ of maximum density, let $H$ be one that minimizes $n(H)+m(H)$. So, $H$ is strictly minor-balanced, and therefore connected, and $d(X)\leq d(H)<a_j$. If $d(H)<a_{j-1}$, then $d(X)<a_{j-1}<b$.

Suppose that $d(H)\geq a_{j-1}$. By \cref{lem:structure}, $H$ has a spanning subgraph $R$ with at most $2j-1$ connected components such that every block of $R$ with more than one vertex is a $(j+1)$-vertex $2^=$-plant. Every connected component of $R$ is a minor of $X$. So, it belongs to $\Gcal$ and excludes every graph in $\Fge{a_j}$. By \cref{lem:input-planttree}, it has at most $b_j^*(n)$ blocks with more than one vertex. Each of these blocks has $j+1$ vertices, so the connected component has at most $j\cdot b_j^*(n)+1$ vertices. Hence, $n(H)\leq n_j^*(n)$. As $d(H)<a_j=\frac{2j-1}{j}$, the integer $(2j-1)n(H)-jm(H)$ is positive, so it is at least one, and
\[
 a_j-d(X)\geq a_j-d(H)=\frac{(2j-1)n(H)-jm(H)}{j\cdot n(H)}\geq\frac{1}{j\cdot n(H)}\geq\frac1{j\cdot n_j^*(n)}.
\]

\emph{Step 2. We have $\delta(\Gcal)\leq b$.} We apply \cref{lem:edge-counting} with $\Rcal=\Fge{a_j}$, $k=2n$, $p=n$, and the number $b$. As in the proof of \cref{thm:acc}, the set $\Fge{a_j}$ is finite, consists of connected graphs, and contains a planar graph. By \cref{lem:input-exclusion}, the class $\Gcal$ excludes every graph in $\Ycal_{j,2n}$ and the graph $n\cdot F$ for every $F\in\Fge{a_j}$. By Step~1, $m(X)\leq b\cdot n(X)$ for every connected graph $X$ that excludes every graph in $\Fge{a_j}$ and is a subgraph of a graph in $\Gcal$. So, \cref{lem:edge-counting} gives $\delta(\Gcal)\leq b$.

\emph{The size of $n_j^*(n)$.} As $\ell_j<j$, we have $u_j\leq n\cdot t(n)+j$ and $p_j\leq2(n\cdot t(n)+j)$. So, $b_j^*(n)=\Ocal\!\left((n\cdot t(n)+j)^2\right)$ and $n_j^*(n)=\Ocal\!\left(j^2(n\cdot t(n)+j)^2\right)$. Finally, $t(n)=(2n+2)^{12n}=2^{\Ocal(n\log n)}$ if $n\geq2$.
\end{proof}

\paragraph{The algorithm.}
The following theorem contains the main algorithm of this paper. \cref{compact:fig:algorithm} shows its steps.

\begin{theorem}
\label{twoalg:thm:compute}
There is an algorithm that, given a finite set $\Zcal$ of graphs, either correctly reports that
$\delta(\excl(\Zcal))\geq2$ or outputs $\delta(\excl(\Zcal))$.
Its running time is
\[
 2^{\,2^{\Ocal(n\log n)}}\qquad\text{for $n\geq2$, where $n=\sum_{Z\in\Zcal}n(Z)$.}
\]
\end{theorem}

\begin{proof}
\emph{Preparation.} If $\Zcal=\emptyset$, then $\Gcal$ is the class of all graphs, and we report that $\delta(\Gcal)\geq2$. If some graph in
$\Zcal$ has no edge, then $\Gcal$ is finite, and we output $-\infty$. In the other cases, $n\geq2$ and $\delta(\Gcal)\geq0$. We set
$k=2n$. So, $k\geq4$.

\medskip\noindent\emph{Step 1: we decide whether $\delta(\Gcal)\geq2$.} By \cref{thmA}.\textit{iii},
\[
 \cobs(\Clt2)=\Pge2\cup\{\Dcal(K_4),\Ccal(K_4),\Mcal,\Fan\}.
\]
By \cref{densitytwo:thm:Fge2}, the set $\Fge2$ has exactly twenty members $F_1,\dots,F_{20}$, and each of them has at most eleven vertices. So, $\cobs(\Clt2)$ has $24$ members. For each of these $24$ classes, we test with \cref{compact:lem:obstests} whether the class contains a graph of $\Zcal$. If one of the classes contains no graph of $\Zcal$, then this class is contained in $\Gcal$ by \eqref{eq:smyth}. Its limiting density is at least two, and we report that $\delta(\Gcal)\geq2$.

Suppose now that each of the $24$ classes contains a graph of $\Zcal$. By \cref{lem:membership}, the input graphs in the four classes $\Dcal(K_4)$, $\Ccal(K_4)$, $\Mcal$, and $\Fan$ are minors of $\mathscr D_n(K_4)$, $\mathscr C_{2n}(K_4)$, $\mathscr M_n$, and $\mathscr F_n$, respectively. So, $\Gcal$ excludes $\mathscr D_k(K_4)$, $\mathscr C_k(K_4)$, $\mathscr M_k$, and $\mathscr F_k$, that is, every graph in $\Ucal_k$. For every $F\in\Fge2$, the class $\Gcal$ does not contain $\Gcal^F$. In particular, this holds for every $F$ in the subset $\Wcal_k$ of $\Fge2$. So, $\Gcal$ satisfies the hypotheses of \cref{twoalg:lem:cutoff}. We compute the number $e_k$ from \eqref{twoalg:eq:constants}. \cref{twoalg:lem:cutoff} gives the density gap $\frac1{e_k}$
below $2$:
\begin{equation}\label{twoalg:eq:input-cutoff}
 \delta(\Gcal)\leq2-\frac1{e_k}=a_{e_k}<a_{e_k+1}.
\end{equation}

\medskip\noindent\emph{Step 2: we find the interval.} We test whether $\delta(\Gcal)<1$. If the answer is positive, we continue as in Case~1 in the proof of
\cref{thm:compute}. Suppose that $\delta(\Gcal)\geq1$. If $\delta(\Gcal)<a_i$, then $\delta(\Gcal)<a_{i'}$ for every $i'\geq i$. By \eqref{twoalg:eq:input-cutoff}, $\delta(\Gcal)<a_i$ for $i=e_k+1$. So, a binary search in the set $\{2,\dots,e_k+1\}$ with the tests of
\cref{thm:decide:strict} finds the smallest integer $j\geq2$ with $\delta(\Gcal)<a_j$. We have
$a_{j-1}\leq\delta(\Gcal)<a_j$.

\medskip\noindent\emph{Step 3: we find the value.} Let $u=n_j^*(n)$. By \cref{lem:input-gap},
$\delta(\Gcal)\leq a_j-\frac{1}{ju}$. As $u\geq j-1$, \cref{lem:candidates}.\textit{i} with $i=j$ gives $\delta(\Gcal)\in\Delta_j(u)$. We compute the finite set $\Delta_j(u)$ from \eqref{twoalg:eq:candidates} and sort its elements. If $\delta(\Gcal)\leq x$, then $\delta(\Gcal)\leq x'$ for every $x'\geq x$. So, a binary search with the tests of
\cref{thm:decide:nonstrict} finds the smallest $x\in\Delta_j(u)$ with $\delta(\Gcal)\leq x$. As $\delta(\Gcal)$ belongs to $\Delta_j(u)$, we have $x=\delta(\Gcal)$, and we output $x$.

\medskip\noindent\emph{The running time.} We first bound the numbers that occur in the algorithm. By \cref{lem:endpoint-constants} with $k=2n$,
\[
 e_k\leq2^{\Ocal(n\log n)},\qquad\text{so}\qquad j\leq e_k+1\leq2^{\Ocal(n\log n)}.
\]
By \cref{lem:input-gap}, $u=n_j^*(n)\leq2^{\Ocal(n\log n)}\cdot j^{\Ocal(1)}\leq2^{\Ocal(n\log n)}$.
\begin{itemize}
\item \emph{Step~1.} We apply \cref{compact:lem:obstests} with $s=11$ to $24$ classes. This takes $\Ocal(n)$ time.
\item \emph{Step~2.} The binary search uses $\Ocal(\log(e_k+1))=\Ocal(n\log n)$ tests. Each test takes
$2^{\poly(j')}\cdot n$ time for some $j'\leq e_k+1$, by \cref{thm:decide:strict}. As $\poly(2^{\Ocal(n\log n)})=2^{\Ocal(n\log n)}$, this time is at most $2^{\,2^{\Ocal(n\log n)}}$. If $\delta(\Gcal)<1$, then Case~1 in the proof of \cref{thm:compute} takes $2^{\poly(n)}$ time.
\item \emph{Step~3.} By \cref{lem:candidates}.\textit{ii}, the set $\Delta_j(u)$ has at most $2ju+1\leq2^{\Ocal(n\log n)}$ elements. Each element is a rational number whose numerator and denominator have $\Ocal(n\log n)$ bits. So, we can compute and sort $\Delta_j(u)$ within the bound of the theorem. The binary search uses $\Ocal(n\log n)$ tests. By \cref{lem:candidates}.\textit{iii}, $v(x)\leq(3j-1)u\leq2^{\Ocal(n\log n)}$ for every $x\in\Delta_j(u)$. By \cref{thm:decide:nonstrict}, each test takes
\[
 2^{\poly(v(x))}\cdot n\leq2^{\,2^{\Ocal(n\log n)}}
\]
time.
\end{itemize}
The sum of these running times is $2^{\,2^{\Ocal(n\log n)}}$.
\end{proof}

\begin{remark}\label{rem:expo}
\label{twoalg:rem:runtime}
\emph{Running time.} For every fixed $j$, the algorithm of \cref{thm:compute} takes $2^{\poly(n)}$ time, while the algorithm of \cref{twoalg:thm:compute} takes $2^{\,2^{\Ocal(n\log n)}}$ time. Without descriptions, the density gap of \cref{thm:acc} would give a triple-exponential running time. We do not know whether there is an algorithm for \cref{twoalg:thm:compute} with running time $2^{\poly(n)}$. Three of our bounds are not polynomial in $n$, and they lead to the double-exponential running time:
\begin{itemize}
\item the bound $e_k=2^{\Ocal(k\log k)}$ of \cref{lem:endpoint-constants}, because already Step~2 uses tests for strict thresholds $a_{j'}$ with $j'\leq e_k+1$;
\item the bound $t(n)=(2n+2)^{12n}$ for the number of descriptions in \cref{lem:input-models}, which gives $u=2^{\Ocal(n\log n)}$;
\item the bound $v(x)\leq(3j-1)u$ for the tests of \cref{thm:decide:nonstrict}.
\end{itemize}
It is not possible to replace the first bound by a polynomial bound, because the index $j$ with $a_{j-1}\leq\delta(\Gcal)<a_j$ can be exponential in $n$; see \cref{ex:expindex}. So, an algorithm with running time $2^{\poly(n)}$ would need another method for the tests with large $j'$: the algorithm of \cref{thm:decide:strict} enumerates all $2$-trees with $j'+1$ vertices.

\emph{Certificates.} The algorithm of \cref{twoalg:thm:compute} can also output a reason for its answer in Step~1. If it reports that $\delta(\Gcal)\geq2$, then the reason is a class of \cref{thmA}.\textit{iii} that is contained in $\Gcal$. If $\delta(\Gcal)<2$, then the reason is a set of minor models: for each of the $24$ classes, the minor model of a graph $Z\in\Zcal$ in a graph of this class.
\end{remark}

\begin{figure}[!htb]
\centering
\begin{tikzpicture}
\begin{scope}
 \draw[ge] (90:0.9) -- (210:0.9) -- (330:0.9) -- cycle;
 \foreach \a in {90,210,330} \node[gv] at (\a:0.9) {};
 \node[flabel] at (0,-1.75) {$T_0$, no $\mathscr F_3$};
 \node[fpanel] at (0,-2.35) {(a)};
\end{scope}
\begin{scope}[xshift=4.6cm]
 \draw[ge] (90:1.15) -- (210:1.15) -- (330:1.15) -- cycle;
 \draw[ge] (90:1.15) -- (150:1.15) -- (210:1.15) -- (270:1.15) -- (330:1.15) -- (30:1.15) -- cycle;
 \foreach \a in {90,210,330} \node[gv] at (\a:1.15) {};
 \foreach \a in {30,150,270} \node[gv sel] at (\a:1.15) {};
 \node[flabel] at (0,-1.75) {$T_1$, no $\mathscr F_5$};
 \node[fpanel] at (0,-2.35) {(b)};
\end{scope}
\begin{scope}[xshift=9.4cm]
 \draw[ge] (90:1.4) -- (210:1.4) -- (330:1.4) -- cycle;
 \draw[ge] (90:1.4) -- (150:1.4) -- (210:1.4) -- (270:1.4) -- (330:1.4) -- (30:1.4) -- cycle;
 \draw[ge] (0:1.4) -- (30:1.4) -- (60:1.4) -- (90:1.4) -- (120:1.4) -- (150:1.4) -- (180:1.4) -- (210:1.4) -- (240:1.4) -- (270:1.4) -- (300:1.4) -- (330:1.4) -- cycle;
 \foreach \a in {30,90,...,330} \node[gv] at (\a:1.4) {};
 \foreach \a in {0,60,...,300} \node[gv sel] at (\a:1.4) {};
 \node[flabel] at (0,-1.75) {$T_2$, no $\mathscr F_7$};
 \node[fpanel] at (0,-2.35) {(c)};
\end{scope}
\end{tikzpicture}
\caption{The first three graphs of the sequence in \cref{ex:expindex}: (a) $T_0$, (b) $T_1$, and (c) $T_2$. The orange vertices are the vertices that are added in the last step. The number of vertices of $T_i$ is $3\cdot2^i$, but the graph $T_i$ excludes the fan $\mathscr F_{2i+3}$, whose number of vertices is only $2i+4$.}
\label{fig_outerplanar}
\end{figure}
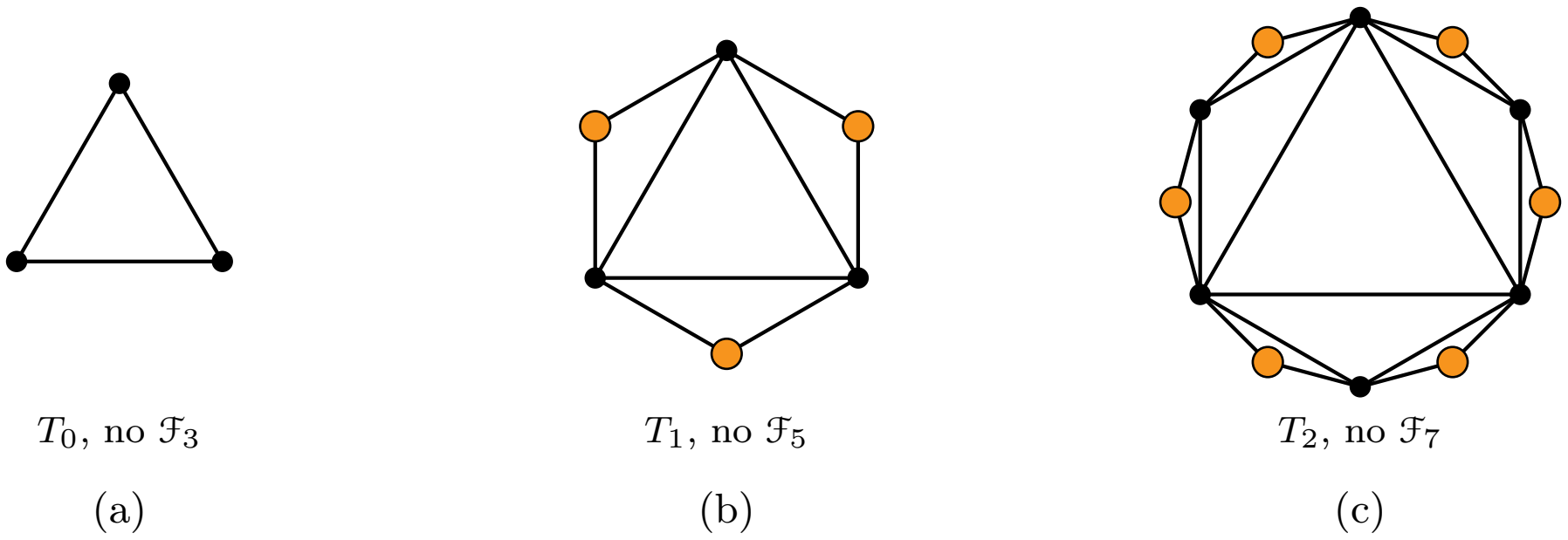

\begin{example}\label{ex:expindex}
We show that the index $j$ with $a_{j-1}\leq\delta(\Gcal)<a_j$ can be exponential in $n$. We define a sequence $T_0,T_1,\dots$ of outerplanar $2$-trees; see \cref{fig_outerplanar}. Let $T_0=K_3$. For $i\geq0$, we draw $T_i$ in the plane such that all vertices lie on the boundary of the outer face, and $T_{i+1}$ is obtained from $T_i$ by adding, for every edge $e$ on the boundary of the outer face, a new vertex that is adjacent to exactly the two endpoints of $e$. So, $T_i$ is an outerplanar $2$-tree with $3\cdot2^i$ vertices.

\emph{The graph $T_i$ excludes the fan $\mathscr F_{2i+3}$.} We use induction on $i$. The graph $T_0$ has three vertices, and $\mathscr F_3$ has four vertices, so the statement holds for $i=0$. Suppose that $T_i$ excludes $\mathscr F_{2i+3}$, and that $T_{i+1}$ contains a minor model of $\mathscr F_{2i+5}$. We choose a minor model whose branch sets contain as few vertices as possible in total. Let $w$ be a vertex of $T_{i+1}$ that does not belong to $T_i$, and let $u$ and $v$ be its two neighbors, which are adjacent. Suppose that $w$ belongs to a branch set $X$ with $X\neq\{w\}$. The set $X$ is connected, so it contains $u$ or $v$, and we assume that $u\in X$. The set $X\setminus\{w\}$ is connected, because $u$ and $v$ are adjacent. If another branch set $Y$ contains $v$, then the edge $uv$ joins $X\setminus\{w\}$ to $Y$. So, we can remove $w$ from $X$ and still have a minor model of $\mathscr F_{2i+5}$, which contradicts the choice of the minor model. Therefore, every branch set that contains such a vertex $w$ is equal to $\{w\}$, and it represents a vertex of degree at most two of the fan $\mathscr F_{2i+5}$. This fan has exactly two vertices of degree at most two, which are the endpoints of its path. If we delete these two vertices, then we obtain the fan $\mathscr F_{2i+3}$, and its branch sets contain only vertices of $T_i$. So, $\mathscr F_{2i+3}$ is a minor of $T_i$, a contradiction.

\emph{The input.} Let $i\geq0$, let $\Zcal=\{K_4,K_{2,3},\mathscr F_{2i+3}\}$, and let $\Gcal=\excl(\Zcal)$. We have $n=4+5+(2i+4)=2i+13$. We show that $\delta(\Gcal)<2$ with \eqref{eq:decision} and \cref{thmA}.\textit{iii}. The classes $\Dcal(K_4)$ and $\Ccal(K_4)$ contain $K_4$, the class $\Mcal$ contains $K_{2,3}$, and the class $\Fan$ contains $\mathscr F_{2i+3}$. Every graph in $\Fge2$ has density at least two, so it contains $K_4$ as a minor by \ref{F1}, and its packing class contains $K_4$. So, every class of $\cobs(\Clt2)$ contains a graph of $\Zcal$, and $\delta(\Gcal)<2$.

On the other hand, the three graphs in $\Zcal$ are $2$-connected, and none of them is a minor of $T_i$: outerplanar graphs exclude $K_4$ and $K_{2,3}$, and we have shown that $T_i$ excludes $\mathscr F_{2i+3}$. By \cref{cor:localize}, no graph of $\Zcal$ is a minor of a daisy $\mathscr D_k(T_i,x)$. So, $\Dcal(T_i,x)\subseteq\Gcal$. The graph $T_i$ has $3\cdot2^i$ vertices, so $\delta(\Gcal)\geq a_{3\cdot2^i-1}$ by \ref{dens_2tree}. Therefore, the index $j$ with $a_{j-1}\leq\delta(\Gcal)<a_j$ is at least $3\cdot2^i$, which is $2^{\Omega(n)}$.
\end{example}

\section{Conclusion}\label{sec:conclusion}

This section summarizes the results and describes which bounds may be improved and which thresholds are not covered.

\paragraph{What was proved.}
We determined the class obstruction sets of the properties $\delta(\Gcal)\leq r$ and $\delta(\Gcal)<r$ for every real number $r<2$ (\cref{thm:allthresholds}), and the class obstruction set of the property $\delta(\Gcal)<2$ (\cref{thmA}.\textit{iii}). All these sets are finite. So, the conjecture of \cite[Conjecture~6.1]{KominatosMT26Obstructions}, which says that $\cobs(\Cle r)$ and $\cobs(\Clt r)$ are finite for every rational number $r$, holds for every rational number $r<2$, and $\cobs(\Clt2)$ is finite. A second conjecture \cite[Conjecture~6.2]{KominatosMT26Obstructions} asks for an explicit bound, as a function of $r$, on the numbers of vertices of the graph obstructions of the classes in $\cobs(\Cle r)$ and $\cobs(\Clt r)$. For $1\leq r<2$, \cref{cor:uniform-bound} contains such a bound; for $r<1$, see \cite[Lemma~4.11]{KominatosMT26Obstructions}. We also obtained algorithms that compare the limiting density of $\excl(\Zcal)$ with a number $r<2$, and algorithms that compute this limiting density if it is smaller than two (\cref{tab:algorithms}).

\paragraph{The sizes and the number of the graphs in $\Fgt r$ and $\Fge r$.}
For $1\leq r<2$, the maximum number of vertices of a graph in $\Fgt r$ and in $\Fge r$ is known (\cref{thm:exact-size}). The $K_4$-minor-free graphs in $\Fgt{a_j}$ and in $\Fge{a_j}$ are determined by \cref{cor:partitions}. We do not have a similar description of the graphs in these sets that contain $K_4$ as a minor. By \cref{thm:block-criterion}, it is enough to determine the possible blocks of these graphs. A related question is how fast the number $|\Fge{a_j}|$ grows with $j$. We have $|\Fge{a_1}|=1$ and $|\Fge{a_2}|=30$ (\cref{tab:firstcases}). By \cref{thm:bounds}, the graphs in $\Fge{a_j}$ have $\Ocal(j^2)$ vertices and $\Ocal(j^2)$ edges, so $|\Fge{a_j}|\leq2^{\Ocal(j^2\log j)}$ for $j\geq2$. In contrast, $|\mathbb{D}_j|$ and $|\mathbb{C}_j|$ are at most exponential in $j$ (\cref{tab:small}).

\paragraph{The running time of the algorithm for values below two.}
For a fixed $j$, the algorithm of \cref{thm:compute} takes $2^{\poly(n)}$ time. The algorithm of \cref{twoalg:thm:compute} takes $2^{\,2^{\Ocal(n\log n)}}$ time. We do not know whether there is an algorithm that, given a finite set $\Zcal$ of graphs, either outputs $\delta(\excl(\Zcal))$ or correctly reports that $\delta(\excl(\Zcal))\geq2$ in $2^{\poly(n)}$ time. \cref{rem:expo} explains which bounds of our proof lead to the double-exponential running time. A first step is to decide whether $\delta(\excl(\Zcal))<a_j$ in $2^{\poly(n)}$ time, where $j$ is part of the input and is written in binary. By \cref{ex:expindex}, such an algorithm cannot enumerate the $2$-trees with $j+1$ vertices.

\paragraph{Thresholds that are at least two.}
The results of this paper do not cover the property $\delta(\Gcal)\leq2$ and the thresholds $r>2$. There are two reasons why the proof does not extend to them. First, the lower bound of \cref{cor:plantcount} on the number of edges of a graph $G$ is smaller than $2n(G)$, so it gives no bound on the sizes of the graphs in $\Fgt r$ if $r\geq2$. Second, the daisy classes and the chain classes in \cref{thmA} and the classes $\Mcal$ and $\Fan$ have limiting density at most two. So, they are not class obstructions of $\Cle r$ if $r\geq2$, and other sequences of graphs are needed. In contrast, the Erd\H{o}s--P\'osa property (\cref{prop:EP}) can be used for every $r<3$: there are planar graphs with density greater than $r$, so $\Fgt r$ contains a planar graph. For $r\geq3$, the set $\Fgt r$ contains no planar graph, because every planar graph has density smaller than three. A first step for the property $\delta(\Gcal)\leq2$ is to determine the set $\Fgt2$, in the same way as Appendix~\ref{sec:density-two} determines the set $\Fge2$.

\subsection*{AI statement}\label{sec:ai-statement}
All ideas and proofs of this paper were produced by the authors, except for the ideas of
\cref{densitytwo:thm:Fge2}, \cref{prop:rt-estimates}, and \cref{cor:gap-constants}, and of their
proofs, which were produced by large language models under the guidance of the authors.
We also used large language models to partially write and revise the text, including drafts of parts of the
proofs, to find and correct errors in the proofs, and to draw most of the figures. The programs that
we used for \cref{fig_xy}, for the enumeration of the $227$ graphs in $\Fgt{\nicefrac32}$ (\cref{subsec:clssification}), and
for the check of the graphs with at most nine vertices in the proof of \cref{thm:fan-obstructions}
were also written by large language models.
The authors are responsible for the whole content of this paper.

\newpage

\appendix
\section{Obstruction bounds and special classes}
\label{app:daisy-chain-bounds}
\label{sec:second}

This appendix proves upper bounds for the numbers of vertices of the graph obstructions of the class obstructions of \cref{thmA}. It also determines the sets $\obs(\Ccal(K_4))$, $\obs(\Mcal)$, and $\obs(\Fan)$. The algorithms of \cref{sec:algo} use these bounds and these three sets. \cref{tab:bounds-status} and \cref{cor:uniform-bound} collect the bounds.

For a minor-closed class $\Lcal$, the set $\obs(\Lcal)$ consists of the minor-minimal graphs outside $\Lcal$. So, for every graph $H\in\obs(\Lcal)$ and every minor $J$ of $H$,
\begin{equation}\label{eq:minimality}
 \text{if $J\notin\Lcal$, then $J\cong H$.}
\end{equation}
We use \eqref{eq:minimality} in the following way: we find a minor $J$ of $H$ that has few vertices and does not belong to $\Lcal$, and we conclude that $n(H)=n(J)$.

\paragraph{Rooted graphs and branches.}
A \emph{rooted graph} $(R,r)$ is a graph $R$ together with a vertex $r\in V(R)$, its \emph{root}. A rooted graph $(H,h)$ is a \emph{rooted minor} of a rooted graph $(G,g)$ if there is a rooted minor model of $(H,h)$ in $(G,g)$, that is, a minor model of $H$ in $G$ in which $g$ is represented at $h$. If we contract an edge that is incident with the root, then the new vertex is the root of the new rooted graph.

Let $v$ be a vertex of a connected graph $G$, and let $A$ be a connected component of $G-v$. The rooted graph $(G[V(A)\cup\{v\}],v)$ is a \emph{branch} of $G$ at $v$. The number of vertices of a branch includes the root. For example, if $G=K_{1,3}$ and $v$ is the vertex of degree three, then $G$ has three branches at $v$, and each of them is a copy of $K_2$ with two vertices.

\subsection{Daisies}

In this subsection, $B$ is a connected graph with $b\geq3$ vertices, and $x$ is a vertex of $B$. We say that a rooted graph \emph{fits in $(B,x)$} if it is a rooted minor of $(B,x)$. A rooted graph that fits in $(B,x)$ has at most $b$ vertices, and all its rooted minors fit in $(B,x)$. For example, a connected rooted graph fits in $(K_3,x)$ if and only if it has at most three vertices. We say that a vertex $v$ of a connected graph $G$ is a \emph{$(B,x)$-center} of $G$ if every branch of $G$ at $v$ fits in $(B,x)$.

\begin{lemma}\label{compact:lem:daisycentre}
The following hold.
\begin{enumerate}[label=\textit{\roman*.},ref=Lemma~\thelemma.\roman*]
\item\label{dc_conn} A connected graph belongs to $\Dcal(B,x)$ if and only if it has a $(B,x)$-center.
\item\label{dc_size} If $v$ is a $(B,x)$-center of a connected graph $G$, then every connected component of $G-v$ has at most $b-1$ vertices.
\item\label{dc_disc} A disconnected graph $G$ belongs to $\Dcal(B,x)$ if and only if $G$ has a connected component $C$ such that $C$ belongs to $\Dcal(B,x)$ and all other connected components of $G$ are minors of $B-x$.
\end{enumerate}
\end{lemma}

\begin{proof}
\textit{i.} Let $G$ be a connected graph in $\Dcal(B,x)$. So, $G$ is a minor of a daisy $\mathscr D_k(B,x)$. Let $c$ be the center of this daisy. By \cref{obs:spanning}, there is a spanning minor model $\{X_u\mid u\in V(G)\}$ of $G$ in the daisy. Let $v$ be the vertex of $G$ with $c\in X_v$. We show that $v$ is a $(B,x)$-center of $G$.

Let $A$ be a connected component of $G-v$. The union of the branch sets $X_u$ with $u\in V(A)$ is a connected set that does not contain $c$, so it is contained in one petal $B'$ of the daisy. We claim that the sets $X_u$ with $u\in V(A)$ and the set $X_v\cap V(B')$ form a minor model of $G[V(A)\cup\{v\}]$ in $B'$, where $X_v\cap V(B')$ is the branch set of $v$.
\begin{itemize}
\item The set $X_v\cap V(B')$ is connected: it contains $c$, and a path of $X_v$ from a vertex of $B'$ to $c$ does not leave $B'$, because $c$ is the only vertex of $B'$ that has neighbors outside $B'$.
\item Let $u\in V(A)$ be a neighbor of $v$ in $G$. The daisy has an edge between $X_u$ and $X_v$. The endpoint of this edge in $X_u$ is a vertex of $B'$ different from $c$, so its other endpoint belongs to $X_v\cap V(B')$.
\end{itemize}
This proves the claim. The center $c$ is the copy of $x$ in the petal $B'$, and it is represented at $v$. So, the branch $(G[V(A)\cup\{v\}],v)$ fits in $(B,x)$.

Conversely, let $v$ be a $(B,x)$-center of a connected graph $G$, and let $k$ be the number of branches of $G$ at $v$. If $k=0$, then $G=K_1$, and $K_1$ belongs to $\Dcal(B,x)$. If $k\geq1$, we represent the $k$ branches in the $k$ petals of $\mathscr D_k(B,x)$, so that the center of the daisy is represented at $v$ in every petal. The union of the $k$ branch sets of $v$ is connected, because all of them contain the center. So, we obtain a minor model of $G$ in $\mathscr D_k(B,x)$.

\textit{ii.} Let $A$ be a connected component of $G-v$. The branch $(G[V(A)\cup\{v\}],v)$ fits in $(B,x)$, so $n(A)+1\leq b$.

\textit{iii.} Let $G$ be a disconnected graph in $\Dcal(B,x)$. We consider a minor model of $G$ in a daisy with the center $c$. At most one branch set contains $c$. So, there is a connected component $C$ of $G$ such that $c$ belongs to no branch set of a vertex outside $C$. The graph $C$ is a minor of $G$, so $C\in\Dcal(B,x)$. Let $C'$ be another connected component of $G$. The union of the branch sets of the vertices of $C'$ is a connected set that does not contain $c$. So, this set is contained in one petal and does not contain the copy $c$ of $x$. Hence, $C'$ is a minor of $B-x$.

Conversely, suppose that $G$ has a connected component $C$ with the two properties of the statement. We take a minor model of $C$ in a daisy $\mathscr D_k(B,x)$. For every other connected component $C'$ of $G$, we add one new petal to the daisy, and we represent $C'$ in this petal without the center. So, $G$ is a minor of a daisy.
\end{proof}

\begin{lemma}\label{lem:daisymember}
Let $B$ be a connected graph with $b\geq3$ vertices, and let $x\in V(B)$. Every graph $H\in\obs(\Dcal(B,x))$ has at most $3b-3$ vertices. If $H$ is disconnected, then $H$ has exactly two connected components, and each of them has at most $b$ vertices.
\end{lemma}

For example, let $B=K_3$. Then $3b-3=6$. By \cite[Lemma~4.2]{KominatosMT26Obstructions}, the set $\obs(\Dcal)$ consists of the cycle $C_4$, the graph obtained from $K_3$ by adding one leaf at each of two vertices, and the graph $2\cdot P_3$. The last graph has six vertices, so the bound of \cref{lem:daisymember} is attained for $B=K_3$.

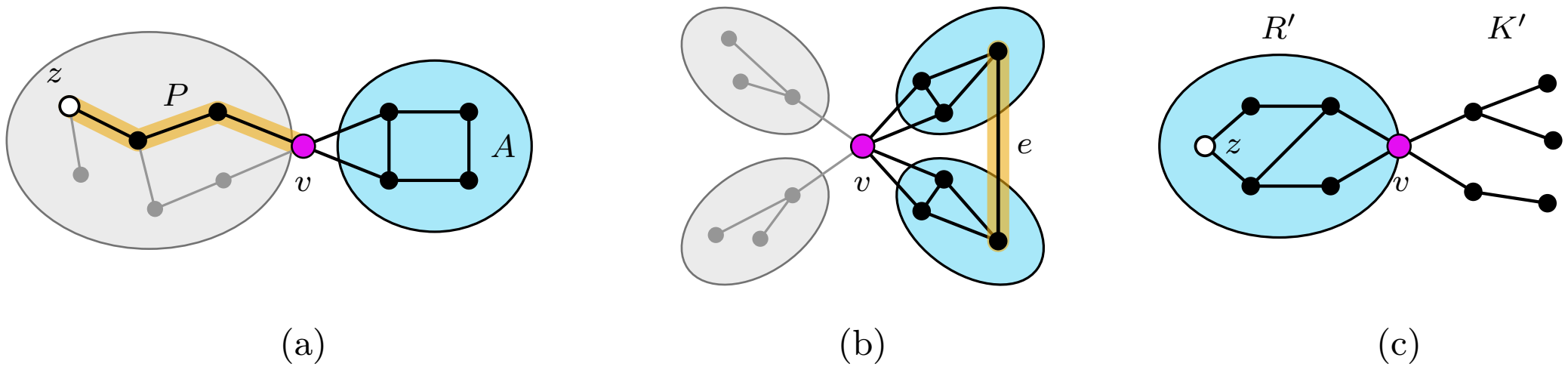
\begin{figure}[!htb]
\centering
\begin{tikzpicture}
\begin{scope}
 \draw[greg set] (-1.35,0.05) ellipse (1.25cm and 0.95cm);
 \draw[greg light] (1.15,0) ellipse (0.85cm and 0.75cm);
 \draw[ge mark] (-2.05,0.35) -- (-1.45,0.05) -- (-0.75,0.3) -- (0,0);
 \draw[ge] (-2.05,0.35) -- (-1.45,0.05) -- (-0.75,0.3) -- (0,0) (0,0) -- (0.75,0.3) -- (1.45,0.3) -- (1.45,-0.3) -- (0.75,-0.3) -- (0,0) (0.75,0.3) -- (0.75,-0.3);
 \draw[ge gray] (-1.45,0.05) -- (-1.3,-0.55) -- (-0.7,-0.3) -- (0,0) (-2.05,0.35) -- (-1.95,-0.25);
 \foreach \p in {(-1.45,0.05),(-0.75,0.3),(0.75,0.3),(1.45,0.3),(1.45,-0.3),(0.75,-0.3)} \node[gv] at \p {};
 \foreach \p in {(-1.3,-0.55),(-0.7,-0.3),(-1.95,-0.25)} \node[gv gray] at \p {};
 \node[gv white] at (-2.05,0.35) {};
 \node[gv ann] at (0,0) {};
 \node[flabel] at (0,-0.33) {$v$}; \node[flabel] at (-2.18,0.62) {$z$}; \node[flabel] at (-1.12,0.45) {$P$}; \node[flabel] at (1.75,0) {$A$};
 \node[fpanel] at (0,-1.75) {(a)};
\end{scope}
\begin{scope}[xshift=4.9cm]
 \foreach \t/\n in {35/e1,-35/e2} {
  \begin{scope}[rotate=\t]
   \draw[greg light] (1.15,0) ellipse (0.72cm and 0.45cm);
   \draw[ge] (0,0) -- (0.75,0.17) -- (1.45,0) -- (0.75,-0.17) -- (0,0) (0.75,0.17) -- (0.75,-0.17);
   \foreach \p in {(0.75,0.17),(0.75,-0.17)} \node[gv] at \p {};
   \coordinate (\n) at (1.45,0);
  \end{scope}}
 \foreach \t in {145,215} {
  \begin{scope}[rotate=\t]
   \draw[greg set] (1.15,0) ellipse (0.72cm and 0.45cm);
   \draw[ge gray] (0,0) -- (0.75,0) -- (1.2,0.15) (0.75,0) -- (1.5,-0.1);
   \foreach \p in {(0.75,0),(1.2,0.15),(1.5,-0.1)} \node[gv gray] at \p {};
  \end{scope}}
 \draw[ge hl] (e1) -- (e2);
 \node[gv] at (e1) {}; \node[gv] at (e2) {};
 \node[gv ann] at (0,0) {};
 \node[flabel] at (0,-0.33) {$v$}; \node[flabel] at (1.42,0) {$e$};
 \node[fpanel] at (0,-1.75) {(b)};
\end{scope}
\begin{scope}[xshift=9.6cm]
 \draw[greg light] (-1.05,0) ellipse (1.05cm and 0.8cm);
 \draw[ge] (0,0) -- (-0.6,0.35) -- (-1.3,0.35) -- (-1.7,0) -- (-1.3,-0.35) -- (-0.6,-0.35) -- (0,0) (-0.6,0.35) -- (-1.3,-0.35);
 \draw[ge] (0,0) -- (0.65,0.3) -- (1.3,0.55) (0.65,0.3) -- (1.35,0.05) (0,0) -- (0.65,-0.4) -- (1.3,-0.5);
 \foreach \p in {(-0.6,0.35),(-1.3,0.35),(-1.3,-0.35),(-0.6,-0.35),(0.65,0.3),(1.3,0.55),(1.35,0.05),(0.65,-0.4),(1.3,-0.5)} \node[gv] at \p {};
 \node[gv white] at (-1.7,0) {};
 \node[gv ann] at (0,0) {};
 \node[flabel] at (0.02,-0.33) {$v$}; \node[flabel] at (-1.45,0) {$z$};
 \node[flabel] at (-1.05,1.05) {$R'$}; \node[flabel] at (0.95,1.05) {$K'$};
 \node[fpanel] at (0,-1.75) {(c)};
\end{scope}
\end{tikzpicture}
\caption{The proof of \cref{lem:daisymember}. (a) \cref{cl:centerplace}: the branch that consists of $v$ (magenta) and the component $A$ (light blue) does not fit in $(B,x)$. If $z\notin V(A)$ (white), then we contract the path $P$ (gold) and obtain this branch as a rooted minor of the branch at $z$ that contains $A$. (b) The connected components of $(H-e)-v$ have at most $b-1$ vertices. The edge $e$ (gold) joins two of them (light blue), so the connected components of $H-v$ have at most $2b-2$ vertices. (c) The graph $J=R'\cup K'$. A $(B,x)$-center $z$ (white) of $J$ would belong to $R'$, but then the tree $K'$ with $b$ vertices would be contained in one connected component of $J-z$.}
\label{fig_daisybound}
\end{figure}

\begin{proof}
We first prove a claim about the possible positions of a $(B,x)$-center.

\begin{claim}\label{cl:centerplace}
Let $v$ be a vertex of a connected graph $G$, and let $A$ be a connected component of $G-v$ such that the branch $(R,v)$ with $R=G[V(A)\cup\{v\}]$ does not fit in $(B,x)$. Then every $(B,x)$-center of $G$ belongs to $V(A)$.
\end{claim}

\begin{claimproof}
Suppose, for a contradiction, that $G$ has a $(B,x)$-center $z$ outside $V(A)$. The branch $(R,v)$ does not fit in $(B,x)$, so $v$ is not a $(B,x)$-center, and $z\neq v$. Every connected component of $G-v$ contains a neighbor of $v$, so the graph $G-V(A)$ is connected, and it contains a path $P$ from $z$ to $v$; see \cref{fig_daisybound}(a). The set that consists of $V(A)$ and of the vertices of $P$ different from $z$ is connected, so it is contained in one branch $(R_z,z)$ of $G$ at $z$. In $R_z$, we delete all vertices that do not belong to $V(A)\cup V(P)$, and we contract $P$ to one vertex, which is the new root. The vertex $v$ is the only vertex of $P$ with neighbors in $A$, so the result is $(R,v)$. Hence, $(R,v)$ is a rooted minor of $(R_z,z)$. The branch $(R_z,z)$ fits in $(B,x)$, so $(R,v)$ fits in $(B,x)$, a contradiction.
\end{claimproof}

Let $H\in\obs(\Dcal(B,x))$.

\emph{Case 1: $H$ is connected.} We have $K_1\in\Dcal(B,x)$, so $H$ has an edge $e$. By the minimality of $H$, the graph $H-e$ belongs to $\Dcal(B,x)$. We choose a vertex $v$ of $H$ as follows.
\begin{itemize}
\item If some connected component of $H-e$ is not a minor of $B-x$, then this component belongs to $\Dcal(B,x)$, and we choose a $(B,x)$-center $v$ of this component. By \ref{dc_disc}, all other connected components of $H-e$ are minors of $B-x$.
\item If all connected components of $H-e$ are minors of $B-x$, then $v$ is an arbitrary vertex of $H$.
\end{itemize}
In both cases, every connected component of $(H-e)-v$ has at most $b-1$ vertices, by \ref{dc_size} and because $B-x$ has $b-1$ vertices. If we add the edge $e$ again, then at most two connected components are joined; see \cref{fig_daisybound}(b). Therefore, every connected component of $H-v$ has at most $2b-2$ vertices.

As $H\notin\Dcal(B,x)$, the vertex $v$ is not a $(B,x)$-center of $H$ by \ref{dc_conn}. So, there is a connected component $A$ of $H-v$ such that the branch $(R,v)$ with $R=H[V(A)\cup\{v\}]$ does not fit in $(B,x)$. Let $K=H-V(A)$. The graphs $R$ and $K$ are connected, $v$ is their only common vertex, and $n(R)\leq2b-1$.

If $n(K)\leq b-1$, then
\[
 n(H)=n(R)+n(K)-1\leq(2b-1)+(b-1)-1=3b-3.
\]

Suppose now that $n(K)\geq b$. We define a minor $J$ of $H$ with at most $2b$ vertices.
\begin{itemize}
\item Let $K'$ be a tree with exactly $b$ vertices that is a subgraph of $K$ and contains $v$. We obtain $K'$ from a spanning tree of $K$ if we repeatedly delete a leaf different from $v$.
\item If $n(A)\leq b$, let $R'=R$. If $n(A)>b$, let $R'$ be obtained from $R$ by contracting edges of the connected graph $A$ until exactly $b$ vertices of $A$ remain. In both cases, $n(R')\leq b+1$, and the rooted graph $(R',v)$ does not fit in $(B,x)$. In the first case, this holds by the choice of $A$. In the second case, it holds because $R'$ has more vertices than $B$.
\item Let $J=R'\cup K'$. The vertex $v$ is the only common vertex of $R'$ and $K'$.
\end{itemize}
We show that $J\notin\Dcal(B,x)$. Suppose, for a contradiction, that $J\in\Dcal(B,x)$. By \ref{dc_conn}, $J$ has a $(B,x)$-center $z$. The rooted graph $(R',v)$ is a branch of $J$ at $v$ that does not fit in $(B,x)$. By \cref{cl:centerplace}, $z$ is a vertex of $R'$ different from $v$; see \cref{fig_daisybound}(c). So, the tree $K'$ is contained in one connected component of $J-z$. This component has at least $b$ vertices, which contradicts \ref{dc_size}. Hence, $J\notin\Dcal(B,x)$. By \eqref{eq:minimality}, we have $H\cong J$, and
\[
 n(H)=n(R')+n(K')-1\leq(b+1)+b-1=2b\leq3b-3,
\]
where the last inequality holds because $b\geq3$.

\emph{Case 2: $H$ is disconnected.} Every connected component of $H$ is a proper minor of $H$, so it belongs to $\Dcal(B,x)$. As $H\notin\Dcal(B,x)$, \ref{dc_disc} implies that $H$ has two connected components $A_1$ and $A_2$ that are not minors of $B-x$. For $i\in\{1,2\}$, let $A_i'=A_i$ if $n(A_i)\leq b$, and otherwise let $A_i'$ be a graph with exactly $b$ vertices that is obtained from $A_i$ by contracting edges. The connected graph $A_i'$ is not a minor of $B-x$: this holds by the choice of $A_i$ if $A_i'=A_i$, and otherwise $A_i'$ has more vertices than $B-x$. By \ref{dc_disc}, the disjoint union $J$ of $A_1'$ and $A_2'$ does not belong to $\Dcal(B,x)$. As $J$ is a minor of $H$, \eqref{eq:minimality} gives $H\cong J$. So, $H$ has exactly two connected components, each of them has at most $b$ vertices, and $n(H)\leq2b\leq3b-3$.
\end{proof}

\subsection{Chains}\label{app:chain-bounds}

In this subsection, $B$ is a connected graph with $b\geq3$ vertices, $x$ and $y$ are two distinct vertices of $B$, and $\Lcal=\Ccal(B;x,y)$. We write $B_1,\dots,B_k$ for the copies of $B$ in the chain $\mathscr C_k(B;x,y)$, in the order of the chain, and $c_0,\dots,c_k$ for its terminals. So, $c_{i-1}$ is the copy of $x$ in $B_i$, and $c_i$ is the copy of $y$ in $B_i$. We call $c_0$ the \emph{first terminal} and $c_k$ the \emph{last terminal} of the chain.

The main result of this subsection is \cref{lem:chainmember}: every graph in $\obs(\Lcal)$ has at most $4b$ vertices. The proof has three steps. First, we describe how a graph in $\Lcal$ can be composed of smaller rooted graphs (\cref{chainbound:lem:basic} and \cref{chainbound:lem:ends}). Then we bound the numbers of vertices of the minimal rooted graphs that cannot be placed at the beginning or at the end of a chain (\cref{chainbound:lem:root} and \cref{chainbound:lem:one-end}). Finally, we use these bounds for the branches of a graph in $\obs(\Lcal)$.

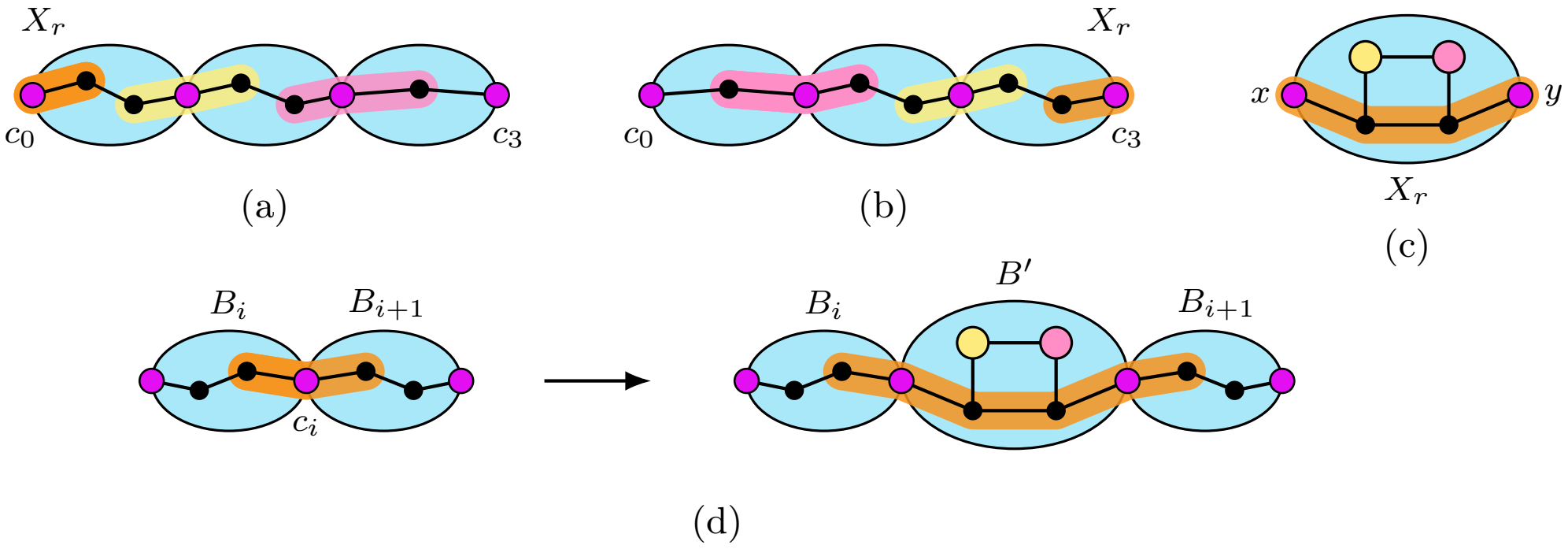
\begin{figure}[!htb]
\centering
\begin{tikzpicture}
\newcommand{\copyat}[2]{\draw[greg light] (#1,#2) ellipse (0.65cm and 0.42cm);}
\begin{scope}
 \foreach \i in {1,2,3} \copyat{1.3*\i-0.65}{0}
 \draw[bset=figOrange] (0,0) -- (0.45,0.12);
 \draw[bset=figYellow] (0.85,-0.08) -- (1.3,0) -- (1.75,0.1);
 \draw[bset=figPink] (2.2,-0.08) -- (2.6,0) -- (3.25,0.05);
 \draw[ge] (0,0) -- (0.45,0.12) -- (0.85,-0.08) -- (1.3,0) -- (1.75,0.1) -- (2.2,-0.08) -- (2.6,0) -- (3.25,0.05) -- (3.9,0);
 \foreach \p in {(0.45,0.12),(0.85,-0.08),(1.75,0.1),(2.2,-0.08),(3.25,0.05)} \node[gv] at \p {};
 \foreach \i in {0,1,2,3} \node[gv ann] at (1.3*\i,0) {};
 \node[flabel] at (0.1,0.62) {$X_r$}; \node[flabel] at (-0.1,-0.36) {$c_0$}; \node[flabel] at (4.0,-0.36) {$c_3$};
 \node[fpanel] at (1.95,-0.95) {(a)};
\end{scope}
\begin{scope}[xshift=5.2cm]
 \foreach \i in {1,2,3} \copyat{1.3*\i-0.65}{0}
 \draw[bset=figPink] (0.65,0.05) -- (1.3,0) -- (1.75,0.1);
 \draw[bset=figYellow] (2.2,-0.08) -- (2.6,0) -- (3.0,0.1);
 \draw[bset=figOrange] (3.45,-0.08) -- (3.9,0);
 \draw[ge] (0,0) -- (0.65,0.05) -- (1.3,0) -- (1.75,0.1) -- (2.2,-0.08) -- (2.6,0) -- (3.0,0.1) -- (3.45,-0.08) -- (3.9,0);
 \foreach \p in {(0.65,0.05),(1.75,0.1),(2.2,-0.08),(3.0,0.1),(3.45,-0.08)} \node[gv] at \p {};
 \foreach \i in {0,1,2,3} \node[gv ann] at (1.3*\i,0) {};
 \node[flabel] at (3.85,0.62) {$X_r$}; \node[flabel] at (-0.1,-0.36) {$c_0$}; \node[flabel] at (4.0,-0.36) {$c_3$};
 \node[fpanel] at (1.95,-0.95) {(b)};
\end{scope}
\begin{scope}[xshift=10.6cm]
 \draw[greg light] (0.95,0.05) ellipse (0.95cm and 0.62cm);
 \draw[bset=figOrange] (0,0) -- (0.6,-0.25) -- (1.3,-0.25) -- (1.9,0);
 \draw[ge] (0,0) -- (0.6,-0.25) -- (1.3,-0.25) -- (1.9,0) (0.6,-0.25) -- (0.6,0.32) -- (1.3,0.32) -- (1.3,-0.25);
 \node[gv bs=figYellow] at (0.6,0.32) {}; \node[gv bs=figPink] at (1.3,0.32) {};
 \foreach \p in {(0.6,-0.25),(1.3,-0.25)} \node[gv] at \p {};
 \foreach \p in {(0,0),(1.9,0)} \node[gv ann] at \p {};
 \node[flabel] at (0.95,-0.8) {$X_r$}; \node[flabel] at (-0.28,0) {$x$}; \node[flabel] at (2.18,0) {$y$};
 \node[fpanel] at (0.95,-1.28) {(c)};
\end{scope}
\begin{scope}[xshift=1.0cm,yshift=-2.4cm]
 \foreach \i in {1,2} \copyat{1.3*\i-0.65}{0}
 \draw[bset=figOrange] (0.8,0.08) -- (1.3,0) -- (1.8,0.08);
 \draw[ge] (0,0) -- (0.4,-0.08) -- (0.8,0.08) -- (1.3,0) -- (1.8,0.08) -- (2.2,-0.08) -- (2.6,0);
 \foreach \p in {(0.4,-0.08),(0.8,0.08),(1.8,0.08),(2.2,-0.08)} \node[gv] at \p {};
 \foreach \i in {0,1,2} \node[gv ann] at (1.3*\i,0) {};
 \node[flabel] at (0.65,0.64) {$B_i$}; \node[flabel] at (1.98,0.64) {$B_{i+1}$}; \node[flabel] at (1.3,-0.38) {$c_i$};
 \draw[garrow] (3.3,0) -- (4.2,0);
\end{scope}
\begin{scope}[xshift=6.0cm,yshift=-2.4cm]
 \copyat{0.65}{0} \copyat{3.85}{0}
 \draw[greg light] (2.25,0.05) ellipse (0.95cm and 0.62cm);
 \draw[bset=figOrange] (0.8,0.08) -- (1.3,0) -- (1.9,-0.25) -- (2.6,-0.25) -- (3.2,0) -- (3.7,0.08);
 \draw[ge] (0,0) -- (0.4,-0.08) -- (0.8,0.08) -- (1.3,0) -- (1.9,-0.25) -- (2.6,-0.25) -- (3.2,0) -- (3.7,0.08) -- (4.1,-0.08) -- (4.5,0) (1.9,-0.25) -- (1.9,0.32) -- (2.6,0.32) -- (2.6,-0.25);
 \node[gv bs=figYellow] at (1.9,0.32) {}; \node[gv bs=figPink] at (2.6,0.32) {};
 \foreach \p in {(0.4,-0.08),(0.8,0.08),(1.9,-0.25),(2.6,-0.25),(3.7,0.08),(4.1,-0.08)} \node[gv] at \p {};
 \foreach \p in {(0,0),(1.3,0),(3.2,0),(4.5,0)} \node[gv ann] at \p {};
 \node[flabel] at (0.65,0.64) {$B_i$}; \node[flabel] at (3.95,0.64) {$B_{i+1}$}; \node[flabel] at (2.25,0.92) {$B'$};
\end{scope}
\node[fpanel] at (5.75,-3.6) {(d)};
\end{tikzpicture}
\caption{End models and absorbable rooted graphs. The copies of $B$ are light blue, and the terminals are magenta. (a) In a left end model of $(R,r)$, the branch set $X_r$ (orange) contains the first terminal. (b) In a right end model, $X_r$ contains the last terminal. (c) If $(R,r)$ is absorbable, then $R$ has a minor model in $B$ such that $X_r$ contains both terminals $x$ and $y$. (d) \ref{cb_absorb}: the terminal $c_i$ belongs to the branch set of a vertex $v$ (orange). We insert a new copy $B'$ of $B$ at $c_i$. In this copy, we represent an absorbable rooted graph with the root $v$.}
\label{fig_endmodels}
\end{figure}

\paragraph{End models and absorbable rooted graphs.}
Let $(R,r)$ be a connected rooted graph; see \cref{fig_endmodels}.
\begin{itemize}
\item A \emph{left end model} of $(R,r)$ is a minor model of $R$ in a chain $\mathscr C_k(B;x,y)$, for some $k\geq1$, in which the first terminal $c_0$ is represented at $r$.
\item A \emph{right end model} of $(R,r)$ is a minor model of $R$ in a chain $\mathscr C_k(B;x,y)$, for some $k\geq1$, in which the last terminal $c_k$ is represented at $r$.
\item The rooted graph $(R,r)$ is \emph{absorbable} if $R$ has a minor model in $B$ in which both terminals $x$ and $y$ are represented at $r$.
\end{itemize}
An absorbable rooted graph has at most $b-1$ vertices, because the branch set of its root contains two vertices of $B$. If $(R,r)$ has a left end model, then every rooted minor of $(R,r)$ has a left end model. The same holds for right end models and for absorbable rooted graphs.

If we read the chain $\mathscr C_k(B;x,y)$ from its last copy to its first copy, then we obtain the chain $\mathscr C_k(B;y,x)$, and right end models become left end models. So, if a statement about left end models holds for all choices of the graph $B$ and of the terminals $x$ and $y$, then the corresponding statement about right end models holds as well. If an automorphism of $B$ exchanges $x$ and $y$, then a rooted graph has a left end model if and only if it has a right end model.

For example, let $B=K_3$. A connected rooted graph is absorbable if and only if it has at most two vertices. The path $P_3$, rooted at an endpoint, is not absorbable, and it has a left end model. The path $P_5$, rooted at its middle vertex, has two branches that are not absorbable. We will see that a rooted graph with two such branches has neither a left end model nor a right end model.

\begin{lemma}\label{chainbound:lem:basic}
The following hold.
\begin{enumerate}[label=\textit{\roman*.},ref=Lemma~\thelemma.\roman*]
\item\label{cb_copy} If $Y$ is a connected set of vertices of a chain, and $B_i$ is a copy of $B$ in this chain that contains a vertex of $Y$, then the set $Y\cap V(B_i)$ is connected.
\item\label{cb_absorb} Let $\{X_u\mid u\in V(G)\}$ be a minor model of a graph $G$ in a chain, and let $v$ be a vertex of $G$ such that $X_v$ contains a terminal of the chain. Let $(L,v)$ be an absorbable rooted graph that has only the vertex $v$ in common with $G$. Then $G\cup L\in\Lcal$. If $X_v$ contains the first terminal (the last terminal), then $G\cup L$ has a minor model in a chain in which the first terminal (the last terminal, respectively) is represented at $v$.
\item\label{cb_all} If all branches of a connected graph $G$ at a vertex $v$ are absorbable, then $(G,v)$ has a left end model and a right end model.
\item\label{cb_disjoint} The class $\Lcal$ is closed under disjoint unions. Every graph in $\obs(\Lcal)$ is connected.
\item\label{cb_twocon} Every $2$-connected graph in $\Lcal$ is a minor of $B$.
\item\label{cb_small} Every branch $(R,r)$ that is not absorbable has a connected rooted minor $(R',r)$ with at most $b$ vertices such that $R'-r$ is connected and $(R',r)$ is not absorbable.
\end{enumerate}
\end{lemma}

\begin{proof}
\textit{i.} We show that every path of the chain whose endpoints belong to $B_i$ is contained in $B_i$. Such a path can leave $B_i$ only at one of the terminals $c_{i-1}$ and $c_i$. The part of the chain that precedes $c_{i-1}$ and the part that follows $c_i$ are disjoint, and no edge joins them. So, a path that leaves $B_i$ at a terminal must return to $B_i$ at the same terminal, which is impossible. Therefore, a path of $Y$ between two vertices of $Y\cap V(B_i)$ is contained in $Y\cap V(B_i)$.

\textit{ii.} Let $c_i$ be a terminal in $X_v$. We insert a new copy $B'$ of $B$ at $c_i$: the vertex $c_i$ is replaced by the two terminals of $B'$, so that the first terminal of $B'$ belongs to the copy that precedes $c_i$ (if $i\geq1$) and the last terminal of $B'$ belongs to the copy that follows $c_i$ (if $c_i$ is not the last terminal); see \cref{fig_endmodels}(d). In $B'$, we take a minor model of $L$ in which both terminals are represented at $v$. The new branch set of $v$ consists of $X_v\setminus\{c_i\}$ and of the branch set of $v$ in $B'$. This set is connected, because the branch set of $v$ in $B'$ is connected and contains both terminals of $B'$. All other branch sets are not changed. If $i=0$, then the first terminal of $B'$ is the first terminal of the new chain. If $c_i$ is the last terminal of the chain, then the last terminal of $B'$ is the last terminal of the new chain. In both cases, this terminal is represented at $v$.

\textit{iii.} We start with the minor model of the one-vertex graph with the vertex $v$ in the chain $\mathscr C_1(B;x,y)$ whose only branch set is $\{c_0\}$. By \ref{cb_absorb}, we can add the branches of $G$ at $v$ one by one, and we obtain a left end model of $(G,v)$. If we start with the branch set $\{c_1\}$, we obtain a right end model.

\textit{iv.} Let $G_1$ be a minor of $\mathscr C_k(B;x,y)$, and let $G_2$ be a minor of $\mathscr C_\ell(B;x,y)$. The first $k$ copies and the last $\ell$ copies of $B$ in the chain $\mathscr C_{k+1+\ell}(B;x,y)$ form two disjoint chains. So, the disjoint union of $G_1$ and $G_2$ belongs to $\Lcal$. Suppose that a graph $H\in\obs(\Lcal)$ is disconnected. Every connected component of $H$ is a proper minor of $H$, so it belongs to $\Lcal$. Hence, $H\in\Lcal$, a contradiction.

\textit{v.} Every block of a chain is a block of a copy of $B$. So, the statement follows from \cref{cor:localize}.

\textit{vi.} If $n(R)\leq b$, we take $R'=R$. If $n(R)>b$, we contract edges of the connected graph $R-r$ until exactly $b-1$ of its vertices remain. We obtain a rooted graph $(R',r)$ with $b$ vertices. It is not absorbable, because an absorbable rooted graph has at most $b-1$ vertices.
\end{proof}

We also need the following standard fact.

\begin{observation}\label{obs:contracttwocon}
Every $2$-connected graph $G$ with at least four vertices has an edge $e$ such that $G/e$ is $2$-connected.
\end{observation}

\begin{proof}
We use an open ear decomposition of $G$: the graph $G$ is obtained from a cycle by adding paths one by one, where each path has two different endpoints in the graph constructed before and no other vertex in this graph \cite{diestel}. If some path of the decomposition has an inner vertex, let $P$ be the last such path, and let $e$ be an edge of $P$ that is incident with an endpoint of $P$. The paths that are added after $P$ are single edges. If we contract $e$ and delete parallel edges, then $P$ is replaced by a shorter path with the same endpoints, and the paths added after $P$ are still single edges. So, $G/e$ has an open ear decomposition, and it is $2$-connected. If no path of the decomposition has an inner vertex, then the first cycle contains all vertices of $G$, and it has at least four vertices. Let $e$ be an edge of this cycle. Then $G/e$ contains a cycle with all vertices of $G/e$, so it is $2$-connected.
\end{proof}

\paragraph{Attachments of a block.}
Let $Q$ be a $2$-connected block of a connected graph $G$. For a vertex $v\in V(Q)$, let $G_v$ be the subgraph of $G$ that consists of $v$ and of all branches of $G$ at $v$ that contain no other vertex of $Q$. We call the rooted graph $(G_v,v)$ the \emph{attachment} at $v$, and we set $w_v=n(G_v)-1$. So, $w_v$ is the number of the vertices of the attachment at $v$ that are different from $v$. If $w_v=0$, then the attachment consists of $v$ alone. Every vertex of $G$ belongs to exactly one attachment, so
\begin{equation}\label{eq:attsum}
 n(G)=n(Q)+\sum_{v\in V(Q)}w_v.
\end{equation}
To \emph{remove} the attachment at $v$ means to delete the $w_v$ vertices of $G_v$ that are different from $v$.

\begin{lemma}\label{chainbound:lem:ends}
The following hold.
\begin{enumerate}[label=\textit{\roman*.},ref=Lemma~\thelemma.\roman*,beginpenalty=10000]
\item\label{ends_branch} If a connected graph $G$ belongs to $\Lcal$, then there are vertices $p$ and $q$ of $G$, possibly equal, such that the following holds for every vertex $v$ of $G$: if a connected component $A$ of $G-v$ contains neither $p$ nor $q$, then the branch $(G[V(A)\cup\{v\}],v)$ is absorbable. If $(G,r)$ has a left end model, then we can choose $p=r$. If $(G,r)$ has a right end model, then we can choose $q=r$.
\item\label{ends_join} Let $(R,v)$ and $(S,v)$ be connected rooted graphs that have only the vertex $v$ in common, such that $R$ has a branch at $v$ that is not absorbable, and $S$ has a branch at $v$ that is not absorbable. Let $G$ be obtained from $R\cup S$ by adding a finite number (possibly zero) of absorbable branches at $v$. Then $G\in\Lcal$ if and only if one of the rooted graphs $(R,v)$ and $(S,v)$ has a left end model and the other one has a right end model.
\item\label{ends_root} Let $(R,r)$ be a connected rooted graph with more than $b$ vertices, such that $r$ is not a cut vertex of $R$ and $r$ belongs to a $2$-connected block $Q$ of $R$. Then $(R,r)$ has a left end model if and only if there is a vertex $v\in V(Q)\setminus\{r\}$ with the following two properties:
\begin{enumerate}[label=(\arabic*)]
\item the graph obtained from $R$ by removing the attachment at $v$ has a minor model in $B$ in which $x$ is represented at $r$ and $y$ is represented at $v$;
\item the attachment $(R_v,v)$ has a left end model.
\end{enumerate}
If $v$ has property~(1), then $n(R)-w_v\leq b$. The same statement holds for right end models, if we exchange $x$ and $y$ in property~(1) and replace ``left'' by ``right'' in property~(2).
\item\label{ends_block} Let $G$ be a connected graph with a $2$-connected block $Q$, such that for every $v\in V(Q)$ all branches of the attachment $(G_v,v)$ at $v$ are absorbable. Then $G\in\Lcal$ if and only if at least one of the following holds:
\begin{enumerate}[label=(\arabic*)]
\item there are two distinct vertices $u,v\in V(Q)$ such that the graph obtained from $G$ by removing the attachments at $u$ and at $v$ has a minor model in $B$ in which one of the terminals $x$ and $y$ is represented at $u$ and the other one is represented at $v$;
\item there is a vertex $u\in V(Q)$ such that the graph obtained from $G$ by removing the attachment at $u$ is absorbable, with $u$ as its root.
\end{enumerate}
In case~(1), we have $n(G)-w_u-w_v\leq b$. In case~(2), we have $n(G)-w_u\leq b-1$.
\end{enumerate}
\end{lemma}

\begin{figure}[!htb]
\centering
\begin{tikzpicture}
\begin{scope}
 \draw[greg light] (0,0) ellipse (0.95cm and 0.85cm);
 \coordinate (u) at (-0.75,0); \coordinate (v) at (0.75,0); \coordinate (a) at (0,0.62); \coordinate (d) at (0,-0.62);
 \draw[bset=figOrange] (u) -- (-1.35,0.35) -- (-1.95,0.35) (u) -- (-1.35,-0.35);
 \draw[bset=figYellow] (v) -- (1.35,0) -- (1.95,0.3) (1.35,0) -- (1.95,-0.3);
 \draw[bset=figPink] (a) -- (0.35,1.15) (a) -- (-0.35,1.15);
 \node[bdot=figCell] at (d) {};
 \draw[ge] (u) -- (a) -- (v) -- (d) -- (u) (a) -- (d);
 \draw[ge] (u) -- (-1.35,0.35) -- (-1.95,0.35) (u) -- (-1.35,-0.35) (v) -- (1.35,0) -- (1.95,0.3) (1.35,0) -- (1.95,-0.3) (a) -- (0.35,1.15) (a) -- (-0.35,1.15);
 \foreach \p in {(u),(v),(a),(d),(-1.35,0.35),(-1.95,0.35),(-1.35,-0.35),(1.35,0),(1.95,0.3),(1.95,-0.3),(0.35,1.15),(-0.35,1.15)} \node[gv] at \p {};
 \node[flabel] at (-0.42,0) {$u$}; \node[flabel] at (0.42,0) {$v$}; \node[flabel] at (-0.32,0.64) {$a$}; \node[flabel] at (0.45,-0.98) {$Q$};
 \node[flabel] at (-1.75,0.75) {$G_u$}; \node[flabel] at (1.75,0.75) {$G_v$}; \node[flabel] at (0.78,1.25) {$G_a$};
 \node[fpanel] at (0,-1.75) {(a)};
\end{scope}
\begin{scope}[xshift=3.6cm]
 \draw[greg set] (0.75,0) ellipse (0.75cm and 0.55cm);
 \draw[greg set] (6.05,0) ellipse (0.75cm and 0.55cm);
 \draw[greg light] (3.4,0) ellipse (1.9cm and 1.15cm);
 \coordinate (c0) at (0,0); \coordinate (c1) at (1.5,0); \coordinate (c2) at (5.3,0); \coordinate (c3) at (6.8,0);
 \draw[bset=figOrange] (0.45,0.18) -- (0.95,0.18) -- (c1) -- (2.25,0) (0.95,0.18) -- (0.95,-0.2);
 \draw[bset=figYellow] (4.45,0) -- (c2) -- (5.9,0) -- (6.3,0.2) (5.9,0) -- (6.3,-0.2);
 \draw[bset=figPink] (3.1,0.6) -- (3.1,1.0) (3.1,0.6) -- (3.6,0.6) -- (3.6,1.0);
 \draw[bset=figCell] (3.1,-0.6) -- (3.6,-0.6);
 \draw[ge] (0.45,0.18) -- (0.95,0.18) -- (c1) -- (2.25,0) (0.95,0.18) -- (0.95,-0.2) (4.45,0) -- (c2) -- (5.9,0) -- (6.3,0.2) (5.9,0) -- (6.3,-0.2);
 \draw[ge] (2.25,0) -- (3.1,0.6) -- (3.6,0.6) -- (4.45,0) -- (3.6,-0.6) -- (3.1,-0.6) -- (2.25,0) (3.1,0.6) -- (3.1,1.0) (3.6,0.6) -- (3.6,1.0) (3.1,0.6) -- (3.1,-0.6);
 \draw[ge gray] (c0) -- (0.45,0.18) (c0) -- (0.95,-0.2) (6.3,0.2) -- (c3) -- (6.3,-0.2);
 \foreach \p in {(0.45,0.18),(0.95,0.18),(0.95,-0.2),(2.25,0),(4.45,0),(5.9,0),(6.3,0.2),(6.3,-0.2),(3.1,0.6),(3.1,1.0),(3.6,0.6),(3.6,1.0),(3.1,-0.6),(3.6,-0.6)} \node[gv] at \p {};
 \foreach \p in {(c0),(c1),(c2),(c3)} \node[gv ann] at \p {};
 \node[flabel] at (1.3,-0.72) {$c_{i-1}$}; \node[flabel] at (5.55,-0.72) {$c_i$};
 \node[flabel] at (0.75,0.8) {$Z_u$}; \node[flabel] at (6.05,0.8) {$Z_v$}; \node[flabel] at (4.05,0.72) {$Z_a$}; \node[flabel] at (3.4,1.42) {$B_i$};
 \node[fpanel] at (3.4,-1.75) {(b)};
\end{scope}
\end{tikzpicture}
\caption{The proof of \ref{ends_root} and \ref{ends_block}. (a) A graph $G$ with a $2$-connected block $Q$ (light blue). The attachments at $u$ (orange), $v$ (yellow), and $a$ (pink) have vertices outside $Q$. (b) A spanning minor model of $G$ in a chain. The set $Z_u$ (orange) is the union of the branch sets of the vertices of $G_u$, and it contains the terminal $c_{i-1}$ of the copy $B_i$ (light blue). The set $Z_v$ (yellow) contains the terminal $c_i$. All other sets $Z_a$, such as the pink set, are contained in $B_i$. So, $B_i$ contains a minor model of the graph obtained from $G$ by removing the attachments at $u$ and $v$.}
\label{fig_blockattach}
\end{figure}
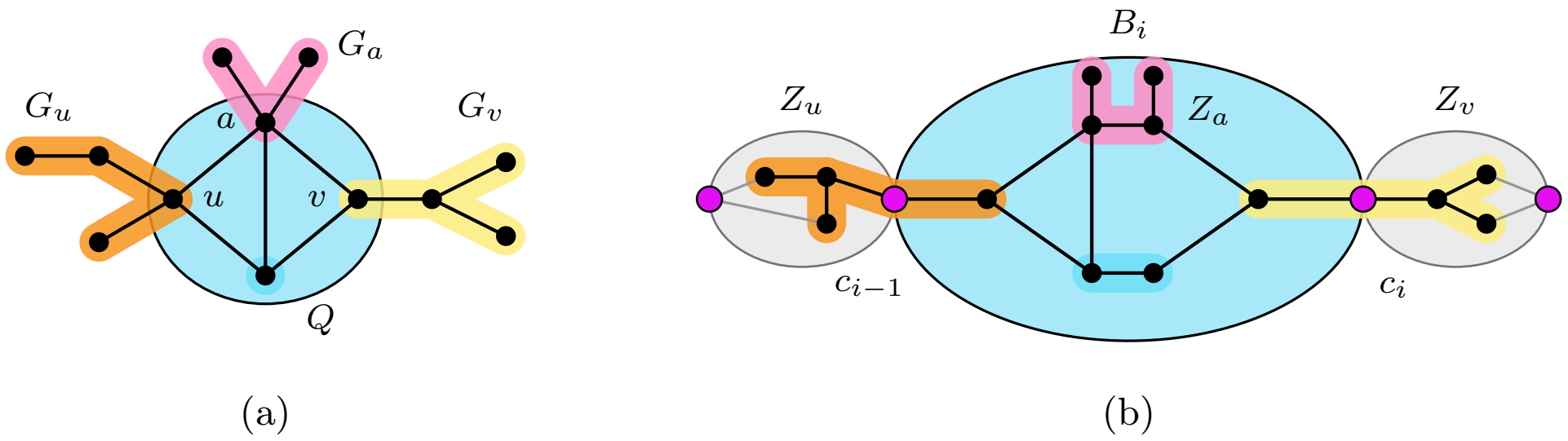

\begin{proof}
\textit{i.} Let $\{X_u\mid u\in V(G)\}$ be a minor model of $G$ in a chain $\mathscr C_k(B;x,y)$. By \cref{obs:spanning}, we may assume that this model is spanning. Let $p$ and $q$ be the vertices of $G$ with $c_0\in X_p$ and $c_k\in X_q$. If we start with a left end model of $(G,r)$, then $p=r$. If we start with a right end model of $(G,r)$, then $q=r$.

Let $v\in V(G)$, and let $A$ be a connected component of $G-v$ that contains neither $p$ nor $q$. Let $Y$ be the union of the branch sets of the vertices of $G-V(A)$. The graph $G-V(A)$ is connected, so $Y$ is a connected set. It contains $c_0$ and $c_k$. As every path from $c_0$ to $c_k$ contains all terminals of the chain, $Y$ contains all terminals. The union of the branch sets of the vertices of $A$ is a connected set without a terminal, so it is contained in one copy $B_i$. We take $Y\cap V(B_i)$ as the branch set of $v$, and we keep the branch sets of the vertices of $A$. The set $Y\cap V(B_i)$ is connected by \ref{cb_copy}. If $u\in V(A)$ is a neighbor of $v$, then the chain has an edge between $X_u$ and $X_v\subseteq Y$. The endpoint of this edge in $X_u$ is not a terminal, so the edge belongs to $B_i$. Therefore, we have a minor model of $G[V(A)\cup\{v\}]$ in $B_i$, and both terminals of $B_i$ are represented at $v$. So, the branch $(G[V(A)\cup\{v\}],v)$ is absorbable.

\textit{ii.} Suppose that $G\in\Lcal$. We fix a spanning minor model of $G$ in a chain, and we define $p$ and $q$ as in the proof of~\textit{i}. By~\textit{i}, a branch of $G$ at $v$ that is not absorbable contains $p$ or $q$ as a vertex different from $v$. Each of the graphs $R$ and $S$ contains such a branch, and $v$ is the only common vertex of $R$ and $S$. So, one of the two graphs contains $p$, and the other one contains $q$. We may assume that $p\in V(R)$ and $q\in V(S)$. The union of the branch sets of the vertices of $R$ is connected and contains the first terminal of the chain. We take this union as the branch set of $v$, and we keep the branch sets of the other vertices of $S$. This is a left end model of $(S,v)$. In the same way, the union of the branch sets of the vertices of $S$ contains the last terminal, and we obtain a right end model of $(R,v)$.

Conversely, suppose that one of the rooted graphs $(R,v)$ and $(S,v)$, say $(R,v)$, has a right end model and that the other one has a left end model. We identify the last terminal of the chain of the first model with the first terminal of the chain of the second model. The result is a longer chain. The branch sets of $v$ in the two models have the new common terminal in common, so their union is connected. We obtain a minor model of $R\cup S$ in which a terminal is represented at $v$. By \ref{cb_absorb}, we can add the absorbable branches one by one. So, $G\in\Lcal$.

\emph{A construction for the parts~\textit{iii} and~\textit{iv}.} Let $G$ be a connected graph with a $2$-connected block $Q$, and let $\{X_z\mid z\in V(G)\}$ be a spanning minor model of $G$ in a chain; see \cref{fig_blockattach}. Every block of the chain is contained in a copy of $B$. So, by \cref{lem:localize} and \ref{cb_copy}, there is a copy $B_i$ of $B$ such that the sets $X_a\cap V(B_i)$ with $a\in V(Q)$ form a minor model of $Q$ in $B_i$. For $a\in V(Q)$, let $Z_a$ be the union of the branch sets of the vertices of the attachment $G_a$. The sets $Z_a$ with $a\in V(Q)$ are connected, they form a partition of the vertex set of the chain, and each of them contains a vertex of $B_i$. Let $u$ and $v$ be the vertices of $Q$ with $c_{i-1}\in Z_u$ and $c_i\in Z_v$. The case $u=v$ is possible. If $a\in V(Q)\setminus\{u,v\}$, then the connected set $Z_a$ contains a vertex of $B_i$ and no terminal of $B_i$, so $Z_a\subseteq V(B_i)$.

Let $G'$ be the graph obtained from $G$ by removing the attachments at $u$ and at $v$. We define a minor model of $G'$ in $B_i$. The branch set of $u$ is $Z_u\cap V(B_i)$, the branch set of $v$ is $Z_v\cap V(B_i)$, and the branch set of every other vertex $z$ of $G'$ is $X_z$. These sets are contained in $V(B_i)$, and they are connected by \ref{cb_copy}. Let $zz'$ be an edge of $G'$. If $\{z,z'\}=\{u,v\}$, then $zz'$ is an edge of $Q$, and $B_i$ has an edge between $X_z$ and $X_{z'}$ by the choice of $B_i$. Otherwise, we may assume that $z\notin\{u,v\}$. The chain has an edge between $X_z$ and $X_{z'}$. The endpoint of this edge in $X_z$ is a vertex of $B_i$ that is not a terminal, so the edge belongs to $B_i$. Hence, we have a minor model of $G'$ in $B_i$ in which $c_{i-1}$ is represented at $u$ and $c_i$ is represented at $v$. In particular,
\begin{equation}\label{eq:onecopy}
 n(G')\leq b.
\end{equation}

\textit{iii.} Suppose that $(R,r)$ has a left end model. By \cref{obs:spanning}, we may assume that this model is spanning. We apply the construction to $G=R$. As $r\in V(Q)$, the branch set $X_r$ contains a vertex of $B_i$. It also contains the first terminal $c_0$ of the chain. Every path from $c_0$ to a vertex of $B_i$ contains $c_{i-1}$, so $c_{i-1}\in X_r$ and $u=r$. As $r$ is not a cut vertex, the attachment at $r$ consists of $r$ alone. So, $R'=G'$ is obtained from $R$ by removing the attachment at $v$. If $v=r$, then $R'=R$, and \eqref{eq:onecopy} gives $n(R)\leq b$, which contradicts the hypothesis. So, $v\neq r$, and $v$ has property~(1). To show property~(2), let $Y$ be the union of the branch sets of $v$ and of all vertices of $R$ outside the attachment at $v$. These vertices induce a connected subgraph of $R$ that contains $r$. So, $Y$ is a connected set that contains $c_0$. If we take $Y$ as the branch set of $v$ and keep the branch sets of the other vertices of $R_v$, then we obtain a left end model of $(R_v,v)$.

Conversely, let $v\in V(Q)\setminus\{r\}$ be a vertex with the properties~(1) and~(2). We identify the vertex $y$ of the copy of $B$ in~(1) with the first terminal of the chain in~(2). The two branch sets of $v$ contain the common terminal, so their union is connected. We obtain a minor model of $R$ in a chain whose first terminal is the vertex $x$ of the copy of $B$ in~(1). This terminal is represented at $r$. So, $(R,r)$ has a left end model.

If $v$ has property~(1), then a graph with $n(R)-w_v$ vertices is a minor of $B$, so $n(R)-w_v\leq b$. The statement for right end models follows if we read the chain in the reverse order.

\textit{iv.} Suppose that $G\in\Lcal$. By \cref{obs:spanning}, $G$ has a spanning minor model in a chain, and we apply the construction. If $u\neq v$, then (1) holds for $u$ and $v$. If $u=v$, then $G'$ is obtained from $G$ by removing the attachment at $u$, and both terminals of $B_i$ are represented at $u$. So, (2) holds.

Conversely, suppose that (1) or (2) holds. We consider the copy of $B$ in~(1) or in~(2) as a chain with one copy of $B$. At every vertex whose attachment was removed, a terminal of this chain is represented. By \ref{cb_absorb}, we can add the branches of the removed attachments one by one. So, $G\in\Lcal$.

In case~(1), a graph with $n(G)-w_u-w_v$ vertices is a minor of $B$. In case~(2), a rooted graph with $n(G)-w_u$ vertices is absorbable. This proves the two inequalities.
\end{proof}

\paragraph{Minimal rooted graphs without end models.}
Let $\Ncal_{\mathsf{left}}$ be the set of the connected rooted graphs that have no left end model, and let $\Ncal_{\mathsf{right}}$ be the set of the connected rooted graphs that have no right end model. So, $\Ncal_{\mathsf{left}}\cap\Ncal_{\mathsf{right}}$ is the set of the connected rooted graphs that have neither a left end model nor a right end model. Let $\Ncal$ be one of the three sets
\[
 \Ncal_{\mathsf{left}},\qquad \Ncal_{\mathsf{right}},\qquad\text{and}\qquad \Ncal_{\mathsf{left}}\cap\Ncal_{\mathsf{right}}.
\]
We say that a rooted graph $(R,r)$ is \emph{minimal in $\Ncal$} if $(R,r)\in\Ncal$ and no connected proper rooted minor of $(R,r)$ belongs to $\Ncal$. Every rooted graph in $\Ncal$ has a rooted minor that is minimal in $\Ncal$.

\begin{lemma}\label{chainbound:lem:root}
Let $\Ncal$ be one of the sets $\Ncal_{\mathsf{left}}$, $\Ncal_{\mathsf{right}}$, and $\Ncal_{\mathsf{left}}\cap\Ncal_{\mathsf{right}}$, and let $(R,r)$ be minimal in $\Ncal$. Then one of the following holds.
\begin{enumerate}[label=\textit{\roman*.},ref=Lemma~\thelemma.\roman*]
\item\label{root_two} $R$ is the union of two branches at $r$ that are not absorbable, and each of them has at most $b$ vertices. So, $n(R)\leq2b-1$.
\item\label{root_one} $R$ is $2$-connected, and $n(R)\leq b+1$.
\item\label{root_block} The root $r$ is not a cut vertex of $R$, it belongs to a $2$-connected block $Q\neq R$ of $R$, and $n(Q)\leq b$. For every $v\in V(Q)$, the attachment $(R_v,v)$ does not belong to $\Ncal$.
\end{enumerate}
\end{lemma}

\begin{proof}
We use the following fact several times: if $(R',r')$ is a connected proper rooted minor of $(R,r)$, then $(R',r')\notin\Ncal$. So, $(R',r')$ has a left end model if $\Ncal=\Ncal_{\mathsf{left}}$, it has a right end model if $\Ncal=\Ncal_{\mathsf{right}}$, and it has at least one of them in the third case.

\emph{Suppose that at least two branches of $R$ at $r$ are not absorbable.} By \ref{cb_small}, two of these branches have rooted minors $(R_1,r)$ and $(R_2,r)$ that are not absorbable and have at most $b$ vertices, such that $R_1-r$ and $R_2-r$ are connected. Let $J=R_1\cup R_2$, where $r$ is the only common vertex of $R_1$ and $R_2$. The rooted graph $(J,r)$ is a connected rooted minor of $(R,r)$. Suppose that $(J,r)$ has a left end model. By \ref{ends_branch} with $p=r$, there is a vertex $q$ of $J$ such that every branch of $J$ at $r$ that is not absorbable contains $q$ as a vertex different from $r$. But $R_1$ and $R_2$ have only the vertex $r$ in common, a contradiction. In the same way, $(J,r)$ has no right end model. So, $(J,r)\in\Ncal$, and the minimality of $(R,r)$ gives $R\cong J$. Hence, \textit{i} holds.

\emph{Suppose that at most one branch of $R$ at $r$ is not absorbable.} We show first that $R$ has no absorbable branch at $r$. Suppose that $(L,r)$ is an absorbable branch, and let $R^-$ be obtained from $R$ by deleting the vertices of $L$ different from $r$. We have $(R^-,r)\notin\Ncal$. By \ref{cb_absorb}, we can add the branch $(L,r)$ to every left end model of $(R^-,r)$ and to every right end model of $(R^-,r)$. So, $(R,r)$ has the same types of end models as $(R^-,r)$, and $(R,r)\notin\Ncal$, a contradiction. The graph $R$ is not the one-vertex graph, because the one-vertex graph has a left end model and a right end model. Therefore, $R$ has exactly one branch at $r$, and $r$ is not a cut vertex.

Now we show that $r$ has at least two neighbors. Suppose that $s$ is the only neighbor of $r$, and let $(R/rs,s)$ be the rooted graph obtained by contracting the edge $rs$. We have $(R/rs,s)\notin\Ncal$. Suppose that $(R/rs,s)$ has a left end model in a chain with the first terminal $c_0$. We add a new copy $B'$ of $B$ before the first copy of the chain. So, $c_0$ is the copy of $y$ in $B'$. Let $P$ be a path in $B'$ from the copy of $x$ to $c_0$. We take $V(P)\setminus\{c_0\}$ as the branch set of $r$, and we keep all other branch sets. This is a left end model of $(R,r)$, because $c_0$ belongs to the branch set of $s$ and $rs$ is the only edge of $R$ that is incident with $r$. In the same way, a right end model of $(R/rs,s)$ gives a right end model of $(R,r)$. So, $(R,r)\notin\Ncal$, a contradiction.

As $r$ has at least two neighbors and is not a cut vertex, $r$ belongs to exactly one block $Q$ of $R$, and $Q$ is $2$-connected. Let $v\in V(Q)$. The vertex $v$ and the vertices of $R$ outside the attachment $R_v$ form a connected set that contains $r$. If we contract this set to one vertex, we obtain $(R_v,v)$. So, $(R_v,v)$ is a connected rooted minor of $(R,r)$, and it is proper because $n(Q)\geq3$. Hence, $(R_v,v)\notin\Ncal$.

If $R\neq Q$, then $(Q,r)$ is a connected proper rooted minor of $(R,r)$. So, $(Q,r)$ has a left end model or a right end model, and $Q\in\Lcal$. By \ref{cb_twocon}, $Q$ is a minor of $B$, and $n(Q)\leq b$. Hence, \textit{iii} holds.

If $R=Q$, suppose, for a contradiction, that $n(R)\geq b+2$. By \cref{obs:contracttwocon}, there is an edge $e$ of $R$ such that $R/e$ is $2$-connected. The graph $R/e$ has more than $b$ vertices, so $R/e\notin\Lcal$ by \ref{cb_twocon}. Therefore, the rooted graph obtained from $(R,r)$ by contracting $e$ has no left end model and no right end model. So, it belongs to $\Ncal$, which contradicts the minimality of $(R,r)$. Hence, \textit{ii} holds.
\end{proof}

\begin{lemma}\label{chainbound:lem:one-end}
The following hold.
\begin{enumerate}[label=\textit{\roman*.},ref=Lemma~\thelemma.\roman*,beginpenalty=10000]
\item\label{oneend_one} Every connected rooted graph with no left end model has a connected rooted minor with no left end model and with at most $2b-1$ vertices. The same holds for right end models.
\item\label{oneend_none} Every connected rooted graph that has neither a left end model nor a right end model has a connected rooted minor that has neither a left end model nor a right end model and that has at most $3b$ vertices.
\end{enumerate}
\end{lemma}

\begin{proof}
\textit{i.} It is enough to consider left end models. Let $(R,r)$ be minimal in $\Ncal_{\mathsf{left}}$. We show that $n(R)\leq2b-1$. In the first two cases of \cref{chainbound:lem:root}, this holds because $b+1\leq2b-1$. So, we consider the third case, \ref{root_block}, and we use its notation. Suppose, for a contradiction, that $n(R)\geq2b$.

Let $a$ be a vertex of $Q$ for which $w_a$ is maximum. As $R\neq Q$ and $w_r=0$, we have $w_a\geq1$ and $a\neq r$. Let $z$ be a leaf of a spanning tree of $R_a$ with $z\neq a$, and let $R^-=R-z$. The graph $R^-$ is connected, $Q$ is a block of $R^-$, $r$ is not a cut vertex of $R^-$, and $n(R^-)=n(R)-1\geq2b-1>b$. By the minimality of $(R,r)$, the rooted graph $(R^-,r)$ has a left end model. Let $v\in V(Q)\setminus\{r\}$ be the vertex that \ref{ends_root} gives for $(R^-,r)$.

We show that $v\neq a$. Suppose that $v=a$. If we remove the attachment at $a$ from $R^-$, we obtain the same graph as if we remove the attachment at $a$ from $R$. So, $a$ has property~(1) of \ref{ends_root} for $(R,r)$. By \ref{root_block}, the attachment $(R_a,a)$ has a left end model. So, $a$ has property~(2) for $(R,r)$ as well, and $(R,r)$ has a left end model, a contradiction.

As $v\neq a$, the attachment at $v$ is the same in $R$ and in $R^-$. By \ref{ends_root}, we have $n(R^-)-w_v\leq b$. So,
\begin{equation}\label{eq:twoatt}
 w_a\geq w_v\geq n(R)-b-1.
\end{equation}
By \eqref{eq:attsum} and \eqref{eq:twoatt},
\[
 n(R)\geq n(Q)+w_a+w_v\geq3+2(n(R)-b-1)=2n(R)-2b+1.
\]
So, $n(R)\leq2b-1$, a contradiction.

\textit{ii.} We first replace a large rooted graph by a smaller one that has the same types of end models.

\begin{claim}\label{cl:sametype}
Let $(U,u)$ be a connected rooted graph with at least $2b$ vertices that has a left end model or a right end model. There is a connected rooted minor $(T,t)$ of $(U,u)$ with $b+1\leq n(T)\leq2b-1$ that has the following properties: $(T,t)$ has a left end model if and only if $(U,u)$ has one, and $(T,t)$ has a right end model if and only if $(U,u)$ has one.
\end{claim}

\begin{claimproof}
Every rooted minor of $(U,u)$ has all types of end models that $(U,u)$ has. If $(U,u)$ has a left end model and a right end model, then we contract edges of $U$ until exactly $b+1$ vertices remain. As $b+1\leq2b-1$, the claim holds.

Otherwise, we may assume that $(U,u)$ has a left end model and no right end model. By part~\textit{i}, $(U,u)$ has a connected rooted minor $(U',u')$ with no right end model and with at most $2b-1$ vertices. If $n(U')\geq b+1$, then $(U',u')$ has the required properties. If $n(U')\leq b$, then we take a spanning minor model of $U'$ in $U$ such that $u$ is represented at $u'$ (\cref{obs:spanning}), and we contract edges inside the branch sets until exactly $b+1$ vertices remain. The result is a connected rooted minor $(T,t)$ of $(U,u)$, and $(U',u')$ is a rooted minor of $(T,t)$. So, $(T,t)$ has a left end model and no right end model.
\end{claimproof}

Let $(R,r)$ be minimal in $\Ncal_{\mathsf{left}}\cap\Ncal_{\mathsf{right}}$. We show that $n(R)\leq3b$. As in part~\textit{i}, it is enough to consider the third case, \ref{root_block}. In this case, every attachment $(R_v,v)$ with $v\in V(Q)$ has a left end model or a right end model. Suppose, for a contradiction, that $n(R)\geq3b+1$. We define $a$, $z$, and $R^-$ as in part~\textit{i}.

\emph{We have $n(R)-w_a\leq b$.} By the minimality of $(R,r)$, the rooted graph $(R^-,r)$ has a left end model or a right end model. We may assume that it has a left end model. Let $v$ be the vertex that \ref{ends_root} gives for $(R^-,r)$. If $v\neq a$, then \eqref{eq:twoatt} holds, and we obtain $n(R)\leq2b-1$ as in part~\textit{i}, a contradiction. So, $v=a$. In $R^-$, the attachment at $a$ has $w_a-1$ vertices different from $a$. So, \ref{ends_root} gives $n(R)-w_a=n(R^-)-(w_a-1)\leq b$.

\emph{A smaller rooted graph without end models.} We have
\[
 n(R_a)=w_a+1\geq n(R)-b+1\geq2b+2.
\]
Let $(T,a)$ be the rooted minor of $(R_a,a)$ that \cref{cl:sametype} gives, where we write $a$ for its root. Let $J$ be the graph obtained from $R$ by replacing $R_a$ by $T$. As $n(T)\leq2b-1<n(R_a)$, the rooted graph $(J,r)$ is a connected proper rooted minor of $(R,r)$. We show that $(J,r)$ has neither a left end model nor a right end model, which contradicts the minimality of $(R,r)$. By symmetry, it is enough to consider left end models. Suppose that $(J,r)$ has a left end model. We have $n(J)\geq n(T)>b$, so we can apply \ref{ends_root} to $(J,r)$ and $Q$. Let $v$ be the vertex that it gives.
\begin{itemize}
\item Suppose that $v\neq a$. If we remove the attachment at $v$ from $J$, then the remaining graph contains $Q$ and $T$. So, it has at least $n(Q)+n(T)-1\geq3+(b+1)-1>b$ vertices. But it is a minor of $B$ by property~(1), a contradiction.
\item Suppose that $v=a$. If we remove the attachment at $a$ from $J$, we obtain the same graph as if we remove the attachment at $a$ from $R$. So, $a$ has property~(1) for $(R,r)$. By property~(2) for $(J,r)$, the rooted graph $(T,a)$ has a left end model. So, $(R_a,a)$ has a left end model by \cref{cl:sametype}, and $a$ has property~(2) for $(R,r)$. By \ref{ends_root}, $(R,r)$ has a left end model, a contradiction.\qedhere
\end{itemize}
\end{proof}

\begin{lemma}\label{lem:chainmember}
Let $B$ be a connected graph with $b\geq3$ vertices, and let $x$ and $y$ be two distinct vertices of $B$. Every graph $H\in\obs(\Ccal(B;x,y))$ is connected and has at most $4b$ vertices.
\end{lemma}

For example, let $B=K_3$. By \cite[Proposition~4.4]{KominatosMT26Obstructions}, the set $\obs(\Ccal)$ consists of the cycle $C_4$, the graph obtained from $K_3$ by adding one leaf at each vertex, and the tree obtained from $K_{1,3}$ by subdividing each edge once. The largest of these graphs has seven vertices, so the bound $4b=12$ is not attained for $B=K_3$.

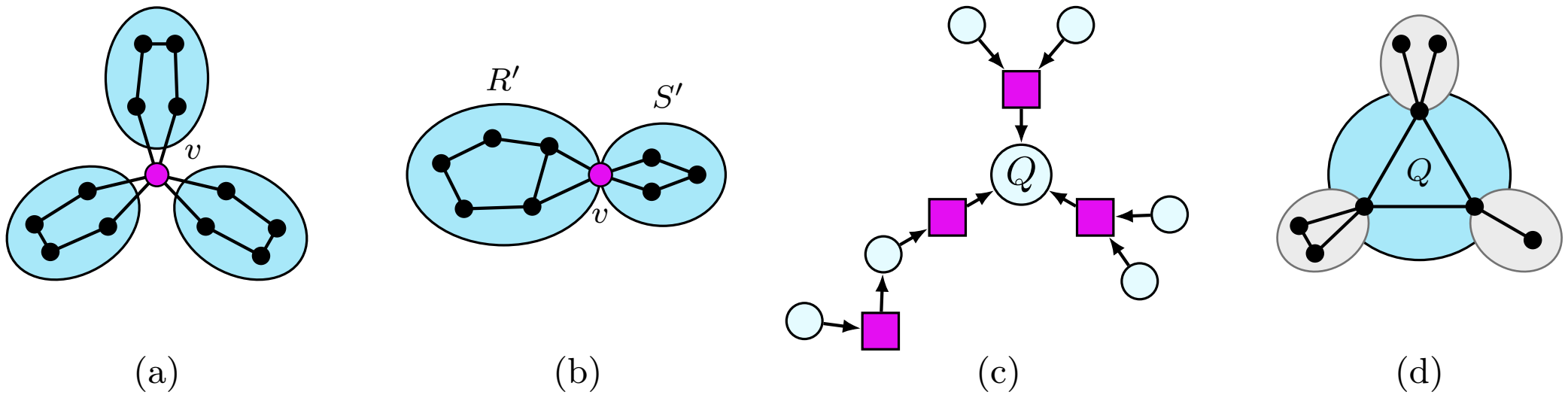
\begin{figure}[!htb]
\centering
\begin{tikzpicture}
\begin{scope}
 \foreach \t in {90,210,330} {
  \begin{scope}[rotate=\t]
   \draw[greg light] (0.85,0) ellipse (0.62cm and 0.45cm);
   \draw[ge] (0,0) -- (0.6,0.18) -- (1.15,0.12) -- (1.15,-0.16) -- (0.6,-0.18) -- (0,0);
   \foreach \p in {(0.6,0.18),(1.15,0.12),(1.15,-0.16),(0.6,-0.18)} \node[gv] at \p {};
  \end{scope}}
 \node[gv ann] at (0,0) {};
 \node[flabel] at (0.32,0.2) {$v$};
 \node[fpanel] at (0,-1.75) {(a)};
\end{scope}
\begin{scope}[xshift=3.9cm]
 \draw[greg light] (-0.85,0) ellipse (0.85cm and 0.62cm);
 \draw[greg light] (0.55,0) ellipse (0.55cm and 0.45cm);
 \draw[ge] (0,0) -- (-0.45,0.25) -- (-0.95,0.32) -- (-1.4,0.1) -- (-1.2,-0.3) -- (-0.6,-0.28) -- (0,0) (-0.45,0.25) -- (-0.6,-0.28);
 \draw[ge] (0,0) -- (0.45,0.15) -- (0.85,0) -- (0.45,-0.15) -- (0,0);
 \foreach \p in {(-0.45,0.25),(-0.95,0.32),(-1.4,0.1),(-1.2,-0.3),(-0.6,-0.28),(0.45,0.15),(0.85,0),(0.45,-0.15)} \node[gv] at \p {};
 \node[gv ann] at (0,0) {};
 \node[flabel] at (0,-0.36) {$v$}; \node[flabel] at (-0.85,0.85) {$R'$}; \node[flabel] at (0.6,0.7) {$S'$};
 \node[fpanel] at (-0.2,-1.75) {(b)};
\end{scope}
\begin{scope}[xshift=7.6cm]
 \coordinate (q) at (0,0);
 \node[tnd,minimum size=15pt] (Q) at (q) {$Q$};
 \foreach \t/\n in {90/a,210/b,330/c} \node[tadh] (\n) at (\t:0.75) {};
 \node[tnd] (a1) at (70:1.4) {}; \node[tnd] (a2) at (110:1.4) {};
 \node[tnd] (b1) at (210:1.4) {}; \node[tnd] (c1) at (318:1.4) {}; \node[tnd] (c2) at (345:1.35) {};
 \node[tadh] (b2) at (228:1.85) {}; \node[tnd] (b3) at (214:2.3) {};
 \foreach \x/\y in {a/Q,b/Q,c/Q,a1/a,a2/a,b1/b,c1/c,c2/c,b2/b1,b3/b2} \draw[garrow,-{Latex[length=1.6mm]}] (\x) -- (\y);
 \node[fpanel] at (-0.2,-1.75) {(c)};
\end{scope}
\begin{scope}[xshift=11.1cm]
 \draw[greg light] (0,0) ellipse (0.8cm and 0.75cm);
 \foreach \t in {90,210,330} {
  \begin{scope}[rotate=\t]
   \draw[greg set] (0.98,0) ellipse (0.42cm and 0.34cm);
  \end{scope}}
 \draw[ge] (90:0.56) -- (210:0.56) -- (330:0.56) -- (90:0.56);
 \draw[ge] (90:0.56) -- ([xshift=-0.16cm]90:1.15) (90:0.56) -- ([xshift=0.16cm]90:1.15) (210:0.56) -- (203:1.15) -- (217:1.15) (210:0.56) -- (217:1.15) (330:0.56) -- (330:1.15);
 \foreach \p in {(90:0.56),(210:0.56),(330:0.56),(203:1.15),(217:1.15),(330:1.15)} \node[gv] at \p {};
 \node[gv] at ([xshift=-0.16cm]90:1.15) {}; \node[gv] at ([xshift=0.16cm]90:1.15) {};
 \node[flabel] at (0,0.02) {$Q$};
 \node[fpanel] at (0,-1.75) {(d)};
\end{scope}
\end{tikzpicture}
\caption{The proof of \cref{lem:chainmember}. (a) Case 1: three branches at $v$ (magenta) that are not absorbable. We replace each of them by a branch with at most $b$ vertices. (b) Case 2: exactly two branches at $v$ are not absorbable. We replace them by smaller rooted graphs $R'$ and $S'$. (c) Case 3: the block-cut tree of $H$. Its nodes are the blocks (circles) and the cut vertices (magenta squares). Every cut vertex has exactly one outgoing edge, and every block has at most one outgoing edge. The block $Q$ is the only node without an outgoing edge. (d) The block $Q$ and its attachments (gray). All branches of the attachments are absorbable, and each attachment has at most $b-2$ vertices outside $Q$.}
\label{fig_chaincases}
\end{figure}

\begin{proof}
Let $H\in\obs(\Lcal)$, where $\Lcal=\Ccal(B;x,y)$. The graph $H$ is connected by \ref{cb_disjoint}. The graphs $K_1$ and $K_2$ belong to $\Lcal$, so $n(H)\geq3$. If $H$ is $2$-connected, then $n(H)\leq b+1$: otherwise, by \cref{obs:contracttwocon}, $H$ has an edge $e$ such that $H/e$ is $2$-connected. The graph $H/e$ has more than $b$ vertices, so $H/e\notin\Lcal$ by \ref{cb_twocon}, which contradicts the minimality of $H$. So, we may assume that $H$ has a cut vertex. We distinguish three cases; see \cref{fig_chaincases}.

\emph{Case 1: at some vertex $v$ of $H$, at least three branches are not absorbable.} By \ref{cb_small}, three of these branches have rooted minors that are not absorbable and have at most $b$ vertices each. Let $J$ be the union of these three rooted minors, where $v$ is their only common vertex. Suppose that $J\in\Lcal$, and let $p$ and $q$ be the vertices of \ref{ends_branch}. Each of the three branches of $J$ at $v$ contains $p$ or $q$ as a vertex different from $v$. This is impossible, because no two of these branches have a common vertex different from $v$. So, $J\notin\Lcal$, and \eqref{eq:minimality} gives
\[
 n(H)=n(J)\leq1+3(b-1)=3b-2<4b.
\]

\emph{Case 2: at some vertex $v$ of $H$, exactly two branches are not absorbable.} Let $(R,v)$ and $(S,v)$ be these two branches. All other branches at $v$ are absorbable. As $H\notin\Lcal$, \ref{ends_join} implies that the following does not hold: one of the rooted graphs $(R,v)$ and $(S,v)$ has a left end model, and the other one has a right end model.

Suppose first that one of the two rooted graphs, say $(R,v)$, has neither a left end model nor a right end model. By \ref{oneend_none}, it has a connected rooted minor $(R',v)$ with the same property and with at most $3b$ vertices. By \ref{cb_small}, $(S,v)$ has a rooted minor $(S',v)$ that is not absorbable and has at most $b$ vertices. By \ref{cb_all}, some branch of $R'$ at $v$ is not absorbable. So, \ref{ends_join} shows that the graph $J=R'\cup S'$ does not belong to $\Lcal$. By \eqref{eq:minimality},
\[
 n(H)=n(J)\leq3b+b-1<4b.
\]

Suppose now that each of the two rooted graphs has at least one end model. Then both have an end model of the same type and no end model of the other type. We may assume that $(R,v)$ and $(S,v)$ have left end models and no right end models. By \ref{oneend_one}, they have connected rooted minors $(R',v)$ and $(S',v)$ with no right end model and with at most $2b-1$ vertices each. By \ref{cb_all}, each of the graphs $R'$ and $S'$ has a branch at $v$ that is not absorbable. By \ref{ends_join}, the graph $J=R'\cup S'$ does not belong to $\Lcal$. By \eqref{eq:minimality},
\[
 n(H)=n(J)\leq2(2b-1)-1=4b-3<4b.
\]

\emph{Case 3: at every vertex of $H$, at most one branch is not absorbable.} We first find a block $Q$ of $H$ such that all branches outside $Q$ are absorbable. If all branches at some vertex $v$ were absorbable, then $H$ would belong to $\Lcal$ by \ref{cb_all}. So, at every vertex of $H$, exactly one branch is not absorbable. We direct the edges of the block-cut tree of $H$ as follows. Let $v$ be a cut vertex. Every branch of $H$ at $v$ contains exactly one block that contains $v$. We direct the edge between $v$ and the block in the branch that is not absorbable from $v$ to this block. We direct all other edges at $v$ from the block to $v$. So, every cut vertex has exactly one outgoing edge.

We show that every block $Q'$ has at most one outgoing edge. Suppose that there are edges from $Q'$ to two different cut vertices $u$ and $v$. Then the branch $(R_u,u)$ at $u$ that contains $Q'$ is absorbable, and the branch at $v$ that contains $Q'$ is absorbable. Let $(N,v)$ be the branch at $v$ that is not absorbable. It does not contain $Q'$, so it is contained in $R_u$ and does not contain $u$. In $R_u$, we contract a path of $Q'$ from $u$ to $v$ to one vertex, and we delete all vertices that belong neither to this path nor to $N$. The result is $(N,v)$. So, $(N,v)$ is a rooted minor of the absorbable rooted graph $(R_u,u)$, and it is absorbable, a contradiction.

A tree has one node more than edges. So, exactly one node of the block-cut tree has no outgoing edge. This node is a block $Q$. All edges at $Q$ are directed to $Q$. Therefore, for every cut vertex $v\in V(Q)$, the branch at $v$ that contains $Q$ is not absorbable, and all other branches at $v$ are absorbable. So, all branches of the attachments of $Q$ are absorbable.

\emph{The block $Q$ is $2$-connected, and $3\leq n(Q)\leq b$.} Suppose that $Q$ is a bridge with the endpoints $u$ and $v$. We represent $Q$ in one copy of $B$. The branch set of $v$ is $\{y\}$, and the branch set of $u$ consists of the vertices different from $y$ of a path from $x$ to $y$. By \ref{cb_absorb}, we can add all other branches at $u$ and at $v$. So, $H\in\Lcal$, a contradiction. Hence, $Q$ is $2$-connected. As $H$ has a cut vertex, $Q$ is a proper minor of $H$, so $Q\in\Lcal$. By \ref{cb_twocon}, $n(Q)\leq b$.

\emph{We have $w_v\leq b-2$ for every $v\in V(Q)$.} Suppose that $w_v\geq b-1$ for some $v\in V(Q)$. We take a spanning tree of the attachment $H_v$, and we delete leaves different from $v$ until exactly $b-2$ vertices different from $v$ remain. Let $J$ be the graph obtained from $H$ by deleting the same vertices. The graph $J$ is connected, $Q$ is a block of $J$, and every branch of an attachment of $J$ is a rooted minor of a branch of an attachment of $H$. So, all these branches are absorbable. By the minimality of $H$, we have $J\in\Lcal$. We apply \ref{ends_block} to $J$. It gives one or two vertices of $Q$ whose attachments are removed.
\begin{itemize}
\item Suppose that $v$ is one of these vertices. The graph that remains after the removal is the same for $J$ and for $H$. So, (1) or (2) of \ref{ends_block} holds for $H$, and $H\in\Lcal$, a contradiction.
\item Suppose that $v$ is not one of these vertices. The graph that remains after the removal contains $Q$ and the $b-2$ other vertices of the attachment at $v$. So, it has at least $3+(b-2)>b$ vertices, which contradicts the inequalities in \ref{ends_block}.
\end{itemize}

\emph{The bound for $n(H)$.} As $H\neq Q$, there is a vertex $a\in V(Q)$ with $w_a\geq1$. Let $z$ be a leaf of a spanning tree of the attachment $H_a$ with $z\neq a$. By the minimality of $H$, the graph $H-z$ belongs to $\Lcal$. By \ref{ends_block}, there are one or two attachments of $H-z$ such that at most $b$ vertices of $H-z$ remain if we remove them. Each of these attachments has at most $b-2$ vertices outside $Q$. So,
\[
 n(H)-1\leq b+2(b-2)=3b-4,
\]
and $n(H)\leq3b-3<4b$.
\end{proof}

\begin{corollary}\label{conj:second}\label{lem:secondpartial}
Let $T$ be a $2$-tree with $j+1$ vertices, where $j\geq2$, and let $x$ and $y$ be two distinct vertices of $T$.
\begin{enumerate}[label=\textit{\roman*.}]
\item Every graph in $\obs(\Dcal(T,x))$ has at most $3j$ vertices.
\item Every graph in $\obs(\Ccal(T;x,y))$ has at most $4j+4$ vertices.
\item Every graph in $\obs(\Dcal(K_4))$ has at most nine vertices.
\end{enumerate}
In particular, all these graphs have at most $4j+4$ vertices.
\end{corollary}

\begin{proof}
Part~\textit{i} is \cref{lem:daisymember} for $b=j+1$, part~\textit{ii} is \cref{lem:chainmember} for $b=j+1$, and part~\textit{iii} is \cref{lem:daisymember} for $b=4$. The last statement holds because $j\geq2$, so $9\leq4j+4$ and $3j\leq4j+4$.
\end{proof}

\subsection{The \texorpdfstring{$K_4$}{K4}-chain class}

In this subsection, we determine the set $\obs(\Ccal(K_4))$. It consists of the eleven graphs in \cref{fig:k4-chain-exact} (\cref{thm:k4-chain-obstructions}). We use the definitions and the results of \cref{app:chain-bounds} for $B=K_4$ and $b=4$.

An automorphism of $K_4$ exchanges the two terminals. So, a rooted graph has a left end model if and only if it has a right end model. In this subsection, we say that a rooted graph has an \emph{end model} if it has a left end model, and we write $\Ecal$ for the class of the connected rooted graphs that have an end model.

If we contract the edge between the two terminals of $K_4$, then we obtain a triangle whose root is the new vertex. So, a connected rooted graph is absorbable if and only if it has at most three vertices. A branch is \emph{small} if it has at most three vertices, and it is \emph{large} if it has at least four vertices. These numbers include the root. So, the small branches are the absorbable branches.

\begin{lemma}\label{lem:k4-chain-local}
The following hold.
\begin{enumerate}[label=\textit{\roman*.},ref=Lemma~\thelemma.\roman*,beginpenalty=10000]
\item\label{kc_large} If a connected graph $G$ belongs to $\Ccal(K_4)$, then at most two branches of $G$ at the same vertex are large. Let $(R,v)$ and $(S,v)$ be connected rooted graphs that have only the vertex $v$ in common, such that each of them has a large branch at $v$. Let $G$ be obtained from $R\cup S$ by adding a finite number (possibly zero) of small branches at $v$. Then $G\in\Ccal(K_4)$ if and only if $(R,v)\in\Ecal$ and $(S,v)\in\Ecal$.
\item\label{kc_root} Let $(R,r)$ be a connected rooted graph with more than four vertices, such that $r$ is not a cut vertex of $R$ and $r$ belongs to a $2$-connected block $Q$ of $R$. Then
\[
 (R,r)\in\Ecal\quad\Longleftrightarrow\quad
 \text{there is a vertex }v\in V(Q)\setminus\{r\}\text{ with }n(R)-w_v\leq4
 \text{ and }(R_v,v)\in\Ecal.
\]
\item\label{kc_block} Let $G$ be a connected graph with a $2$-connected block $Q$, such that all branches of the attachments of $Q$ are small. Then
\[
 G\in\Ccal(K_4)\quad\Longleftrightarrow\quad
 \text{there are two distinct vertices }u,v\in V(Q)\text{ with }n(G)-w_u-w_v\leq4.
\]
\end{enumerate}
\end{lemma}

\begin{proof}
\textit{i.} Let $p$ and $q$ be the vertices of \ref{ends_branch} for $G$. Every large branch of $G$ at a vertex $v$ is not absorbable, so it contains $p$ or $q$ as a vertex different from $v$. As two branches at $v$ have only the vertex $v$ in common, at most two branches at $v$ are large. The second statement is \ref{ends_join} for $B=K_4$, because left end models and right end models exist for the same rooted graphs.

\textit{ii} \emph{and} \textit{iii.} Every graph with at most four vertices is a subgraph of $K_4$. So, if $G'$ is a graph with at most four vertices, and $u$ and $v$ are two distinct vertices of $G'$, then $K_4$ has a minor model of $G'$ in which one of the two terminals is represented at $u$ and the other one at $v$. On the other hand, a minor of $K_4$ has at most four vertices. Therefore, property~(1) of \ref{ends_root} is equivalent to $n(R)-w_v\leq4$, and part~\textit{ii} is \ref{ends_root} for $B=K_4$. In the same way, (1) of \ref{ends_block} is equivalent to the inequality $n(G)-w_u-w_v\leq4$ in part~\textit{iii}. It remains to show that (2) of \ref{ends_block} implies this inequality for some $u$ and $v$. Suppose that (2) holds for a vertex $u\in V(Q)$. The graph obtained from $G$ by removing the attachment at $u$ is absorbable, so it has at most three vertices. As it contains $Q$, it is equal to $Q$, and $Q$ is a triangle. So, $n(G)-w_u-w_v=3$ for every vertex $v\in V(Q)\setminus\{u\}$.
\end{proof}

The next lemma describes three types of rooted graphs without an end model. Every connected rooted graph that has no end model and only blocks with at most four vertices contains one of them.

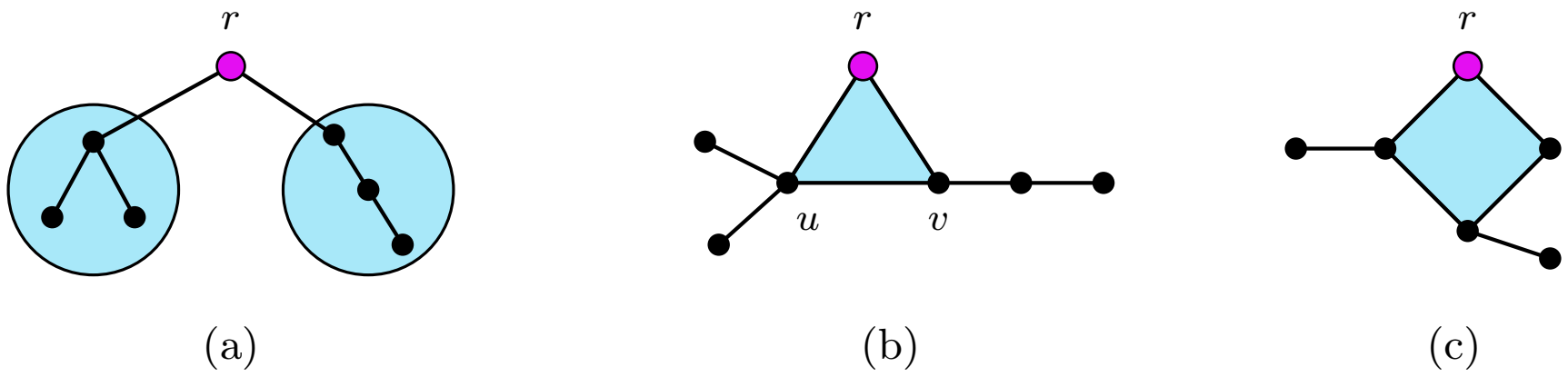
\begin{figure}[!htb]
\centering
\begin{tikzpicture}
\begin{scope}
 \draw[greg light] (-1.0,-0.45) ellipse (0.62cm and 0.62cm);
 \draw[greg light] (1.0,-0.45) ellipse (0.62cm and 0.62cm);
 \draw[ge] (0,0.45) -- (-1.0,-0.1) -- (-1.3,-0.65) (-1.0,-0.1) -- (-0.7,-0.65);
 \draw[ge] (0,0.45) -- (0.75,-0.05) -- (1.0,-0.45) -- (1.25,-0.85);
 \foreach \p in {(-1.0,-0.1),(-1.3,-0.65),(-0.7,-0.65),(0.75,-0.05),(1.0,-0.45),(1.25,-0.85)} \node[gv] at \p {};
 \node[gv ann] at (0,0.45) {}; \node[flabel] at (0,0.78) {$r$};
 \node[fpanel] at (0,-1.6) {(a)};
\end{scope}
\begin{scope}[xshift=4.6cm]
 \draw[greg light] (0,0.45) -- (-0.55,-0.4) -- (0.55,-0.4) -- cycle;
 \draw[ge] (0,0.45) -- (-0.55,-0.4) -- (0.55,-0.4) -- (0,0.45) (-0.55,-0.4) -- (-1.15,-0.1) (-0.55,-0.4) -- (-1.05,-0.85) (0.55,-0.4) -- (1.15,-0.4) -- (1.75,-0.4);
 \foreach \p in {(-0.55,-0.4),(0.55,-0.4),(-1.15,-0.1),(-1.05,-0.85),(1.15,-0.4),(1.75,-0.4)} \node[gv] at \p {};
 \node[gv ann] at (0,0.45) {}; \node[flabel] at (0,0.78) {$r$}; \node[flabel] at (-0.4,-0.68) {$u$}; \node[flabel] at (0.55,-0.68) {$v$};
 \node[fpanel] at (0.2,-1.6) {(b)};
\end{scope}
\begin{scope}[xshift=9.0cm]
 \draw[greg light] (0,0.45) -- (-0.6,-0.15) -- (0,-0.75) -- (0.6,-0.15) -- cycle;
 \draw[ge] (0,0.45) -- (-0.6,-0.15) -- (0,-0.75) -- (0.6,-0.15) -- (0,0.45) (-0.6,-0.15) -- (-1.25,-0.15) (0,-0.75) -- (0.6,-0.95);
 \foreach \p in {(-0.6,-0.15),(0,-0.75),(0.6,-0.15),(-1.25,-0.15),(0.6,-0.95)} \node[gv] at \p {};
 \node[gv ann] at (0,0.45) {}; \node[flabel] at (0,0.78) {$r$};
 \node[fpanel] at (-0.1,-1.6) {(c)};
\end{scope}
\end{tikzpicture}
\caption{The three forms of \cref{lem:k4-chain-end}. The root $r$ is magenta. (a) Two trees with four vertices, whose common vertex $r$ is a leaf of each tree. If we delete $r$, then each tree becomes a path $P_3$ (light blue), and the neighbor of $r$ is the middle vertex or an endpoint of this path. (b) A triangle (light blue) with the vertices $r$, $u$, and $v$. The attachments at $u$ and $v$ are copies of $P_3$. In this example, $u$ is the middle vertex and $v$ is an endpoint of the corresponding path. (c) A four-cycle (light blue) with leaves at two vertices different from $r$.}
\label{fig_kfourends}
\end{figure}

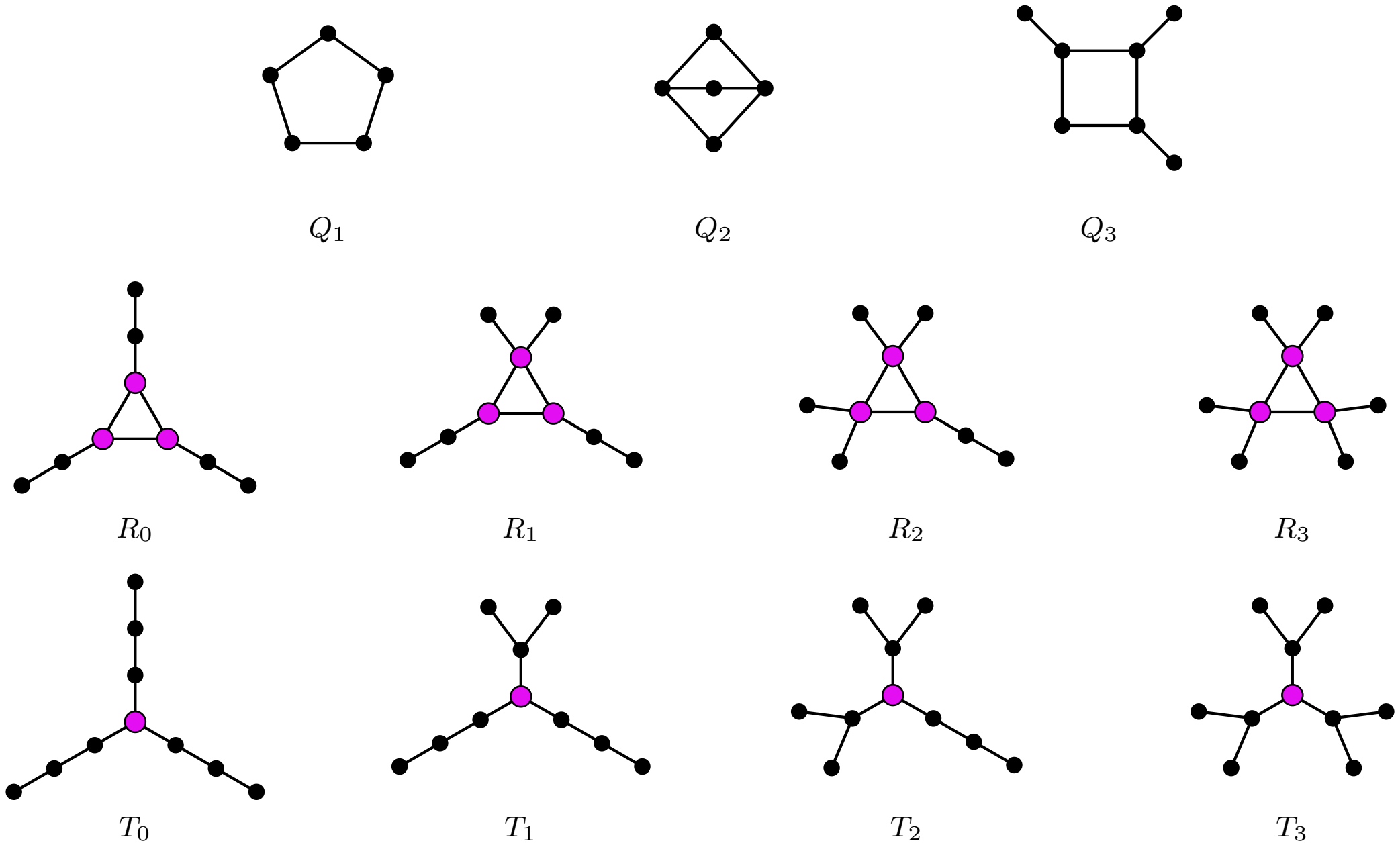
\begin{figure}[!htb]
\centering
\begin{tikzpicture}
\begin{scope}[xshift=-3.8cm,yshift=0cm,scale=0.46]%
 \coordinate (v0) at (0,1.176); \coordinate (v1) at (-1.236,0.278); \coordinate (v2) at (-0.764,-1.176); \coordinate (v3) at (0.764,-1.176); \coordinate (v4) at (1.236,0.278);
 \draw[ge] (v0)--(v1) (v0)--(v4) (v1)--(v2) (v2)--(v3) (v3)--(v4);
 \foreach \v in {v0,v1,v2,v3,v4} \node[gv] at (\v) {};
 \node[flabel] at (0,-3.043) {$Q_{1}$};
\end{scope}
\begin{scope}[xshift=0cm,yshift=0cm,scale=0.46]%
 \coordinate (v0) at (-1.1,0); \coordinate (v1) at (1.1,0); \coordinate (v2) at (0,1.2); \coordinate (v3) at (0,0); \coordinate (v4) at (0,-1.2);
 \draw[ge] (v0)--(v2) (v0)--(v3) (v0)--(v4) (v1)--(v2) (v1)--(v3) (v1)--(v4);
 \foreach \v in {v0,v1,v2,v3,v4} \node[gv] at (\v) {};
 \node[flabel] at (0,-3.043) {$Q_{2}$};
\end{scope}
\begin{scope}[xshift=3.8cm,yshift=0cm,scale=0.46]%
 \coordinate (v0) at (-0.8,0.8); \coordinate (v1) at (0.8,0.8); \coordinate (v2) at (0.8,-0.8); \coordinate (v3) at (-0.8,-0.8); \coordinate (v4) at (-1.6,1.6); \coordinate (v5) at (1.6,1.6); \coordinate (v6) at (1.6,-1.6);
 \draw[ge] (v0)--(v1) (v0)--(v3) (v0)--(v4) (v1)--(v2) (v1)--(v5) (v2)--(v3) (v2)--(v6);
 \foreach \v in {v0,v1,v2,v3,v4,v5,v6} \node[gv] at (\v) {};
 \node[flabel] at (0,-3.043) {$Q_{3}$};
\end{scope}
\begin{scope}[xshift=-5.7cm,yshift=-2.95cm,scale=0.46]%
 \coordinate (v0) at (0,0.1); \coordinate (v1) at (0,1.1); \coordinate (v2) at (0,2.1); \coordinate (v3) at (-0.693,-1.1); \coordinate (v4) at (-1.559,-1.6); \coordinate (v5) at (-2.425,-2.1); \coordinate (v6) at (0.693,-1.1); \coordinate (v7) at (1.559,-1.6); \coordinate (v8) at (2.425,-2.1);
 \draw[ge] (v0)--(v1) (v0)--(v3) (v0)--(v6) (v1)--(v2) (v3)--(v4) (v3)--(v6) (v4)--(v5) (v6)--(v7) (v7)--(v8);
 \foreach \v in {v1,v2,v4,v5,v7,v8} \node[gv] at (\v) {}; \foreach \v in {v0,v3,v6} \node[gv ann] at (\v) {};
 \node[flabel] at (0,-3.043) {$R_{0}$};
\end{scope}
\begin{scope}[xshift=-1.9cm,yshift=-2.95cm,scale=0.46]%
 \coordinate (v0) at (0,0.642); \coordinate (v1) at (0.696,1.558); \coordinate (v2) at (-0.696,1.558); \coordinate (v3) at (-0.693,-0.558); \coordinate (v4) at (-1.559,-1.058); \coordinate (v5) at (-2.425,-1.558); \coordinate (v6) at (0.693,-0.558); \coordinate (v7) at (1.559,-1.058); \coordinate (v8) at (2.425,-1.558);
 \draw[ge] (v0)--(v1) (v0)--(v2) (v0)--(v3) (v0)--(v6) (v3)--(v4) (v3)--(v6) (v4)--(v5) (v6)--(v7) (v7)--(v8);
 \foreach \v in {v1,v2,v4,v5,v7,v8} \node[gv] at (\v) {}; \foreach \v in {v0,v3,v6} \node[gv ann] at (\v) {};
 \node[flabel] at (0,-3.043) {$R_{1}$};
\end{scope}
\begin{scope}[xshift=1.9cm,yshift=-2.95cm,scale=0.46]%
 \coordinate (v0) at (-0.296,0.672); \coordinate (v1) at (0.4,1.588); \coordinate (v2) at (-0.992,1.588); \coordinate (v3) at (-0.988,-0.527); \coordinate (v4) at (-2.129,-0.383); \coordinate (v5) at (-1.433,-1.588); \coordinate (v6) at (0.397,-0.527); \coordinate (v7) at (1.263,-1.028); \coordinate (v8) at (2.129,-1.528);
 \draw[ge] (v0)--(v1) (v0)--(v2) (v0)--(v3) (v0)--(v6) (v3)--(v4) (v3)--(v5) (v3)--(v6) (v6)--(v7) (v7)--(v8);
 \foreach \v in {v1,v2,v4,v5,v7,v8} \node[gv] at (\v) {}; \foreach \v in {v0,v3,v6} \node[gv ann] at (\v) {};
 \node[flabel] at (0,-3.043) {$R_{2}$};
\end{scope}
\begin{scope}[xshift=5.7cm,yshift=-2.95cm,scale=0.46]%
 \coordinate (v0) at (0,0.672); \coordinate (v1) at (0.696,1.588); \coordinate (v2) at (-0.696,1.588); \coordinate (v3) at (-0.693,-0.527); \coordinate (v4) at (-1.834,-0.383); \coordinate (v5) at (-1.138,-1.588); \coordinate (v6) at (0.693,-0.527); \coordinate (v7) at (1.138,-1.588); \coordinate (v8) at (1.834,-0.383);
 \draw[ge] (v0)--(v1) (v0)--(v2) (v0)--(v3) (v0)--(v6) (v3)--(v4) (v3)--(v5) (v3)--(v6) (v6)--(v7) (v6)--(v8);
 \foreach \v in {v1,v2,v4,v5,v7,v8} \node[gv] at (\v) {}; \foreach \v in {v0,v3,v6} \node[gv ann] at (\v) {};
 \node[flabel] at (0,-3.043) {$R_{3}$};
\end{scope}
\begin{scope}[xshift=-5.7cm,yshift=-5.9cm,scale=0.46]%
 \coordinate (v0) at (0,-0.75); \coordinate (v1) at (0,0.25); \coordinate (v2) at (0,1.25); \coordinate (v3) at (0,2.25); \coordinate (v4) at (-0.866,-1.25); \coordinate (v5) at (-1.732,-1.75); \coordinate (v6) at (-2.598,-2.25); \coordinate (v7) at (0.866,-1.25); \coordinate (v8) at (1.732,-1.75); \coordinate (v9) at (2.598,-2.25);
 \draw[ge] (v0)--(v1) (v0)--(v4) (v0)--(v7) (v1)--(v2) (v2)--(v3) (v4)--(v5) (v5)--(v6) (v7)--(v8) (v8)--(v9);
 \foreach \v in {v1,v2,v3,v4,v5,v6,v7,v8,v9} \node[gv] at (\v) {}; \foreach \v in {v0} \node[gv ann] at (\v) {};
 \node[flabel] at (0,-3.043) {$T_{0}$};
\end{scope}
\begin{scope}[xshift=-1.9cm,yshift=-5.9cm,scale=0.46]%
 \coordinate (v0) at (0,-0.208); \coordinate (v1) at (0,0.792); \coordinate (v2) at (0.696,1.708); \coordinate (v3) at (-0.696,1.708); \coordinate (v4) at (-0.866,-0.708); \coordinate (v5) at (-1.732,-1.208); \coordinate (v6) at (-2.598,-1.708); \coordinate (v7) at (0.866,-0.708); \coordinate (v8) at (1.732,-1.208); \coordinate (v9) at (2.598,-1.708);
 \draw[ge] (v0)--(v1) (v0)--(v4) (v0)--(v7) (v1)--(v2) (v1)--(v3) (v4)--(v5) (v5)--(v6) (v7)--(v8) (v8)--(v9);
 \foreach \v in {v1,v2,v3,v4,v5,v6,v7,v8,v9} \node[gv] at (\v) {}; \foreach \v in {v0} \node[gv ann] at (\v) {};
 \node[flabel] at (0,-3.043) {$T_{1}$};
\end{scope}
\begin{scope}[xshift=1.9cm,yshift=-5.9cm,scale=0.46]%
 \coordinate (v0) at (-0.296,-0.177); \coordinate (v1) at (-0.296,0.823); \coordinate (v2) at (0.4,1.738); \coordinate (v3) at (-0.992,1.738); \coordinate (v4) at (-1.162,-0.677); \coordinate (v5) at (-2.303,-0.532); \coordinate (v6) at (-1.607,-1.738); \coordinate (v7) at (0.57,-0.677); \coordinate (v8) at (1.436,-1.177); \coordinate (v9) at (2.303,-1.677);
 \draw[ge] (v0)--(v1) (v0)--(v4) (v0)--(v7) (v1)--(v2) (v1)--(v3) (v4)--(v5) (v4)--(v6) (v7)--(v8) (v8)--(v9);
 \foreach \v in {v1,v2,v3,v4,v5,v6,v7,v8,v9} \node[gv] at (\v) {}; \foreach \v in {v0} \node[gv ann] at (\v) {};
 \node[flabel] at (0,-3.043) {$T_{2}$};
\end{scope}
\begin{scope}[xshift=5.7cm,yshift=-5.9cm,scale=0.46]%
 \coordinate (v0) at (0,-0.177); \coordinate (v1) at (0,0.823); \coordinate (v2) at (0.696,1.738); \coordinate (v3) at (-0.696,1.738); \coordinate (v4) at (-0.866,-0.677); \coordinate (v5) at (-2.007,-0.532); \coordinate (v6) at (-1.311,-1.738); \coordinate (v7) at (0.866,-0.677); \coordinate (v8) at (1.311,-1.738); \coordinate (v9) at (2.007,-0.532);
 \draw[ge] (v0)--(v1) (v0)--(v4) (v0)--(v7) (v1)--(v2) (v1)--(v3) (v4)--(v5) (v4)--(v6) (v7)--(v8) (v7)--(v9);
 \foreach \v in {v1,v2,v3,v4,v5,v6,v7,v8,v9} \node[gv] at (\v) {}; \foreach \v in {v0} \node[gv ann] at (\v) {};
 \node[flabel] at (0,-3.043) {$T_{3}$};
\end{scope}
\end{tikzpicture}
\caption{The eleven graphs in $\obs(\Ccal(K_4))$ (\cref{thm:k4-chain-obstructions}). In $R_0,\dots,R_3$, the magenta vertices are the vertices of the triangle. In $T_0,\dots,T_3$, the magenta vertex is the vertex adjacent to the three roots.}
\label{fig:k4-chain-exact}
\end{figure}

\begin{lemma}
\label{lem:k4-chain-end}
Let $(R,r)$ be a connected rooted graph such that all blocks of $R$ have at most four vertices. If $(R,r)\notin\Ecal$, then $(R,r)$ has a rooted minor of one of the following three forms; see \cref{fig_kfourends}:
\begin{enumerate}[label=\textit{\roman*.},ref=Lemma~\thelemma.\roman*,beginpenalty=10000]
\item\label{ke_trees} two trees with four vertices that have only the root in common, where the root is a leaf of each tree;
\item\label{ke_triangle} a triangle that contains the root, together with an attachment at each of the other two vertices of the triangle, such that each of the two attachments is a copy of $P_3$ (the attachment vertex is an endpoint of $P_3$ or its middle vertex);
\item\label{ke_cycle} a four-cycle that contains the root, together with one leaf at each of two other vertices of the cycle.
\end{enumerate}
A rooted graph of one of these three forms has no end model and has at most seven vertices.
\end{lemma}

\begin{proof}
Let $\Ncal$ be the set of the connected rooted graphs that do not belong to $\Ecal$. As left end models and right end models exist for the same rooted graphs, $\Ncal=\Ncal_{\mathsf{left}}=\Ncal_{\mathsf{right}}$ for $B=K_4$. Let $(J,r)$ be a rooted minor of $(R,r)$ that is minimal in $\Ncal$. By \cref{cor:localize}, all blocks of $J$ have at most four vertices. If $J$ has at most four vertices, then it is a subgraph of $K_4$, so $(J,r)\in\Ecal$, a contradiction. Hence, $n(J)\geq5$, and $J$ is not $2$-connected. By \cref{chainbound:lem:root}, there are two cases.

\emph{The case of \ref{root_two}.} The graph $J$ is the union of two large branches at $r$. In each branch, we choose a tree with four vertices in which $r$ is a leaf. To find it, let $A$ be the branch without $r$, and let $a\in V(A)$ be a neighbor of $r$. We take a spanning tree of the connected graph $A$, and we delete leaves different from $a$ until three vertices remain. We add the vertex $r$ and the edge $ra$. The union of the two trees has the form~\textit{i}.

\emph{The case of \ref{root_block}.} The root $r$ belongs to a $2$-connected block $Q$ of $J$ with three or four vertices, $r$ is not a cut vertex, and the attachment $(J_v,v)$ belongs to $\Ecal$ for every $v\in V(Q)$. By \ref{kc_root}, no vertex $v\in V(Q)\setminus\{r\}$ satisfies $n(J)-w_v\leq4$. So, by \eqref{eq:attsum},
\[
 n(Q)+\sum_{z\in V(Q)\setminus\{v\}}w_z\geq5\qquad\text{for every }v\in V(Q)\setminus\{r\},
\]
and $w_r=0$.
\begin{itemize}
\item Suppose that $Q$ is a triangle with the vertices $r$, $u$, and $v$. The inequality for $v$ is $3+w_u\geq5$, and the inequality for $u$ is $3+w_v\geq5$. So, $w_u\geq2$ and $w_v\geq2$. In each of the attachments $J_u$ and $J_v$, we take a spanning tree, and we delete leaves different from the root until three vertices remain. The result is a copy of $P_3$, whose root is an endpoint or the middle vertex. Together with $Q$, we obtain the form~\textit{ii}.
\item Suppose that $Q$ has four vertices. Suppose that at most one vertex of $Q$ has an attachment with $w_z\geq1$, and let $v\in V(Q)\setminus\{r\}$ be this vertex, or an arbitrary vertex of $V(Q)\setminus\{r\}$ if there is no such vertex. The inequality for $v$ gives $4\geq5$, a contradiction. So, at least two vertices of $Q$ have an attachment with $w_z\geq1$, and they are different from $r$. At each of these two vertices, we keep one neighbor outside $Q$, and we delete all other vertices outside $Q$. The $2$-connected graph $Q$ with four vertices contains a cycle with four vertices. We keep the edges of this cycle and delete all other edges of $Q$. We obtain the form~\textit{iii}.
\end{itemize}

It remains to show that the rooted graphs of the three forms have no end model. A rooted graph of the form~\textit{i} has two large branches at $r$. Suppose that it has an end model. By \ref{ends_branch}, we can choose $p=r$, so both branches contain $q$ as a vertex different from $r$, which is impossible. A rooted graph of the form~\textit{ii} has $3+2+2=7$ vertices, and $w_v\leq2$ for every $v\in V(Q)\setminus\{r\}$. So, $n-w_v\geq5$, where $n$ is the number of vertices, and the rooted graph has no end model by \ref{kc_root}. A rooted graph of the form~\textit{iii} has $4+1+1=6$ vertices, and $w_v\leq1$ for every $v\in V(Q)\setminus\{r\}$. So, $n-w_v\geq5$, and the rooted graph has no end model by \ref{kc_root}. A rooted graph of the form~\textit{i} has $1+3+3=7$ vertices. So, all these rooted graphs have at most seven vertices.
\end{proof}

\begin{theorem}
\label{thm:k4-chain-obstructions}
Let $Q_1=C_5$, let $Q_2=K_{2,3}$, and let $Q_3$ be the graph obtained from a four-cycle by adding one leaf at each of three of its vertices. For $i\in\{0,1,2,3\}$, take three disjoint copies of $P_3$. In exactly $i$ of these copies, the root is the middle vertex. In the other copies, the root is an endpoint. Let $R_i$ be obtained by adding the three edges between the three roots, and let $T_i$ be obtained by adding a new vertex that is adjacent to the three roots. Then
\[
 \obs(\Ccal(K_4))=\{Q_1,Q_2,Q_3\}
              \cup\{R_i,T_i\mid 0\leq i\leq3\};
\]
see \cref{fig:k4-chain-exact}. The maximum number of vertices of these graphs is ten, and it is attained by the graphs $T_i$.
\end{theorem}

\begin{proof}
The proof has three parts. First, the eleven graphs do not belong to $\Ccal(K_4)$. Second, every graph in $\obs(\Ccal(K_4))$ contains one of them as a minor. Third, all proper minors of the eleven graphs belong to $\Ccal(K_4)$. These three facts imply the theorem.

\emph{Part 1: the eleven graphs do not belong to $\Ccal(K_4)$.}
\begin{itemize}
\item The graphs $Q_1$ and $Q_2$ are $2$-connected and have five vertices, so they are not minors of $K_4$. By \ref{cb_twocon}, they do not belong to $\Ccal(K_4)$.
\item In $T_i$, the vertex adjacent to the three roots has three large branches. By \ref{kc_large}, $T_i\notin\Ccal(K_4)$.
\item In $R_i$, the block $Q$ is the triangle, and all branches of the attachments have at most three vertices. We have $n(R_i)=9$, and $w_v=2$ for every $v\in V(Q)$. So, $n(R_i)-w_u-w_v=5$ for every two distinct vertices $u,v\in V(Q)$, and $R_i\notin\Ccal(K_4)$ by \ref{kc_block}.
\item In $Q_3$, the block $Q$ is the four-cycle. We have $n(Q_3)=7$, and $w_v\leq1$ for every $v\in V(Q)$. So, $n(Q_3)-w_u-w_v\geq5$ for every two distinct vertices $u,v\in V(Q)$, and $Q_3\notin\Ccal(K_4)$ by \ref{kc_block}.
\end{itemize}

\emph{Part 2: every graph in $\obs(\Ccal(K_4))$ contains one of the eleven graphs as a minor.} Let $H\in\obs(\Ccal(K_4))$. The graph $H$ is connected by \ref{cb_disjoint}.

\emph{Some block of $H$ has at least five vertices.} By \cref{obs:contracttwocon}, we can contract edges of this block until we obtain a $2$-connected graph $D$ with exactly five vertices. If $D$ contains a cycle with five vertices, then $Q_1=C_5$ is a minor of $H$. Suppose that $D$ contains no cycle with five vertices. We show that $D$ contains $Q_2=K_{2,3}$. The $2$-connected graph $D$ contains a cycle. If this cycle is a triangle, then a vertex of $D$ outside the triangle is joined to two different vertices of the triangle by two paths that have only this vertex in common and that contain no other vertex of the triangle. These two paths and two edges of the triangle form a cycle with at least four vertices. So, in every case, $D$ contains a cycle $C$ with four vertices. The fifth vertex of $D$ has at least two neighbors in $C$. Two of its neighbors cannot be consecutive vertices of $C$, because $D$ contains no cycle with five vertices. So, it has exactly two neighbors in $C$, and they are opposite vertices of $C$. Each of these two opposite vertices is adjacent to the three other vertices of $D$, so $D$ contains $K_{2,3}$ as a subgraph.

From now on, we assume that all blocks of $H$ have at most four vertices.

\emph{No block of $H$ with four vertices has more than four edges.} Let $Q$ be a block of $H$ with four vertices. It contains a cycle $C$ with four vertices. Suppose that $Q$ has other edges, and let $H'$ be obtained from $H$ by deleting them. By the minimality of $H$, we have $H'\in\Ccal(K_4)$. We consider a minor model of $H'$ in a chain. The cycle $C$ is $2$-connected. So, by \cref{lem:localize}, there is a copy $B_i$ of $K_4$ in this chain such that the intersections of $V(B_i)$ with the branch sets of the vertices of $C$ form a minor model of $C$ in $B_i$. As $B_i$ has only four vertices, each of the four intersections consists of one vertex. All vertices of $B_i$ are adjacent, so the chain has an edge between every two of the four branch sets. Therefore, the minor model of $H'$ is also a minor model of $H$, and $H\in\Ccal(K_4)$, a contradiction. So, every block of $H$ is an edge, a triangle, or a four-cycle.

\emph{Some vertex $v$ of $H$ has three large branches.} In each of these branches, we choose a tree with four vertices in which $v$ is a leaf, as in the proof of \cref{lem:k4-chain-end}. If we delete $v$ from such a tree, then we obtain a path $P_3$, and the neighbor of $v$ is an endpoint or the middle vertex of this path. So, the union of the three trees is one of the graphs $T_0,\dots,T_3$.

\emph{Some vertex $v$ of $H$ has exactly two large branches $(R,v)$ and $(S,v)$.} The other branches at $v$ are small. As $H\notin\Ccal(K_4)$, \ref{kc_large} implies that one of the two large branches, say $(R,v)$, does not belong to $\Ecal$. So, $(R,v)$ has a rooted minor of one of the three forms of \cref{lem:k4-chain-end}.
\begin{itemize}
\item In the form \ref{ke_trees}, there are two trees with four vertices in which $v$ is a leaf. We choose a third tree of this type in the branch $S$. The union of the three trees is one of the graphs $T_0,\dots,T_3$.
\item In the form \ref{ke_triangle}, there is a triangle that contains $v$, and the attachments at the two other vertices are copies of $P_3$. In the branch $S$, we choose a tree with three vertices that contains $v$. This tree is a copy of $P_3$, and it is the attachment at $v$. So, we obtain one of the graphs $R_0,\dots,R_3$.
\item In the form \ref{ke_cycle}, there is a four-cycle that contains $v$, and there are leaves at two other vertices of the cycle. We add an edge of $S$ that is incident with $v$. We obtain the graph $Q_3$.
\end{itemize}

\emph{Every vertex of $H$ has at most one large branch.} The graph $H$ has at least five vertices, because every graph with at most four vertices is a subgraph of $K_4$. As its blocks have at most four vertices, $H$ has a cut vertex. We are in Case~3 of the proof of \cref{lem:chainmember}. This case shows that $H$ has a $2$-connected block $Q$ such that all branches of its attachments are small. By \ref{kc_block}, $n(H)-w_u-w_v\geq5$ for every two distinct vertices $u,v\in V(Q)$.
\begin{itemize}
\item Suppose that $Q$ is a triangle. If $z$ is the vertex of $Q$ different from $u$ and $v$, then the inequality is $3+w_z\geq5$. So, $w_z\geq2$ for every $z\in V(Q)$. In each of the three attachments, we choose a tree with three vertices that contains the vertex of $Q$. We obtain one of the graphs $R_0,\dots,R_3$.
\item Suppose that $Q$ is a four-cycle. If $z$ and $z'$ are the vertices of $Q$ different from $u$ and $v$, then the inequality is $4+w_z+w_{z'}\geq5$. So, among every two vertices of $Q$, at least one has an attachment with at least one vertex outside $Q$. Therefore, at least three vertices of $Q$ have such an attachment. At each of these three vertices, we keep one edge of the attachment, and we obtain the graph $Q_3$.
\end{itemize}

\emph{Part 3: all proper minors of the eleven graphs belong to $\Ccal(K_4)$.} It is enough to consider the graphs that are obtained by deleting or contracting one edge: every vertex of the eleven graphs is incident with an edge, so a graph obtained by deleting a vertex is a minor of a graph obtained by deleting an edge. The class $\Ccal(K_4)$ is closed under disjoint unions by \ref{cb_disjoint}, and it contains all graphs with at most four vertices.

We use the following fact. \emph{If a connected graph consists of a path $v_1\cdots v_h$ and of small branches at the vertices of this path, then it belongs to $\Ccal(K_4)$.} If $h\geq2$, we take the chain $\mathscr C_{h-1}(K_4)$ with the terminals $c_0,\dots,c_{h-1}$, we let $\{c_{i-1}\}$ be the branch set of $v_i$ for every $i\in[h]$, and we add the small branches one by one by \ref{cb_absorb}. If $h=1$, the fact follows from \ref{cb_all}.
\begin{itemize}
\item \emph{The graphs $Q_1$ and $Q_2$.} From $Q_1=C_5$, we obtain $P_5$ and $C_4$. The graph $P_5$ is a path. From $Q_2=K_{2,3}$, the contraction of an edge gives the diamond. The deletion of an edge gives a four-cycle with one leaf. This graph has five vertices and $w_v=1$ for one vertex $v$ of the cycle, so it belongs to $\Ccal(K_4)$ by \ref{kc_block}.
\item \emph{The graphs $T_i$.} Let $v$ be the vertex of $T_i$ that is adjacent to the three roots. Every edge belongs to one of the three branches at $v$. If we delete or contract this edge, then this branch loses at least one vertex, or it is separated from $v$. The other two branches are not changed, and each of them has four vertices. So, in the connected component that contains $v$, exactly two branches at $v$ are large. They belong to $\Ecal$, because every connected graph with at most four vertices is a subgraph of $K_4$. By \ref{kc_large}, the component that contains $v$ belongs to $\Ccal(K_4)$. A second connected component has at most three vertices.
\item \emph{An edge of $R_i$ or $Q_3$ outside the cycle.} If we delete or contract such an edge, then at least one attachment loses at least one vertex. Let $G$ be the connected component that contains the cycle. A second connected component has at most two vertices. In the case of $R_i$, let $u$ and $v$ be the vertices of the triangle whose attachments are not changed. The third vertex has $w_z\leq1$, so $n(G)-w_u-w_v\leq3+1=4$. In the case of $Q_3$, only two vertices $u$ and $v$ of the cycle still have a leaf, so $n(G)-w_u-w_v=4$. By \ref{kc_block}, $G\in\Ccal(K_4)$.
\item \emph{An edge of the cycle of $R_i$ or $Q_3$.} If we delete this edge, then the remaining part of the cycle is a path, and all attachments have at most three vertices. If we contract an edge of the triangle of $R_i$, then the triangle becomes an edge, and all branches at its two endpoints that do not contain this edge are small. In these cases, the graph belongs to $\Ccal(K_4)$ by the fact about paths. If we contract an edge of the cycle of $Q_3$, then the result $G$ consists of a triangle and of three leaves at its vertices. If one vertex of the triangle has two leaves, let $u$ be this vertex, and let $v$ be the other vertex with a leaf. If every vertex of the triangle has one leaf, let $u$ and $v$ be two arbitrary vertices of the triangle. In both cases, $n(G)-w_u-w_v\leq6-2=4$, and $G\in\Ccal(K_4)$ by \ref{kc_block}.
\end{itemize}
So, all eleven graphs belong to $\obs(\Ccal(K_4))$. The graphs $T_i$ have $1+3\cdot3=10$ vertices, the graphs $R_i$ have nine vertices, and the graphs $Q_1$, $Q_2$, and $Q_3$ have at most seven vertices.
\end{proof}

\subsection{Packing classes and \texorpdfstring{$k$}{k}-diamonds}

The first statement of the next lemma is \cite[Lemma~4.7]{KominatosMT26Obstructions}. We include its short proof.

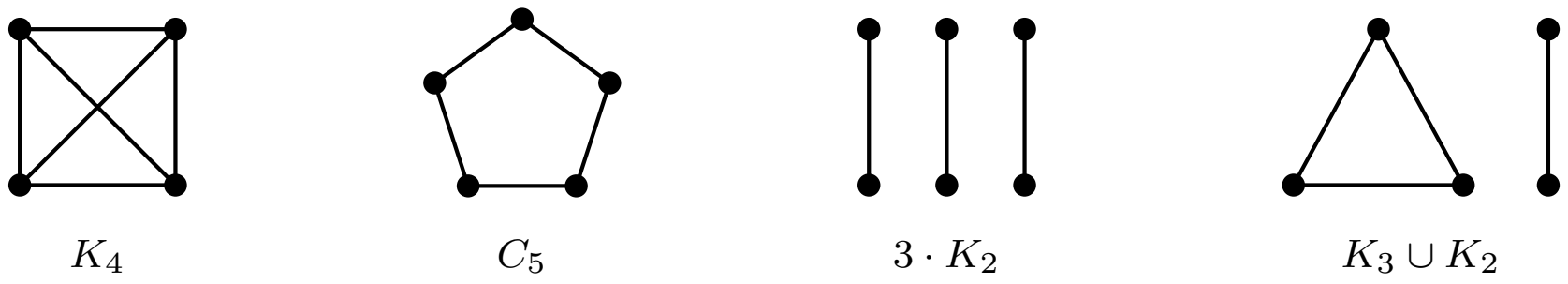
\begin{figure}[!htb]
\centering
\begin{tikzpicture}
\begin{scope}
 \coordinate (a) at (0,0); \coordinate (b) at (1.1,0); \coordinate (c) at (1.1,1.1); \coordinate (d) at (0,1.1);
 \draw[ge] (a)--(b)--(c)--(d)--(a) (a)--(c) (b)--(d);
 \foreach \p in {a,b,c,d} \node[gv] at (\p) {};
 \node[flabel] at (0.55,-0.5) {$K_4$};
\end{scope}
\begin{scope}[xshift=3cm]
 \foreach \i in {0,...,4} \coordinate (v\i) at ({0.55+0.65*cos(90+72*\i)},{0.52+0.65*sin(90+72*\i)});
 \draw[ge] (v0)--(v1)--(v2)--(v3)--(v4)--cycle;
 \foreach \i in {0,...,4} \node[gv] at (v\i) {};
 \node[flabel] at (0.55,-0.5) {$C_5$};
\end{scope}
\begin{scope}[xshift=6cm]
 \foreach \x in {0,0.55,1.1} { \draw[ge] (\x,0)--(\x,1.1); \node[gv] at (\x,0) {}; \node[gv] at (\x,1.1) {}; }
 \node[flabel] at (0.55,-0.5) {$3\cdot K_2$};
\end{scope}
\begin{scope}[xshift=9cm]
 \coordinate (a) at (0,0); \coordinate (b) at (1.2,0); \coordinate (c) at (0.6,1.1);
 \draw[ge] (a)--(b)--(c)--cycle (1.8,0)--(1.8,1.1);
 \foreach \p in {a,b,c} \node[gv] at (\p) {}; \node[gv] at (1.8,0) {}; \node[gv] at (1.8,1.1) {};
 \node[flabel] at (0.9,-0.5) {$K_3\cup K_2$};
\end{scope}
\end{tikzpicture}
\caption{The four graphs in $\obs(\Mcal)$ (\ref{pb_book}).}
\label{fig:book-obstructions}
\end{figure}

\begin{lemma}\label{prop:secondknown}
\label{prop:packing-obstruction-size}
The following hold.
\begin{enumerate}[label=\textit{\roman*.},ref=Lemma~\thelemma.\roman*]
\item\label{pb_pack} If $F$ is a connected graph, then every graph in $\obs(\Gcal^F)$ is connected and has at most $n(F)+1$ vertices.
\item\label{pb_book} We have $\obs(\Mcal)=\{K_4,C_5,3\cdot K_2,K_3\cup K_2\}$; see \cref{fig:book-obstructions}.
\end{enumerate}
\end{lemma}

\begin{proof}
\textit{i.} Let $H\in\obs(\Gcal^F)$. By \ref{memb_pack}, a graph belongs to $\Gcal^F$ if and only if all its connected components are minors of $F$. If $H$ were disconnected, then every connected component of $H$ would be a proper minor of $H$. So, it would belong to $\Gcal^F$, and it would be a minor of $F$. Therefore, $H$ would belong to $\Gcal^F$, a contradiction. So, $H$ is connected.

Suppose that $n(H)\geq n(F)+2$. Let $z$ be a leaf of a spanning tree of $H$. The connected graph $H-z$ has at least $n(F)+1$ vertices, so it is not a minor of $F$, and $H-z\notin\Gcal^F$. This contradicts the minimality of $H$.

\textit{ii.} By \ref{memb_book}, the graphs in $\Mcal$ are exactly the graphs that have a vertex cover with at most two vertices. None of the graphs $K_4$, $C_5$, $3\cdot K_2$, and $K_3\cup K_2$ has such a vertex cover. If we delete or contract an edge of one of these four graphs, then we obtain a graph that has such a vertex cover. As the four graphs have no isolated vertices, every proper minor of one of them is a minor of a graph obtained in this way. So, the four graphs belong to $\obs(\Mcal)$.

Conversely, let $H\in\obs(\Mcal)$. We show that $H$ contains one of the four graphs as a subgraph. By the minimality of $H$, this implies that $H$ is equal to this graph.

The graph $H$ has no isolated vertex, and it has an edge $uv$. By the minimality of $H$, the graph $H-uv$ has a vertex cover $C$ with $|C|\leq2$. We have $u,v\notin C$, because otherwise $C$ would be a vertex cover of $H$. We have $|C|=2$, because otherwise $C\cup\{u\}$ would be a vertex cover of $H$ with at most two vertices. Let $C=\{c_1,c_2\}$ and $A=V(H)\setminus\{c_1,c_2,u,v\}$. Every edge of $H$ different from $uv$ has an endpoint in $C$. So, the vertices of $A$ are pairwise non-adjacent, every vertex of $A$ has a neighbor in $C$, and no vertex of $A$ is adjacent to $u$ or $v$. The sets $\{c_1,u\}$ and $\{c_1,v\}$ are not vertex covers of $H$. Hence, $c_2$ has a neighbor in $A$, or $c_2$ is adjacent to $u$ and to $v$. The same holds for $c_1$.

\emph{Case 1: both $c_1$ and $c_2$ are adjacent to $u$ and to $v$.} If $c_1c_2\in E(H)$, then $c_1,c_2,u$, and $v$ form a $K_4$. If $c_1c_2\notin E(H)$, then some vertex $c_i$ has a neighbor $a\in A$, because $\{u,v\}$ is not a vertex cover of $H$. The triangle with the vertices $c_{3-i},u$, and $v$ and the edge $c_ia$ form $K_3\cup K_2$.

\emph{Case 2: at least one of the vertices $c_1$ and $c_2$ is not adjacent to both $u$ and $v$.} We may assume that this vertex is $c_1$. Then $c_1$ has a neighbor $a\in A$.
\begin{itemize}
\item If $c_2$ is adjacent to $u$ and to $v$, then the triangle with the vertices $c_2,u$, and $v$ and the edge $c_1a$ form $K_3\cup K_2$.
\item Suppose that $c_2$ is not adjacent to both $u$ and $v$. Then $c_2$ also has a neighbor in $A$. If $c_1$ and $c_2$ have different neighbors $a_1,a_2\in A$, then the edges $c_1a_1$, $c_2a_2$, and $uv$ form $3\cdot K_2$. Otherwise, $a$ is the only neighbor of $c_1$ in $A$ and the only neighbor of $c_2$ in $A$. As every vertex of $A$ has a neighbor in $C$, we have $A=\{a\}$. If $c_1c_2\in E(H)$, then the triangle with the vertices $a,c_1$, and $c_2$ and the edge $uv$ form $K_3\cup K_2$. If $c_1c_2\notin E(H)$, then we use that $\{a,u\}$ and $\{a,v\}$ are not vertex covers of $H$. So, some vertex $c_i$ is adjacent to $v$, and some vertex $c_{i'}$ is adjacent to $u$. We have $i\neq i'$, because neither $c_1$ nor $c_2$ is adjacent to both $u$ and $v$. Therefore, $a\,c_{i'}\,u\,v\,c_i$ is a cycle with five vertices.\qedhere
\end{itemize}
\end{proof}

The set $\obs(\Mcal)$ in \cite[Lemma~4.3 and Figure~7]{KominatosMT26Obstructions} contains also the path $P_5$. This is incorrect, because $P_5\in\Mcal$: if $xy$ is the spine of $\mathscr M_3$ and $p_1,p_2,p_3$ are the other vertices, then $p_1\,x\,p_2\,y\,p_3$ is a path with five vertices in $\mathscr M_3$.

\begin{corollary}
\label{cor:packing-threshold-bounds}
Let $1\leq r<2$.
\begin{enumerate}[label=\textit{\roman*.},ref=Corollary~\thecorollary.\roman*]
\item\label{pt_gt} If $F\in\Fgt r$, then every graph in $\obs(\Gcal^F)$ has at most $v_>(r)+1$ vertices.
\item\label{pt_ge} If $F\in\Fge r$, then every graph in $\obs(\Gcal^F)$ has at most $v_{\geq}(r)+1$ vertices.
\item\label{pt_aj} If $F\in\Fge{a_j}$ for some integer $j\geq1$, then every graph in $\obs(\Gcal^F)$ has at most $3j^2+2j$ vertices.
\end{enumerate}
\end{corollary}

\begin{proof}
The graphs in $\Fgt r$ and in $\Fge r$ are connected by \cref{lem:thresholdbasics}. By \cref{thm:bounds}, they have at most $v_>(r)$ and at most $v_{\geq}(r)$ vertices, respectively. So, parts~\textit{i} and~\textit{ii} follow from \ref{pb_pack}. For part~\textit{iii}, let $r=a_j$. Then $2-r=\frac1j$, so $k(r)=j+1$ and
\[
 v(r)=\frac{3(j+1)-1}{(j+1)\cdot\frac1j-1}=j(3j+2).
\]
Hence, $v_{\geq}(a_j)+1=j(3j+2)=3j^2+2j$.
\end{proof}

\begin{corollary}
\label{cor:twelve}
If $F\in\Fge2$, then every graph in $\obs(\Gcal^F)$ has at most twelve vertices.
\end{corollary}

\begin{proof}
By \cref{densitytwo:thm:Fge2}, every graph $F\in\Fge2$ has at most eleven vertices. So, the statement follows from \ref{pb_pack}.
\end{proof}

\subsection{The fan class}

\begin{figure}[!htb]
\centering
\begin{tikzpicture}
\begin{scope}[xshift=-6.075cm,yshift=0cm,scale=0.85]%
 \coordinate (v0) at (-1,-0.7); \coordinate (v1) at (0,1); \coordinate (v2) at (1,-0.7); \coordinate (v3) at (0,-0.1);
 \draw[ge] (v0)--(v1) (v0)--(v2) (v1)--(v2) (v0)--(v3) (v1)--(v3) (v2)--(v3);
 \foreach \v in {v0,v1,v2,v3} \node[gv] at (\v) {};
 \node[flabel] at (0,-1.647) {$H_{1}$};
\end{scope}
\begin{scope}[xshift=-2.025cm,yshift=0cm,scale=0.85]%
 \coordinate (v0) at (-1,0); \coordinate (v1) at (1,0); \coordinate (v2) at (0,1); \coordinate (v3) at (0,0); \coordinate (v4) at (0,-1);
 \draw[ge] (v0)--(v2) (v1)--(v2) (v0)--(v3) (v1)--(v3) (v0)--(v4) (v1)--(v4);
 \foreach \v in {v0,v1,v2,v3,v4} \node[gv] at (\v) {};
 \node[flabel] at (0,-1.647) {$H_{2}$};
\end{scope}
\begin{scope}[xshift=2.025cm,yshift=0cm,scale=0.85]%
 \coordinate (v0) at (-1.3,0.7); \coordinate (v1) at (-1.95,-0.5); \coordinate (v2) at (1.3,0.7); \coordinate (v3) at (0.65,-0.5); \coordinate (v4) at (1.95,-0.5); \coordinate (v5) at (-0.65,-0.5);
 \draw[ge] (v0)--(v1) (v2)--(v3) (v2)--(v4) (v3)--(v4) (v0)--(v5) (v1)--(v5);
 \foreach \v in {v0,v1,v2,v3,v4,v5} \node[gv] at (\v) {};
 \node[flabel] at (0,-1.647) {$H_{3}$};
\end{scope}
\begin{scope}[xshift=6.075cm,yshift=0cm,scale=0.85]%
 \coordinate (v0) at (-0.7,0); \coordinate (v1) at (0,0.8); \coordinate (v2) at (0,-0.8); \coordinate (v3) at (0.8,0); \coordinate (v4) at (-1.65,0.7); \coordinate (v5) at (-1.65,-0.7);
 \draw[ge] (v0)--(v1) (v0)--(v2) (v1)--(v2) (v1)--(v3) (v2)--(v3) (v0)--(v4) (v0)--(v5);
 \foreach \v in {v0,v1,v2,v3,v4,v5} \node[gv] at (\v) {};
 \node[flabel] at (0,-1.647) {$H_{4}$};
\end{scope}
\begin{scope}[xshift=-6.075cm,yshift=-2.8cm,scale=0.85]%
 \coordinate (v0) at (-0.65,0); \coordinate (v1) at (0.65,0); \coordinate (v2) at (0,0.8); \coordinate (v3) at (0,-0.8); \coordinate (v4) at (1.65,0); \coordinate (v5) at (-1.65,0);
 \draw[ge] (v0)--(v1) (v0)--(v2) (v1)--(v2) (v0)--(v3) (v1)--(v3) (v1)--(v4) (v0)--(v5);
 \foreach \v in {v0,v1,v2,v3,v4,v5} \node[gv] at (\v) {};
 \node[flabel] at (0,-1.647) {$H_{5}$};
\end{scope}
\begin{scope}[xshift=-2.025cm,yshift=-2.8cm,scale=0.85]%
 \coordinate (v0) at (-1.3,0.7); \coordinate (v1) at (-1.95,-0.5); \coordinate (v2) at (-0.65,-0.5); \coordinate (v3) at (1.15,0); \coordinate (v4) at (0.6,0.85); \coordinate (v5) at (2,0.1); \coordinate (v6) at (0.8,-0.8);
 \draw[ge] (v0)--(v1) (v0)--(v2) (v1)--(v2) (v3)--(v4) (v3)--(v5) (v3)--(v6);
 \foreach \v in {v0,v1,v2,v3,v4,v5,v6} \node[gv] at (\v) {};
 \node[flabel] at (0,-1.647) {$H_{6}$};
\end{scope}
\begin{scope}[xshift=2.025cm,yshift=-2.8cm,scale=0.85]%
 \coordinate (v0) at (-0.65,0); \coordinate (v1) at (0,0.85); \coordinate (v2) at (-1.5,0.55); \coordinate (v3) at (-1.4,-0.7); \coordinate (v4) at (0.65,0); \coordinate (v5) at (1.5,0.55); \coordinate (v6) at (1.4,-0.7);
 \draw[ge] (v0)--(v1) (v0)--(v2) (v0)--(v3) (v0)--(v4) (v1)--(v4) (v4)--(v5) (v4)--(v6);
 \foreach \v in {v0,v1,v2,v3,v4,v5,v6} \node[gv] at (\v) {};
 \node[flabel] at (0,-1.647) {$H_{7}$};
\end{scope}
\begin{scope}[xshift=6.075cm,yshift=-2.8cm,scale=0.85]%
 \coordinate (v0) at (-0.8,0); \coordinate (v1) at (0,0.8); \coordinate (v2) at (0,-0.8); \coordinate (v3) at (-1.8,0); \coordinate (v4) at (0.8,0); \coordinate (v5) at (1.7,0.6); \coordinate (v6) at (1.7,-0.6);
 \draw[ge] (v0)--(v1) (v0)--(v2) (v0)--(v3) (v1)--(v4) (v2)--(v4) (v4)--(v5) (v4)--(v6);
 \foreach \v in {v0,v1,v2,v3,v4,v5,v6} \node[gv] at (\v) {};
 \node[flabel] at (0,-1.647) {$H_{8}$};
\end{scope}
\begin{scope}[xshift=-2.025cm,yshift=-5.6cm,scale=0.85]%
 \coordinate (v0) at (-1.3,0); \coordinate (v1) at (-2,0.8); \coordinate (v2) at (-2,-0.8); \coordinate (v3) at (-0.5,0); \coordinate (v4) at (1.3,0); \coordinate (v5) at (0.5,0); \coordinate (v6) at (2,0.8); \coordinate (v7) at (2,-0.8);
 \draw[ge] (v0)--(v1) (v0)--(v2) (v0)--(v3) (v4)--(v5) (v4)--(v6) (v4)--(v7);
 \foreach \v in {v0,v1,v2,v3,v4,v5,v6,v7} \node[gv] at (\v) {};
 \node[flabel] at (0,-1.647) {$H_{9}$};
\end{scope}
\begin{scope}[xshift=2.025cm,yshift=-5.6cm,scale=0.85]%
 \coordinate (v0) at (-0.576,0); \coordinate (v1) at (0.576,0); \coordinate (v2) at (0,0.576); \coordinate (v3) at (0,-0.576); \coordinate (v4) at (-1.188,0); \coordinate (v5) at (1.188,0); \coordinate (v6) at (0,1.188); \coordinate (v7) at (0,-1.188);
 \draw[ge] (v0)--(v2) (v1)--(v2) (v0)--(v3) (v1)--(v3) (v0)--(v4) (v1)--(v5) (v2)--(v6) (v3)--(v7);
 \foreach \v in {v0,v1,v2,v3,v4,v5,v6,v7} \node[gv] at (\v) {};
 \node[flabel] at (0,-1.647) {$H_{10}$};
\end{scope}
\end{tikzpicture}
\caption{The ten graphs in $\obs(\Fan)$ (\cref{thm:fan-obstructions}). We have $H_1=K_4$, $H_2=K_{2,3}$, $H_3=2\cdot K_3$, $H_6=K_3\cup K_{1,3}$, and $H_9=2\cdot K_{1,3}$. The graph $H_4$ is a diamond with two leaves at one of its vertices of degree two, and $H_5$ is a diamond with one leaf at each of its vertices of degree three. The graph $H_7$ is a triangle with two leaves at each of two vertices. The graph $H_8$ is a four-cycle with two leaves at one vertex and one leaf at the opposite vertex, and $H_{10}$ is a four-cycle with one leaf at each vertex.}
\label{fig:fan-obstructions}
\end{figure}
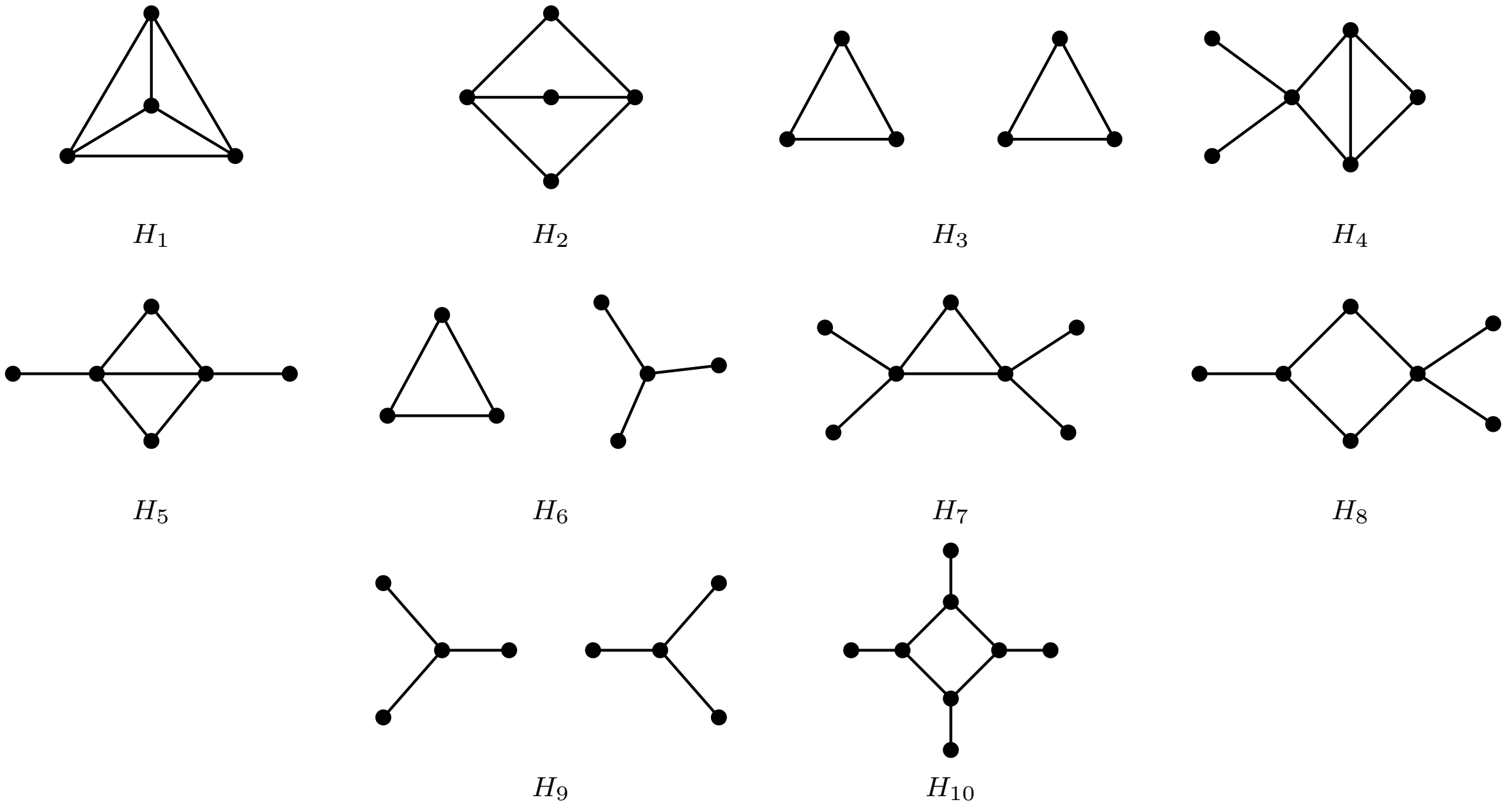

In this subsection, we determine the set $\obs(\Fan)$. It consists of the ten graphs in \cref{fig:fan-obstructions} (\cref{thm:fan-obstructions}). The proof uses the following description of the graphs in $\Fan$.

\begin{lemma}\label{lem:fan-deletion}
A graph $G$ belongs to $\Fan$ if and only if there is a set $S$ of at most one vertex of $G$ such that $G-S$ is empty or a linear forest.
\end{lemma}

\begin{proof}
Let $G$ be a minor of a fan $\mathscr F_k=P_k\ap$, and consider a minor model of $G$ in this fan. If the apex belongs to the branch set of a vertex $v$ of $G$, let $S=\{v\}$. Otherwise, let $S=\emptyset$. The branch sets of the vertices of $G-S$ do not contain the apex. So, $G-S$ is empty or a minor of the path $P_k$, and every minor of a path is a linear forest.

Conversely, let $S$ be a set as in the statement. If $G-S$ is empty, then $G=K_1$, and $G\in\Fan$. Otherwise, let $k=n(G-S)$. If we place the connected components of the linear forest $G-S$ one after the other, then we see that $G-S$ is a spanning subgraph of the path $P_k$. If $S$ contains a vertex, then we map this vertex to the apex of $\mathscr F_k$. So, $G$ is a subgraph of $\mathscr F_k$, and $G\in\Fan$.
\end{proof}

A subgraph of a linear forest is empty or a linear forest. So, for a graph $G$ we have
\begin{equation}\label{eq:fantest}
 G\notin\Fan\quad\Longleftrightarrow\quad\text{for every }v\in V(G),\text{ the graph }G-v\text{ is not empty and not a linear forest.}
\end{equation}
A non-empty graph is not a linear forest if and only if it contains a cycle or a vertex of degree at least three. In the first case, it contains $K_3$ as a minor, and in the second case, it contains $K_{1,3}$ as a subgraph.

\begin{theorem}
\label{thm:fan-obstructions}
We have $\obs(\Fan)=\{H_1,\ldots,H_{10}\}$, where $H_1,\dots,H_{10}$ are the ten graphs in \cref{fig:fan-obstructions}. Every graph in $\obs(\Fan)$ has at most eight vertices, and the graphs $H_9$ and $H_{10}$ have exactly eight vertices.
\end{theorem}

\begin{proof}
The proof has two parts. We show first that the graphs $H_1,\dots,H_{10}$ belong to $\obs(\Fan)$, and then that $\obs(\Fan)$ contains no other graph.

\emph{Part 1: the graphs $H_1,\dots,H_{10}$ belong to $\obs(\Fan)$.} We use \eqref{eq:fantest} to show that $H_i\notin\Fan$.
\begin{itemize}
\item Each of the graphs $H_3$, $H_6$, and $H_9$ consists of two connected components, and each component is a $K_3$ or a $K_{1,3}$. If we delete a vertex, then one of these components is not changed.
\item If we delete a vertex of $H_1=K_4$, we obtain $K_3$. If we delete a vertex of $H_2=K_{2,3}$, we obtain $C_4$ or $K_{1,3}$.
\item In $H_4$, let $v$ be the vertex with two leaves. The graph $H_4-v$ contains a triangle. The vertex $v$ has degree four, so its degree is at least three if we delete another vertex.
\item In $H_5$, let $v$ and $v'$ be the vertices with a leaf. They have degree four, and they are adjacent. If we delete one of them, then the other one has degree three. If we delete another vertex, then at least one triangle remains.
\item In $H_7$ and $H_8$, let $v$ be a vertex with two leaves. It has degree four, so its degree is at least three if we delete another vertex. If we delete $v$, then the other vertex with a leaf has degree three.
\item In $H_{10}$, a leaf is attached at every vertex of the four-cycle. If we delete a leaf, then the four-cycle remains. If we delete a vertex of the four-cycle, then the opposite vertex still has degree three.
\end{itemize}
On the other hand, if we delete or contract an edge of one of the graphs $H_1,\dots,H_{10}$, then we obtain a graph in $\Fan$. This is a finite check with \cref{lem:fan-deletion}, because the ten graphs have at most eight vertices and at most eight edges. We also verified it by computer, together with the fact that no other graph with at most nine vertices is a minor-minimal graph outside $\Fan$. Every vertex of the ten graphs is incident with an edge, so a graph obtained by deleting a vertex is a minor of a graph obtained by deleting an edge. Therefore, all proper minors of $H_1,\dots,H_{10}$ belong to $\Fan$, and $H_1,\dots,H_{10}$ belong to $\obs(\Fan)$.

\emph{Part 2: the set $\obs(\Fan)$ contains no other graph.} Suppose, for a contradiction, that a graph $H\in\obs(\Fan)$ is different from $H_1,\dots,H_{10}$. Then $H$ contains none of the graphs $H_1,\dots,H_{10}$ as a minor. We describe the structure of $H$ in several steps, and we obtain a contradiction in every case.

\emph{Step 1: $H$ is connected.} Suppose that $H$ is disconnected. Every connected component of $H$ is a proper minor of $H$, so it belongs to $\Fan$. If at most one connected component of $H$ were not a path, then we could delete at most one vertex of this component such that a linear forest remains, and $H$ would belong to $\Fan$. So, at least two connected components of $H$ are not paths. Each of them contains $K_3$ or $K_{1,3}$ as a minor. Therefore, $H$ contains $H_3$, $H_6$, or $H_9$ as a minor, a contradiction.

\emph{Step 2: every vertex of $H$ has degree at most three.} Suppose that a vertex $v$ has at least four neighbors, and let $U$ be a set of four neighbors of $v$. As $H\notin\Fan$, the graph $H-v$ is not a linear forest. So, it contains a subgraph $W$ that is a cycle or a $K_{1,3}$. We consider the subgraph of $H$ that consists of $W$, of $v$, and of the four edges between $v$ and $U$. The vertices in $U\setminus V(W)$ are leaves at $v$ in this subgraph.

Suppose first that $W$ is a $K_{1,3}$. Let $c$ be its vertex of degree three, and let $a_1$, $a_2$, and $a_3$ be its leaves. The following table gives the minor for every possible set $U\cap V(W)$.
\begin{center}\small
\begin{tabular}{@{}p{.27\linewidth}p{.66\linewidth}@{}}
\toprule
The set $U\cap V(W)$ & The minor of $H$\\
\midrule
At most one vertex & At least three neighbors of $v$ are outside $W$. Together with $v$, they form a second $K_{1,3}$. We obtain $H_9$.\\
$c$ and one leaf & The triangle that consists of $v$, $c$, and this leaf has two leaves at $v$ and two leaves at $c$. This is $H_7$.\\
Two leaves & These two leaves, $v$, and $c$ form a four-cycle. There are two leaves at $v$ and one leaf at $c$. This is $H_8$.\\
$c$ and two leaves & The vertices $v$, $c$, and the two leaves form a diamond, in which $v$ and $c$ have degree three. There is one leaf at $v$ and one leaf at $c$. This is $H_5$.\\
All three leaves & The six edges between $\{v,c\}$ and $\{a_1,a_2,a_3\}$ form $H_2=K_{2,3}$.\\
All four vertices & We delete the edge $vc$. The other six edges between $\{v,c\}$ and $\{a_1,a_2,a_3\}$ form $H_2=K_{2,3}$.\\
\bottomrule
\end{tabular}
\end{center}

Suppose now that $W$ is a cycle.
\begin{itemize}
\item If $|U\cap V(W)|\leq1$, then three neighbors of $v$ outside $W$ form together with $v$ a $K_{1,3}$. We contract edges of $W$ until a triangle remains. We obtain $H_6$.
\item If $U\cap V(W)=\{a_1,a_2\}$, then we contract edges of $W$ until $W$ is a triangle in which $a_1$ and $a_2$ are different vertices. This triangle and $v$ form a diamond in which $v$ has degree two. The other two vertices of $U$ are leaves at $v$. We obtain $H_4$.
\item If $|U\cap V(W)|\geq3$, then we choose three vertices of $U\cap V(W)$, and we contract edges of $W$ until $W$ is a triangle with these three vertices. This triangle and $v$ form $H_1=K_4$.
\end{itemize}
So, $H$ contains one of the graphs $H_1,\dots,H_{10}$ as a minor, a contradiction.

\emph{Step 3: $H$ contains a cycle.} Suppose that $H$ is a tree. If $H$ has no vertex of degree three, then $H$ is a path. If $H$ has exactly one vertex of degree three, then the deletion of this vertex leaves a linear forest. In both cases, $H\in\Fan$, a contradiction. If two vertices of degree three have distance at least three, then these two vertices and their neighbors form two disjoint copies of $K_{1,3}$, and $H$ contains $H_9$, a contradiction. So, $H$ has at least two vertices of degree three, and their pairwise distances are at most two. The smallest subtree of $H$ that contains all vertices of degree three has diameter at most two, so it is a star. Therefore, there is a vertex $z$ such that every vertex of degree three is equal to $z$ or adjacent to $z$. In $H-z$, every vertex has degree at most two. So, $H-z$ is a linear forest, and $H\in\Fan$, a contradiction.

\emph{Step 4: exactly one block $Q$ of $H$ contains a cycle.} By Step~3, at least one block contains a cycle. Two such blocks have no common vertex, because this vertex would have degree at least four. If two blocks without a common vertex contain cycles, then $H$ contains $H_3=2\cdot K_3$ as a minor, a contradiction.

\emph{Step 5: every vertex outside $Q$ has degree at most two.} Suppose first that a vertex $z$ of degree three has distance at least two from $Q$. Then $z$ and its neighbors form a $K_{1,3}$ that is disjoint from $Q$. As $Q$ contains a cycle, $H$ contains $H_6=K_3\cup K_{1,3}$ as a minor, a contradiction. So, every vertex outside $Q$ that has no neighbor in $Q$ has degree at most two.

Suppose now that a vertex $z$ of degree three outside $Q$ is adjacent to a vertex $r$ of $Q$. As $H$ has only one block with a cycle, the edge $rz$ is a bridge, $r$ has two neighbors in $Q$, and $z$ has two neighbors different from $r$. Let $J=H/rz$, and let $w$ be the new vertex of $J$. It has degree four. We show that $J\notin\Fan$, which contradicts the minimality of $H$. Suppose that $J\in\Fan$. The vertex $w$ has degree four in $J$, and its degree is at least three if we delete another vertex. So, by \cref{lem:fan-deletion}, the graph $J-w=H-\{r,z\}$ is a linear forest. In $H-r$, the connected component that contains $z$ is a tree. All its vertices different from $z$ have distance at least two from $Q$, so they have degree at most two in $H$, and $z$ has degree two in $H-r$. Hence, this component is a path. The other connected components of $H-r$ are connected components of the linear forest $H-\{r,z\}$. So, $H-r$ is a linear forest, and $H\in\Fan$, a contradiction.

\emph{Step 6: $H$ consists of $Q$ and of leaves that are adjacent to vertices of $Q$. Each vertex of $Q$ is adjacent to at most one leaf.} By Step~4 and Step~5, every connected component of $H-V(Q)$ is a path $v_1\cdots v_t$ such that only its endpoint $v_1$ has a neighbor $r$ in $Q$. Suppose that $t\geq2$. Let $J$ be obtained from $H$ by contracting the edges of the path $v_1\cdots v_t$. So, the path is replaced by a single leaf at $r$. By the minimality of $H$ and \cref{lem:fan-deletion}, there is a vertex $s$ of $J$ such that $J-s$ is a linear forest. The vertex $s$ belongs to $Q$, because $Q$ contains a cycle. If we replace the leaf at $r$ by the path $v_1\cdots v_t$ again, then $J-s$ becomes $H-s$, and it is still a linear forest. So, $H\in\Fan$, a contradiction. Hence, $t=1$. The second statement holds because every vertex of $Q$ has at least two neighbors in $Q$ and degree at most three.

\emph{Step 7: $Q$ is a cycle, or a cycle with one chord.} The graph $H$ contains neither $H_1=K_4$ nor $H_2=K_{2,3}$ as a minor, so it is outerplanar. Therefore, $Q$ consists of a cycle $C$ that contains all vertices of $Q$ and of chords of $C$ that do not cross \cite{diestel}. Suppose that $C$ has at least two chords, and choose two of them. They have no common endpoint, because every vertex has degree at most three. For each of the two chosen chords, the chord and the path of $C$ between its endpoints that contains no endpoint of the other chord form a cycle. These two cycles are disjoint, so $H$ contains $H_3=2\cdot K_3$ as a minor, a contradiction.

Let $S$ be the set of the vertices of $C$ that are adjacent to a leaf. The last two steps consider the two cases of Step~7; see \cref{fig_fancases}.

\begin{figure}[!htb]
\centering
\begin{tikzpicture}
\newcommand{\leafat}[2]{\draw[ge] (#1:0.72) -- (#1:1.18); \node[gv] at (#1:1.18) {}; \node[gv ann] at (#1:0.72) {};}
\begin{scope}
 \draw[ge mark] (90:0.72) arc (90:130:0.72) (170:0.72) -- (170:0.72) (310:0.72) arc (310:350:0.72);
 \draw[ge] (0,0) circle (0.72cm);
 \foreach \t in {90,170,230,350} \leafat{\t}{}
 \foreach \t in {130,310} \node[gv] at (\t:0.72) {};
 \draw[garrow] (1.45,0) -- (2.05,0);
 \begin{scope}[xshift=3.2cm]
  \draw[ge] (0,0) circle (0.6cm);
  \foreach \t in {45,135,225,315} {\draw[ge] (\t:0.6) -- (\t:1.05); \node[gv] at (\t:1.05) {}; \node[gv ann] at (\t:0.6) {};}
 \end{scope}
 \node[fpanel] at (1.7,-1.65) {(a)};
\end{scope}
\begin{scope}[xshift=7.4cm]
 \draw[ge mark] (200:0.72) arc (200:240:0.72);
 \draw[ge] (0,0) circle (0.72cm);
 \foreach \t in {200,240} \leafat{\t}{}
 \leafat{40}{}
 \foreach \t in {120,320} \node[gv] at (\t:0.72) {};
 \draw[garrow] (1.45,0) -- (2.05,0);
 \begin{scope}[xshift=3.3cm]
  \draw[ge] (0,0) circle (0.6cm);
  \draw[ge] (220:0.6) -- (200:1.08) (220:0.6) -- (240:1.08) (40:0.6) -- (40:1.05);
  \foreach \p in {(200:1.08),(240:1.08),(40:1.05),(130:0.6),(310:0.6)} \node[gv] at \p {};
  \node[gv ann] at (220:0.6) {}; \node[gv ann] at (40:0.6) {};
 \end{scope}
 \node[fpanel] at (1.7,-1.65) {(b)};
\end{scope}
\begin{scope}[yshift=-3.6cm]
 \draw[ge mark] (150:0.72) arc (150:210:0.72);
 \draw[ge] (0,0) circle (0.72cm) (90:0.72) -- (270:0.72);
 \leafat{150}{} \leafat{210}{}
 \foreach \t in {0,90,270} \node[gv] at (\t:0.72) {};
 \node[flabel] at (90:0.98) {$x$}; \node[flabel] at (270:0.98) {$y$}; \node[flabel] at (163:0.42) {$u$}; \node[flabel] at (197:0.42) {$v$};
 \draw[garrow] (1.45,0) -- (2.05,0);
 \begin{scope}[xshift=3.4cm]
  \draw[ge] (0,0) circle (0.6cm) (90:0.6) -- (270:0.6) (180:0.6) -- (165:1.1) (180:0.6) -- (195:1.1);
  \foreach \p in {(165:1.1),(195:1.1),(90:0.6),(270:0.6),(0:0.6)} \node[gv] at \p {};
  \node[gv ann] at (180:0.6) {}; \node[flabel] at (90:0.88) {$x$}; \node[flabel] at (270:0.88) {$y$};
 \end{scope}
 \node[fpanel] at (1.7,-1.55) {(c)};
\end{scope}
\begin{scope}[xshift=7.4cm,yshift=-3.6cm]
 \draw[ge mark] (90:0.72) arc (90:145:0.72) (270:0.72) arc (270:325:0.72);
 \draw[ge] (0,0) circle (0.72cm) (90:0.72) -- (270:0.72);
 \leafat{145}{} \leafat{325}{}
 \foreach \t in {25,90,205,270} \node[gv] at (\t:0.72) {};
 \node[flabel] at (90:0.98) {$x$}; \node[flabel] at (270:0.98) {$y$}; \node[flabel] at (150:0.42) {$u$}; \node[flabel] at (330:0.42) {$v$};
 \draw[garrow] (1.45,0) -- (2.05,0);
 \begin{scope}[xshift=3.3cm]
  \draw[ge] (0,0) circle (0.6cm) (90:0.6) -- (270:0.6) (90:0.6) -- (90:1.05) (270:0.6) -- (270:1.05);
  \foreach \p in {(0:0.6),(180:0.6),(90:1.05),(270:1.05)} \node[gv] at \p {};
  \node[gv ann] at (90:0.6) {}; \node[gv ann] at (270:0.6) {}; \node[flabel] at (70:0.88) {$x$}; \node[flabel] at (290:0.88) {$y$};
 \end{scope}
 \node[fpanel] at (1.7,-1.55) {(d)};
\end{scope}
\end{tikzpicture}
\caption{The last two steps of the proof of \cref{thm:fan-obstructions}. The vertices with a leaf are magenta, and we contract the gold edges. (a) If the cycle has no chord and $|S|\geq4$, then we obtain $H_{10}$. (b) If the cycle has no chord and $|S|=3$, then we obtain $H_8$. (c) If the cycle has the chord $xy$, and $u$ and $v$ belong to the same path between $x$ and $y$, then we obtain $H_4$. (d) If $u$ and $v$ belong to different paths between $x$ and $y$, then we obtain $H_5$.}
\label{fig_fancases}
\end{figure}
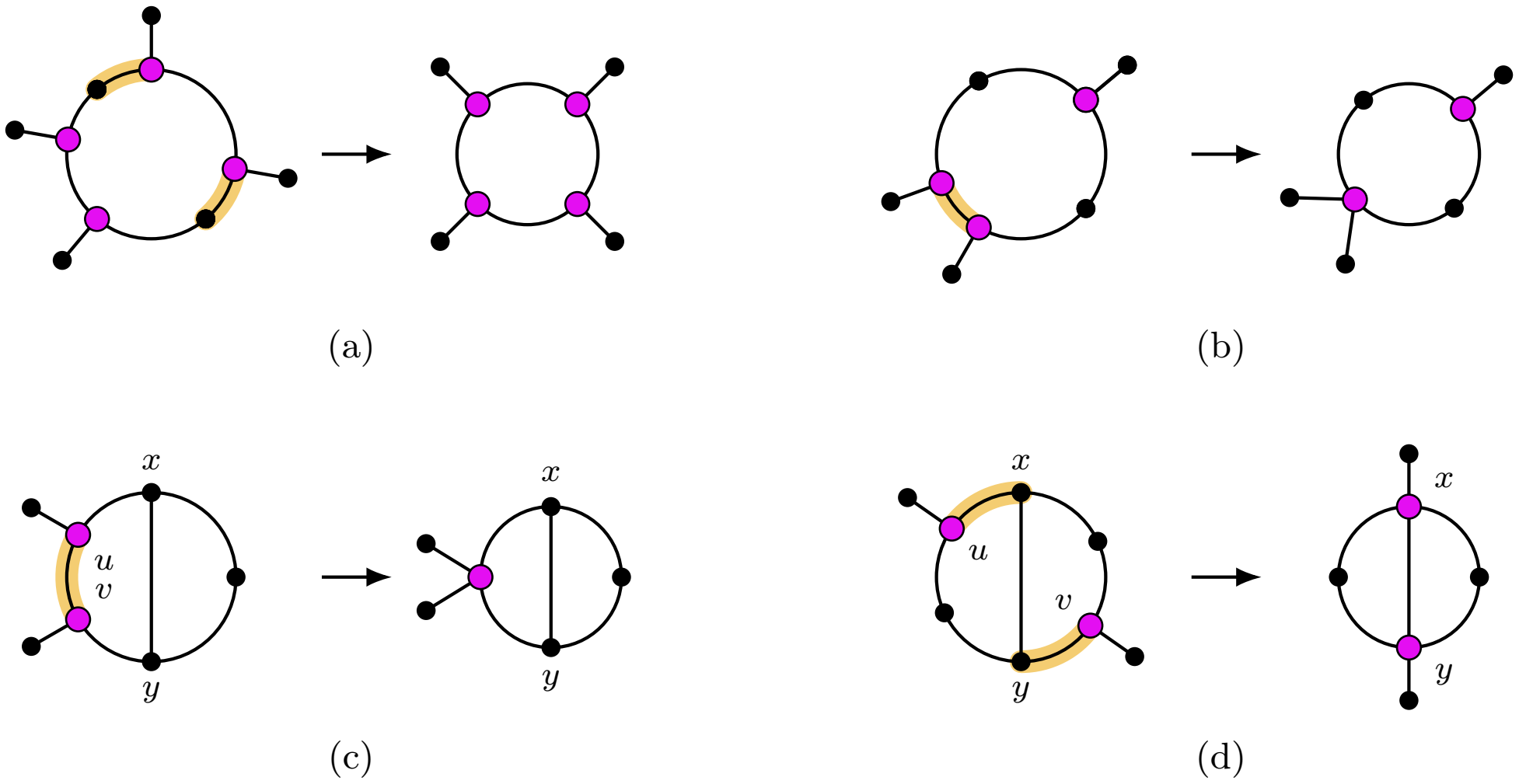

\emph{Step 8: the case that $Q=C$ has no chord.} For $v\in V(C)$, let $v^-$ and $v^+$ be the neighbors of $v$ in $C$. The graph $C-v$ is a path. A vertex $s\in S\setminus\{v\}$ has degree three in $H-v$ if and only if $s\notin\{v^-,v^+\}$. So,
\[
 H-v\text{ is a linear forest}\quad\Longleftrightarrow\quad S\subseteq\{v^-,v,v^+\}.
\]
As $H\notin\Fan$, the set $S$ is not contained in $\{v^-,v,v^+\}$ for any $v\in V(C)$.
\begin{itemize}
\item Suppose that $|S|\geq4$. We choose four vertices of $S$, and we delete the leaves at all other vertices of $S$. For every two consecutive chosen vertices, we contract all edges except one of the path of $C$ between them. We obtain a four-cycle with one leaf at each vertex, that is, $H_{10}$; see \cref{fig_fancases}(a).
\item Suppose that $|S|=3$. The three vertices of $S$ divide $C$ into three paths. If two of these paths have length one, then $S=\{v^-,v,v^+\}$ for some vertex $v$, a contradiction. So, at least two of the paths have length at least two. We contract all edges of the third path. So, its two endpoints become one vertex with two leaves. On each of the other two paths, we contract all edges except two. We obtain a four-cycle with two leaves at one vertex and one leaf at the opposite vertex, that is, $H_8$; see \cref{fig_fancases}(b).
\item Suppose that $|S|\leq2$. If $|S|\leq1$, or if the two vertices of $S$ have distance at most two in $C$, then $S\subseteq\{v^-,v,v^+\}$ for some vertex $v$, a contradiction. So, $S$ consists of two vertices with distance at least three in $C$. These two vertices and their neighbors form two disjoint copies of $K_{1,3}$, and $H$ contains $H_9$.
\end{itemize}

\emph{Step 9: the case that $Q$ consists of $C$ and of one chord $xy$.} The vertices $x$ and $y$ divide $C$ into two paths $P_1$ and $P_2$ with the endpoints $x$ and $y$. Each path has at least one inner vertex. The vertices $x$ and $y$ have degree three in $Q$, so they do not belong to $S$.

Let $s\in S$, and suppose that $s$ is adjacent to neither $x$ nor $y$. We may assume that $s$ is an inner vertex of $P_1$. Then $s$ and its neighbors form a $K_{1,3}$ that is disjoint from the cycle that consists of $P_2$ and $xy$. So, $H$ contains $H_6=K_3\cup K_{1,3}$ as a minor, a contradiction. Hence, every vertex of $S$ is adjacent to $x$ or to $y$.

The graph $Q-x$ is a path, and $y$ has degree two in $H-x$. A vertex $s\in S$ has degree three in $H-x$ if and only if $s$ is not adjacent to $x$. As $H-x$ is not a linear forest, there is a vertex $v\in S$ that is not adjacent to $x$. So, $v$ is adjacent to $y$. In the same way, there is a vertex $u\in S$ that is adjacent to $x$ and not adjacent to $y$. We delete the leaves at all vertices of $S$ different from $u$ and $v$.
\begin{itemize}
\item Suppose that $u$ and $v$ belong to the same path, say to $P_1$. We contract all edges of the part of $P_1$ between $u$ and $v$. So, we obtain one vertex between $x$ and $y$ with two leaves. On $P_2$, we contract all edges except two. The result is a diamond with two leaves at a vertex of degree two, that is, $H_4$; see \cref{fig_fancases}(c).
\item Suppose that $u$ and $v$ belong to different paths, say $u$ to $P_1$ and $v$ to $P_2$. As $u$ is not adjacent to $y$ and $v$ is not adjacent to $x$, the paths $P_1$ and $P_2$ have at least three edges. We contract the edges $xu$ and $yv$. So, $x$ and $y$ have one leaf each, and each of the two paths still has at least two edges. On each path, we contract all edges except two. The result is a diamond with one leaf at each vertex of degree three, that is, $H_5$; see \cref{fig_fancases}(d).
\end{itemize}

In every case, $H$ contains one of the graphs $H_1,\dots,H_{10}$ as a minor, which is a contradiction. So, $\obs(\Fan)=\{H_1,\dots,H_{10}\}$. The numbers of vertices follow from \cref{fig:fan-obstructions}.
\end{proof}

\subsection{Bounds for all class obstructions}

\cref{tab:bounds-status} contains the bounds of this appendix. For a packing class $\Gcal^F$, the bound for the graphs in $\obs(\Gcal^F)$ is larger by one than the bound for the number of vertices of $F$ (\ref{pb_pack}).

\begin{table}[ht]
\centering\small
\begin{tabular}{@{}lll@{}}
\toprule
Set of graphs & Maximum number of vertices & Reference\\
\midrule
$\obs(\Gcal^F)$, $F$ connected & at most $n(F)+1$ & \ref{pb_pack}\\
$\obs(\Gcal^F)$, $F\in\Fgt r$, $1\leq r<2$ & at most $v_>(r)+1$ & \ref{pt_gt}\\
$\obs(\Gcal^F)$, $F\in\Fge r$, $1\leq r<2$ & at most $v_{\geq}(r)+1$ & \ref{pt_ge}\\
$\obs(\Gcal^F)$, $F\in\Fge{a_j}$, $j\geq1$ & at most $3j^2+2j$ & \ref{pt_aj}\\
$\obs(\Gcal^F)$, $F\in\Fge2$ & at most $12$ & \cref{cor:twelve}\\
$\obs(\Dcal(B,x))$, $B$ connected, $b\geq3$ & at most $3b-3$ & \cref{lem:daisymember}\\
$\obs(\Dcal(K_4))$ & at most $9$ & \cref{lem:secondpartial}\\
$\obs(\Ccal(B;x,y))$, $B$ connected, $b\geq3$ & at most $4b$ & \cref{lem:chainmember}\\
$\obs(\Ccal(K_4))$ & $10$ & \cref{thm:k4-chain-obstructions}\\
$\obs(\Mcal)$ & $6$ & \ref{pb_book}\\
$\obs(\Fan)$ & $8$ & \cref{thm:fan-obstructions}\\
\midrule
$\Fge2$ & $11$ & \cref{densitytwo:thm:Fge2}\\
\bottomrule
\end{tabular}
\caption{The maximum numbers of vertices of the graph obstructions of the class obstructions. Here, $b$ is the number of vertices of $B$. The last row is about the graphs $F$ that define the packing classes for the strict threshold two.}
\label{tab:bounds-status}
\end{table}

The following corollary combines these bounds for the class obstruction sets of \cref{thmA}.

\begin{corollary}\label{cor:uniform-bound}
The following hold.
\begin{enumerate}[label=\textit{\roman*.}]
\item If $r$ is a rational number with $1\leq r<2$, then every graph obstruction of every class in $\cobs(\Cle r)$ has at most $v_>(r)+1$ vertices.
\item If $j\geq2$, then every graph obstruction of every class in $\cobs(\Clt{a_j})$ has at most $3j^2+2j$ vertices.
\item Every graph obstruction of every class in $\cobs(\Clt2)$ has at most twelve vertices.
\end{enumerate}
\end{corollary}

\begin{proof}
We use the bounds in \cref{tab:bounds-status} for the classes in \cref{thmA}.

\textit{i.} Let $j$ be the integer with $a_{j-1}\leq r<a_j$. As $r\geq1$, we have $j\geq2$. By \cref{thmA}.\textit{i}, the classes in $\cobs(\Cle r)$ are packing classes $\Gcal^F$ with $F\in\Fgt r$, classes $\Dcal(T,x)$ with $T\in\Tcal^2_{j+1}$, the class $\Mcal$, and, if $j\geq4$, the class $\Dcal(K_4)$. Their graph obstructions have at most $v_>(r)+1$, $3j$, $6$, and $9$ vertices, respectively. We have $k(r)=j$ and $2-r\leq2-a_{j-1}=\frac1{j-1}$. So,
\[
 v(r)=\frac{3j-1}{j(2-r)-1}\geq\frac{3j-1}{\frac j{j-1}-1}=(3j-1)(j-1).
\]
The right side is an integer, so $v_>(r)+1\geq(3j-1)(j-1)+1$. This number is $6=3j$ for $j=2$. For $j\geq3$, it is at least $2(3j-1)+1=6j-1$, which is larger than $3j$, $6$, and $9$.

\textit{ii.} By \cref{thmA}.\textit{ii}, the class obstructions are packing classes $\Gcal^F$ with $F\in\Fge{a_j}$, classes $\Dcal(T,x)$ and $\Ccal(T;x,y)$ with $T\in\Tcal^2_{j+1}$, the class $\Mcal$, and, if $j\geq4$, the class $\Dcal(K_4)$. Their graph obstructions have at most $3j^2+2j$, $3j$, $4j+4$, $6$, and $9$ vertices, respectively. As $j\geq2$, we have $3j^2+2j\geq6j+2j=8j\geq4j+8$, so $3j^2+2j$ is the largest of these numbers.

\textit{iii.} By \cref{thmA}.\textit{iii}, the class obstructions are packing classes $\Gcal^F$ with $F\in\Fge2$, and the classes $\Dcal(K_4)$, $\Ccal(K_4)$, $\Mcal$, and $\Fan$. Their graph obstructions have at most $12$, $9$, $10$, $6$, and $8$ vertices, respectively.
\end{proof}

\clearpage
\section{Strictly minor-balanced graphs of density two}
\label{sec:density-two}
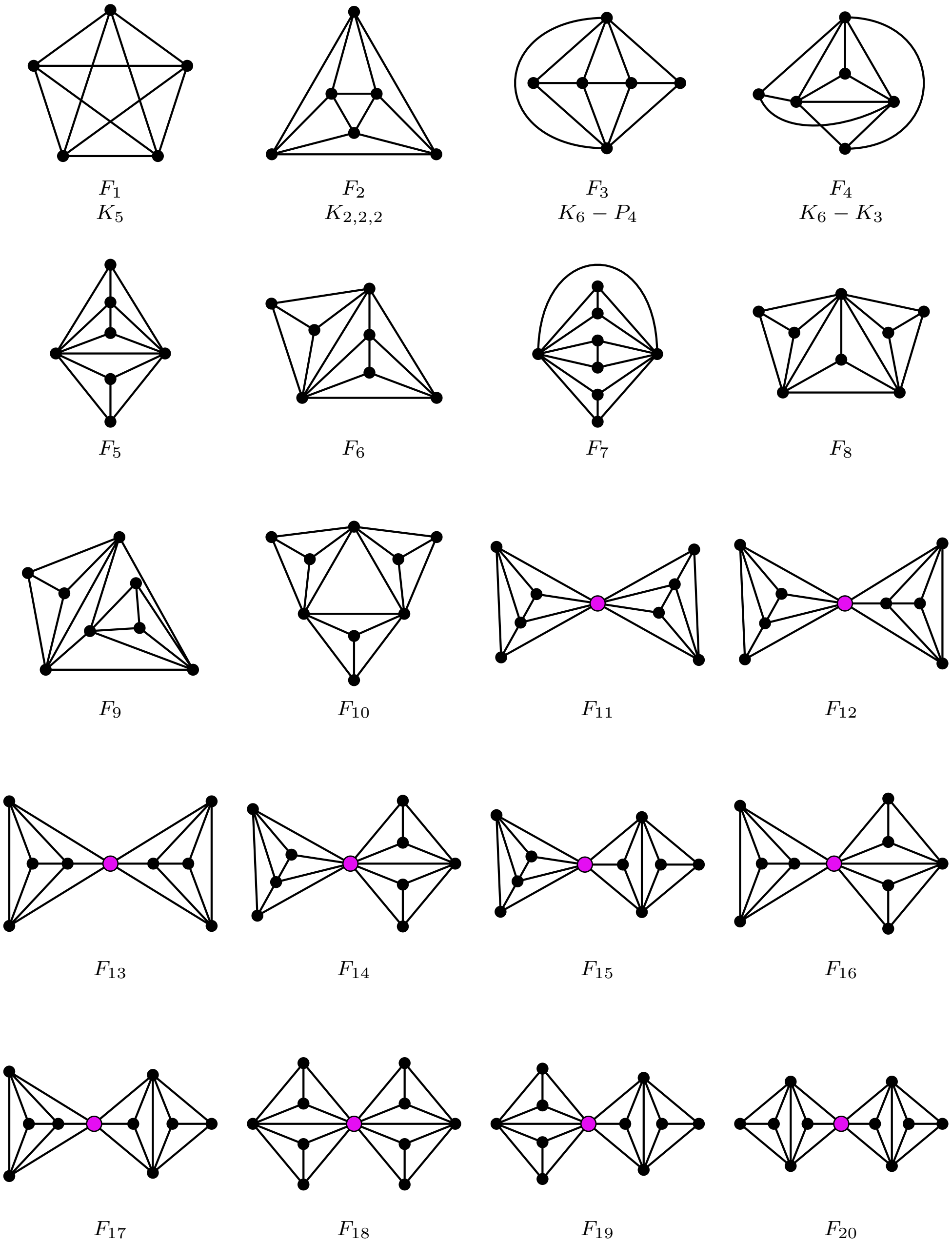
\begin{figure}[p]
\centering
\begin{tikzpicture}[scale=0.56]
\begin{scope}[shift={(0.00,0.00)}]
  \coordinate (g00) at (-0.0,1.768);
  \coordinate (g01) at (-1.859,0.417);
  \coordinate (g02) at (-1.149,-1.768);
  \coordinate (g03) at (1.149,-1.768);
  \coordinate (g04) at (1.859,0.417);
  \draw[ge] (g00)--(g01) (g00)--(g02) (g00)--(g03) (g00)--(g04) (g01)--(g02) (g01)--(g03) (g01)--(g04) (g02)--(g03) (g02)--(g04) (g03)--(g04);
  \foreach \p in {g00,g01,g02,g03,g04} \node[gv] at (\p) {};
  \node[flabel,below,align=center] at (0,-2.25) {$F_{1}$\\ $K_5$};
\end{scope}
\begin{scope}[shift={(5.90,0.00)}]
  \coordinate (g1A) at (0.0,1.725);
  \coordinate (g1B) at (-1.992,-1.725);
  \coordinate (g1C) at (1.992,-1.725);
  \coordinate (g1a) at (0.0,-1.208);
  \coordinate (g1b) at (0.547,-0.259);
  \coordinate (g1c) at (-0.547,-0.259);
  \draw[ge] (g1A)--(g1B) (g1B)--(g1C) (g1C)--(g1A) (g1a)--(g1b) (g1b)--(g1c) (g1c)--(g1a) (g1A)--(g1b) (g1A)--(g1c) (g1B)--(g1a) (g1B)--(g1c) (g1C)--(g1a) (g1C)--(g1b);
  \foreach \p in {g1A,g1B,g1C,g1a,g1b,g1c} \node[gv] at (\p) {};
  \node[flabel,below,align=center] at (0,-2.25) {$F_{2}$\\ $K_{2,2,2}$};
\end{scope}
\begin{scope}[shift={(11.80,0.00)}]
  \coordinate (g2s) at (0.222,1.58);
  \coordinate (g2t) at (0.222,-1.58);
  \coordinate (g2p1) at (-1.556,0.0);
  \coordinate (g2p2) at (-0.37,0.0);
  \coordinate (g2p3) at (0.815,0.0);
  \coordinate (g2p4) at (2.0,0.0);
  \draw[ge] (g2s)--(g2p1) (g2s)--(g2p2) (g2s)--(g2p3) (g2s)--(g2p4) (g2t)--(g2p1) (g2t)--(g2p2) (g2t)--(g2p3) (g2t)--(g2p4) (g2p1)--(g2p2) (g2p2)--(g2p3) (g2p3)--(g2p4);
  \draw[ge] (g2s) .. controls (-2.741,1.58) and (-2.741,-1.58) .. (g2t);
  \foreach \p in {g2s,g2t,g2p1,g2p2,g2p3,g2p4} \node[gv] at (\p) {};
  \node[flabel,below,align=center] at (0,-2.25) {$F_{3}$\\ $K_6-P_4$};
\end{scope}
\begin{scope}[shift={(17.70,0.00)}]
  \coordinate (g3x) at (0.091,1.591);
  \coordinate (g3y) at (-1.091,-0.455);
  \coordinate (g3z) at (1.273,-0.455);
  \coordinate (g3u) at (0.091,0.227);
  \coordinate (g3v) at (0.091,-1.591);
  \coordinate (g3w) at (-2.0,-0.273);
  \draw[ge] (g3x)--(g3y) (g3y)--(g3z) (g3z)--(g3x) (g3u)--(g3x) (g3u)--(g3y) (g3u)--(g3z) (g3v)--(g3y) (g3v)--(g3z) (g3w)--(g3x) (g3w)--(g3y);
  \draw[ge] (g3v) .. controls (2.636,-1.591) and (2.636,1.591) .. (g3x);
  \draw[ge] (g3w) .. controls (-1.636,-1.364) and (0.182,-1.136) .. (g3z);
  \foreach \p in {g3x,g3y,g3z,g3u,g3v,g3w} \node[gv] at (\p) {};
  \node[flabel,below,align=center] at (0,-2.25) {$F_{4}$\\ $K_6-K_3$};
\end{scope}
\begin{scope}[shift={(0.00,-6.30)}]
  \coordinate (g4c1) at (-1.322,-0.248);
  \coordinate (g4c2) at (1.322,-0.248);
  \coordinate (g4u2) at (0.0,1.9);
  \coordinate (g4c3) at (0.0,0.991);
  \coordinate (g4u1) at (0.0,0.248);
  \coordinate (g4w1) at (0.0,-1.9);
  \coordinate (g4w2) at (0.0,-0.867);
  \draw[ge] (g4c1)--(g4c2) (g4c1)--(g4c3) (g4c2)--(g4c3) (g4c1)--(g4u1) (g4c2)--(g4u1) (g4c3)--(g4u1) (g4c1)--(g4u2) (g4c2)--(g4u2) (g4c3)--(g4u2) (g4c1)--(g4w1) (g4c2)--(g4w1) (g4c1)--(g4w2) (g4c2)--(g4w2) (g4w1)--(g4w2);
  \foreach \p in {g4c1,g4c2,g4u2,g4c3,g4u1,g4w1,g4w2} \node[gv] at (\p) {};
  \node[flabel,below,align=center] at (0,-2.25) {$F_{5}$};
\end{scope}
\begin{scope}[shift={(5.90,-6.30)}]
  \coordinate (g5c1) at (-1.255,-1.322);
  \coordinate (g5c2) at (2.0,-1.322);
  \coordinate (g5u2) at (0.373,1.322);
  \coordinate (g5c3) at (0.373,0.203);
  \coordinate (g5u1) at (0.373,-0.712);
  \coordinate (g5w1) at (-2.0,0.959);
  \coordinate (g5w2) at (-0.961,0.32);
  \draw[ge] (g5c1)--(g5c2) (g5c1)--(g5c3) (g5c2)--(g5c3) (g5c1)--(g5u1) (g5c2)--(g5u1) (g5c3)--(g5u1) (g5c1)--(g5u2) (g5c2)--(g5u2) (g5c3)--(g5u2) (g5c1)--(g5w1) (g5u2)--(g5w1) (g5c1)--(g5w2) (g5u2)--(g5w2) (g5w1)--(g5w2);
  \foreach \p in {g5c1,g5c2,g5u2,g5c3,g5u1,g5w1,g5w2} \node[gv] at (\p) {};
  \node[flabel,below,align=center] at (0,-2.25) {$F_{6}$};
\end{scope}
\begin{scope}[shift={(11.80,-6.30)}]
  \coordinate (g6a) at (-1.441,-0.262);
  \coordinate (g6b) at (1.441,-0.262);
  \coordinate (g6v0) at (0.0,1.376);
  \coordinate (g6v1) at (0.0,0.721);
  \coordinate (g6v2) at (0.0,0.066);
  \coordinate (g6v3) at (0.0,-0.59);
  \coordinate (g6v4) at (0.0,-1.245);
  \coordinate (g6v5) at (0.0,-1.9);
  \draw[ge] (g6a)--(g6v0) (g6a)--(g6v1) (g6a)--(g6v2) (g6a)--(g6v3) (g6a)--(g6v4) (g6a)--(g6v5) (g6b)--(g6v0) (g6b)--(g6v1) (g6b)--(g6v2) (g6b)--(g6v3) (g6b)--(g6v4) (g6b)--(g6v5) (g6v0)--(g6v1) (g6v2)--(g6v3) (g6v4)--(g6v5);
  \draw[ge] (g6a) .. controls (-1.441,2.621) and (1.441,2.621) .. (g6b);
  \foreach \p in {g6a,g6b,g6v0,g6v1,g6v2,g6v3,g6v4,g6v5} \node[gv] at (\p) {};
  \node[flabel,below,align=center] at (0,-2.25) {$F_{7}$};
\end{scope}
\begin{scope}[shift={(17.70,-6.30)}]
  \coordinate (g7p) at (0.0,1.193);
  \coordinate (g7q) at (-1.414,-1.193);
  \coordinate (g7r) at (1.414,-1.193);
  \coordinate (g7s) at (0.0,-0.398);
  \coordinate (g7a1) at (-2.0,0.766);
  \coordinate (g7a2) at (-1.138,0.255);
  \coordinate (g7c1) at (2.0,0.766);
  \coordinate (g7c2) at (1.138,0.255);
  \draw[ge] (g7p)--(g7q) (g7p)--(g7r) (g7q)--(g7r) (g7s)--(g7p) (g7s)--(g7q) (g7s)--(g7r) (g7p)--(g7a1) (g7q)--(g7a1) (g7p)--(g7a2) (g7q)--(g7a2) (g7a1)--(g7a2) (g7p)--(g7c1) (g7r)--(g7c1) (g7p)--(g7c2) (g7r)--(g7c2) (g7c1)--(g7c2);
  \foreach \p in {g7p,g7q,g7r,g7s,g7a1,g7a2,g7c1,g7c2} \node[gv] at (\p) {};
  \node[flabel,below,align=center] at (0,-2.25) {$F_{8}$};
\end{scope}
\begin{scope}[shift={(0.00,-12.60)}]
  \coordinate (g8p) at (0.217,1.605);
  \coordinate (g8q) at (-1.567,-1.605);
  \coordinate (g8r) at (2.0,-1.605);
  \coordinate (g8s) at (-0.497,-0.669);
  \coordinate (g8a1) at (-2.0,0.736);
  \coordinate (g8a2) at (-1.117,0.245);
  \coordinate (g8c1) at (0.618,0.49);
  \coordinate (g8c2) at (0.707,-0.594);
  \draw[ge] (g8p)--(g8q) (g8p)--(g8r) (g8q)--(g8r) (g8s)--(g8p) (g8s)--(g8q) (g8s)--(g8r) (g8p)--(g8a1) (g8q)--(g8a1) (g8p)--(g8a2) (g8q)--(g8a2) (g8a1)--(g8a2) (g8r)--(g8c1) (g8s)--(g8c1) (g8r)--(g8c2) (g8s)--(g8c2) (g8c1)--(g8c2);
  \foreach \p in {g8p,g8q,g8r,g8s,g8a1,g8a2,g8c1,g8c2} \node[gv] at (\p) {};
  \node[flabel,below,align=center] at (0,-2.25) {$F_{9}$};
\end{scope}
\begin{scope}[shift={(5.90,-12.60)}]
  \coordinate (g9x) at (0.0,1.858);
  \coordinate (g9y) at (-1.217,-0.251);
  \coordinate (g9z) at (1.217,-0.251);
  \coordinate (g9b1) at (-2.0,1.607);
  \coordinate (g9b2) at (-1.072,1.071);
  \coordinate (g9c1) at (0.0,-1.858);
  \coordinate (g9c2) at (0.0,-0.787);
  \coordinate (g9a1) at (2.0,1.607);
  \coordinate (g9a2) at (1.072,1.071);
  \draw[ge] (g9x)--(g9y) (g9y)--(g9z) (g9z)--(g9x) (g9x)--(g9b1) (g9y)--(g9b1) (g9x)--(g9b2) (g9y)--(g9b2) (g9b1)--(g9b2) (g9y)--(g9c1) (g9z)--(g9c1) (g9y)--(g9c2) (g9z)--(g9c2) (g9c1)--(g9c2) (g9z)--(g9a1) (g9x)--(g9a1) (g9z)--(g9a2) (g9x)--(g9a2) (g9a1)--(g9a2);
  \foreach \p in {g9x,g9y,g9z,g9b1,g9b2,g9c1,g9c2,g9a1,g9a2} \node[gv] at (\p) {};
  \node[flabel,below,align=center] at (0,-2.25) {$F_{10}$};
\end{scope}
\begin{scope}[shift={(11.80,-12.60)}]
  \coordinate (g10Lc1) at (-0.0,-0.0);
  \coordinate (g10Lc2) at (-2.45,1.369);
  \coordinate (g10Lu2) at (-2.337,-1.306);
  \coordinate (g10Lc3) at (-1.867,-0.464);
  \coordinate (g10Lu1) at (-1.482,0.225);
  \coordinate (g10Rc2) at (2.45,-1.369);
  \coordinate (g10Ru2) at (2.337,1.306);
  \coordinate (g10Rc3) at (1.867,0.464);
  \coordinate (g10Ru1) at (1.482,-0.225);
  \draw[ge] (g10Lc1)--(g10Lc2) (g10Lc1)--(g10Lc3) (g10Lc2)--(g10Lc3) (g10Lc1)--(g10Lu1) (g10Lc2)--(g10Lu1) (g10Lc3)--(g10Lu1) (g10Lc1)--(g10Lu2) (g10Lc2)--(g10Lu2) (g10Lc3)--(g10Lu2) (g10Lc1)--(g10Rc2) (g10Lc1)--(g10Rc3) (g10Rc2)--(g10Rc3) (g10Lc1)--(g10Ru1) (g10Rc2)--(g10Ru1) (g10Rc3)--(g10Ru1) (g10Lc1)--(g10Ru2) (g10Rc2)--(g10Ru2) (g10Rc3)--(g10Ru2);
  \foreach \p in {g10Lc2,g10Lu2,g10Lc3,g10Lu1,g10Rc2,g10Ru2,g10Rc3,g10Ru1} \node[gv] at (\p) {};
  \node[gv ann] at (g10Lc1) {};
  \node[flabel,below,align=center] at (0,-2.25) {$F_{11}$};
\end{scope}
\begin{scope}[shift={(17.70,-12.60)}]
  \coordinate (g11Lc1) at (0.088,0.0);
  \coordinate (g11Lc2) at (-2.45,1.418);
  \coordinate (g11Lu2) at (-2.333,-1.353);
  \coordinate (g11Lc3) at (-1.846,-0.481);
  \coordinate (g11Lu1) at (-1.447,0.233);
  \coordinate (g11Rc1) at (2.45,-1.454);
  \coordinate (g11Rc2) at (2.45,1.454);
  \coordinate (g11Rc3) at (1.087,0.0);
  \coordinate (g11Ru1) at (1.905,0.0);
  \draw[ge] (g11Lc1)--(g11Lc2) (g11Lc1)--(g11Lc3) (g11Lc2)--(g11Lc3) (g11Lc1)--(g11Lu1) (g11Lc2)--(g11Lu1) (g11Lc3)--(g11Lu1) (g11Lc1)--(g11Lu2) (g11Lc2)--(g11Lu2) (g11Lc3)--(g11Lu2) (g11Rc1)--(g11Rc2) (g11Rc1)--(g11Rc3) (g11Rc2)--(g11Rc3) (g11Rc1)--(g11Ru1) (g11Rc2)--(g11Ru1) (g11Rc3)--(g11Ru1) (g11Rc1)--(g11Lc1) (g11Rc2)--(g11Lc1) (g11Rc3)--(g11Lc1);
  \foreach \p in {g11Lc2,g11Lu2,g11Lc3,g11Lu1,g11Rc1,g11Rc2,g11Rc3,g11Ru1} \node[gv] at (\p) {};
  \node[gv ann] at (g11Lc1) {};
  \node[flabel,below,align=center] at (0,-2.25) {$F_{12}$};
\end{scope}
\begin{scope}[shift={(0.00,-18.90)}]
  \coordinate (g12Lc1) at (-2.45,1.508);
  \coordinate (g12Lc2) at (-2.45,-1.508);
  \coordinate (g12Lu2) at (0.0,-0.0);
  \coordinate (g12Lc3) at (-1.037,0.0);
  \coordinate (g12Lu1) at (-1.885,0.0);
  \coordinate (g12Rc1) at (2.45,-1.508);
  \coordinate (g12Rc2) at (2.45,1.508);
  \coordinate (g12Rc3) at (1.037,-0.0);
  \coordinate (g12Ru1) at (1.885,-0.0);
  \draw[ge] (g12Lc1)--(g12Lc2) (g12Lc1)--(g12Lc3) (g12Lc2)--(g12Lc3) (g12Lc1)--(g12Lu1) (g12Lc2)--(g12Lu1) (g12Lc3)--(g12Lu1) (g12Lc1)--(g12Lu2) (g12Lc2)--(g12Lu2) (g12Lc3)--(g12Lu2) (g12Rc1)--(g12Rc2) (g12Rc1)--(g12Rc3) (g12Rc2)--(g12Rc3) (g12Rc1)--(g12Ru1) (g12Rc2)--(g12Ru1) (g12Rc3)--(g12Ru1) (g12Rc1)--(g12Lu2) (g12Rc2)--(g12Lu2) (g12Rc3)--(g12Lu2);
  \foreach \p in {g12Lc1,g12Lc2,g12Lc3,g12Lu1,g12Rc1,g12Rc2,g12Rc3,g12Ru1} \node[gv] at (\p) {};
  \node[gv ann] at (g12Lu2) {};
  \node[flabel,below,align=center] at (0,-2.25) {$F_{13}$};
\end{scope}
\begin{scope}[shift={(5.90,-18.90)}]
  \coordinate (g13Lc1) at (-0.087,0.0);
  \coordinate (g13Lc2) at (-2.45,1.32);
  \coordinate (g13Lu2) at (-2.341,-1.26);
  \coordinate (g13Lc3) at (-1.888,-0.447);
  \coordinate (g13Lu1) at (-1.516,0.217);
  \coordinate (g13Rb) at (2.45,-0.0);
  \coordinate (g13Rx1) at (1.181,1.522);
  \coordinate (g13Ry1) at (1.181,0.507);
  \coordinate (g13Rx2) at (1.181,-1.522);
  \coordinate (g13Ry2) at (1.181,-0.507);
  \draw[ge] (g13Lc1)--(g13Lc2) (g13Lc1)--(g13Lc3) (g13Lc2)--(g13Lc3) (g13Lc1)--(g13Lu1) (g13Lc2)--(g13Lu1) (g13Lc3)--(g13Lu1) (g13Lc1)--(g13Lu2) (g13Lc2)--(g13Lu2) (g13Lc3)--(g13Lu2) (g13Lc1)--(g13Rb) (g13Lc1)--(g13Rx1) (g13Rb)--(g13Rx1) (g13Lc1)--(g13Ry1) (g13Rb)--(g13Ry1) (g13Rx1)--(g13Ry1) (g13Lc1)--(g13Rx2) (g13Rb)--(g13Rx2) (g13Lc1)--(g13Ry2) (g13Rb)--(g13Ry2) (g13Rx2)--(g13Ry2);
  \foreach \p in {g13Lc2,g13Lu2,g13Lc3,g13Lu1,g13Rb,g13Rx1,g13Ry1,g13Rx2,g13Ry2} \node[gv] at (\p) {};
  \node[gv ann] at (g13Lc1) {};
  \node[flabel,below,align=center] at (0,-2.25) {$F_{14}$};
\end{scope}
\begin{scope}[shift={(11.80,-18.90)}]
  \coordinate (g14Lc1) at (-0.309,-0.023);
  \coordinate (g14Lc2) at (-2.45,1.173);
  \coordinate (g14Lu2) at (-2.352,-1.165);
  \coordinate (g14Lc3) at (-1.94,-0.429);
  \coordinate (g14Lu1) at (-1.604,0.173);
  \coordinate (g14Ra) at (1.07,-1.173);
  \coordinate (g14Rb) at (1.07,1.126);
  \coordinate (g14Ry1) at (0.611,-0.023);
  \coordinate (g14Rx2) at (2.45,-0.023);
  \coordinate (g14Ry2) at (1.53,-0.023);
  \draw[ge] (g14Lc1)--(g14Lc2) (g14Lc1)--(g14Lc3) (g14Lc2)--(g14Lc3) (g14Lc1)--(g14Lu1) (g14Lc2)--(g14Lu1) (g14Lc3)--(g14Lu1) (g14Lc1)--(g14Lu2) (g14Lc2)--(g14Lu2) (g14Lc3)--(g14Lu2) (g14Ra)--(g14Rb) (g14Ra)--(g14Lc1) (g14Rb)--(g14Lc1) (g14Ra)--(g14Ry1) (g14Rb)--(g14Ry1) (g14Lc1)--(g14Ry1) (g14Ra)--(g14Rx2) (g14Rb)--(g14Rx2) (g14Ra)--(g14Ry2) (g14Rb)--(g14Ry2) (g14Rx2)--(g14Ry2);
  \foreach \p in {g14Lc2,g14Lu2,g14Lc3,g14Lu1,g14Ra,g14Rb,g14Ry1,g14Rx2,g14Ry2} \node[gv] at (\p) {};
  \node[gv ann] at (g14Lc1) {};
  \node[flabel,below,align=center] at (0,-2.25) {$F_{15}$};
\end{scope}
\begin{scope}[shift={(17.70,-18.90)}]
  \coordinate (g15Lc1) at (-2.45,1.4);
  \coordinate (g15Lc2) at (-2.45,-1.4);
  \coordinate (g15Lu2) at (-0.175,0.0);
  \coordinate (g15Lc3) at (-1.137,0.0);
  \coordinate (g15Lu1) at (-1.925,0.0);
  \coordinate (g15Rb) at (2.45,-0.0);
  \coordinate (g15Rx1) at (1.138,1.575);
  \coordinate (g15Ry1) at (1.138,0.525);
  \coordinate (g15Rx2) at (1.137,-1.575);
  \coordinate (g15Ry2) at (1.137,-0.525);
  \draw[ge] (g15Lc1)--(g15Lc2) (g15Lc1)--(g15Lc3) (g15Lc2)--(g15Lc3) (g15Lc1)--(g15Lu1) (g15Lc2)--(g15Lu1) (g15Lc3)--(g15Lu1) (g15Lc1)--(g15Lu2) (g15Lc2)--(g15Lu2) (g15Lc3)--(g15Lu2) (g15Lu2)--(g15Rb) (g15Lu2)--(g15Rx1) (g15Rb)--(g15Rx1) (g15Lu2)--(g15Ry1) (g15Rb)--(g15Ry1) (g15Rx1)--(g15Ry1) (g15Lu2)--(g15Rx2) (g15Rb)--(g15Rx2) (g15Lu2)--(g15Ry2) (g15Rb)--(g15Ry2) (g15Rx2)--(g15Ry2);
  \foreach \p in {g15Lc1,g15Lc2,g15Lc3,g15Lu1,g15Rb,g15Rx1,g15Ry1,g15Rx2,g15Ry2} \node[gv] at (\p) {};
  \node[gv ann] at (g15Lu2) {};
  \node[flabel,below,align=center] at (0,-2.25) {$F_{16}$};
\end{scope}
\begin{scope}[shift={(0.00,-25.20)}]
  \coordinate (g16Lc1) at (-2.45,1.265);
  \coordinate (g16Lc2) at (-2.45,-1.265);
  \coordinate (g16Lu2) at (-0.395,-0.0);
  \coordinate (g16Lc3) at (-1.265,-0.0);
  \coordinate (g16Lu1) at (-1.976,-0.0);
  \coordinate (g16Ra) at (1.027,-1.185);
  \coordinate (g16Rb) at (1.027,1.185);
  \coordinate (g16Ry1) at (0.553,-0.0);
  \coordinate (g16Rx2) at (2.45,-0.0);
  \coordinate (g16Ry2) at (1.502,-0.0);
  \draw[ge] (g16Lc1)--(g16Lc2) (g16Lc1)--(g16Lc3) (g16Lc2)--(g16Lc3) (g16Lc1)--(g16Lu1) (g16Lc2)--(g16Lu1) (g16Lc3)--(g16Lu1) (g16Lc1)--(g16Lu2) (g16Lc2)--(g16Lu2) (g16Lc3)--(g16Lu2) (g16Ra)--(g16Rb) (g16Ra)--(g16Lu2) (g16Rb)--(g16Lu2) (g16Ra)--(g16Ry1) (g16Rb)--(g16Ry1) (g16Lu2)--(g16Ry1) (g16Ra)--(g16Rx2) (g16Rb)--(g16Rx2) (g16Ra)--(g16Ry2) (g16Rb)--(g16Ry2) (g16Rx2)--(g16Ry2);
  \foreach \p in {g16Lc1,g16Lc2,g16Lc3,g16Lu1,g16Ra,g16Rb,g16Ry1,g16Rx2,g16Ry2} \node[gv] at (\p) {};
  \node[gv ann] at (g16Lu2) {};
  \node[flabel,below,align=center] at (0,-2.25) {$F_{17}$};
\end{scope}
\begin{scope}[shift={(5.90,-25.20)}]
  \coordinate (g17La) at (-0.0,0.0);
  \coordinate (g17Lb) at (-2.45,0.0);
  \coordinate (g17Lx1) at (-1.225,-1.47);
  \coordinate (g17Ly1) at (-1.225,-0.49);
  \coordinate (g17Lx2) at (-1.225,1.47);
  \coordinate (g17Ly2) at (-1.225,0.49);
  \coordinate (g17Rb) at (2.45,-0.0);
  \coordinate (g17Rx1) at (1.225,1.47);
  \coordinate (g17Ry1) at (1.225,0.49);
  \coordinate (g17Rx2) at (1.225,-1.47);
  \coordinate (g17Ry2) at (1.225,-0.49);
  \draw[ge] (g17La)--(g17Lb) (g17La)--(g17Lx1) (g17Lb)--(g17Lx1) (g17La)--(g17Ly1) (g17Lb)--(g17Ly1) (g17Lx1)--(g17Ly1) (g17La)--(g17Lx2) (g17Lb)--(g17Lx2) (g17La)--(g17Ly2) (g17Lb)--(g17Ly2) (g17Lx2)--(g17Ly2) (g17La)--(g17Rb) (g17La)--(g17Rx1) (g17Rb)--(g17Rx1) (g17La)--(g17Ry1) (g17Rb)--(g17Ry1) (g17Rx1)--(g17Ry1) (g17La)--(g17Rx2) (g17Rb)--(g17Rx2) (g17La)--(g17Ry2) (g17Rb)--(g17Ry2) (g17Rx2)--(g17Ry2);
  \foreach \p in {g17Lb,g17Lx1,g17Ly1,g17Lx2,g17Ly2,g17Rb,g17Rx1,g17Ry1,g17Rx2,g17Ry2} \node[gv] at (\p) {};
  \node[gv ann] at (g17La) {};
  \node[flabel,below,align=center] at (0,-2.25) {$F_{18}$};
\end{scope}
\begin{scope}[shift={(11.80,-25.20)}]
  \coordinate (g18La) at (-0.223,-0.0);
  \coordinate (g18Lb) at (-2.45,0.0);
  \coordinate (g18Lx1) at (-1.336,-1.336);
  \coordinate (g18Ly1) at (-1.336,-0.445);
  \coordinate (g18Lx2) at (-1.336,1.336);
  \coordinate (g18Ly2) at (-1.336,0.445);
  \coordinate (g18Ra) at (1.114,-1.114);
  \coordinate (g18Rb) at (1.114,1.114);
  \coordinate (g18Ry1) at (0.668,-0.0);
  \coordinate (g18Rx2) at (2.45,-0.0);
  \coordinate (g18Ry2) at (1.559,-0.0);
  \draw[ge] (g18La)--(g18Lb) (g18La)--(g18Lx1) (g18Lb)--(g18Lx1) (g18La)--(g18Ly1) (g18Lb)--(g18Ly1) (g18Lx1)--(g18Ly1) (g18La)--(g18Lx2) (g18Lb)--(g18Lx2) (g18La)--(g18Ly2) (g18Lb)--(g18Ly2) (g18Lx2)--(g18Ly2) (g18Ra)--(g18Rb) (g18Ra)--(g18La) (g18Rb)--(g18La) (g18Ra)--(g18Ry1) (g18Rb)--(g18Ry1) (g18La)--(g18Ry1) (g18Ra)--(g18Rx2) (g18Rb)--(g18Rx2) (g18Ra)--(g18Ry2) (g18Rb)--(g18Ry2) (g18Rx2)--(g18Ry2);
  \foreach \p in {g18Lb,g18Lx1,g18Ly1,g18Lx2,g18Ly2,g18Ra,g18Rb,g18Ry1,g18Rx2,g18Ry2} \node[gv] at (\p) {};
  \node[gv ann] at (g18La) {};
  \node[flabel,below,align=center] at (0,-2.25) {$F_{19}$};
\end{scope}
\begin{scope}[shift={(17.70,-25.20)}]
  \coordinate (g19La) at (-1.225,1.021);
  \coordinate (g19Lb) at (-1.225,-1.021);
  \coordinate (g19Lx1) at (0.0,-0.0);
  \coordinate (g19Ly1) at (-0.817,0.0);
  \coordinate (g19Lx2) at (-2.45,0.0);
  \coordinate (g19Ly2) at (-1.633,0.0);
  \coordinate (g19Ra) at (1.225,-1.021);
  \coordinate (g19Rb) at (1.225,1.021);
  \coordinate (g19Ry1) at (0.817,-0.0);
  \coordinate (g19Rx2) at (2.45,-0.0);
  \coordinate (g19Ry2) at (1.633,-0.0);
  \draw[ge] (g19La)--(g19Lb) (g19La)--(g19Lx1) (g19Lb)--(g19Lx1) (g19La)--(g19Ly1) (g19Lb)--(g19Ly1) (g19Lx1)--(g19Ly1) (g19La)--(g19Lx2) (g19Lb)--(g19Lx2) (g19La)--(g19Ly2) (g19Lb)--(g19Ly2) (g19Lx2)--(g19Ly2) (g19Ra)--(g19Rb) (g19Ra)--(g19Lx1) (g19Rb)--(g19Lx1) (g19Ra)--(g19Ry1) (g19Rb)--(g19Ry1) (g19Lx1)--(g19Ry1) (g19Ra)--(g19Rx2) (g19Rb)--(g19Rx2) (g19Ra)--(g19Ry2) (g19Rb)--(g19Ry2) (g19Rx2)--(g19Ry2);
  \foreach \p in {g19La,g19Lb,g19Ly1,g19Lx2,g19Ly2,g19Ra,g19Rb,g19Ry1,g19Rx2,g19Ry2} \node[gv] at (\p) {};
  \node[gv ann] at (g19Lx1) {};
  \node[flabel,below,align=center] at (0,-2.25) {$F_{20}$};
\end{scope}
\end{tikzpicture}
\caption{The twenty graphs $F_1,\dots,F_{20}$ of \cref{densitytwo:thm:Fge2}. We have $F_1=K_5$, $F_2=K_{2,2,2}$ (the
octahedron), $F_3\cong K_6-P_4$, and $F_4\cong K_6-K_3$. The magenta vertices are the cut vertices of $F_{11},\dots,F_{20}$. The
graph $F_1$ has five vertices, $F_2,F_3,F_4$ have six, $F_5,F_6$ have seven, $F_7,F_8,F_9$ have eight, $F_{10},\dots,F_{13}$
have nine, $F_{14},\dots,F_{17}$ have ten, and $F_{18},F_{19},F_{20}$ have eleven vertices. Every graph $F_i$ has exactly twice
as many edges as vertices.}
\label{densitytwo:fig_Fge2all}
\end{figure}

This appendix proves that the set $\Fge2$ of \cref{def:threshold} has exactly twenty members. The set $\Fge2$ consists of the
graphs with density at least two all of whose non-empty proper minors have density less than two. We will see in
\cref{densitytwo:lem:Fge2basic} that each of these graphs has density exactly two. The proof has three parts. First, we show
that the octahedron $K_{2,2,2}$ is the only member of $\Fge2$ that is not chordal (\cref{densitytwo:lem:Fge2nonchordal}). Then
we show that every chordal member of $\Fge2$ is isomorphic to one of the graphs $F_1,F_3,F_4,\dots,F_{20}$ of
\cref{densitytwo:fig_Fge2all} (\cref{densitytwo:lem:Fge2chordal}). Finally, we show that each of the graphs $F_1,\dots,F_{20}$
belongs to $\Fge2$ (\cref{densitytwo:lem:members}).

\begin{theorem}\label{densitytwo:thm:Fge2}
We have $\Fge{2}=\{F_1,\dots,F_{20}\}$, where $F_1,\dots,F_{20}$ are the twenty pairwise
non-isomorphic graphs shown in \cref{densitytwo:fig_Fge2all}. In particular, every graph in
$\Fge{2}$ has at most eleven vertices, and every graph in $\Fge{2}$ except for the
octahedron $F_2=K_{2,2,2}$ is chordal.
\end{theorem}

\begin{corollary}\label{densitytwo:cor:Fge2}
Let $G$ be a non-empty graph. The graph $G$ has a non-empty minor $H$ with $m(H)\geq 2n(H)$ if
and only if one of the graphs $F_1,\dots,F_{20}$ is a minor of $G$. Equivalently, the class $\Hcal_2$ of all graphs $G$ such
that $m(H)<2n(H)$ for every non-empty minor $H$ of $G$ is minor-closed, and
$\obs(\Hcal_2)=\{F_1,\dots,F_{20}\}$.
\end{corollary}

\subsection{Minors and the function \texorpdfstring{$f(H)=m(H)-2n(H)$}{f(H) = m(H) - 2n(H)}}

Let $G$ be a graph, let $v\in V(G)$, and let $X\subseteq V(G)$. We write $N(v)$ or $N_G(v)$ for the set of the neighbors of
$v$ in $G$, and we set $N_X(v)=N_G(v)\cap X$. We write $e(X)=m(G[X])$ for the number of edges of $G$ with both endpoints in
$X$. We use the same symbol for a connected component of a graph and for its vertex set.

The \emph{octahedron} is the graph $K_{2,2,2}$, which is $K_6$ without the three edges of a perfect matching. If $H$ is a
subgraph of $K_t$, then $K_t-H$ is the graph that is obtained from $K_t$ by deleting the edges of a copy of $H$. For example,
$K_5-K_2$ is $K_5$ without one edge. The \emph{join} $G\vee H$ of two disjoint graphs $G$ and $H$ is obtained from their
union by adding all edges between $V(G)$ and $V(H)$. For example, the graph $K_2\vee(2\cdot K_2)$ consists of two copies of
$K_4$ with one common edge.

\begin{observation}\label{densitytwo:rem:proper}
Let $H$ be a minor of a graph $G$. We have $n(H)\leq n(G)$ and $m(H)\leq m(G)$. The minor $H$ is proper if and only if
$n(H)+m(H)<n(G)+m(G)$. If $n(H)=n(G)$, then $H$ is isomorphic to a spanning subgraph of $G$, and this subgraph has fewer
edges than $G$ if $H$ is proper.
\end{observation}

\begin{proof}
Let $\{X_v\mid v\in V(H)\}$ be a minor model of $H$ in $G$. The branch sets are non-empty and pairwise disjoint, so
$n(H)\leq n(G)$. For every edge $vw\in E(H)$, we choose an edge of $G$ that joins a vertex of $X_v$ to a vertex of $X_w$.
Different edges of $H$ correspond to different pairs of branch sets, so we choose different edges of $G$ for them. Hence,
$m(H)\leq m(G)$. If $n(H)=n(G)$, then every branch set consists of one vertex and every vertex of $G$ belongs to a branch
set, so $H$ is isomorphic to a spanning subgraph of $G$.

If $n(H)+m(H)<n(G)+m(G)$, then $H$ and $G$ are not isomorphic, so $H$ is proper. Suppose that $n(H)+m(H)=n(G)+m(G)$. Then
$n(H)=n(G)$ and $m(H)=m(G)$. So, $H$ is isomorphic to a spanning subgraph of $G$ with $m(G)$ edges, which is $G$, and $H$ is
not proper.
\end{proof}

The \emph{contraction} of an edge $uv$ of $G$ gives the graph $G/uv$, which is obtained from $G-\{u,v\}$ by adding a new vertex
that is adjacent to all vertices of $(N(u)\cup N(v))\setminus\{u,v\}$. The edge $uv$ disappears, and, for every common neighbor
$w$ of $u$ and $v$, the two edges $uw$ and $vw$ become one edge. So,
\begin{equation}\label{densitytwo:eq:contract}
n(G/uv)=n(G)-1\qquad\text{and}\qquad m(G/uv)=m(G)-1-|N(u)\cap N(v)|.
\end{equation}
Let $U\subseteq V(G)$ be a set that induces a connected subgraph of $G$, and let $x\in U$.
The \emph{contraction of $U$ into $x$} is the contraction, one after the other, of the edges of a
spanning tree of $G[U]$, where the resulting vertex gets the name $x$. This vertex is adjacent exactly to the vertices outside
$U$ that have a neighbor in $U$. If the name of the resulting vertex does not matter, we say that we contract $U$ into a
single vertex.

By \cite[Section~1.7]{diestel}, $H$ is a minor of $G$ if and only if $H$ is isomorphic to a graph that is obtained from
$G$ by a sequence of vertex deletions, edge deletions, and edge contractions.
Each of these operations decreases the sum of the numbers of vertices and edges. So, by
\cref{densitytwo:rem:proper}, every non-empty graph that is obtained from $G$ by a \emph{non-empty} sequence
of such operations is a non-empty proper minor of $G$.

\paragraph{The functions $f$ and $h$.}
For every graph $H$, we set $f(H)=m(H)-2n(H)$. As $f(H)$ is an integer, a non-empty graph $H$ has density at
least two if and only if $f(H)\geq 0$, and it has density less than two if and only if
$f(H)\leq -1$. We also set
\[
h(p)=\binom{p}{2}-2p\quad(p\in\Nbbb).
\]
For $p\geq1$, we have $h(p)=f(K_p)$, so every graph $H$ with $p$ vertices satisfies $f(H)\leq h(p)$. The first values of $h$ are
\[
h(0)=0,\quad h(1)=-2,\quad h(2)=-3,\quad h(3)=-3,\quad h(4)=-2,\quad\text{and}\quad h(5)=0.
\]
In particular, $f(H)\leq -2$ for every graph $H$ with $1\leq n(H)\leq 4$.

\paragraph{Semigraphs.}
We will divide a graph into parts and write its value $f$ as the sum of the values of its parts. An edge between two parts has to
belong to exactly one of them. So, we need objects that contain an edge but do not contain both of its endpoints.
A \emph{semigraph} is a pair $\mathsf{R}=(V,E)$, where $V$ is a finite set of vertices and
$E$ is a finite set of edges, such that every edge is a two-element set whose endpoints do not
necessarily belong to $V$. We write $n(\mathsf{R})=|V|$, $m(\mathsf{R})=|E|$, and
$f(\mathsf{R})=m(\mathsf{R})-2n(\mathsf{R})$. Every graph is a semigraph, and for graphs
these definitions agree with the ones above. We denote semigraphs by sans-serif letters.

If $\mathsf{R}_1,\dots,\mathsf{R}_t$ are semigraphs with pairwise disjoint vertex sets and
pairwise disjoint edge sets, their \emph{sum} $\mathsf{R}_1+\dots+\mathsf{R}_t$ is the
semigraph whose vertex set is the union of their vertex sets and whose edge set is the
union of their edge sets. The numbers of vertices and the numbers of edges are added, so
$f(\mathsf{R}_1+\dots+\mathsf{R}_t)=f(\mathsf{R}_1)+\dots+f(\mathsf{R}_t)$. If $H_0$ is a
subgraph of a graph $H$, then
\[
H\ominus H_0=\bigl(V(H)\setminus V(H_0),\,E(H)\setminus E(H_0)\bigr)
\]
is a semigraph and $H=H_0+(H\ominus H_0)$, so $f(H\ominus H_0)=f(H)-f(H_0)$. For example, if $H$ is a triangle with the
vertices $u$, $v$, and $w$, and if $H_0$ consists of the edge $uv$ and its endpoints, then $H\ominus H_0$ has the vertex $w$ and
the two edges $uw$ and $vw$. In this case, $f(H\ominus H_0)=2-2=0$ and $f(H)-f(H_0)=h(3)-h(2)=0$.

\subsection{Chordal graphs and clique trees}

A graph is \emph{chordal} if each of its cycles with at least four vertices has a
\emph{chord}, that is, an edge that joins two vertices that are not consecutive on the cycle.
Let $G$ be a graph, and let $a$ and $b$ be two non-adjacent vertices of $G$. A set $S\subseteq
V(G)\setminus\{a,b\}$ \emph{separates} $a$ from $b$ if $a$ and $b$ belong to different
connected components of $G-S$. The set $S$ is a \emph{minimal separator of $a$ and $b$} if $S$ separates $a$ from $b$ and no
proper subset of $S$ separates $a$ from $b$. A \emph{minimal separator} of $G$ is a minimal separator of some two non-adjacent
vertices of $G$. For $S\subseteq V(G)$, a connected component $C$ of $G-S$
is \emph{full} if every vertex of $S$ has a neighbor in $C$. We use the following two facts.

\begin{figure}
\centering
\begin{tikzpicture}
\begin{scope}
 \coordinate (d) at (0,0); \coordinate (e) at (1,0); \coordinate (h) at (2,0); \coordinate (g) at (2,1);
 \coordinate (f) at (2,2); \coordinate (b) at (1,2); \coordinate (a) at (0,2); \coordinate (c) at (0,1);
 \draw[ge] (d)--(e)--(h)--(g)--(f)--(b)--(a)--(c)--cycle (c)--(e)--(g) (c)--(b)--(g) (e)--(b);
 \foreach \v in {a,b,d,e,f,g,h} \node[gv] at (\v) {}; \node[gv ann] at (c) {};
 \node[flabel] at (-0.25,2.1) {$a$}; \node[flabel] at (1,2.28) {$b$}; \node[flabel] at (-0.28,1) {$c$}; \node[flabel] at (-0.25,-0.1) {$d$};
 \node[flabel] at (1,-0.28) {$e$}; \node[flabel] at (2.25,2.1) {$f$}; \node[flabel] at (2.28,1) {$g$}; \node[flabel] at (2.25,-0.1) {$h$};
 \node[fpanel] at (1,-1.0) {(a)};
\end{scope}
\begin{scope}[xshift=6cm,yshift=1cm]
 \coordinate (abc) at (-0.95,0.95); \coordinate (cde) at (-0.95,-0.95); \coordinate (bce) at (0,0);
 \coordinate (beg) at (1.9,0); \coordinate (bfg) at (2.85,0.95); \coordinate (egh) at (2.85,-0.95);
 \draw[ge hl] (abc) -- (bce) -- (cde); \draw[ge] (bce) -- (beg) (egh) -- (beg) -- (bfg);
 \foreach \v in {abc,cde,bce,beg,bfg,egh} \node[tadh] at (\v) {};
 \node[flabel,left=6pt] at (abc) {$abc$}; \node[flabel,left=6pt] at (cde) {$cde$}; \node[flabel] at (0.35,-0.36) {$bce$};
 \node[flabel] at (1.55,-0.36) {$beg$}; \node[flabel,right=6pt] at (bfg) {$bfg$}; \node[flabel,right=6pt] at (egh) {$egh$};
 \node[fpanel] at (0.95,-2.0) {(b)};
\end{scope}
\end{tikzpicture}
\caption{(a) A connected chordal graph with eight vertices. (b) A clique tree of this graph. The six nodes of the clique
tree (magenta squares) are the maximal cliques of the graph, and $bce$ is short for $\{b,c,e\}$. For example, the vertex $c$ (magenta) belongs to the nodes
$abc$, $bce$, and $cde$, and these three nodes induce a subtree (gold).}
\label{densitytwo:fig-clique-tree}
\end{figure}
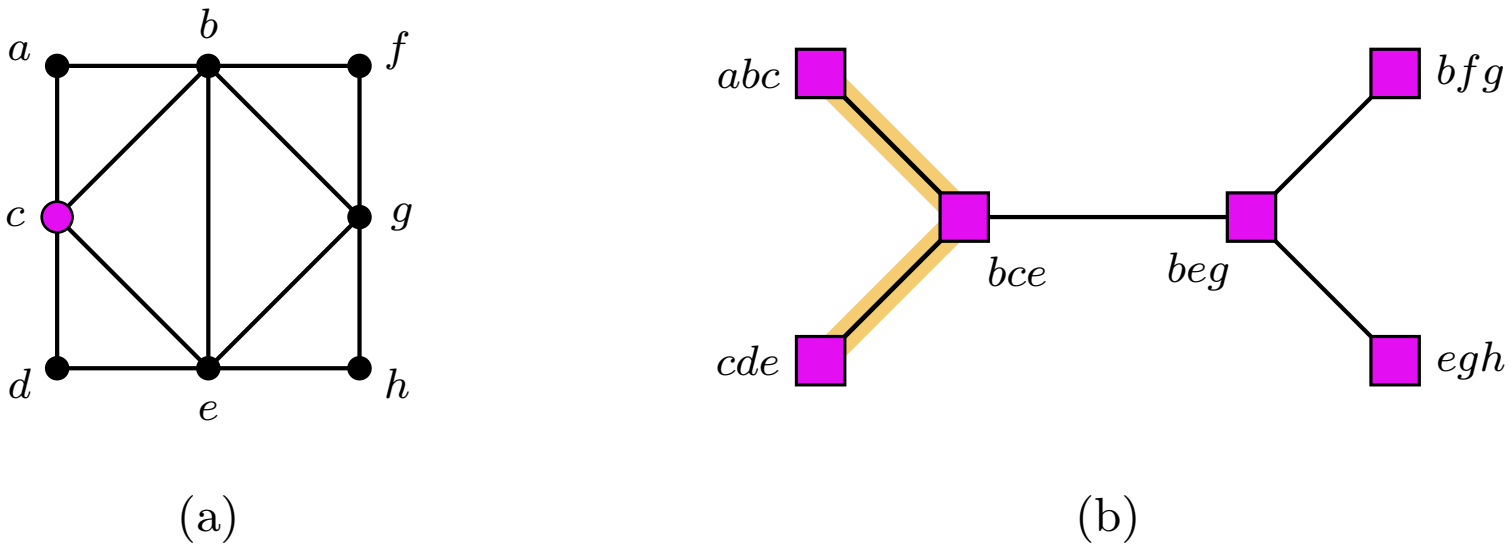

\begin{enumerate}[label=(C\arabic*)]
\item\label{densitytwo:C1} Dirac \cite{Dirac61} proved that a graph is chordal if and only if each of
its minimal separators is a clique.

If a set $S$ is a minimal separator of $a$ and $b$, then the connected components $C_a$
and $C_b$ of $G-S$ that contain $a$ and $b$ are full. To prove this, suppose that some $s\in S$ has no
neighbor in $C_a$. Suppose that there is a path $P$ of $G$ from $a$ to $b$ that avoids $S\setminus\{s\}$. As $S$
separates $a$ from $b$, the path $P$ contains $s$. The part of $P$ before $s$ avoids $S$, so it is contained in $C_a$, and its
last vertex is a neighbor of $s$ in $C_a$, which is impossible. So, there is no such path $P$. This means that
$S\setminus\{s\}$ separates $a$ from $b$, which contradicts the minimality of $S$. The same argument applies to $C_b$.

\item\label{densitytwo:C2} A \emph{clique tree} of a graph $G$ is a tree $T$
whose nodes are the maximal cliques of $G$ such that, for every vertex $v$ of $G$, the
nodes of $T$ that contain $v$ induce a subtree $T_v$ of $T$. Buneman \cite{Buneman74}, Gavril \cite{Gavril74}, and Walter
\cite{Walter78} proved that a connected graph is
chordal if and only if it has a clique tree. \cref{densitytwo:fig-clique-tree} shows an example.
\end{enumerate}

Let $T$ be a clique tree of a connected graph $G$. For an edge $j=QQ'$ of $T$, we call
$S_j=Q\cap Q'$ the \emph{separator} of $j$. For example, the edge between the nodes $bce$ and $beg$ in
\cref{densitytwo:fig-clique-tree} has the separator $\{b,e\}$. We use the following properties.
\begin{enumerate}[label=(T\arabic*)]
\item\label{densitytwo:T1} Every edge $uw$ of $G$ is contained in a maximal clique, so the subtrees $T_u$ and $T_w$ have a common
node. Conversely, two different vertices that belong to a common node of $T$ are
adjacent in $G$.
\item\label{densitytwo:T2} Let $j=QQ'$ be an edge of $T$. The deletion of $j$ divides $T$ into two subtrees
$T_1$ and $T_2$, where $Q$ is a node of $T_1$ and $Q'$ is a node of $T_2$. Let $V_1$ be the union of the nodes of $T_1$, and let
$V_2$ be the union of the nodes of $T_2$. We have $V_1\cup V_2=V(G)$ and $S_j\subseteq V_1\cap V_2$. If $v\in V_1\cap V_2$, then
the subtree $T_v$ has a node in $T_1$ and a node in $T_2$, so it contains $Q$ and $Q'$, and therefore $v\in S_j$. So,
$V_1\cap V_2=S_j$. By \ref{densitytwo:T1}, there is no edge between $V_1\setminus S_j$ and $V_2\setminus S_j$. Both of these
sets are non-empty, because $Q\not\subseteq Q'$ and $Q'\not\subseteq Q$. As $G$ is connected, it follows that
$S_j\neq\emptyset$. If $|S_j|=1$, then the vertex of $S_j$ is a cut vertex of $G$.
\item\label{densitytwo:T3} Let $\deg_T(i)$ be the degree of a node $i$ in $T$. If $T$ has at least two nodes, then the number of
leaves of $T$ is $2+\sum_{i}(\deg_T(i)-2)$, where the sum is over the nodes $i$ with $\deg_T(i)\geq 3$.
The reason is that the sum of $\deg_T(i)-2$ over all nodes $i$ of $T$ is $2(|V(T)|-1)-2|V(T)|=-2$, that every leaf adds
$-1$ to this sum, and that every node of degree two adds $0$.
\end{enumerate}

\begin{lemma}\label{densitytwo:lem:Fge2count}
Let $G$ be a connected chordal graph with a clique tree $T$, whose nodes $i$ are the
maximal cliques $Q_i$ of $G$ and whose edges $j$ have separators $S_j$. Then
\[
n(G)=\sum_i|Q_i|-\sum_j|S_j|\qquad\text{and}\qquad
f(G)=\sum_ih(|Q_i|)-\sum_jh(|S_j|).
\]
\end{lemma}

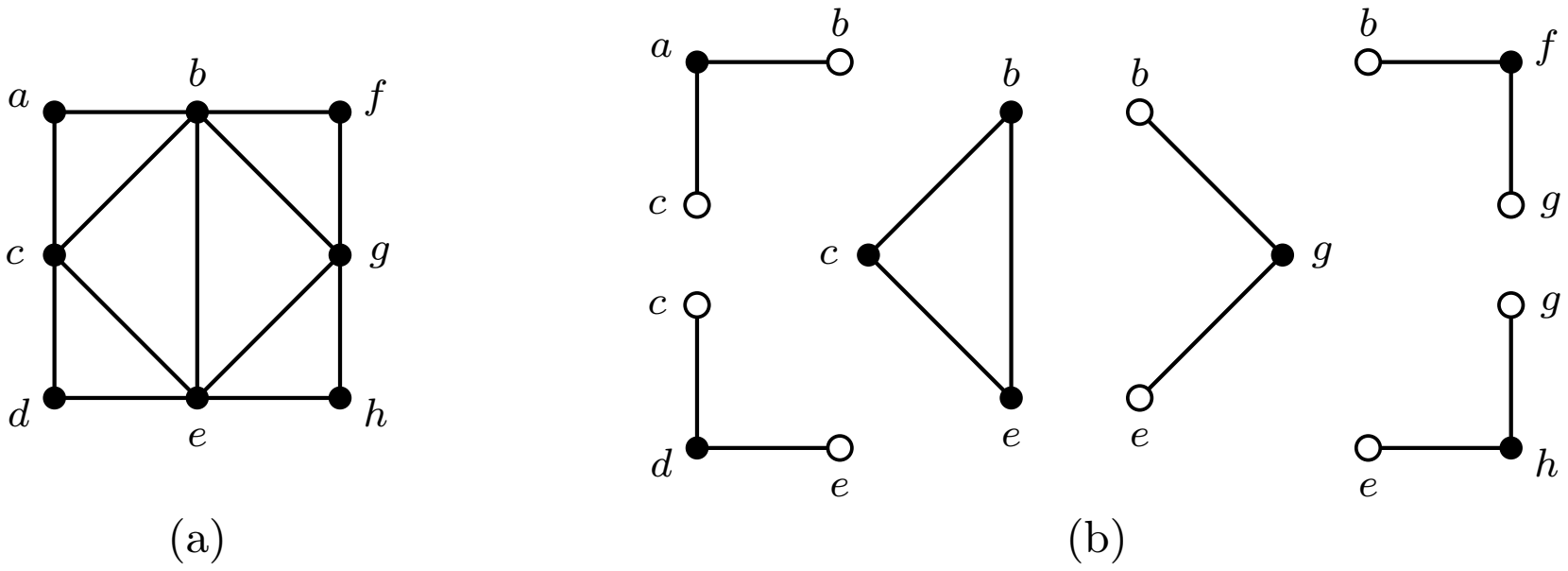
\begin{figure}[!htb]
\centering
\begin{tikzpicture}
\newcommand{\cliqueposa}{%
 \coordinate (d) at (0,0); \coordinate (e) at (1,0); \coordinate (h) at (2,0); \coordinate (g) at (2,1);
 \coordinate (f) at (2,2); \coordinate (b) at (1,2); \coordinate (a) at (0,2); \coordinate (c) at (0,1);}
\begin{scope}
 \cliqueposa
 \draw[ge] (d)--(e)--(h)--(g)--(f)--(b)--(a)--(c)--cycle (c)--(e)--(g)--(b)--(c) (e)--(b);
 \foreach \v in {a,b,c,d,e,f,g,h} \node[gv] at (\v) {};
 \node[flabel] at (-0.25,2.1) {$a$}; \node[flabel] at (1,2.28) {$b$}; \node[flabel] at (-0.28,1) {$c$}; \node[flabel] at (-0.25,-0.1) {$d$};
 \node[flabel] at (1,-0.28) {$e$}; \node[flabel] at (2.25,2.1) {$f$}; \node[flabel] at (2.28,1) {$g$}; \node[flabel] at (2.25,-0.1) {$h$};
 \node[fpanel] at (1,-1.0) {(a)};
\end{scope}
\begin{scope}[xshift=5.2cm]
 \draw[ge] (1.5,0)--(1.5,2)--(0.5,1)--cycle;
 \foreach \p in {(1.5,0),(1.5,2),(0.5,1)} \node[gv] at \p {};
 \node[flabel] at (1.5,2.28) {$b$}; \node[flabel] at (0.22,1) {$c$}; \node[flabel] at (1.5,-0.28) {$e$};
 \draw[ge] (-0.7,2.35)--(0.3,2.35) (-0.7,2.35)--(-0.7,1.35);
 \node[gv] at (-0.7,2.35) {}; \node[gv white] at (0.3,2.35) {}; \node[gv white] at (-0.7,1.35) {};
 \node[flabel] at (-0.95,2.45) {$a$}; \node[flabel] at (0.3,2.63) {$b$}; \node[flabel] at (-0.98,1.35) {$c$};
 \draw[ge] (-0.7,-0.35)--(0.3,-0.35) (-0.7,-0.35)--(-0.7,0.65);
 \node[gv] at (-0.7,-0.35) {}; \node[gv white] at (0.3,-0.35) {}; \node[gv white] at (-0.7,0.65) {};
 \node[flabel] at (-0.95,-0.45) {$d$}; \node[flabel] at (0.3,-0.63) {$e$}; \node[flabel] at (-0.98,0.65) {$c$};
 \draw[ge] (2.4,0)--(3.4,1)--(2.4,2);
 \node[gv] at (3.4,1) {}; \node[gv white] at (2.4,0) {}; \node[gv white] at (2.4,2) {};
 \node[flabel] at (2.4,2.28) {$b$}; \node[flabel] at (3.68,1) {$g$}; \node[flabel] at (2.4,-0.28) {$e$};
 \draw[ge] (4.0,2.35)--(5.0,2.35)--(5.0,1.35);
 \node[gv] at (5.0,2.35) {}; \node[gv white] at (4.0,2.35) {}; \node[gv white] at (5.0,1.35) {};
 \node[flabel] at (4.0,2.63) {$b$}; \node[flabel] at (5.25,2.45) {$f$}; \node[flabel] at (5.28,1.35) {$g$};
 \draw[ge] (4.0,-0.35)--(5.0,-0.35)--(5.0,0.65);
 \node[gv] at (5.0,-0.35) {}; \node[gv white] at (4.0,-0.35) {}; \node[gv white] at (5.0,0.65) {};
 \node[flabel] at (4.0,-0.63) {$e$}; \node[flabel] at (5.25,-0.45) {$h$}; \node[flabel] at (5.28,0.65) {$g$};
 \node[fpanel] at (2.1,-1.0) {(b)};
\end{scope}
\end{tikzpicture}
\caption{The sum \eqref{densitytwo:eq:cliquesum} for the graph and the clique tree of \cref{densitytwo:fig-clique-tree}, with the
node $bce$ as the root. (a) The graph. (b) The six semigraphs of the sum: the triangle on $\{b,c,e\}$, and five semigraphs
with one vertex and two edges. A white circle is an endpoint of an edge that does not belong to the vertex set of the semigraph. Every
vertex and every edge of the graph belongs to exactly one of the six semigraphs.}
\label{densitytwo:fig-semigraphs}
\end{figure}

\begin{proof}
We choose a node $r$ of $T$ as the root of $T$. For every node $i\neq r$, let $p(i)$ be the parent of $i$, and let $j(i)$ be
the edge of $T$ between $i$ and $p(i)$. Every edge of $T$ is the edge $j(i)$ of exactly one node $i\neq r$. We show that
\begin{equation}\label{densitytwo:eq:cliquesum}
G=G[Q_r]+\sum_{i\neq r}\bigl(G[Q_i]\ominus G[S_{j(i)}]\bigr),
\end{equation}
that is, every vertex and every edge of $G$ belongs to exactly one of the semigraphs on the right side; see
\cref{densitytwo:fig-semigraphs}.

Let $X$ be a set that consists of one vertex of $G$ or of the two endpoints of one edge of $G$. The nodes $i$ with
$X\subseteq Q_i$ induce a subtree $T_X$ of $T$, because $T_X$ is the intersection of the subtrees $T_v$ with $v\in X$. The
subtree $T_X$ is non-empty, because every vertex and, by \ref{densitytwo:T1}, every edge of $G$ is contained in a maximal
clique. Let $t_X$ be the node of $T_X$ that is closest to $r$.

Let $i$ be a node of $T_X$ with $i\neq t_X$. The path of $T$ from $i$ to $t_X$ starts with the edge $j(i)$, because
$t_X$ is not a descendant of $i$. This path is contained in $T_X$, so $p(i)$ is a node of $T_X$, and
$X\subseteq Q_i\cap Q_{p(i)}=S_{j(i)}$. If $t_X\neq r$, then $p(t_X)$ is not a node of $T_X$, so
$X\not\subseteq S_{j(t_X)}$. Therefore, if $t_X=r$, then $X\subseteq Q_r$, and there is no node $i\neq r$ with
$X\subseteq Q_i$ and $X\not\subseteq S_{j(i)}$. If $t_X\neq r$, then $X\not\subseteq Q_r$, and $t_X$ is the only node $i\neq r$
with $X\subseteq Q_i$ and $X\not\subseteq S_{j(i)}$. In both cases, the vertex or the edge that corresponds to $X$ belongs to exactly one
semigraph of the sum. This proves \eqref{densitytwo:eq:cliquesum}.

As every graph $G[Q_i]$ is complete, the semigraph $G[Q_i]\ominus G[S_{j(i)}]$ has
$|Q_i|-|S_{j(i)}|$ vertices, and $f\bigl(G[Q_i]\ominus G[S_{j(i)}]\bigr)
=h(|Q_i|)-h(|S_{j(i)}|)$. The graph $G[Q_r]$ has $|Q_r|$ vertices, and $f(G[Q_r])=h(|Q_r|)$. We add these numbers over all
nodes of $T$, and we obtain the two equalities of the lemma.
\end{proof}

The clique tree of \cref{densitytwo:fig-clique-tree} has six nodes with three vertices and five separators with two
vertices. So, \cref{densitytwo:lem:Fge2count} gives $n(G)=6\cdot3-5\cdot2=8$ and
$f(G)=6\cdot h(3)-5\cdot h(2)=-18+15=-3$ for the graph $G$ of this figure. This agrees with $m(G)=13$, because $13-2\cdot8=-3$.

\subsection{Basic properties, splits, and reductions}

\begin{lemma}\label{densitytwo:lem:Fge2basic}
A graph $G$ belongs to $\Fge{2}$ if and only if $G$ is non-empty, $f(G)=0$, and
$f(H)\leq -1$ for every non-empty proper minor $H$ of $G$. If $G\in\Fge{2}$, then
\begin{enumerate}[label=\textit{\roman*.}]
\item the two endpoints of every edge of $G$ have at least two common neighbors, that is,
every edge of $G$ lies in at least two triangles,
\item every vertex of $G$ has degree at least three,
\item $G$ is connected, and
\item if $G\not\cong K_5$, then $G$ has no subgraph isomorphic to $K_5$.
\end{enumerate}
\end{lemma}

\begin{proof}
By \cref{def:threshold}, a graph $G$ belongs to $\Fge{2}$ if and only if $G$ is non-empty, $f(G)\geq 0$, and
$f(H)\leq -1$ for every non-empty proper minor $H$ of $G$. Suppose that $G\in\Fge2$. As $m(G)\geq 2n(G)\geq 2$, the graph $G$ has
an edge $e$. The graph $G-e$ is a non-empty proper minor of $G$, so
$f(G)-1=f(G-e)\leq -1$, and therefore $f(G)=0$. This proves the first statement. For the proof of the other statements, let
$G\in\Fge{2}$.

\textit{i.} Let $uv\in E(G)$. By \eqref{densitytwo:eq:contract} and because $f(G)=0$,
\[
f(G/uv)=f(G)+1-|N(u)\cap N(v)|=1-|N(u)\cap N(v)|.
\]
The graph $G/uv$ is a non-empty proper minor of $G$, so $f(G/uv)\leq -1$. Hence, $|N(u)\cap N(v)|\geq 2$.

\textit{ii.} Suppose that a vertex $v$ of $G$ is isolated. As $f(K_1)=-2$, we have $G\not\cong K_1$. So, $G-v$
is a non-empty proper minor of $G$ with $f(G-v)=f(G)+2>0$, a contradiction.
Therefore, every vertex $v$ of $G$ is an endpoint of an edge $uv$. By part~\textit{i} of \cref{densitytwo:lem:Fge2basic}, $v$
has at least two neighbors other than $u$, so the degree of $v$ is at least three.

\textit{iii.} Suppose that $G$ is the disjoint union of two non-empty graphs $G_1$ and $G_2$. We have
$f(G_1)+f(G_2)=f(G)=0$, so $f(G_1)\geq 0$ or $f(G_2)\geq 0$. This is a contradiction, because both $G_1$ and
$G_2$ are non-empty proper minors of $G$.

\textit{iv.} Suppose that $G\not\cong K_5$ and that $G$ has a subgraph isomorphic to $K_5$. Then $K_5$ is a
non-empty proper minor of $G$ with $f(K_5)=0$, a contradiction.
\end{proof}

We often divide a graph along a set $S$ of its vertices and replace the part on one side of $S$ by a smaller part. The next
definitions and lemmas describe how the value of $f$ changes.

\begin{figure}
\centering
\begin{tikzpicture}
\begin{scope}
 \draw[ge opt] (-0.35,-0.85) -- (-1.75,-1.4) (0.35,-0.85) -- (1.75,-1.4) (0.35,0.85) -- (1.75,1.4);
 \draw[greg set] (0,0) ellipse (0.5cm and 1.5cm);
 \draw[greg light] (-2.2,1.5) ellipse (0.5cm and 0.62cm);
 \draw[greg white] (-2.2,-1.5) circle (0.5cm); \draw[greg white] (2.2,1.5) circle (0.5cm); \draw[greg white] (2.2,-1.5) circle (0.5cm);
 \coordinate (s1) at (0,0.7); \coordinate (s2) at (0,0.1); \coordinate (s) at (0,-0.5); \coordinate (y1) at (-2.2,1.8); \coordinate (y2) at (-2.2,1.2);
 \draw[ge gray] (y1)--(s1) (y2)--(s2) (y2)--(s); \draw[ge] (s1)--(s2) (y1)--(y2);
 \foreach \p in {s1,s2,y1,y2} \node[gv] at (\p) {}; \node[gv ann] at (s) {};
 \draw[line width=0.6pt,decorate,decoration={calligraphic brace,amplitude=2mm,mirror}] (-2.85,2.1) -- (-2.85,-2.0) node[midway,left=2.5mm,flabel] {$Y$};
 \draw[line width=0.6pt,decorate,decoration={calligraphic brace,amplitude=2mm}] (2.85,2.1) -- (2.85,-2.0) node[midway,right=2.5mm,flabel] {$Y'$};
 \node[flabel] at (0,-0.8) {$s$}; \node[flabel] at (-2.2,2.35) {$C$}; \node[flabel] at (0,1.75) {$S$};
 \node[flabel] at (-2.2,0.05) {$\vdots$}; \node[flabel] at (2.2,0.05) {$\vdots$};
 \node[fpanel] at (0,-2.6) {(a)};
\end{scope}
\begin{scope}[xshift=6.6cm]
 \draw[greg set] (0,0) ellipse (0.5cm and 1.5cm);
 \coordinate (s1) at (0,0.7); \coordinate (s2) at (0,0.1); \coordinate (s) at (0,-0.5); \coordinate (z) at (-1.6,0.5);
 \draw[ge gray] (z)--(s1) (z)--(s2) (z)--(s); \draw[ge] (s1)--(s2);
 \foreach \p in {s1,s2} \node[gv] at (\p) {}; \node[gv ann] at (s) {}; \node[gv bs=figCell] at (z) {};
 \node[flabel] at (0,-0.8) {$s$}; \node[flabel] at (-1.92,0.5) {$z$}; \node[flabel] at (0,1.75) {$S$};
 \node[fpanel] at (-0.6,-2.6) {(b)};
\end{scope}
\begin{scope}[xshift=9.6cm]
 \draw[greg set] (0,0) ellipse (0.7cm and 1.5cm);
 \coordinate (s1) at (0.2,0.7); \coordinate (s2) at (0.2,0.1); \coordinate (s) at (-0.1,-0.5);
 \draw[ge hl] (s) to[out=125,in=205] (s1); \draw[ge hl] (s) -- (s2); \draw[ge] (s1)--(s2);
 \foreach \p in {s1,s2} \node[gv] at (\p) {}; \node[gv bs=figCell] at (s) {};
 \node[flabel] at (0.05,-0.85) {$s$}; \node[flabel] at (0,1.75) {$S$};
 \node[fpanel] at (0,-2.6) {(c)};
\end{scope}
\end{tikzpicture}
\caption{A split $(S,Y)$ of a graph $G$ and two $S$-reductions of $G[S\cup Y]$. The set $S$ is the gray region. (a) The graph $G$. The other regions
are the connected components of $G-S$. Each of the sets $Y$ and $Y'$ can consist of one or more components, which is shown by the dots.
Only the component $C$ (light blue region) and its edges to $S$ are drawn completely, and a dashed line represents the edges between $S$ and another
component (white region). The graphs in (b) and (c) are the $S$-reductions in the proof of \cref{densitytwo:lem:Fge2reductions}. (b) In
part~\textit{ii}, the component $C$ is contracted into the vertex $z$ (blue). (c) In part~\textit{iii}, the set
$C\cup\{s\}$ is contracted into $s$ (blue). The new edges between $s$ and the other vertices of $S$ are gold.}
\label{densitytwo:fig-basic-reductions}
\end{figure}
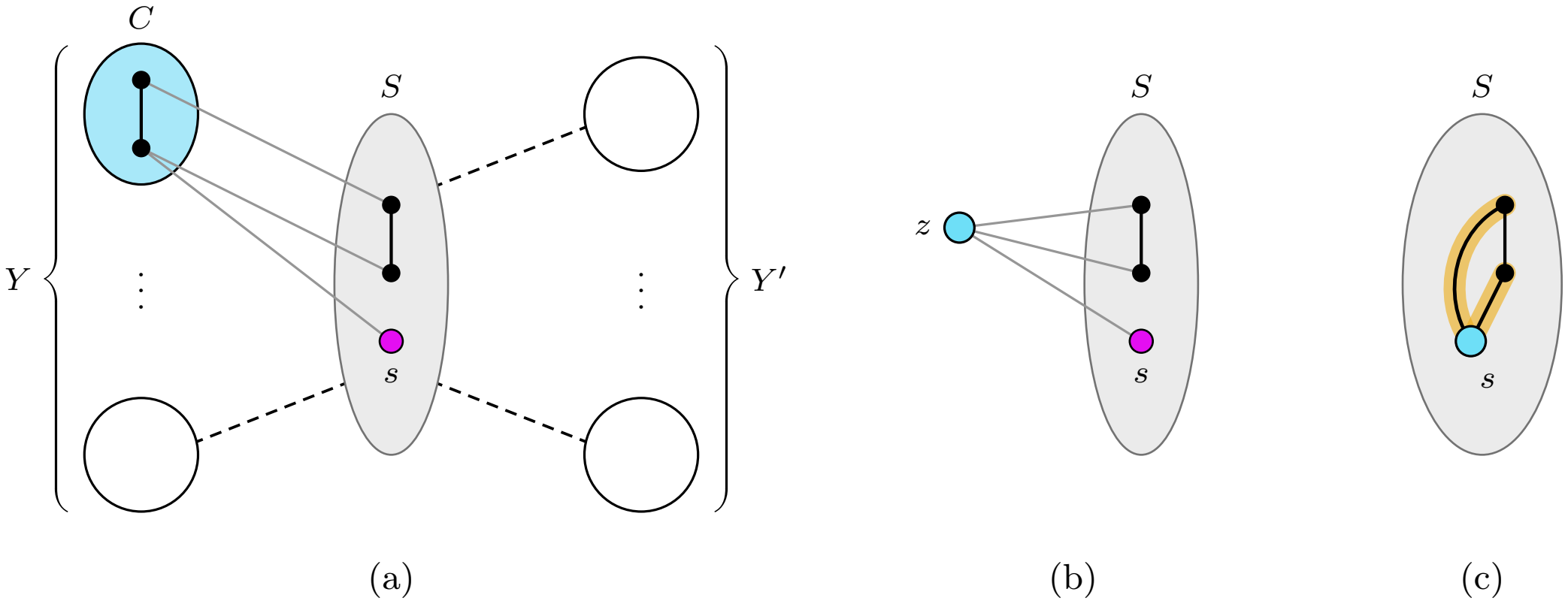

Let $G$ be a graph. A \emph{split} of $G$ is a pair $(S,Y)$ such that $S\subseteq V(G)$, the set
$Y$ is a non-empty union of connected components of $G-S$, and the set
$Y'=V(G)\setminus(S\cup Y)$ is non-empty; see \cref{densitytwo:fig-basic-reductions}(a) for an example. If $(S,Y)$ is a
split of $G$, then $(S,Y')$ is also a split
of $G$, and every neighbor of a vertex of $Y$ belongs to $S\cup Y$. We write
\[
\mathsf{Y}=G[S\cup Y]\ominus G[S].
\]
The vertices of the semigraph $\mathsf{Y}$ are the vertices of $Y$, and the edges of $\mathsf{Y}$ are the edges of $G$ with at least
one endpoint in $Y$. We use the same convention for other splits. For example, $\mathsf{Y}'$ and
$\mathsf{Y}_1$ are the semigraphs of the splits $(S,Y')$ and $(S,Y_1)$. The semigraph
$\mathsf{Y}$ and the value $f(\mathsf{Y})$ also depend on $S$. The set $S$ will always be fixed when we use this notation, so we do
not include $S$ in the symbol $\mathsf{Y}$.

\begin{lemma}\label{densitytwo:lem:Fge2balance}
Let $G$ be a graph, let $(S,Y)$ be a split of $G$, and let $k=|S|$ and
$Y'=V(G)\setminus(S\cup Y)$. Then $G=G[S]+\mathsf{Y}+\mathsf{Y}'$, and therefore
\[
f(G)=\bigl(e(S)-2k\bigr)+f(\mathsf{Y})+f(\mathsf{Y}').
\]
In particular, if $f(G)=0$, then $f(\mathsf{Y})+f(\mathsf{Y}')=2k-e(S)$.
\end{lemma}

\begin{proof}
The sets $S$, $Y$, and $Y'$ partition $V(G)$. As $Y$ is a union of connected components
of $G-S$, no edge of $G$ joins a vertex of $Y$ to a vertex of $Y'$. So, every edge of
$G$ either is an edge of $G[S]$, or has an endpoint in exactly one of the sets $Y$ and $Y'$. In the second case, the edge
belongs to exactly one of the semigraphs $\mathsf{Y}$ and $\mathsf{Y}'$. This proves that
$G=G[S]+\mathsf{Y}+\mathsf{Y}'$. The formula follows, because $f(G[S])=e(S)-2k$.
\end{proof}

\begin{definition}\label{densitytwo:def:reduction}
Let $(S,Y)$ be a split of a graph $G$. An \emph{$S$-reduction} of $G[S\cup Y]$ is a
graph $M$ that is obtained from $G[S\cup Y]$ by a non-empty sequence of operations, each of which is one of the following:
\begin{enumerate}[label=(\alph*)]
\item the deletion of a vertex that does not belong to $S$,
\item the deletion of an edge with at least one endpoint not in $S$, or
\item the contraction of an edge with at least one endpoint not in $S$. If the edge is $sy$ with $s\in S$, then the new vertex is
again called $s$.
\end{enumerate}
We write $\mathsf{M}=M\ominus G[S]$.
\end{definition}

\cref{densitytwo:fig-basic-reductions}(b) and~(c) show two examples. The operations of \cref{densitytwo:def:reduction} do not delete
vertices of $S$ or edges of $G[S]$. So, $S\subseteq V(M)$, and $G[S]$ is a subgraph of $M$. The graph $M[S]$ can have more edges
than $G[S]$, because the contraction of an edge $sy$ with $s\in S$ can create new edges between $s$ and other vertices of $S$.
The vertices of the semigraph $\mathsf{M}$ are the vertices of $M$ that are not in $S$, and the edges of $\mathsf{M}$ are the edges of
$M$ that are not edges of $G[S]$. In particular, the new edges with both
endpoints in $S$ belong to $\mathsf{M}$.

\begin{lemma}\label{densitytwo:lem:Fge2transfer}
Let $G\in\Fge{2}$, let $(S,Y)$ be a split of $G$, and let $M$ be an $S$-reduction of
$G[S\cup Y]$. Then $f(\mathsf{Y})\geq f(\mathsf{M})+1$.
\end{lemma}

\begin{proof}
Let $Y'=V(G)\setminus(S\cup Y)$. We apply to $G$ the operations that transform $G[S\cup Y]$ into $M$. All neighbors of a vertex of
$Y$ belong to $S\cup Y$, and no operation involves a
vertex of $Y'$. So, by induction on the number of operations, the following holds after every step: the subgraph that is
induced by the current vertices of $S\cup Y$ is the graph that the same operations produce from $G[S\cup Y]$, and the
vertices of $Y'$ and the edges that are incident to them are unchanged. Hence, we obtain a graph
$G'$ that is the union of $M$ and $G[S\cup Y']$, where $S$ is the set of the common vertices of these two graphs and
$G'[S]=M[S]$.

By \cref{densitytwo:lem:Fge2balance}, $G=G[S]+\mathsf{Y}+\mathsf{Y}'$. As $M=G[S]+\mathsf{M}$ and $G[S\cup Y']=G[S]+\mathsf{Y}'$, we
also have $G'=G[S]+\mathsf{M}+\mathsf{Y}'$. By \cref{densitytwo:lem:Fge2basic}, $f(G)=0$. So,
\[
f(G')=f(G)-f(\mathsf{Y})+f(\mathsf{M})=f(\mathsf{M})-f(\mathsf{Y}).
\]
The graph $G'$ is non-empty, and it is obtained from $G$ by a non-empty sequence of operations. So, it is a
non-empty proper minor of $G$ (\cref{densitytwo:rem:proper}), and $f(G')\leq -1$. This gives
$f(\mathsf{Y})\geq f(\mathsf{M})+1$.
\end{proof}

The next lemma applies \cref{densitytwo:lem:Fge2transfer} to three simple $S$-reductions. It gives lower bounds on $f(\mathsf{Y})$
that depend only on $|S|$.

\begin{lemma}\label{densitytwo:lem:Fge2reductions}
Let $G\in\Fge{2}$, let $(S,Y)$ be a split of $G$, and let $k=|S|$.
\begin{enumerate}[label=\textit{\roman*.}]
\item $f(\mathsf{Y})\geq 1$.
\item If $Y$ contains a full connected component $C$ of $G-S$ and $|Y|\geq 2$, then
$f(\mathsf{Y})\geq k-1$.
\item If $Y$ contains a full connected component $C$ of $G-S$ and some $s\in S$ has no
neighbor in $S$, then $f(\mathsf{Y})\geq k$.
\end{enumerate}
\end{lemma}

\begin{proof}
In each case, we define an $S$-reduction $M$ of $G[S\cup Y]$, compute $f(\mathsf{M})$, and apply
\cref{densitytwo:lem:Fge2transfer}.

\textit{i.} We delete all vertices of $Y$. Then $M=G[S]$, so $\mathsf{M}$ has no vertices
and no edges, and $f(\mathsf{M})=0$.

\textit{ii.} We delete the vertices of $Y\setminus C$ and contract $C$ into a single vertex $z$; see
\cref{densitytwo:fig-basic-reductions}(b). As $|Y|\geq 2$, we perform at least one operation. As $C$ is full, the
vertex $z$ is adjacent to all $k$ vertices of $S$. So, $\mathsf{M}$ has the vertex $z$ and
$k$ edges, and $f(\mathsf{M})=k-2$.

\textit{iii.} We delete the vertices of $Y\setminus C$ and contract $C\cup\{s\}$ into $s$; see
\cref{densitytwo:fig-basic-reductions}(c). This is possible,
because $G[C\cup\{s\}]$ is connected and every contracted edge has an endpoint in $C$. As $C$ is full, $s$ becomes adjacent to
all other $k-1$ vertices of $S$. None of these $k-1$ edges belongs to $G[S]$, because $s$ has no neighbor in $S$ in the graph $G$.
So, $\mathsf{M}$ has no vertices and $k-1$ edges, and $f(\mathsf{M})=k-1$.
\end{proof}

\subsection{The graphs that are not chordal}

This subsection proves that the octahedron is the only graph in $\Fge2$ that is not chordal
(\cref{densitytwo:lem:Fge2nonchordal}). We first prove two lemmas on the neighbors of a vertex $s\in S$ in a component of $G-S$.

\begin{lemma}\label{densitytwo:lem:Fge2local}
Let $G\in\Fge{2}$, let $S\subseteq V(G)$, let $C$ be a connected component of $G-S$, let
$s\in S$, and let $u\in N_C(s)$. Then $u$ has at least two neighbors in
$N_C(s)\cup N_S(s)$.
\end{lemma}

\begin{proof}
By \cref{densitytwo:lem:Fge2basic}.\textit{i}, the vertices $s$ and $u$ have at least two common
neighbors. These vertices belong to $N(s)$. They also belong to $N(u)$, and $N(u)\subseteq C\cup S$ because $u\in C$. So, they
belong to $N_C(s)\cup N_S(s)$.
\end{proof}

\begin{lemma}\label{densitytwo:lem:Fge2K4}
Let $G\in\Fge{2}$, let $(S,Y)$ be a split of $G$ with $k=|S|$, let $C\subseteq Y$ be a
full connected component of $G-S$, and let $s$ and $s'$ be distinct vertices of $S$.
\begin{enumerate}[label=\textit{\roman*.}]
\item If $ss'\notin E(G)$ and $G[N_C(s)]$ contains a cycle, then $f(\mathsf{Y})\geq 3+q$, where
$q$ is the number of vertices $t\in S\setminus\{s,s'\}$ with $ts'\notin E(G)$.
\item If there are distinct vertices $\ell_1,\ell_2\in N_C(s)\cap N(s')$ that are joined
by a path in $G[N_C(s)]$, and $Y\neq\{\ell_1,\ell_2\}$, then $f(\mathsf{Y})\geq k$.
\end{enumerate}
\end{lemma}

\begin{figure}
\centering
\begin{tikzpicture}
\begin{scope}
 \draw[greg light] (-2.45,-0.05) ellipse (1.35cm and 1.85cm); \draw[greg set] (1,0) ellipse (0.5cm and 1.85cm);
 \coordinate (w2) at (-2.23,1.27); \coordinate (w3) at (-3.27,0.67); \coordinate (z0) at (-2.67,-0.37); \coordinate (w1) at (-1.63,0.23);
 \coordinate (p1) at (-2.9,-0.95); \coordinate (p2) at (-2.4,-1.45);
 \coordinate (s) at (1,1); \coordinate (sp) at (1,0); \coordinate (t) at (1,-1);
 \draw[bset=figYellow] (z0) -- (p1) -- (p2) -- (sp); \draw[bset=figOrange] (w2) -- (w3); \node[bdot=figPink] at (w1) {};
 \draw[ge gray] (s) -- (w1) (s) -- (w2) (s) -- (w3) (s) -- (z0);
 \draw[ge] (z0) -- (w1) -- (w2) -- (w3) -- cycle (z0) -- (p1) -- (p2) -- (sp);
 \foreach \p in {w1,w2,w3,z0,p1,p2,s,sp,t} \node[gv] at (\p) {};
 \node[flabel,right=3pt] at (s) {$s$}; \node[flabel] at (1.36,0) {$s'$}; \node[flabel,right=3pt] at (t) {$t$};
 \node[flabel] at (-1.88,1.42) {$w_2$}; \node[flabel] at (-3.42,0.38) {$w_3$}; \node[flabel] at (-3.05,-0.4) {$z_0$}; \node[flabel] at (-2.0,0.36) {$w_1$};
 \node[flabel] at (-2.6,0.4) {$Z$}; \node[flabel] at (-2.45,2.05) {$C$}; \node[flabel] at (1,2.1) {$S$};
 \node[fpanel] at (-0.9,-2.35) {(a)};
\end{scope}
\begin{scope}[xshift=6.6cm]
 \draw[greg set] (1,0) ellipse (0.5cm and 1.85cm);
 \coordinate (s) at (1,1); \coordinate (sp) at (1,0); \coordinate (t) at (1,-1); \coordinate (z4) at (-1.4,1); \coordinate (z3) at (-1.4,0);
 \draw[ge] (z3) -- (z4) -- (s) -- (sp) -- cycle (z3) -- (s) (z4) -- (sp);
 \foreach \p in {s,t} \node[gv] at (\p) {};
 \node[gv bs=figYellow] at (sp) {}; \node[gv bs=figPink] at (z3) {}; \node[gv bs=figOrange] at (z4) {};
 \node[flabel,right=3pt] at (s) {$s$}; \node[flabel] at (1.35,0) {$s'$}; \node[flabel,right=3pt] at (t) {$t$};
 \node[flabel,left=5pt] at (z4) {$z_4$}; \node[flabel,left=5pt] at (z3) {$z_3$}; \node[flabel] at (1,2.1) {$S$};
 \node[fpanel] at (0,-2.35) {(b)};
\end{scope}
\end{tikzpicture}
\caption{The proof of \cref{densitytwo:lem:Fge2K4}.\textit{i}. (a) An example of the graph $G[S\cup C]$. The component $C$ is the light blue region, and $S$ is the gray region.
The set $U_0\cup\{s'\}$ is yellow, the set $U_3=\{w_1\}$ is pink, and the set $U_4=\{w_2,w_3\}$ is
orange. In this example, $V(P)=U_0\cup\{s'\}$. The edges between $t$ and the component $C$ are not drawn. (b) The $S$-reduction $M$. Each of the vertices $s'$, $z_3$, and $z_4$
has the color of the set that is contracted into it.}
\label{densitytwo:fig-two-k4-reductions-i}
\end{figure}
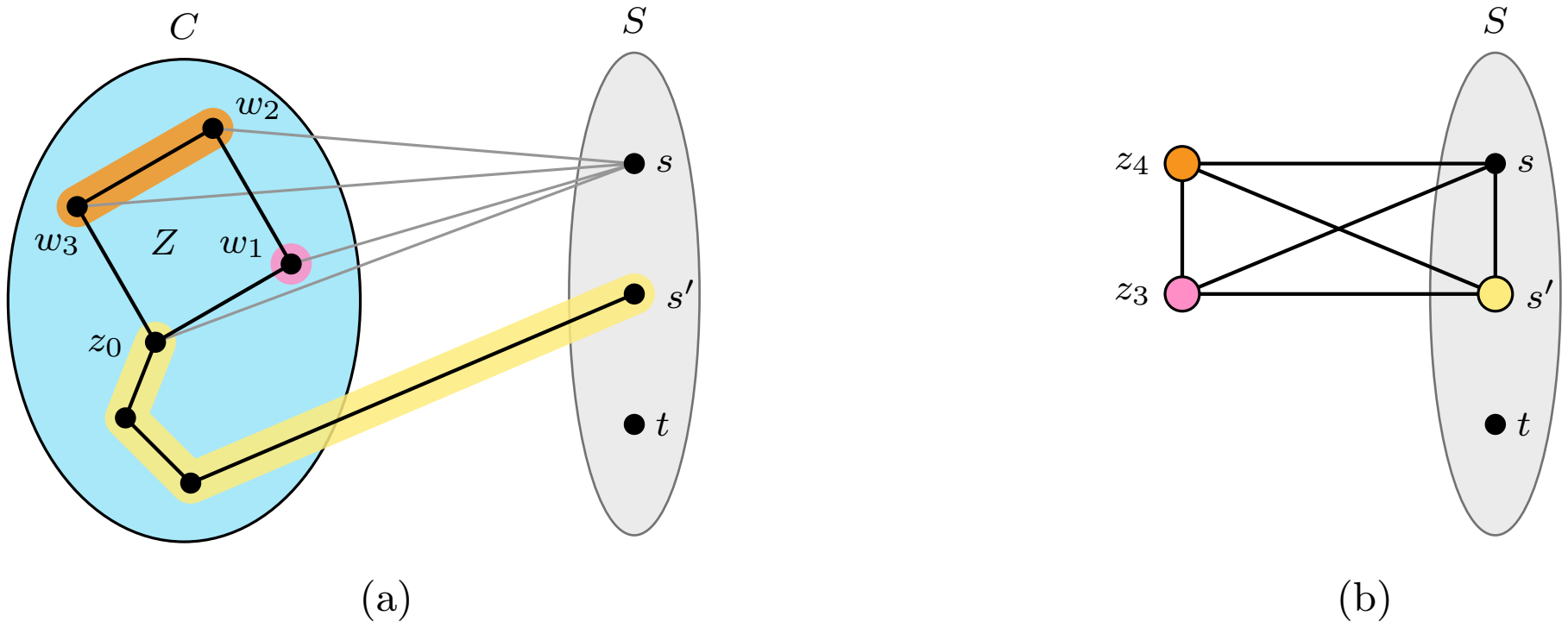

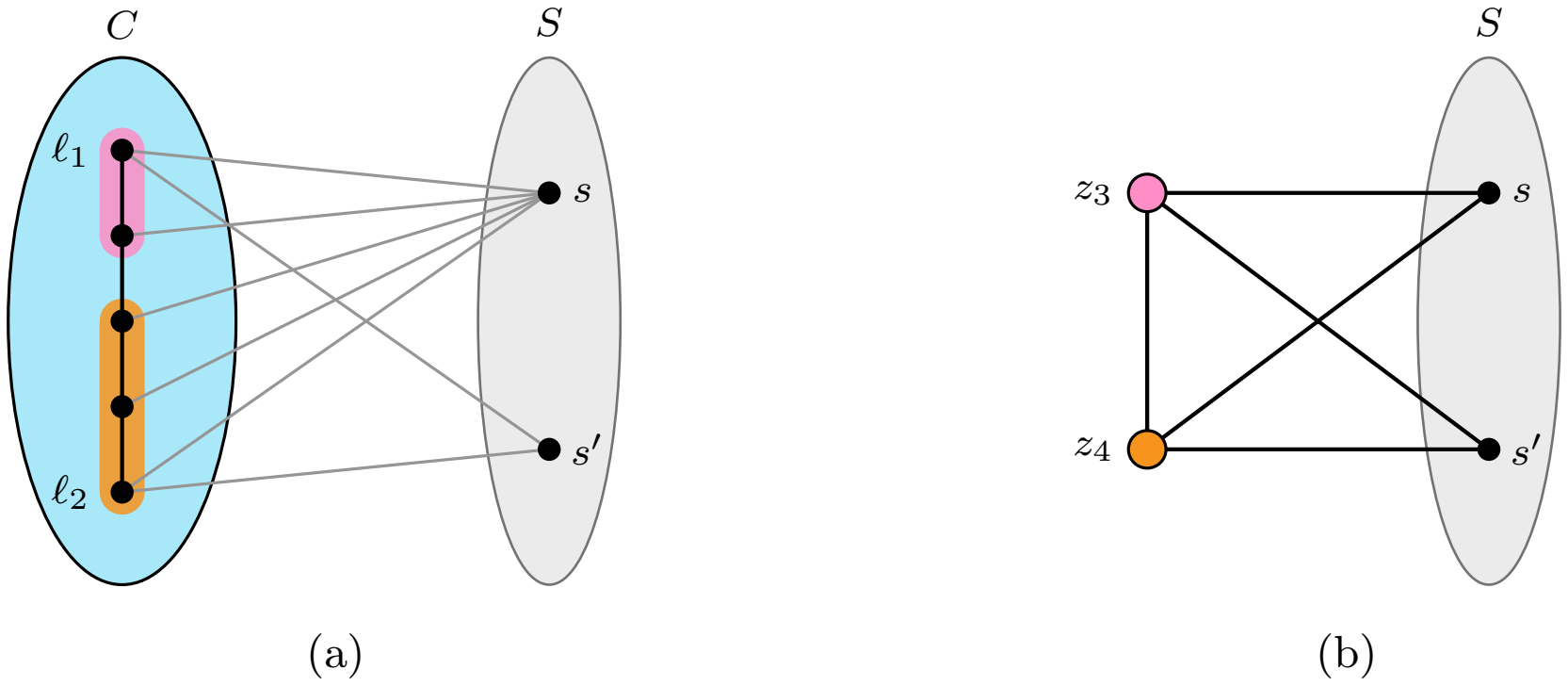
\begin{figure}
\centering
\begin{tikzpicture}
\begin{scope}
 \draw[greg light] (-2,0) ellipse (0.8cm and 1.85cm); \draw[greg set] (1,0) ellipse (0.5cm and 1.85cm);
 \coordinate (v1) at (-2,1.2); \coordinate (v2) at (-2,0.6); \coordinate (v3) at (-2,0); \coordinate (v4) at (-2,-0.6); \coordinate (v5) at (-2,-1.2);
 \coordinate (s) at (1,0.9); \coordinate (sp) at (1,-0.9);
 \draw[bset=figPink] (v1) -- (v2); \draw[bset=figOrange] (v3) -- (v5);
 \foreach \i in {1,...,5} \draw[ge gray] (s) -- (v\i);
 \draw[ge gray] (sp) -- (v1) (sp) -- (v5); \draw[ge] (v1) -- (v5);
 \foreach \p in {v1,v2,v3,v4,v5,s,sp} \node[gv] at (\p) {};
 \node[flabel,right=3pt] at (s) {$s$}; \node[flabel] at (1.27,-0.9) {$s'$}; \node[flabel] at (-2.36,1.2) {$\ell_1$}; \node[flabel] at (-2.36,-1.2) {$\ell_2$};
 \node[flabel] at (-2,2.08) {$C$}; \node[flabel] at (1,2.1) {$S$};
 \node[fpanel] at (-0.5,-2.35) {(a)};
\end{scope}
\begin{scope}[xshift=6.6cm]
 \draw[greg set] (1,0) ellipse (0.5cm and 1.85cm);
 \coordinate (s) at (1,0.9); \coordinate (sp) at (1,-0.9); \coordinate (z3) at (-1.4,0.9); \coordinate (z4) at (-1.4,-0.9);
 \draw[ge] (z3) -- (z4) (z3) -- (s) -- (z4) (z3) -- (sp) -- (z4);
 \foreach \p in {s,sp} \node[gv] at (\p) {};
 \node[gv bs=figPink] at (z3) {}; \node[gv bs=figOrange] at (z4) {};
 \node[flabel,right=3pt] at (s) {$s$}; \node[flabel] at (1.27,-0.9) {$s'$}; \node[flabel,left=5pt] at (z3) {$z_3$}; \node[flabel,left=5pt] at (z4) {$z_4$};
 \node[flabel] at (1,2.1) {$S$};
 \node[fpanel] at (0,-2.35) {(b)};
\end{scope}
\end{tikzpicture}
\caption{The proof of \cref{densitytwo:lem:Fge2K4}.\textit{ii}. (a) An example of the graph $G[S\cup C]$. The component $C$ is the light blue region, and $S$ is the gray region.
The set $U_3$ is pink, and the set $U_4$ is orange. In this example,
$V(P)=U_3\cup U_4$ and $S=\{s,s'\}$. (b) The $S$-reduction $M$. Each of the vertices $z_3$ and $z_4$ has the color of the set that is contracted into it.}
\label{densitytwo:fig-two-k4-reductions-ii}
\end{figure}

\begin{proof}
In both parts we define an $S$-reduction $M$ of $G[S\cup Y]$, compute a lower bound on $f(\mathsf{M})$, and apply
\cref{densitytwo:lem:Fge2transfer}.

\textit{i.} Let $Z$ be a cycle in $G[N_C(s)]$. As $C$ is full, $s'$ has a neighbor in $C$. As $C$ is
connected, there is a shortest path $P$ from $s'$ to $V(Z)$ in $G[C\cup\{s'\}]$, and $P$
meets $Z$ only in its last vertex $z_0$. Let $Z-z_0=w_1w_2\cdots w_p$, where $p\geq 2$
and $w_1,w_p$ are the neighbors of $z_0$ on $Z$; see \cref{densitytwo:fig-two-k4-reductions-i}. We define the
pairwise disjoint sets $U_0=V(P)\setminus\{s'\}$, $U_3=\{w_1\}$, and
$U_4=\{w_2,\dots,w_p\}$. We have $z_0\in U_0$, and each of the three sets induces a connected subgraph of $G$. As $C$ is
connected, we can add the other vertices of $C$ one by one to a set that contains one of
their neighbors. After these additions, $U_0$, $U_3$, and $U_4$ form a partition of $C$ into three sets that induce
connected subgraphs.

We apply the following operations to $G[S\cup Y]$. We delete the vertices of $Y\setminus C$. We contract $U_0\cup\{s'\}$ into $s'$.
This is possible, because $G[U_0]$ is connected, $s'$ is adjacent to the second vertex of $P$, which
belongs to $U_0$, and every contracted edge has an endpoint in $U_0$. We contract $U_3$ into a single vertex $z_3$ and
$U_4$ into a single vertex $z_4$. As $U_0\neq\emptyset$, we perform at least one operation. So, we obtain an $S$-reduction
$M$ of $G[S\cup Y]$ with $V(M)=S\cup\{z_3,z_4\}$. The graph $M$ contains the following six edges:
\begin{itemize}
\item the edge $ss'$, because $z_0\in N(s)$,
\item the edges $sz_3$ and $sz_4$, because $V(Z)\subseteq N(s)$,
\item the edges $s'z_3$ and $s'z_4$, because $z_0w_1$ and $z_0w_p$ are edges of $Z$, and
\item the edge $z_3z_4$, because $w_1w_2$ is an edge of $Z$.
\end{itemize}
As $ss'\notin E(G)$, none of these six edges is an edge of $G[S]$.

Let $t\in S\setminus\{s,s'\}$ be a vertex with $ts'\notin E(G)$. As $C$ is full, $t$ has a neighbor in $C=U_0\cup U_3\cup U_4$.
So, $M$ contains at least one of the edges $ts'$, $tz_3$, and $tz_4$, and none of these edges is an edge of $G[S]$. This edge is
incident to $t$, so it is different from
the six edges above and from the edges that we obtain for the other vertices of
$S\setminus\{s,s'\}$.

Hence, $\mathsf{M}$ has the two vertices $z_3$ and $z_4$ and at least $6+q$ edges. So,
$f(\mathsf{M})\geq (6+q)-4=2+q$, and \cref{densitytwo:lem:Fge2transfer} gives
$f(\mathsf{Y})\geq 3+q$.

\textit{ii.} Let $P$ be a path from $\ell_1$ to $\ell_2$ in $G[N_C(s)]$; see \cref{densitytwo:fig-two-k4-reductions-ii}. We
divide $V(P)$ into two sets $U_3$ and $U_4$ with $\ell_1\in U_3$ and $\ell_2\in U_4$, each of which induces a subpath of
$P$. As in part~\textit{i} of \cref{densitytwo:lem:Fge2K4}, we add the other vertices of $C$ one by one, and we obtain a partition
of $C$ into two sets $U_3$ and $U_4$ that induce
connected subgraphs. We delete the vertices of $Y\setminus C$, contract $U_3$ into a single vertex $z_3$, and contract $U_4$ into a
single vertex $z_4$. If we performed no operation, then
$Y=C=\{\ell_1,\ell_2\}$, which is excluded by the hypothesis. So, we obtain an $S$-reduction $M$ of
$G[S\cup Y]$ with $V(M)=S\cup\{z_3,z_4\}$. The graph $M$ contains the following five edges, none of which is an edge of $G[S]$:
\begin{itemize}
\item the edges $sz_3$ and $sz_4$, because $V(P)\subseteq N(s)$,
\item the edges $s'z_3$ and $s'z_4$, because $\ell_1$ and $\ell_2$ are neighbors of $s'$, and
\item the edge $z_3z_4$, because $P$ has an edge between $U_3$ and $U_4$.
\end{itemize}
In addition, every $t\in S\setminus\{s,s'\}$ is adjacent in $M$ to $z_3$ or to $z_4$, because $t$ has a neighbor in
$C$. Hence, $\mathsf{M}$ has the two vertices $z_3$ and $z_4$ and at least $5+(k-2)$
edges. So, $f(\mathsf{M})\geq 5+(k-2)-4=k-1$, and \cref{densitytwo:lem:Fge2transfer} gives
$f(\mathsf{Y})\geq k$.
\end{proof}

\begin{lemma}\label{densitytwo:lem:Fge2nonchordal}
Every graph in $\Fge{2}$ that is not chordal is isomorphic to the octahedron $K_{2,2,2}$.
\end{lemma}

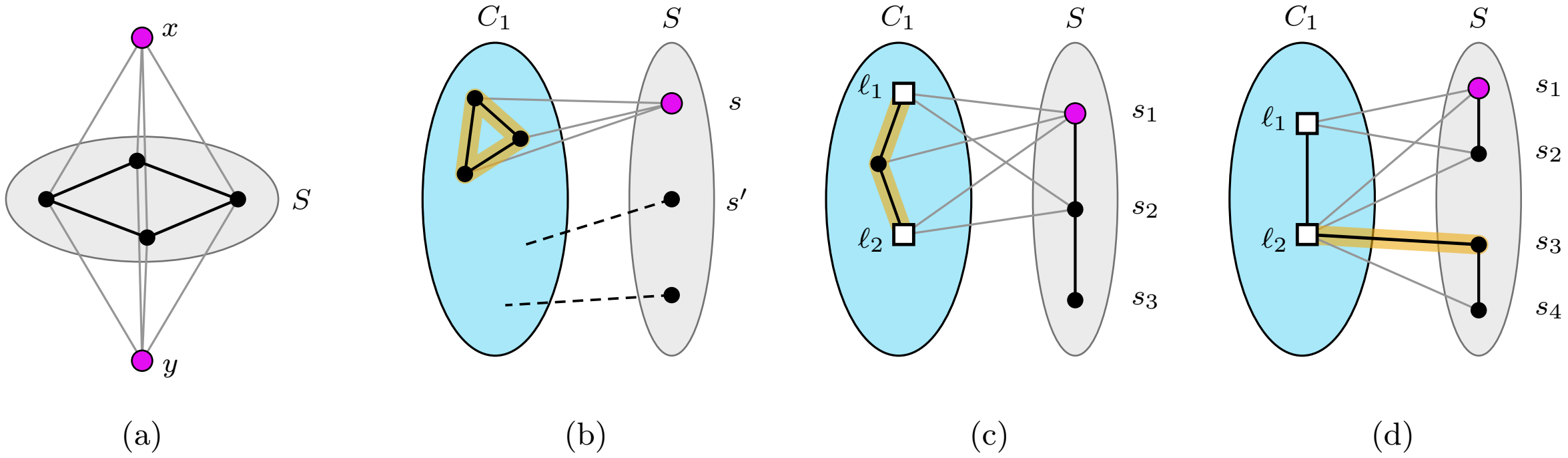
\begin{figure}[!htb]
\centering
\begin{tikzpicture}
\begin{scope}
 \draw[greg set] (0,0) ellipse (1.35cm and 0.62cm);
 \coordinate (s1) at (-0.95,0); \coordinate (s2) at (-0.05,0.38); \coordinate (s3) at (0.95,0); \coordinate (s4) at (0.05,-0.38);
 \coordinate (x) at (0,1.6); \coordinate (y) at (0,-1.6);
 \draw[ge gray] (x)--(s1) (x)--(s2) (x)--(s3) (x)--(s4) (y)--(s1) (y)--(s2) (y)--(s3) (y)--(s4);
 \draw[ge] (s1)--(s2)--(s3)--(s4)--cycle;
 \foreach \n in {s1,s2,s3,s4} \node[gv] at (\n) {};
 \node[gv ann] at (x) {}; \node[gv ann] at (y) {};
 \node[flabel] at (0.28,1.68) {$x$}; \node[flabel] at (0.28,-1.68) {$y$}; \node[flabel] at (1.58,0) {$S$};
 \node[fpanel] at (0,-2.35) {(a)};
\end{scope}
\begin{scope}[xshift=3.5cm]
 \draw[greg light] (0,0) ellipse (0.72cm and 1.55cm);
 \draw[greg set] (1.75,0) ellipse (0.42cm and 1.55cm);
 \coordinate (s) at (1.75,0.95); \coordinate (sp) at (1.75,0.0); \coordinate (t) at (1.75,-0.95);
 \coordinate (z1) at (-0.2,1.0); \coordinate (z2) at (0.25,0.6); \coordinate (z3) at (-0.3,0.25);
 \draw[ge gray] (s)--(z1) (s)--(z2) (s)--(z3);
 \draw[ge mark] (z1)--(z2)--(z3)--cycle;
 \draw[ge] (z1)--(z2)--(z3)--cycle;
 \draw[ge opt] (sp)--(0.3,-0.45) (t)--(0.1,-1.05);
 \foreach \n in {z1,z2,z3,sp,t} \node[gv] at (\n) {};
 \node[gv ann] at (s) {};
 \node[flabel] at (2.38,0.95) {$s$}; \node[flabel] at (2.4,0) {$s'$};
 \node[flabel] at (0,1.8) {$C_1$}; \node[flabel] at (1.75,1.8) {$S$};
 \node[fpanel] at (0.9,-2.35) {(b)};
\end{scope}
\begin{scope}[xshift=7.5cm]
 \draw[greg light] (0,0) ellipse (0.72cm and 1.55cm);
 \draw[greg set] (1.75,0) ellipse (0.42cm and 1.55cm);
 \coordinate (s1) at (1.75,0.85); \coordinate (s2) at (1.75,-0.1); \coordinate (s3) at (1.75,-1.0);
 \coordinate (l1) at (0.05,1.05); \coordinate (m) at (-0.2,0.35); \coordinate (l2) at (0.05,-0.35);
 \draw[ge gray] (s1)--(l1) (s1)--(m) (s1)--(l2) (s2)--(l1) (s2)--(l2);
 \draw[ge mark] (l1)--(m)--(l2);
 \draw[ge] (l1)--(m)--(l2) (s1)--(s2)--(s3);
 \foreach \n in {m,s2,s3} \node[gv] at (\n) {};
 \node[gv ann] at (s1) {}; \node[gv set] at (l1) {}; \node[gv set] at (l2) {};
 \node[flabel] at (-0.27,1.12) {$\ell_1$}; \node[flabel] at (-0.27,-0.4) {$\ell_2$};
 \node[flabel] at (2.45,0.85) {$s_1$}; \node[flabel] at (2.45,-0.1) {$s_2$}; \node[flabel] at (2.45,-1.0) {$s_3$};
 \node[flabel] at (0,1.8) {$C_1$}; \node[flabel] at (1.75,1.8) {$S$};
 \node[fpanel] at (0.9,-2.35) {(c)};
\end{scope}
\begin{scope}[xshift=11.5cm]
 \draw[greg light] (0,0) ellipse (0.72cm and 1.55cm);
 \draw[greg set] (1.75,0) ellipse (0.42cm and 1.55cm);
 \coordinate (s1) at (1.75,1.1); \coordinate (s2) at (1.75,0.45); \coordinate (s3) at (1.75,-0.45); \coordinate (s4) at (1.75,-1.1);
 \coordinate (l1) at (0.05,0.75); \coordinate (l2) at (0.05,-0.35);
 \draw[ge gray] (s1)--(l1) (s2)--(l1) (s1)--(l2) (s2)--(l2);
 \draw[ge hl] (s3)--(l2);
 \draw[ge gray] (s4)--(l2);
 \draw[ge] (l1)--(l2) (s1)--(s2) (s3)--(s4);
 \foreach \n in {s2,s4} \node[gv] at (\n) {};
 \node[gv] at (s3) {};
 \node[gv ann] at (s1) {}; \node[gv set] at (l1) {}; \node[gv set] at (l2) {};
 \node[flabel] at (-0.27,0.8) {$\ell_1$}; \node[flabel] at (-0.27,-0.4) {$\ell_2$};
 \node[flabel] at (2.45,1.1) {$s_1$}; \node[flabel] at (2.45,0.45) {$s_2$}; \node[flabel] at (2.45,-0.45) {$s_3$}; \node[flabel] at (2.45,-1.1) {$s_4$};
 \node[flabel] at (0,1.8) {$C_1$}; \node[flabel] at (1.75,1.8) {$S$};
 \node[fpanel] at (0.9,-2.35) {(d)};
\end{scope}
\end{tikzpicture}
\caption{The cases in the proof of \cref{densitytwo:lem:Fge2nonchordal}. The set $S$ is the gray region. (a) Case~1 with
$Y_1=\{x\}$ and $Y_2=\{y\}$: the graph $G[S]$ is a cycle with four vertices, and $G$ is the octahedron. (b) Case~2a: the vertex $s$
(magenta) has no neighbor in $S$, and its neighbors in the component $C_1$ (light blue region) contain a cycle (gold band). (c) Case~2b with
$G[S]\cong P_3$, where $J$ is a forest: the leaves $\ell_1$ and $\ell_2$ (squares) of a component of $J$ (gold band) are adjacent to
$s_1$ and to $s_2$. (d) Case~2b with $G[S]\cong2\cdot K_2$ and $Y_1=\{\ell_1,\ell_2\}$: the edge $s_3\ell_2$ (gold band) lies in fewer
than two triangles, because $s_4$ is the only neighbor of $s_3$ in $S$.}
\label{densitytwo:fig-nonchordal}
\end{figure}

\begin{proof}
Let $G\in\Fge{2}$ be a graph that is not chordal. By \ref{densitytwo:C1}, $G$ has a minimal
separator $S$ that is not a clique. Let $k=|S|$. As $S$ is not a clique, $k\geq 2$. By
\ref{densitytwo:C1}, $G-S$ has two full connected components $C_1$ and $C_2$. We set $Y_1=C_1$ and
$Y_2=V(G)\setminus(S\cup C_1)$, so $C_2\subseteq Y_2$. Both $(S,Y_1)$ and $(S,Y_2)$ are
splits of $G$, and, for every $i\in[2]$, the set $Y_i$ contains the full connected component
$C_i$. By \cref{densitytwo:lem:Fge2basic}, $f(G)=0$. So, \cref{densitytwo:lem:Fge2balance} gives
\begin{equation}\label{densitytwo:eq:Fge2balance}
f(\mathsf{Y}_1)+f(\mathsf{Y}_2)=2k-e(S).
\end{equation}
We distinguish two cases; see \cref{densitytwo:fig-nonchordal}. In Case~1, we prove that $G$ is the octahedron. We prove that Case~2 is
impossible.

\medskip\noindent\emph{Case 1: $|Y_1|=1$ or $|Y_2|=1$.} We may assume without loss of generality that $|Y_1|=1$ (if $|Y_2|=1$, then $Y_2=C_2$,
so we exchange the labels on $Y_1,Y_2$ and $C_1,C_2$), say $Y_1=C_1=\{x\}$. As $C_1$ is a full connected
component of $G-S$, we have $N(x)=S$. So,
$\mathsf{Y}_1$ has the vertex $x$ and $k$ edges, and $f(\mathsf{Y}_1)=k-2$. By
\cref{densitytwo:lem:Fge2basic}.\textit{i}, for every $s\in S$, the vertices $x$ and $s$ have at least two common neighbors. These
vertices belong to $N(x)=S$. So, every vertex of $G[S]$ has degree at least two in $G[S]$, and therefore $k\geq 3$ and $e(S)\geq k$.

Suppose that $|Y_2|\geq 2$. By \cref{densitytwo:lem:Fge2reductions}.\textit{ii}, $f(\mathsf{Y}_2)\geq k-1$. So,
\eqref{densitytwo:eq:Fge2balance} gives $e(S)\leq 2k-(k-2)-(k-1)=3$. As $3\leq k\leq e(S)$, we have $k=e(S)=3$. Hence, $G[S]$ is a
triangle and $S$ is a clique, a contradiction.

So, $|Y_2|=1$. Let $Y_2=\{y\}$. As $C_2$ is full, $N(y)=S$ and $f(\mathsf{Y}_2)=k-2$. So,
\eqref{densitytwo:eq:Fge2balance} gives $e(S)=2k-2(k-2)=4$, and therefore
$k\leq e(S)=4$. A graph on three vertices has at most three edges, so $k=4$. The graph $G[S]$ has four vertices and four edges, and
each of its vertices has degree at least two. So, each of its vertices has degree exactly two, and $G[S]$ is a cycle with four vertices.
Hence, $V(G)=S\cup\{x,y\}$, the vertices $x$ and $y$ are not adjacent, each of them is adjacent to all
vertices of $S$, and $G[S]\cong C_4$. This means that $G\cong K_{2,2,2}$.

\medskip\noindent\emph{Case 2: $|Y_1|\geq 2$ and $|Y_2|\geq 2$.} We apply
\cref{densitytwo:lem:Fge2reductions}.\textit{ii} to both splits. By
\eqref{densitytwo:eq:Fge2balance}, we have $2k-e(S)\geq 2(k-1)$, that is, $e(S)\leq 2$. If $G[S]$ has no
isolated vertex, then every vertex of $G[S]$ is an endpoint of one of these at most two edges. As $G[S]$ is not
complete, $G[S]$ is then either a path $P_3$ (with $k=3$) or a perfect matching
$2\cdot K_2$ (with $k=4$). So, one of the following two subcases holds.

\emph{Case 2a: $G[S]$ has an isolated vertex $s$.} We apply
\cref{densitytwo:lem:Fge2reductions}.\textit{iii} to both splits, and we obtain $f(\mathsf{Y}_1)\geq k$ and
$f(\mathsf{Y}_2)\geq k$. So, \eqref{densitytwo:eq:Fge2balance} gives $e(S)\leq 0$, that is, $S$ is an
independent set of $G$. As $N_S(s)=\emptyset$, \cref{densitytwo:lem:Fge2local} implies that every vertex of the graph
$G[N_{C_1}(s)]$ has degree at least two in this graph. The graph $G[N_{C_1}(s)]$ is non-empty, because $C_1$ is full. So, it
contains a cycle. Let $s'\in S\setminus\{s\}$. As $S$ is independent, $ss'\notin E(G)$, and no vertex of $S\setminus\{s,s'\}$
is adjacent to $s'$. So, \cref{densitytwo:lem:Fge2K4}.\textit{i} with $q=k-2$ gives
$f(\mathsf{Y}_1)\geq k+1$. Hence, $f(\mathsf{Y}_1)+f(\mathsf{Y}_2)\geq 2k+1>2k-e(S)$, which contradicts
\eqref{densitytwo:eq:Fge2balance}.

\emph{Case 2b: $G[S]$ is isomorphic to $P_3$ or to $2\cdot K_2$.} We have $e(S)=2$, so
\eqref{densitytwo:eq:Fge2balance} gives $f(\mathsf{Y}_1)+f(\mathsf{Y}_2)=2(k-1)$. As $f(\mathsf{Y}_1)\geq k-1$ and
$f(\mathsf{Y}_2)\geq k-1$, we have
$f(\mathsf{Y}_1)=f(\mathsf{Y}_2)=k-1$. We name the vertices of $S$ such that the edges of $G[S]$ are
$s_1s_2$ and $s_2s_3$ if $G[S]\cong P_3$, and $s_1s_2$ and $s_3s_4$ if
$G[S]\cong 2\cdot K_2$. In both cases, $N_S(s_1)=\{s_2\}$, $s_1s_3\notin E(G)$, and every
$t\in S\setminus\{s_1,s_2\}$ has exactly one neighbor in $S$.

Let $J=G[N_{C_1}(s_1)]$. The graph $J$ is non-empty, because $C_1$ is full. By \cref{densitytwo:lem:Fge2local}, every vertex of
$J$ has at least two neighbors in $V(J)\cup\{s_2\}$. So, every vertex of $J$ has degree at least one in $J$, and every vertex of $J$ that is
not adjacent to $s_2$ has degree at least two in $J$.
\begin{itemize}
\item Suppose that $J$ contains a cycle. We apply \cref{densitytwo:lem:Fge2K4}.\textit{i} with $s=s_1$
and $s'=s_3$, which is possible because $s_1s_3\notin E(G)$. If $G[S]\cong P_3$, then
$S\setminus\{s_1,s_3\}=\{s_2\}$ and $s_2s_3\in E(G)$, so $q=0$ and
$f(\mathsf{Y}_1)\geq 3=k$. If $G[S]\cong 2\cdot K_2$, then $S\setminus\{s_1,s_3\}=\{s_2,s_4\}$,
where $s_2s_3\notin E(G)$ and $s_4s_3\in E(G)$, so $q=1$ and $f(\mathsf{Y}_1)\geq 4=k$. In both cases, this
contradicts $f(\mathsf{Y}_1)=k-1$.
\item Suppose that $J$ is a forest. As $J$ has no isolated vertex, each of its connected components has at least two
vertices. So, some connected component of $J$ is a
tree with two different leaves $\ell_1$ and $\ell_2$, which are joined by a path in $J$. As
$\ell_1$ and $\ell_2$ have degree one in $J$, both are adjacent to $s_2$. If
$Y_1\neq\{\ell_1,\ell_2\}$, then \cref{densitytwo:lem:Fge2K4}.\textit{ii} with $s=s_1$ and
$s'=s_2$ gives $f(\mathsf{Y}_1)\geq k$, a contradiction.

So, $Y_1=\{\ell_1,\ell_2\}$. The path that joins $\ell_1$ and $\ell_2$ in $J$ is the edge $\ell_1\ell_2$, and both $\ell_1$ and
$\ell_2$ are adjacent to $s_1$ and to $s_2$. Hence, $\mathsf{Y}_1$ has the two vertices
$\ell_1$ and $\ell_2$, and its edges are $\ell_1\ell_2$, the four edges between
$\{\ell_1,\ell_2\}$ and $\{s_1,s_2\}$, and the edges between $Y_1$ and
$S\setminus\{s_1,s_2\}$. Each of the $k-2$ vertices of $S\setminus\{s_1,s_2\}$ has a neighbor in the full connected component
$C_1=Y_1$. Therefore,
\[
f(\mathsf{Y}_1)=5+\sum_{t\in S\setminus\{s_1,s_2\}}|N_{Y_1}(t)|-4\;\geq\; 1+(k-2)=k-1.
\]
As $f(\mathsf{Y}_1)=k-1$, every $t\in S\setminus\{s_1,s_2\}$ has exactly one
neighbor in $Y_1$. As $k\geq 3$, there is such a vertex $t$. Let $\ell$ be the neighbor of $t$ in $Y_1$. The common neighbors of
$t$ and $\ell$ do not belong to $Y_1$, and $N(\ell)\subseteq S\cup Y_1$. So, they belong to $N_S(t)$, which has only one element. This
contradicts \cref{densitytwo:lem:Fge2basic}.\textit{i}.
\end{itemize}
So, Case~2 is impossible. Case~1 gives $G\cong K_{2,2,2}$.
\end{proof}

\subsection{The chordal graphs}

This subsection proves that every chordal graph in $\Fge2$ is isomorphic to one of the graphs $F_1,F_3,F_4,\dots,F_{20}$ of
\cref{densitytwo:fig_Fge2all} (\cref{densitytwo:lem:Fge2chordal}). The proof uses the clique trees of the blocks of the graph. If $G\in\Fge2$ is not isomorphic to $K_5$, then every edge of $G$ lies in at least two
triangles and $G$ has no subgraph isomorphic to $K_5$, by \cref{densitytwo:lem:Fge2basic}. The next lemma describes the clique trees of the
chordal graphs with these two properties.

\begin{lemma}\label{densitytwo:lem:Fge2tree}
Let $H$ be a connected chordal graph that has at least one edge and no subgraph
isomorphic to $K_5$, such that every edge of $H$ lies in at least two triangles. Let $T$ be a
clique tree of $H$. Let $t_3$ be the number of nodes of $T$ with three vertices, which we call \emph{triangle nodes}, let $t_4$ be the
number of nodes of $T$ with four vertices, which we call \emph{$K_4$-nodes}, and let $m_1$ be the number of edges $j$ of $T$ with
$|S_j|=1$. Then
\begin{enumerate}[label=\textit{\roman*.}]
\item every maximal clique of $H$ has three or four vertices, so $T$ has $t_3+t_4$
nodes,
\item if $T$ has at least two nodes, then every leaf $Q$ of $T$ is a $K_4$-node, and every
vertex of $Q$ that does not belong to the neighbor of $Q$ in $T$ belongs to no node of $T$
other than $Q$,
\item if $Q$ is a triangle node of $T$, then, for every two distinct vertices $a,b\in Q$, some
neighbor $Q'$ of $Q$ in $T$ satisfies $Q\cap Q'=\{a,b\}$; in particular, $Q$ has at
least three neighbors in $T$, and
\item $f(H)=t_4-3-m_1$.
\end{enumerate}
\end{lemma}

\begin{proof}
\textit{i.} As $H$ is connected and has an edge, every vertex of $H$ is an endpoint of an edge, so
every maximal clique has at least two vertices. As every edge lies in a triangle, every
maximal clique has at least three vertices. As $H$ has no subgraph isomorphic to
$K_5$, every maximal clique has at most four vertices.

\textit{ii.} Let $Q$ be a leaf of $T$, let $Q'$ be its neighbor in $T$, and let
$u\in Q\setminus Q'$. The subtree $T_u$ contains $Q$ but not $Q'$, and $Q'$ is the only
neighbor of $Q$. So, $Q$ is the only node of $T_u$. Every edge that is incident to $u$ is contained in
a maximal clique that contains $u$, by \ref{densitytwo:T1}, and this clique is $Q$. So,
$N(u)\subseteq Q\setminus\{u\}$. As $Q$ is a clique, $N(u)=Q\setminus\{u\}$. The vertex $u$ is an endpoint of an edge, and this edge
lies in two triangles, so $u$ has degree
at least three. Hence, $|Q|=4$.

\textit{iii.} Let $Q=\{a,b,c\}$. The edge $ab$ lies in a second triangle $abw$, where
$w\neq c$, and this triangle is contained in a maximal clique $Q''$. As $w\notin Q$, we have $Q''\neq Q$.
The subtree $T_a\cap T_b$ contains $Q$ and $Q''$, so it contains the neighbor $Q'$ of
$Q$ on the path of $T$ from $Q$ to $Q''$. Hence, $\{a,b\}\subseteq Q\cap Q'$. As $Q$ and $Q'$ are different maximal cliques,
$Q\cap Q'$ is a proper subset of $Q$. So, $Q\cap Q'=\{a,b\}$. The three pairs of vertices of $Q$ give three different neighbors
of $Q$.

\textit{iv.} By \cref{densitytwo:lem:Fge2count}, we have $f(H)=\sum_ih(|Q_i|)-\sum_jh(|S_j|)$. Every separator has one, two, or
three vertices, because
it is non-empty by \ref{densitytwo:T2} and it is a proper subset of a clique with at most four vertices.
We have $h(3)=-3$, $h(4)=-2$, $-h(1)=2$, and $-h(2)=-h(3)=3$. The tree $T$ has $t_3+t_4-1$ edges, and $m_1$ of them have a separator with
one vertex. So,
\[
f(H)=-3t_3-2t_4+3(t_3+t_4-1)-m_1=t_4-3-m_1.
\]
\end{proof}

\begin{lemma}\label{densitytwo:lem:Fge2cut}
Let $G\in\Fge{2}$.
\begin{enumerate}[label=\textit{\roman*.}]
\item If $v$ is a cut vertex of $G$, then $G-v$ has exactly two connected components, and
$f(G[Y\cup\{v\}])=-1$ for each connected component $Y$ of $G-v$.
\item $G$ has at most one cut vertex.
\end{enumerate}
\end{lemma}

\begin{figure}[!h]
\centering
\begin{tikzpicture}
\draw[greg out,rounded corners=7pt] (1.15,-0.72) rectangle (4.85,1.12);
\draw[greg light] (0,0) circle (0.55cm); \draw[greg light] (3,0) circle (0.55cm); \draw[greg light] (6.15,0) circle (0.75cm);
\coordinate (w) at (1.5,0); \coordinate (v) at (4.5,0);
\foreach \y in {-0.25,0,0.25} { \draw[ge] (w) -- (0.15,\y) (w) -- (2.8,\y) (v) -- (3.2,\y) (v) -- (5.85,\y);
 \foreach \x in {0.15,2.8,3.2,5.85} \node[gv gray] at (\x,\y) {}; }
\draw[ge opt] (w) to[out=60,in=120] (v);
\node[gv ann] at (w) {}; \node[gv ann] at (v) {};
\node[flabel] at (1.5,-0.32) {$w$}; \node[flabel] at (4.5,-0.32) {$v$};
\node[flabel] at (0,0.8) {$Z$}; \node[flabel] at (6.15,1.0) {$Y'$}; \node[flabel] at (3,1.36) {$W$};
\draw[line width=0.6pt,decorate,decoration={calligraphic brace,amplitude=2mm,mirror}] (-0.55,-0.88) -- (3.6,-0.88) node[midway,below=2.5mm,flabel] {$Y$};
\end{tikzpicture}
\caption{The proof of \cref{densitytwo:lem:Fge2cut}.\textit{ii}: a graph $G$ with two cut vertices $v$ and $w$ (magenta). The set $Y$ contains $Z$,
the vertex $w$, and all vertices between $w$ and $v$. The set $W=(Y\setminus Z)\cup\{v\}$ has a dashed outline. The edge $vw$ (dashed) does not have to exist.}
\label{densitytwo:fig-components}
\end{figure}
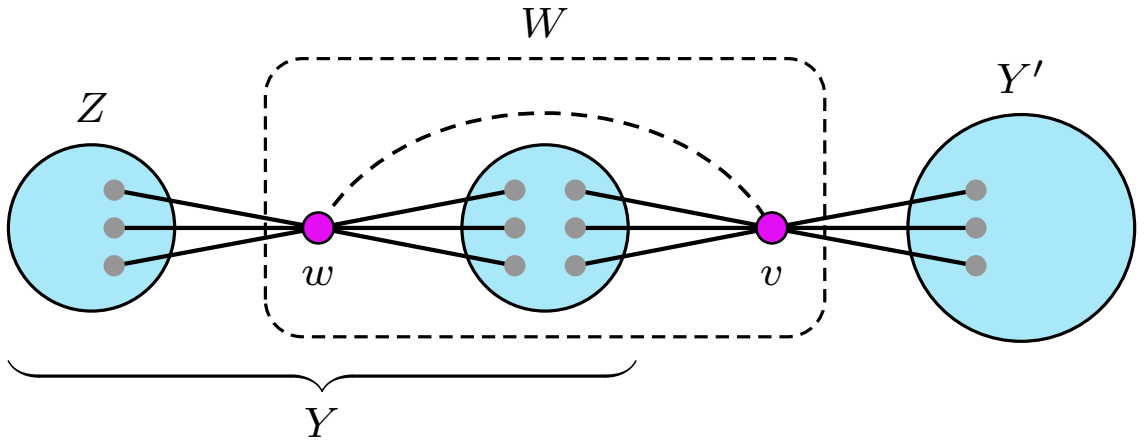

\begin{proof}
By \cref{densitytwo:lem:Fge2basic}, $G$ is connected and $f(G)=0$.

\textit{i.} As $v$ is a cut vertex, $G-v$ has at least two connected
components. Let $Y$ be a non-empty union of connected components of $G-v$ such that the set
$Y'=V(G)\setminus(Y\cup\{v\})$ is non-empty. The pair $(\{v\},Y)$ is a split of $G$.
By \cref{densitytwo:lem:Fge2balance} with $S=\{v\}$, we have $f(\mathsf{Y})+f(\mathsf{Y}')=2$. By
\cref{densitytwo:lem:Fge2reductions}.\textit{i}, $f(\mathsf{Y})\geq1$ and $f(\mathsf{Y}')\geq1$. So, $f(\mathsf{Y})=1$ for
every such set $Y$.

Suppose that $G-v$ has three connected components $Y_1$, $Y_2$, and $Y_3$. As no edge
joins $Y_1$ to $Y_2$, the semigraph of the split $(\{v\},Y_1\cup Y_2)$ is the sum
$\mathsf{Y}_1+\mathsf{Y}_2$, and $f(\mathsf{Y}_1+\mathsf{Y}_2)=f(\mathsf{Y}_1)+f(\mathsf{Y}_2)=2$. This is
impossible, because the value is one for every such split. So, $G-v$ has exactly two connected components. For each of them, we
have $G[Y\cup\{v\}]=G[\{v\}]+\mathsf{Y}$, and therefore
$f(G[Y\cup\{v\}])=f(G[\{v\}])+f(\mathsf{Y})=-2+1=-1$.

\textit{ii.} Suppose that $v$ and $w$ are distinct cut vertices of $G$. By part~\textit{i} of \cref{densitytwo:lem:Fge2cut},
each of $G-v$ and $G-w$ has exactly two connected components. Let $Y$ be the connected
component of $G-v$ that contains $w$, let $Y'$ be the other component of $G-v$, and let $Z$ be the
connected component of $G-w$ that does not contain $v$; see~\cref{densitytwo:fig-components}. The set $Y'\cup\{v\}$ is connected and
does not contain $w$, so it is contained in the component of $G-w$ that contains $v$. Hence, $Z\subseteq Y$. Let
$W=V(G)\setminus(Y'\cup Z)=(Y\setminus Z)\cup\{v\}$. The set $W$ contains $v$ and $w$, and it induces a connected subgraph of $G$. %
The reason is that a path of $G$ between two vertices of $W$ cannot contain a vertex of $Z$ or of $Y'$: it would contain $w$ twice or
$v$ twice.

We contract $W$ into $v$ in
$G[Y\cup\{v\}]$. As $w\in W\setminus\{v\}$, at least one edge is contracted, and we obtain a $\{v\}$-reduction $M$ of
$G[Y\cup\{v\}]$. As $w$ is the only vertex outside $Z$ with neighbors in $Z$, the
graph $M$ is isomorphic to $G[Z\cup\{w\}]$, by an isomorphism that maps $v$ to $w$. By
part~\textit{i} of \cref{densitytwo:lem:Fge2cut}, applied to $w$, we have $f(M)=-1$. So,
$f(\mathsf{M})=f(M)-f(G[\{v\}])=f(M)+2=1$, and \cref{densitytwo:lem:Fge2transfer} gives $f(\mathsf{Y})\geq 2$.
But part~\textit{i} of \cref{densitytwo:lem:Fge2cut}, applied to $v$, gives
$f(\mathsf{Y})=f(G[Y\cup\{v\}])-f(G[\{v\}])=-1+2=1$, a contradiction.
\end{proof}

\begin{lemma}\label{densitytwo:lem:Fge2bound}
Let $H$ be a $2$-connected chordal graph with no subgraph isomorphic to $K_5$, in which
every edge lies in at least two triangles, and with $f(H)\geq -1$. Let $T$ be a clique tree of $H$. Then
\begin{enumerate}[label=\textit{\roman*.}]
\item every separator of $T$ has two or three vertices,
\item the number of $K_4$-nodes of $T$ is $f(H)+3$, the number of triangle nodes of $T$ is at most $f(H)+1$, and
\item $n(H)\leq 3f(H)+9$.
\end{enumerate}
\end{lemma}

\begin{proof}
Let $t_3$, $t_4$, and $m_1$ be as in
\cref{densitytwo:lem:Fge2tree}. The graph $H$ is not complete, because $H$ has no subgraph isomorphic to $K_5$, $f(K_p)=h(p)\leq -2$ for
every $p\in[4]$, and $f(H)\geq -1$. So, $T$ has at least two
nodes.

\textit{i.} As $H$ is $2$-connected, every separator has at least two vertices, by \ref{densitytwo:T2}. Every separator is a proper
subset of a node, and every node has at most four vertices, so every separator has at most three vertices.

\textit{ii.} By part~\textit{i}, we have $m_1=0$, and
\cref{densitytwo:lem:Fge2tree}.\textit{iv} gives $t_4=f(H)+3$. By
\cref{densitytwo:lem:Fge2tree}.\textit{ii}, every leaf of $T$ is a $K_4$-node, so $T$ has at most
$t_4$ leaves. By \cref{densitytwo:lem:Fge2tree}.\textit{iii}, every triangle node has degree at
least three in $T$, so $T$ has at least $2+t_3$ leaves, by \ref{densitytwo:T3}. Hence,
$t_3\leq t_4-2=f(H)+1$.

\textit{iii.} The tree $T$ has $t_3+t_4$ nodes (\cref{densitytwo:lem:Fge2tree}.\textit{i}) and $t_3+t_4-1$ edges. So,
\cref{densitytwo:lem:Fge2count} gives
\[
n(H)=\sum_i|Q_i|-\sum_j|S_j|\leq 4t_4+3t_3-2(t_3+t_4-1)
=2t_4+t_3+2\leq 3t_4=3f(H)+9.
\]
\end{proof}

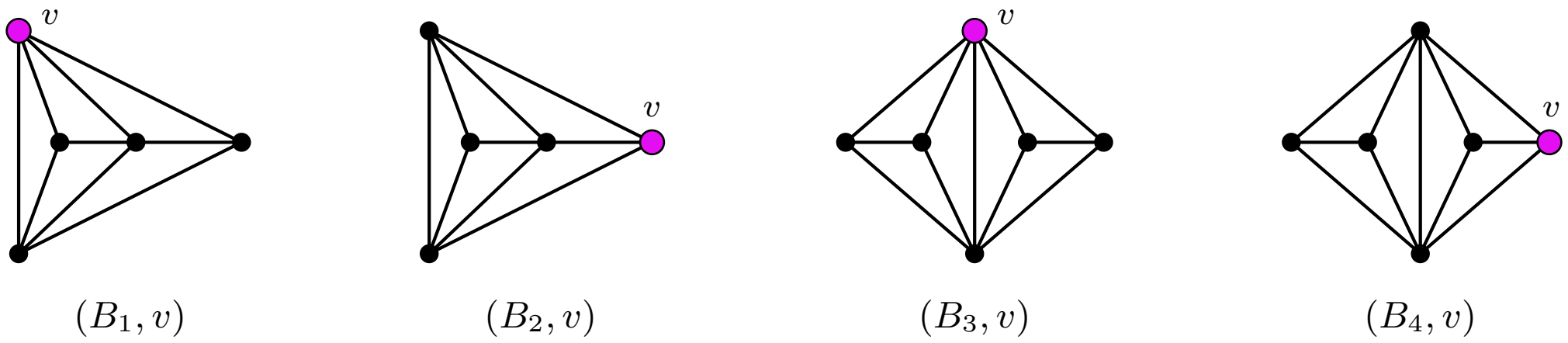
\begin{figure}[!htb]
\centering
\begin{tikzpicture}
\newcommand{\fivepos}{%
 \coordinate (c1) at (-0.95,0.95); \coordinate (c2) at (-0.95,-0.95); \coordinate (u2) at (0.95,0);
 \coordinate (c3) at (0.05,0); \coordinate (u1) at (-0.6,0);
 \draw[ge] (c1)--(c2)--(c3)--cycle (u1)--(c1) (u1)--(c2) (u1)--(c3) (u2)--(c1) (u2)--(c2) (u2)--(c3);
 \foreach \n in {c1,c2,c3,u1,u2} \node[gv] at (\n) {};}
\newcommand{\sixpos}{%
 \coordinate (c1) at (0,0.95); \coordinate (c2) at (0,-0.95);
 \coordinate (a1) at (-0.45,0); \coordinate (a2) at (-1.1,0); \coordinate (b1) at (0.45,0); \coordinate (b2) at (1.1,0);
 \draw[ge] (c1)--(c2) (c1)--(a1)--(c2)--(a2)--(c1) (a1)--(a2) (c1)--(b1)--(c2)--(b2)--(c1) (b1)--(b2);
 \foreach \n in {c1,c2,a1,a2,b1,b2} \node[gv] at (\n) {};}
\begin{scope}
 \fivepos \node[gv ann] at (c1) {}; \node[flabel] at (-0.68,1.07) {$v$}; \node[fpanel] at (0,-1.5) {$(B_1,v)$};
\end{scope}
\begin{scope}[xshift=3.5cm]
 \fivepos \node[gv ann] at (u2) {}; \node[flabel] at (0.95,0.28) {$v$}; \node[fpanel] at (0,-1.5) {$(B_2,v)$};
\end{scope}
\begin{scope}[xshift=7.2cm]
 \sixpos \node[gv ann] at (c1) {}; \node[flabel] at (0.27,1.07) {$v$}; \node[fpanel] at (0,-1.5) {$(B_3,v)$};
\end{scope}
\begin{scope}[xshift=11cm]
 \sixpos \node[gv ann] at (b2) {}; \node[flabel] at (1.12,0.28) {$v$}; \node[fpanel] at (0,-1.5) {$(B_4,v)$};
\end{scope}
\end{tikzpicture}
\caption{The four rooted graphs $(B_1,v)$, $(B_2,v)$, $(B_3,v)$, and $(B_4,v)$. The root $v$ is magenta. We have $B_1=B_2=K_5-K_2$ and
$B_3=B_4=K_2\vee(2\cdot K_2)$. The clique tree of each graph has two nodes, and each node has four vertices. In $B_1$ and in $B_3$, the root
belongs to the separator of the clique tree, and its degree is four and five, respectively. In $B_2$ and in $B_4$, the root does not belong to
the separator, and its degree is three.}
\label{densitytwo:fig-rooted}
\end{figure}

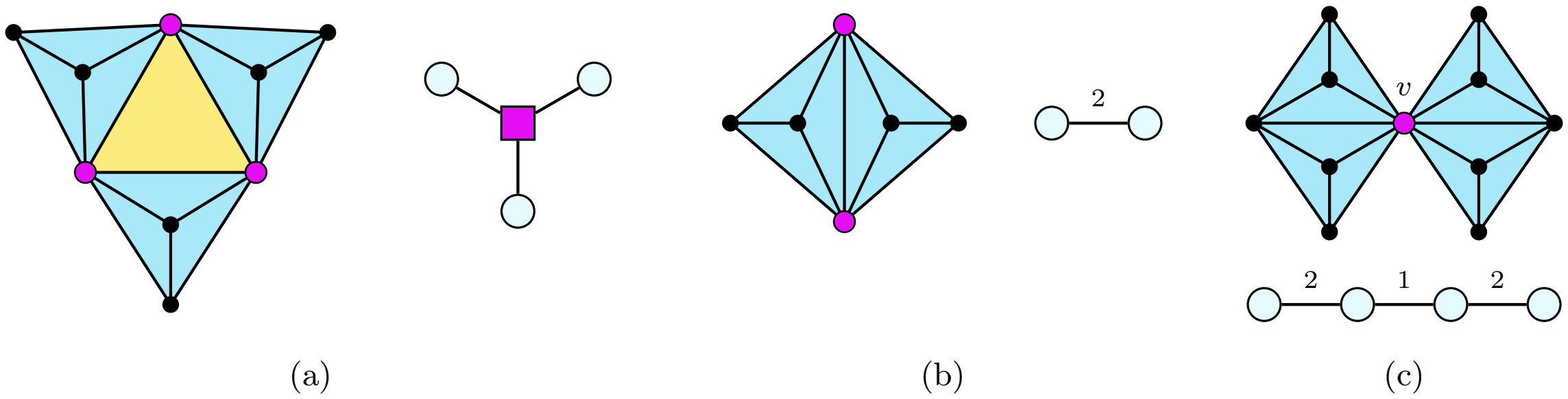
\begin{figure}[!htb]
\centering
\begin{tikzpicture}
\begin{scope}
 \coordinate (x) at (90:0.95); \coordinate (y) at (210:0.95); \coordinate (z) at (330:0.95);
 \fill[figYellow] (x)--(y)--(z)--cycle;
 \foreach \r/\p/\q/\n in {150/x/y/a,30/x/z/b,270/y/z/c}{
  \coordinate (o\n) at (\r:1.75); \coordinate (i\n) at (\r:0.98);
  \fill[figCellLight] (\p)--(o\n)--(\q)--cycle;
  \draw[ge] (\p)--(o\n)--(\q) (\p)--(i\n)--(\q) (o\n)--(i\n);
 }
 \draw[ge] (x)--(y)--(z)--cycle;
 \foreach \n in {a,b,c} {\node[gv] at (o\n) {}; \node[gv] at (i\n) {};}
 \foreach \n in {x,y,z} \node[gv ann] at (\n) {};
 \begin{scope}[xshift=3.35cm,yshift=0cm]
  \node[tadh] (t) at (0,0) {};
  \foreach \r in {150,30,270} {\node[tnd] (n\r) at (\r:0.85) {}; \draw[ge] (t)--(n\r);}
 \end{scope}
 \node[fpanel] at (1.35,-2.45) {(a)};
\end{scope}
\begin{scope}[xshift=6.5cm]
 \coordinate (u) at (0,0.95); \coordinate (v) at (0,-0.95);
 \coordinate (a1) at (-0.45,0); \coordinate (a2) at (-1.1,0); \coordinate (b1) at (0.45,0); \coordinate (b2) at (1.1,0);
 \fill[figCellLight] (u)--(a2)--(v)--cycle (u)--(b2)--(v)--cycle;
 \draw[ge] (u)--(v) (u)--(a1)--(v)--(a2)--(u) (a1)--(a2) (u)--(b1)--(v)--(b2)--(u) (b1)--(b2);
 \foreach \n in {a1,a2,b1,b2} \node[gv] at (\n) {};
 \foreach \n in {u,v} \node[gv ann] at (\n) {};
 \begin{scope}[xshift=2.0cm]
  \node[tnd] (l) at (0,0) {}; \node[tnd] (r) at (0.9,0) {}; \draw[ge] (l)--(r); \node[fsmall] at (0.45,0.24) {$2$};
 \end{scope}
 \node[fpanel] at (0.95,-2.45) {(b)};
\end{scope}
\begin{scope}[xshift=11.9cm]
 \coordinate (c) at (0,0);
 \foreach \s/\n in {-1/l,1/r}{
  \coordinate (w\n) at ({\s*1.45},0);
  \coordinate (p\n) at ({\s*0.72},0.42); \coordinate (q\n) at ({\s*0.72},1.05);
  \coordinate (s\n) at ({\s*0.72},-0.42); \coordinate (t\n) at ({\s*0.72},-1.05);
  \fill[figCellLight] (c)--(q\n)--(w\n)--cycle (c)--(t\n)--(w\n)--cycle;
  \draw[ge] (c)--(w\n) (c)--(p\n)--(w\n)--(q\n)--(c) (p\n)--(q\n) (c)--(s\n)--(w\n)--(t\n)--(c) (s\n)--(t\n);
  \foreach \m in {w,p,q,s,t} \node[gv] at (\m\n) {};
 }
 \node[gv ann] at (c) {}; \node[flabel] at (0,0.33) {$v$};
 \begin{scope}[yshift=-1.75cm]
  \foreach \x/\n in {-1.35/1,-0.45/2,0.45/3,1.35/4} \node[tnd] (k\n) at (\x,0) {};
  \draw[ge] (k1)--(k2)--(k3)--(k4);
  \node[fsmall] at (-0.9,0.24) {$2$}; \node[fsmall] at (0,0.24) {$1$}; \node[fsmall] at (0.9,0.24) {$2$};
 \end{scope}
 \node[fpanel] at (0,-2.45) {(c)};
\end{scope}
\end{tikzpicture}
\caption{Three graphs that attain the bounds of \cref{densitytwo:lem:Fge2bound} and \cref{densitytwo:lem:Fge2chordal}, together with their
clique trees. In the clique trees, a circle is a $K_4$-node and a magenta square is a triangle node. The number next to an edge of a
clique tree is the number of vertices of its separator, and it is $2$ for the three edges in~(a). (a) The graph $F_{10}$: a triangle (yellow region) and three copies of
$K_4$ (light blue regions). We have $t_3=1$, $t_4=3$, $f(F_{10})=0$, and $n(F_{10})=9$. (b) The graph $K_2\vee(2\cdot K_2)$. It has
$t_3=0$, $t_4=2$, six vertices, and the value $f=-1$. (c) The graph $F_{18}$. It has eleven vertices, and it consists of two copies of the
graph in~(b) that have the cut vertex $v$ in common.}
\label{densitytwo:fig-cliquetrees}
\end{figure}

\paragraph{The clique trees of the graphs $F_3,\dots,F_{20}$.}
We now describe the graphs $F_3,\dots,F_{20}$ of \cref{densitytwo:fig_Fge2all}. All these graphs are connected and chordal, and they
have no subgraph isomorphic to $K_5$.
\begin{itemize}
\item For $3\leq i\leq9$, the graph $F_i$ is $2$-connected, and it has a clique tree that is a path with three nodes $Q_1$, $Q_2$, and
$Q_3$, in this order. Each of the three nodes has four vertices. Let $S_1=Q_1\cap Q_2$ and $S_2=Q_2\cap Q_3$ be the two separators.
\cref{densitytwo:tab-shape}(a) contains the numbers $|S_1|$, $|S_2|$, and $|S_1\cap S_2|$. For example, the graph $F_3\cong K_6-P_4$ is
the join of $K_2$ and a path with four vertices. Each of the three nodes consists of the two vertices of $K_2$ and the two endpoints of an
edge of the path. So, $|S_1|=|S_2|=3$ and $|S_1\cap S_2|=2$.
\item The graph $F_{10}$ is $2$-connected, and it has a clique tree that is a star with four nodes; see
\cref{densitytwo:fig-cliquetrees}(a). The center of the star is a triangle node $\{x,y,z\}$, each of the three leaves has four vertices, and
the three separators are $\{x,y\}$, $\{y,z\}$, and $\{x,z\}$.
\item For $11\leq i\leq20$, the graph $F_i$ has exactly one cut vertex $v$ and exactly two blocks. Each of the two blocks, with $v$ as
its root, is one of the four rooted graphs $(B_1,v)$, $(B_2,v)$, $(B_3,v)$, and $(B_4,v)$ of \cref{densitytwo:fig-rooted}.
\cref{densitytwo:tab-shape}(b) contains the pair of rooted graphs for each $i$. The ten graphs $F_{11},\dots,F_{20}$ correspond to the ten
unordered pairs of the four rooted graphs, where the two members of a pair can be equal.
\end{itemize}

\begin{table}[!htb]
\centering
\begin{tabular}{@{}lccccccc@{}}
\toprule
 & $F_3$ & $F_4$ & $F_5$ & $F_6$ & $F_7$ & $F_8$ & $F_9$\\
\midrule
$|S_1|$ & 3 & 3 & 3 & 3 & 2 & 2 & 2\\
$|S_2|$ & 3 & 3 & 2 & 2 & 2 & 2 & 2\\
$|S_1\cap S_2|$ & 2 & 3 & 2 & 1 & 2 & 1 & 0\\
$n(F_i)$ & 6 & 6 & 7 & 7 & 8 & 8 & 8\\
\bottomrule
\end{tabular}

\smallskip
{\small (a)}

\bigskip
\begin{tabular}{@{}lcccccccccc@{}}
\toprule
 & $F_{11}$ & $F_{12}$ & $F_{13}$ & $F_{14}$ & $F_{15}$ & $F_{16}$ & $F_{17}$ & $F_{18}$ & $F_{19}$ & $F_{20}$\\
\midrule
First block & $B_1$ & $B_1$ & $B_2$ & $B_1$ & $B_1$ & $B_2$ & $B_2$ & $B_3$ & $B_3$ & $B_4$\\
Second block & $B_1$ & $B_2$ & $B_2$ & $B_3$ & $B_4$ & $B_3$ & $B_4$ & $B_3$ & $B_4$ & $B_4$\\
$n(F_i)$ & 9 & 9 & 9 & 10 & 10 & 10 & 10 & 11 & 11 & 11\\
\bottomrule
\end{tabular}

\smallskip
{\small (b)}
\caption{The structure of the graphs $F_i$ of \cref{densitytwo:fig_Fge2all} for $3\leq i\leq 9$ and for $11\leq i\leq20$. (a) The sizes of the
separators $S_1$ and $S_2$ of a clique tree of $F_i$ and of their intersection. (b) The two blocks of $F_i$. The root of each block is the cut
vertex of $F_i$, and the four rooted graphs $(B_1,v),\dots,(B_4,v)$ are shown in \cref{densitytwo:fig-rooted}.}
\label{densitytwo:tab-shape}
\end{table}

\begin{lemma}\label{densitytwo:lem:Fge2chordal}
Every chordal graph in $\Fge{2}$ is isomorphic to one of the graphs $F_1,F_3,F_4,\dots,F_{20}$. In particular, every chordal graph in
$\Fge2$ has at most eleven vertices.
\end{lemma}

\begin{proof}
Let $G\in\Fge{2}$ be chordal. If $G$ has a subgraph isomorphic to $K_5$, then
$G\cong K_5=F_1$ by \cref{densitytwo:lem:Fge2basic}.\textit{iv}. So, we may assume that $G$ has no subgraph
isomorphic to $K_5$. By
\cref{densitytwo:lem:Fge2basic}, $G$ is connected, it has
at least four vertices, $f(G)=0$, and every edge of $G$ lies in at least two triangles.

\smallskip\noindent\emph{Case 1: $G$ is $2$-connected.} Let $T$ be a clique tree of $G$. By \cref{densitytwo:lem:Fge2bound} with $H=G$ and
$f(G)=0$, the tree $T$ has exactly three $K_4$-nodes and at most one triangle node, and every separator of $T$ has two or three vertices.

Suppose that $T$ has a triangle node $Q=\{x,y,z\}$. By \cref{densitytwo:lem:Fge2tree}.\textit{iii}, the node $Q$ has at least three neighbors in
$T$. As $T$ has four nodes, $T$ is a star with the center $Q$, and its leaves are the three $K_4$-nodes. By the same part of
\cref{densitytwo:lem:Fge2tree}, the intersections of $Q$ with the three leaves are $\{x,y\}$, $\{y,z\}$, and $\{x,z\}$. Each leaf contains two
vertices outside $Q$, and these two vertices belong to no other node of $T$, by \cref{densitytwo:lem:Fge2tree}.\textit{ii}. By
\ref{densitytwo:T1}, two vertices of $G$ are adjacent if and only if they belong to a common node of $T$. So, $G\cong F_{10}$.

Suppose that $T$ has no triangle node. Then $T$ is a path with three $K_4$-nodes $Q_1$, $Q_2$, and $Q_3$, in this order. Let
$S_1=Q_1\cap Q_2$ and $S_2=Q_2\cap Q_3$. We may assume that $|S_1|\geq|S_2|$. If a vertex belongs to $Q_1$ and to $Q_3$, then it also
belongs to $Q_2$, because the nodes that contain this vertex induce a subtree of $T$. So, the sets $Q_1\setminus S_1$, $Q_2$, and
$Q_3\setminus S_2$ form a partition of $V(G)$. By \ref{densitytwo:T1}, two vertices of $G$ are adjacent if and only if they belong to a common
node. Therefore, the numbers $|S_1|$, $|S_2|$, and $|S_1\cap S_2|$ determine $G$ up to isomorphism. As $S_1$ and $S_2$ are subsets of the set
$Q_2$, which has four vertices, we have $|S_1|+|S_2|-4\leq|S_1\cap S_2|\leq|S_2|$. Each of the numbers $|S_1|$ and $|S_2|$ is two or three.
\begin{itemize}
\item If $|S_1|=|S_2|=3$, then $|S_1\cap S_2|\in\{2,3\}$.
\item If $|S_1|=3$ and $|S_2|=2$, then $|S_1\cap S_2|\in\{1,2\}$.
\item If $|S_1|=|S_2|=2$, then $|S_1\cap S_2|\in\{0,1,2\}$.
\end{itemize}
These are seven possibilities, and they are the seven columns of \cref{densitytwo:tab-shape}(a). So, $G$ is isomorphic to one of the graphs
$F_3,\dots,F_9$.

\smallskip\noindent\emph{Case 2: $G$ is not $2$-connected.} As $G$ is connected and has at least four vertices, $G$ has a cut vertex $v$. By
\cref{densitytwo:lem:Fge2cut},
$v$ is the only cut vertex of $G$, and $G-v$ has exactly two connected components $Y$ and $Y'$.
Let $H=G[Y\cup\{v\}]$. The graph $H$ satisfies the hypotheses of \cref{densitytwo:lem:Fge2bound}:
\begin{itemize}
\item $H$ is chordal, because it is an induced subgraph of a chordal graph. It has no subgraph
isomorphic to $K_5$, and $f(H)=-1$ by \cref{densitytwo:lem:Fge2cut}.\textit{i}.
\item Every edge of $H$ lies in at least two triangles of $H$, because every edge of $H$ has an
endpoint $u\in Y$ and $N(u)\subseteq Y\cup\{v\}$.
\item $H$ is $2$-connected. It has at least three vertices, because $v$ has a neighbor
$u\in Y$ and the two common neighbors of $u$ and $v$ belong to $Y$. The graph
$H-v=G[Y]$ is connected, so $v$ is not a cut vertex of $H$. Suppose that a vertex $u\neq v$ is a cut vertex of $H$. A
connected component of $H-u$ that does not contain $v$ is also a connected component of
$G-u$, so $u$ is a second cut vertex of $G$, a contradiction.
\end{itemize}
So, by \cref{densitytwo:lem:Fge2bound} with $f(H)=-1$, a clique tree of $H$ has exactly two $K_4$-nodes and no triangle node, and the
separator of its only edge has two or three vertices. If the separator has three vertices, then $H\cong K_5-K_2$. If the separator has two
vertices, then $H\cong K_2\vee(2\cdot K_2)$. In each of the graphs $K_5-K_2$ and $K_2\vee(2\cdot K_2)$, the vertices of the separator are
equivalent under the automorphisms of the graph, and so are the vertices outside the separator. So, the rooted graph $(H,v)$ is isomorphic to one
of the rooted graphs $(B_1,v),\dots,(B_4,v)$ of \cref{densitytwo:fig-rooted}. In the same way, the graph $G[Y'\cup\{v\}]$ with the root $v$ is
isomorphic to one of these four rooted graphs. The graph $G$ is the union of $G[Y\cup\{v\}]$ and $G[Y'\cup\{v\}]$, and $v$ is the only common
vertex of these two graphs. So, the unordered pair of the two rooted graphs determines $G$ up to isomorphism. As
\cref{densitytwo:tab-shape}(b) contains all ten unordered pairs, $G$ is isomorphic to one of the graphs $F_{11},\dots,F_{20}$.

By \cref{densitytwo:tab-shape} and because $n(F_1)=5$ and $n(F_{10})=9$, each of the graphs $F_1,F_3,F_4,\dots,F_{20}$ has at most eleven
vertices.
\end{proof}

\cref{densitytwo:fig-cliquetrees} shows that the bound of \cref{densitytwo:lem:Fge2bound}.\textit{iii} for $f(H)=0$ and for $f(H)=-1$ and the
bound of \cref{densitytwo:lem:Fge2chordal} are attained.

\subsection{The proof of \texorpdfstring{\cref{densitytwo:thm:Fge2}}{the theorem}}
\label{densitytwo:sec:members}

This subsection proves that the graphs $F_1,\dots,F_{20}$ are pairwise non-isomorphic (\cref{densitytwo:obs:noniso}) and that they belong
to $\Fge2$ (\cref{densitytwo:lem:members}). Then it completes the proofs of \cref{densitytwo:thm:Fge2} and \cref{densitytwo:cor:Fge2}.

\begin{observation}\label{densitytwo:obs:noniso}
The graphs $F_1,\dots,F_{20}$ are pairwise non-isomorphic.
\end{observation}

\begin{proof}
The graph $F_1=K_5$ is the only one of the twenty graphs that has five vertices. The graph $F_2=K_{2,2,2}$ is not chordal, because the union of
two of its three parts induces a cycle with four vertices, and the graphs $F_3,\dots,F_{20}$ are chordal. The graphs $F_3,\dots,F_{10}$ have no cut
vertex, and each of the graphs $F_{11},\dots,F_{20}$ has a cut vertex. So, it remains to compare the graphs $F_3,\dots,F_{10}$ with each other and
the graphs $F_{11},\dots,F_{20}$ with each other.

The graph $F_{10}$ has nine vertices, and each of the graphs $F_3,\dots,F_9$ has at most eight vertices. Let $3\leq i\leq9$, and let
$Q_1$, $Q_2$, and $Q_3$ be the maximal cliques of $F_i$. If a vertex $w$ is adjacent to all other vertices of $F_i$, then $Q_h\cup\{w\}$ is a clique for
every $h\in[3]$, and $w\in Q_h$ because $Q_h$ is a maximal clique. Conversely, a vertex of $Q_1\cap Q_2\cap Q_3$ is adjacent to all
other vertices of $F_i$. So, the number of vertices of $F_i$ that are adjacent to all other vertices is $|Q_1\cap Q_2\cap Q_3|=|S_1\cap S_2|$. By
\cref{densitytwo:tab-shape}(a), no two of the graphs $F_3,\dots,F_9$ have the same values of $n(F_i)$ and of $|S_1\cap S_2|$.

Let $11\leq i\leq20$. The graph $F_i$ has exactly one cut vertex, so every isomorphism from $F_i$ to a graph $F_{i'}$ with $11\leq i'\leq20$ maps the
cut vertex of $F_i$ to the cut vertex of $F_{i'}$ and the blocks of $F_i$ to the blocks of $F_{i'}$. Therefore, isomorphic graphs have the same
unordered pair of rooted graphs in \cref{densitytwo:tab-shape}(b). The rooted graphs $(B_1,v),\dots,(B_4,v)$ are pairwise non-isomorphic, because
$B_1=B_2$ has five vertices, $B_3=B_4$ has six vertices, and the degree of the root is four in $B_1$, three in $B_2$, five in $B_3$, and three
in $B_4$. The ten pairs in \cref{densitytwo:tab-shape}(b) are different, so the graphs $F_{11},\dots,F_{20}$ are pairwise non-isomorphic.
\end{proof}

We now show that the graphs $F_1,\dots,F_{20}$ belong to $\Fge2$. By \cref{densitytwo:lem:Fge2basic}, we have to prove that $f(F_i)=0$ and that
$f(H)\leq-1$ for every non-empty proper minor $H$ of $F_i$. The next lemma bounds the values of $f$ for the graphs that are obtained from a
chordal graph by contracting edges. A \emph{$4$-clique} of a graph is a clique with four vertices.

\begin{lemma}\label{densitytwo:lem:contract}
Let $G$ be a connected chordal graph with no subgraph isomorphic to $K_5$, and let $t$ be the number of $4$-cliques of $G$.
\begin{enumerate}[label=\textit{\roman*.}]
\item If $G$ has at least one edge, then $f(G)\leq t-3$.
\item Let $uv\in E(G)$, and let $q$ be the number of $4$-cliques of $G$ that contain $u$ and $v$. Then $G/uv$ is a connected chordal graph with no
subgraph isomorphic to $K_5$, and the number of $4$-cliques of $G/uv$ is at most $t-q$.
\item Suppose that $t\geq2$ and that every edge of $G$ belongs to a $4$-clique. If $G'$ is a graph that is obtained from $G$ by contracting at least one
edge, then $f(G')\leq t-4$.
\end{enumerate}
\end{lemma}

\begin{proof}
\textit{i.} By \ref{densitytwo:C2}, $G$ has a clique tree $T$. As $G$ is connected and has an edge, every node of $T$ has at least two vertices. As
$G$ has no subgraph isomorphic to $K_5$, every node of $T$ has at most four vertices, and every $4$-clique of $G$ is a maximal clique. So, exactly $t$
nodes of $T$ have four vertices. Let $p$ be the number of the other nodes, which have two or three vertices. The tree $T$ has $p+t-1$ edges.
Every separator is non-empty by \ref{densitytwo:T2}, and it is a proper subset of a node, so it has one, two, or three vertices. We have
$h(1)=-2$, $h(2)=h(3)=-3$, and $h(4)=-2$. In particular, $-h(|S_j|)\leq3$ for every separator $S_j$. So, \cref{densitytwo:lem:Fge2count} gives
\[
f(G)=\sum_ih(|Q_i|)-\sum_jh(|S_j|)\leq-3p-2t+3(p+t-1)=t-3.
\]

\textit{ii.} Let $x$ be the vertex of $G/uv$ that results from the contraction of $uv$. The graph $G/uv$ is connected, because $G$ is connected.

\emph{The graph $G/uv$ is chordal.} Suppose that $G/uv$ has a cycle $C$ with at least four vertices and without a chord. The graphs $G$ and
$G/uv$ have the same edges between vertices of $V(G)\setminus\{u,v\}$. So, if $x\notin V(C)$, then $C$ is a cycle of $G$ without a chord, which
contradicts the hypothesis that $G$ is chordal. Therefore, $x\in V(C)$. Let $a$ and $b$ be the two neighbors of
$x$ on $C$, and let $P$ be the path $C-x$ from $a$ to $b$. As $C$ has no chord, $x$ is adjacent in $G/uv$ to no vertex of $P$ except for $a$ and
$b$. So, in the graph $G$, each of the vertices $a$ and $b$ is adjacent to $u$ or to $v$, and no other vertex of $P$ is adjacent to $u$ or to $v$.
\begin{itemize}
\item If one of the vertices $u$ and $v$ is adjacent in $G$ to $a$ and to $b$, then this vertex and the path $P$ form a cycle of $G$ with $|V(C)|$
vertices and without a chord.
\item Otherwise, we may assume that $u$ is adjacent to $a$ and that $v$ is adjacent to $b$. Then $u$ is not adjacent to $b$, and $v$ is not adjacent
to $a$. The path $P$ and
the edges $bv$, $vu$, and $ua$ form a cycle of $G$ with $|V(C)|+1$ vertices and without a chord.
\end{itemize}
In each of the two cases, this contradicts the hypothesis that $G$ is chordal.

\emph{The cliques of $G/uv$.} For every clique $K$ of $G/uv$, we define a clique $K^*$ of $G$ with $|K^*|=|K|$. If $x\notin K$, then $K$ is a clique of $G$,
and we set $K^*=K$. Suppose that $x\in K$, and let $K_0=K\setminus\{x\}$. Every vertex of $K_0$ is adjacent in $G$ to $u$ or to $v$. We claim that one of
the vertices $u$ and $v$ is adjacent in $G$ to all vertices of $K_0$. Suppose that some $a\in K_0$ is not adjacent to $u$ and some $b\in K_0$ is not
adjacent to $v$. Then $a$ is adjacent to $v$, and $b$ is adjacent to $u$, so $a\neq b$. The edges $uv$, $va$, $ab$, and $bu$ form a cycle of $G$. This
cycle has no chord, because $ua$ and $vb$ are not edges of $G$. This contradicts the hypothesis that $G$ is chordal, and the claim follows. If $u$ is
adjacent to all vertices of $K_0$, then we set $K^*=K_0\cup\{u\}$, and otherwise we set $K^*=K_0\cup\{v\}$.

As $G$ has no clique with five vertices, the graph $G/uv$ has no clique with five vertices. The set $K^*$ never contains both $u$ and $v$. The
clique $K^*$ determines $K$: if $K^*$ contains neither $u$ nor $v$, then $K=K^*$, and if $K^*$ contains one of them, then we obtain $K$ from $K^*$ by
replacing this vertex by $x$. So, different $4$-cliques $K$ of $G/uv$ have different $4$-cliques $K^*$ of $G$. Therefore, the number of $4$-cliques of
$G/uv$ is at most the number of $4$-cliques of $G$ that do not contain both $u$ and $v$, and this number is $t-q$.

\textit{iii.} Let $uv$ be the first edge that is contracted. As $uv$ belongs to a $4$-clique of $G$, part~\textit{ii} with $q\geq1$ shows that $G/uv$ is a
connected chordal graph with no subgraph isomorphic to $K_5$ and that the number of its $4$-cliques is at most $t-1$. Then we apply
part~\textit{ii} with $q\geq0$ to each of the other contractions. So, $G'$ is a connected chordal graph with no subgraph isomorphic to $K_5$, and the
number of its $4$-cliques is at most $t-1$. If $G'$ has an edge, then
part~\textit{i} gives $f(G')\leq(t-1)-3=t-4$. If $G'$ has no edge, then $G'$ consists of one vertex, and $f(G')=-2\leq t-4$, because $t\geq2$.
\end{proof}

\begin{lemma}\label{densitytwo:lem:members}
The graphs $F_1,\dots,F_{20}$ belong to $\Fge2$.
\end{lemma}

\begin{proof}
Let $i\in[20]$. By \cref{densitytwo:lem:Fge2basic}, it is enough to prove that $f(F_i)=0$ and that $f(H)\leq-1$ for every non-empty proper minor $H$ of
$F_i$.

\emph{Reduction to connected minors.} Suppose that the inequality $f(H)\leq-1$ holds for all connected non-empty proper minors $H$ of $F_i$. Let $H$ be a
non-empty proper minor of $F_i$ with the connected components $H_1,\dots,H_p$. Every graph $H_\ell$ is a connected non-empty minor of $F_i$, and it
is a proper minor of $F_i$ by \cref{densitytwo:rem:proper}, because $n(H_\ell)+m(H_\ell)\leq n(H)+m(H)<n(F_i)+m(F_i)$. So,
$f(H)=f(H_1)+\dots+f(H_p)\leq-p\leq-1$. Therefore, it is enough to consider connected minors.

\emph{Reduction to contractions.} Suppose that $f(F_i)=0$, and let $H$ be a connected non-empty proper minor of $F_i$. If $n(H)=n(F_i)$, then $H$ is
isomorphic to a spanning subgraph of $F_i$ with fewer edges than $F_i$, by \cref{densitytwo:rem:proper}, and $f(H)\leq f(F_i)-1=-1$. Suppose that
$n(H)<n(F_i)$. As $F_i$ is connected, \cref{obs:spanning} gives a spanning minor model of $H$ in $F_i$. Let $G'$ be the graph that is obtained from $F_i$
by contracting every branch set of this model into a single vertex. Then $H$ is isomorphic to a spanning subgraph of $G'$, so $n(G')=n(H)$ and
$f(H)\leq f(G')$. As $n(G')<n(F_i)$, at least one edge of $F_i$ is contracted.

Therefore, it is enough to prove that $f(F_i)=0$ and that $f(G')\leq-1$ for every graph $G'$ that is obtained from $F_i$ by contracting at least one
edge. Recall that $f(G')\leq-2$ if $1\leq n(G')\leq4$.

\smallskip\noindent\emph{Case 1: $i=1$.} The graph $F_1=K_5$ has five vertices and ten edges, so $f(F_1)=0$. As $n(G')\leq4$, we have $f(G')\leq-2$.

\smallskip\noindent\emph{Case 2: $i=2$.} The graph $F_2=K_{2,2,2}$ has six vertices and twelve edges, so $f(F_2)=0$. If $n(G')\leq4$, then
$f(G')\leq-2$. If $n(G')=5$, then $G'$ is obtained by contracting one edge. The two endpoints of every edge of $K_{2,2,2}$ have exactly two
common neighbors, so \eqref{densitytwo:eq:contract} gives $m(G')=12-1-2=9$, and $f(G')=9-10=-1$.

\smallskip\noindent\emph{Case 3: $3\leq i\leq10$.} The graph $F_i$ is connected and chordal, it has no subgraph isomorphic to $K_5$, and it has exactly
three $4$-cliques, which are the $K_4$-nodes of its clique tree. Every edge of $F_i$ belongs to a $4$-clique: this follows from \ref{densitytwo:T1} if
all nodes of the clique tree have four vertices, and in $F_{10}$ each of the three edges of the triangle node also belongs to a leaf of
the clique tree. In particular, every edge of $F_i$ lies in at least two triangles. All separators have at least two vertices. So,
\cref{densitytwo:lem:Fge2tree}.\textit{iv} with $t_4=3$ and $m_1=0$ gives $f(F_i)=0$, and \cref{densitytwo:lem:contract}.\textit{iii} with $t=3$ gives
$f(G')\leq-1$.

\smallskip\noindent\emph{Case 4: $11\leq i\leq20$.} Let $v$ be the cut vertex of $F_i$, and let $B$ and $B'$ be the two blocks of $F_i$. Each of them is
isomorphic to $K_5-K_2$ or to $K_2\vee(2\cdot K_2)$. The graph $K_5-K_2$ has five vertices and nine edges, and the graph $K_2\vee(2\cdot K_2)$ has six
vertices and eleven edges, so $f(B)=f(B')=-1$. If a graph is the union of two graphs $L$ and $L'$ with exactly one common vertex, then this graph has
$n(L)+n(L')-1$ vertices and $m(L)+m(L')$ edges, so its value of $f$ is $f(L)+f(L')+2$. In particular, $f(F_i)=-1-1+2=0$.

Every edge of $F_i$ belongs to exactly one of the graphs $B$ and $B'$. Let $L$ be the graph that is obtained from $B$ by contracting the edges of $B$ that are
contracted in the construction of $G'$, and let $L'$ be the graph that is obtained from $B'$ in the same way. As $v$ is the only common vertex of
$B$ and $B'$, the graph $G'$ is the union of $L$ and $L'$, and these two graphs have exactly one common vertex, which is the vertex that results
from the branch set of $v$. So, $f(G')=f(L)+f(L')+2$. The graph $B$ is connected and chordal, it has no subgraph isomorphic to $K_5$, it has exactly two
$4$-cliques, and every edge of $B$ belongs to a $4$-clique. So, if at least one edge of $B$ is contracted, then
\cref{densitytwo:lem:contract}.\textit{iii} with $t=2$ gives $f(L)\leq-2$. If no edge of $B$ is contracted, then $L=B$ and $f(L)=-1$. The same holds for
$B'$ and $L'$. As at least one edge of $F_i$ is contracted, at least one of the numbers $f(L)$ and $f(L')$ is at most $-2$, and the other one is at most
$-1$. So, $f(G')\leq-2-1+2=-1$.
\end{proof}

\begin{proof}[Proof of \cref{densitytwo:thm:Fge2}]
Let $G\in\Fge{2}$. If $G$ is not chordal, then $G\cong K_{2,2,2}=F_2$ by
\cref{densitytwo:lem:Fge2nonchordal}. If $G$ is chordal, then $G$ is isomorphic to one of the graphs $F_1,F_3,F_4,\dots,F_{20}$ by
\cref{densitytwo:lem:Fge2chordal}. Conversely, the graphs $F_1,\dots,F_{20}$ belong to
$\Fge{2}$ by \cref{densitytwo:lem:members}, and they are pairwise non-isomorphic by \cref{densitytwo:obs:noniso}.
Finally, the graph $F_2=K_{2,2,2}$ is not chordal, because the union of two of its three parts induces a
cycle with four vertices, and it has six vertices. The graphs
$F_1,F_3,F_4,\dots,F_{20}$ are chordal, and they have at most eleven vertices by \cref{densitytwo:lem:Fge2chordal}.
\end{proof}

\begin{proof}[Proof of \cref{densitytwo:cor:Fge2}]
If some $F_i$ is a minor of $G$, then $F_i$ is a non-empty minor of $G$ with
$m(F_i)=2n(F_i)$. Conversely, suppose that $G$ has a non-empty minor $H$ with $f(H)\geq 0$, and let us
choose $H$ such that $n(H)+m(H)$ is minimum. Every non-empty proper minor $H'$ of $H$ is a minor of
$G$ with $n(H')+m(H')<n(H)+m(H)$ (\cref{densitytwo:rem:proper}), so $f(H')\leq -1$ by the choice of $H$. As $f(H)\geq0$, the graph $H$
belongs to $\Fge{2}$ by \cref{def:threshold}, and $H\cong F_i$ for some $i\in[20]$ by \cref{densitytwo:thm:Fge2}. So, $F_i$ is a
minor of $G$.

For the second statement, let $\Hcal_2$ be the class of graphs all of whose
non-empty minors $H$ satisfy $m(H)<2n(H)$. The class $\Hcal_2$ is minor-closed: if $G\in\Hcal_2$ and
$H\leq G$, then every non-empty minor of $H$ is a non-empty minor of $G$, so it has
density less than two. By the first statement, a graph $G$ belongs to $\Hcal_2$ if and only if
none of $F_1,\dots,F_{20}$ is a minor of $G$. We show that
$F_1,\dots,F_{20}$ are exactly the minor-minimal graphs outside $\Hcal_2$. No $F_i$ belongs to
$\Hcal_2$. Every proper minor of $F_i$ belongs to $\Hcal_2$, because $F_i\in\Fge{2}$ and
every non-empty minor of a proper minor of $F_i$ is a non-empty proper minor of $F_i$.
So, each $F_i$ is minor-minimal outside $\Hcal_2$. Conversely, a minor-minimal graph outside $\Hcal_2$
has some $F_i$ as a minor. As $F_i\notin\Hcal_2$, the minimality implies that the graph is isomorphic to $F_i$.
\end{proof}

\section{Bounds on \texorpdfstring{$r_j$ and $t_j$}{r\_j and t\_j} and on the constants of the density gap}
\label{sec:estimates}

This appendix proves that the numbers $r_j$ and $t_j$ of \cref{sec:gap} are exponential in $j$ (\cref{prop:rt-estimates}), and
it gives explicit upper bounds on the constants of \cref{sec:gap} that depend on $r_j$ and $t_j$ (\cref{cor:gap-constants}). We
recall the definitions. For $j\in\Nbbb_{\geq2}$, $r_j$ is the number of pairs $(T,O)$
such that $T\in\Tcal^2_{j+1}$ and $O$ is an orbit of $\Aut(T)$ on $V(T)$, and $t_j$ is the number of
pairs $(T,O)$ such that $T\in\Tcal^2_{j+1}$ and $O$ is an orbit of $\Aut(T)$ on the ordered pairs of
distinct vertices of $T$. \cref{tab:rt} contains the first values.

\begin{table}[!htb]
\centering
\begin{tabular}{@{}lcccccc@{}}
\toprule
$j$ & 2 & 3 & 4 & 5 & 6 & 7\\
\midrule
$|\Tcal^2_{j+1}|$ & 1 & 1 & 2 & 5 & 12 & 39\\
$r_j$ & 1 & 2 & 5 & 16 & 57 & 232\\
$t_j$ & 1 & 4 & 14 & 62 & 286 & 1407\\
$\left\lfloor(\nicefrac{27}{4})^{j-1}\right\rfloor$ & 6 & 45 & 307 & 2075 & 14012 & 94585\\
\bottomrule
\end{tabular}
\caption{The number of $2$-trees with $j+1$ vertices, the numbers $r_j$ and $t_j$, and the upper bound of \cref{prop:rt-estimates} for
$r_j$, for $2\leq j\leq7$.}
\label{tab:rt}
\end{table}

\paragraph{The number of $2$-trees.}
A $2$-tree is constructed from an edge by adding vertices one by one, and each new vertex is adjacent to the two endpoints of one edge. So, each
new vertex creates exactly one new triangle, and a $2$-tree with $m+2$ vertices has exactly $m$ triangles. Hence, $|\Tcal^2_{m+2}|$ is the
number of unlabeled $2$-trees with $m$ triangles, which is denoted by $\tilde a_m$ in
\cite{FowlerGesselLabelleLeroux02}. Let $\tilde a^{\to}_m$ be the number of unlabeled $2$-trees with
$m$ triangles that are rooted at an oriented edge, and let
\[
 \theta_m=\frac{1}{2m+1}\binom{3m}{m}
\]
be the number of ternary rooted trees with $m$ internal nodes. Fowler, Gessel, Labelle, and Leroux
\cite[Section~7]{FowlerGesselLabelleLeroux02} prove that $\tilde a^{\to}_m\leq\theta_m$ for every
$m\in\Nbbb$, and that
\begin{equation}\label{eq:2tree-asymptotics}
 \tilde a_m\sim\mu\,\lambda^{m}m^{-5/2}\qquad(m\to\infty),
\end{equation}
where $\mu\approx0.0948$ and $\lambda\approx5.6465$ are constants
\cite[Theorem~19]{FowlerGesselLabelleLeroux02}.

\begin{lemma}\label{prop:rt-estimates}
For every $j\in\Nbbb_{\geq2}$,
\[
 |\Tcal^2_{j+1}|\leq r_j\leq(j+1)|\Tcal^2_{j+1}|\leq\left(\frac{27}{4}\right)^{j-1}
 \quad\text{and}\quad
 |\Tcal^2_{j+1}|\leq t_j\leq j(j+1)|\Tcal^2_{j+1}|\leq j\left(\frac{27}{4}\right)^{j-1}.
\]
In particular, $r_j\leq2^{3j}$ and $t_j\leq2^{4j}$. We also have
$r_j=\lambda^{\,j+\Ocal(\log j)}$ and $t_j=\lambda^{\,j+\Ocal(\log j)}$, with $\lambda$ as in
\eqref{eq:2tree-asymptotics}.
\end{lemma}

\begin{proof}
\emph{Comparison with $|\Tcal^2_{j+1}|$.} Let $T\in\Tcal^2_{j+1}$. The orbits of $\Aut(T)$ on $V(T)$ partition a set with $j+1$ elements, so
there are at least $1$ and at most $j+1$ such orbits. The orbits of $\Aut(T)$ on the ordered pairs of distinct vertices of $T$ partition a
set with $j(j+1)$ elements, so there are at least $1$ and at most $j(j+1)$ such orbits. The sum over all $T\in\Tcal^2_{j+1}$ gives
\begin{equation}\label{eq:rt-orbits}
 |\Tcal^2_{j+1}|\leq r_j\leq(j+1)|\Tcal^2_{j+1}|\qquad\text{and}\qquad|\Tcal^2_{j+1}|\leq t_j\leq j(j+1)|\Tcal^2_{j+1}|.
\end{equation}

\emph{The upper bounds.} Let $m=j-1$. Every $2$-tree has an edge, so it can be rooted at an oriented edge, and non-isomorphic $2$-trees give
non-isomorphic rooted $2$-trees. Hence,
\[
 |\Tcal^2_{j+1}|=\tilde a_{m}\leq\tilde a^{\to}_{m}\leq\theta_{m}.
\]
The binomial theorem gives
\[
 1=\left(\frac13+\frac23\right)^{3m}\geq\binom{3m}{m}\left(\frac13\right)^{m}\left(\frac23\right)^{2m}
 =\binom{3m}{m}\left(\frac{4}{27}\right)^{m},
\]
so $\theta_m\leq\frac{1}{2m+1}\left(\frac{27}{4}\right)^m=\frac{1}{2j-1}\left(\frac{27}{4}\right)^{j-1}$. As $j\geq2$, we have
$j+1\leq2j-1$. Therefore,
\[
 (j+1)|\Tcal^2_{j+1}|\leq\frac{j+1}{2j-1}\left(\frac{27}{4}\right)^{j-1}\leq\left(\frac{27}{4}\right)^{j-1}
 \quad\text{and}\quad
 j(j+1)|\Tcal^2_{j+1}|\leq j\left(\frac{27}{4}\right)^{j-1}.
\]
Together with \eqref{eq:rt-orbits}, this proves the displayed inequalities of the lemma. As $\frac{27}{4}<2^3$, we have
$r_j\leq2^{3(j-1)}\leq2^{3j}$. As $j\leq2^{j-1}$ and $2\cdot\frac{27}{4}<2^4$, we have
$t_j\leq\left(\frac{27}{2}\right)^{j-1}\leq2^{4j}$.

\emph{The growth rate.} By \eqref{eq:2tree-asymptotics}, $|\Tcal^2_{j+1}|=\tilde a_{j-1}=\lambda^{\,j+\Ocal(\log j)}$.
By \eqref{eq:rt-orbits}, each of the numbers $r_j$ and $t_j$ lies between $|\Tcal^2_{j+1}|$ and $j(j+1)|\Tcal^2_{j+1}|$. As
$j(j+1)=\lambda^{\Ocal(\log j)}$, the same formula holds for $r_j$ and for $t_j$.
\end{proof}

We insert these bounds into the definitions of the constants of \cref{sec:gap}. The result is that these constants are at most exponential
in $j$ and quadratic in $k$.

\begin{corollary}\label{cor:gap-constants}
For all $j,k\in\Nbbb_{\geq2}$ and $s\in\Nbbb$,
\[
 b_j(k)\leq1+\bigl(2^{3j}k+j\bigr)\bigl(2^{4j}k+j\bigr)\qquad\text{and}\qquad
 c_j(s,k)\leq\bigl(2^{3j}+1\bigr)ks+k\binom{s}{2}.
\]
Therefore, $b_j(k)=2^{\Ocal(j)}k^2$, $n_j(k)=2^{\Ocal(j)}k^2$, and
$a_j-g_j(k)=\frac{1}{j\cdot n_j(k)}\geq2^{-\Ocal(j)}k^{-2}$.
\end{corollary}

\begin{proof}
By \cref{prop:rt-estimates}, $r_j\leq2^{3j}$ and $t_j\leq2^{4j}$. The definition of $\ell_j$ gives $\ell_j<j$. We insert these bounds into
\[
 b_j(k)=1+\bigl(r_j(k-1)+\ell_j\bigr)\cdot\bigl(t_j(k-1)+\ell_j-1\bigr)
\]
of \cref{lem:planttree} and into $c_j(s,k)=(r_j+1)(k-1)s+k\binom{s}{2}$ of \cref{lem:attach}, and we obtain the two inequalities. As
$j\leq2^{j}$, both factors in the bound on $b_j(k)$ are $2^{\Ocal(j)}k$, so $b_j(k)=2^{\Ocal(j)}k^2$. By \cref{lem:gap},
$n_j(k)=(2j-1)\cdot(j\cdot b_j(k)+1)=2^{\Ocal(j)}k^2$ and $a_j-g_j(k)=\frac{1}{j\cdot n_j(k)}\geq2^{-\Ocal(j)}k^{-2}$.
\end{proof}

By \cref{prop:rt-estimates}, the numbers $r_j$ and $t_j$ are at least exponential in $j$. So, better estimates of $r_j$ and $t_j$ cannot
replace the factor $2^{\Ocal(j)}$ in \cref{cor:gap-constants} by a factor that is polynomial in $j$. For this reason, the algorithm of
\cref{twoalg:thm:compute}, which has to consider large values of $j$, uses the density gap of \cref{lem:input-gap} instead of the density gap
of \cref{lem:gap}.

\section{The blocks and the sizes of the minor-minimal graphs of a given density}
\label{sec:blocks}

The packing classes in \cref{thmA} are defined by the graphs in $\Fgt r$ and in $\Fge{a_j}$ (\cref{def:threshold}). This appendix describes the graphs in $\Fgt r$ and $\Fge r$ by their blocks, and it determines their maximum size.
\cref{sec:block-criterion} proves that the blocks of a connected graph $F$ determine whether $F$ belongs to $\Fgt r$, and whether $F$ belongs to $\Fge r$. The vertices at which the blocks are joined do not matter.
For $1\leq r<2$, \cref{sec:exact-size} determines the maximum number of vertices of a graph in $\Fgt r$ and in $\Fge r$, and all graphs that attain this maximum. For the accumulation points $r=a_j$,
\cref{sec:K4-free-members} determines all $K_4$-minor-free graphs in $\Fgt r$ and in $\Fge r$: they correspond to the partitions of the integers $2j$ and $2j-1$, respectively. The proofs of the main theorems do not need this appendix, and no proof in this appendix uses a computer.

\subsection{A criterion for the blocks}
\label{sec:block-criterion}

Let $r\geq0$ be a real number. The \emph{$r$-excess} of a connected graph $G$ is the number
\begin{equation}\label{eq:excess}
 \exc_r(G)=m(G)-r\cdot(n(G)-1).
\end{equation}
For example, $\exc_r(K_1)=0$, $\exc_r(K_2)=1-r$, and $\exc_r(K_3)=3-2r$. As $\exc_r(G)-r=m(G)-r\cdot n(G)$, we have
\begin{equation}\label{eq:excess-density}
 d(G)>r\iff\exc_r(G)>r\qquad\text{and}\qquad d(G)\geq r\iff\exc_r(G)\geq r.
\end{equation}
We use the $r$-excess and not the density, because the $r$-excess of a connected graph is the sum of the $r$-excesses of its blocks. The next lemma proves this for the minors of the graph, too.

\begin{lemma}\label{lem:excess-sum}
Let $r\geq0$ be a real number, let $G_1$ and $G_2$ be two connected graphs with exactly one common vertex, and let $G=G_1\cup G_2$.
\begin{enumerate}[label=\textit{\roman*.}, ref=Lemma~\thelemma.\roman*]
\item\label{es_up} If $H_1$ is a connected minor of $G_1$ and $H_2$ is a connected minor of $G_2$, then $G$ has a connected minor $H$ with $\exc_r(H)=\exc_r(H_1)+\exc_r(H_2)$. If, in addition, $H_1$ is a proper minor of $G_1$ or $H_2$ is a proper minor of $G_2$, then $H$ is a proper minor of $G$.
\item\label{es_down} If $H$ is a connected minor of $G$, then there are a connected minor $H_1$ of $G_1$ and a connected minor $H_2$ of $G_2$ with $\exc_r(H)=\exc_r(H_1)+\exc_r(H_2)$. If, in addition, $H$ is a proper minor of $G$, then $H_1$ is a proper minor of $G_1$ or $H_2$ is a proper minor of $G_2$.
\end{enumerate}
\end{lemma}

\begin{proof}
Let $o$ be the common vertex of $G_1$ and $G_2$. If a graph $H$ is the union of two connected graphs $H_1$ and $H_2$ with exactly one common vertex, then
\begin{equation}\label{eq:excess-union}
 m(H)=m(H_1)+m(H_2)\qquad\text{and}\qquad n(H)-1=(n(H_1)-1)+(n(H_2)-1).
\end{equation}
So, $\exc_r(H)=\exc_r(H_1)+\exc_r(H_2)$.

\textit{i.} By \cref{obs:spanning}, there is a spanning minor model of $H_1$ in $G_1$ and a spanning minor model of $H_2$ in $G_2$. The vertex $o$ belongs to a branch set $X$ of the first model and to a branch set $Y$ of the second model. We replace $X$ and $Y$ by the one branch set $X\cup Y$, and we keep all other branch sets of the two models. This gives a minor model in $G$ of a graph $H$ that is the union of a copy of $H_1$ and a copy of $H_2$ with exactly one common vertex. The first statement follows from \eqref{eq:excess-union}. If one of the two minors is proper, then $n(H)+m(H)<n(G)+m(G)$ by \eqref{eq:excess-union}, applied to $H$ and to $G$. So, $H$ is a proper minor of $G$.

\textit{ii.} By \cref{obs:spanning}, there is a spanning minor model $\{X_v\mid v\in V(H)\}$ of $H$ in $G$. Let $x$ be the vertex of $H$ with $o\in X_x$. For every vertex $v\neq x$ of $H$, the set $X_v$ is connected and does not contain $o$. So, $X_v$ is a subset of $V(G_1)$ or of $V(G_2)$. The sets $X_x\cap V(G_1)$ and $X_x\cap V(G_2)$ are connected, and both contain $o$. For $i\in\{1,2\}$, let $H_i$ be the subgraph of $H$ that is induced by the vertices $v$ with $X_v\cap V(G_i)\neq\emptyset$. The graphs $H_1$ and $H_2$ have exactly the vertex $x$ in common. No edge of $H$ joins a vertex of $V(H_1)\setminus\{x\}$ and a vertex of $V(H_2)\setminus\{x\}$, because no edge of $G$ joins a vertex of $V(G_1)\setminus\{o\}$ and a vertex of $V(G_2)\setminus\{o\}$. So, $H=H_1\cup H_2$. As $H$ is connected, $H_1$ and $H_2$ are connected. The sets $X_v\cap V(G_i)$ with $v\in V(H_i)$ form a minor model of $H_i$ in $G_i$. The first statement follows from \eqref{eq:excess-union}. If neither $H_1$ nor $H_2$ is a proper minor, then $n(H)=n(G)$ and $m(H)=m(G)$ by \eqref{eq:excess-union}, so $H$ is not a proper minor of $G$.
\end{proof}

Let $B$ be a connected graph with at least one edge. Then $K_1$ is a connected proper minor of $B$. The \emph{$r$-loss} of $B$ is the number
\[
 \loss_r(B)=\exc_r(B)-\max\{\exc_r(H)\mid H\text{ is a connected proper minor of }B\}.
\]
So, if we replace $B$ by a connected proper minor of $B$, then the $r$-excess decreases by at least $\loss_r(B)$, and there is a connected proper minor of $B$ for which it decreases by exactly $\loss_r(B)$. The number $\loss_r(B)$ can be negative. For example, $\loss_r(K_2)=1-r$.

\begin{theorem}\label{thm:block-criterion}
Let $r\geq0$ be a real number, let $F$ be a connected graph with at least one edge, and let $B_1,\dots,B_t$ be the blocks of $F$. Let
\[
 c=\sum_{i=1}^t\exc_r(B_i)\qquad\text{and}\qquad\ell=\min\{\loss_r(B_i)\mid i\in[t]\}.
\]
\begin{enumerate}[label=\textit{\roman*.}]
\item $F\in\Fgt r$ if and only if $c>r$ and $c-\ell\leq r$.
\item $F\in\Fge r$ if and only if $c\geq r$ and $c-\ell<r$.
\end{enumerate}
\end{theorem}

\begin{proof}
We can order the blocks such that, for every $i\in\{2,\dots,t\}$, the block $B_i$ has exactly one vertex in common with $B_1\cup\dots\cup B_{i-1}$. We apply \cref{lem:excess-sum} for $i=2,\dots,t$ to the graphs $B_1\cup\dots\cup B_{i-1}$ and $B_i$. By induction, we obtain the following three facts.
\begin{enumerate}[label=(\alph*)]
\item\label{bc_sum} $\exc_r(F)=c$.
\item\label{bc_up} If $H_i$ is a connected minor of $B_i$ for every $i\in[t]$, and at least one of these minors is proper, then $F$ has a connected proper minor $H$ with $\exc_r(H)=\sum_{i=1}^t\exc_r(H_i)$.
\item\label{bc_down} If $H$ is a connected proper minor of $F$, then $\exc_r(H)=\sum_{i=1}^t\exc_r(H_i)$, where $H_i$ is a connected minor of $B_i$ for every $i\in[t]$, and at least one of these minors is proper.
\end{enumerate}

We prove part~\textit{i}. Every non-empty graph has a connected component whose density is at least the density of the graph. So, every non-empty proper minor of $F$ has density at most $r$ if and only if every connected proper minor of $F$ has density at most $r$. By \eqref{eq:excess-density} and \ref{bc_sum}, we obtain that $F\in\Fgt r$ if and only if $c>r$ and $\exc_r(H)\leq r$ for every connected proper minor $H$ of $F$.

Suppose that $F\in\Fgt r$. Let $B_i$ be a block with $\loss_r(B_i)=\ell$, and let $H_i$ be a connected proper minor of $B_i$ with $\exc_r(H_i)=\exc_r(B_i)-\ell$. By \ref{bc_up}, applied to $H_i$ and to the other blocks of $F$, the graph $F$ has a connected proper minor $H$ with $\exc_r(H)=c-\ell$. So, $c-\ell\leq r$.

Conversely, suppose that $c>r$ and $c-\ell\leq r$. Then $\ell>0$. Let $H$ be a connected proper minor of $F$, and let $H_1,\dots,H_t$ be as in \ref{bc_down}. If $H_i$ is a proper minor of $B_i$, then $\exc_r(H_i)\leq\exc_r(B_i)-\ell$. This holds for at least one $i\in[t]$. For all other $i\in[t]$, we have $H_i=B_i$. As $\ell>0$, we obtain $\exc_r(H)\leq c-\ell\leq r$. So, $F\in\Fgt r$.

The proof of part~\textit{ii} is the same, with $c\geq r$ in the place of $c>r$, and with $\exc_r(H)<r$ and $c-\ell<r$ in the place of $\exc_r(H)\leq r$ and $c-\ell\leq r$.
\end{proof}

By \cref{thm:block-criterion}, two connected graphs that have the same blocks, with the same multiplicities, are both in $\Fgt r$ or both outside $\Fgt r$. The same holds for $\Fge r$. For example, let $F$ be a connected graph with four blocks, all of which are diamonds, and let $r=\frac32$. We have $\exc_r(D)=5-3\cdot\frac32=\frac12$ for the diamond $D$. A connected proper minor of $D$ has four vertices and at most four edges, or three vertices and at most three edges, or at most two vertices. In all these cases, its $r$-excess is at most $0=\exc_r(K_1)$. Hence, $\loss_r(D)=\frac12$, $c=2$, and $c-\ell=\frac32$. So, $F\in\Fgt{\nicefrac32}$, and it does not matter at which vertices the four diamonds are joined. This is why \cref{tab:threehalves} can be divided according to the blocks.

\subsection{The maximum number of vertices}
\label{sec:exact-size}

Let $1\leq r<2$. As in \cref{sec:threshold}, let $k(r)$ be the integer $k\geq2$ with $a_{k-1}\leq r<a_k$. We define
\begin{equation}\label{eq:exact-numbers}
 w(r)=k(r)\cdot(2-r)-1,\qquad b_>(r)=\left\lfloor\frac r{w(r)}\right\rfloor+1,\qquad\text{and}\qquad b_\geq(r)=\left\lceil\frac r{w(r)}\right\rceil.
\end{equation}
The number $w(r)$ is the denominator in the definition of $v(r)$. The inequalities $a_{k-1}\leq r<a_k$ mean that $\frac1k<2-r\leq\frac1{k-1}$. So, $w(r)>0$ and $w(r)-(2-r)=(k-1)(2-r)-1\leq0$, that is,
\begin{equation}\label{eq:excess-small}
 0<w(r)\leq2-r\leq1.
\end{equation}
The integer $b_>(r)$ is the smallest integer $b$ with $b\cdot w(r)>r$, and the integer $b_\geq(r)$ is the smallest integer $b$ with $b\cdot w(r)\geq r$. The next lemma shows that $w(r)$ is the $r$-excess of every $2$-tree with $k(r)+1$ vertices. So, $b_>(r)$ is the smallest number of blocks for which a connected graph has density greater than $r$ if all its blocks are $2$-trees with $k(r)+1$ vertices.

\begin{lemma}\label{lem:tree-loss}
Let $1\leq r<2$, let $k=k(r)$, and let $T$ be a $2$-tree with $b\geq3$ vertices. We have
\[
 \exc_r(T)=(2-r)(b-1)-1\qquad\text{and}\qquad\loss_r(T)=\min\{2-r,\ \exc_r(T)\}.
\]
If $b\leq k$, then $\loss_r(T)\leq0$. If $b=k+1$, then $\exc_r(T)=\loss_r(T)=w(r)$. If $b\geq k+2$, then $\loss_r(T)=2-r$.
\end{lemma}

\begin{proof}
The first equality holds because $T$ has $2b-3$ edges. Let $H$ be a connected proper minor of $T$, and let $i=n(H)$. The graph $H$ is $K_4$-minor-free. If $i=1$, then $\exc_r(H)=0$. If $2\leq i\leq b-1$, then $m(H)\leq2i-3$ by \ref{F1}, so $\exc_r(H)\leq(2-r)(i-1)-1\leq\exc_r(T)-(2-r)$. If $i=b$, then $m(H)\leq m(T)-1$, so $\exc_r(H)\leq\exc_r(T)-1\leq\exc_r(T)-(2-r)$. Hence, $\exc_r(H)\leq\max\{0,\,\exc_r(T)-(2-r)\}$. This maximum is attained: $K_1$ has $r$-excess $0$, and the deletion of a vertex of degree two of $T$ gives a connected graph with $b-1$ vertices and $2(b-1)-3$ edges, which has $r$-excess $\exc_r(T)-(2-r)$. This proves the second equality.

If $b\leq k$, then $\exc_r(T)\leq(2-r)(k-1)-1\leq0$ by \eqref{eq:excess-small}. If $b=k+1$, then $\exc_r(T)=(2-r)k-1=w(r)\leq2-r$. If $b\geq k+2$, then $\exc_r(T)\geq w(r)+(2-r)>2-r$. The last three statements follow.
\end{proof}

\begin{theorem}\label{thm:exact-size}
Let $1\leq r<2$ be a real number, and let $k=k(r)$.
\begin{enumerate}[label=\textit{\roman*.}]
\item Every graph in $\Fgt r$ has at most $k\cdot b_>(r)+1$ vertices. The graphs in $\Fgt r$ with exactly this number of vertices are the connected graphs with exactly $b_>(r)$ blocks, all of which are $2$-trees with $k+1$ vertices.
\item Every graph in $\Fge r$ has at most $k\cdot b_\geq(r)+1$ vertices. The graphs in $\Fge r$ with exactly this number of vertices are the connected graphs with exactly $b_\geq(r)$ blocks, all of which are $2$-trees with $k+1$ vertices.
\end{enumerate}
\end{theorem}

The proof uses the integers $u$, $q$, and $z$ of \cref{lem:exploration}. The proof of \cref{thm:bounds} compares $F$ only with the minors that are obtained by the deletion of one edge. The following proof also deletes the vertices that are added in the last step of the construction in the proof of \cref{lem:exploration}. For example, if this step adds a $2$-tree with $k+1$ vertices, then the deletion decreases the $r$-excess by $w(r)$, and the deletion of an edge decreases it by $1\geq w(r)$. So, the first minor gives the better bound.

\begin{proof}
We write $w=w(r)$. We set $b=b_>(r)$ in the proof of part~\textit{i}, and $b=b_\geq(r)$ in the proof of part~\textit{ii}. By the definition of $b$, every integer $p$ has the following property.
\begin{equation}\label{eq:exact-integer}
 \text{If }p\cdot w\leq r\text{ in part \textit{i}, or }p\cdot w<r\text{ in part \textit{ii}, then }p\leq b-1.
\end{equation}

\emph{The graphs with $k\cdot b+1$ vertices.} Let $F$ be a connected graph with exactly $b$ blocks, all of which are $2$-trees with $k+1$ vertices. Then $n(F)=k\cdot b+1$. By \cref{lem:tree-loss}, every block has $r$-excess $w$ and $r$-loss $w$. So, the numbers of \cref{thm:block-criterion} are $c=bw$ and $\ell=w$. By the definition of $b$, we have $bw>r$ and $(b-1)w\leq r$ in part~\textit{i}, and $bw\geq r$ and $(b-1)w<r$ in part~\textit{ii}. By \cref{thm:block-criterion}, $F\in\Fgt r$ in part~\textit{i}, and $F\in\Fge r$ in part~\textit{ii}.

\emph{The upper bound.} Let $F$ be a graph in $\Fgt r$ (part~\textit{i}) or in $\Fge r$ (part~\textit{ii}). By \cref{lem:thresholdbasics}, $F$ is connected and strictly minor-balanced. As $d(F)\geq r\geq a_{k-1}$, \cref{lem:coverage} with $j=k$ shows that $F$ satisfies the hypothesis of \cref{lem:exploration} with $j=k$. So, there are integers $u,q,z\geq0$ with $n(F)=1+ku+q$ and $m(F)=(2k-1)u+2q+z$. As $2k-1-rk=w$, we obtain
\begin{equation}\label{eq:exact-excess}
 \exc_r(F)=(2k-1)u+2q+z-r(ku+q)=wu+(2-r)q+z.
\end{equation}
By \cref{lem:thresholdbasics}, $m(F)\leq r\cdot n(F)+1$ in part~\textit{i}, and $m(F)<r\cdot n(F)+1$ in part~\textit{ii}. So,
\begin{equation}\label{eq:exact-edge}
 wu+(2-r)q+z\leq r+1\text{ in part \textit{i}},\qquad\text{and}\qquad wu+(2-r)q+z<r+1\text{ in part \textit{ii}}.
\end{equation}
We show that $ku+q\leq kb$, and that equality holds only if $q=z=0$ and $u=b$. We consider three cases. In every case, we write the inequalities for part~\textit{i}. For part~\textit{ii}, the inequalities with the right side $r$ are strict.

\emph{Case 1: $z\geq1$.} By \eqref{eq:exact-edge} and \eqref{eq:excess-small}, $w(u+q)\leq wu+(2-r)q\leq r$. By \eqref{eq:exact-integer}, $u+q\leq b-1$. So, $ku+q\leq k(u+q)\leq k(b-1)<kb$.

\emph{Case 2: $q\geq k$.} We have $(2-r)k=w+1$. So, \eqref{eq:exact-edge} and \eqref{eq:excess-small} give
\[
 w(u+q-k+1)\leq wu+(2-r)(q-k)+w=wu+(2-r)q-1\leq r.
\]
By \eqref{eq:exact-integer}, $u+q-k\leq b-2$. So, $ku+q=ku+(q-k)+k\leq k(u+q-k)+k\leq k(b-1)<kb$.

\emph{Case 3: $z=0$ and $q\leq k-1$.} The construction in the proof of \cref{lem:exploration} gives sets $W_0\subset W_1\subset\dots\subset W_s=V(F)$ such that $|W_0|=1$ and every graph $F[W_i]$ is connected. As $F$ has an edge, $s\geq1$. The graph $H=F[W_{s-1}]$ is a connected proper minor of $F$, so $\exc_r(H)\leq r$ by \eqref{eq:excess-density}. By \cref{cl_explore}, a step of type~\ref{expl_a} adds $k$ vertices and $2k-1$ edges, and a step of type~\ref{expl_b} adds at least twice as many edges as vertices. As $z=0$, every step of type~\ref{expl_b} adds exactly twice as many edges as vertices. We consider the last step.
\begin{itemize}
\item Suppose that the last step is of type~\ref{expl_b}, and that it adds $q'$ vertices. Then $wu\leq wu+(2-r)(q-q')=\exc_r(H)\leq r$. By \eqref{eq:exact-integer}, $u\leq b-1$. So, $ku+q\leq k(b-1)+(k-1)<kb$.
\item Suppose that the last step is of type~\ref{expl_a}. Then $w(u-1)+(2-r)q=\exc_r(H)\leq r$. If $q\geq1$, then $wu\leq w(u-1)+(2-r)q\leq r$ by \eqref{eq:excess-small}, and we obtain $ku+q<kb$ as before. If $q=0$, then $w(u-1)\leq r$. By \eqref{eq:exact-integer}, $u\leq b$. So, $ku+q=ku\leq kb$, and equality holds only if $u=b$.
\end{itemize}
In all cases, $n(F)=1+ku+q\leq kb+1$. This proves the upper bounds.

\emph{Equality.} Suppose that $n(F)=kb+1$. By the three cases, $q=z=0$ and $u=b$. Let $R$ be the spanning subgraph of $F$ in \cref{lem:exploration}. As $m(F)-m(R)=2q+z=0$, we have $R=F$. So, $F$ has exactly $b$ blocks, and every block of $F$ is a $2^=$-plant with $k+1$ vertices. It remains to show that every block $B$ is a $2$-tree. Suppose that $B$ is not a $2$-tree. By \ref{pb_K4}, $K_4$ is a minor of $B$. As $m(B)=2k-1$ is odd (\ref{pb_edges}) and $m(K_4)=6$, $K_4$ is a proper minor of $B$. By \eqref{eq:excess-small},
\[
 \exc_r(K_4)=6-3r=3(2-r)>w=2k-1-rk=\exc_r(B).
\]
So, $\loss_r(B)<0$. But \cref{thm:block-criterion} implies that $\ell>0$, so every block of $F$ has positive $r$-loss. This is a contradiction.
\end{proof}

\begin{corollary}\label{cor:exact-aj}
Let $j\geq1$ be an integer. The largest graphs in $\Fgt{a_j}$ have exactly $2j^2+2j+1$ vertices, and the largest graphs in $\Fge{a_j}$ have exactly $2j^2+j$ vertices.
\end{corollary}

\begin{proof}
For $r=a_j=2-\frac1j$, we have $k(r)=j+1$, $w(r)=\frac{j+1}j-1=\frac1j$, and $\frac r{w(r)}=2j-1$. So, $b_>(r)=2j$ and $b_\geq(r)=2j-1$. By \cref{thm:exact-size}, the maximum numbers of vertices are $(j+1)\cdot2j+1=2j^2+2j+1$ and $(j+1)(2j-1)+1=2j^2+j$.
\end{proof}

For $r=a_j$, the bounds of \cref{thm:bounds} are $v_>(a_j)=3j^2+2j$ and $v_\geq(a_j)=3j^2+2j-1$. For example, let $r=\frac32=a_2$. The largest graphs in $\Fgt{\nicefrac32}$ have $13$ vertices, in accordance with \cref{lem:threehalves}, and the largest graphs in $\Fge{\nicefrac32}$ have ten vertices, in accordance with \cref{ex:j2}. The bounds of \cref{thm:bounds} are $16$ and $15$. \cref{tab:exact-size} compares the numbers for other values of $r$.

\begin{table}[!htb]
\centering\small
\begin{tabular}{@{}ccccccc@{}}
\toprule
 & & & \multicolumn{2}{c}{graphs in $\Fgt r$} & \multicolumn{2}{c}{graphs in $\Fge r$}\\
\cmidrule(lr){4-5}\cmidrule(l){6-7}
$r$ & $k(r)$ & $w(r)$ & maximum & $v_>(r)$ & maximum & $v_\geq(r)$\\
\midrule
$1$ & $2$ & $1$ & $5$ & $5$ & $3$ & $4$\\
$\nicefrac{6}{5}$ & $2$ & $\nicefrac{3}{5}$ & $7$ & $8$ & $5$ & $8$\\
$\nicefrac{5}{4}$ & $2$ & $\nicefrac{1}{2}$ & $7$ & $10$ & $7$ & $9$\\
$\nicefrac{4}{3}$ & $2$ & $\nicefrac{1}{3}$ & $11$ & $15$ & $9$ & $14$\\
$\nicefrac{3}{2}$ & $3$ & $\nicefrac{1}{2}$ & $13$ & $16$ & $10$ & $15$\\
$\nicefrac{5}{3}$ & $4$ & $\nicefrac{1}{3}$ & $25$ & $33$ & $21$ & $32$\\
$\nicefrac{7}{4}$ & $5$ & $\nicefrac{1}{4}$ & $41$ & $56$ & $36$ & $55$\\
$\nicefrac{9}{5}$ & $6$ & $\nicefrac{1}{5}$ & $61$ & $85$ & $55$ & $84$\\
\bottomrule
\end{tabular}
\caption{The maximum numbers of vertices of the graphs in $\Fgt r$ and in $\Fge r$ (\cref{thm:exact-size}), and the upper bounds $v_>(r)$ and $v_\geq(r)$ of \cref{thm:bounds}.}
\label{tab:exact-size}
\end{table}

\cref{thm:exact-size} also gives better bounds for the graph obstructions of the packing classes. By \ref{pb_pack}, if $F\in\Fgt r$, then every graph in $\obs(\Gcal^F)$ has at most $k(r)\cdot b_>(r)+2$ vertices, and if $F\in\Fge r$, then every graph in $\obs(\Gcal^F)$ has at most $k(r)\cdot b_\geq(r)+2$ vertices.

\subsection{The \texorpdfstring{$K_4$}{K4}-minor-free graphs}
\label{sec:K4-free-members}

This subsection determines the $K_4$-minor-free graphs in $\Fgt r$ and $\Fge r$. The first step is a lower bound on the number of edges of every block. This bound also holds for the graphs that contain $K_4$ as a minor.

\begin{lemma}\label{lem:block-edges}
Let $1\leq r<2$. If $B$ is a block of a graph in $\Fgt r\cup\Fge r$, then $n(B)\geq3$ and $m(B)\geq2n(B)-3$.
\end{lemma}

\begin{figure}[!htb]
\centering
\begin{tikzpicture}
\begin{scope}
 \foreach \i in {0,...,4} \coordinate (p\i) at (90+36+72*\i:1.5);
 \foreach \i/\j in {0/1,1/2,2/3,3/4} \draw[greg light] (p\i) to[bend left=42] (p\j) to[bend left=42] cycle;
 \draw[greg light,fill=figOrange!45] (p4) to[bend left=42] (p0) to[bend left=42] cycle;
 \foreach \i in {0,...,4} \node[gv ann] at (p\i) {};
 \foreach \i in {0,...,4} \node[flabel] at (90+72*\i:1.21) {$Q_\i$};
 \node[fpanel] at (0,-2.2) {(a)};
\end{scope}
\begin{scope}[xshift=6.2cm]
 \foreach \i in {0,...,3} \coordinate (o\i) at (90+90*\i:1.3);
 \foreach \i/\j in {0/1,1/2,2/3,3/0} \draw[greg light] (o\i) to[bend left=42] (o\j) to[bend left=42] cycle;
 \foreach \i in {1,2,3} \node[gv ann] at (o\i) {};
 \node[gv bs=figOrange] at (o0) {};
 \foreach \i in {1,...,4} \node[flabel] at (45+90*\i:0.92) {$Q_\i$};
 \node[fpanel] at (0,-2.2) {(b)};
\end{scope}
\end{tikzpicture}
\caption{The last part of the proof of \cref{lem:block-edges}, for $p=4$. (a) The clusters $Q_0,\dots,Q_4$ on a shortest cycle of the graph $I$. Two consecutive clusters have exactly one common vertex (magenta). (b) The graph after the contraction of $Q_0$ to one vertex (orange). The $r$-excess of this graph is $r+\exc_r(B[Q_1])+\dots+\exc_r(B[Q_4])$, which is greater than $r$.}
\label{fig:clusters}
\end{figure}
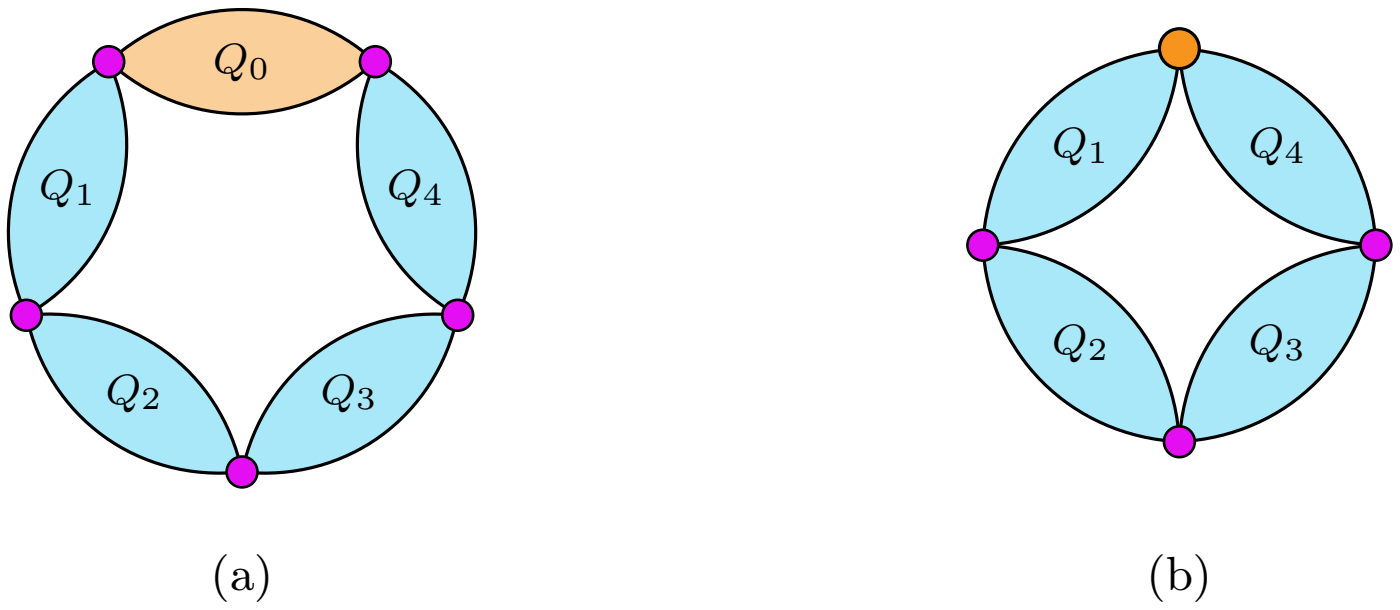

\begin{proof}
Let $F$ be a graph in $\Fgt r\cup\Fge r$ such that $B$ is a block of $F$. The graph $F$ is connected and has an edge, so $B$ has an edge. By \cref{thm:block-criterion}, $\loss_r(B)>0$. Every connected proper minor of $B$ is a proper minor of $F$, so its density is at most $r$. By \eqref{eq:excess-density}, every connected proper minor $H$ of $B$ satisfies
\begin{equation}\label{eq:block-critical}
 \exc_r(H)\leq r\qquad\text{and}\qquad\exc_r(H)<\exc_r(B).
\end{equation}
If $B=K_2$, then $\loss_r(B)=1-r\leq0$, a contradiction. So, $B$ is $2$-connected, and $n(B)\geq3$.

A \emph{cluster} of $B$ is a subset of $V(B)$ that is obtained by a finite number of applications of the following three rules.
\begin{enumerate}[label=(\arabic*)]
\item\label{cr_edge} The two endpoints of an edge of $B$ form a cluster.
\item\label{cr_vertex} If $X$ is a cluster, and a vertex $v\in V(B)\setminus X$ has at least two neighbors in $X$, then $X\cup\{v\}$ is a cluster.
\item\label{cr_union} If $X$ and $Y$ are clusters with exactly two common vertices, then $X\cup Y$ is a cluster.
\end{enumerate}
Every cluster $X$ induces a connected subgraph $B[X]$ of $B$. We show that
\begin{equation}\label{eq:cluster-edges}
 m(B[X])\geq2|X|-3\quad\text{for every cluster }X.
\end{equation}
We use induction on the number of applications of the rules. For a cluster of rule~\ref{cr_edge}, we have $1=2\cdot2-3$. In rule~\ref{cr_vertex}, we add one vertex and at least two edges. In rule~\ref{cr_union}, the graph $B[X\cap Y]$ has at most one edge, so
\[
 m(B[X\cup Y])\geq(2|X|-3)+(2|Y|-3)-1=2(|X|+|Y|-2)-3=2|X\cup Y|-3.
\]
This proves \eqref{eq:cluster-edges}. So, it is enough to show that $V(B)$ is a cluster. A cluster is \emph{maximal} if it is not a proper subset of another cluster.

\begin{claim}\label{cl_cluster-one}
If $X$ is a maximal cluster, and $Y$ is a cluster that is not a subset of $X$, then $|X\cap Y|\leq1$.
\end{claim}

\begin{claimproof}
If $|X\cap Y|=2$, then $X\cup Y$ is a cluster by rule~\ref{cr_union}, and $X$ is a proper subset of it, a contradiction to the maximality of $X$. So, it is enough to show that $|X\cap Y|\leq2$. We use induction on the number of applications of the rules that give $Y$. If $Y$ consists of the endpoints of an edge, then $|X\cap Y|\leq2$.

Suppose that $Y=Y'\cup\{v\}$ is obtained from a cluster $Y'$ by rule~\ref{cr_vertex}. If $Y'\subseteq X$, then $v\notin X$, because $Y\not\subseteq X$, and $v$ has at least two neighbors in $X$. So, $X\cup\{v\}$ is a cluster by rule~\ref{cr_vertex}, a contradiction to the maximality of $X$. Hence, $Y'\not\subseteq X$, and $|X\cap Y'|\leq1$ by the induction hypothesis. So, $|X\cap Y|\leq2$.

Suppose that $Y=Y'\cup Y''$ is obtained from the clusters $Y'$ and $Y''$ by rule~\ref{cr_union}. If $Y'\subseteq X$, then $Y''\not\subseteq X$, because $Y\not\subseteq X$. In addition, $X\cap Y''$ contains the two vertices of $Y'\cap Y''$, a contradiction to the induction hypothesis for $Y''$. So, $Y'\not\subseteq X$, and by symmetry $Y''\not\subseteq X$. By the induction hypothesis, $|X\cap Y'|\leq1$ and $|X\cap Y''|\leq1$. So, $|X\cap Y|\leq2$.
\end{claimproof}

\begin{claim}\label{cl_cluster-contract}
Let $X\neq V(B)$ be a maximal cluster, and let $B/X$ be the graph that is obtained from $B$ by the contraction of $X$ to one vertex. The graph $B/X$ is a connected proper minor of $B$, $\exc_r(B/X)=\exc_r(B)-\exc_r(B[X])$, and $\exc_r(B[X])>0$.
\end{claim}

\begin{claimproof}
By the maximality of $X$ and rule~\ref{cr_vertex}, every vertex of $V(B)\setminus X$ has at most one neighbor in $X$. So, the contraction of $X$ removes exactly $|X|-1$ vertices and exactly the $m(B[X])$ edges of $B[X]$. This proves the equality. By \eqref{eq:block-critical}, $\exc_r(B/X)<\exc_r(B)$, so $\exc_r(B[X])>0$.
\end{claimproof}

Suppose that $V(B)$ is not a cluster. Let $X_1,\dots,X_s$ be the maximal clusters. By rule~\ref{cr_edge}, the two endpoints of every edge of $B$ belong to one of these sets. As $B$ has no isolated vertex and $V(B)$ is not a cluster, $s\geq2$. By \cref{cl_cluster-one}, two different maximal clusters have at most one common vertex.

Let $I$ be the bipartite graph with vertex set $V(B)\cup\{X_1,\dots,X_s\}$ in which a vertex $v\in V(B)$ is adjacent to $X_i$ if and only if $v\in X_i$. The graph $I$ is connected, because $B$ is connected. We show that $I$ has a cycle. As $X_1\neq V(B)$ and $B$ is connected, some edge of $B$ has exactly one endpoint $v$ in $X_1$. The endpoints of this edge belong to another maximal cluster $X_i$, so $v\in X_1\cap X_i$. If $I$ had no cycle, then $I$ would be a tree, and the vertices of $X_1\setminus\{v\}$ and the vertices of $X_i\setminus\{v\}$ would belong to different connected components of $B-v$. This is not possible, because $B$ is $2$-connected.

Let $Q_0,\dots,Q_p$ be the maximal clusters on a shortest cycle of $I$, in cyclic order; see \cref{fig:clusters}(a). As two maximal clusters have at most one common vertex, $p\geq2$. As the cycle is shortest, two consecutive clusters on the cycle have exactly one common vertex, these $p+1$ common vertices are different, and two clusters that are not consecutive are disjoint. Let $H$ be the union of the graphs $B[Q_0],\dots,B[Q_p]$. The graph $H$ is connected, $n(H)=\sum_{i=0}^p(|Q_i|-1)$, and $m(H)=\sum_{i=0}^pm(B[Q_i])$. By \eqref{eq:excess} and \cref{cl_cluster-contract},
\begin{equation}\label{eq:cluster-cycle}
 \exc_r(H)=m(H)-r(n(H)-1)=r+\sum_{i=0}^p\exc_r(B[Q_i])>r.
\end{equation}
So, $H$ is not a proper minor of $B$ by \eqref{eq:block-critical}. As $H$ is a subgraph of $B$, we have $H=B$. By \cref{cl_cluster-contract} and \eqref{eq:cluster-cycle}, the contraction of $Q_0$ gives the connected proper minor $B/Q_0$ of $B$ with
\[
 \exc_r(B/Q_0)=\exc_r(B)-\exc_r(B[Q_0])=r+\sum_{i=1}^p\exc_r(B[Q_i])>r;
\]
see \cref{fig:clusters}(b). This is a contradiction to \eqref{eq:block-critical}. So, $V(B)$ is a cluster, and the lemma follows from \eqref{eq:cluster-edges}.
\end{proof}

\begin{theorem}\label{thm:K4-free-members}
Let $1\leq r<2$, let $k=k(r)$, and let $F$ be a connected $K_4$-minor-free graph with at least one edge. If some block of $F$ has exactly $k+1$ vertices, then let $\ell=w(r)$. Otherwise, let $\ell=2-r$.
\begin{enumerate}[label=\textit{\roman*.}]
\item $F\in\Fgt r$ if and only if every block of $F$ is a $2$-tree with at least $k+1$ vertices and $r<\exc_r(F)\leq r+\ell$.
\item $F\in\Fge r$ if and only if every block of $F$ is a $2$-tree with at least $k+1$ vertices and $r\leq\exc_r(F)<r+\ell$.
\end{enumerate}
\end{theorem}

\begin{proof}
Suppose first that $F\in\Fgt r\cup\Fge r$, and let $B$ be a block of $F$. By \cref{lem:block-edges} and \ref{F1}, $n(B)\geq3$ and $m(B)=2n(B)-3$. By \ref{F1}, the addition of an edge to $B$ gives a graph that contains $K_4$ as a minor. So, $B$ is an edge-maximal $K_4$-minor-free graph, and therefore $B$ is a $2$-tree \cite{diestel}. By \cref{thm:block-criterion}, $\loss_r(B)>0$. By \cref{lem:tree-loss}, $n(B)\geq k+1$.

So, in both parts of the theorem, we can assume that every block of $F$ is a $2$-tree with at least $k+1$ vertices. By \cref{lem:tree-loss}, the $r$-loss of a block is $w(r)$ if the block has $k+1$ vertices, and it is $2-r$ otherwise. As $w(r)\leq2-r$ by \eqref{eq:excess-small}, the minimum $r$-loss of a block is the number $\ell$ of the theorem. By \cref{lem:excess-sum}, $\exc_r(F)$ is the sum of the $r$-excesses of the blocks. So, both parts follow from \cref{thm:block-criterion}.
\end{proof}

\begin{figure}[!htb]
\centering
\begin{tikzpicture}[scale=0.88]
\newcommand{\pastrip}[2]{%
 \begin{scope}[xscale=#2]
 \pgfmathtruncatemacro{\pam}{#1-1}\pgfmathtruncatemacro{\pan}{#1-2}\pgfmathtruncatemacro{\pao}{#1-3}%
 \foreach \i in {0,...,\pao} \fill[figCellLight] ({0.55*\i},{0.8*mod(\i,2)}) -- ({0.55*(\i+1)},{0.8*mod(\i+1,2)}) -- ({0.55*(\i+2)},{0.8*mod(\i,2)}) -- cycle;
 \foreach \i in {0,...,\pan} \draw[ge] ({0.55*\i},{0.8*mod(\i,2)}) -- ({0.55*(\i+1)},{0.8*mod(\i+1,2)});
 \foreach \i in {0,...,\pao} \draw[ge] ({0.55*\i},{0.8*mod(\i,2)}) -- ({0.55*(\i+2)},{0.8*mod(\i,2)});
 \foreach \i in {0,...,\pam} \node[gv] at ({0.55*\i},{0.8*mod(\i,2)}) {};
 \end{scope}}
\newcommand{\padiam}[1]{%
 \begin{scope}[rotate=#1]
 \draw[ge,fill=figCellLight] (0,0) -- (0.7,0.5) -- (1.4,0) -- (0.7,-0.5) -- cycle;
 \draw[ge] (0.7,0.5) -- (0.7,-0.5);
 \foreach \p in {(0,0),(0.7,0.5),(1.4,0),(0.7,-0.5)} \node[gv] at \p {};
 \end{scope}}
\begin{scope}
 \pastrip{7}{1}
 \node[flabel] at (1.65,-0.5) {$4$}; \node[fpanel] at (1.65,-1.05) {(a)};
\end{scope}
\begin{scope}[xshift=6.6cm]
 \pastrip{4}{-1}\pastrip{6}{1}
 \node[gv ann] at (0,0) {};
 \node[flabel] at (0.55,-0.5) {$3+1$}; \node[fpanel] at (0.55,-1.05) {(b)};
\end{scope}
\begin{scope}[xshift=13.6cm]
 \pastrip{5}{-1}\pastrip{5}{1}
 \node[gv ann] at (0,0) {};
 \node[flabel] at (0,-0.5) {$2+2$}; \node[fpanel] at (0,-1.05) {(c)};
\end{scope}
\begin{scope}[xshift=3cm,yshift=-4.1cm]
 \pastrip{4}{-1}\pastrip{5}{1}
 \begin{scope}[xshift=2.2cm] \pastrip{4}{1} \end{scope}
 \node[gv ann] at (0,0) {}; \node[gv ann] at (2.2,0) {};
 \node[flabel] at (1.1,-1.4) {$2+1+1$}; \node[fpanel] at (1.1,-1.95) {(d)};
\end{scope}
\begin{scope}[xshift=11cm,yshift=-3.7cm]
 \padiam{0}\padiam{90}\padiam{180}\padiam{270}
 \node[gv ann] at (0,0) {};
 \node[flabel] at (0,-1.8) {$1+1+1+1$}; \node[fpanel] at (0,-2.35) {(e)};
\end{scope}
\end{tikzpicture}
\caption{The five partitions of the integer $4$, and one graph in $\Fgt{\nicefrac32}$ for each of them (\cref{cor:partitions} for $j=2$). The blocks (light blue regions) are $2$-trees, and a block with $b$ vertices corresponds to the number $b-3$ of the partition. The blocks are joined at the magenta vertices. By \cref{thm:block-criterion}, every other choice of the $2$-trees with the same numbers of vertices, and every other choice of the vertices at which the blocks are joined, also gives a graph in $\Fgt{\nicefrac32}$. The graph in (e) has $13$ vertices, which is the maximum.}
\label{fig:partitions}
\end{figure}
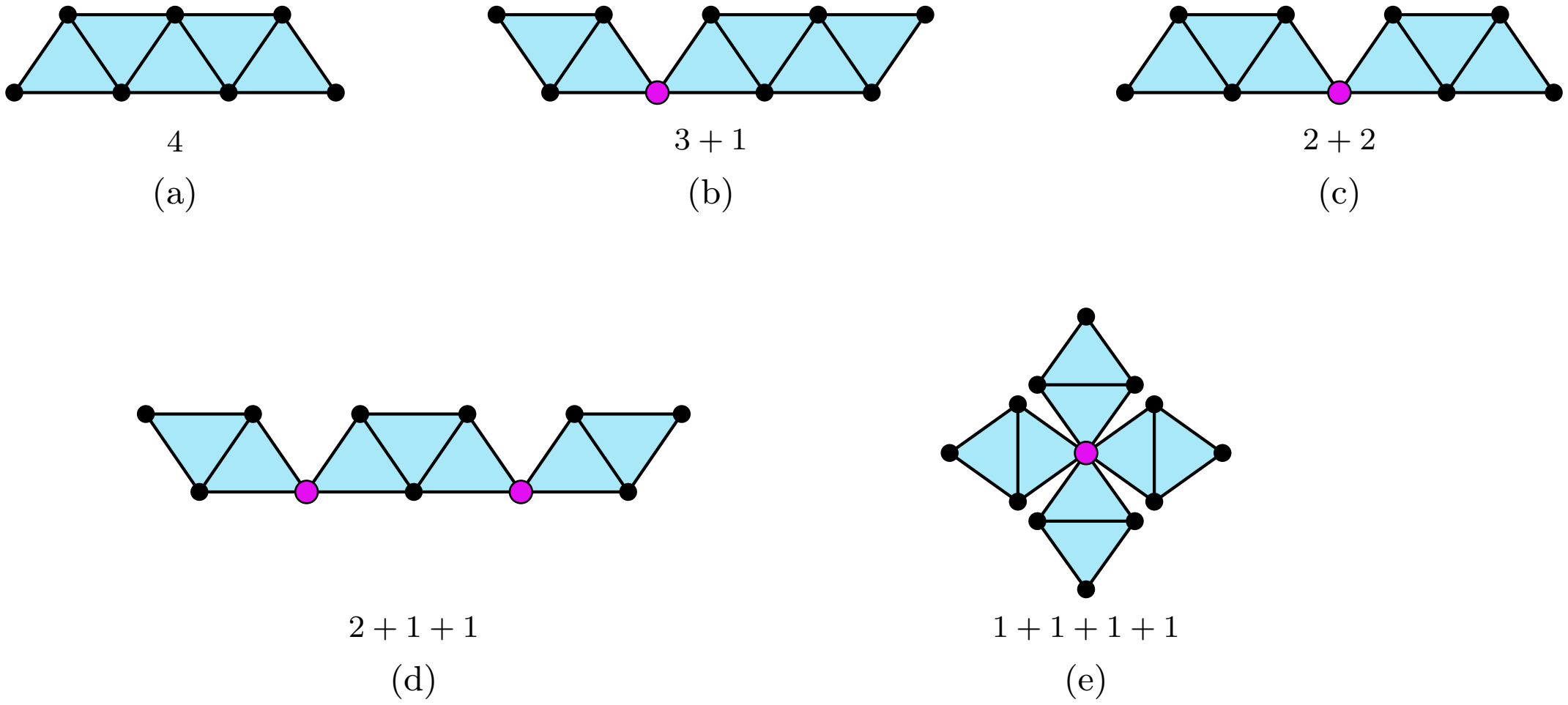

If $r$ is an accumulation point, then the condition on $\exc_r(F)$ becomes an equation for the numbers of vertices of the blocks. A \emph{partition} of a positive integer $p$ is a finite sequence $p_1\geq p_2\geq\dots\geq p_t$ of positive integers with $p_1+\dots+p_t=p$.

\begin{corollary}\label{cor:partitions}
Let $j\geq1$ be an integer, and let $F$ be a connected $K_4$-minor-free graph with at least one edge. Let $b_1\geq b_2\geq\dots\geq b_t$ be the numbers of vertices of the blocks of $F$.
\begin{enumerate}[label=\textit{\roman*.}]
\item $F\in\Fgt{a_j}$ if and only if every block of $F$ is a $2$-tree and $(b_1-j-1,\dots,b_t-j-1)$ is a partition of $2j$.
\item $F\in\Fge{a_j}$ if and only if every block of $F$ is a $2$-tree and $(b_1-j-1,\dots,b_t-j-1)$ is a partition of $2j-1$.
\end{enumerate}
\end{corollary}

\begin{proof}
Let $r=a_j=2-\frac1j$. We have $k(r)=j+1$ and $w(r)=2-r=\frac1j$. So, the number $\ell$ of \cref{thm:K4-free-members} is $\frac1j$, and a block has at least $k(r)+1$ vertices if and only if $b_i-j-1\geq1$. If every block of $F$ is a $2$-tree with at least three vertices, then \cref{lem:excess-sum} and \cref{lem:tree-loss} give
\[
 \exc_r(F)=\sum_{i=1}^t\left(\frac{b_i-1}j-1\right)=\frac1j\sum_{i=1}^t(b_i-j-1).
\]
As $r=\frac{2j-1}j$, the condition $r<\exc_r(F)\leq r+\frac1j$ means that the integer $\sum_{i=1}^t(b_i-j-1)$ is greater than $2j-1$ and at most $2j$, so it is equal to $2j$. The condition $r\leq\exc_r(F)<r+\frac1j$ means that this integer is equal to $2j-1$. The corollary follows from \cref{thm:K4-free-members}.
\end{proof}

We describe the smallest cases. Let $j=1$, so that $a_j=1$. The only partition of $2j-1=1$ is $1$, and it corresponds to one block with three vertices. So, this block is $K_3$, which is the only graph in $\Fge1$. The partitions of $2j=2$ are $2$ and $1+1$. They correspond to one $2$-tree with four vertices, which is the diamond, and to two triangles with one common vertex, which is the bow tie. These are the two graphs in $\Fgt1$.

Let $j=2$, so that $a_j=\frac32$. The partitions of $2j-1=3$ are $3$, $2+1$, and $1+1+1$. They correspond to the $29$ graphs of $\Fge{\nicefrac32}$ that are described in \cref{ex:j2} and are different from $K_4$. The partitions of $2j=4$ are $4$, $3+1$, $2+2$, $2+1+1$, and $1+1+1+1$; see \cref{fig:partitions}. They correspond to the five rows of \cref{tab:threehalves} in which all blocks are $2$-trees. For every $j$, the partition of $2j$ into $2j$ numbers $1$ corresponds to the largest graphs in $\Fgt{a_j}$, which have $2j$ blocks with $j+2$ vertices each (\cref{thm:exact-size}).

\section{Further bounds for the minor-minimal graphs of a given density}
\label{sec:identities}

This appendix contains bounds on the numbers of vertices and edges of the graphs in $\Fgt r$ and $\Fge{a_j}$ that
the proofs of the main theorems do not need. \cref{thm:interval} refines \cref{thm:bounds}: its bounds depend on the density of
the graph. \cref{prop:identities} expresses the numbers of vertices and edges with the integers $u$, $q$, and $z$ of
\cref{lem:exploration}. We use \cref{prop:identities} in the proof of \cref{lem:threehalves}, which determines the possible numbers of
vertices of the graphs in $\Fgt{\nicefrac32}$, and in \cref{ex:j2}, which describes the graphs in $\Fge{\nicefrac32}$.

\begin{theorem}\label{thm:interval}
Let $1\leq r<2$ and $k=k(r)$, and for $j\geq k$ let
\[
 v_j(r)=\left\lfloor\frac{3j-1}{j(2-r)-1}\right\rfloor.
\]
We have $v_k(r)=v_>(r)$, and $v_j(r)$ is non-increasing in $j$. Let $H\in\Fgt{r}$.
\begin{enumerate}[label=\textit{\roman*.}]
\item If $a_{j-1}\leq d(H)<a_j$ for some $j\in\Nbbb_{\geq 2}$, then $j\geq k$,
$j-1\leq n(H)\leq v_j(r)$, and
\[
 m(H)\geq 2n(H)-2-\left\lfloor\frac{n(H)-1}{j}\right\rfloor.
\]
Only the values
\[
 k\leq j\leq j_{\max}(r):=\left\lfloor\frac{6-r+\sqrt{(2-r)^2+16}}{2(2-r)}\right\rfloor
\]
can occur.
\item If $d(H)=a_j>r$, then $j$ divides $n(H)$, $m(H)=a_j\cdot n(H)$, $n(H)\leq v_{j+1}(r)$, and
$n(H)\leq \left\lfloor\frac{1}{a_j-r}\right\rfloor$.
\item If $d(H)=2$, then $m(H)=2n(H)$, $n(H)\geq 5$, $n(H)\leq v_>(r)$, and
$n(H)\leq \left\lfloor\frac{1}{2-r}\right\rfloor$.
\end{enumerate}
\end{theorem}
\begin{proof}
For real $x\geq k$ the derivative of $\frac{3x-1}{x(2-r)-1}$ is
\[
 -\frac{1+r}{(x(2-r)-1)^2}<0,
\]
so $v_j(r)$ is non-increasing in $j$. Recall that $H$ is connected and strictly minor-balanced, by
\cref{lem:thresholdbasics}.

\textit{i.} If $j<k$, then $d(H)<a_j\leq a_{k-1}\leq r$, which contradicts $H\in\Fgt{r}$. So, $j\geq k$. \cref{lem:coverage} and
\cref{cor:plantcount} with parameter $j$ give the bound on $m(H)$. Together with $m(H)\leq rn(H)+1$ (\cref{lem:thresholdbasics}), this bound gives
$n(H)\leq v_j(r)$, as in the proof of \cref{thm:bounds}. As $d(H)<a_j<2$, we have $m(H)\leq 2n(H)-1$. Hence,
\[
 2-\frac{1}{j-1}\leq d(H)\leq 2-\frac{1}{n(H)},
\]
which implies $n(H)\geq j-1$. Therefore,
\[
 j-1\leq \frac{3j-1}{j(2-r)-1},
\]
which is equivalent to
\[
 (2-r)j^2-(6-r)j+2\leq 0.
\]
This inequality implies $j\leq j_{\max}(r)$.

\textit{ii.} Since $d(H)=m(H)/n(H)=a_j$ and $a_j=(2j-1)/j$ is in lowest terms, $j$ divides $n(H)$. The inequality $m(H)\leq rn(H)+1$ (\cref{lem:thresholdbasics}) gives
\[
 (a_j-r)n(H)=m(H)-rn(H)\leq 1,
\]
which implies $n(H)\le \lfloor\frac{1}{a_j-r}\rfloor$. Finally, $a_j\leq d(H)<a_{j+1}$,
so statement~\textit{i} applies with $j+1$ in place of $j$, and it gives $n(H)\leq v_{j+1}(r)$.

\textit{iii.} We have $m(H)=2n(H)$ because $d(H)=2$. Since $2n(H)\leq \binom{n(H)}{2}$, we have $n(H)\geq 5$. The bound $n(H)\leq v_>(r)$
is \cref{thm:bounds}. Finally, $m(H)\leq rn(H)+1$ (\cref{lem:thresholdbasics}) gives $(2-r)n(H)=m(H)-rn(H)\leq 1$, which implies $n(H)\le\lfloor\frac{1}{2-r}\rfloor$.
\end{proof}

The next lemma describes the graphs in $\Fgt r$ and $\Fge{a_j}$ with the identities $n(G)=1+ju+q$ and $m(G)=(2j-1)u+2q+z$ of \cref{lem:exploration}. These identities restrict the numbers of vertices and edges so much that the graphs can be
enumerated by their structure.

\begin{lemma}\label{prop:identities}
Let $j\in\Nbbb_{\geq 2}$.
\begin{enumerate}[label=\textit{\roman*.}]
\item If $a_{j-1}\leq r<a_j$ and $F\in\Fgt{r}$ with $d(F)<a_j$, then
$n(F)=1+ju+q$ and $m(F)=(2j-1)u+2q+z$ for some integers $u,q,z\geq 0$ with
$q+jz\leq 2j-2$.
\item If $F\in\Fge{a_j}$, then $n(F)=1+(j+1)u+q$ and
$m(F)=(2j+1)u+2q+z$ for some integers $u,q,z\geq 0$ with
\[
 2j-1\leq u+q+jz\leq 3j-2,
\]
where equality on the left holds if and only if $d(F)=a_j$. In particular,
$n(F)\leq 1+(j+1)(3j-2)$.
\item If $F\in\Fge{a_j}$ and $d(F)\geq a_{j+1}$, then $n(F)<j(j+1)$.
\end{enumerate}
\end{lemma}
\begin{proof}
\textit{i.} We apply \cref{lem:coverage} and \cref{lem:exploration} with parameter $j$ and obtain the integers $u$, $q$, and $z$ and the two identities. The identities give
\[
 jm(F)-(2j-1)n(F)=q+jz-(2j-1).
\]
The hypothesis $d(F)<a_j$ is equivalent to $jm(F)<(2j-1)n(F)$. Hence, $q+jz<2j-1$, that is, $q+jz\leq 2j-2$.

\textit{ii.} We apply the same lemmas with parameter $j+1$, which is possible because
$d(F)\geq a_j$. The identities give
\[
 jm(F)-(2j-1)n(F)=u+q+jz-(2j-1).
\]
By \cref{lem:thresholdbasics}, $m(F)=\lceil a_jn(F)\rceil$, so
\[
 (2j-1)n(F)\leq jm(F)<(2j-1)n(F)+j.
\]
These inequalities give both bounds on $u+q+jz$, and equality holds on the left if and only if $jm(F)=(2j-1)n(F)$, that is, $d(F)=a_j$. Finally, $u+q+jz\le 3j-2$ gives
\[
1+(j+1)(3j-2)\ge 1+(j+1)(u+q+jz)=n(F)+jq+j(j+1)z\ge n(F).
\]

\textit{iii.} From $m(F)/n(F)=d(F)\ge a_{j+1}$ and $m(F)=\lceil a_jn(F)\rceil$ (\cref{lem:thresholdbasics}) we get $a_{j+1}n(F)\leq m(F)<a_jn(F)+1$. This gives
\[
 n(F)<\frac{1}{a_{j+1}-a_j}=j(j+1). \qedhere
\]
\end{proof}

\begin{example}\label{ex:j2}
Let $j=2$. The $30$ graphs of $\Fge{\nicefrac{3}{2}}$, which are determined in \cite{KominatosMT26Obstructions}, all have density
exactly $\frac{3}{2}$: they are $K_4$, the five $2$-trees on six vertices, the ten graphs
that consist of a $5$-vertex $2$-tree and a diamond with one common vertex, and
the fourteen connected graphs with exactly three blocks, all of them diamonds.
For a graph $F\in\Fge{\nicefrac{3}{2}}$, \cref{prop:identities}.\textit{ii} gives $n(F)=1+3u+q$ with $3\leq u+q+2z\leq 4$, and the general bound $n(F)\leq 13$. Since $d(F)=a_2$, equality holds on the left, that is, $u+q+2z=3$. So,
$n(F)=1+3u+q\leq 1+3\cdot 3=10$. The graphs with three blocks attain this bound, with $u=3$ and $q=z=0$, while
\cref{thm:bounds} gives only $v_{\geq}(\nicefrac{3}{2})=15$.
\end{example}

\end{document}